%% file: main.tex
\documentclass[11pt,reqno]{amsart}
\input{preamble}

\title{Rational torsion of modular Jacobians}

\author{Filip Najman}
\address{University of Zagreb, Bijeni\v{c}ka Cesta 30, 10000 Zagreb, Croatia}
\email{fnajman@math.hr}

\author{Ping Nie}
\address{David R. Cheriton School of Computer Science, University of Waterloo, Waterloo, Ontario, Canada}
\email{ping.nie@uwaterloo.ca}

\author{Jingjing Wei}
\address{Academy of Mathematics and Systems Science, Chinese Academy of Sciences, Beijing, China}
\email{weijingjing18@mails.ucas.ac.cn}

\author{Wenqi Zhu}
\address{Mathematical Institute, University of Oxford, Woodstock Road, Oxford OX2 6GG, United Kingdom}
\email{wenqi.zhu@maths.ox.ac.uk}

\author{Kai Zou}
\address{Mathematical \& Engineering Sciences, King's College London, United Kingdom}
\email{kz@netmind.ai}


\thanks{The authors are listed in alphabetical order. F.N. was supported by the Croatian Science Foundation under the project no.\ IP-2022-10-5008, by the project ``Implementation of cutting-edge research and its application as part of the Scientific Center of Excellence for Quantum and Complex Systems, and Representations of Lie Algebras'', PK.1.1.10.0004, co-financed by the European Union through the European Regional Development Fund -- Competitiveness and Cohesion Programme 2021--2027, and by the European Union -- NextGenerationEU through the National Recovery and Resilience Plan 2021--2026, via an institutional grant of the University of Zagreb Faculty of Science, IK IA 1.1.3, Impact4Math. W.Z. was supported by the Engineering and Physical Sciences Research Council under grant EP/Y028872/1, \textit{Mathematical Foundations of Intelligence: An ``Erlangen Programme'' for AI}\@.}

\begin{document}
\begin{abstract}
For every positive integer $N$ and every subgroup $H$ of $(\Z/N\Z)^\times$ containing $-1$, we determine the rational torsion subgroup of the Jacobian $J_H(N)$ of the modular curve $X_H(N)$ modulo the group of classes of Galois-stable cuspidal divisors of degree $0$. This quotient is a product of cyclic groups of orders $2$, $3$ and $4$, with at most one factor of order $3$ and at most one of order $4$, and it is given by an explicit rule in the residues of the elements of $H$. For $X_0(N)$ and $X_1(N)$ the quotient is trivial, which proves the generalized Ogg conjecture in its strong form and a conjecture of Derickx, Etropolski, van Hoeij, Morrow and Zureick-Brown, and at prime level gives the conjecture of Conrad, Edixhoven and Stein. The quotient is first nontrivial at level $80$, where some $J_H(80)$ has a rational torsion point that cannot be represented by a cuspidal divisor, even over $\Qbar$. For $d\mid M\mid N$ and $K=\Q(\zeta_M)$, every $K$-rational torsion point of $J_1(d,N)$ of order prime to $M\varphi(M)$ is represented by a $K$-rational cuspidal divisor of degree $0$. We give examples where this fails for points of order $2$. The main tools are the unbounded denominators theorem of Calegari, Dimitrov and Tang, the Eichler-Shimura relation, the injectivity of reduction modulo $2$ on $J_1(N)(\Q)_\tor$ for odd $N$, and Streng's description of the rational modular units.
\end{abstract}
\maketitle

\input{sections/01_intro}

\input{sections/02_notation}

\part{The curves \texorpdfstring{$X_1(N)$}{X1(N)}}
\input{sections/03_patterns}
\input{sections/04_roots}
\input{sections/05_reduction}
\input{sections/06_hecke}
\input{sections/07_units}
\input{sections/08_descent}

\input{sections/09_J1_l5}
\input{sections/11_proofs}

\part{The curves \texorpdfstring{$X_H(N)$}{XH(N)}}
\input{sections/12_sequence}
\input{sections/13_rule}
\input{sections/14_generators}
\input{sections/15_corollaries}
\input{sections/16_cuspidal}
\part{Cyclotomic fields}
\input{sections/17_cyclotomic}
\input{sections/18_failures}
\input{sections/19_questions}
\appendix
\crefalias{section}{appendix}\crefalias{subsection}{appendix}
\input{sections/A_computations}
\input{sections/B_level318}
\input{sections/C_families}

{\raggedright
\bibliographystyle{siam}
\bibliography{refs}
}
\end{document}

%% file: preamble.tex
\usepackage{amsmath,amssymb,amsthm}
\usepackage{booktabs}
\usepackage[letterpaper,margin=1.25in]{geometry}
\usepackage{xcolor}
\usepackage[pagebackref]{hyperref}
\usepackage{aliascnt}
\usepackage{cleveref}

\newtheorem{theorem}{Theorem}[section]
\newcommand{\sharedtheorem}[2]{\newaliascnt{#1}{theorem}\newtheorem{#1}[#1]{#2}\aliascntresetthe{#1}}
\sharedtheorem{lemma}{Lemma}
\sharedtheorem{proposition}{Proposition}
\sharedtheorem{corollary}{Corollary}
\sharedtheorem{conjecture}{Conjecture}
\sharedtheorem{question}{Question}
\sharedtheorem{problem}{Problem}
\theoremstyle{definition}
\sharedtheorem{remark}{Remark}
\sharedtheorem{definition}{Definition}
\sharedtheorem{example}{Example}
\numberwithin{equation}{section}
\crefname{theorem}{Theorem}{Theorems}\Crefname{theorem}{Theorem}{Theorems}
\crefname{lemma}{Lemma}{Lemmas}\Crefname{lemma}{Lemma}{Lemmas}
\crefname{proposition}{Proposition}{Propositions}\Crefname{proposition}{Proposition}{Propositions}
\crefname{corollary}{Corollary}{Corollaries}\Crefname{corollary}{Corollary}{Corollaries}
\crefname{conjecture}{Conjecture}{Conjectures}\Crefname{conjecture}{Conjecture}{Conjectures}
\crefname{remark}{Remark}{Remarks}\Crefname{remark}{Remark}{Remarks}
\crefname{definition}{Definition}{Definitions}\Crefname{definition}{Definition}{Definitions}
\crefname{example}{Example}{Examples}\Crefname{example}{Example}{Examples}
\crefname{section}{Section}{Sections}\Crefname{section}{Section}{Sections}
\crefname{subsection}{Section}{Sections}\Crefname{subsection}{Section}{Sections}

\crefname{appendix}{Appendix}{Appendices}\Crefname{appendix}{Appendix}{Appendices}
\crefname{table}{Table}{Tables}\Crefname{table}{Table}{Tables}
\crefname{question}{Question}{Questions}\Crefname{question}{Question}{Questions}
\crefname{problem}{Problem}{Problems}\Crefname{problem}{Problem}{Problems}

\newcommand{\Q}{\mathbb{Q}}
\newcommand{\Z}{\mathbb{Z}}
\newcommand{\R}{\mathbb{R}}
\newcommand{\C}{\mathbb{C}}
\newcommand{\F}{\mathbb{F}}
\newcommand{\PP}{\mathbb{P}}
\newcommand{\Qbar}{\overline{\Q}}
\newcommand{\HH}{\mathfrak{H}}
\newcommand{\OO}{\mathcal{O}}
\newcommand{\cO}{\mathcal{O}}
\newcommand{\cA}{\mathcal{A}}
\newcommand{\cC}{\mathcal{C}}
\newcommand{\cE}{\mathcal{E}}
\newcommand{\cF}{\mathcal{F}}
\newcommand{\cJ}{\mathcal{J}}
\newcommand{\cL}{\mathcal{L}}
\newcommand{\cM}{\mathcal{M}}
\newcommand{\cU}{\mathcal{U}}
\newcommand{\cV}{\mathcal{V}}
\newcommand{\cX}{\mathcal{X}}
\newcommand{\G}{\Gamma}
\newcommand{\GBM}[2]{\Gamma_{1,0}(#1;#2)}
\newcommand{\mat}[4]{\bigl(\begin{smallmatrix}#1&#2\\#3&#4\end{smallmatrix}\bigr)}
\newcommand{\eps}{\varepsilon}
\newcommand{\tor}{\mathrm{tors}}

\newcommand{\tw}{\mathrm{tw}}
\newcommand{\Pat}{\mathrm{Pat}}

\newcommand{\diamondop}[1]{\langle #1 \rangle}
\def\torz#1{\mathbb Z /#1 \mathbb Z}
\def\tg#1#2{\mathbb Z/#1\mathbb Z \times \mathbb Z /#2 \mathbb Z}

\DeclareMathOperator{\Gal}{Gal}
\DeclareMathOperator{\GL}{GL}
\DeclareMathOperator{\SL}{SL}
\DeclareMathOperator{\PSL}{PSL}
\DeclareMathOperator{\Hom}{Hom}

\DeclareMathOperator{\End}{End}
\DeclareMathOperator{\Aut}{Aut}
\DeclareMathOperator{\Pic}{Pic}
\DeclareMathOperator{\Div}{Div}
\DeclareMathOperator{\Spec}{Spec}
\DeclareMathOperator{\Spf}{Spf}
\DeclareMathOperator{\Frac}{Frac}
\DeclareMathOperator{\Frob}{Frob}
\DeclareMathOperator{\Ver}{Ver}

\DeclareMathOperator{\ord}{ord}
\DeclareMathOperator{\lcm}{lcm}
\DeclareMathOperator{\rad}{rad}
\DeclareMathOperator{\divv}{div}
\DeclareMathOperator{\sgn}{sgn}
\DeclareMathOperator{\lc}{lc}
\DeclareMathOperator{\up}{up}
\DeclareMathOperator{\pat}{pat}

\newcommand{\coderev}{720a050918451cb8af34bba19b358ba8ee392a0d}
\newcommand{\gitlink}[2]{\href{https://github.com/erenup/ogg-ces-rational-torsion/blob/\coderev/#1}{#2}}
\newcommand{\githubbare}[1]{\href{https://github.com/erenup/ogg-ces-rational-torsion/blob/\coderev/#1}{\path{#1}}}
\newcommand{\githubdir}[1]{\href{https://github.com/erenup/ogg-ces-rational-torsion/tree/\coderev/#1}{\path{#1}}}

%% file: sections/01_intro.tex
\section{Introduction}\label{sec:intro}

Let $N$ be a positive integer and $H$ a subgroup of $(\Z/N\Z)^\times$ containing $-1$. We denote by $X_H(N)$ the quotient of the modular curve $X_1(N)$ by the diamond operators $\diamondop d_*$, $d\in H$, a curve over $\Q$, and by $J_H(N)$ its Jacobian. For $H=\{\pm1\}$ this is $X_1(N)$, and for $H=(\Z/N\Z)^\times$ it is $X_0(N)$. By the theorem of Manin and Drinfeld \cite{Man,Dri}, the classes of divisors of degree $0$ supported on the cusps are torsion points of $J_H(N)$. We denote by $C_H(N)$ the group of classes of divisors of degree $0$ that are supported on the cusps and stable under $G_\Q=\Gal(\Qbar/\Q)$, and by $\cC_H(N)$ the subgroup of $J_H(N)(\Qbar)$ generated by the classes of the differences of cusps. Then
$$C_H(N)\subseteq\cC_H(N)(\Q)\subseteq J_H(N)(\Q)_\tor.$$
Note that in the first group the divisor is required to be stable, while in the second only its class is required to be fixed. We write $C_0(N)$ and $\cC_0(N)$ for $X_0(N)$, and $C_1(N)$ and $\cC_1(N)$ for $X_1(N)$.

Ogg \cite[p.~228]{Ogg73} showed that for a prime $N$ the class of $(0)-(\infty)$ in $J_0(N)$ has order equal to the numerator of $(N-1)/12$, and conjectured \cite[Conjecture 2]{Ogg75} that it generates $J_0(N)(\Q)_\tor$. Mazur \cite{Maz} proved this conjecture as part of his study of the Eisenstein ideal. The \textit{generalized Ogg conjecture} asserts that $J_0(N)(\Q)_\tor=\cC_0(N)(\Q)$ for every $N$, and its strong form that $J_0(N)(\Q)_\tor=C_0(N)$ (see \cite[Section 3.1.1]{BM} and \cite[Conjectures 1.2 and 1.3]{Yoo2}). For squarefree $N$, where all the cusps of $X_0(N)$ are rational, it was conjectured by Stein after extensive computations \cite[p.~11]{Ribet20}. For composite $N$ the $\ell$-primary part of the conjecture was known for primes $\ell\geq5$ with $\ell^2\nmid N$, and for $\ell=3$ under further conditions on $N$, by Yoo \cite[Theorem 1.4]{Yoo2}, after earlier work of Lorenzini \cite{Lor}, Ling \cite[Theorem 4]{Ling}, Ohta \cite{Oh2} (for squarefree $N$, see also \cite{RW}), Ren \cite[Theorem 1.2]{Ren18} (for $\ell\nmid6N\prod_{p\mid N}(p^2-1)$) and Yoo \cite{Yoo1}. We refer to \cite{BM} and \cite[Section 1]{Yoo2} for the history, and to \cite[Section 1]{Yoo2} for the individual levels at which the whole group $J_0(N)(\Q)_\tor$ has been computed. Ribet asked whether every rational cuspidal class on $X_0(N)$ is the class of a rational cuspidal divisor, and, motivated by this question and by a theorem of Takagi \cite[Theorem 1.1]{Takagi14}, Yoo conjectured that $\cC_0(N)(\Q)=C_0(N)$ \cite[Conjecture 1.3]{Yoo3}. This equality, which is a statement on cuspidal classes only, was proved by Wang and Yang \cite[Theorem 3]{WangYang} for $N=n^2M$ with $n\mid24$ and $M$ squarefree, and at further levels in \cite{GYYY,YY}. Yoo also determined the structure of $C_0(N)$ \cite{Yoo3}, and Chua and Ling \cite{ChuaLing} studied the rational cuspidal subgroup at the levels $pq$. The $2$-primary part of $J_0(N)(\Q)_\tor$ was known for prime $N$ and at individual levels (see for example \cite[p.~229]{Ogg73}, \cite[Th\'eor\`eme 5.2.5]{Lig}, \cite[Theorem 1.2]{OzmanSiksek}, \cite[Theorem 4.4.2]{Lui} and \cite[Theorem 1.1]{LupTwo}, whose proof is corrected in arXiv:2205.13017v3) but, to our knowledge, for no infinite family of composite levels.

Conrad, Edixhoven and Stein \cite[Conjecture 6.2.2]{CES} conjectured that for a prime $p\geq5$ the group $J_1(p)(\Q)_\tor$ is generated by the differences of the $\Q$-rational cusps of $X_1(p)$ (in the model of $X_1(p)$ in which the cusp $\infty$ is rational, see \Cref{sec:notation}). Kamienny showed that if a prime $\ell\geq5$ divides the order of $A(\Q)_\tor$, where $A$ is the quotient of $J_1(p)$ by the image of $J_0(p)$, then $\ell$ divides the order of the group generated by the differences of the rational cusps of $X_1(p)$ \cite[Theorem 3.3 and Section 4, p.~188]{Kamienny05} (see also \cite[p.~734]{Oh1}). Ohta \cite[Theorems I and 3.4.1]{Oh1} proved this conjecture up to $2$-primary torsion by the theory of Eisenstein ideals, and pointed out that in his argument the obstacle at $2$ is that it is not known a priori that $T_2-1-2\diamondop2_*$ annihilates $J_1(p)(\Q)[2^\infty]$, on the model of $X_1(p)$ used there \cite[Section 3.1 and Remark 3.1.4]{Oh1}. The case $p=13$ of the conjecture is due to Ogg, who showed that for $N=13$, $16$ and $18$ the differences of the six rational cusps of $X_1(N)$ generate $J_1(N)(\Q)_\tor$ \cite[p.~226]{Ogg73}, and Mazur and Tate showed that the whole group $J_1(13)(\Q)$ has order $19$ \cite[Section 4]{MazurTate}. The conjecture was known by computation for all $p\leq157$: Conrad, Edixhoven and Stein proved it for all these primes except $29$, $97$, $101$, $109$ and $113$ \cite{CES}, Derickx, Kamienny, Stein and Stoll for $p=29$ \cite{DKSS}, and De Leo and Stoll for the remaining four primes \cite{DLS}. For $N=2p$ with a prime $p\geq7$, Takagi \cite[Theorem 1.1]{Takagi14} proved that $\cC_1(N)(\Q)=C_1(N)$, and that this group is generated by the differences of the rational cusps. For prime $N=p\geq11$, the equality $\cC_1(p)(\Q)=C_1(p)$ was stated by Takagi \cite[Section 1.3]{Takagi14} and by Lupoian \cite[Proposition 5.3]{LupX1}. For composite $N\leq55$, $N\neq54$, Derickx, Etropolski, van Hoeij, Morrow and Zureick-Brown proved by computation that $J_1(N)(\Q)_\tor=C_1(N)$ \cite[Theorem 4.13]{DEHMZ}, and they conjectured that this holds for all $N$ \cite[Conjecture 4.15]{DEHMZ}. They also record the expectation that the rational torsion of a modular Jacobian is cuspidal \cite[Section 4.6]{DEHMZ}, and Chen \cite[Chapter 1]{Chen} states, for the curves between $X_1(N)$ and $X_0(N)$, the expectation that $J_H(N)(\Q)_\tor=C_H(N)$. For the curves $X_H(N)$ the torsion was computed at individual levels, for example for the curves $X_1(2,2s)$, $2\leq s\leq16$, in \cite[Proposition 4.16 and Table 3]{DEHMZ}. At a prime level $p$ and for $H$ the subgroup of squares, Lupoian \cite{Lup} computed $\cC_H(p)$ when the genus of $X_H(p)$ is between $2$ and $10$, and showed that $\cC_H(p)(\Q)=J_H(p)(\Q)_\tor$ when the genus is between $1$ and $10$. For every $H$ at a prime level $p>3$, Chen \cite[Theorem 1]{Chen11} stated a formula for the order of $C_H(p)$, and Lupoian points out a missing step in its proof \cite[Section 1.4]{Lup2}. For $p\geq13$ and $\{\pm1\}\subsetneq H\subsetneq(\Z/p\Z)^\times$, Lupoian gives formulae for the orders of $\cC_H(p)$ and $C_H(p)$ \cite[Theorems 1.1 and 1.3]{Lup2} and states that $\cC_H(p)(\Q)=C_H(p)$ \cite[Proposition 6.7]{Lup2}.

Laurent \cite{Lau} has announced a proof of the generalized Ogg conjecture in its strong form. His preprint uses the unbounded denominators theorem and cites Najman's preprint \cite{Na}, an earlier version of the part of this paper on the curves $X_1(N)$.

In this paper we determine the group $J_H(N)(\Q)_\tor/C_H(N)$ for all $N$ and $H$. In particular, we prove the generalized Ogg conjecture in its strong form, and the conjecture of Derickx, Etropolski, van Hoeij, Morrow and Zureick-Brown.

\begin{theorem}\label{thm:A}
For every positive integer $N$,
$$J_0(N)(\Q)_\tor=\cC_0(N)(\Q)=C_0(N).$$
\end{theorem}

\begin{theorem}\label{thm:B}
For every positive integer $N$,
$$J_1(N)(\Q)_\tor=\cC_1(N)(\Q)=C_1(N).$$
\end{theorem}

On both curves, every Galois-fixed cuspidal class can be represented by a degree-zero cuspidal divisor that is itself fixed by Galois. \Cref{fx:cor:H1} expresses this as the vanishing of a first Galois cohomology group.

Brunault \cite[Theorem 1.1]{Brun} gave a formula for the order of $C_1(N)$ for every $N\geq5$ (see \cite[Section 1.2]{Brun} for the earlier results), so by \Cref{thm:B} it is also a formula for the order of $J_1(N)(\Q)_\tor$.

At a prime level $p$ the cusps of $X_1(p)$ above the cusp $\infty$ of $X_0(p)$ are rational, and their differences generate $C_1(p)$ (\Cref{lem:Crat}, see also \cite[Corollary 5.2]{LupX1}). Hence we obtain the conjecture of Conrad, Edixhoven and Stein.

\begin{corollary}\label{cor:CES}
Let $p\geq5$ be a prime. Then $J_1(p)(\Q)_\tor$ is generated by the differences of the $\Q$-rational cusps of $X_1(p)$.
\end{corollary}

Let $C^\infty(N)$ be the group generated by the differences of the cusps of $X_1(N)$ above $\infty$. Its order was computed by Klimek \cite{Klimek} for prime $N$, by Kubert and Lang \cite[Chapter 6, Theorem 3.4]{KubertLang} for $N=p^n$ with $p\geq5$, and by Yu \cite[Theorem 5]{Yu80} for general $N$, in the corrected form of Yang \cite[Theorem A]{Yang2}. Yang also gave explicit bases of the corresponding groups of modular units \cite{Yang2}. At prime powers the analogue of \Cref{cor:CES} can fail. The formulae of Chen \cite[Theorem 1.1 and p.~6]{Chen} and of Kubert and Lang, together with \Cref{thm:B}, show that the group generated by the differences of the rational cusps of $X_1(p^2)$ has index $2$ in $J_1(49)(\Q)_\tor$ and index $25$ in $J_1(121)(\Q)_\tor$, and in \Cref{mn:prop:index} we describe the quotients explicitly. The preprint version of the paper of Yang (arXiv:0712.0629v1, p.~3) asks whether $C^\infty(N)$ is all of $J_1(N)(\Q)_\tor$ when these are the only rational cusps. The computations of Derickx, Etropolski, van Hoeij, Morrow and Zureick-Brown already give a negative answer at $N=21$, where the cusps above $\infty$ are the only rational cusps: their differences generate a subgroup of order $182$ of $J_1(21)(\Q)_\tor\simeq\torz{364}$ \cite[Theorem 4.13, Table 2 and Section 6.2]{DEHMZ} (see also \cite[Remark 4.20]{DEHMZ} and \cite[Table 1]{Yang2}).

For the curves between $X_1(N)$ and $X_0(N)$ the group $J_H(N)(\Q)_\tor$ can be larger than $C_H(N)$. The quotient can have arbitrarily large order (\Cref{co:prop:groups} a)), but its exponent always divides $12$.

\begin{theorem}\label{thm:H}
Let $N$ be a positive integer and $H$ a subgroup of $(\Z/N\Z)^\times$ containing $-1$. If $N\leq5$, then $J_H(N)(\Q)_\tor=C_H(N)$. If $N\geq6$, then $J_H(N)(\Q)_\tor/C_H(N)$ is isomorphic to a product of copies of $\Z/2\Z$, at most one copy of $\Z/4\Z$ and at most one copy of $\Z/3\Z$, and \Cref{ru:thm:b} determines it by an explicit rule in the residues of the elements of $H$ modulo the prime powers dividing $N$ (\Cref{ru:def:rule}). In particular, $12\cdot J_H(N)(\Q)_\tor\subseteq C_H(N)$.
\end{theorem}

This is \Cref{ru:thm:b}. We prove it by describing $J_H(N)(\Q)_\tor/C_H(N)$ as a group of classes of cocycles of $H/\{\pm1\}$ with values in the rational modular units of $X_1(N)$ (\Cref{sq:thm:a}), and we also give generators and relations (\Cref{gr:thm:c,gr:prop:relations}). The rule gives $J_H(N)(\Q)_\tor=C_H(N)$ for $H=(\Z/N\Z)^\times$ at every level $N$, which together with \Cref{thm:B} proves \Cref{thm:A}. It also gives $J_H(N)(\Q)_\tor=C_H(N)$ for every $H$ when $N$ is a prime power (\Cref{co:cor:P}), and for every $N$ when $H=\{a: a\equiv\pm1\pmod B\}$ with $B\mid N$ and $B\geq4$ (\Cref{co:cor:M}). Taking $B=N/d$ gives a model over $\Q$ of $X_1(d,N/d)$ whenever $d^2\mid N$ and $N/d\geq4$ (\Cref{co:lem:model}). The quotient $J_H(N)(\Q)_\tor/C_H(N)$ is not zero in general: the least level with $J_H(N)(\Q)_\tor\neq C_H(N)$ is $80$; for $5\leq N\leq200$ this happens at $13$ of the $1494$ pairs $(N,H)$, and every group allowed by \Cref{thm:H} occurs (\Cref{co:prop:groups}). So the expectation of \cite[Chapter 1]{Chen} does not hold for all the curves $X_H(N)$.

Note that a point of $J_H(N)(\Q)_\tor$ outside $C_H(N)$ is not the class of any $G_\Q$-stable divisor supported on the cusps, but it could still be the class of a divisor supported on the cusps that is not $G_\Q$-stable, and then it lies in $\cC_H(N)(\Q)$. In all the cases that we can decide, this does not happen, so these points cannot be represented by a divisor supported on the cusps, even over $\Qbar$. At level $80$ we describe such a point explicitly (\Cref{fx:rem:eighty}). We describe $\cC_H(N)(\Q)/C_H(N)$ as a Galois cohomology group of the principal cuspidal divisors (\Cref{fx:thm:descent}), and we show that $\cC_H(N)(\Q)=C_H(N)$ for all $N\leq400$ (\Cref{fx:prop:pairs}) and for all $N$ with $4\nmid N$ and at most two odd prime divisors (\Cref{fx:thm:two}), and that the $3$-primary part of $\cC_H(N)(\Q)/C_H(N)$ is zero for further infinite families of pairs $(N,H)$ (\Cref{fx:thm:two,fx:thm:several}). For these results we use the Siegel functions of Kubert and Lang \cite{KubertLang}, and for the families also Kubert's description of the modular units for $\G(N)$ \cite{Kubert81b} (see also \cite[Section 3]{Stevens}). So for each pair $(N,H)$ with $N\leq400$ and $J_H(N)(\Q)_\tor\neq C_H(N)$, the Jacobian $J_H(N)$ has rational torsion points that do not lie in the cuspidal group, and the expectation of \cite[Section 4.6]{DEHMZ} does not hold for all the curves $X_H(N)$ either. At level $195$ we show this with an explicit closed path on the complex curve (\Cref{in:prop:example} and \Cref{in:rem:minimal}). This answers negatively the question of Lupoian \cite[Section 1]{Lup} whether $\cC_H(N)$ contains all the torsion of $J_H(N)$ over the field of definition of the cusps. Whether $\cC_H(N)(\Q)=C_H(N)$ always holds is \Cref{op:q:1}.

We prove \Cref{thm:A,thm:B} through a statement about functions. Let $\G$ be $\G_0(N)$ or $\G_1(N)$, $X_\G$ the corresponding modular curve over $\Q$, $Y_\G$ the complement of the cusps in $X_\G$, and $\cF_\G$ the function field of $X_\G$ over $\Q$. We denote by $U(\G)$ the group of \textit{rational modular units}, the functions in $\cF_\G^\times$ without zeros and poles on $Y_\G$. It contains the nonzero constants.

\begin{theorem}\label{thm:C}
Let $m$ be a positive integer and $f\in\cF_\G^\times$ a function whose divisor on $Y_\G$ is $m$ times a divisor. Then
$$f=u\,h^m\qquad\text{with }u\in U(\G)\text{ and }h\in\cF_\G^\times.$$
\end{theorem}

By a simple argument (\Cref{lem:kummer,cor:kummer}), \Cref{thm:C} for $\G_0(N)$ (resp. $\G_1(N)$) is equivalent to the equality $J_0(N)(\Q)_\tor=C_0(N)$ (resp. $J_1(N)(\Q)_\tor=C_1(N)$). We prove \Cref{thm:C} for $\G_1(N)$ directly, and deduce \Cref{thm:A} from it and \Cref{thm:H}. At the levels where $X_0(N)$ has elliptic points of order $\ell\in\{2,3\}$, we also describe the functions on $X_0(N)$ all of whose orders on the upper half plane are divisible by $\ell$ (\Cref{co:cor:C}). As a consequence, if the elliptic points of order $\ell$, which are CM points of discriminant $-4$ or $-3$, form $s$ orbits $O_1,\dots,O_s$ under $G_\Q$, then the classes of the divisors $\sum_{y\in O_i}y-|O_i|(\infty)$ generate a subgroup of rank at least $s-1$ of the Mordell-Weil group $J_0(N)(\Q)$ (\Cref{cor:ell}).

A key step of the proof of \Cref{thm:B} is the following result.

\begin{theorem}\label{thm:D}
Let $N\geq5$ be an odd integer. Then the reduction map
$$J_1(N)(\Q)_\tor\longrightarrow J_1(N)(\F_2)$$
is injective.
\end{theorem}

For a prime $N$ such that $J_1(N)(\Q)$ is finite, \Cref{thm:D} was proved by Derickx, Kamienny, Stein and Stoll \cite[Proposition 3.4]{DKSS}. For odd primes $r\nmid N$ the reduction map $J_1(N)(\Q)_\tor\to J_1(N)(\F_r)$ is injective for general reasons, so \Cref{thm:D} shows that $J_1(N)(\Q)_\tor$ injects into $J_1(N)(\F_r)$ for every prime $r\nmid N$. Together with the Eichler-Shimura relation this shows that $T_r-\diamondop r_*-r$ annihilates $J_1(N)(\Q)_\tor$ for every prime $r\nmid N$ (\Cref{prop:eisenstein}). On the model of $X_1(p)$ used in \cite[Section 3.1]{Oh1}, the same argument shows that $T_2-1-2\diamondop2_*$ annihilates $J_1(p)(\Q)_\tor$ (\Cref{hk:rem:ohta}), which removes the obstacle at $2$ pointed out in \cite[Remark 3.1.4]{Oh1}. The analogue of \Cref{thm:D} for $J_0(N)$ is false (see \Cref{rd:rem:J0}).

Over cyclotomic fields the picture changes. For positive integers $d\mid M\mid N$ let $K=\Q(\zeta_M)$, let $X_1(d,N)$ be the modular curve over $K$ of elliptic curves with points $P$ and $Q$ of orders $d$ and $N$ such that $\langle P,Q\rangle\simeq\torz d\times\torz N$, with a fixed value of the Weil pairing, $J_1(d,N)$ its Jacobian, and $C_K(d,N)$ the group of classes of divisors of degree $0$ supported on the cusps and stable under $\Gal(\overline K/K)$ (see \Cref{cf:sec:away}).

\begin{theorem}\label{thm:cyc}
Let $d\mid M\mid N$ be positive integers, $K=\Q(\zeta_M)$, and $\ell$ a prime not dividing $M\varphi(M)$. Then
$$J_1(d,N)(K)[\ell^\infty]=C_K(d,N)[\ell^\infty].$$
\end{theorem}

This is \Cref{cf:thm:away}. Ren \cite[Theorem 1.2]{Ren23} proved that $\cC_0(N)$ and the torsion subgroup of $J_0(N)$ over the field generated by the points of $\cC_0(N)$ have the same $\ell$-primary parts for every prime $\ell\nmid6N\varphi(N_0)$, where $N_0^2$ is the largest square dividing $N$. At seventeen pairs $(M,N)$ the equality $J_1(M,N)(K)_\tor=C_K(M,N)$ holds at every prime (\Cref{cf:prop:seventeen}). At some of these pairs it was known before (\Cref{cf:rem:history}). At the primes dividing $\varphi(M)$ it can fail: for every prime $p\equiv7\pmod8$ the Jacobian $J_0(2p)$ has a point of order $2$ over $\Q(\sqrt{-p})$ that does not lie in $\cC_0(2p)$, and its pull-back to $J_1(2p)$ is such a point over $\Q(\zeta_p)$ (\Cref{fa:thm:2p}). On $J_1(28)$ over $\Q(\zeta_7)$ there is a class of the cuspidal group that is fixed by $\Gal(\overline{\Q}/\Q(\zeta_7))$ and contains no stable divisor supported on the cusps (\Cref{fa:prop:28}). The case $p=7$ of \Cref{fa:thm:2p} concerns the elliptic curve $X_1(14)$. Its torsion over $\Q(\sqrt{-7})$ was determined by Rabarison \cite[Lemme 4.4]{Rabarison} (see also \cite[proof of Theorem 4]{KamiennyNajman12}) and over $\Q(\zeta_7)$ by Kazanc\i{}o\u{g}lu and Sadek \cite[Table 9]{KazSadek}. Takagi's class number formula \cite[Theorem 5.2]{Takagi12} gives $|\cC_1(14)|=18$, and in \Cref{fa:prop:excluded} we show that a point of order $2$ generates a complement of $\cC_1(14)$ in $J_1(14)(\Q(\zeta_7))_\tor$.

We now describe the proofs. Let $\ell$ be a prime and $f\in\cF_1(N)^\times$ a function whose divisor on $Y_1(N)$ is $\ell$ times a divisor. Working $\ell$-adically, we write the $q$-expansion of $f$ at the cusp $\infty$ as the product of a constant, a power of $q$, the $\ell$-th power of a quotient of distinguished polynomials, which records the zeros and poles of $f$ on the punctured disc $0<|q|_\ell<1$, and a product $\prod_{n\geq1}(1-q^n)^{e_n}$ with $e_n\in\Z_\ell$ (\Cref{sec:patterns}). We call the sequence $\pat(f)=(e_n\bmod\ell)_{n\geq1}$ the \textit{pattern} of $f$. It is trivial on constants and on $\ell$-th powers, and the pattern of a modular unit can be read off from its product expansion. If $\pat(f)$ is supported on the multiples of $N$, then the descent described below, which is based on the unbounded denominators theorem of Calegari, Dimitrov and Tang \cite[Theorem 1.0.1]{CDT}, shows that $f$ is a constant times the $\ell$-th power of a congruence modular function (\Cref{cy:prop:jump} b)). This function is an eigenfunction of $\G_1(N)$ whose character is compatible with the action of $G_\Q$ on its Fourier coefficients. \Cref{sec:units} constructs a product of Siegel functions with the same character (\Cref{ch:lem:close}). Dividing the root by this product makes it invariant under $\G_1(N)$, which gives the required factorization.

It remains to show that, away from the multiples of $N$, the pattern of $f$ agrees with that of a product of Siegel functions. The class of $D-\deg(D)(\infty)$, where $\ell D$ is the divisor of $f$ on $Y_1(N)$, is a torsion point of $J_1(N)(\Q)$, as $\ell$ times it is a cuspidal class. Using the Eichler-Shimura relation and the injectivity of reduction (in particular \Cref{thm:D}), we show that for every prime $r\nmid N$ the Hecke correspondence $T_r$ acts on this point as $\diamondop r_*+r$. On the $q$-expansions this gives $\pat(f)_{rn}=\pat(\diamondop rf)_n$ (\Cref{lem:H}), so the pattern of $f$ at $n$ depends only on the part of $n$ supported on the primes dividing $N$ and on the class of the rest of $n$ modulo $N$, up to sign. Patterns of this kind are patterns of products of Siegel functions as long as they do not see high powers of the primes dividing $N$. To control the pattern at such indices we use a descent: if the pattern of $f$ is supported on the multiples of an integer $d>1$ dividing the level, then the translation quotient $f(z+1/d)/f(z)$ is, by \cite[Theorem 1.0.1 and Remark 6.3.1]{CDT}, the $\ell$-th power of a congruence modular function. We use this to lower the level. Away from $\ell$, \Cref{ds:prop:away} gives a factorization in terms of an invariant function of lower level and an $\ell$-th power. At $\ell$, an additional explicit eigenfunction factor $w_\ell^i$ can occur (\Cref{cy:prop:jump} a)). The descent leads from $\G_1(N)$ to the groups $\GBM BM=\G_1(B)\cap\G_0(M)$, and the proof proceeds by induction through these groups, starting at level $Nm$ for an auxiliary prime $m$.

For \Cref{thm:H} we use \Cref{thm:B} and not the unbounded denominators theorem. A rational torsion class on $X_H(N)$ pulls back to a class on $X_1(N)$, which by \Cref{thm:B} is the class of a stable cuspidal divisor, and the function that expresses this gives a cocycle of $H/\{\pm1\}$ with values in the rational modular units of $X_1(N)$. Conversely, a cocycle $u$ such that $u_g(y)=1$ for every point $y$ of $Y_1(N)$ at which $X_1(N)\to X_H(N)$ is ramified and every $g\in H/\{\pm1\}$ fixing $y$ gives a torsion class by Hilbert's theorem 90. By a theorem of Streng \cite[Theorem 1.2]{Streng}, the rational modular units of $X_1(N)$ are the constant multiples of products of the functions $E_k$ with exponents in an explicit lattice, and their transformation under $\G_0(N)$ is explicit by the work of Yang \cite{Yang,Yang2}. This reduces the cohomology to a computation with exponent vectors and signs, and the rule of \Cref{thm:H} is its outcome in closed form. Over cyclotomic fields we deduce \Cref{thm:cyc} from \Cref{thm:B} by a tower of curves on which a group of translations acts, together with a lemma on the representations of an affine group (\Cref{cf:lem:affine}) and the action of inertia at $p$ on the $\ell$-adic Tate module of the Jacobian of $X_{1,0}(n;np)$ (\Cref{cf:lem:inertia}), using for $d>1$ the description of $X_1(d,N)$ in \Cref{co:lem:model}. The points of order $2$ that we construct at level $2p$ lie in the common kernel of the $T_r$ for primes $r\nmid2p$, and reduction at $2$ forces the quadratic field to be $\Q(\sqrt{-p})$.

Our proof of \Cref{thm:B}, and in particular of \Cref{cor:CES}, uses no Eisenstein ideals and no earlier results on rational torsion. As \Cref{thm:A} follows from \Cref{thm:B,thm:H}, the same holds for \Cref{thm:A}, and at a prime level this gives a new proof of the part of Mazur's theorem \cite{Maz} that says that $J_0(N)(\Q)_\tor$ is cuspidal. The unbounded denominators theorem was used by Yin \cite{Yin}, for cube roots, to show that a root of a modular function is a congruence modular function, and by Chi, Liu and Nie \cite{CLN} in their work on the Manin constant, whose argument we adapt in the proof of \Cref{thm:D}.

We fix our conventions in \Cref{sec:notation}. Part I treats the curves $X_1(N)$: we introduce patterns in \Cref{sec:patterns} and roots with bounded denominators in \Cref{sec:roots}, prove \Cref{thm:D} in \Cref{sec:red2} and the Hecke relation in \Cref{sec:hecke}, describe the modular units and their characters in \Cref{sec:units}, and carry out the descent in \Cref{sec:descent,sec:j1l5}. We prove \Cref{thm:B}, \Cref{cor:CES} and \Cref{thm:C} for $\G_1(N)$ in \Cref{sec:proofs}. Part II treats the curves $X_H(N)$: we prove \Cref{thm:H} in \Cref{ru:sec:rule}, and \Cref{thm:A} and \Cref{thm:C} for $\G_0(N)$ in \Cref{co:ss:X0}. Part III treats cyclotomic fields, and \Cref{thm:cyc} is proved in \Cref{cf:sec:away}. The open questions are in \Cref{op:sec:open}. \Cref{app:ppindex} contains computations with cuspidal divisor classes on $X_1(N)$, \Cref{app:sec:318} the pair $(3,18)$ of \Cref{cf:prop:seventeen}, and \Cref{fx:sec:families} the families of levels of \Cref{fx:thm:two,fx:thm:several}.

\subsection*{Data availability}
The proofs of \Cref{thm:A,thm:B,thm:H,thm:C,thm:D,thm:cyc} do not use computer calculations. The computations in \Cref{app:ss:p2}, which check \Cref{mn:prop:index} independently, the table of the groups $C_1(N)$ for $N\leq200$ described in \Cref{app:ss:200}, \Cref{co:prop:groups,co:prop:extensions}, the level $195$ (\Cref{in:prop:example,in:rem:minimal}), \Cref{fx:prop:pairs} and \Cref{fx:prop:families}, \Cref{cf:prop:seventeen,fa:prop:28}, the cases $p=11$ and $p=13$ after \Cref{op:q:3}, and \Cref{app:sec:318} were carried out with exact arithmetic in Python. The code, together with the recorded outputs of all the checks, can be found at
\begin{center}
\url{https://github.com/erenup/ogg-ces-rational-torsion}
\end{center}
In the digital form of this article, the words reporting a computation, such as ``we \gitlink{verification/j1n/check_index_matrices.py}{compute}'', are hyperlinks to the script that carries it out, at the revision
\begin{center}
\expandafter\path\expandafter{\coderev}
\end{center}
of the repository. The file \path{VERIFICATION.md} and the table \path{verification/j1n/COMMANDS.tsv} of the repository list, for each script, the command that runs it and its recorded output.

The directory \githubdir{lean/unbounded-denominators} of the repository contains a formalization in Lean~4 of \Cref{thm:CDT} and of its version over number fields \cite[Remark 6.3.1]{CDT}. Apart from Mathlib, it uses a part of a public Lean formalization of Fermat's Last Theorem. The directory \githubdir{lean/ogg-ces} contains a formalization in Lean~4 of the main theorems of version~1.0 of this paper (the tag \texttt{v1.0} of the repository), with the proofs of that version. In the numbering of the present paper, it proves \Cref{thm:A}, and \Cref{thm:B} and \Cref{cor:CES} for prime $N\geq5$. For $N=p^a$ with a prime $p\geq5$, it proves the $\ell$-primary part of \Cref{thm:B} for every prime $\ell\neq p$, and \Cref{thm:C} for $\G_1(N)$ when $m$ is a prime different from $p$. It also proves \Cref{thm:C} for $\G_0(N)$ when $m$ is prime, which implies the general case. Its statements are built on the definitions of modular curves and their Jacobians in a public Lean formalization of Fermat's Last Theorem, on which it depends.

\subsection*{Use of AI}
AI tools were used extensively in this work. The authors used OpenAI's GPT-6.2 Astra and Anthropic's Claude Opus 5.5 and Claude Fable 5.2 to generate candidate constructions, code and the Lean formalizations, to perform computations, to develop mathematical arguments and to help with writing the text. The authors reviewed all content and take full responsibility for it.

\section*{Acknowledgements}
We thank Barry Mazur and Ken Ribet for their helpful comments, and NetMind.AI and AI4ALPHA for their support of this project.

%% file: sections/02_notation.tex
\section{Conventions and notation}\label{sec:notation}

Throughout the paper $\ell$ denotes a prime, $z$ the variable on the upper half plane $\HH$, $q=e^{2\pi iz}$, and
$$T=\mat1101,\qquad S=\mat0{-1}10.$$
For $m\geq1$ we denote by $\G(m)$ the principal congruence subgroup of level $m$ of $\SL_2(\Z)$, and by $G_\Q=\Gal(\Qbar/\Q)$ the absolute Galois group of $\Q$, with cyclotomic character $\eps\colon G_\Q\to\widehat\Z^\times$.

\subsection{Modular function fields}\label{ss:fields}
For $m\geq1$ let $\zeta_m=e^{2\pi i/m}$, $k_m=\Q(\zeta_m)$, and let $\mathfrak F_m$ be the field of meromorphic functions on $\HH$ that are invariant under $\G(m)$, meromorphic at the cusps, and whose expansion in $q^{1/m}$ at $\infty$ has coefficients in $k_m$. For $d\in(\Z/m\Z)^\times$ we put $\alpha_d=\mat100d\in\GL_2(\Z/m\Z)$.

\begin{theorem}[{\cite[Theorem 6.6 and Proposition 6.9]{Shi}}]\label{thm:shimura}
The field $\mathfrak F_m$ is a Galois extension of $\mathfrak F_1=\Q(j)$. The group $\GL_2(\Z/m\Z)/\{\pm1\}$ acts faithfully on $\mathfrak F_m$ on the right, $f\mapsto f^\alpha$ with $(f^\alpha)^\beta=f^{\alpha\beta}$, and the image of this action is $\Gal(\mathfrak F_m/\mathfrak F_1)$. We have $f^\gamma=f\circ\gamma$ for $\gamma\in\SL_2(\Z)$, and $f^{\alpha_d}$ is obtained from $f$ by applying $\zeta_m\mapsto\zeta_m^d$ to the coefficients of the expansion of $f$ in $q^{1/m}$. The field $k_m$ is algebraically closed in $\mathfrak F_m$.
\end{theorem}

Let $\cL_m=\Qbar \mathfrak F_m$, the compositum inside $\Qbar((q^{1/m}))$. As $k_m$ is algebraically closed in $\mathfrak F_m$, and a family in $k_m((q^{1/m}))$ that is linearly independent over $k_m$ stays linearly independent over $\Qbar$, we have $\cL_m=\Qbar\otimes_{k_m}\mathfrak F_m$. The field $\cL_m$ is the field of all modular functions for $\G(m)$ whose expansion at $\infty$ has algebraic coefficients. To see this, note that by \cite[Proposition 6.1]{Shi} the field of all modular functions for $\G(m)$ is $\C \mathfrak F_m$, that a basis $(f_i)$ of $\mathfrak F_m$ over $k_m(j)$ is a basis of $\C \mathfrak F_m$ over $\C(j)$, and that if $\sum_ia_if_i$ with $a_i\in\C(j)$ has algebraic coefficients, then it is fixed by every automorphism $\tau$ of $\C$ over $\Qbar$ (acting on the coefficients), so $\tau(a_i)=a_i$ for all $i$ and $\tau$, and hence $a_i\in\Qbar(j)$.

We put $\cL=\bigcup_m\cL_m$ and $\cM=\bigcup_m\C \mathfrak F_m$. The elements of $\cM$ are the meromorphic functions on $\HH$ that are invariant under some $\G(m)$ and meromorphic at the cusps, and we call them \textit{congruence functions}. We denote by $\cL_\Q$ the set of elements of $\cL$ whose expansion at $\infty$ (in some $q^{1/m}$) has rational coefficients. For a nonzero $f\in\cL$ we denote by $\lc(f)\in\Qbar^\times$ the leading coefficient of its expansion at $\infty$. The map $\lc$ is multiplicative.

\begin{lemma}\label{lem:lc}
Let $n\geq1$ and let $k\in\cL^\times$ be such that $k^n\in\cL_\Q$. Then $k/\lc(k)\in\cL_\Q$.
\end{lemma}
\begin{proof}
The expansion of $k/\lc(k)$ is $q^bW$ with $b\in\Q$ and $W\in1+q^{1/m}\Qbar[[q^{1/m}]]$ for some $m\geq1$. As $\lc(k)^n=\lc(k^n)\in\Q^\times$, the series $W^n=q^{-nb}k^n/\lc(k^n)$ has rational coefficients. So $W$ is the unique $n$-th root of $W^n$ with constant term $1$, which has rational coefficients by the binomial series.
\end{proof}

By \Cref{thm:shimura}, the elements of $\GL_2(\Z/m\Z)/\{\pm1\}$ fixing $k_m$ are those of determinant $1$, so $\Gal(\cL_m/\Qbar(j))=\SL_2(\Z/m\Z)/\{\pm1\}$. We let this group act on $\cL_m$ on the left: if $\gamma\in\SL_2(\Z)$ lifts $\mathbf q$, then $\mathbf q(f)=f\circ\gamma^{-1}$. The group $G_\Q$ acts on $\Qbar((q^{1/m}))$ through the coefficients. This action preserves $\mathfrak F_m$ and $\cL_m$, it commutes with $\lc$, and an element $\sigma\in G_\Q$ with $\eps(\sigma)\equiv d\pmod m$ acts on $\mathfrak F_m$ as $\alpha_d$.

\begin{lemma}\label{lem:recip}
Let $m\geq1$, let $\sigma\in G_\Q$ with $\eps(\sigma)\equiv d\pmod m$, and let $\mathbf q\in\SL_2(\Z/m\Z)/\{\pm1\}$. Then
\begin{equation}\label{eq:recip}
\sigma\,\mathbf q\,\sigma^{-1}=\alpha_d^{-1}\,\mathbf q\,\alpha_d\quad\text{in }\Aut(\cL_m),\qquad\text{where}\qquad
\alpha_d^{-1}\mat abce\alpha_d=\mat a{bd}{c/d}e.
\end{equation}
In particular $\sigma T\sigma^{-1}=T^d$.
\end{lemma}
\begin{proof}
Both sides are $\Qbar$-linear, so it suffices to compare them on $\mathfrak F_m$. For $f\in \mathfrak F_m$, using that $\sigma$ acts on $\mathfrak F_m$ as $\alpha_d$ and $\sigma^{-1}$ as $\alpha_d^{-1}$, we obtain $\sigma(\mathbf q(\sigma^{-1}f))=((f^{\alpha_d^{-1}})^{\mathbf q^{-1}})^{\alpha_d}=f^{(\alpha_d^{-1}\mathbf q\alpha_d)^{-1}}$, which is the image of $f$ under $\alpha_d^{-1}\mathbf q\alpha_d$.
\end{proof}

\subsection{The curves}\label{ss:curves}
For positive integers $B\mid M$ we put
$$\GBM BM=\G_1(B)\cap\G_0(M)=\left\{\mat abcd\in\SL_2(\Z): M\mid c,\ a\equiv d\equiv1\pmod B\right\}.$$
So $\G_0(N)=\GBM1N$ and $\G_1(N)=\GBM NN$. The group $\GBM BM$ contains $\G(M)$ and $T$, and it is the preimage in $\SL_2(\Z)$ of its image in $\SL_2(\Z/M\Z)$, which consists of the upper triangular matrices whose upper left entry is congruent to $1$ modulo $B$. For a prime $r$ we denote by $\G^0(r)$ the group of matrices in $\SL_2(\Z)$ whose upper right entry is divisible by $r$. For an integer $d\geq1$ we put $\delta_d=\mat d001$, so that $\delta_d\mat abce\delta_d^{-1}=\mat a{db}{c/d}e$.

\begin{proposition}\label{prop:model}
Let $B\mid M$ and $\G=\GBM BM$, and let $\cF_\G$ be the field of $\G$-invariant meromorphic functions on $\HH$ that are meromorphic at the cusps and whose expansion at $\infty$ lies in $\Q((q))$.
\begin{enumerate}
\item[a)] For every multiple $m$ of $M$, $\cF_\G$ is the fixed field in $\mathfrak F_m$ of the subgroup $H_m$ of $\GL_2(\Z/m\Z)/\{\pm1\}$ generated by the image of $\G$ and the $\alpha_u$, $u\in(\Z/m\Z)^\times$. The field $\Q$ is algebraically closed in $\cF_\G$, so $\cF_\G$ is the function field of a smooth projective geometrically integral curve $X_\G$ over $\Q$.
\item[b)] For every multiple $m$ of $M$, the fixed field in $\cL_m$ of the image of $\G$ is $\Qbar\cF_\G=\Qbar\otimes_\Q\cF_\G$, and its subfield of $G_\Q$-invariants is $\cF_\G$. The field $\C\cF_\G$, the fraction field of $\C\otimes_\Q\cF_\G$, is the field of meromorphic functions on $\G\backslash\HH^*$, so $X_\G(\C)=\G\backslash\HH^*$.
\item[c)] The cusp $\infty$ is a $\Q$-rational point of $X_\G$, the function $1/j$ is a uniformizer at $\infty$, and the expansion in $q$ identifies the completed local ring of $X_\G$ at $\infty$ with $\Q[[q]]$.
\end{enumerate}
\end{proposition}
\begin{proof}
a) An element $f\in \mathfrak F_m$ is fixed by the image of $\G$ if and only if it is $\G$-invariant. As $T\in\G$, such an $f$ has an expansion in integral powers of $q$, and it is fixed by all the $\alpha_u$ if and only if the coefficients of this expansion, which lie in $k_m$, are rational. As every element of $\cF_\G$ lies in $\mathfrak F_m$, this proves the first statement. The algebraic closure of $\Q$ in $\cF_\G$ is contained in $k_m$ by \Cref{thm:shimura}, and the elements of $k_m$ fixed by all the $\alpha_u$ are rational. As $\Q$ has characteristic $0$, the extension $\cF_\G/\Q$ is regular, which proves the second statement.

b) Let $Q_\G$ be the image of $\G$ in $\SL_2(\Z/m\Z)/\{\pm1\}$. It is normal in $H_m$, as conjugation by $\alpha_u$ preserves the conditions defining $\G$ modulo $m$ (by \eqref{eq:recip}), and the determinant identifies $H_m/Q_\G$ with $(\Z/m\Z)^\times$. Hence $[\mathfrak F_m^{Q_\G}:\cF_\G]=\varphi(m)$. The field $\mathfrak F_m^{Q_\G}$ contains $k_m\cF_\G$, and $[k_m\cF_\G:\cF_\G]=\varphi(m)$ since $\cF_\G/\Q$ is regular. So $\mathfrak F_m^{Q_\G}=k_m\otimes_\Q\cF_\G$, and
$$\cL_m^{Q_\G}=\Qbar\otimes_{k_m}\mathfrak F_m^{Q_\G}=\Qbar\otimes_\Q\cF_\G .$$
The group $G_\Q$ acts on $\Qbar\otimes_\Q\cF_\G$ through the first factor, so its invariants are $\cF_\G$. The field $\C \mathfrak F_m$ of all modular functions for $\G(m)$ \cite[Proposition 6.1]{Shi} is the fraction field of the domain $\C\otimes_{k_m}\mathfrak F_m$ (see \Cref{ss:fields}). If a finite group acts on a domain, the invariants in its fraction field form the fraction field of its ring of invariants (write $x=a/b$ and multiply $a$ and $b$ by $\prod_{g\neq1}g(b)$). So the field of modular functions for $\G$ is the fraction field of $(\C\otimes_{k_m}\mathfrak F_m)^{Q_\G}=\C\otimes_{k_m}\mathfrak F_m^{Q_\G}=\C\otimes_\Q\cF_\G$.

c) As $T\in\G$, the order $\nu(f)$ of the expansion of $f\in\cF_\G^\times$ in $q$ defines a discrete valuation of $\cF_\G$, trivial on $\Q$, whose residue field is $\Q$, as the constant term of an expansion with $\nu(f)=0$ is rational. As $j=q^{-1}+744+\dots$, we have $\nu(1/j)=1$ and $1/j\in q+q^2\Q[[q]]$. So $\nu$ is the valuation of a rational point, which over $\C$ is the cusp $\infty$ of $\G\backslash\HH^*$, with uniformizer $1/j$, and the completion of $\cF_\G$ at this point is $\Q((1/j))=\Q((q))$.
\end{proof}

We write $X_{1,0}(B;M)$ for $X_\G$ when $\G=\GBM BM$, and $Y_\G$ for the complement of the cusps in $X_\G$, and $J_\G$ for the Jacobian of $X_\G$. For $\G_0(N)$ we write $X_0(N)$, $Y_0(N)$, $\cF_0(N)$ and $J_0(N)$. The field $\cF_0(N)$ is $\Q(j,j_N)$ with $j_N(z)=j(Nz)$ \cite[Section 7.7]{DS}. For $\G_1(N)$ we write $X_1(N)$, $Y_1(N)$, $\cF_1(N)$ and $J_1(N)$. For $N\leq4$ the curve $X_1(N)$ has genus $0$.

Let $N\geq5$. The curve $X_1(N)$ is the modular curve with the multiplicative level structure. On $Y_1(N)$ the point $\G_1(N)z$ corresponds to the elliptic curve $\C/(\Z+\Z z)$ with the embedding $\zeta_N^k\mapsto k/N$ of $\mu_N$, and $\infty$ is the cusp given by the Tate curve with the standard embedding of $\mu_N$ into $\mathbb G_m$ (see \cite[proof of Lemma 6.1.6]{CES}). This curve is isomorphic over $\Z[1/N]$ to the curve classifying elliptic curves with a point of order $N$: the isomorphism from the latter to $X_1(N)$ sends $(E,P)$ to $(E/\langle P\rangle,\iota)$, where $\iota$ is the embedding of $\mu_N$ with image $E[N]/\langle P\rangle$ given by the Weil pairing \cite[proof of Lemma 6.1.6]{CES}, and it maps cusps to cusps. Replacing $P$ by $uP$ with $u\in(\Z/N\Z)^\times$ replaces $\iota$ by $\iota\circ[u^{-1}]$, where $[u^{-1}]$ is the automorphism $\zeta\mapsto\zeta^{u^{-1}}$ of $\mu_N$. As $z\mapsto\sigma_uz$, with $\sigma_u$ as in \Cref{hk:ss:diamond}, replaces $\iota$ by $\iota\circ[u]$, the isomorphism takes the automorphism $P\mapsto uP$ to $\diamondop{u^{-1}}_*$, so it induces isomorphisms between the quotients of the two curves by every subgroup of $(\Z/N\Z)^\times$. So the Jacobian of $X_1(N)$ is the Jacobian $J_1(N)$ of the usual model, and the statements of this paper on rational torsion points and on classes of cuspidal divisors do not depend on the choice between the two models. By Igusa's theorem \cite[Theorem 8.6.1]{DS} the usual model has good reduction at every prime $v\nmid N$, and hence so do $X_1(N)$ and $J_1(N)$. We always work with the model in which $\infty$ is rational.

Let $N\geq1$ and let $H$ be a subgroup of $(\Z/N\Z)^\times$ containing $-1$. We denote by $X_H(N)$ the quotient of $X_1(N)$ by the automorphisms $\diamondop d_*$, $d\in H$, induced by $z\mapsto\sigma_dz$, where $\sigma_d\in\G_0(N)$ has lower right entry congruent to $d$ modulo $N$ (see \Cref{hk:ss:diamond}). It is a smooth projective geometrically integral curve over $\Q$, its function field is the field of the elements of $\cF_1(N)$ invariant under the group $\G_H(N)$ of the matrices in $\G_0(N)$ whose lower right entry is congruent modulo $N$ to an element of $H$, and $X_H(N)(\C)=\G_H(N)\backslash\HH^*$. As $ad\equiv1\pmod N$ for $\mat abcd\in\G_0(N)$, the group $\G_H(N)$ is also the group of the matrices in $\G_0(N)$ whose upper left entry is congruent modulo $N$ to an element of $H$. We write $\G_H$ for $\G_H(N)$ when $N$ is fixed. We denote by $J_H(N)$ the Jacobian of $X_H(N)$, by $Y_H(N)$ the complement of its cusps, by $C_H(N)\subseteq J_H(N)(\Q)$ the group of classes of $G_\Q$-stable divisors of degree $0$ supported on the cusps, and by $\cC_H(N)\subseteq J_H(N)(\Qbar)$ the \textit{cuspidal group}, the subgroup generated by the classes of the differences of cusps. We put $\cC_H(N)(\Q)=\cC_H(N)\cap J_H(N)(\Q)$, so $C_H(N)\subseteq\cC_H(N)(\Q)$. For $H=(\Z/N\Z)^\times$ the curve $X_H(N)$ is $X_0(N)$, and we write $C_0(N)$ and $\cC_0(N)$. For $H=\{\pm1\}$ it is $X_1(N)$, and we write $C_1(N)$ and $\cC_1(N)$.

Let $\G=\GBM BM$. For $z\in\HH$ let $e_z\in\{1,2,3\}$ be the order of the stabilizer of $z$ in the image of $\G$ in $\PSL_2(\Z)$. If $z$ maps to $x\in Y_\G(\C)$, then $\ord_z(f)=e_z\ord_x(f)$ for $f\in\cF_\G^\times$. The points $x$ with $e_z>1$ are the \textit{elliptic points}. Those with $e_z=2$ lie above $j=1728$, and those with $e_z=3$ lie above $j=0$. If $B\geq4$, then $\GBM BM$ has no elliptic points: an elliptic element of $\SL_2(\Z)$ has trace $0$ or $\pm1$, while the trace of an element of $\GBM BM$ is congruent to $2$ modulo $B$.

\begin{definition}\label{def:A}
Let $m$ be a positive integer and $\G=\GBM BM$. We denote by $A_m(\G)$ the group of $f\in\cF_\G^\times$ with $m\mid\ord_z(f)$ for all $z\in\HH$, by $A'_m(\G)$ the group of $f\in\cF_\G^\times$ with $m\mid\ord_x(f)$ for all $x\in Y_\G(\C)$, that is, whose divisor on $Y_\G$ is $m$ times a divisor, and by $U(\G)$ the group of $f\in\cF_\G^\times$ without zeros and poles on $\HH$, the \textit{rational modular units}. We write $A_m(N)$, $A'_m(N)$ and $U(N)$ if $\G=\G_0(N)$, and $A^1_m(N)$ and $U^1(N)$ if $\G=\G_1(N)$.
\end{definition}

Note that $U(\G)$ contains $\Q^\times$, and that $U(\G)\cF_\G^{\times m}\subseteq A'_m(\G)\subseteq A_m(\G)$, the second inclusion as $\ord_z(f)=e_z\ord_x(f)$. For a prime $\ell$, the last inclusion is an equality if $\ell\geq5$ or $B\geq4$, and for $\ell=3$ (resp. $\ell=2$) the two groups differ only through the orders at the elliptic points of order $3$ (resp. $2$).

\begin{lemma}\label{lem:level1}
Let $\ell$ be a prime. Then $A'_\ell(1)=\Q^\times\Q(j)^{\times\ell}$, and
$$A_\ell(1)=A'_\ell(1)\ \text{ if }\ell\geq5,\qquad A_3(1)=j^\Z A'_3(1),\qquad A_2(1)=(j-1728)^\Z A'_2(1).$$
\end{lemma}
\begin{proof}
Let $f\in\Q(j)^\times$, and write $f=c\prod_PP(j)^{n_P}$ with $c\in\Q^\times$, where $P$ runs through the monic irreducible polynomials in $\Q[x]$. Let $t$ be a root of $P$. The order of $f$ at the point of $Y_0(1)$ with $j=t$ is $n_P$, and for $z\in\HH$ with $j(z)=t$ we have $\ord_z(f)=e_zn_P$, where $e_z$ is $3$ if $t=0$, $2$ if $t=1728$, and $1$ otherwise. So $f\in A'_\ell(1)$ if and only if $\ell$ divides all the $n_P$, and $f\in A_\ell(1)$ if and only if $\ell$ divides all the $n_P$ except possibly $n_x$ if $\ell=3$ and $n_{x-1728}$ if $\ell=2$.
\end{proof}

\begin{lemma}\label{lem:ratdiv}
Let $K$ be a number field, let $X$ be a smooth projective geometrically integral curve over $K$ with a $K$-rational point, and let $J_X$ be its Jacobian. Then $J_X(K)$ is the group of classes of $G_K$-stable divisors of degree $0$ on $X$, where $G_K=\Gal(\Qbar/K)$, and a $G_K$-stable principal divisor on $X$ is the divisor of an element of $K(X)^\times$, unique up to $K^\times$.
\end{lemma}
\begin{proof}
Let $R\in X(K)$ and let $t\in K(X)$ be a uniformizer at $R$. For $g\in\Qbar(X)^\times$ let $c(g)\in\Qbar^\times$ be the value of $gt^{-\ord_R(g)}$ at $R$. Then $c(gg')=c(g)c(g')$, and $c(\sigma(g))=\sigma(c(g))$ for $\sigma\in G_K$, as $R$ and $t$ are defined over $K$. As $X$ is geometrically integral, $\Qbar(X)=\Qbar\otimes_KK(X)$, where $G_K$ acts through the first factor, so the elements of $\Qbar(X)$ fixed by $G_K$ are those of $K(X)$.

We start with the second statement. Let $D=\divv(g)$ with $g\in\Qbar(X)^\times$ be $G_K$-stable, and normalize $g$ by $c(g)=1$. For $\sigma\in G_K$ the function $\sigma(g)$ has divisor $\sigma(D)=D$ and $c(\sigma(g))=1$, so $\sigma(g)=g$, and $g\in K(X)$. Two such functions differ by a constant in $K(X)\cap\Qbar=K$.

Now let $x\in J_X(K)$, and let $D$ be a divisor of degree $0$ on $X$ representing $x$, defined over a finite Galois extension $K_1$ of $K$. For $\sigma\in G_K$ the divisor $\sigma(D)-D$ is principal, and we let $g_\sigma\in\Qbar(X)$ be the function with divisor $\sigma(D)-D$ and $c(g_\sigma)=1$. As in the second paragraph, $g_\sigma$ is fixed by $\Gal(\Qbar/K_1)$, so it lies in $K_1(X)$ and depends only on the restriction of $\sigma$ to $K_1$. Comparing divisors and the values of $c$ gives $g_{\sigma\tau}=g_\sigma\,\sigma(g_\tau)$. So $\sigma\mapsto g_\sigma$ is a $1$-cocycle of $\Gal(K_1/K)=\Gal(K_1(X)/K(X))$ with values in $K_1(X)^\times$, and by Hilbert's theorem 90 there is $h\in K_1(X)^\times$ with $g_\sigma=\sigma(h)/h$ for all $\sigma$. Then $D-\divv(h)$ is $G_K$-stable and represents $x$.
\end{proof}

By \Cref{prop:model}, \Cref{lem:ratdiv} applies to the curves $X_\G$ with $\G=\GBM BM$ and $K=\Q$: they have the rational point $\infty$, and their function field is $\cF_\G$.

\begin{lemma}\label{lem:ratclass}
Let $\ell$ be a prime, $B\mid M$, $\G=\GBM BM$ and $L_0=\Qbar\cF_\G$, and let $y\in\cL^\times$ be such that $\sigma(y)/y\in L_0^{\times\ell}$ for every $\sigma\in G_\Q$. Then $y=g\,k^\ell$ with $g\in\cL_\Q$ and $k\in L_0^\times$. If $y\in L_0$, then $g\in\cF_\G^\times$. In particular, every class in $L_0^\times/L_0^{\times\ell}$ that is fixed by $G_\Q$ has a representative in $\cF_\G^\times$.
\end{lemma}
\begin{proof}
As constants are $\ell$-th powers in $\Qbar$, we may assume that $\lc(y)=1$. For $\sigma\in G_\Q$ the expansions of $\sigma(y)$ and $y$ have the same order, so the expansion of $\sigma(y)/y$ has constant term $1$, and $\sigma(y)/y$ has a unique $\ell$-th root $w_\sigma\in L_0$ whose expansion has constant term $1$. Let $K$ be a finite Galois extension of $\Q$ containing the coefficients of the expansion of $y$. If $\sigma,\sigma'\in G_\Q$ agree on $K$, then $\sigma(y)=\sigma'(y)$, so $w_\sigma=w_{\sigma'}$. By uniqueness, $w_{\sigma\tau}=w_\sigma\,\sigma(w_\tau)$ for $\sigma,\tau\in G_\Q$. Put
$$b=\frac1{[K:\Q]}\sum_\tau w_\tau\in L_0,$$
where $\tau$ runs over a set of representatives of $G_\Q/\Gal(\Qbar/K)$. The expansion of $b$ has constant term $1$, so $b\neq0$, and for $\sigma\in G_\Q$ we have $\sigma(b)=b/w_\sigma$, as $\sigma(w_\tau)=w_{\sigma\tau}/w_\sigma$ and the $\sigma\tau$ run over a set of representatives as well. So $g=yb^\ell$ satisfies $\sigma(g)=\sigma(y)b^\ell/w_\sigma^\ell=g$ for all $\sigma\in G_\Q$, hence it has rational coefficients, and $y=g\,(b^{-1})^\ell$. If $y\in L_0$, then $g\in L_0$, so $g\in\cF_\G$ by \Cref{prop:model} b).
\end{proof}

\subsection{Results we use}\label{ss:inputs}
The main input of the paper is the unbounded denominators theorem of Calegari, Dimitrov and Tang.

\begin{theorem}[{\cite[Theorem 1.0.1]{CDT}}]\label{thm:CDT}
Let $f$ be a holomorphic function on $\HH$ with an expansion at $\infty$ in $\Z[[q^{1/M}]]$ for some $M\geq1$, such that $f(\gamma z)=(cz+d)^wf(z)$ for an integer $w$ and all $\gamma=\mat abcd$ in a subgroup of finite index of $\SL_2(\Z)$, and such that $f$ is meromorphic at the cusps (it extends to a meromorphic function near every cusp). Then there is an integer $n\geq1$ such that $f(\gamma z)=(cz+d)^wf(z)$ for all $\gamma=\mat abcd\in\G(n)$.
\end{theorem}

In \cite{CDT} the expansions are written in the variable $e^{\pi iz}=q^{1/2}$. This makes no difference, as $\Z[[q^{1/M}]]\subseteq\Z[[q^{1/(2M)}]]$. If one prefers the statement for forms that are holomorphic at the cusps, one multiplies $f$ by a power of $\Delta=q\prod_{n\geq1}(1-q^n)^{24}$, which has integral coefficients, no zeros on $\HH$, and vanishes at every cusp. By \cite[Remark 6.3.1]{CDT}, the theorem remains true if $\Z[[q^{1/M}]]$ is replaced by $\cO_K[[q^{1/M}]]$, where $\cO_K$ is the ring of integers of a number field $K$.

\begin{theorem}[Manin-Drinfeld {\cite[Section 1]{Dri}}]\label{thm:MD}
Let $\G$ be a congruence subgroup of $\SL_2(\Z)$. The class of a divisor of degree $0$ on the compact Riemann surface $\G\backslash\HH^*$ supported on the cusps is a torsion point of its Jacobian.
\end{theorem}

We use \Cref{thm:MD} for the curves $X_\G$ with $\G=\GBM BM$, and $X_H(N)$, whose sets of complex points are $\G\backslash\HH^*$ and $\G_H(N)\backslash\HH^*$ (\Cref{prop:model} b) and \Cref{ss:curves}). Their cusps are the poles of $j$, so they are defined over $\Qbar$, and the class of a divisor of degree $0$ over $\Qbar$ supported on the cusps is a torsion point of the Jacobian. In particular, $C_H(N)\subseteq\cC_H(N)(\Q)\subseteq J_H(N)(\Q)_\tor$.

The following statements on the cusps of $X_0(N)$ and on eta quotients are due to Ligozat and Newman.

\begin{proposition}\label{prop:Lig}
Let $N\geq1$, and let $\eta(z)=q^{1/24}\prod_{n\geq1}(1-q^n)$ be the Dedekind eta function.
\begin{enumerate}
\item[a)] For every $d\mid N$, the cusps of $X_0(N)$ represented by fractions $a/c$ with $\gcd(a,c)=1$ and $\gcd(c,N)=d$ form one $G_\Q$-orbit, of size $\varphi(\gcd(d,N/d))$.
\item[b)] Let $r_\delta$ ($\delta\mid N$) be integers with $\sum_\delta r_\delta=0$, $\sum_\delta\delta r_\delta\equiv0\pmod{24}$ and $\sum_\delta(N/\delta)r_\delta\equiv0\pmod{24}$, such that $\prod_\delta\delta^{r_\delta}$ is the square of a rational number. Then $\prod_{\delta\mid N}\eta(\delta z)^{r_\delta}\in\cF_0(N)$.
\item[c)] For such $r_\delta$, the order of $\prod_{\delta\mid N}\eta(\delta z)^{r_\delta}$ at each cusp of a) is
$$\frac N{24}\sum_{\delta\mid N}\frac{\gcd(d,\delta)^2\,r_\delta}{\gcd(d,N/d)\,d\,\delta}.$$
\end{enumerate}
\end{proposition}
\begin{proof}
Part a) is classical, see \cite[Proposition 3.2.2]{Lig} for the number of cusps and \cite[(4.6)--(4.9)]{Stevens} for the action of $G_\Q$ on them. Parts b) and c) are \cite[Theorems 1.64 and 1.65]{Ono} (see also \cite{Lig,New}). As eta quotients have rational coefficients, the function in b) lies in $\cF_0(N)$ by the definition of $\cF_0(N)$ in \Cref{prop:model}.
\end{proof}

We will also use the following result of Beyl on the Schur multipliers of the groups $\SL_2(\Z/m\Z)$, in the form given by Dong, Lin and Ng.

\begin{theorem}[{\cite[Theorem 2.1]{DLN}, \cite[Theorem 3.9 and Corollary 3.10]{Beyl}}]\label{thm:beyl}
Let $m\geq1$. The group $H_2(\SL_2(\Z/m\Z),\Z)$ is cyclic of order $2$ if $4\mid m$, and trivial otherwise. The map $H_2(\SL_2(\Z/2m\Z),\Z)\to H_2(\SL_2(\Z/m\Z),\Z)$ induced by reduction is zero.
\end{theorem}

In \cite{DLN} the theorem is stated for the groups $H^2(\SL_2(\Z/m\Z),\C^\times)$. For a finite group $P$ and a divisible abelian group $A$ with the trivial action of $P$, the universal coefficient theorem gives an isomorphism $H^2(P,A)\simeq\Hom(H_2(P,\Z),A)$, natural in $P$. As $H_2(P,\Z)$ is finite, $H^2(P,\C^\times)$ is its dual, which gives the form above.

Finally, we recall the Weierstrass preparation theorem \cite[Theorem 7.3]{Washington97}.

\begin{lemma}\label{lem:weierstrass}
Let $\cO$ be the ring of integers of a finite extension of $\Q_p$ for a prime $p$, and $\pi$ a uniformizer of $\cO$. A polynomial $P\in\cO[q]$ is \textit{distinguished} if it is monic and its other coefficients lie in $\pi\cO$.
Every nonzero $f\in\cO[[q]]$ can be written uniquely as $f=\pi^aP(q)V(q)$ with $a\geq0$, $P$ a distinguished polynomial and $V$ a unit of $\cO[[q]]$.
\end{lemma}
\begin{proof}
This is \cite[Theorem 7.3]{Washington97}.
\end{proof}

\subsection{From functions to torsion}\label{ss:kummer}
For $B\mid M$ and $\G=\GBM BM$ we denote by $C_\G\subseteq J_\G(\Q)$ the group of classes of $G_\Q$-stable cuspidal divisors of degree $0$ on $X_\G$. So $C_{\G_0(N)}=C_0(N)$ and $C_{\G_1(N)}=C_1(N)$ (\Cref{ss:curves}). By \Cref{thm:MD}, $C_\G\subseteq J_\G(\Q)_\tor$.

\begin{lemma}\label{lem:kummer}
Let $m$ be a positive integer, $B\mid M$ and $\G=\GBM BM$. For $f\in A'_m(\G)$ write the divisor of $f$ on $Y_\G$ as $mD$, and view $D$ as a divisor on $X_\G$. Then the map sending $f$ to the class of $D-\deg(D)(\infty)$ modulo $C_\G$ induces an isomorphism
$$A'_m(\G)/U(\G)\cF_\G^{\times m}\simeq(J_\G(\Q)/C_\G)[m].$$
\end{lemma}
\begin{proof}
Let $\Pic(Y_\G)$ be the group of $G_\Q$-stable divisors on $Y_\G$ modulo the divisors on $Y_\G$ of the elements of $\cF_\G^\times$. By \Cref{lem:ratdiv}, $J_\G(\Q)$ is the group of classes of $G_\Q$-stable divisors of degree $0$ on $X_\G$, and the $G_\Q$-stable principal divisors are the divisors of the elements of $\cF_\G^\times$. So restricting divisors to $Y_\G$ gives a homomorphism $J_\G(\Q)\to\Pic(Y_\G)$. It is surjective, as a $G_\Q$-stable divisor $D$ on $Y_\G$ is the restriction of $D-\deg(D)(\infty)$. The class of a $G_\Q$-stable divisor $D_0$ of degree $0$ lies in its kernel if and only if $D_0-\divv(h)$ is supported on the cusps for some $h\in\cF_\G^\times$, and hence if and only if it lies in $C_\G$. So $J_\G(\Q)/C_\G\simeq\Pic(Y_\G)$.

For $f\in A'_m(\G)$ write the divisor of $f$ on $Y_\G$ as $mD$. Then $D$ is $G_\Q$-stable, and $f\mapsto[D]$ is a homomorphism $A'_m(\G)\to\Pic(Y_\G)[m]$. It is surjective, as $m[D]=0$ means that $mD$ is the divisor on $Y_\G$ of some $f\in\cF_\G^\times$, and then $f\in A'_m(\G)$. Its kernel is $U(\G)\cF_\G^{\times m}$, as $[D]=0$ means that $D$ is the divisor on $Y_\G$ of some $h\in\cF_\G^\times$, and then $f/h^m$ has no zeros and poles on $Y_\G$. As the isomorphism $J_\G(\Q)/C_\G\simeq\Pic(Y_\G)$ maps the class of $D-\deg(D)(\infty)$ to $[D]$, this gives the isomorphism of the statement.
\end{proof}

\begin{corollary}\label{cor:kummer}
Let $B\mid M$ and $\G=\GBM BM$.
\begin{enumerate}
\item[a)] Let $\ell$ be a prime. Then $A'_\ell(\G)=U(\G)\cF_\G^{\times\ell}$ if and only if $J_\G(\Q)_\tor[\ell^\infty]\subseteq C_\G$. In this case $A'_{\ell^k}(\G)=U(\G)\cF_\G^{\times\ell^k}$ for every $k\geq1$, and $C_\G$ is \textit{$\ell$-saturated} in $J_\G(\Q)$: every $P\in J_\G(\Q)$ with $\ell P\in C_\G$ lies in $C_\G$.
\item[b)] We have $A'_m(\G)=U(\G)\cF_\G^{\times m}$ for every $m\geq1$ if and only if $J_\G(\Q)_\tor=C_\G$.
\end{enumerate}
\end{corollary}
\begin{proof}
As $C_\G\subseteq J_\G(\Q)_\tor$, the torsion subgroup of $J_\G(\Q)/C_\G$ is $J_\G(\Q)_\tor/C_\G$. This group has no element of order $\ell$ if and only if its $\ell$-primary part is trivial, which means that $J_\G(\Q)_\tor[\ell^\infty]\subseteq C_\G$, and then it has no nonzero element of order dividing $\ell^k$. It is trivial if and only if $J_\G(\Q)_\tor=C_\G$. So both statements follow from \Cref{lem:kummer}.
\end{proof}

%% file: sections/03_patterns.tex
\section{Unit parts and patterns}\label{sec:patterns}

\subsection{The unit part}

\begin{lemma}\label{lem:unitpart}
Let $p$ be a prime, $\cO$ the ring of integers of a finite extension $K$ of $\Q_p$, and $x$ a variable. Every nonzero $f\in\Frac(\cO[[x]])$ can be written uniquely as
$$f=c\,x^b\,\frac{P_1}{P_2}\,V$$
with $c\in K^\times$, $b\in\Z$, $P_1,P_2\in\cO[x]$ coprime distinguished polynomials with $P_1(0)P_2(0)\neq0$, and $V\in1+x\cO[[x]]$.
\end{lemma}
\begin{proof}
Write $f=g/h$ with $g,h\in\cO[[x]]$ nonzero and apply \Cref{lem:weierstrass} to $g$ and $h$. A monic polynomial over $K$ dividing a distinguished polynomial is distinguished, as its roots lie in the open unit disc. So splitting off the powers of $x$ from the distinguished polynomials, cancelling common factors, and writing the unit of $\cO[[x]]$ as its constant term times an element of $1+x\cO[[x]]$ gives the existence. For the uniqueness, note that $V$ has no zeros in the open unit disc of the completion of an algebraic closure of $K$. So $P_1$ and $P_2$ are determined by the zeros and poles of $f$ in the punctured open unit disc, $b$ is the order of $f$ at $0$, and then $c$ and $V$ are determined by $cV=fx^{-b}P_2/P_1$.
\end{proof}

By uniqueness, the decomposition of \Cref{lem:unitpart} does not change if $K$ is replaced by a finite extension. We call $V$ the \textit{unit part} of $f$ and write $V=\up_p(f)$. The map $\up_p$ is a homomorphism from $\Frac(\cO[[x]])^\times$ to $1+x\cO[[x]]$. If $f\in\Frac(\Z_p[[x]])$, then $P_1,P_2\in\Z_p[x]$ and $\up_p(f)\in1+x\Z_p[[x]]$. We will use the variable $x=q$, except in \Cref{lem:subst,lem:BD,lem:Z}.

\begin{lemma}\label{lem:subst}
Let $p$ be a prime, $\cO$ the ring of integers of a finite extension $K$ of $\Q_p$, $m\geq1$ an integer and $x$ a variable. Put $q=x^m$, and view $\Q_p((q))$ as a subfield of $K((x))$. Then
$$\Frac(\cO[[x]])\cap\Q_p((q))=\Frac(\Z_p[[q]]),$$
and for every nonzero $f$ in this field the decomposition of $f$ in the variable $x$ of \Cref{lem:unitpart} is obtained from its decomposition over $\Z_p$ in the variable $q$ by substituting $q=x^m$. In particular, the unit part of $f$ in the variable $x$ is $\up_p(f)$.
\end{lemma}
\begin{proof}
Let $e_1,\dots,e_n$ be a basis of $\cO$ over $\Z_p$. The elements $e_ix^k$ with $1\leq i\leq n$ and $0\leq k<m$ form a basis of $\cO[[x]]$ over $\Z_p[[q]]$ and of $K((x))$ over $\Q_p((q))$. Let $f=A/B$ lie in $\Q_p((q))$, where $A,B\in\cO[[x]]$ and $B\neq0$, and write $A=\sum_{i,k}A_{ik}e_ix^k$ and $B=\sum_{i,k}B_{ik}e_ix^k$ with $A_{ik},B_{ik}\in\Z_p[[q]]$. Comparing coordinates in $A=fB$ gives $A_{ik}=fB_{ik}$ for all $i$ and $k$, and choosing $i$ and $k$ with $B_{ik}\neq0$ shows that $f\in\Frac(\Z_p[[q]])$. The other inclusion is clear.

Now let $f\neq0$ lie in $\Frac(\Z_p[[q]])$, with decomposition $f=c\,q^b(P_1/P_2)V$ over $\Z_p$ in the variable $q$. The polynomials $P_1(x^m)$ and $P_2(x^m)$ are distinguished and nonzero at $0$, and they are coprime, as a common root $\beta$ would give a common root $\beta^m$ of $P_1$ and $P_2$. As $V(x^m)\in1+x\cO[[x]]$, the uniqueness in \Cref{lem:unitpart} shows that $f=c\,x^{mb}\,(P_1(x^m)/P_2(x^m))\,V(x^m)$ is the decomposition of $f$ in the variable $x$.
\end{proof}

\begin{lemma}\label{lem:disc}
Let $B\mid M$ and $\G=\GBM BM$. Let $p$ be a prime, $\C_p$ the completion of an algebraic closure of $\Q_p$, and $D^*=\{\beta\in\C_p:0<|\beta|<1\}$.
\begin{enumerate}
\item[a)] $\cF_\G\subseteq\Frac(\Z_p[[q]])$, and the function field $\C_p(X_\G)=\Frac(\C_p\otimes_\Q\cF_\G)$ embeds into the field of meromorphic functions on $D^*$, compatibly with the expansions in $q$.
\item[b)] For every $\beta\in D^*$ there is a point $x_\beta\in Y_\G(\C_p)$ such that $\ord_{q=\beta}(f)=\ord_{x_\beta}(f)$ for all $f\in\C_p(X_\G)^\times$, and $j(x_\beta)=j(\beta)$. As $|j(\beta)|=|\beta|^{-1}>1$, the point $x_\beta$ does not lie above $j=0$ or $j=1728$. In particular it is not an elliptic point.
\item[c)] Let $\ell$ be a prime and $f\in A_\ell(\G)$. Then the polynomials $P_1,P_2$ in the decomposition of $f$ of \Cref{lem:unitpart} over $\Z_p$ are $\ell$-th powers of distinguished polynomials in $\Z_p[q]$.
\end{enumerate}
\end{lemma}
\begin{proof}
a) Let $R$ be the ring of the $f\in\cF_\G$ without poles on $\HH$. For $f\in R$ and $s$ large enough, $f\Delta^s$ is a cusp form of weight $12s$ for $\G$, hence for $\G_1(M)$, with rational Fourier coefficients. As $S_{12s}(\G_1(M))$ has a basis of forms with integral Fourier coefficients \cite[Theorem 3.52]{Shi}, the coefficients of $f\Delta^s$ have bounded denominators. As $\Delta\in q(1+q\Z[[q]])$, it follows that $f\in q^{-s}m^{-1}\Z[[q]]$ for some integer $m\geq1$. So the elements of $R$ are analytic functions on $D^*$ whose Laurent expansion at $0$ is the expansion in $q$. Every $f\in\cF_\G$ is a quotient of two elements of $R$: the poles of $f$ on $Y_\G$ form a $G_\Q$-stable set, so there is a polynomial $P\in\Q[x]$ such that $P(j)$ vanishes at the poles of $f$ to at least the same order, and then $f=(fP(j))/P(j)$. This proves the first claim. The map $\C_p\otimes_\Q R\to\C_p((q))$ is injective, since elements of $\Q((q))$ that are linearly independent over $\Q$ remain linearly independent over $\C_p$. Finally, $\C_p\otimes_\Q\cF_\G$ is a domain with fraction field $\C_p(X_\G)$, since $X_\G$ is geometrically integral.

b) For $f=a/b$ with $a,b\in\C_p\otimes_\Q R$ put $v_\beta(f)=\ord_{q=\beta}(a)-\ord_{q=\beta}(b)$. This is a discrete valuation of $\C_p(X_\G)$ that is trivial on $\C_p$. The function $j-j(\beta)$ has $v_\beta(j-j(\beta))=1$, because $q^2\,dj/dq\in-1+q\Z[[q]]$ has no zeros on $D^*$. So $v_\beta$ is not trivial, and $v_\beta=e\cdot\ord_x$ for a closed point $x$ of $X_\G$ over $\C_p$ and an integer $e\geq1$. Evaluating at $j-j(\beta)$ gives $e=1$, and $x$ is not a cusp since $j(x)=j(\beta)$ is finite. Finally, $j\in q^{-1}(1+q\Z[[q]])$ gives $|j(\beta)|=|\beta|^{-1}$.

c) The divisor of $f$ is defined over $\Q$, and the order of $f$ at a point of $Y_\G$ that is not elliptic is divisible by $\ell$. This holds over $\C$, hence over $\Qbar$ and over $\C_p$. Write $f=c\,q^b(P_1/P_2)V$ over $\Z_p$. As $q^b$ and $V$ have no zeros or poles on $D^*$, the multiplicity of a root $\beta$ of $P_1P_2$ is $|\ord_{q=\beta}(f)|=|\ord_{x_\beta}(f)|$, where $x_\beta$ is the point of b), which is not elliptic. So all the multiplicities are divisible by $\ell$. The polynomials $\prod_\beta(q-\beta)^{m_\beta/\ell}$, where $m_\beta$ is the multiplicity of $\beta$ as a root of $P_i$, are stable under $\Gal(\overline{\Q}_p/\Q_p)$, so they lie in $\Z_p[q]$, and they are distinguished.
\end{proof}

The same arguments apply to the fields $\cL_m$, in the following form.

\begin{lemma}\label{lem:BD}
Let $m\geq1$ and $f\in\cL_m^\times$, and put $x=q^{1/m}$. There is a number field $K$ such that $f=\Phi_1/\Phi_2$ with $\Phi_1,\Phi_2$ holomorphic modular forms of the same weight for $\G(m)$ whose expansions lie in $\cO_K[[x]]$. In particular, for every finite place $w$ of $K$, with completed ring of integers $\cO_w$, we have $f\in\Frac(\cO_w[[x]])$, and \Cref{lem:unitpart} in the variable $x$ gives a unit part $\up_w(f)\in1+x\cO_w[[x]]$.
\end{lemma}
\begin{proof}
The poles of $f$ on $\HH$ lie above finitely many $j$-values, which are algebraic numbers, as $f$ is a function on the modular curve of level $m$ defined over a number field. So there are $s\geq0$ and a polynomial $P\in\Z[x]$, vanishing at these $j$-values to a sufficiently high order, such that $\Phi_2=\Delta^sP(j)$ has coefficients in $\Z$ and $\Phi_1=f\Phi_2$ is a holomorphic modular form of weight $12s$ for $\G(m)$. The expansion of $f$, and hence that of $\Phi_1$, has coefficients in a number field $K$. The function $z\mapsto\Phi_1(mz)$ is a modular form for $\G_1(m^2)$, since $\mat ab cd\mapsto\mat a{mb}{c/m}d$ maps $\G_1(m^2)$ into $\G(m)$, and its expansion in $q$ has coefficients in $K$. Increasing $s$, it is a cusp form, so by \cite[Theorem 3.52]{Shi} its coefficients have bounded denominators, and after multiplying $\Phi_1$ and $\Phi_2$ by an integer we may assume that they lie in $\cO_K$.
\end{proof}

\subsection{Patterns}
Let $\ell$ be a prime. Every $V\in1+q\Z_\ell[[q]]$ is a product $\prod_{n\geq1}(1-q^n)^{e_n}$ with unique $e_n\in\Z_\ell$, where each factor is defined by the binomial series and the product converges $q$-adically (only finitely many factors affect a given coefficient): one determines $e_n$ recursively from the coefficient of $q^n$.

\begin{definition}\label{def:pattern}
Let $\ell$ be a prime and $f\in\Frac(\Z_\ell[[q]])^\times$, for instance $f\in\cF_\G^\times$ with $\G=\GBM BM$ (\Cref{lem:disc} a)). Write $\up_\ell(f)=\prod_{n\geq1}(1-q^n)^{e_n}$ with $e_n\in\Z_\ell$. The \textit{pattern} of $f$ is
$$\pat(f)=(e_n\bmod\ell)_{n\geq1}\in\Pat:=\prod_{n\geq1}\F_\ell .$$
\end{definition}

The map $\pat$ is a homomorphism, trivial on $\Q_\ell^\times$ and on $\ell$-th powers, and $\pat(f)=0$ if and only if $\up_\ell(f)$ is an $\ell$-th power in $1+q\Z_\ell[[q]]$. For $f\in A_\ell(\G)$ with $\G=\GBM BM$, \Cref{lem:disc} c), with $p=\ell$, therefore shows that $\pat(f)=0$ if and only if $f=c\,q^bh^\ell$ with $c\in\Q_\ell^\times$, $b\in\Z$ and $h\in\Frac(\Z_\ell[[q]])^\times$. This gives a factorization of the $\ell$-adic $q$-expansion. More generally, let $d\geq1$ be an integer. If $\pat(f)_n=0$ for all $n$ not divisible by $d$, then
\begin{equation}\label{eq:supp}
\up_\ell(f)=V_0(q^d)\,H(q)^\ell\qquad\text{with }V_0,H\in1+q\Z_\ell[[q]],
\end{equation}
namely $V_0(q)=\prod_n(1-q^n)^{e_{dn}}$ and $H=\prod_{d\nmid n}(1-q^n)^{e_n/\ell}$.

For example, let $\ell=5$. The function $u=(\eta(z)/\eta(11z))^{12}$ lies in $U(11)$ by \Cref{prop:Lig} b), and
$$u=q^{-5}\prod_{11\nmid n}(1-q^n)^{12},$$
so $\pat(u)_n=2$ if $11\nmid n$ and $\pat(u)_n=0$ if $11\mid n$. Multiplying a function by a power of $u$ adds a constant to its pattern at the indices prime to $11$, and does not change it at the multiples of $11$.

For an integer $d\geq1$ and a prime $r$ we define operators on $\Pat$ by
$$(B_de)_n=\begin{cases}e_{n/d}&\text{if }d\mid n,\\0&\text{otherwise,}\end{cases}\qquad\qquad(U_re)_n=r\,e_{nr}+[r\nmid n]\,e_n,$$
where $[r\nmid n]$ is $1$ if $r\nmid n$ and $0$ otherwise. The operator $B_d$ is injective, $B_{dd'}=B_dB_{d'}$, and one checks directly from the definitions that $U_rB_r=r$ and that for primes $r\neq s$ the operators $U_r,B_r$ commute with $U_s,B_s$.

\begin{lemma}\label{lem:formal}
Let $\ell$ and $r$ be primes, $\zeta=\zeta_r$, $f\in\Frac(\Z_\ell[[q]])^\times$ and $e=\pat(f)$. The series
$$f(q^r),\qquad\prod_{j\bmod r}f(\zeta^jq),\qquad\prod_{j\bmod r}f(\zeta^jq^{1/r})$$
lie in $\Frac(\Z_\ell[[q]])$, and their patterns are $B_re$, $B_rU_re$ and $U_re$, respectively.
\end{lemma}
\begin{proof}
The second series is obtained from the third by substituting $q^r$ for $q$, so it suffices to treat the first and the third, and the pattern of the second is then $B_rU_re$. Write $f=c\,q^b(P_1/P_2)V$ as in \Cref{lem:unitpart}. For a distinguished polynomial $P=\prod_\beta(x-\beta)$ with $P(0)\neq0$, the polynomials $P(q^r)$ and $\prod_jP(\zeta^jq^{1/r})=\pm\prod_\beta(q-\beta^r)$ are, up to sign, distinguished polynomials in $\Z_\ell[q]$ with nonzero constant term, and $q^b$ is sent to a root of unity times a power of $q$. So each of the two operations sends $f$ to a constant, times a power of $q$, times a quotient of distinguished polynomials, times the corresponding expression in $V$. After cancelling common factors this is the decomposition of \Cref{lem:unitpart}, provided that the last expression lies in $1+q\Z_\ell[[q]]$. For $V=\prod_n(1-q^n)^{a_n}$ with $a_n\in\Z_\ell$, so that $e_n=a_n\bmod\ell$, we use $\prod_{j\bmod r}(1-\zeta^{jn}x^n)=1-x^{rn}$ if $r\nmid n$ and $=(1-x^n)^r$ if $r\mid n$, and obtain
\begin{align*}
V(q^r)&=\textstyle\prod_n(1-q^{rn})^{a_n},\\
\textstyle\prod_jV(\zeta^jq^{1/r})&=\textstyle\prod_{r\nmid n}(1-q^n)^{a_n}\prod_{r\mid n}(1-q^{n/r})^{ra_n}.
\end{align*}
The exponent of $1-q^m$ is $a_{m/r}$ in the first line (zero if $r\nmid m$) and $[r\nmid m]a_m+ra_{rm}$ in the second. Reducing modulo $\ell$ gives the patterns $B_re$ and $U_re$.
\end{proof}

\begin{lemma}\label{lem:ops}
Let $\ell$ and $r$ be primes, $B\mid M$, and $f\in A_\ell(\GBM BM)$.
\begin{enumerate}
\item[a)] The function $f(rz)$ lies in $A_\ell(\GBM B{rM})$, and $\pat(f(rz))=B_r\pat(f)$. Hence for every integer $d\geq1$, $f(dz)\in A_\ell(\GBM B{dM})$ and $\pat(f(dz))=B_d\pat(f)$.
\item[b)] If $r\mid M$, then the function
$$f^{(r)}(z)=\prod_{j\bmod r}f(z+j/r)$$
lies in $A_\ell(\GBM B{M'})$ with $M'=\lcm(M,r^2,Br)$, and $\pat(f^{(r)})=B_rU_r\pat(f)$.
\end{enumerate}
\end{lemma}
\begin{proof}
In both cases the orders of the new function at the points of $\HH$ are sums of orders of $f$ at points of $\HH$, so they are divisible by $\ell$, and the new function is meromorphic at the cusps. The expansions are $f(q^r)$ and $\prod_jf(\zeta_r^jq)$, so the patterns are given by \Cref{lem:formal}. It remains to check invariance and rationality of the expansions.

a) For $\gamma=\mat abcd\in\GBM B{rM}$ we have $r\gamma(z)=\gamma'(rz)$ with $\gamma'=\mat a{rb}{c/r}d\in\GBM BM$, and the expansion $f(q^r)$ is rational. The second statement follows from the first by induction on the number of prime factors.

b) Let $\gamma=\mat abcd\in\GBM B{M'}$ and $\tau_j=\mat1{j/r}01$. As $r\mid c$, the entry $a$ is a unit modulo $r$. For $j\bmod r$ let $j'\equiv jda^{-1}\pmod r$. The matrix $\tau_j\gamma\tau_{j'}^{-1}$ has entries
$$a+jc/r,\qquad b+(jd-j'a)/r-jj'c/r^2,\qquad c,\qquad d-j'c/r.$$
It is integral, as $r\mid jd-j'a$ and $r^2\mid c$, its lower left entry is divisible by $M$, and its diagonal entries are congruent to $1$ modulo $B$, as $Br\mid c$. So it lies in $\GBM BM$, and $f(\tau_j\gamma z)=f(\tau_{j'}z)$. As $j\mapsto j'$ is a bijection of $\Z/r\Z$, the product $f^{(r)}$ is invariant under $\GBM B{M'}$. If $f=c_0q^{b_0}W(q)$ with $b_0\in\Z$, then the expansion of $f^{(r)}$ is $c_0^r\zeta_r^{b_0r(r-1)/2}q^{rb_0}\prod_jW(\zeta_r^jq)$. Here $\zeta_r^{b_0r(r-1)/2}=\pm1$, and $\Gal(\Q(\zeta_r)/\Q)$ permutes the factors $W(\zeta_r^jq)$. So the expansion is rational.
\end{proof}

\subsection{Depletion}

\begin{definition}\label{def:depletion}
Let $\ell$ be a prime, $B\mid M$, $f\in A_\ell(\GBM BM)$, and $r\neq\ell$ a prime dividing $M$. The \textit{depletion} of $f$ at $r$ is
$$D_rf=\pm\frac{f^r}{f^{(r)}},$$
with the sign for which $\lc(D_rf)=1$. On $\Pat$ we put $P_r=r-B_rU_r$.
\end{definition}

The leading coefficient of $f^r/f^{(r)}$ is $\pm1$ by the computation of the leading coefficient of $f^{(r)}$ in the proof of \Cref{lem:ops} b).

\begin{corollary}\label{cor:depletion}
Let $\ell$ be a prime, $B\mid M$, $f\in A_\ell(\GBM BM)$, $e=\pat(f)$, and $r\neq\ell$ a prime dividing $M$. Then $D_rf\in A_\ell(\GBM B{M'})$ with $M'=\lcm(M,r^2,Br)$, and
$$\pat(D_rf)_n=(P_re)_n=\begin{cases}r\,e_n&\text{if }r\nmid n,\\-e_{n/r}&\text{if }r\,\|\,n,\\0&\text{if }r^2\mid n.\end{cases}$$
In particular $U_r\pat(D_rf)=0$.
\end{corollary}
\begin{proof}
The first statement and $\pat(D_rf)=P_re$ follow from \Cref{lem:ops} b). For $r\nmid n$ we have $(B_rU_re)_n=0$. For $n=rn'$ with $r\nmid n'$ we have $(B_rU_re)_n=re_n+e_{n'}$, and for $r^2\mid n$ we have $(B_rU_re)_n=re_n$. Finally $U_rP_r=rU_r-(U_rB_r)U_r=0$.
\end{proof}

\begin{definition}\label{def:Idepleted}
Let $\ell$ be a prime and $I$ a finite set of primes different from $\ell$. A pattern $e\in\Pat$ is \textit{$I$-depleted} if $U_re=0$ for all $r\in I$, and a function is $I$-depleted if its pattern is.
\end{definition}

If $U_re=0$ for a prime $r\neq\ell$, then the relation $(U_re)_n=0$ at $n=k$ and at $n=kr^i$ with $i\geq1$ gives, for every $k$ prime to $r$,
\begin{equation}\label{eq:lambda}
e_{kr^i}=\lambda_r(i)\,e_k,\qquad\lambda_r(0)=1,\quad\lambda_r(1)=-1/r,\quad\lambda_r(i)=0\ \ (i\geq2).
\end{equation}

\begin{lemma}\label{lem:Idepleted}
Let $\ell$ be a prime, $I$ a finite set of primes different from $\ell$, $d_I=\prod_{r\in I}r$ and $P_I=\prod_{r\in I}P_r$.
\begin{enumerate}
\item[a)] An $I$-depleted pattern $e$ is determined by its entries $e_n$ with $n$ prime to $d_I$: if $n=k\prod_{r\in I}r^{i_r}$ with $k$ prime to $d_I$, then $e_n=e_k\prod_{r\in I}\lambda_r(i_r)$.
\item[b)] For every $e\in\Pat$, the pattern $P_Ie$ is $I$-depleted, and $(P_Ie)_n=d_I\,e_n$ for all $n$ prime to $d_I$.
\end{enumerate}
\end{lemma}
\begin{proof}
a) Apply \eqref{eq:lambda} successively for the primes of $I$. b) The operators $P_r$ and $U_s$ commute for $r\neq s$, and $U_rP_r=0$, so $U_rP_I=0$ for $r\in I$. The second claim follows by induction on the number of elements of $I$, as $(P_se')_n=s\,e'_n$ for every $e'\in\Pat$ and every $n$ prime to $s$ (\Cref{cor:depletion}).
\end{proof}

As $d_I$ is prime to $\ell$, \Cref{lem:Idepleted} shows that $d_I^{-1}P_Ie$ is the unique $I$-depleted pattern that agrees with $e$ at every index prime to $d_I$.

For $f\in A_\ell(\GBM BM)$ and a finite set $I$ of primes different from $\ell$ that divide $M$, we denote by $D_If$ the function obtained by applying the depletions $D_r$, $r\in I$, in increasing order of $r$. By \Cref{cor:depletion}, $D_If\in A_\ell(\GBM B{M_I})$ with $M_I=\lcm(M,r^2,Br:r\in I)$, and $\pat(D_If)=P_I\pat(f)$.

%% file: sections/04_roots.tex
\section{Roots with bounded denominators}\label{sec:roots}

We shall apply \Cref{thm:CDT} not only to elements of $A_\ell(\G)$ but also to their products with certain modular units that transform by a character.

\begin{definition}\label{def:tw}
Let $\mathcal V$ be the group of $v\in\cL^\times$ without zeros and poles on $\HH$ whose expansion at $\infty$ is of the form $c\,q^bW(q)$ with $c\in\Q^\times$, $b\in\Q$ and $W\in1+q\Z[[q]]$. For a prime $\ell$ and $\G=\GBM BM$ we denote by $A^\tw_\ell(\G)$ the set of functions $g=fv$ with $f\in A_\ell(\G)$ and $v\in\mathcal V$.
\end{definition}

A function $g=fv\in A^\tw_\ell(\G)$ lies in $\cL$, all its orders on $\HH$ are divisible by $\ell$, and its expansion at $\infty$ is $c\,q^bW_g(q)$ with $c\in\Q^\times$, $b\in\Q$ and $W_g\in1+q\Q[[q]]$. As $W_g$ is the product of an element of $\Frac(\Z_\ell[[q]])$ coming from $f$ and an element of $1+q\Z[[q]]$, we have $W_g\in\Frac(\Z_\ell[[q]])$, and we put $\up_\ell(g)=\up_\ell(W_g)$ and $\pat(g)=\pat(W_g)$. For $g\in A_\ell(\G)$ this agrees with \Cref{def:pattern}, and $\pat$ is a homomorphism on $A^\tw_\ell(\G)$. In our applications $v$ will be a product of Siegel functions (see \Cref{sec:units}).

\begin{lemma}\label{ro:lem:root}
\begin{enumerate}
\item[a)] Let $h\in\cL$ and $\tau=\mat\alpha\beta0\delta\in\GL_2(\Q)$ with $\alpha,\delta>0$. Then $h\circ\tau\in\cL$.
\item[b)] Let $\ell$ be a prime, $B\mid M$ and $g\in A^\tw_\ell(\GBM BM)$, and let $R(z)=g(z+a/d)/g(z)$ with integers $a$ and $d\geq2$. Then $R\in\cL$, there is an integer $m_0\geq1$ such that $R$ is invariant under $\G(m_0)$, and $R$ has a meromorphic $\ell$-th root $G$ on $\HH$. For every such $G$ there is a homomorphism $\psi\colon\G(m_0)\to\mu_\ell$ with $G\circ\gamma=\psi(\gamma)G$ for $\gamma\in\G(m_0)$. In particular $G$ is invariant under a subgroup of finite index of $\SL_2(\Z)$.
\end{enumerate}
\end{lemma}
\begin{proof}
a) Let $h\in\cL_m$. As $\tau$ has rational entries, there is $m'\geq1$ with $\tau\G(m')\tau^{-1}\subseteq\G(m)$, so $h\circ\tau$ is invariant under $\G(m')$. The expansion of $h\circ\tau$ at $\infty$ is obtained from that of $h$ by substituting $e^{2\pi i\beta/(\delta m)}q^{\alpha/(\delta m)}$ for $q^{1/m}$, so it has algebraic coefficients. Let $s$ be a cusp, and let $\sigma,\sigma'\in\SL_2(\Z)$ with $\sigma\infty=s$ and $\sigma'\infty=\tau s$. The matrix $\sigma'^{-1}\tau\sigma$ fixes $\infty$, so it is upper triangular, with rational entries and diagonal entries of the same sign, which we may take positive. As $h$ is meromorphic at the cusp $\tau s$, the function $h\circ\sigma'$ has a meromorphic expansion at $\infty$, and the same substitution shows that $(h\circ\tau)\circ\sigma=(h\circ\sigma')\circ(\sigma'^{-1}\tau\sigma)$ has one, that is, $h\circ\tau$ is meromorphic at $s$. So $h\circ\tau\in\cL$.

b) By a), the function $R$ lies in $\cL$. Choose $m_0\geq1$ such that $R$ is invariant under $\G(m_0)$. All the orders of $R$ on $\HH$ are divisible by $\ell$, as those of $g$ are, and $\HH$ is simply connected, so $R$ has a meromorphic $\ell$-th root $G$ on $\HH$. For $\gamma\in\G(m_0)$ the function $G\circ\gamma/G$ is meromorphic with $\ell$-th power $1$, so it is a constant $\psi(\gamma)\in\mu_\ell$, and $\psi$ is a homomorphism.
\end{proof}

\begin{lemma}\label{ro:lem:local}
Let $\ell$ be a prime, $B\mid M$, and $g\in A^\tw_\ell(\GBM BM)$ with expansion $c\,q^bW_g(q)$ as above. Let $d\geq2$ be an integer such that $\pat(g)_n=0$ for all $n$ not divisible by $d$, let $\zeta=\zeta_d$, and let $S\in1+q\Q(\zeta)[[q]]$ be the $\ell$-th root of $W_g(\zeta q)/W_g(q)$ with constant term $1$. Then $S\in\Frac(\cO_w[[q]])$ for every number field $K$ containing $\zeta$ and every finite place $w$ of $K$, where $\cO_w$ is the completion of the ring of integers of $K$ at $w$.
\end{lemma}
\begin{proof}
Let $K$ and $w$ be as in the statement, let $p$ be the prime below $w$, and let $K_w$ be the completion of $K$ at $w$. By \eqref{eq:supp}, $\up_\ell(g)=V_0(q^d)H(q)^\ell$ with $V_0,H\in1+q\Z_\ell[[q]]$. Write $g=fv$ with $f\in A_\ell(\GBM BM)$ and $v\in\mathcal V$. By \Cref{lem:disc} c), $f=c_1q^{b_1}(P_1/P_2)^\ell V_1$ with $c_1\in\Q_p^\times$, $b_1\in\Z$, coprime distinguished polynomials $P_1,P_2\in\Z_p[q]$ and $V_1\in1+q\Z_p[[q]]$. Write $v=c_vq^{b_v}W$ with $W\in1+q\Z[[q]]$. Then $W_g=\nu_p^\ell(P_1/P_2)^\ell V_p$ with $\nu_p=P_2(0)/P_1(0)$ and $V_p=V_1W\in1+q\Z_p[[q]]$. For $p=\ell$ this is the decomposition of $W_g$ of \Cref{lem:unitpart}, so $V_\ell=\up_\ell(g)$. We use repeatedly that $\ell$-th roots with constant term $1$ are unique in $K_w[[q]]$, and that an element of $1+q\cO_w[[q]]$ has an $\ell$-th root in $1+q\cO_w[[q]]$ if $p\neq\ell$, given by the binomial series.

We have
$$\frac{W_g(\zeta q)}{W_g(q)}=\Bigl(\frac{P_1(\zeta q)P_2(q)}{P_2(\zeta q)P_1(q)}\Bigr)^\ell\cdot\frac{V_p(\zeta q)}{V_p(q)}.$$
If $p=\ell$, then $V_\ell(\zeta q)/V_\ell(q)=(H(\zeta q)/H(q))^\ell$, as $V_0((\zeta q)^d)=V_0(q^d)$. If $p\neq\ell$, then $V_p(\zeta q)/V_p(q)\in1+q\cO_w[[q]]$ has an $\ell$-th root in $1+q\cO_w[[q]]$. In both cases let $H_w\in1+q\cO_w[[q]]$ be this $\ell$-th root. The rational function $P_1(\zeta q)P_2(q)/(P_2(\zeta q)P_1(q))$ is a power series with constant term $1$, so the uniqueness of $\ell$-th roots gives
$$S=\frac{P_1(\zeta q)P_2(q)}{P_2(\zeta q)P_1(q)}\,H_w\in\Frac(\cO_w[[q]]).$$
\end{proof}

\begin{lemma}\label{lem:roots}
Let $\ell$ be a prime, $B\mid M$, $g\in A^\tw_\ell(\GBM BM)$ and $d\geq2$ an integer such that $\pat(g)_n=0$ for all $n$ not divisible by $d$. Put $R(z)=g(z+1/d)/g(z)$. Then $R$ has a meromorphic $\ell$-th root $G$ on $\HH$, and every such $G$ lies in $\cL$: it is a modular function for a congruence subgroup whose expansion at $\infty$ has algebraic coefficients.
\end{lemma}
\begin{proof}
Let $c\,q^bW_g(q)$ be the expansion of $g$. By \Cref{ro:lem:root} b) (with $a=1$), $R\in\cL$, there is an integer $m_0\geq1$ such that $R$ is invariant under $\G(m_0)$, and $R$ has a meromorphic $\ell$-th root $G$ on $\HH$, with $G\circ\gamma=\psi(\gamma)G$ for $\gamma\in\G(m_0)$ and a homomorphism $\psi\colon\G(m_0)\to\mu_\ell$. The other $\ell$-th roots of $R$ are the $\varepsilon G$ with $\varepsilon\in\mu_\ell$, so it suffices to show that $G\in\cL$.

Let $S$ be as in \Cref{ro:lem:local}. The expansion of $R$ at $\infty$ is $\xi_0W_g(\zeta_dq)/W_g(q)$ with $\xi_0=e^{2\pi ib/d}$. As $W_g(\zeta_dq)/W_g(q)$ is holomorphic near $q=0$ with value $1$ at $0$, the series $S$ converges near $q=0$. So near $\infty$ the function $G/S(q)$ is continuous with constant $\ell$-th power, and $G=\xi S(q)$ with $\xi^\ell=\xi_0$.

As $R\in\cL$ is invariant under $\G(m_0)$, it lies in $\cL_m$ with $m=m_0$. Let $x=q^{1/m}$. By \Cref{lem:BD}, there are a number field $K$ and holomorphic modular forms $\Phi_1$ and $\Phi_2$ of the same weight $\kappa$ for $\G(m)$ with expansions in $\cO_K[[x]]$ such that $R=\Phi_1/\Phi_2$. Enlarging $K$, we may assume that it contains $\zeta_d$ and $\xi$, so that the expansion of $G$ lies in $K((x))$. Put $\Phi=\Phi_2G$. Then
$$\Phi^\ell=\Phi_1\Phi_2^{\ell-1},$$
so $\Phi$ is holomorphic on $\HH$ and at the cusps, and it transforms with weight $\kappa$ under the kernel of $\psi$ on $\G(m)$, a subgroup of finite index of $\SL_2(\Z)$.

Let $w$ be a finite place of $K$, with completed ring of integers $\cO_w$. By \Cref{ro:lem:local}, $S\in\Frac(\cO_w[[q]])$, so $\Phi\in\Frac(\cO_w[[x]])$. As $\Phi^\ell\in\cO_w[[x]]$ and the regular local ring $\cO_w[[x]]$ is integrally closed, $\Phi\in\cO_w[[x]]$. As this holds for every $w$, and the expansion of $\Phi$ lies in $K((x))$, it lies in $\cO_K[[x]]$. By \cite[Remark 6.3.1]{CDT}, the version of \Cref{thm:CDT} for expansions with algebraic integer coefficients, $\Phi$ is a modular form for a congruence subgroup. Hence $G=\Phi/\Phi_2$ is a modular function for a congruence subgroup, and its expansion has coefficients in $K$.
\end{proof}

The following lemma shows that $\ell$-th powers in $\cL$ have trivial patterns.

\begin{lemma}\label{lem:Z}
Let $\ell$ be a prime and $h\in\cL^\times$ with expansion $c\,q^bW(q)$, where $c\in\Q^\times$, $b\in\Q$ and $W\in1+q\Q[[q]]$. If $h=k^\ell$ with $k\in\cL$, then $W\in\Frac(\Z_\ell[[q]])$ and $\up_\ell(W)$ is an $\ell$-th power in $1+q\Z_\ell[[q]]$.
\end{lemma}
\begin{proof}
Let $k\in\cL_m$ and $x=q^{1/m}$, and write the expansion of $k$ as $a\,x^nU$ with $a\in\Qbar^\times$, $n\in\Z$ and $U\in1+x\Qbar[[x]]$. Comparing with $h=k^\ell$ gives $U^\ell=W$. The binomial series gives an $\ell$-th root of $W$ with constant term $1$ in $\Q[[q]]$, and in $\Qbar[[x]]$ a series with constant term $1$ has only one $\ell$-th root with constant term $1$, so $U\in\Q[[q]]$. By \Cref{lem:BD}, applied to $k$, there are a number field $K$ and a place $w$ of $K$ above $\ell$ such that $k\in\Frac(\cO_w[[x]])$. Then $a$ lies in the completion of $K$ at $w$, so $U=k/(a\,x^n)\in\Frac(\cO_w[[x]])\cap\Q_\ell((q))$, which is $\Frac(\Z_\ell[[q]])$ by \Cref{lem:subst}. Hence $W=U^\ell\in\Frac(\Z_\ell[[q]])$, and as the unit part is multiplicative, $\up_\ell(W)=\up_\ell(U)^\ell$ with $\up_\ell(U)\in1+q\Z_\ell[[q]]$.
\end{proof}

We say that a function $g$ on $\HH$ is an \textit{eigenfunction} of a group $\G'\subseteq\SL_2(\Z)$ if $g\circ\gamma/g$ is a constant for every $\gamma\in\G'$.

\begin{lemma}\label{ro:lem:dilate}
Let $\ell$ be a prime, $B\mid M$, $\G=\GBM BM$ and $d\geq2$ a divisor of $M$, and let $g\in A^\tw_\ell(\G)$ be an eigenfunction of $\G$ with $\pat(g)_n=0$ for all $n$ not divisible by $d$. Put $b(z)=g(z/d)$, and let $\Lambda$ be the group generated by $\delta_d\G\delta_d^{-1}$ and $T$. Then there is $m_1\geq1$ such that for every multiple $m$ of $m_1$ we have $b\in\cL_m$ and $\mathbf q(b)/b\in\cL_m^{\times\ell}$ for every $\mathbf q$ in the image $\Lambda_m$ of $\Lambda$ in $\SL_2(\Z/m\Z)/\{\pm1\}$. In particular $(b\circ\gamma)/b\in\cL^{\times\ell}$ for every $\gamma\in\Lambda$.
\end{lemma}
\begin{proof}
By \Cref{lem:roots}, $g(z+1/d)/g(z)=G(z)^\ell$ with $G\in\cL$. By \Cref{ro:lem:root} a), $b$ and $z\mapsto G(z/d)$ lie in $\cL$. Let $m_1$ be a multiple of $Md$ such that they lie in $\cL_{m_1}$, and let $m$ be a multiple of $m_1$. As $\G$ contains $\G(M)$, the group $\delta_d\G\delta_d^{-1}$ contains $\G(Md)$, so $\Lambda$ contains $\G(m)$. The set of $\mathbf q\in\Lambda_m$ with $\mathbf q(b)/b\in\cL_m^{\times\ell}$ is a subgroup, as $\mathbf q_1\mathbf q_2(b)/b=\mathbf q_1\bigl(\mathbf q_2(b)/b\bigr)\cdot\mathbf q_1(b)/b$. It contains the image of $\delta_d\G\delta_d^{-1}$, as $b\circ\delta_d\gamma\delta_d^{-1}=(g\circ\gamma)(z/d)$ is a constant multiple of $b$ for $\gamma\in\G$, and the class of $T$, as $T(b)/b=b(z-1)/b(z)=G((z-1)/d)^{-\ell}$. So it is $\Lambda_m$. For $\gamma\in\Lambda$ and $\mathbf q$ the class of $\gamma^{-1}$ we have $(b\circ\gamma)/b=\mathbf q(b)/b$.
\end{proof}

\subsection{Characters}\label{ro:ss:chars}
Let $\G'$ be a subgroup of finite index of $\SL_2(\Z)$. If $g$ is an eigenfunction of $\G'$, then $\theta_g(\gamma)=g\circ\gamma/g$ defines a homomorphism $\theta_g\colon\G'\to\C^\times$, as $g\circ(\gamma\gamma')=\theta_g(\gamma)\theta_g(\gamma')g$, and we call $\theta_g$ the \textit{character} of $g$. A homomorphism $\G'\to\C^\times$ is a \textit{congruence character} if it is trivial on $\G'\cap\G(m)$ for some $m\geq1$. It then has finite order, and for a prime $\ell$ we say that it is \textit{$\ell$-primary} if its order is a power of $\ell$. If $g\in\cL_m$ is an eigenfunction of $\G'$, then $\theta_g$ is trivial on $\G'\cap\G(m)$. If $-I\in\G'$, then $\theta_g(-I)=1$, as $-I$ acts trivially on $\HH$. An \textit{eigen-unit} of $\G'$ is an eigenfunction of $\G'$ that lies in $\cL$ and has no zeros and poles on $\HH$.

Let $m\geq1$ and let $G$ be a subgroup of $\SL_2(\Z/m\Z)$ that is stable under conjugation by the matrices $\alpha_d=\mat100d$, $d\in(\Z/m\Z)^\times$. A homomorphism $\chi\colon G\to\mu_\infty$ is \textit{Galois-compatible} if
\begin{equation}\label{eq:GC}
\chi(\alpha_d^{-1}x\alpha_d)=\chi(x)^d\qquad\text{for all }x\in G\text{ and }d\in\widehat\Z^\times.
\end{equation}
Here $\alpha_d^{-1}x\alpha_d$ is computed with the image of $d$ in $\Z/m\Z$, and for a root of unity $\zeta$ of order $n$ we put $\zeta^d=\zeta^{d'}$ for any integer $d'\equiv d\pmod n$. This is the action of an element $\sigma\in G_\Q$ with cyclotomic character $\eps(\sigma)=d$ on roots of unity. A congruence character $\theta$ of a subgroup $\G'\supseteq\G(m)$ of $\SL_2(\Z)$ that is trivial on $\G(m)$ induces a homomorphism of the image of $\G'$ in $\SL_2(\Z/m\Z)$, and we call $\theta$ Galois-compatible if this homomorphism is. Replacing $m$ by a multiple does not change this condition. A homomorphism of a subgroup of $\SL_2(\Z/m\Z)/\{\pm1\}$ is Galois-compatible if the induced homomorphism of its preimage in $\SL_2(\Z/m\Z)$ is. Powers, products and inverses of Galois-compatible characters are Galois-compatible. We use this notion for the groups $\GBM BM$, whose images in $\SL_2(\Z/m\Z)$ are stable under conjugation by the $\alpha_d$, as $\alpha_d^{-1}\mat abce\alpha_d=\mat a{bd}{c/d}e$.

\begin{lemma}\label{lem:GC}
Let $m\geq1$, let $Q$ be a subgroup of $\SL_2(\Z/m\Z)/\{\pm1\}$ stable under conjugation by the $\alpha_d$, and let $f\in\cL_m^\times$ be such that $\mathbf q(f)=\chi(\mathbf q)f$ for all $\mathbf q\in Q$, with a homomorphism $\chi\colon Q\to\mu_\infty$. If $\sigma(f)$ is a constant multiple of $f$ for every $\sigma\in G_\Q$ $($for instance if $f\in\cL_\Q)$, then $\chi$ is Galois-compatible. In particular, the character of an eigenfunction $f\in\cL_\Q^\times$ of $\GBM BM$ is Galois-compatible.
\end{lemma}

\begin{proof}
Let $d\in\widehat\Z^\times$, $\sigma\in G_\Q$ with $\eps(\sigma)=d$, and $\sigma(f)=c_\sigma f$. For $\mathbf q\in Q$ we have $\sigma(\mathbf q(f))=\sigma(\chi(\mathbf q))\,c_\sigma f=\chi(\mathbf q)^dc_\sigma f$, and by \eqref{eq:recip}
$$\sigma(\mathbf q(f))=(\sigma\mathbf q\sigma^{-1})(\sigma(f))=(\alpha_d^{-1}\mathbf q\alpha_d)(c_\sigma f)=c_\sigma\,\chi(\alpha_d^{-1}\mathbf q\alpha_d)f.$$
For the last statement note that if $\gamma\in\SL_2(\Z)$ lifts $\mathbf q$, then $\mathbf q(f)=f\circ\gamma^{-1}=\theta_f(\gamma)^{-1}f$, and that $\theta_f$ is Galois-compatible if and only if $\theta_f^{-1}$ is.
\end{proof}

For an integer $m\geq1$ and a prime $s$ we write $e_s=\ord_s(m)$, and we identify $\SL_2(\Z/m\Z)$ with $\prod_{s\mid m}\SL_2(\Z/s^{e_s}\Z)$ by the Chinese remainder theorem.

\begin{lemma}\label{mx:lem:local}
Let $B\mid M$, $\G=\GBM BM$ and let $m$ be a multiple of $M$.
\begin{enumerate}
\item[a)] The image of $\G$ in $\SL_2(\Z/m\Z)$ is $\prod_{s\mid m}G_s$, where $G_s$ is the group of matrices $\mat abcd\in\SL_2(\Z/s^{e_s}\Z)$ with $c\equiv0\pmod{s^{\ord_s(M)}}$ and $a\equiv d\equiv1\pmod{s^{\ord_s(B)}}$. In particular $G_s=\SL_2(\Z/s^{e_s}\Z)$ if $s\nmid M$.
\item[b)] If $s\mid B$, then $G_s$ is an $s$-group.
\item[c)] Let $\theta$ be a character of $\G$ that is trivial on $\G(m)$. Then $\theta(\gamma)=\prod_{s\mid m}\theta_s(\gamma_s)$, where $\gamma_s$ is the image of $\gamma$ in $G_s$ and $\theta_s$ is a character of $G_s$ whose order divides that of $\theta$. If $s\mid B$ and the order of $\theta$ is prime to $s$, then $\theta_s=1$.
\end{enumerate}
\end{lemma}
\begin{proof}
a) The group $\G$ contains $\G(m)$, and it is the preimage of its image in $\SL_2(\Z/m\Z)$. As the reduction map $\SL_2(\Z)\to\SL_2(\Z/m\Z)$ is surjective, the image of $\G$ is the group of matrices in $\SL_2(\Z/m\Z)$ satisfying the congruences that define $\G$, which is $\prod_sG_s$.

b) Reduction modulo $s$ maps $G_s$ into the group of upper triangular unipotent matrices of $\SL_2(\F_s)$, which has order $s$, and the kernel of $\SL_2(\Z/s^{e_s}\Z)\to\SL_2(\F_s)$ has order $s^{3(e_s-1)}$.

c) As $\theta$ is trivial on $\G(m)$, it factors through $\G/\G(m)\simeq\prod_sG_s$, and a character of a direct product is the product of its restrictions $\theta_s$ to the factors. A character of an $s$-group whose order is prime to $s$ is trivial.
\end{proof}

\begin{lemma}\label{ro:lem:abSL2}
\begin{enumerate}
\item[a)] The abelianization of $\SL_2(\Z)$ is cyclic of order dividing $12$, generated by the image of $T$. In particular, a homomorphism from $\SL_2(\Z)$ to an abelian group is determined by its value at $T$.
\item[b)] Let $s$ and $\ell$ be primes with $s\neq\ell$ or $\ell\geq5$, and let $e\geq1$. Then every homomorphism $\SL_2(\Z/s^e\Z)\to\mu_{\ell^\infty}$ is trivial.
\end{enumerate}
\end{lemma}
\begin{proof}
a) The group $\SL_2(\Z)$ is generated by $S$ and $T$ \cite[Chapter VII, Theorem 2]{SerreCourse}, and $S^4=I$ and $(ST)^3=S^2$. In the abelianization the second relation gives $S=T^{-3}$, and then the first one gives $T^{12}=1$.

b) Composed with the reduction map, such a homomorphism $\theta$ is a homomorphism $\SL_2(\Z)\to\mu_{\ell^\infty}$. The order of $\theta(T)$ divides $12$ by a), it divides $s^e$ as $T^{s^e}\in\G(s^e)$, and it is a power of $\ell$. So $\theta(T)=1$, and $\theta=1$ by a).
\end{proof}

%% file: sections/05_reduction.tex
\section{Reduction modulo \texorpdfstring{$2$}{2}}\label{sec:red2}

In this section we prove \Cref{thm:D}. The proof goes as follows. Suppose that $P\in J_1(N)(\Q)$ is a point of order $2$ that reduces to $0$ modulo $2$. Then the schematic closure of $\{0,P\}$ in the N\'eron model of $J_1(N)$ over $\Z_2$ is isomorphic to $\mu_2$, and from this we obtain an isogeny $\varphi\colon A\to J_1(N)$ of degree $2$ that extends to an \'etale morphism of N\'eron models over $\Z_v$ for every prime $v$, including $v=2$ (\Cref{rd:lem:isogeny}). Pulling $\varphi$ back along the Abel-Jacobi map based at the rational cusp $\infty$ gives a geometrically connected finite \'etale double cover $W$ of $X_1(N)$, with a rational point $w$ above $\infty$. Using a smooth model of $X_1(N)$ over $\Z$ near the cusp and the N\'eron mapping property, we show that every function on $W$ that is integral over $\Z[j]$ has a $q$-expansion at $w$ with coefficients in $\Z$ (\Cref{rd:lem:integral}). The theorem of Calegari, Dimitrov and Tang (\Cref{thm:CDT}) then shows that the subgroup of index $2$ of $\G_1(N)$ (up to $\pm1$) that corresponds to $W$ is a congruence subgroup. As $W$ is unramified over $X_1(N)$, this subgroup has the same cusp widths as $\G_1(N)$, so by Wohlfahrt's theorem \cite[Theorem 2]{Wohlfahrt} it contains $\G(N)$. As the cusp $\infty$ has width $1$, it also contains $T$. This is impossible, as $\G(N)$ and $T$ generate $\G_1(N)$.

Our argument is an adaptation of the argument of Chi, Liu and Nie in their work on the Manin constant \cite[Section 4]{CLN}. They use \cite[Theorem 1.0.1]{CDT} and Wohlfahrt's theorem to show that the lift of a modular parametrization of an elliptic curve through an isogeny is modular, provided that its $q$-expansion has bounded denominators, and they indicate how to extend their method to abelian varieties \cite[Remark 4.8]{CLN}. In our setting the integrality of $q$-expansions comes from the fact that $\varphi$ extends to an \'etale morphism over every $\Z_v$. This is the only place where we use that $P$ reduces to $0$ modulo $2$.

\subsection{Conventions}
For an abelian group or an abelian variety $A$ and an integer $n$, we write $A[n]$ for the kernel of multiplication by $n$. For an abelian variety $A$ over $\Q$ and a prime $v$, we denote by $\cA_v$ the N\'eron model of $A_{\Q_v}$ over $\Z_v$. By the N\'eron mapping property, every morphism from a smooth $\Z_v$-scheme $\cU$ to $\cA_v$ is determined by its generic fibre, and every morphism $\cU_{\Q_v}\to A_{\Q_v}$ extends to a morphism $\cU\to\cA_v$ \cite[Section 1.2]{BLR}. In particular, homomorphisms of abelian varieties extend to homomorphisms of their N\'eron models. If $A$ has good reduction at $v$, then $\cA_v$ is an abelian scheme \cite[Section 1.2]{BLR}, and we denote by $A(\F_v)$ the group of $\F_v$-points of its special fibre and by $A(\Q)\to A(\F_v)$ the reduction map.

Let $N\geq5$. The non-cuspidal points of $X_1(N)$ parametrize pairs consisting of an elliptic curve $E$ and a closed immersion $\mu_N\hookrightarrow E$, and $X_1(N)$ and $J_1(N)$ have good reduction at every prime $v\nmid N$ (\Cref{ss:curves}).

Let $\cX_\mu(N)$ be the coarse moduli scheme over $\Z$ of pairs consisting of a generalized elliptic curve $E$ with irreducible geometric fibres and a closed immersion $\mu_N\hookrightarrow E^{\mathrm{sm}}$ of group schemes into its smooth locus. We will use the following facts, which are stated in \cite[proof of Lemma 6.1.6]{CES} (where they are deduced from \cite{KM} and \cite{DR}, see \cite[Sections 9.3 and 12.3]{DI}).
\begin{enumerate}
\item[a)] The scheme $\cX_\mu(N)$ is smooth over $\Z$, and its generic fibre is an open subscheme of $X_1(N)$ containing $\infty$.
\item[b)] The cusp $\infty$, given by the standard $1$-gon together with the embedding of $\mu_N$ into its smooth locus $\mathbb G_m$, extends to a point $\infty\in\cX_\mu(N)(\Z)$, and the Tate curve gives an isomorphism between $\Spf\Z[[q]]$ and the formal completion of $\cX_\mu(N)$ along $\infty$. In particular, the expansion of the $j$-invariant in $q$ is the $j$-invariant of the Tate curve, $j=q^{-1}+744+196884q+\dots\in q^{-1}\Z[[q]]$.
\item[c)] The choice $\zeta_N=e^{2\pi i/N}$ identifies $X_1(N)(\C)$ with $\G_1(N)\backslash\HH^*$. Under this identification the point $\infty$ is the cusp $\infty$ and the parameter $q$ of b) is $e^{2\pi iz}$.
\end{enumerate}
We write $\Z((q))=\Z[[q]][q^{-1}]$, and similarly for other rings of coefficients. By b), the formal completion of $X_1(N)$ at $\infty$ is $\Spf\Q[[q]]$, and by c) the induced embedding $\Q(X_1(N))\hookrightarrow\Q((q))$ is the $q$-expansion at $\infty$ of \Cref{sec:notation}.

For a subgroup $\G$ of $\SL_2(\Z)$ of finite index containing $-I$ and a cusp $\gamma\infty$ with $\gamma\in\SL_2(\Z)$, the \textit{width} of $\gamma\infty$ for $\G$ is the smallest integer $m\geq1$ such that $\gamma T^m\gamma^{-1}\in\G$. It is the ramification index at $\gamma\infty$ of the map $\G\backslash\HH^*\to\SL_2(\Z)\backslash\HH^*$. The (Wohlfahrt) \textit{level} $L(\G)$ is the least common multiple of the cusp widths of $\G$ \cite[Section 4.1]{CDT}. The group $\G$ is a \textit{congruence subgroup} if it contains $\G(m)$ for some $m\geq1$. For a subgroup $\G$ of $\SL_2(\Z)$ we denote by $\pm\G$ the subgroup generated by $\G$ and $-I$.

\subsection{Abelian varieties with a point of order \texorpdfstring{$2$}{2} in the kernel of reduction}
We first prove some lemmas about abelian varieties with a point of order $2$ in the kernel of reduction modulo $2$.

\begin{lemma}\label{rd:lem:kernel}
Let $A$ be an abelian variety over $\Q$ with good reduction at $2$. If the kernel of the reduction map $A(\Q)_\tor\to A(\F_2)$ is nontrivial, then it contains a point of order $2$.
\end{lemma}

\begin{proof}
Let $m$ be an odd integer. The group scheme $\cA_2[m]$ is finite and \'etale over $\Z_2$, so by Hensel's lemma the reduction map $\cA_2[m](\Z_2)\to\cA_2[m](\F_2)$ is injective. Hence the kernel of reduction contains no nonzero points of odd order. Let $Q$ be a nonzero point in the kernel, and write its order as $2^am$ with $m$ odd. Then $2^aQ$ lies in the kernel and has order $m$, so $m=1$, and $a\geq1$ as $Q\neq0$. The point $2^{a-1}Q$ has order $2$ and lies in the kernel.
\end{proof}

\begin{lemma}\label{rd:lem:mu2}
Let $\cA$ be an abelian scheme over $\Z_2$, and let $P\in\cA(\Z_2)$ be a point whose generic fibre has order $2$ and whose reduction is $0\in\cA(\F_2)$. Then the schematic closure $H$ of $\{0,P_{\Q_2}\}$ in $\cA$ is a finite flat subgroup scheme of $\cA$ isomorphic to $\mu_2$.
\end{lemma}

\begin{proof}
The group scheme $\cA[2]=\Spec S$ is finite and flat over $\Z_2$, and its generic fibre contains $\{0,P_{\Q_2}\}$. Hence $H$ is a closed subscheme of $\cA[2]$, flat over $\Z_2$, and $H=\Spec R$, where $R$ is the image of $S$ in the ring of functions on $\{0,P_{\Q_2}\}$, which we identify with $\Q_2\times\Q_2$ by evaluation at $0$ and at $P$. Note that $H$ is a subgroup scheme, as the multiplication of $\cA[2]$ maps $H\times H$, which is flat over $\Z_2$ and hence the closure of its generic fibre, into $H$.

Since $0$ and $P$ are $\Z_2$-points of $\cA[2]$ with the same reduction, $R$ is contained in
$$R_0=\{(a,b)\in\Z_2\times\Z_2:\ a\equiv b\pmod2\}.$$
By Cartier duality \cite[Section 3.2 and (3.4)]{Stix}, the homomorphisms $H_T\to\mathbb G_{m,T}$, for a $\Z_2$-algebra $T$, correspond to the elements $g\in R\otimes_{\Z_2}T$ with $m^*(g)=g\otimes g$ and $g(0)=1$, where $m^*$ is the comultiplication of $R$, and they are the $T$-points of a finite flat group scheme $H^D$ over $\Z_2$. The character of $H_{\Q_2}=\{0,P_{\Q_2}\}$ with value $-1$ at $P$ is the element $u=(1,-1)$ of $R\otimes_{\Z_2}\Q_2=\Q_2\times\Q_2$, so it is a $\Q_2$-point of $H^D$. As $H^D$ is finite over $\Z_2$, this point extends to a $\Z_2$-point (the image of the coordinate ring of $H^D$ in $\Q_2$ is integral over $\Z_2$), and hence $u\in R$. As $(1,1)$ and $u$ span $R_0$ over $\Z_2$, it follows that $R=R_0=\Z_2[u]/(u^2-1)$. As $m^*(u)=u\otimes u$, we conclude that $H\simeq\mu_2$.
\end{proof}

\begin{lemma}\label{rd:lem:isogeny}
Let $J$ be a principally polarized abelian variety over $\Q$ with good reduction at $2$, and let $P\in J(\Q)$ be a point of order $2$ whose reduction in $J(\F_2)$ is $0$. Then there exist an abelian variety $A$ over $\Q$ and isogenies $\varphi\colon A\to J$ and $\psi\colon J\to A$ over $\Q$ such that $\deg\varphi=2$ and $\psi\circ\varphi=[2]$, and such that for every prime $v$ the extension $\varphi_v\colon\cA_v\to\cJ_v$ of $\varphi$ to the N\'eron models over $\Z_v$ is \'etale.
\end{lemma}

\begin{proof}
Let $\lambda\colon J\to J^\vee$ be the principal polarization and put $P'=\lambda(P)$. Let $c\colon J^\vee\to A':=J^\vee/\langle P'\rangle$ be the quotient isogeny, let $A=(A')^\vee$, and let $\varphi\colon A\to J$ be the dual isogeny $c^\vee$, composed with the canonical isomorphism $(J^\vee)^\vee\simeq J$. Then $\deg\varphi=\deg c=2$, so $\ker\varphi\subseteq A[2]$, and hence there is an isogeny $\psi\colon J\to A$ with $\psi\circ\varphi=[2]$.

Suppose first that $v=2$. The varieties $J$, $J^\vee$, $A$ and $A'$ are isogenous, so they all have good reduction at $2$ and their N\'eron models over $\Z_2$ are abelian schemes. The polarization $\lambda$ extends to an isomorphism $\cJ_2\to\cJ^\vee_2$, so $P'$ has order $2$ and reduction $0$. By \Cref{rd:lem:mu2}, the schematic closure $H$ of $\{0,P'\}$ in $\cJ^\vee_2$ is isomorphic to $\mu_2$. By \cite[Proposition 2.5.1]{Carls}, the quotient $\cJ^\vee_2/H$ is an abelian scheme over $\Z_2$, and the quotient map $c_2\colon\cJ^\vee_2\to\cJ^\vee_2/H$ is an isogeny. The generic fibre of $\cJ^\vee_2/H$ is $J^\vee/\langle P'\rangle=A'$, so $\cJ^\vee_2/H$ is the N\'eron model $\cA'_2$ of $A'$, and $c_2$ extends $c$. The dual abelian scheme of $\cA'_2$ is an abelian scheme with generic fibre $A$, hence equal to $\cA_2$, and the dual isogeny $c_2^\vee$ is the extension $\varphi_2$ of $\varphi$. By the duality theorem for abelian schemes \cite[10.11]{ChaiOort}, $\ker\varphi_2$ is the Cartier dual of $\ker c_2=H\simeq\mu_2$, which is the constant group scheme $\torz2$ over $\Z_2$. So $\ker\varphi_2$ is finite \'etale over $\Z_2$, and hence the isogeny $\varphi_2$ of abelian schemes is finite \'etale.

Suppose now that $v$ is odd. By the N\'eron mapping property, $\varphi$ and $\psi$ extend to homomorphisms $\varphi_v$ and $\psi_v$ of N\'eron models with $\psi_v\circ\varphi_v=[2]$. Since $2$ is invertible in $\Z_v$, multiplication by $2$ is \'etale on $\cA_v$ \cite[Section 7.3, Lemma 2]{BLR}, so $\varphi_v$ is unramified \cite[Tag 02GG]{stacks}, that is, $\Omega_{\cA_v/\cJ_v}=0$. Hence the homomorphism $\varphi_v^*\Omega_{\cJ_v/\Z_v}\to\Omega_{\cA_v/\Z_v}$, whose cokernel is $\Omega_{\cA_v/\cJ_v}$, is a surjection of locally free sheaves of rank $\dim J$, and so an isomorphism. As $\cA_v$ and $\cJ_v$ are smooth over $\Z_v$, it follows that $\varphi_v$ is \'etale \cite[Section 2.2, Corollary 10]{BLR}.
\end{proof}

\begin{lemma}\label{rd:lem:connected}
Let $X$ be a smooth projective geometrically connected curve over $\Q$, let $x_0\in X(\Q)$, let $J$ be the Jacobian of $X$ and $\iota_{x_0}\colon X\to J$, $x\mapsto[x-x_0]$ the Abel-Jacobi map, and let $\varphi\colon A\to J$ be an isogeny of degree $2$ of abelian varieties over $\Q$. Then
$$W:=X\times_{\iota_{x_0},J,\varphi}A$$
is a geometrically connected finite \'etale cover of $X$ of degree $2$, and $w:=(x_0,0)\in W(\Q)$.
\end{lemma}

\begin{proof}
As an isogeny in characteristic $0$, $\varphi$ is finite and \'etale of degree $2$, and hence so is its base change $W\to X$. Since $\iota_{x_0}(x_0)=0=\varphi(0)$, we have $w\in W(\Q)$. Suppose that $W$ is not geometrically connected. Then $W_\C$ is the disjoint union of two copies of $X_\C$, and the component containing $w$ maps isomorphically to $X_\C$. Its inverse is a section of $W_\C\to X_\C$ through $w$, and composing it with the projection $W\to A$ gives a morphism $g\colon X_\C\to A_\C$ with $g(x_0)=0$ and $\varphi\circ g=\iota_{x_0}$. By the universal property of the Jacobian \cite[11.4.1]{BirkenhakeLange}, there is a homomorphism $h\colon J_\C\to A_\C$ such that $g=h\circ\iota_{x_0}$. Then $(\varphi\circ h)\circ\iota_{x_0}=\iota_{x_0}$, and by the uniqueness part of the same universal property, $\varphi\circ h$ is the identity of $J_\C$. As $\dim A=\dim J$, the homomorphism $h$ is an isogeny, and $1=\deg(\varphi\circ h)=2\deg h$, which is a contradiction.
\end{proof}

\subsection{The double cover}
Let $N\geq5$, let $W$ be a smooth geometrically connected curve over $\Q$ with a finite \'etale morphism $W\to X_1(N)$, and let $w\in W(\Q)$ be a point above $\infty$. As $W\to X_1(N)$ is \'etale at $w$ and both $w$ and $\infty$ are rational points, it induces an isomorphism of the completed local rings at $\infty$ and at $w$ \cite[Tags 039H and 039M]{stacks}. The completed local ring at $\infty$ is $\Q[[q]]$, so we obtain an embedding
$$s_w\colon\Q(W)\hookrightarrow\Q((q))$$
extending the $q$-expansion at $\infty$, which we call the \textit{$q$-expansion at $w$}.

\begin{lemma}\label{rd:lem:integral}
Let $N\geq5$, let $\iota_\infty\colon X_1(N)\to J_1(N)$ be the Abel-Jacobi map based at $\infty$, and let $\varphi\colon A\to J_1(N)$ be an isogeny of degree $2$ over $\Q$ such that for every prime $v$ the extension $\varphi_v\colon\cA_v\to\cJ_v$ of $\varphi$ to the N\'eron models over $\Z_v$ is \'etale. Let $W=X_1(N)\times_{\iota_\infty,J_1(N),\varphi}A$, a geometrically connected finite \'etale cover of $X_1(N)$ (\Cref{rd:lem:connected}), and $w=(\infty,0)\in W(\Q)$. If $y\in\Q(W)$ is integral over $\Z[j]$, then $s_w(y)\in\Z((q))$.
\end{lemma}

\begin{proof}
Fix a prime $v$ and let $\cU=\cX_\mu(N)\otimes\Z_v$. By a), $\cU$ is smooth over $\Z_v$ and its generic fibre is an open subscheme of $X_1(N)_{\Q_v}$ containing $\infty$. By the N\'eron mapping property, the restriction of $\iota_\infty$ to $\cU_{\Q_v}$ extends to a morphism $\iota_v\colon\cU\to\cJ_v$. As $\iota_\infty(\infty)=0$, the composition of $\iota_v$ with the section $\infty\in\cU(\Z_v)$ is the zero section. Let
$$\cV=\cU\times_{\iota_v,\cJ_v,\varphi_v}\cA_v.$$
Then $\cV\to\cU$ is \'etale, as a base change of $\varphi_v$, and $(\infty,0)$ is a section of $\cV$ over $\Z_v$ whose generic fibre is $w$. The generic fibre $\cV_{\Q_v}=\cU_{\Q_v}\times_{J_1(N)}A$ is an open subscheme of $W_{\Q_v}$, which is irreducible by \Cref{rd:lem:connected}.

Let $u_0\in\cU$ and $w_0\in\cV$ be the closed points of the sections $\infty$ and $(\infty,0)$, and let $\OO=\OO_{\cU,u_0}$ and $R=\OO_{\cV,w_0}$. The homomorphism $\OO\to R$ is \'etale and both residue fields are $\F_v$, so it induces an isomorphism $\widehat\OO\to\widehat R$ of completions \cite[Tags 039H and 039M]{stacks}. By b), $\widehat\OO=\Z_v[[q]]$, and the section $\infty$ corresponds to the ideal $(q)$. The ring $R$ is a regular local ring, flat over $\Z_v$, so it is a domain whose generic point lies in $\cV_{\Q_v}$, and its field of fractions is the function field $\Q_v(W)$ of $W_{\Q_v}$. We obtain field embeddings
$$\Q(W)\subseteq\Q_v(W)=\Frac(R)\hookrightarrow\Frac(\widehat R)=\Frac(\Z_v[[q]])\subseteq\Q_v((q)),$$
and we denote their composition by $s_v$.

We claim that $s_v(g)=s_w(g)$ for all $g\in\Q(W)$. Let $\mathfrak p\subset R$ be the prime ideal of the section $(\infty,0)$. Then $\mathfrak p\widehat R=q\Z_v[[q]]$, so $s_v$ maps the local ring $\OO_{W,w}\subseteq R_{\mathfrak p}$ into the completion $\Q_v[[q]]$ of $\Z_v[[q]]_{(q)}$, by a local homomorphism. By b), the restriction of $s_v$ to $\OO_{X_1(N),\infty}$ is the $q$-expansion. The same holds for $s_w$. Since $\OO_{X_1(N),\infty}\to\OO_{W,w}$ induces an isomorphism of completions, there is at most one local homomorphism $\OO_{W,w}\to\Q_v[[q]]$ extending the $q$-expansion on $\OO_{X_1(N),\infty}$. Hence $s_v$ and $s_w$ agree on $\OO_{W,w}$, and so on its field of fractions $\Q(W)$, proving the claim.

Now let $y\in\Q(W)$ be integral over $\Z[j]$. By b), $s_v(j)\in q^{-1}\Z[[q]]$, so $s_v(y)\in\Frac(\Z_v[[q]])$ is integral over $\Z_v((q))=\Z_v[[q]][q^{-1}]$. The ring $\Z_v[[q]]$ is regular, hence normal, and so is its localization $\Z_v((q))$, whose field of fractions is $\Frac(\Z_v[[q]])$. It follows that $s_v(y)\in\Z_v((q))$, and by the claim, the coefficients of $s_w(y)\in\Q((q))$ lie in $\Z_v$. As this holds for every prime $v$, we conclude that $s_w(y)\in\Z((q))$.
\end{proof}

\begin{lemma}\label{rd:lem:wohlfahrt}
Let $N\geq1$ and let $\G'$ be a congruence subgroup of $\pm\G_1(N)$ containing $-I$ such that every cusp has the same width for $\G'$ as for $\pm\G_1(N)$. Then $\G'=\pm\G_1(N)$.
\end{lemma}

\begin{proof}
The group $\G(N)\subseteq\pm\G_1(N)$ is normal in $\SL_2(\Z)$, so $\gamma T^N\gamma^{-1}\in\pm\G_1(N)$ for every $\gamma\in\SL_2(\Z)$, and hence every cusp width of $\pm\G_1(N)$ divides $N$. By assumption the same holds for $\G'$, so $L(\G')$ divides $N$. By Wohlfahrt's theorem \cite[Theorem 2]{Wohlfahrt}, in the form given at the end of the proof of \cite[Lemma 4.4.1]{CDT}, every congruence subgroup $\G''$ containing $-I$ contains $\pm\G(L(\G''))$. Hence $\G(N)\subseteq\G(L(\G'))\subseteq\G'$. The cusp $\infty$ has width $1$ for $\pm\G_1(N)$, hence for $\G'$, so $T\in\G'$. Every element of $\pm\G_1(N)$ is congruent to $\pm T^a$ modulo $N$ for some $a\in\Z$, so $\pm\G_1(N)$ is generated by $-I$, $T$ and $\G(N)$. Hence $\G'=\pm\G_1(N)$.
\end{proof}

\begin{lemma}\label{rd:lem:cdt}
Let $N\geq5$, let $W\to X_1(N)$ be a geometrically connected finite \'etale cover of degree $2$, and let $w\in W(\Q)$ be a point above $\infty$. Then there is no $y\in\Q(W)\setminus\Q(X_1(N))$ that is integral over $\Z[j]$ and satisfies $s_w(y)\in\Z((q))$.
\end{lemma}

\begin{proof}
Suppose the opposite, and let $y$ be such a function. Write $X=X_1(N)$ and identify $X(\C)$ with $\G_1(N)\backslash\HH^*$ as in c). Since $N\geq5$, the group $\pm\G_1(N)/\{\pm I\}\simeq\G_1(N)$ acts freely on $\HH$. The cover $W(\C)\to X(\C)$ is a connected unramified cover of degree $2$, so its restriction to $\G_1(N)\backslash\HH$ corresponds to a subgroup $\G_W$ of index $2$ of $\pm\G_1(N)$ containing $-I$, and $W(\C)=\G_W\backslash\HH^*$. The two points of $W(\C)$ above $\infty$ are interchanged by the nontrivial automorphism of $W$ over $X$, so we may choose this identification such that $w$ is the cusp $\infty$ of $\G_W\backslash\HH^*$. As $W\to X$ is unramified, the ramification index of $W(\C)\to\SL_2(\Z)\backslash\HH^*$ at every cusp is equal to that of $X(\C)\to\SL_2(\Z)\backslash\HH^*$ at its image. Hence every cusp has the same width for $\G_W$ as for $\pm\G_1(N)$. In particular, the cusp $\infty$ has width $1$ for $\G_W$, so $q=e^{2\pi iz}$ is a local parameter at $\infty$ on $\G_W\backslash\HH^*$, and it is the pullback of the parameter $q$ at $\infty\in X(\C)$. It follows that the Fourier expansion at $\infty$ of $y$, viewed as a $\G_W$-invariant meromorphic function on $\HH$, is $s_w(y)\in\Z((q))$.

Since $y$ satisfies a monic equation whose coefficients are polynomials in $j$, and $j$ is holomorphic on $\HH$, the function $y$ is holomorphic on $\HH$. Let $\Delta=q\prod_{n\geq1}(1-q^n)^{24}\in q\Z[[q]]$ be the discriminant modular form, of weight $12$ for $\SL_2(\Z)$, which has no zeros on $\HH$. As $y$ is meromorphic on $W(\C)$, which has finitely many cusps, and $\Delta$ vanishes at each of them, we can choose $k\geq0$ such that $F=y\Delta^k$ is holomorphic at every cusp of $W(\C)$. Then $F$ is holomorphic on $\HH$ and at the cusps, and satisfies $F(\gamma z)=(cz+d)^{12k}F(z)$ for all $\gamma=\mat abcd\in\G_W$. Its Fourier expansion at $\infty$ is $s_w(y)\Delta^k$, which lies in $\Z((q))$ as $s_w(y)\in\Z((q))$ and $\Delta\in q\Z[[q]]$, and hence in $\Z[[q]]$, as $F$ is holomorphic at $\infty$. By \Cref{thm:CDT}, there is $m\geq1$ such that $F(\gamma z)=(cz+d)^{12k}F(z)$ for all $\gamma\in\G(m)$. As $\Delta^k$ is a modular form of weight $12k$ for $\SL_2(\Z)$ without zeros on $\HH$, the function $y=F/\Delta^k$ is invariant under $\G(m)$.

On the other hand, let $\tau$ be the nontrivial automorphism of $W$ over $X$, which is defined over $\Q$ as $W\to X$ is finite \'etale of degree $2$. As $y\notin\Q(X)=\Q(W)^{\tau}$, we have $\tau(y)\neq y$ in $\Q(W)\subseteq\C(W)$. As $W$ is geometrically connected, $W_\C\to X_\C$ is a Galois cover whose Galois group is generated by $\tau$, so $\C(X)=\C(W)^{\tau}$, and hence $y\notin\C(X)$. Thus $y$ is not invariant under $\pm\G_1(N)$, and its stabilizer in $\pm\G_1(N)$ is $\G_W$. It follows that $\G(m)\cap\pm\G_1(N)\subseteq\G_W$, so $\G_W$ contains $\G(mN)$ and is a congruence subgroup. By \Cref{rd:lem:wohlfahrt}, $\G_W=\pm\G_1(N)$, which contradicts $[\pm\G_1(N):\G_W]=2$.
\end{proof}

\begin{proof}[Proof of \Cref{thm:D}]
Suppose the opposite. As $N$ is odd, $J_1(N)$ has good reduction at $2$, and by \Cref{rd:lem:kernel} the kernel of the reduction map $J_1(N)(\Q)_\tor\to J_1(N)(\F_2)$ contains a point $P$ of order $2$. The Jacobian $J_1(N)$ is principally polarized, so by \Cref{rd:lem:isogeny} there is an isogeny $\varphi\colon A\to J_1(N)$ of degree $2$ over $\Q$ such that $\varphi_v$ is \'etale for every prime $v$. Let $\iota_\infty\colon X_1(N)\to J_1(N)$ be the Abel-Jacobi map based at $\infty$. By \Cref{rd:lem:connected}, $W=X_1(N)\times_{\iota_\infty,J_1(N),\varphi}A$ is a geometrically connected finite \'etale cover of $X_1(N)$ of degree $2$, and $w=(\infty,0)\in W(\Q)$.

Let $y\in\Q(W)\setminus\Q(X_1(N))$. As $\Q(X_1(N))$ is a finite extension of $\Q(j)$, the function $y$ is algebraic over $\Q(j)$. Let $y^n+a_1y^{n-1}+\dots+a_n=0$ with $a_i\in\Q(j)$, and let $b\in\Z[j]$ be nonzero with $ba_i\in\Z[j]$ for all $i$. Then $g=by$ satisfies $g^n+ba_1g^{n-1}+\dots+b^na_n=0$, so it is integral over $\Z[j]$, and $g\notin\Q(X_1(N))$. By \Cref{rd:lem:integral}, $s_w(g)\in\Z((q))$, which contradicts \Cref{rd:lem:cdt}.
\end{proof}

\begin{remark}\label{rd:rem:J0}
The analogue of \Cref{thm:D} for $J_0(N)$ is false. For example, $J_0(17)(\Q)\simeq\torz4$ and the reduction modulo $2$ of a generator has order $2$ \cite[third remark after Proposition 3.4]{DKSS}, and $J_0(15)$ is the elliptic curve 15a1 of \cite{Cremona97}, for which $J_0(15)(\Q)\simeq\tg24$ has order $8$, while $\#J_0(15)(\F_2)=4$. The step of the proof above that has no analogue for $X_0(N)$ is \Cref{rd:lem:wohlfahrt}, where we use that $\pm\G_1(N)$ is generated by $-I$, $T$ and $\G(N)$. Its analogue for $\pm\G_0(17)$ is false: the group of matrices in $\pm\G_0(17)$ whose lower right entry is a square modulo $17$ is a congruence subgroup of index $2$ with the same cusp widths.
\end{remark}

%% file: sections/06_hecke.tex
\section{The Hecke relation}\label{sec:hecke}

The main result of this section is \Cref{lem:H}, which shows how the Hecke operators at the primes not dividing the level act on the patterns of the functions in $A'_\ell(\G)$.

\subsection{Diamond operators and cusps}\label{hk:ss:diamond}
Let $B\mid M$ and $\G=\GBM BM$. The group $\G$ is the kernel of the homomorphism $\G_0(M)\to(\Z/B\Z)^\times$, $\mat abcd\mapsto d\bmod B$. For $u\in(\Z/M\Z)^\times$ choose $\sigma_u\in\SL_2(\Z)$ with
$$\sigma_u\equiv\mat{u^{-1}}{*}{0}{u}\pmod M.$$
Then $\sigma_u\in\G_0(M)$ normalizes $\G$, and its class in $\G_0(M)/\G$ depends only on $u\bmod B$. For $f\in\cF_\G$ we put $\diamondop uf=f\circ\sigma_u$, and we denote by $\diamondop u_*\colon X_\G\to X_\G$ the automorphism induced by $z\mapsto\sigma_uz$. By \Cref{prop:model} a), $\cF_\G$ is the subfield of $\mathfrak F_M$ fixed by the group of upper triangular matrices in $\GL_2(\Z/M\Z)$ whose upper left entry is $\equiv1\pmod B$ (it is generated by the image of $\G$ and the matrices $\alpha_d$). Conjugation by $\sigma_u$ preserves this group, so $\diamondop u$ maps $\cF_\G$ to itself. Hence $\diamondop u_*$ is defined over $\Q$, $\diamondop uf=f\circ\diamondop u_*$ and
$$\divv(\diamondop uf)=\diamondop u_*^{-1}(\divv f).$$
As $-I$ acts trivially on $\HH$, $\diamondop u$ depends only on $\pm u\bmod B$, and $\diamondop{uu'}=\diamondop u\diamondop{u'}$. The order of $\diamondop uf$ at $z\in\HH$ is the order of $f$ at $\sigma_uz$, and $\diamondop u_*$ maps cusps to cusps. So $\diamondop u$ preserves the groups $A_\ell(\G)$, $A'_\ell(\G)$ and $U(\G)$ of \Cref{def:A}, for every prime $\ell$. If $B=1$, then $\sigma_u\in\G$ and $\diamondop u$ is the identity.

For a primitive vector $(x,y)\in\Z^2$ we denote by $[x,y]$ the cusp $x/y$ of $X_\G$. In the next lemma, $\eps$ is the cyclotomic character, as in \Cref{sec:notation}.

\begin{lemma}\label{lem:cusps}
Let $B\mid M$ and $\G=\GBM BM$.
\begin{enumerate}
\item[a)] For primitive vectors $(x,y),(x',y')\in\Z^2$ we have $[x,y]=[x',y']$ if and only if
$$(x',y')\equiv\pm(ax+by,a^{-1}y)\pmod M$$
for some $a\in(\Z/M\Z)^\times$ with $a\equiv1\pmod B$ and some $b\in\Z/M\Z$. Every vector of order $M$ in $(\Z/M\Z)^2$ is the reduction of a primitive vector, so the cusps of $X_\G$ correspond to the vectors of order $M$ in $(\Z/M\Z)^2$ modulo this equivalence. For a vector $(x,y)\in(\Z/M\Z)^2$ of order $M$ we also write $[x,y]$ for the cusp represented by any primitive integral lift of $(x,y)$.
\item[b)] For $u\in(\Z/M\Z)^\times$, $\diamondop u_*[x,y]=[u^{-1}x,uy]$.
\item[c)] For $\sigma\in G_\Q$ with $\eps(\sigma)\equiv u\pmod M$, $\sigma([x,y])=[x,u^{-1}y]$.
\end{enumerate}
\end{lemma}

\begin{proof}
a) The group $\SL_2(\Z)$ acts transitively on $\PP^1(\Q)$, the stabilizer of $\infty$ is generated by $T$ and $-I$, and $\gamma(\infty)=x/y$ if $(x,y)$ is the first column of $\gamma$. So the cusps of $X_\G$ are the double cosets $\G\backslash\SL_2(\Z)/\langle T,-I\rangle$. As $\G$ contains $\G(M)$ and $\SL_2(\Z)\to\SL_2(\Z/M\Z)$ is surjective, these are the double cosets $\overline\G\backslash\SL_2(\Z/M\Z)/\langle\overline T,-I\rangle$, where $\overline\G$, the image of $\G$, is the group of the matrices $\mat ab0{a^{-1}}$ with $a\equiv1\pmod B$. The map $g\mapsto ge_1$ identifies $\SL_2(\Z/M\Z)/\langle\overline T\rangle$ with the set of vectors of order $M$ in $(\Z/M\Z)^2$, and $\mat ab0{a^{-1}}$ maps $(x,y)$ to $(ax+by,a^{-1}y)$.

b) The matrix $\sigma_u$ maps $(x,y)$ to a vector congruent to $(u^{-1}x+sy,uy)$ modulo $M$, where $s$ is the upper right entry of $\sigma_u$. By a), applied with $a=1$ and $b\equiv-su^{-1}$, this vector represents $[u^{-1}x,uy]$.

c) Let $\gamma\in\SL_2(\Z)$ have first column $(x,y)$, and let $f\in\cF_\G$. Then $f\circ\gamma\in \mathfrak F_M$, and by \eqref{eq:recip}, applied in $\cL_M$, $\sigma(f\circ\gamma)=f\circ\gamma'$, where $\gamma'\in\SL_2(\Z)$ satisfies $\gamma'\equiv\alpha_u^{-1}\gamma\alpha_u\pmod M$, as $f$ has rational coefficients. The first column of $\gamma'$ is congruent to $(x,u^{-1}y)$ modulo $M$. Let $U\subseteq X_\G$ be an affine open subset over $\Q$ containing all the cusps (which are the poles of $j$). For $f$ regular on $U$, the values of $f$ at the cusps $\gamma\infty$ and $\gamma'\infty$ are the constant terms of $f\circ\gamma$ and $f\circ\gamma'$, so $f(\sigma(\gamma\infty))=\sigma(f(\gamma\infty))=f(\gamma'\infty)$. As the functions regular on $U$ separate the points of $U(\Qbar)$, $\sigma(\gamma\infty)=\gamma'\infty$.
\end{proof}

At prime level the cusps are as follows. Let $B=M=p$ be a prime, $p\geq5$. By \Cref{lem:cusps} a), the cusps of $X_1(p)$ are the points
$$P_a=[a,0]\quad\text{and}\quad Q_c=[0,c],\qquad a,c\in(\Z/p\Z)^\times/\{\pm1\},$$
so $\infty=P_1$ and $0=Q_1$. By \Cref{lem:cusps} b),
\begin{equation}\label{eq:diamcusp}
\diamondop d_*P_a=P_{a/d},\qquad\diamondop d_*Q_c=Q_{dc}.
\end{equation}
By \Cref{lem:cusps} c), all the $P_a=\diamondop{a^{-1}}_*(\infty)$ are $\Q$-rational points, and the $Q_c$ form one $G_\Q$-orbit. Hence the $G_\Q$-stable cuspidal divisors on $X_1(p)$ are the divisors
\begin{equation}\label{eq:ratcusp}
\sum_an_aP_a+n\,Z_0,\qquad Z_0=\sum_cQ_c.
\end{equation}

\subsection{Hecke correspondences}\label{hk:ss:hecke}
Let $B\mid M$, $\G=\GBM BM$, and let $r$ be a prime not dividing $M$. Put $\alpha=\mat100r$ and
$$R_r=\left\{\mat1j0r:0\leq j<r\right\}\cup\left\{\sigma_r\mat r001\right\}.$$
The double coset $\G\alpha\G$ is the disjoint union of the cosets $\G\beta$, $\beta\in R_r$. We have $\G\cap\alpha^{-1}\G\alpha=\G\cap\G^0(r)$, and as $\G$ maps onto $\SL_2(\F_r)$, the double coset $\G\alpha\G$ is the union of $[\G:\G\cap\G^0(r)]=r+1$ cosets. The matrices $\mat1j0r=\alpha T^j$ lie in $\G\alpha\G$, and so does $\sigma_r\mat r001$: if $\sigma'=\mat mnMr$ with $mr-nM=1$, then $\sigma'\mat r001\in\G_1(M)\alpha\G_1(M)$ by \cite[Proposition 5.2.1 and its proof]{DS}, and $\sigma_r\sigma'^{-1}\in\G_1(M)$, as both matrices lie in $\G_0(M)$ and have lower right entry $\equiv r\pmod M$, so $\sigma_r\mat r001\in\G_1(M)\alpha\G_1(M)\subseteq\G\alpha\G$. Finally, the $r+1$ cosets $\G\beta$ are distinct, as $\beta'\beta^{-1}\notin\SL_2(\Z)$ for distinct $\beta,\beta'\in R_r$.

Let $\G'=\G\cap\alpha^{-1}\G\alpha$ and let $\pi_1,\pi_2\colon\G'\backslash\HH^*\to X_\G$ be the maps induced by $z\mapsto z$ and $z\mapsto\alpha z$. The Hecke correspondence $T_r=\pi_{2*}\pi_1^*$ acts on divisors on $X_\G$. If the $\gamma_i$ represent $\G'\backslash\G$, then the $\alpha\gamma_i$ represent the cosets $\G\beta$, $\beta\in R_r$, and the multiplicity of a point $\G'w$ in $\pi_1^*(\G z)$ is the number of $i$ with $\G'\gamma_iz=\G'w$. Hence
$$T_r(\G z)=\sum_{\beta\in R_r}(\G\beta z)\qquad(z\in\HH^*).$$
For $f\in\cF_\G^\times$ put
$$(T_rf)(z)=\prod_{\beta\in R_r}f(\beta z)=\prod_{j=0}^{r-1}f\Bigl(\frac{z+j}r\Bigr)\cdot(\diamondop rf)(rz),$$
and let
$$\Theta_r=\diamondop r_*^{-1}T_r-1-r\diamondop r_*^{-1},\qquad \kappa_r(f)=\frac{T_rf}{f\cdot(\diamondop rf)^r}.$$
If $B=1$, then $\diamondop r$ is the identity, $\Theta_r=T_r-1-r$ and $\kappa_r(f)=T_rf/f^{r+1}$.

\begin{lemma}\label{lem:hecke1}
Let $B\mid M$, $\G=\GBM BM$, let $r$ be a prime not dividing $M$, and let $f\in\cF_\G^\times$.
\begin{enumerate}
\item[a)] $T_rf\in\cF_\G^\times$ and $\divv(T_rf)=\diamondop r_*^{-1}T_r(\divv f)$.
\item[b)] For every cusp $s$ of $X_\G$ and every $\sigma\in G_\Q$ with $\eps(\sigma)\equiv r\pmod M$,
$$T_r(s)=\diamondop r_*(\sigma(s))+r\,\sigma^{-1}(s).$$
In particular $T_rE=\diamondop r_*E+rE$ and $\Theta_rE=0$ for every $G_\Q$-stable cuspidal divisor $E$ on $X_\G$.
\item[c)] $\kappa_r(f)\in\cF_\G^\times$ and $\divv(\kappa_r(f))=\Theta_r(\divv f)$.
\item[d)] For every prime $\ell$, $\pat(T_rf)=U_r\pat(f)+B_r\pat(\diamondop rf)$. If $f\in A_\ell(\G)$, then $T_rf\in A_\ell(\G)$.
\end{enumerate}
\end{lemma}

\begin{proof}
a) Right multiplication by an element of $\G$ permutes the cosets $\G\beta$, $\beta\in R_r$, so $T_rf$ is invariant under $\G$. Its expansion is the product of $(\diamondop rf)(q^r)$ and $\prod_jf(\zeta_r^jq^{1/r})$. The latter is fixed by $\Gal(\Q(\zeta_r)/\Q)$, which permutes the factors, and it is a series in $q$, because $T_rf$ and $(\diamondop rf)(q^r)$ are. So $T_rf$ has rational coefficients, and $T_rf\in\cF_\G$ by \Cref{prop:model}. As $(T_rf)(z)=\prod_if(\alpha\gamma_iz)$, the function $T_rf$ is the norm along $\pi_1$ of $\pi_2^*f$, so
$$\divv(T_rf)=\pi_{1*}\pi_2^*(\divv f).$$
The map $z\mapsto\alpha z$ identifies $\G'\backslash\HH^*$ with $(\G\cap\alpha\G\alpha^{-1})\backslash\HH^*$ and transforms $(\pi_2,\pi_1)$ into the pair of maps attached in the same way to $\alpha^{-1}$. So $\pi_{1*}\pi_2^*$ is the Hecke correspondence of the double coset $\G\alpha^{-1}\G$, which is that of $\G\mat r001\G$, as scalar matrices act trivially on $\HH^*$. As $\sigma_r\mat r001\in\G\alpha\G$ and $\sigma_r$ normalizes $\G$, we have $\G\mat r001\G=\sigma_r^{-1}\G\alpha\G$, which is the union of the cosets $\G\sigma_r^{-1}\beta$, $\beta\in R_r$. Hence $\pi_{1*}\pi_2^*(x)=\sum_\beta(\sigma_r^{-1}\beta x)=\diamondop r_*^{-1}T_r(x)$.

b) Let $s=[x,y]$ with $(x,y)$ primitive. For $0\leq j<r$ the matrix $\mat1j0r$ maps the column $(x,y)$ to $(x+jy,ry)$. If $r\nmid x+jy$, this column is primitive, and it represents $[x+jy,ry]=[x,ry]$ by \Cref{lem:cusps} a), applied with $a=1$ and $b\equiv-jr^{-1}\pmod M$. If $r\mid x+jy$, then $r\nmid y$, the primitive column is $((x+jy)/r,y)$, and it represents $[r^{-1}x,y]$. The matrix $\mat r001$ maps $(x,y)$ to $(rx,y)$, which is primitive if $r\nmid y$, and is $r$ times the primitive column $(x,y/r)$ if $r\mid y$. As $\sigma_r\equiv\mat{r^{-1}}{*}0r\pmod M$, the images under $\sigma_r$ of these columns represent $[x,ry]$ and $[r^{-1}x,y]$, respectively. If $r\nmid y$, a unique $j$ satisfies $r\mid x+jy$, and if $r\mid y$, no $j$ does. In both cases
$$T_r(s)=[r^{-1}x,y]+r[x,ry],$$
which is $\diamondop r_*(\sigma(s))+r\,\sigma^{-1}(s)$ by \Cref{lem:cusps} b),c). If $E$ is $G_\Q$-stable, then $\sigma(E)=\sigma^{-1}(E)=E$, so $T_rE=\diamondop r_*E+rE$ and $\Theta_rE=0$.

c) By a), $\kappa_r(f)\in\cF_\G^\times$, and $\divv(\kappa_r(f))=\diamondop r_*^{-1}T_r(\divv f)-\divv f-r\diamondop r_*^{-1}(\divv f)=\Theta_r(\divv f)$.

d) The expansion of $T_rf$ is $\prod_jf(\zeta_r^jq^{1/r})\cdot(\diamondop rf)(q^r)$, so the formula for the pattern follows from \Cref{lem:formal}. The order of $T_rf$ at $z\in\HH$ is the sum of the orders of $f$ at the points $\beta z$, $\beta\in R_r$.
\end{proof}

\subsection{The Eisenstein property of rational torsion}\label{hk:ss:eisenstein}

\begin{theorem}[Eichler-Shimura]\label{thm:ES}
Let $M\geq1$, let $B\mid M$, and let $r$ be a prime not dividing $M$. Let $X=X_{1,0}(B;M)$, for instance $X_0(M)$ for $B=1$ and $X_1(M)$ for $B=M$, and let $J$ be its Jacobian. Then $J$ has good reduction at $r$, and so has $X$ if $B=M\geq5$. The correspondences $T_r$ and $\diamondop u_*$ $(u\in(\Z/M\Z)^\times)$ induce endomorphisms of $J$ defined over $\Q$, which extend to the N\'eron model of $J$ over $\Z_r$, an abelian scheme. On its special fibre
$$T_r=\diamondop r_*\Frob+\Ver,\qquad\Ver\circ\Frob=r,$$
where $\Frob$ is the Frobenius endomorphism and $\Ver$ the Verschiebung. As $\diamondop r_*$ commutes with $\Frob$, it follows that $T_r-\diamondop r_*-r=(\diamondop r_*-\Ver)(\Frob-1)$ there. On $J_0(M)$ the operators $\diamondop u_*$ are the identity, so there $T_r=\Frob+\Ver$. In particular, $T_r$ acts on $J(\F_r)$ as $\diamondop r_*+r$. If $n$ is an integer prime to $r$, then the action of $G_\Q$ on $J[n](\Qbar)$ is unramified at $r$, and $T_r=\diamondop r_*G+rG^{-1}$ on $J[n](\Qbar)$ for every arithmetic Frobenius element $G\in G_\Q$ at $r$.
\end{theorem}

For the model of $X_1(M)$ in which the non-cuspidal points parametrize pairs $(E,P)$ of an elliptic curve $E$ and a point $P\in E$ of order $M$, this is \cite[Section 7.9 and Theorem 8.7.2]{DS} (see also \cite[proof of Lemma 3.1.3]{Oh1}), where the relation reads $T_r=\Frob+\diamondop r_*\Ver$. That model is isomorphic to ours over $\Z[1/M]$, and it has good reduction at $r$ by Igusa's theorem (\Cref{ss:curves}). In our model the diamond operator sits on the Frobenius term, which one sees on moduli as follows. The point $z\in\HH$ corresponds to the pair $(\C/(\Z+\Z z),\ \zeta_M^k\mapsto k/M)$, and for $\gamma=\mat abcd\in\G_0(M)$ multiplication by $cz+d$ identifies the pair at $\gamma z$ with $(\C/(\Z+\Z z),\ \zeta_M^k\mapsto kd/M)$. Hence $\diamondop u_*(E,\varphi)=(E,\varphi\circ[u])$, and the points $\beta z$, $\beta\in R_r$, are the pairs $(E/C,\varphi\bmod C)$ for the $r+1$ subgroups $C$ of order $r$ of $E$. So $T_r(E,\varphi)=\sum_C(E/C,\varphi\bmod C)$.

Let $\zeta$ be a primitive $M$-th root of unity in the ring of integers of an unramified extension of $\Q_r$. Over this ring, evaluation at $\zeta$ is an isomorphism $(E,\varphi)\mapsto(E,\varphi(\zeta))$ from our model to the model of pairs $(E,P)$ (see \cite[Section 3.1]{Oh1} for prime level), and it respects the diamond operators and $T_r$, as evaluation at $\zeta$ commutes with passing to $E/C$. We identify the Jacobians of the two models by this isomorphism, write $D=\diamondop r_*$, and denote by $\Frob',\Ver'$ the Frobenius and the Verschiebung of the special fibre for the model of pairs $(E,P)$. On the geometric special fibre this Frobenius maps $(E,\varphi(\zeta))$ to $(E^{(r)},\varphi^{(r)}(\zeta^r))$, which is the image of $D\Frob(E,\varphi)=(E^{(r)},\varphi^{(r)}\circ[r])$. So $\Frob'=D\Frob$. As $D$ is defined over $\F_r$, it commutes with $\Frob'$, and hence with $\Ver'$, as $(D\Ver'-\Ver'D)\Frob'=Dr-rD=0$ and $\Frob'$ is surjective. Thus $D\Ver'\Frob=\Ver'\Frob'=r=\Ver\Frob$, and as $\Frob$ is surjective, $D\Ver'=\Ver$. So the relation $T_r=\Frob'+D\Ver'$ for the model of pairs $(E,P)$ gives $T_r=D\Frob+\Ver$ on $J_1(M)$. This also holds for $r=2$.

Now let $B\mid M$, $\G=\GBM BM$ and $X=X_{1,0}(B;M)$, and let $\pi\colon X_1(M)\to X$ be the morphism over $\Q$ given by the inclusion $\cF_\G\subseteq\cF_1(M)$ (\Cref{prop:model}), which maps $\G_1(M)z$ to $\G z$. If $M\leq4$, then $X_1(M)$ has genus $0$ (\Cref{ss:curves}), hence so has $X$, and $J=0$. Let $M\geq5$. The operators $\diamondop u_*$ of $X_1(M)$ and of $X$ are both induced by $z\mapsto\sigma_uz$ (\Cref{hk:ss:diamond}), so $\pi\circ\diamondop u_*=\diamondop u_*\circ\pi$. The set $R_r$ of \Cref{hk:ss:hecke} is the same for $\G_1(M)$ and $\G$, so $\pi_*T_r=T_r\pi_*$ on divisors, and hence on the Jacobians. As $\pi_*\pi^*$ is multiplication by $\deg\pi$ on $J$, the homomorphism $\pi_*\colon J_1(M)\to J$, which is defined over $\Q$, is surjective. For $\sigma\in G_\Q$ we have $\sigma(T_r)\pi_*=\sigma(T_r\pi_*)=\sigma(\pi_*T_r)=\pi_*T_r=T_r\pi_*$, as $\pi_*$ and $T_r$ on $J_1(M)$ are defined over $\Q$, so $\sigma(T_r)=T_r$, and the same argument applies to $\diamondop u_*$. So $T_r$ and $\diamondop u_*$ are defined over $\Q$ on $J$. By the criterion of N\'eron, Ogg and Shafarevich \cite[Theorem 1]{SerreTate68}, an abelian variety over $\Q$ has good reduction at $r$ if and only if the inertia group at $r$ acts trivially on its rational Tate module $V_p$ for a prime $p\neq r$. This holds for $J_1(M)$, and as $\pi_*\pi^*=\deg\pi$, the map $\pi_*$ sends $V_p(J_1(M))$ onto $V_p(J)$, compatibly with the action of $G_\Q$, so it holds for $J$. The homomorphisms $\pi_*$, $\pi^*$, $\diamondop r_*$ and $T_r$ extend to the N\'eron models, and by the uniqueness of these extensions the relations $\pi_*\pi^*=\deg\pi$, $\pi_*\diamondop r_*=\diamondop r_*\pi_*$ and $\pi_*T_r=T_r\pi_*$ hold there. So $\pi_*$ is surjective on the special fibres. There it commutes with $\Frob$, as every homomorphism of abelian varieties over $\F_r$ does, and with $\Ver$, as $(\pi_*\Ver-\Ver\pi_*)\Frob=\pi_*r-r\pi_*=0$ and $\Frob$ is surjective. Hence, on the special fibres,
$$T_r\pi_*=\pi_*T_r=\pi_*\diamondop r_*\Frob+\pi_*\Ver=(\diamondop r_*\Frob+\Ver)\pi_*,$$
and as $\pi_*$ is surjective, $T_r=\diamondop r_*\Frob+\Ver$ on the special fibre of the N\'eron model of $J$. For $B=1$ this is $T_r=\Frob+\Ver$, as the $\diamondop u_*$ are the identity.

For the last statement, let $n$ be prime to $r$, and fix a prime of $\Qbar$ above $r$. As $n$ is invertible on the N\'eron model of $J$ over $\Z_r$, which is an abelian scheme, $J[n]$ is finite and \'etale over $\Z_r$. So the inertia group of this prime acts trivially on $J[n](\Qbar)$, and reduction modulo this prime is a bijection from $J[n](\Qbar)$ onto $J[n](\overline\F_r)$ that commutes with $T_r$ and $\diamondop r_*$ and carries the action of an arithmetic Frobenius element $G$ at this prime to the action of $\Frob$. As $\Frob$ is bijective on $J[n](\overline\F_r)$, the relation $\Ver\circ\Frob=r$ gives $\Ver=r\Frob^{-1}$ there, and hence $T_r=\diamondop r_*G+rG^{-1}$ on $J[n](\Qbar)$.

\begin{proposition}\label{prop:eisenstein}
Let $M\geq1$ and let $r$ be a prime not dividing $M$. Then $T_r-\diamondop r_*-r$ kills $J_1(M)(\Q)_\tor$.
\end{proposition}

\begin{proof}
If $M\leq4$, then $X_1(M)$ has genus $0$ \cite[Theorem 3.1.1 and Figure 3.3]{DS}, so $J_1(M)=0$. Let $M\geq5$ and $P\in J_1(M)(\Q)_\tor$. By \Cref{thm:ES}, the point $Q=(T_r-\diamondop r_*-r)P\in J_1(M)(\Q)_\tor$ reduces to $0$ in $J_1(M)(\F_r)$. If $r$ is odd, the reduction map $J_1(M)(\Q)_\tor\to J_1(M)(\F_r)$ is injective \cite[Appendix]{Katz} (see also \cite[Section 6.1.1]{CES}). If $r=2$, then $M$ is odd, and the reduction map is injective by \Cref{thm:D}. In both cases $Q=0$.
\end{proof}

\begin{remark}\label{hk:rem:ohta}
Let $p\geq5$ be a prime. In \cite[Section 3.1]{Oh1} Ohta works with the model of $X_1(p)$ in which the non-cuspidal points parametrize pairs $(E,P)$ of an elliptic curve $E$ and a point $P\in E$ of order $p$. As this model is isomorphic to ours over $\Z[1/p]$ (\Cref{ss:curves}), \Cref{thm:D} shows that reduction modulo $2$ is injective on the rational torsion of its Jacobian as well. In this model $T_2=\Frob+\diamondop2_*\Ver$ on the special fibre at $2$ \cite[proof of Lemma 3.1.3]{Oh1}. As $\Frob$ is the identity and $\Ver=\Ver\circ\Frob=2$ on the group of $\F_2$-points, $T_2$ acts on it as $1+2\diamondop2_*$, and the injectivity of reduction shows that $\eta(2)=T_2-1-2\diamondop2_*$ (in the notation of \cite[(2.1.10)]{Oh1}) kills $J_1(p)(\Q)_\tor$. Ohta proved the conjecture of Conrad, Edixhoven and Stein up to $2$-primary torsion, using that an Eisenstein ideal annihilates $J_1(p)(\Q)[\ell^\infty]$ for every prime $\ell\neq2,p$ \cite[Theorem 3.1.2]{Oh1}, and he singled out the annihilation of $J_1(p)(\Q)[2^\infty]$ by $\eta(2)$ as ``the only (but serious) obstacle'' for the prime $2$ in his argument \cite[Remark 3.1.4]{Oh1}.
\end{remark}

\subsection{The Hecke relation for patterns}\label{hk:ss:patterns}

\begin{lemma}\label{lem:H}
Let $\ell$ be a prime, let $B\mid M$, $\G=\GBM BM$ and $f\in A'_\ell(\G)$.
\begin{enumerate}
\item[a)] For every prime $r\nmid M$ and every $n\geq1$,
$$\pat(f)_{nr}=\pat(\diamondop rf)_n.$$
\item[b)] For every integer $k\geq1$ prime to $M$ and every $n\geq1$, $\pat(f)_{kn}=\pat(\diamondop kf)_n$. In particular, $\pat(f)_{kn}$ depends only on $n$ and on $\pm k\bmod B$.
\end{enumerate}
\end{lemma}

\begin{proof}
We first reduce to the case $B=M$. As $\G_1(M)\subseteq\G$, we have $\cF_\G\subseteq\cF_1(M)$ by \Cref{prop:model}, and this inclusion corresponds to a morphism $\pi\colon X_1(M)\to X_\G$ over $\Q$ which maps cusps to cusps and $Y_1(M)$ to $Y_\G$. If $\divv(f)=\ell D+E$ on $X_\G$ with $D$ supported on $Y_\G$ and $E$ on the cusps, then the divisor of $f$ on $X_1(M)$ is $\pi^*(\divv f)=\ell\pi^*D+\pi^*E$, so $f\in A'_\ell(\G_1(M))$. The operators $\diamondop k$ on $\cF_\G$ and on $\cF_1(M)$ are both given by $f\mapsto f\circ\sigma_k$, and the pattern of $f$ does not depend on the group. So we may assume that $B=M$ and $\G=\G_1(M)$.

a) Write $\divv(f)=\ell D+E$ with $D$ supported on $Y_1(M)$ and $E$ on the cusps. Both are $G_\Q$-stable, as $\divv(f)$ is. Let $P\in J_1(M)(\Q)$ be the class of $D-\deg(D)(\infty)$. Then $\ell P$ is the class of $-E-\ell\deg(D)(\infty)$, a cuspidal divisor of degree $0$, so $P$ is a torsion point by \Cref{thm:MD}. By \Cref{prop:eisenstein}, $(T_r-\diamondop r_*-r)P=0$, so $\Theta_rP=\diamondop r_*^{-1}(T_r-\diamondop r_*-r)P=0$. As $\Theta_r(\infty)=0$ by \Cref{lem:hecke1} b), the class of $\Theta_r(D)$ is $\Theta_rP=0$, so $\Theta_r(D)$ is a principal divisor. By \Cref{lem:hecke1} b),c),
$$\divv(\kappa_r(f))=\ell\,\Theta_r(D)+\Theta_r(E)=\ell\,\Theta_r(D).$$
In particular $\Theta_r(D)$ is $G_\Q$-stable, so $\Theta_r(D)=\divv(h)$ with $h\in\cF_1(M)^\times$ by \Cref{lem:ratdiv}. It follows that $\kappa_r(f)=c\,h^\ell$ with $c\in\Q^\times$, and hence $\pat(\kappa_r(f))=0$.

Put $e=\pat(f)$, $e'=\pat(\diamondop rf)$ and $d_n=e_{nr}-e'_n$. By \Cref{lem:hecke1} d), $\pat(\kappa_r(f))=U_re+B_re'-e-re'$, so
$$re_{nr}+[r\nmid n]\,e_n+[r\mid n]\,e'_{n/r}=e_n+re'_n\qquad\text{in }\F_\ell\text{, for all }n\geq1,$$
that is, $r\,d_n=[r\mid n]\,d_{n/r}$ for all $n$, or $r\,d=B_rd$. If $d\neq0$, let $n_0$ be the smallest index with $d_{n_0}\neq0$. The first nonzero entry of $B_rd$ is at $rn_0>n_0$, while $r\,d$ is $0$ or has its first nonzero entry at $n_0$. So $d=0$, which proves a).

b) We use induction on the number of prime factors of $k$. Let $k=rk'$ with $r$ a prime. As $\diamondop rf\in A'_\ell(\G)$, a) and the induction hypothesis give $\pat(f)_{kn}=\pat(\diamondop rf)_{k'n}=\pat(\diamondop{k'}\diamondop rf)_n=\pat(\diamondop kf)_n$. The last assertion holds because, for $f\in\cF_\G$, the function $\diamondop kf$ depends only on $\pm k\bmod B$ (\Cref{hk:ss:diamond}).
\end{proof}

%% file: sections/07_units.tex
\section{Modular units and characters}\label{sec:units}

In this section we collect the modular units on the curves $X_{1,0}(B;M)$ that we use, and we determine the characters by which modular functions on these curves can transform.

\subsection{Eigenfunctions and congruence characters}\label{mx:ss:characters}
We use the notions of \Cref{ro:ss:chars}: characters of eigenfunctions, congruence characters, eigen-units, and Galois-compatible characters.

If $T\in\G'$ and $g\in\cL_\Q$ is an eigenfunction of $\G'$ with character $\theta$, then the exponents of the expansion of $g$ at $\infty$ lie in a single class $\nu+\Z$, where $e^{2\pi i\nu}=\theta(T)$. So the expansion is $c\,q^\nu W(q)$ with $c\in\Q^\times$, $\nu\in\Q$ and $W\in1+q\Q[[q]]$.

For elements $x,y$ of a ring we put $n_+(x)=\mat1x01$ and $n_-(y)=\mat10y1$. Note that $T=n_+(1)$.

\begin{lemma}\label{mx:lem:localgen}
Let $s$ be a prime, $e\geq1$, $0\leq k\leq e$ and $h=s^k$, and let $K(h)$ be the group of matrices $\mat abcd\in\SL_2(\Z/s^e\Z)$ with $a\equiv d\equiv1\pmod h$ and $c\equiv0\pmod h$. Then $K(h)$ is generated by $n_+(1)$ and $n_-(h)$. In particular $\SL_2(\Z/s^e\Z)=K(1)$ is generated by $n_+(1)$ and $n_-(1)$.
\end{lemma}
\begin{proof}
Let $K'$ be the subgroup generated by $n_+(1)$ and $n_-(h)$. It contains $n_+(x)=n_+(1)^x$ for every $x$, and $n_-(y)=n_-(h)^{y/h}$ for every $y\equiv0\pmod h$. For a unit $a$ one checks that
$$\mat a00{a^{-1}}=n_+(1)\,n_-(a-1)\,n_+(-a^{-1})\,n_-(-(a-1)a),$$
so $K'$ contains $\mat a00{a^{-1}}$ whenever $a\equiv1\pmod h$. Let $\gamma=\mat abcd\in K(h)$. If $a$ is a unit, then
$$\gamma=n_-(c/a)\mat a00{a^{-1}}n_+(b/a)\in K'.$$
If $a$ is not a unit, then $h=1$, and $c$ is a unit as $ad-bc=1$. Then $n_+(x)\gamma$ has upper left entry $1$ for $x=(1-a)/c$, so again $\gamma\in K'$.
\end{proof}

\begin{lemma}\label{lem:gammas}
Let $E_4$ and $E_6$ be the normalized Eisenstein series of weight $4$ and $6$, let $\rho=e^{2\pi i/3}$, and put
$$\gamma_2=E_4/\eta^8,\qquad\gamma_3=E_6/\eta^{12}.$$
\begin{enumerate}
\item[a)] The functions $\gamma_2$ and $\gamma_3$ are holomorphic on $\HH$, and $\gamma_2^3=j$ and $\gamma_3^2=j-1728$.
\item[b)] The zeros of $\gamma_2$ on $\HH$ are the points of $\SL_2(\Z)\rho$, and the zeros of $\gamma_3$ on $\HH$ are the points of $\SL_2(\Z)i$. All these zeros are simple.
\item[c)] We have $\gamma_2\in q^{-1/3}(1+q\Z[[q]])$ and $\gamma_3\in q^{-1/2}(1+q\Z[[q]])$.
\end{enumerate}
\end{lemma}
\begin{proof}
The function $\eta$ has no zeros on $\HH$, and $E_4$ and $E_6$ have simple zeros at the points of $\SL_2(\Z)\rho$ and of $\SL_2(\Z)i$, respectively, and no other zeros on $\HH$ \cite[Chapter VII, Section 3]{SerreCourse}. So $\gamma_2$ and $\gamma_3$ are holomorphic on $\HH$, and b) holds. As $\eta^{24}=\Delta$, $j=E_4^3/\Delta$ and $E_4^3-E_6^2=1728\Delta$, we have $\gamma_2^3=j$ and $\gamma_3^2=j-1728$. Part c) follows from $E_4,E_6\in1+q\Z[[q]]$ and $\eta=q^{1/24}\prod_{n\geq1}(1-q^n)$.
\end{proof}

\begin{lemma}\label{lem:char3}
The group $\Hom(\SL_2(\Z),\mu_3)$ is cyclic of order $3$, and its elements are trivial on $\G(3)$. Let $\chi_3$ be the generator with $\chi_3(T)=e^{2\pi i/3}$. Then the function $\gamma_2$ of \Cref{lem:gammas} satisfies $\gamma_2\circ\gamma=\chi_3(\gamma)^{-1}\gamma_2$ for $\gamma\in\SL_2(\Z)$.
\end{lemma}
\begin{proof}
By \Cref{ro:lem:abSL2} a), a homomorphism to $\mu_3$ is determined by its value at $T$. The group $\SL_2(\F_3)$ has a quotient of order $3$, in which the image of $T$ is nontrivial, so composing with $\SL_2(\Z)\to\SL_2(\F_3)$ gives a generator, trivial on $\G(3)$. By \Cref{lem:gammas}, $\gamma_2$ has no poles on $\HH$ and its cube $j$ is invariant, so $\gamma_2\circ\gamma/\gamma_2$ is a constant in $\mu_3$, and $\gamma\mapsto\gamma_2\circ\gamma/\gamma_2$ is a homomorphism (\Cref{ro:ss:chars}). Its value at $T$ is $e^{-2\pi i/3}=\chi_3(T)^{-1}$, as $\gamma_2\in q^{-1/3}(1+q\Z[[q]])$, so it is $\chi_3^{-1}$.
\end{proof}

\begin{lemma}\label{lem:char2}
The group $\Hom(\SL_2(\Z),\mu_2)$ consists of the trivial homomorphism and a homomorphism $\sgn$ with $\sgn(T)=\sgn(S)=-1$, which is trivial on $\G(2)$. The function $\gamma_3$ of \Cref{lem:gammas} satisfies $\gamma_3\circ\gamma=\sgn(\gamma)\gamma_3$ for $\gamma\in\SL_2(\Z)$.
\end{lemma}
\begin{proof}
By \Cref{ro:lem:abSL2} a), a homomorphism $\theta\colon\SL_2(\Z)\to\mu_2$ is determined by $\theta(T)$, and $\theta(S)=\theta(T)^{-3}=\theta(T)$. The reduction modulo $2$ followed by the sign of $\SL_2(\F_2)\simeq S_3$ is nontrivial, and it maps $T$ to a transposition. By \Cref{lem:gammas}, $\gamma_3$ has no poles on $\HH$ and its square $j-1728$ is invariant, so $\gamma_3\circ\gamma/\gamma_3$ is a constant in $\{\pm1\}$. As $\gamma_3\in q^{-1/2}(1+q\Z[[q]])$, this constant is $-1$ for $\gamma=T$.
\end{proof}

\begin{lemma}\label{lem:psi2}
There is a homomorphism $\psi_2\colon\SL_2(\Z)\to\mu_4$, trivial on $\G(4)$, with $\psi_2(T)=i$, $\psi_2(-I)=-1$ and $\eta(\gamma z)^6=\psi_2(\gamma)(cz+d)^3\eta(z)^6$ for $\gamma=\mat abcd\in\SL_2(\Z)$. Every homomorphism $\SL_2(\Z)\to\mu_{2^\infty}$ is a power of $\psi_2$, $\psi_2^2=\sgn$, and $\psi_2$ is Galois-compatible.
\end{lemma}
\begin{proof}
The function $\eta^6$ has no zeros on $\HH$, and $\eta^{24}=\Delta$ is a modular form of weight $12$, so $\eta(\gamma z)^6/((cz+d)^3\eta(z)^6)$ is a constant $\psi_2(\gamma)\in\mu_4$. As the weight $3$ is an integer, $\psi_2$ is a homomorphism. From $\eta(z+1)^6=e^{2\pi i/4}\eta(z)^6$ we get $\psi_2(T)=i$, and $\psi_2(-I)=(-1)^3=-1$. By \Cref{ro:lem:abSL2} a), a homomorphism to $\mu_{2^\infty}$ is determined by its value at $T$, which lies in $\mu_4$. This shows that every such homomorphism is a power of $\psi_2$, and that $\psi_2^2=\sgn$.

We show that $\psi_2$ is trivial on $\G(4)$. Let $\gamma=\mat abcd\in\G(4)$. If $c=0$, then $\gamma=T^b$ with $4\mid b$, and $\psi_2(\gamma)=i^b=1$. If $c\neq0$, then $d$ is odd, and the sixth power of the transformation formula for $\eta$ in \cite[Lemma 1, (2)]{Yang}, in which the Jacobi symbol and the choice of the square root disappear, gives
$$\psi_2(\gamma)=i^{1+ac(1-d^2)+d(b-c+3)}.$$
As $a\equiv d\equiv1$ and $b\equiv c\equiv0\pmod4$, the exponent is divisible by $4$, so $\psi_2(\gamma)=1$.

Finally let $d\in\widehat\Z^\times$. The map $\gamma\mapsto\psi_2(\alpha_d^{-1}\gamma\alpha_d)$ is a homomorphism $\SL_2(\Z/4\Z)\to\mu_4$ whose value at $T$ is $\psi_2(T^d)=i^d$, so it is $\psi_2^d$.
\end{proof}

\begin{lemma}\label{lem:invchar}
\begin{enumerate}
\item[a)] There are characters $\psi_2$ and $\chi_3$ of $\SL_2(\Z)$ with $\psi_2(T)=i$ and $\chi_3(T)=e^{2\pi i/3}$. The character $\psi_2$ is trivial on $\G(4)$, $\psi_2(-I)=-1$, and $\psi_2(\gamma')=\psi_2(\gamma)^d$ if $d$ is odd and $\gamma'\equiv\alpha_d^{-1}\gamma\alpha_d\pmod4$. The character $\chi_3$ is trivial on $\G(3)$ and on $-I$. The character $\sgn=\psi_2^2$ is trivial on $\G(2)$. The functions $\gamma_3$ and $\gamma_2$ of \Cref{lem:gammas} are eigenfunctions of $\SL_2(\Z)$ with characters $\sgn$ and $\chi_3^{-1}$.
\item[b)] Let $\ell\in\{2,3\}$, $e\geq1$, and $\theta$ a character of $\SL_2(\Z/\ell^e\Z)$ of $\ell$-power order. If $\ell=3$, then $\theta$ is a power of $\chi_3$. If $\ell=2$, then $\theta$ is a power of $\psi_2$, and a power of $\sgn$ if $e=1$. Here a character of $\SL_2(\Z)$ that is trivial on $\G(\ell^e)$ is viewed as a character of $\SL_2(\Z/\ell^e\Z)$.
\end{enumerate}
\end{lemma}
\begin{proof}
a) This is \Cref{lem:psi2,lem:char2,lem:char3}. The character $\chi_3$ is trivial on $-I$, as $\chi_3(-I)^2=1$ and $\chi_3$ has order $3$.

b) The character $\theta$, composed with the reduction map, is a character of $\SL_2(\Z)$, so it is determined by $\theta(T)$ (\Cref{ro:lem:abSL2} a)). The order of $\theta(T)$ divides $12$ and, as $T^{\ell^e}\in\G(\ell^e)$, it is a power of $\ell$. If $\ell=3$, then $\theta(T)^3=1$, so $\theta=\chi_3^a$ for some $a$. If $\ell=2$, then $\theta(T)^4=1$, so $\theta=\psi_2^a$ for some $a$, and $a$ is even if $e=1$, as then $\theta(T)^2=1$.
\end{proof}

Let $B\mid M$ and $\G=\GBM BM$. By \Cref{lem:GC}, the character of every eigenfunction $g\in\cL_\Q$ of $\G$ is Galois-compatible. We will use \eqref{eq:GC} in the following form: if $u$ is an integer prime to $m$, and $\gamma,\gamma'\in\G$ satisfy $\gamma'\equiv\alpha_u^{-1}\gamma\alpha_u\pmod m$, where $m$ is a multiple of $M$ and of the order of the character $\theta$ such that $\G\cap\G(m)$ lies in the kernel of $\theta$, then $\theta(\gamma')=\theta(\gamma)^u$ (apply \eqref{eq:GC} with $d\in\widehat\Z^\times$ such that $d\equiv u\pmod m$).

\subsection{The signed columns}\label{mx:ss:columns}
Let $B\geq2$, $\mathcal R_B=\{1,2,\dots,\lfloor B/2\rfloor\}$ and $B_2(x)=x^2-x+1/6$. For $g\in\mathcal R_B$ put
$$E_g^{(B)}(z)=q^{BB_2(g/B)/2}\prod_{n\geq1}\bigl(1-q^{(n-1)B+g}\bigr)\bigl(1-q^{nB-g}\bigr),$$
and if $B$ is even put $V_*^{(B)}(z)=\eta(Bz/2)/\eta(Bz)$. A \textit{signed column product of level $B$} is a function
$$u=\bigl(V_*^{(B)}\bigr)^{a}\prod_{g\in\mathcal R_B}\bigl(E_g^{(B)}\bigr)^{b_g}$$
with $a,b_g\in\Z$, where $a=0$ if $B$ is odd. If $a=0$ we write $u=u_{\mathbf b}$ with $\mathbf b=(b_g)_{g\in\mathcal R_B}$, and we put $S_i(\mathbf b)=\sum_{g\in\mathcal R_B}g^ib_g$ for $i=0,1,2$. A \textit{signed pattern of level $B$} is an element $e\in\Pat$ such that $e_n$ depends only on the class of $n$ in $(\Z/B\Z)/\{\pm1\}$, and $e_n=0$ if $B\mid n$.

\begin{lemma}\label{mx:lem:yang}
Let $B\geq2$ and $g\in\mathcal R_B$.
\begin{enumerate}
\item[a)] The function $E_g^{(B)}$ lies in $\cL$, it has no zeros and poles on $\HH$, and its expansion is $q^{BB_2(g/B)/2}$ times an element of $1+q\Z[[q]]$. If $B$ is even, then $V_*^{(B)}=E_{B/2}^{(2B)}$ and $E_{B/2}^{(B)}=(V_*^{(B)})^2$. For every integer $d\geq1$, $E_g^{(B)}(dz)=E_{dg}^{(dB)}(z)$.
\item[b)] Let $\gamma=\mat abcd\in\G_0(B)$. Then $E_g^{(B)}\circ\gamma$ is a constant multiple of $E_{g'}^{(B)}$, where $g'\in\mathcal R_B$ and $g'\equiv\pm ag\pmod B$. If $B$ is even, then $V_*^{(B)}$ is an eigenfunction of $\G_0(B)$. So every signed column product of level $B$ is an eigen-unit of $\G_1(B)$ and lies in $\mathcal V$.
\item[c)] Let $\ell$ be a prime. If $g\neq B/2$, the pattern of $E_g^{(B)}$ is $1$ at the $n\equiv\pm g\pmod B$ and $0$ at the other $n$. The patterns of $E_{B/2}^{(B)}$ and $V_*^{(B)}$ are $2$ and $1$, respectively, at the $n\equiv B/2\pmod B$, and $0$ at the other $n$. In particular the pattern of a signed column product of level $B$ is a signed pattern of level $B$.
\item[d)] Let $B\geq5$ and let $x/y$ be a cusp of $X_1(B)$, with $\gcd(x,y)=1$ and $\delta=\gcd(y,B)$. The order of $E_g^{(B)}$ at $x/y$, in a local parameter of $X_1(B)$, is $\frac\delta2B_2(\{xg/\delta\})$, where $\{t\}$ is the fractional part of $t$. (As $E_g^{(B)}$ need not be invariant under $\G_1(B)$, this order is the exponent, possibly not an integer, of the leading term of the expansion of $E_g^{(B)}\circ\gamma$ in $q^{\delta/B}$, where $\gamma\in\SL_2(\Z)$ maps $\infty$ to $x/y$ and $B/\delta$ is the width of $x/y$.) In particular the orders of $u_{\mathbf b}$ at the cusps $0$ and $\infty$ are
$$\frac{S_0(\mathbf b)}{12}\qquad\text{and}\qquad\frac{S_2(\mathbf b)}{2B}-\frac{S_1(\mathbf b)}2+\frac{BS_0(\mathbf b)}{12}.$$
\item[e)] If $12\mid S_0(\mathbf b)$ and $\gcd(2,B)B\mid S_2(\mathbf b)$, then $u_{\mathbf b}\in U^1(B)$.
\end{enumerate}
\end{lemma}
\begin{proof}
a) Up to a constant factor, $E_g^{(B)}(z)$ is the Siegel function with characteristic $(g/B,0)$ evaluated at $Bz$ \cite[Section 2.1]{Yang2}, \cite[Section 2]{Streng}, so it is a modular function for a principal congruence subgroup. Its expansion has integral coefficients, so it lies in $\cL$, and none of the factors of the product vanishes on $\HH$. The identities follow from the product expansions, using $\eta(z)=q^{1/24}\prod_n(1-q^n)$, $B_2(1/4)=-1/48$ and $B_2(1/2)=-1/12$.

b) The first statement is \cite[Corollary 2]{Yang} (see also \cite[Lemma 2.13]{Streng}). If $B$ is even and $\gamma\in\G_0(B)$, then $a$ is odd, so $aB/2\equiv B/2\pmod B$ and $(V_*^{(B)})^2=E_{B/2}^{(B)}$ is an eigenfunction of $\G_0(B)$. So the meromorphic function $V_*^{(B)}\circ\gamma/V_*^{(B)}$ has constant square, hence it is constant. For $\gamma\in\G_1(B)$ we have $a\equiv1\pmod B$, which gives the last statement, together with a).

c) The integers $(n-1)B+g$ and $nB-g$, $n\geq1$, are the positive integers congruent to $\pm g$ modulo $B$, each occurring once if $g\neq B/2$ and twice if $g=B/2$, and $V_*^{(B)}=q^{-B/48}\prod_{n\equiv B/2\ (B)}(1-q^n)$.

d) This is \cite[Lemma 2]{Yang}, with the width $B/\delta$ of the cusp $x/y$ on $X_1(B)$. For $0=0/1$ we have $\delta=1$, and for $\infty=1/0$ we have $\delta=B$.

e) By \cite[Corollary 3]{Yang}, which holds at every level, $u_{\mathbf b}$ is invariant under $\G_1(B)$ (see also \cite[Proposition 2]{Yang2}). For odd $B$ its conditions are $12\mid S_0(\mathbf b)$ and $B\mid S_2(\mathbf b)$. For even $B$ they are $12\mid S_0(\mathbf b)$, $2B\mid S_2(\mathbf b)$ and $2\mid S_1(\mathbf b)$, and the last one follows from the second, as $g^2\equiv g\pmod2$. By a), $u_{\mathbf b}$ has a rational expansion and no zeros and poles on $\HH$, so $u_{\mathbf b}\in U^1(B)$.
\end{proof}

\begin{lemma}\label{mx:lem:realize}
Let $B\geq2$, $\ell$ a prime, and $e$ a signed pattern of level $B$.
\begin{enumerate}
\item[a)] There is a signed column product $u$ of level $B$ with $\pat(u)=e$.
\item[b)] For every signed column product $u$ of level $B$ there is an integer $d\geq1$ with $d\equiv1\pmod\ell$ such that $u^d$, which is a signed column product of level $B$ with $\pat(u^d)=\pat(u)$, has a character of $\ell$-power order on $\G_1(B)$.
\end{enumerate}
\end{lemma}
\begin{proof}
a) For $g\in\mathcal R_B$ with $g\neq B/2$ let $b_g\in\Z$ be a lift of $e_g$. If $B$ is even, let $b_{B/2}=0$ and let $a$ be a lift of $e_{B/2}$. By \Cref{mx:lem:yang} c), $\pat(u)=e$.

b) By \Cref{mx:lem:yang} b), $u$ has a congruence character $\theta$ on $\G_1(B)$. Write the order of $\theta$ as $\ell^iw$ with $\ell\nmid w$, and choose $d\geq1$ with $w\mid d$ and $d\equiv1\pmod\ell$. Then $\theta^d$ has $\ell$-power order, and $\pat(u^d)=d\pat(u)=\pat(u)$.
\end{proof}

\subsection{Depletion of eigenfunctions}\label{mx:ss:depletion}
We extend the depletion of \Cref{def:depletion} to eigenfunctions.

\begin{lemma}\label{mx:lem:depletion}
Let $\ell$ be a prime, $B\mid M$, $r\neq\ell$ a prime dividing $B$, and $M'=\lcm(M,Br)$. Let $g\in\cL_\Q$ be an eigenfunction of $\GBM BM$ with character $\theta$, all of whose orders on $\HH$ are divisible by $\ell$, and let $c\,q^\nu W(q)$ be its expansion, with $c\in\Q^\times$, $\nu\in\Q$ and $W\in1+q\Q[[q]]$. Put
$$D_rg(z)=e^{\pi i\nu(r-1)}\,\frac{g(z)^r}{\prod_{i=0}^{r-1}g(z+i/r)}.$$
\begin{enumerate}
\item[a)] The expansion of $D_rg$ is $W(q)^r/\prod_{i=0}^{r-1}W(\zeta_r^iq)$, which lies in $1+q\Q[[q]]$.
\item[b)] The function $D_rg$ is an eigenfunction of $\GBM B{M'}$, and all its orders on $\HH$ are divisible by $\ell$. If $\theta$ has $\ell$-power order, then $D_rg$ is invariant under $\GBM B{M'}$.
\item[c)] If $g=fv$ with $f\in A_\ell(\GBM BM)$ and $v\in\mathcal V$ an eigenfunction of $\GBM BM$, then $D_rg=(D_rf)(D_rv)$, where $D_rf$ is as in \Cref{def:depletion}, $D_rv\in\mathcal V$, and $\pat(D_rg)=P_r\pat(g)$.
\end{enumerate}
\end{lemma}
\begin{proof}
a) We have $g(z+i/r)=c\,e^{2\pi i\nu(z+i/r)}W(\zeta_r^iq)$, and $\sum_{i=0}^{r-1}i/r=(r-1)/2$. The product $\prod_iW(\zeta_r^iq)$ lies in $1+q\Q(\zeta_r)[[q]]$ and is fixed by $\Gal(\Q(\zeta_r)/\Q)$, which permutes its factors.

b) Let $\gamma=\mat abcd\in\GBM B{M'}$ and $\tau_i=\mat1{i/r}01$. The matrix $\tau_i\gamma\tau_i^{-1}$ has entries
$$a+ic/r,\qquad b+i(d-a)/r-i^2c/r^2,\qquad c,\qquad d-ic/r.$$
As $Br\mid c$ and $r\mid B$, we have $r^2\mid c$ and $r\mid d-a$, and the diagonal entries are congruent to $1$ modulo $B$. So $\tau_i\gamma\tau_i^{-1}\in\GBM BM$, and $g\circ\tau_i\circ\gamma=\theta(\tau_i\gamma\tau_i^{-1})\,g\circ\tau_i$. Hence $D_rg$ is an eigenfunction of $\GBM B{M'}$ with character
$$\gamma\mapsto\theta(\gamma)^r\Bigl(\prod_{i=0}^{r-1}\theta(\tau_i\gamma\tau_i^{-1})\Bigr)^{-1}.$$
The order of $D_rg$ at $z\in\HH$ is $r\ord_z(g)-\sum_i\ord_{z+i/r}(g)$, which is divisible by $\ell$.

Now let $\theta$ have $\ell$-power order, and let $m$ be a multiple of $M'$ such that $\theta$ is trivial on $\G(m)$. By \Cref{mx:lem:local}, $\theta(\gamma)=\prod_s\theta_s(\gamma_s)$, and $\theta_r=1$ as $r\mid B$ and $r\neq\ell$. Let $s\neq r$ be a prime dividing $m$. As $r$ is invertible modulo $s^{e_s}$, the image $t_{i,s}$ of $\tau_i$ in $\GL_2(\Z/s^{e_s}\Z)$ is defined, it is an upper triangular unipotent matrix, so it lies in $G_s$, and the image of $\tau_i\gamma\tau_i^{-1}$ in $G_s$ is $t_{i,s}\gamma_st_{i,s}^{-1}$. So $\theta_s((\tau_i\gamma\tau_i^{-1})_s)=\theta_s(\gamma_s)$, and $\theta(\tau_i\gamma\tau_i^{-1})=\theta(\gamma)$. Hence the character of $D_rg$ is trivial.

c) Both $D_rg$ and $(D_rf)(D_rv)$ are constant multiples of $g^r/\prod_ig(z+i/r)$ with leading coefficient $1$, so they are equal. By a), applied to $v$, the expansion of $D_rv$ is the quotient of $W_v^r$ by $\prod_iW_v(\zeta_r^iq)$, where $W_v\in1+q\Z[[q]]$ is the normalized expansion of $v$, and this quotient lies in $1+q\Z[[q]]$. As $D_rv\in\cL$ has no zeros and poles on $\HH$, $D_rv\in\mathcal V$. By \Cref{cor:depletion}, $\pat(D_rf)=P_r\pat(f)$, and by \Cref{lem:formal}, applied to $W_v$, $\pat(D_rv)=P_r\pat(v)$.
\end{proof}

For a finite set $I$ of primes different from $\ell$ that divide $B$, we denote by $D_Ig$ the function obtained by applying the $D_r$, $r\in I$, in increasing order of $r$. By \Cref{mx:lem:depletion}, $D_Ig$ is an eigenfunction of $\GBM B{\lcm(M,Bd_I)}$, where $d_I=\prod_{r\in I}r$, with pattern $P_I\pat(g)$ in the situation of c), and if $I\neq\emptyset$ and the character of $g$ has $\ell$-power order, then $D_Ig$ is invariant under this group.

\subsection{Characters of the groups \texorpdfstring{$\GBM BM$}{Gamma1(B;M)}}\label{mx:ss:chargroups}

\begin{lemma}\label{ch:lem:away}
Let $\ell$ be a prime, $B\mid M$ with $\rad(B)=\rad(M)$ and $\ell\nmid B$, and $\G=\GBM BM$.
\begin{enumerate}
\item[a)] Every congruence character of $\G$ of $\ell$-power order is the restriction to $\G$ of a power of $\psi_2$ if $\ell=2$, of a power of $\chi_3$ if $\ell=3$, and it is trivial if $\ell\geq5$.
\item[b)] Let $B\geq2$ and $\ell\in\{2,3\}$. If $\ell=2$, then $B\geq3$, $-I\notin\G$ and the restriction of $\psi_2$ to $\G$ has order $4$. If $\ell=3$, the restriction of $\chi_3$ to $\G$ has order $3$. In both cases there is an integer $w\geq1$ such that the character of $(E_1^{(B)})^w$ on $\G$ is the restriction of $\psi_2$ if $\ell=2$, and of $\chi_3$ if $\ell=3$. So every congruence character of $\G$ of $\ell$-power order is the character of a power of $E_1^{(B)}$.
\end{enumerate}
\end{lemma}
\begin{proof}
a) Let $\theta$ be such a character, trivial on $\G(m)$ with $M\mid m$ and $4\mid m$. By \Cref{mx:lem:local}, $\theta=\prod_s\theta_s$. For $s\mid M$ we have $s\mid B$ and $s\neq\ell$, so $\theta_s=1$. For $s\nmid M$ we have $G_s=\SL_2(\Z/s^{e_s}\Z)$, and by \Cref{ro:lem:abSL2} b) and \Cref{lem:invchar} b), $\theta_s=1$ unless $s=\ell\in\{2,3\}$, in which case $\theta_\ell$ is a power of $\psi_2$, resp. $\chi_3$, viewed on $\SL_2(\Z/\ell^{e_\ell}\Z)$. As $\ell\nmid M$, the corresponding character of $\G$ is the restriction of this power of $\psi_2$, resp. $\chi_3$.

b) If $\ell=2$, then $B$ is odd, so $B\geq3$ and $-I\notin\G$. As $\ell\nmid M$, the group $\G$ maps onto $\SL_2(\Z/4\Z)$ if $\ell=2$ and onto $\SL_2(\Z/3\Z)$ if $\ell=3$ (\Cref{mx:lem:local} a)), so the restrictions of $\psi_2$ and $\chi_3$ to $\G$ have orders $4$ and $3$. By a) a congruence character of $\G$ of $\ell$-power order is determined by its value at $T$. By \Cref{mx:lem:yang} b), $E_1^{(B)}$ is an eigen-unit of $\G$ with a congruence character $\theta_E$, and by \Cref{mx:lem:yang} a), $\theta_E(T)=e^{2\pi i\nu}$ with
$$\nu=\frac B2B_2(1/B)=\frac{B^2-6B+6}{12B}.$$
If $\ell=2$, the numerator $B^2-6B+6$ is odd and $12B=4\cdot3B$ with $3B$ odd, and if $\ell=3$, the numerator is prime to $3$ and $3\,\|\,12B$. So the $\ell$-part of the order of $\theta_E(T)$ is $4$, resp. $3$. Let $w'$ be the prime-to-$\ell$ part of the order of $\theta_E$. Then $\theta_E^{w'}$ has $\ell$-power order, and its value at $T$ has order $4$, resp. $3$. By a), $\theta_E^{w'}$ is the restriction of $\psi_2^a$ with $a$ odd, resp. of $\chi_3^a$ with $3\nmid a$, and we take $w=w'a'$ with $aa'\equiv1$ modulo $4$, resp. $3$.
\end{proof}

\begin{lemma}\label{ch:lem:upper}
Let $\ell\geq5$ be a prime, $B\mid M$ with $\rad(B)=\rad(M)$ and $\ord_\ell(B)=\ord_\ell(M)=v\geq1$. Put $h=\ell^v$, $D=B/h$ and $\G=\GBM BM$, and let $\beta\colon\G\to\mu_h$, $\beta\mat abcd=e^{2\pi ib/h}$.
\begin{enumerate}
\item[a)] The map $\beta$ is a Galois-compatible congruence character of $\G$.
\item[b)] Every Galois-compatible congruence character of $\G$ of $\ell$-power order is equal to $\beta^\kappa$ for a unique $\kappa\in\Z/h\Z$.
\item[c)] The function $(E_1^{(B)})^{12D}$ is an eigen-unit of $\G$ in $\mathcal V$ with character $\beta^6$. So every Galois-compatible congruence character of $\G$ of $\ell$-power order is the character of a power of $(E_1^{(B)})^{12D}$.
\end{enumerate}
\end{lemma}
\begin{proof}
a) For $\gamma=\mat abcd$ and $\gamma'=\mat{a'}{b'}{c'}{d'}$ in $\G$, the upper right entry of $\gamma\gamma'$ is $ab'+bd'\equiv b'+b\pmod h$, as $a\equiv d'\equiv1\pmod h$. So $\beta$ is a homomorphism, and it factors through the image of $\G$ modulo $h$. It is Galois-compatible, as the upper right entry of $\alpha_u^{-1}\gamma\alpha_u$ is $bu$.

b) Let $\theta$ be a Galois-compatible congruence character of $\G$ of $\ell$-power order, trivial on $\G(m)$, where $m$ is a multiple of $M$, of $h^2$ and of the order of $\theta$. By \Cref{mx:lem:local}, $\theta=\prod_s\theta_s$, where $\theta_s=1$ for the primes $s\neq\ell$ dividing $M$, as they divide $B$, and $\theta_s=1$ for $s\nmid M$ by \Cref{ro:lem:abSL2} b). So $\theta(\gamma)=\theta_\ell(\gamma_\ell)$, and $\theta_\ell$ is a character of $G_\ell=K(h)\subseteq\SL_2(\Z/\ell^{e_\ell}\Z)$ (notation of \Cref{mx:lem:localgen}), which is generated by $n_+(1)$ and $n_-(h)$. Let $u$ be an integer prime to $m$ with $u\equiv2\pmod\ell$. As $\alpha_u^{-1}n_-(h)\alpha_u=n_-(h)^{u^{-1}}$, compatibility gives $\theta_\ell(n_-(h))^{u^{-1}}=\theta_\ell(n_-(h))^u$, so $\theta_\ell(n_-(h))^{u^2-1}=1$. As $\theta$ has $\ell$-power order and $u^2-1\equiv3\pmod\ell$, it follows that $\theta_\ell(n_-(h))=1$. The diagonal matrix $t$ with entries $1+h$ and $(1+h)^{-1}$ lies in $K(h)$, and $tn_+(1)t^{-1}=n_+(1)^{(1+h)^2}$. As $\ord_\ell((1+h)^2-1)=v$, it follows that $\theta_\ell(n_+(1))\in\mu_h$. The character $\beta$ is $\gamma\mapsto\beta_\ell(\gamma_\ell)$, where $\beta_\ell$ is the character $\mat abcd\mapsto e^{2\pi ib/h}$ of $K(h)$ (see a)), and $\beta_\ell(n_+(1))=e^{2\pi i/h}$ and $\beta_\ell(n_-(h))=1$. As $n_+(1)$ and $n_-(h)$ generate $K(h)$, it follows that $\theta=\beta^\kappa$ for a unique $\kappa\in\Z/h\Z$.

c) By \Cref{mx:lem:yang} e), $(E_1^{(B)})^{12B}\in U^1(B)$, so the character of $w=(E_1^{(B)})^{12D}$ on $\G$ has order dividing $h$. It is Galois-compatible by \Cref{lem:GC}. By \Cref{mx:lem:yang} a), the exponent of the leading term of $w$ is
$$12D\cdot\frac{B^2-6B+6}{12B}=DB-6D+\frac6h,$$
so the value of its character at $T$ is $e^{12\pi i/h}=\beta(T)^6$. As a character $\beta^\kappa$ is determined by its value at $T$, the character of $w$ is $\beta^6$. As $6$ is prime to $h$, $\beta$ is the character of a power of $w$.
\end{proof}

\begin{proposition}\label{ch:prop:turns}
Let $\ell\in\{2,3\}$, let $N\geq4$ with $\ell\mid N$, and $h=\ell^{\ord_\ell(N)}$. For a congruence character $\theta$ of $\G_1(N)$ of $\ell$-power order write $\theta(T)=e^{2\pi ix}$ and $\theta(n_-(N))=e^{2\pi iy}$ with $x,y\in\Q/\Z$.
\begin{enumerate}
\item[a)] The character $\theta$ is determined by $(x,y)$.
\item[b)] If $\theta$ is Galois-compatible, then $hx=3y=0$ if $\ell=3$, $2hx=8y=0$ if $\ell=2$ and $4\mid N$, and $8x=8y=0$ and $4x=4y$ if $\ell=2$ and $N\equiv2\pmod4$.
\item[c)] Every pair $(x,y)$ satisfying the conditions of b) is the pair of the character of a signed column product of level $N$ whose character has $\ell$-power order. In particular every Galois-compatible congruence character of $\G_1(N)$ of $\ell$-power order is the character of a signed column product of level $N$.
\end{enumerate}
\end{proposition}
\begin{proof}
a) Let $\theta$ be trivial on $\G(m)$, where $m$ is a multiple of $N$ and of the order of $\theta$. By \Cref{mx:lem:local}, $\theta=\prod_s\theta_s$, with $\theta_s=1$ for the primes $s\neq\ell$ dividing $N$, and $\theta_s=1$ for $s\nmid N$ by \Cref{ro:lem:abSL2} b), as $s\neq\ell$. So $\theta$ is determined by the character $\theta_\ell$ of $G_\ell=K(h)$, which is generated by $n_+(1)$ and $n_-(h)$ by \Cref{mx:lem:localgen}. As $N/h$ is prime to $\ell$, $n_-(h)$ is a power of $n_-(N)$ in $K(h)$, which proves a).

b) For a unit $a\equiv1\pmod h$, the diagonal matrix with entries $a$ and $a^{-1}$ lies in $K(h)$, and conjugating $n_+(1)$ and $n_-(N)$ by it gives $(a^2-1)x=0$ and $(a^{-2}-1)y=0$. For an integer $u$ prime to $m$, $\alpha_u^{-1}n_-(N)\alpha_u=n_-(N)^{u^{-1}}$ in $K(h)$, so compatibility gives $(u^2-1)y=0$. If $\ell=3$, take $a=1+h$ and $u\equiv2\pmod{3^{e_3}}$, which gives $hx=0$ and $3y=0$. If $\ell=2$ and $4\mid h$, take $a=1+h$ and $u\equiv3\pmod{2^{e_2}}$, which gives $2hx=0$ and $8y=0$. If $\ell=2$ and $h=2$, take $a=3$ and $u\equiv3\pmod{2^{e_2}}$, which gives $8x=0$ and $8y=0$. In this case the matrix $g_0=n_-(2)n_+(-1)=\mat1{-1}2{-1}$ satisfies $g_0^2=-I$, and its image lies in $K(2)$, so $\theta_2(g_0)^4=1$. If $y_2$ is defined by $\theta_2(n_-(2))=e^{2\pi iy_2}$, this gives $4y_2=4x$. As $n_-(N)=n_-(2)^{N/2}$, we have $y=(N/2)y_2$, so $4y=(N/2)4x=4x$, as $N/2$ is odd and $8x=0$.

c) Let $E_b=E_b^{(N)}$ for $b\in\mathcal R_N$, and $V_*=V_*^{(N)}$ if $N$ is even. The values of the characters of $E_b$ at $T$ and $n_-(N)$ are $e^{2\pi ix_b}$ and $e^{2\pi iy_b}$ with
$$(x_b,y_b)=\Bigl(\frac{b^2}{2N}-\frac b2+\frac N{12},\ -\frac1{12}\Bigr).$$
The first coordinate is the exponent of the leading term. For the second, \cite[Corollary 2]{Yang}, applied to $n_-(N)=\mat10N1$, gives $E_b\circ n_-(N)=e^{-\pi i/6}E_b$. If $N$ is even, then $V_*^2=E_{N/2}$, as the product expansions show, so the second coordinate $y_*$ of the pair of $V_*$ satisfies $2y_*=-1/12$.

For a signed column product $Y$ whose character has order $\ell^iw$ with $\ell\nmid w$, let $Y'=Y^d$ with $d\equiv1\pmod{\ell^i}$ and $d\equiv0\pmod w$. The character of $Y'$ is the $\ell$-primary component of the character of $Y$, so its pair is the $\ell$-primary part of the pair of $Y$, in the group $(\Q/\Z)^2$.

Let $A$ be the group of the pairs satisfying the conditions of b), and $A_0$ its subgroup of the pairs with $y=0$. By \Cref{lem:GC} and b), the pairs of the functions $Y'$ lie in $A$. So it suffices to find signed column products $Y_1$ and $Y_2$ such that the second coordinate of the pair of $Y_1'$ generates the image of $A$ under $(x,y)\mapsto y$, and the pair of $Y_2'$ generates $A_0$.

Let $\ell=3$, so $N\geq6$ and $3\in\mathcal R_N$. The image of $A$ is $\frac13\Z/\Z$, and $A_0$ is cyclic of order $h$. We take $Y_1=E_1$ and $Y_2=E_1/E_3$, with pairs $(x_1,-1/12)$ and $(x_1-x_3,0)=(1-4/N,0)$. The $3$-primary parts of $-1/12$ and $1-4/N$ have orders $3$ and $h$, as $N-4$ is prime to $3$.

Let $\ell=2$, so $N$ is even and $2\in\mathcal R_N$. The image of $A$ is $\frac18\Z/\Z$, as $(y,y)\in A$ whenever $8y=0$, and $A_0$ is cyclic of order $2h$: it is given by $2hx=0$ if $4\mid N$, and by $4x=0$ if $N\equiv2\pmod4$, in which case $2h=4$. We take $Y_1=V_*$ and $Y_2=E_1/E_2$, with pairs $(x_*,y_*)$ and $(x_1-x_2,0)=((N-3)/(2N),0)$. The $2$-primary parts of $y_*$ and $(N-3)/(2N)$ have orders $8$ and $2h$, as $2y_*=-1/12$ and $N-3$ is odd.

The last statement of c) follows from a) and b).
\end{proof}

\begin{lemma}\label{ch:lem:close}
Let $\ell$ be a prime and $N\geq2$ an integer, with $N\geq4$ if $\ell\in\{2,3\}$ and $\ell\mid N$. Let $f\in A^1_\ell(N)$, and let $u$ be a signed column product of level $N$ whose character on $\G_1(N)$ has $\ell$-power order. Suppose that $f=c\,u\,\kappa^\ell$ with $c\in\Q^\times$ and $\kappa\in\cL_\Q$ an eigenfunction of $\G_1(N)$. Then $f\in U^1(N)\,\cF_1(N)^{\times\ell}$.
\end{lemma}
\begin{proof}
Let $\theta_u$ and $\theta_\kappa$ be the characters of $u$ and $\kappa$. As $f$ is invariant under $\G_1(N)$, we have $\theta_\kappa^\ell=\theta_u^{-1}$, so $\theta_\kappa$ is a congruence character of $\ell$-power order, and it is Galois-compatible by \Cref{lem:GC}. Hence there is a signed column product $u_1$ of level $N$ with character $\theta_\kappa$: if $\ell\nmid N$ we take $u_1=1$ for $\ell\geq5$ (\Cref{ch:lem:away} a)) and a power of $E_1^{(N)}$ for $\ell\in\{2,3\}$ (\Cref{ch:lem:away} b)), and if $\ell\mid N$ we use \Cref{ch:lem:upper} c) for $\ell\geq5$ and \Cref{ch:prop:turns} c) for $\ell\in\{2,3\}$. The function $\kappa/u_1$ is invariant under $\G_1(N)$, and its expansion has rational coefficients and, by invariance under $T$, integral exponents, so $\kappa/u_1\in\cF_1(N)^\times$ by \Cref{prop:model}. The function $u\,u_1^\ell=f/(c\,(\kappa/u_1)^\ell)$ lies in $\cF_1(N)$ and has no zeros and poles on $\HH$, so it lies in $U^1(N)$, and $f=c\,(u\,u_1^\ell)(\kappa/u_1)^\ell$.
\end{proof}

%% file: sections/08_descent.tex
\section{Descent on the curves \texorpdfstring{$X_{1,0}(B;M)$}{X1,0(B;M)}}\label{sec:descent}

In this section we lower the level of a function whose pattern is supported on the multiples of a divisor of the level. \Cref{ds:prop:away} lowers the level at a prime $r\neq\ell$ when the pattern is supported on the multiples of $r$. At $\ell$, \Cref{cy:prop:jump} a) lowers the level up to an explicit eigenfunction factor $w_\ell^i$. When the pattern is supported on the multiples of the full level $N$, \Cref{cy:prop:jump} b) gives a constant times the $\ell$-th power of a congruence eigenfunction.

\subsection{Generation after dilation}

\begin{lemma}\label{tl:lem:group}
Let $B\mid M$, $\G=\GBM BM$, and let $d\geq1$ be a divisor of $B$ such that $\ord_r(B)=\ord_r(M)$ for every prime $r\mid d$. Then
$$H=\delta_d\G\delta_d^{-1}=\left\{\mat uvwy\in\SL_2(\Z):u\equiv y\equiv1\pmod B,\ d\mid v,\ \tfrac Md\mid w\right\},$$
and $H$ and $T$ generate $\GBM{B/d}{M/d}$. In particular $\delta_B\GBM BB\delta_B^{-1}$ and $T$ generate $\SL_2(\Z)$. If $\sigma\in\G_0(M)$ has lower right entry congruent to $1$ modulo $B/d$, then $\delta_d\sigma\delta_d^{-1}\in\GBM{B/d}{M/d}$.
\end{lemma}
\begin{proof}
We have $\delta_d\mat abce\delta_d^{-1}=\mat a{db}{c/d}e$, which gives the description of $H$, and also the last statement, as the upper left entry of $\sigma\in\G_0(M)$ is the inverse of its lower right entry modulo $M$. Let $\G'=\GBM{B/d}{M/d}$ and let $K$ be the group generated by $H$ and $T$. Clearly $K\subseteq\G'$. Let $m=Md$. A matrix congruent to the identity modulo $Md$ satisfies the congruences defining $H$, so $H$ contains $\G(m)$, and so does $K$. It suffices to show that the image of $K$ in $\SL_2(\Z/m\Z)$ contains the image of $\G'$.

The groups $H$ and $\G'$ contain $\G(m)$ and are defined by congruences, so their images in $\SL_2(\Z/m\Z)=\prod_{s\mid m}\SL_2(\Z/s^{e_s}\Z)$ are $\prod_sH_s$ and $\prod_sG'_s$, where $H_s$ and $G'_s$ are defined by the same congruences at the prime $s$. If $s\nmid d$, then $H_s=G'_s$. Let $s\mid d$ and $k=\ord_s(B/d)=\ord_s(M/d)$. Then $G'_s=K(s^k)$ in the notation of \Cref{mx:lem:localgen}, which is generated by $n_+(1)$ and $n_-(s^k)$. The group $H_s$ contains $n_-(s^k)$, and by the Chinese remainder theorem a suitable power of $T$ maps to $n_+(1)$ in $\SL_2(\Z/s^{e_s}\Z)$ and to $1$ in the other factors. So the image of $K$ contains $G'_s$ (embedded as the factor at $s$) for every $s\mid d$, and $\prod_{s\nmid d}H_s=\prod_{s\nmid d}G'_s$, so it contains $\prod_sG'_s$.
\end{proof}

\subsection{Layers}

\begin{lemma}\label{tl:lem:layer}
Let $\ell$ be a prime, $B\mid M$ with $\ord_\ell(B)=\ord_\ell(M)=v\geq1$, $\G=\GBM BM$, and let $0\leq j<v$ and $t=\ell^j$. Let $f\in A'_\ell(\G)$, and suppose that $\pat(f)$ is supported on the multiples of $t$. Then for $k\geq1$ prime to $M$ the entry $\pat(f)_{tk}$ depends only on the class of $k$ in $(\Z/(B/t)\Z)/\{\pm1\}$.
\end{lemma}
\begin{proof}
For $k\geq1$ prime to $M$ the function $\diamondop kf$ lies in $A'_\ell(\G)$, and $\pat(f)_{kn}=\pat(\diamondop kf)_n$ for all $n$ by \Cref{lem:H} b). As $\ell\nmid k$, $\pat(\diamondop kf)$ is supported on the multiples of $t$.

Let $b\in A'_\ell(\G)$ with $\pat(b)$ supported on the multiples of $t$, and let $w\geq1$ be prime to $M$ with $w\equiv\pm1\pmod{B/t}$. We claim that $\pat(\diamondop wb)=\pat(b)$. As $\diamondop w$ depends only on $\pm w\bmod B$, we may replace $w$ by a positive integer congruent to $-w$ modulo $M$, and so we may assume that $w\equiv1\pmod{B/t}$. If $j=0$, then $\sigma_w\in\G$, so $\diamondop wb=b$. Let $j\geq1$ and $R(z)=b(z/t)$. By \Cref{tl:lem:group}, $\GBM{B/t}{M/t}$ is generated by $\delta_t\G\delta_t^{-1}$ and $T$, so by \Cref{ro:lem:dilate} (with $d=t$), applied to the invariant function $b$, the function $(R\circ\gamma)/R$ lies in $\cL^{\times\ell}$ for every $\gamma\in\GBM{B/t}{M/t}$, and in particular for $\gamma=\delta_t\sigma_w\delta_t^{-1}$ (\Cref{tl:lem:group}). As $R\circ\delta_t\sigma_w\delta_t^{-1}=(b\circ\sigma_w)(z/t)$, it follows that $\diamondop wb/b=(b\circ\sigma_w)/b\in\cL^{\times\ell}$. As $\diamondop wb$ and $b$ have rational expansions, \Cref{lem:Z} applied to $\diamondop wb/b$ gives $\pat(\diamondop wb)=\pat(b)$, proving the claim.

Now let $k_1,k_2\geq1$ be prime to $M$ with $k_1\equiv\pm k_2\pmod{B/t}$, and let $w\geq1$ with $w\equiv k_1k_2^{-1}\pmod M$. Then $w\equiv\pm1\pmod{B/t}$, and the claim applied to $b=\diamondop{k_2}f$ gives $\pat(\diamondop{k_1}f)=\pat(\diamondop{k_2}f)$, as $\diamondop w\diamondop{k_2}=\diamondop{k_1}$. Evaluating at $t$ gives $\pat(f)_{tk_1}=\pat(f)_{tk_2}$.
\end{proof}

\subsection{Kummer descent}

\begin{lemma}\label{ds:lem:finite}
Let $E/E_0$ be a finite Galois extension of fields of characteristic $0$ with group $G$, let $\ell$ be a prime with $\mu_\ell\subseteq E_0$, and let $R\in E^\times$ be such that $s(R)/R\in E^{\times\ell}$ for every $s\in G$.
\begin{enumerate}
\item[a)] For $s\in G$ choose $a_s\in E^\times$ with $a_s^\ell=s(R)/R$. Then $\omega(s,t)=a_s\,s(a_t)/a_{st}$ is a $2$-cocycle of $G$ with values in $\mu_\ell$, with the trivial action, and its class $o(R)\in H^2(G,\mu_\ell)$ does not depend on the choice of the $a_s$, and does not change if $R$ is multiplied by an element of $E^{\times\ell}$. If $R'$ is another such element, then $o(RR')=o(R)o(R')$.
\item[b)] We have $o(R)=1$ if and only if $R=R_0b^\ell$ with $R_0\in E_0^\times$ and $b\in E^\times$.
\item[c)] If $o(R)=1$ and $\Hom(G,\mu_\ell)=1$, then the class of $R_0$ in $E_0^\times/E_0^{\times\ell}$ in b) is unique.
\end{enumerate}
\end{lemma}
\begin{proof}
a) We have $\omega(s,t)^\ell=\frac{s(R)}R\cdot\frac{st(R)}{s(R)}\cdot\frac R{st(R)}=1$. The function $\omega$ is the coboundary of the $1$-cochain $s\mapsto a_s$ with values in $E^\times$, so it is a $2$-cocycle, with values in $\mu_\ell\subseteq E_0$, on which $G$ acts trivially. Other choices $a_s\zeta_s$ with $\zeta_s\in\mu_\ell$ change $\omega$ by the coboundary of $s\mapsto\zeta_s$. Replacing $R$ by $Rv^\ell$ we may replace $a_s$ by $a_s\,s(v)/v$, which does not change $\omega$. For $RR'$ we may take the roots $a_sa'_s$.

b) If $R=R_0b^\ell$, we may take $a_s=s(b)/b$, and then $\omega=1$. Conversely, if $o(R)=1$, then after multiplying the $a_s$ by suitable elements of $\mu_\ell$ we have $\omega=1$, so $s\mapsto a_s$ is a $1$-cocycle with values in $E^\times$. By Hilbert's theorem 90, $a_s=s(b)/b$ with $b\in E^\times$, and then $s(R/b^\ell)=R/b^\ell$ for all $s$, so $R_0=R/b^\ell\in E_0^\times$.

c) If $R_0b^\ell=R'_0b'^\ell$ with $R_0,R'_0\in E_0^\times$, then $x=b'/b$ satisfies $x^\ell=R_0/R'_0\in E_0^\times$, so $s\mapsto s(x)/x$ is a homomorphism $G\to\mu_\ell$. It is trivial, so $x\in E_0^\times$ and $R_0$ and $R'_0$ have the same class.
\end{proof}

\subsection{Descent at a prime \texorpdfstring{$r\neq\ell$}{r different from l}}

\begin{lemma}\label{ds:lem:coh}
Let $\ell\neq r$ be primes, $e\geq1$, and $A\mid C$ with $\ord_r(A)=\ord_r(C)=e-1$. If $\ell=2$, assume that $A\geq3$. Let $\Lambda=\GBM AC$, let $S$ be the image of $\Lambda$ in $\SL_2(\Z/r^e\Z)$, $Z$ the image of $\Lambda\cap\{\pm I\}$ in $S$, and $G=S/Z$. Then $H^1(G,\mu_\ell)=H^2(G,\mu_\ell)=0$ for the trivial action. If $e\geq2$, then $S$ is an $r$-group, and if $e=1$, then $S=\SL_2(\F_r)$.
\end{lemma}
\begin{proof}
As $\Lambda$ contains $\G(C)$, the image of $\Lambda$ in $\SL_2(\Z/r^e\Z)$ is the factor at $r$ of its image modulo $\lcm(C,r^e)$, which is described in \Cref{mx:lem:local} a). If $e\geq2$, it is contained in the group of matrices that are congruent to an upper triangular unipotent matrix modulo $r$, which is an $r$-group, so $S$ and $G$ are $r$-groups. Hence $H^i(G,\mu_\ell)=0$ for $i\geq1$, as these groups are killed by $\#G$ and by $\ell$.

Let $e=1$, so $S=\SL_2(\F_r)$. By \Cref{mx:lem:localgen}, $S$ is generated by two elements of order $r$, so its abelianization is an $r$-group and $\Hom(S,\mu_\ell)=0$. As $H_2(\SL_2(\F_r),\Z)=0$ by \Cref{thm:beyl}, and $\mathrm{Ext}(S^{\mathrm{ab}},\mu_\ell)=0$ as the abelianization $S^{\mathrm{ab}}$ is an $r$-group, the universal coefficient theorem gives $H^2(S,\mu_\ell)=0$. If $Z=1$ we are done. Otherwise $-I\in\Lambda$ and $r$ is odd, so $Z$ has order $2$, and $\ell$ is odd, as $-I\notin\Lambda$ if $A\geq3$. In the exact sequence
$$0\to H^1(G,\mu_\ell)\to H^1(S,\mu_\ell)\to H^1(Z,\mu_\ell)\to H^2(G,\mu_\ell)\to H^2(S,\mu_\ell)$$
we have $H^1(Z,\mu_\ell)=\Hom(\Z/2\Z,\mu_\ell)=0$, which gives the claim.
\end{proof}

\begin{proposition}\label{ds:prop:away}
Let $\ell$ be a prime, $B\mid M$, $\G=\GBM BM$, and let $r\neq\ell$ be a prime with $\ord_r(B)=\ord_r(M)=e\geq1$. Put $\Lambda=\GBM{B/r}{M/r}$, and if $\ell=2$ assume that $B/r\geq3$. Let $g\in A_\ell(\G)$ be such that $\pat(g)$ is supported on the multiples of $r$. Then
$$g(z)=c\,f_1(rz)\,k(z)^\ell\qquad\text{with }c\in\Q^\times,\ f_1\in A_\ell(\Lambda),\ k\in\cF_\G^\times,$$
and $\pat(g)=B_r\pat(f_1)$.
\end{proposition}
\begin{proof}
Let $H=\delta_r\G\delta_r^{-1}$ and $R(z)=g(z/r)$, which is invariant under $H$ and has an expansion in $\Q((q^{1/r}))$. By \Cref{lem:roots} with $d=r$, $g(z+1/r)/g(z)=\Psi(z)^\ell$ with $\Psi\in\cL$, so $w=\Psi(z/r)$, which lies in $\cL$ by \Cref{ro:lem:root} a), satisfies $w^\ell=(R\circ T)/R$. By \Cref{tl:lem:group}, $H$ and $T$ generate $\Lambda$. Let $K_0=\Lambda\cap\G(r^e)$, a normal subgroup of $\Lambda$. It is contained in $H$: a matrix in $K_0$ has diagonal entries congruent to $1$ modulo $B/r$ and modulo $r^e$, hence modulo $B$, and its upper right entry is divisible by $r$. Let $m$ be a multiple of $Mr\ell$ with $R,w\in\cL_m$, and let $K_m\subseteq H_m\subseteq\Lambda_m$ be the images of $K_0\subseteq H\subseteq\Lambda$ in $\SL_2(\Z/m\Z)/\{\pm1\}$. Put $E=\cL_m^{K_m}$, $E_0=\cL_m^{\Lambda_m}=\Qbar\cF_\Lambda$ (\Cref{prop:model} b)) and $G=\Lambda_m/K_m$.

We show that $w\in E$. As $K_0\subseteq H$ is normal in $\Lambda$, $K_0$ fixes $R$ and $R\circ T$, so $w\circ\kappa=\chi(\kappa)w$ for $\kappa\in K_0$, with $\chi\colon K_0\to\mu_\ell$ a homomorphism, trivial on $\G(m)$. The image of $K_0$ in $\SL_2(\Z/m\Z)$ is the product of the factors $\Lambda_s$ of the image of $\Lambda$ (\Cref{mx:lem:local}) at the primes $s\neq r$, and of the kernel of $\SL_2(\Z/r^{e_r}\Z)\to\SL_2(\Z/r^e\Z)$, which is an $r$-group. So $\chi$ is a product of characters of the factors $\Lambda_s$, $s\neq r$, and conjugation by $\lambda\in\Lambda$ acts on each of these factors by an inner automorphism. Hence $\chi(\lambda\kappa\lambda^{-1})=\chi(\kappa)$, and every $w\circ T^i$ satisfies $(w\circ T^i)\circ\kappa=\chi(\kappa)\,w\circ T^i$. The product $P=\prod_{i=0}^{r-1}w\circ T^i$ has $\ell$-th power $(R\circ T^r)/R=1$, as $T^r=\delta_rT\delta_r^{-1}\in H$. So $P$ is a constant, and $\chi^r=1$. As $\chi$ has values in $\mu_\ell$ and $r\neq\ell$, $\chi=1$ and $w\in E$.

So the class of $R$ in $E^\times/E^{\times\ell}$ is fixed by $H_m$ and by the image of $T$, hence by $G$. The group $G$ is the quotient of the image $S$ of $\Lambda$ in $\SL_2(\Z/r^e\Z)$ by the image of $\Lambda\cap\{\pm I\}$, as $\G(m)\subseteq K_0$. By \Cref{ds:lem:coh}, applied with $A=B/r$ and $C=M/r$, $H^1(G,\mu_\ell)=H^2(G,\mu_\ell)=0$. By \Cref{ds:lem:finite} b) and c), $R=R_0b^\ell$ with $R_0\in E_0^\times$ and $b\in E^\times$, and the class of $R_0$ in $E_0^\times/E_0^{\times\ell}$ is unique. An element $\tau\in G_\Q$ preserves $\Lambda_m$ and $K_m$ by \eqref{eq:recip}, so it preserves $E$ and $E_0$, and it fixes $R$, as $R$ has rational coefficients. By uniqueness, $\tau(R_0)/R_0\in E_0^{\times\ell}$. By \Cref{lem:ratclass} there is $f_1\in\cF_\Lambda^\times$ in the class of $R_0$, and $R=f_1b^\ell$ with $b\in E^\times$.

For $s\in H_m$ we have $s(b)^\ell=s(R/f_1)=R/f_1=b^\ell$, so $s\mapsto s(b)/b$ is a homomorphism from $H_m/K_m$ to $\mu_\ell$. The image of $H$ in $\SL_2(\F_r)$ consists of lower triangular unipotent matrices, so the image of $H$ in $S$, and hence $H_m/K_m$, is an $r$-group. So $b$ is invariant under $H$. As $\ord_z(f_1)=\ord_z(R)-\ell\ord_z(b)$ and $\ord_z(R)=\ord_{z/r}(g)$, we have $f_1\in A_\ell(\Lambda)$. The function $k_1(z)=b(rz)$ is invariant under $\G$, and $g(z)=f_1(rz)k_1(z)^\ell$. As $k_1\in\Qbar\cF_\G$ (\Cref{prop:model} b)) and $k_1^\ell=g/f_1(rz)$ has rational coefficients, $k=k_1/\lc(k_1)$ lies in $\cF_\G$ by \Cref{lem:lc} and \Cref{prop:model} b), and $c=\lc(k_1)^\ell=\lc(g)/\lc(f_1)\in\Q^\times$. Finally $\pat(g)=\pat(f_1(rz))=B_r\pat(f_1)$ by \Cref{lem:ops} a).
\end{proof}

\subsection{Descent at the prime \texorpdfstring{$\ell$}{l}}
If $\ell\in\{2,3\}$, the obstruction of \Cref{ds:lem:finite} need not vanish at a fixed level, and we pass to higher levels.

\begin{lemma}\label{cy:lem:profinite}
Let $\ell$ be a prime and let $\Lambda=\SL_2(\Z)$ and $C=1$, or $\Lambda=\GBM DC$ with $D\mid C$, $\rad(D)=\rad(C)$, $D\geq3$ and $\ell\nmid D$. For a multiple $m$ of $C$ let $G_m$ be the image of $\Lambda$ in $\SL_2(\Z/m\Z)/\{\pm1\}$, and let $\mathcal D_\ell=\Q_\ell/\Z_\ell$, with the trivial action of $G_m$. Then for every multiple $m$ of $C$ and every $x\in H^2(G_m,\mathcal D_\ell)$ there is a multiple $m'$ of $m$ such that the inflation of $x$ to $G_{m'}$ is $0$.
\end{lemma}
\begin{proof}
For a finite group $P$, the group $H^2(P,\mathcal D_\ell)\simeq\Hom(H_2(P,\Z),\mathcal D_\ell)$ (see the remark after \Cref{thm:beyl}) is a finite $\ell$-group. By \Cref{thm:beyl}, for every $n\geq1$ we have $H^2(\SL_2(\Z/n\Z),\mathcal D_\ell)=0$ if $4\nmid n$, and the inflation map $H^2(\SL_2(\Z/n\Z),\mathcal D_\ell)\to H^2(\SL_2(\Z/2n\Z),\mathcal D_\ell)$ is zero.

For a multiple $m$ of $C$ let $A_m$ be the image of $\Lambda$ in $\SL_2(\Z/m\Z)$, and write $m=m_Cn$, where every prime divisor of $m_C$ divides $C$ and $\gcd(n,C)=1$. By \Cref{mx:lem:local}, $A_m=P_m\times\SL_2(\Z/n\Z)$, where $P_m$ is a product of $s$-groups for primes $s\mid C$, so $\ell\nmid|P_m|$. The restriction map $H^2(A_m,\mathcal D_\ell)\to H^2(\SL_2(\Z/n\Z),\mathcal D_\ell)$ is injective, as its composition with the corestriction is multiplication by $|P_m|$, and it is surjective, as the inclusion of $\SL_2(\Z/n\Z)$ is a section of the projection $A_m\to\SL_2(\Z/n\Z)$. If $4\nmid n$, it follows that $H^2(A_m,\mathcal D_\ell)=0$. If $4\mid n$, then $C$ is odd, so $A_{2m}=P_m\times\SL_2(\Z/2n\Z)$, and the inflation map $H^2(A_m,\mathcal D_\ell)\to H^2(A_{2m},\mathcal D_\ell)$ is zero. In both cases the inflation of every class from $A_m$ to $A_{2m}$ is zero.

If $\Lambda=\GBM DC$, then $-I\notin\Lambda$ as $D\geq3$, so $G_m=A_m$, and we can take $m'=2m$. Let $\Lambda=\SL_2(\Z)$, and let $m$ be a multiple of $4$. The exact sequence
$$H^1(A_m,\mathcal D_\ell)\to H^1(\{\pm1\},\mathcal D_\ell)\to H^2(G_m,\mathcal D_\ell)\to H^2(A_m,\mathcal D_\ell)$$
for the central subgroup $\{\pm1\}$ of $A_m=\SL_2(\Z/m\Z)$, and the fact that the first map is surjective (for $\ell$ odd the middle group is zero, and for $\ell=2$ the character $\psi_2$ of $\SL_2(\Z/m\Z)$ satisfies $\psi_2(-I)=-1$), show that the inflation $H^2(G_m,\mathcal D_\ell)\to H^2(A_m,\mathcal D_\ell)$ is injective, also with $2m$ in place of $m$. Let $x\in H^2(G_m,\mathcal D_\ell)$, and let $x'$ be its inflation to $G_{2m}$. The inflation of $x'$ to $A_{2m}$ is the inflation to $A_{2m}$ of the inflation of $x$ to $A_m$, which is zero. So $x'=0$. As every multiple of $C=1$ divides a multiple of $4$, this proves the lemma.
\end{proof}

\begin{lemma}\label{cy:lem:obstruction}
Let $\ell$ be a prime, and let either $\Lambda=\SL_2(\Z)$, $w_2=\gamma_3$ and $w_3=\gamma_2$, or $\Lambda=\GBM DC$ with $D\mid C$, $\rad(D)=\rad(C)$, $D\geq3$ and $\ell\nmid D$, and $w_2=(E_1^{(D)})^{3D}$, $w_3=(E_1^{(D)})^{4D}$. If $\ell\geq5$, put $w_\ell=1$.
\begin{enumerate}
\item[a)] The function $w_\ell\in\cL_\Q$ is an eigenfunction of $\Lambda$, and its character generates the group of congruence characters of $\Lambda$ of $\ell$-power order that are trivial on $\Lambda\cap\{\pm I\}$. This group is trivial if $\ell\geq5$. If $\ell\in\{2,3\}$, it is cyclic of order $\ell$ if $\Lambda=\SL_2(\Z)$, and of order $4$ if $\ell=2$, resp. $3$ if $\ell=3$, in the other case. Each of its elements is determined by its value at $T$.
\item[b)] Let $b\in\cL^\times$ be such that $(b\circ\gamma)/b\in\cL^{\times\ell}$ for every $\gamma\in\Lambda$. Then there are $0\leq i<\ell$, $f_0\in(\Qbar\cF_\Lambda)^\times$ and $k\in\cL^\times$ with $b=w_\ell^if_0k^\ell$.
\end{enumerate}
\end{lemma}
\begin{proof}
a) By \Cref{ch:lem:away} a), applied with $B=M=1$ if $\Lambda=\SL_2(\Z)$ and with $B=D$ and $M=C$ in the other case, every congruence character of $\Lambda$ of $\ell$-power order is the restriction of a power of $\psi_2$ if $\ell=2$, of a power of $\chi_3$ if $\ell=3$, and it is trivial if $\ell\geq5$. This proves a) if $\ell\geq5$, as then $w_\ell=1$. Let $\ell\in\{2,3\}$ and $\Lambda=\SL_2(\Z)$. As $\psi_2(-I)=-1$ and $\chi_3(-I)=1$, the characters trivial on $-I$ are the powers of $\psi_2^2=\sgn$, resp. of $\chi_3$, and these are the characters of the powers of $\gamma_3$, resp. $\gamma_2$, by \Cref{lem:invchar} a). In the other case $-I\notin\Lambda$, and by \Cref{ch:lem:away} the group is generated by the restriction of $\psi_2$, of order $4$, resp. of $\chi_3$, of order $3$. The function $(E_1^{(D)})^{12D}$ is invariant under $\Lambda$ by \Cref{mx:lem:yang} e), so the character of $E_1^{(D)}$ has order dividing $12D$, and its value at $T$ is $e^{2\pi it_D}$ with $t_D=\frac1{2D}-\frac12+\frac D{12}$ (\Cref{mx:lem:yang} a)). If $\ell=2$, then $D$ is odd and $3Dt_D=\frac32(1-D)+\frac{D^2}4\equiv\frac14\pmod1$, so the character of $w_2$ has order dividing $4$ and its value at $T$ has order $4$. If $\ell=3$, then $3\nmid D$ and $4Dt_D=2-2D+\frac{D^2}3\equiv\frac13\pmod1$, so the character of $w_3$ has order dividing $3$ and its value at $T$ has order $3$. In both cases the characters are determined by their values at $T$, as the generators have values of maximal order at $T$.

b) Let $m_0$ be a multiple of $C$ such that $b,w_\ell\in\cL_{m_0}$. The function $\gamma\mapsto(b\circ\gamma)/b$ on $\Lambda$ takes finitely many values, and we choose an $\ell$-th root in $\cL$ of each of them. Let $m_1$ be a multiple of $m_0$ such that all these roots lie in $\cL_{m_1}$. For every multiple $m$ of $m_1$, the class of $b$ in $\cL_m^\times/\cL_m^{\times\ell}$ is fixed by $G_m$, the image of $\Lambda$ in $\SL_2(\Z/m\Z)/\{\pm1\}=\Gal(\cL_m/\Qbar(j))$, and \Cref{ds:lem:finite} gives a class $o_m(b)\in H^2(G_m,\mu_\ell)$, computed with the chosen roots. If $m\mid m'$, then $o_{m'}(b)$ is the inflation of $o_m(b)$.

For a character $\chi\colon G_m\to\mu_{\ell^\infty}$ let $\partial\chi\in H^2(G_m,\mu_\ell)$ be the class of $(s,t)\mapsto\tilde\chi(s)\tilde\chi(t)/\tilde\chi(st)$, where $\tilde\chi(s)$ is an $\ell$-th root of $\chi(s)$. This is the connecting homomorphism of the sequence $1\to\mu_\ell\to\mu_{\ell^\infty}\xrightarrow{\ \ell\ }\mu_{\ell^\infty}\to1$, so the kernel of $H^2(G_m,\mu_\ell)\to H^2(G_m,\mu_{\ell^\infty})$ is $\partial\Hom(G_m,\mu_{\ell^\infty})$, and $\partial(\chi^\ell)=1$. For $s\in G_m$ we have $s(w_\ell)=\chi_w(s)w_\ell$, where $\chi_w$ is a character of $G_m$ that corresponds to the inverse of the character of $w_\ell$, and taking $a_s=\tilde\chi_w(s)$ in \Cref{ds:lem:finite} shows that $o_m(w_\ell)=\partial\chi_w$.

By \Cref{cy:lem:profinite}, with $\mathcal D_\ell\simeq\mu_{\ell^\infty}$, there is a multiple $m$ of $m_1$ such that the image of $o_m(b)$ in $H^2(G_m,\mu_{\ell^\infty})$ is zero. So $o_m(b)=\partial\chi$ for a character $\chi$ of $G_m$ of $\ell$-power order. Composed with $\Lambda\to G_m$, $\chi$ is a congruence character of $\Lambda$ of $\ell$-power order that is trivial on $\Lambda\cap\{\pm I\}$, so by a), $\chi=\chi_w^{i'}$ for some integer $i'$. Let $0\leq i<\ell$ with $i\equiv i'\pmod\ell$. Then $o_m(bw_\ell^{-i})=\partial(\chi_w^{i'-i})=1$, and by \Cref{ds:lem:finite} b), $bw_\ell^{-i}=f_0k^\ell$ with $f_0\in(\cL_m^{G_m})^\times=(\Qbar\cF_\Lambda)^\times$ and $k\in\cL_m^\times$.
\end{proof}

\begin{proposition}\label{cy:prop:jump}
Let $\ell$ be a prime.
\begin{enumerate}
\item[a)] Let $h=\ell^v$ with $v\geq1$, $D\geq3$ prime to $\ell$, $C=D\rad(D)$, $\G=\GBM{hD}{hC}$ and $\Lambda=\GBM DC$, and let $w_\ell$ be as in \Cref{cy:lem:obstruction} for this $\Lambda$. Let $g\in A_\ell(\G)$ be such that $\pat(g)$ is supported on the multiples of $h$. Then
$$g(z)=c\,(w_\ell^if_*)(hz)\,\kappa(z)^\ell,\qquad\pat(g)=B_h\pat(w_\ell^if_*),$$
with $c\in\Q^\times$, $0\leq i<\ell$, $f_*\in A_\ell(\Lambda)$, and $\kappa\in\cL_\Q$ an eigenfunction of $\G$ with $\lc(\kappa)=1$.
\item[b)] Let $N\geq4$, and let $g=fu$ with $f\in A^1_\ell(N)$ and $u\in\mathcal V$ an eigenfunction of $\G_1(N)$. Suppose that $\pat(g)$ is supported on the multiples of $N$. Then $g=c\,\kappa^\ell$ with $c\in\Q^\times$ and $\kappa\in\cL_\Q$ an eigenfunction of $\G_1(N)$ with $\lc(\kappa)=1$.
\end{enumerate}
\end{proposition}
\begin{proof}
We treat a) and b) together, with $t=h$, $\G$ and $\Lambda$ as in a), and with $t=N$, $\G=\G_1(N)$ and $\Lambda=\SL_2(\Z)$ in b). Let $b(z)=g(z/t)$ and $H=\delta_t\G\delta_t^{-1}$. By \Cref{tl:lem:group}, $\Lambda$ is generated by $H$ and $T$, so $(b\circ\gamma)/b\in\cL^{\times\ell}$ for every $\gamma\in\Lambda$ by \Cref{ro:lem:dilate} (with $d=t$). By \Cref{cy:lem:obstruction} b), $b=w_\ell^if_0k^\ell$ with $f_0\in(\Qbar\cF_\Lambda)^\times$ and $k\in\cL^\times$.

Let $\tau\in G_\Q$ and $x_\tau=k/\tau(k)\in\cL^\times$. As $b$ and $w_\ell$ have rational expansions, $x_\tau^\ell=\tau(f_0)/f_0$, which lies in $\Qbar\cF_\Lambda$ and is therefore invariant under $\Lambda$. So $x_\tau$ is an eigenfunction of $\Lambda$ whose character has values in $\mu_\ell$ and is trivial on $\Lambda\cap\{\pm I\}$. The expansions of $k$ and $\tau(k)$ have the same leading exponent, so the expansion of $x_\tau$ has a nonzero constant term and no terms of negative order. As $x_\tau\circ T$ has the same constant term, the character of $x_\tau$ is trivial at $T$. By \Cref{cy:lem:obstruction} a), this character is trivial, so $x_\tau\in\Qbar\cF_\Lambda$ by \Cref{prop:model} b). By \Cref{lem:ratclass}, $f_0=f_*k_1^\ell$ with $f_*\in\cF_\Lambda^\times$ and $k_1\in(\Qbar\cF_\Lambda)^\times$. Hence
$$g(z)=(w_\ell^if_*)(tz)\,\kappa_1(z)^\ell,\qquad\kappa_1(z)=(k_1k)(tz)\in\cL.$$
For $\gamma\in\G$ we have $\delta_t\gamma\delta_t^{-1}\in H\subseteq\Lambda$, so $(w_\ell^if_*)(tz)$ is an eigenfunction of $\G$, and so is $\kappa_1$, as its $\ell$-th power is. Let $\kappa=\kappa_1/\lc(\kappa_1)$ and $c=\lc(\kappa_1)^\ell=\lc(g)/\lc(f_*)\in\Q^\times$. As $\kappa_1^\ell=g/(w_\ell^if_*)(tz)$ has rational coefficients, $\kappa\in\cL_\Q$ by \Cref{lem:lc}.

a) As $w_\ell$ has no zeros and poles on $\HH$, $\ord_{tz}(f_*)=\ord_z(g)-\ell\ord_z(\kappa)$ is divisible by $\ell$, so $f_*\in A_\ell(\Lambda)$. By \Cref{lem:Z}, applied to $g/(w_\ell^if_*)(hz)$, and by \Cref{lem:ops} a) and \Cref{lem:formal}, $\pat(g)=B_h\pat(w_\ell^if_*)$.

b) Here $f_*\in\Q(j)$. As $g(z)=(w_\ell^if_*)(Nz)\kappa_1(z)^\ell$ and the orders of $g$ on $\HH$ are divisible by $\ell$, so are the orders of $w_\ell^if_*$ on $\HH$. If $\ell\geq5$, then $w_\ell=1$. Let $\ell\in\{2,3\}$, $x_2=1728$ and $x_3=0$. By \Cref{lem:gammas}, the function $w_\ell$ is holomorphic on $\HH$ and its zeros on $\HH$ are simple. As $w_\ell^\ell=j-x_\ell$, these zeros are the points of $\HH$ above $x_\ell$. At such a point $z_0$ the order of $f_*$ is $\ell\ord_{x_\ell}(f_*)$, where $\ord_{x_\ell}$ is the order at $j=x_\ell$ of the rational function $f_*$ of $j$. So $\ell$ divides the order $i+\ell\ord_{x_\ell}(f_*)$ of $w_\ell^if_*$ at $z_0$, and $i=0$. So in every case $f_*\in A_\ell(1)$, and by \Cref{lem:level1}, together with $j=\gamma_2^3$ and $j-1728=\gamma_3^2$ (\Cref{lem:gammas}), $f_*=c_1F^\ell$ with $c_1\in\Q^\times$ and $F\in\cL$. Hence $g=c_1\bigl(F(Nz)\kappa_1(z)\bigr)^\ell$, where $F(Nz)\in\cL$ by \Cref{ro:lem:root} a). Let $\kappa$ be $F(Nz)\kappa_1(z)$ divided by its leading coefficient. Then $g=c\,\kappa^\ell$ with $c=\lc(g)\in\Q^\times$, and as before $\kappa\in\cL_\Q$ is an eigenfunction of $\G_1(N)$, as its $\ell$-th power is.
\end{proof}

%% file: sections/09_J1_l5.tex
\section{The group \texorpdfstring{$A^1_\ell(N)$}{A1(N)}}\label{sec:j1l5}

\begin{theorem}\label{thm:j1N}
Let $\ell$ be a prime and $N\geq5$ an integer. Then
$$A^1_\ell(N)=U^1(N)\,\cF_1(N)^{\times\ell}.$$
\end{theorem}

We prove \Cref{thm:j1N} at the end of this section. Let $f\in A^1_\ell(N)$. For every prime $m\geq5$ not dividing $N\ell$, an induction shows that at the indices prime to $m$ the pattern of $f$ agrees with a signed pattern of level $Nm$ (\Cref{dm:prop:marked}). Two such primes show that the pattern of $f$ agrees with the pattern of a signed column product $Y$ of level $N$ away from the multiples of $N$, and the descent of \Cref{cy:prop:jump} b) applies to $f/Y$. In the induction, a set $I$ of primes containing $m$ has been depleted, and we induct on the number of prime factors of the prime-to-$\ell$ part $D$ of the level that are not in $I$, counted with multiplicity. At a prime $r\notin I$ we deplete at $r$, remove a signed column product, and descend to the level $B/r$ by \Cref{ds:prop:away}. In the base case, where $I$ contains all the prime divisors of $D$, \Cref{at:lem:layers} peels off the layers $\ell^j$, \Cref{cy:prop:jump} a) descends along $z\mapsto hz$, and \Cref{lem:H} applies at the level $D$. The prime $m$ stays in $I$: it divides $B/r$, so the hypothesis $B/r\geq3$ of \Cref{ds:prop:away} at $\ell=2$ is automatic, and it makes $D_IY$ invariant for every signed column product $Y$ with $\ell$-primary character (\Cref{mx:lem:depletion} b)). We use the integers $d_I$, the operators $P_I$ and the $I$-depleted patterns of \Cref{lem:Idepleted}, the depletions $D_I$ of \Cref{sec:patterns} and \Cref{mx:ss:depletion}, and the signed patterns and signed column products of level $B$ of \Cref{mx:ss:columns}.

\begin{lemma}\label{aw:lem:lift}
Let $\ell$ be a prime, $h=\ell^v$ with $v\geq0$, $D\geq2$ an integer prime to $\ell$, $B=hD$, and $I$ the set of prime divisors of $D$. Let $0\leq j\leq v$ and $t=\ell^j$. Let $\mathcal K$ be the set of integers $k\geq1$ prime to $D$ if $j=v$, and prime to $\ell D$ if $j<v$. Let $e\in\Pat$ be $I$-depleted and supported on the multiples of $t$, and suppose that for $k\in\mathcal K$ the entry $e_{tk}$ depends only on the class of $\pm k$ modulo $B/t$. Then there is a signed pattern $c$ of level $B$ such that $e=P_Ic$ if $j=v$, and such that $e-P_Ic$ is supported on the multiples of $\ell t$ if $j<v$.
\end{lemma}
\begin{proof}
In both cases $\mathcal K$ is the set of integers $k\geq1$ with $\gcd(k,B/t)=1$, so the integers $tk$ with $k\in\mathcal K$ are the integers $n\geq1$ with $\gcd(n,B)=t$. Let $c\in\Pat$ with $c_n=e_n/d_I$ if $\gcd(n,B)=t$ and $c_n=0$ otherwise. By the hypothesis on $e$, $c_n$ depends only on the class of $\pm n$ modulo $B$, and as $t<B$, $c_n=0$ if $B\mid n$. So $c$ is a signed pattern of level $B$.

Let $n$ be prime to $d_I$, so $n$ is prime to $D$. By \Cref{lem:Idepleted} b), $(P_Ic)_n=d_I\,c_n$. If $n=tk$ with $k\in\mathcal K$, this is $e_n$. If $t\nmid n$, then $(P_Ic)_n=0=e_n$. So $x=e-P_Ic$ vanishes at $n$, unless $j<v$ and $\ell t\mid n$. The pattern $x$ is $I$-depleted, and for $n=k\prod_{r\in I}r^{i_r}$ with $k$ prime to $d_I$ the entry $x_n$ is a multiple of $x_k$ by \Cref{lem:Idepleted} a), and $\ell t\mid n$ if and only if $\ell t\mid k$. Hence $x=0$ if $j=v$, and $x$ is supported on the multiples of $\ell t$ if $j<v$.
\end{proof}

\begin{lemma}[Lower layers]\label{at:lem:layers}
Let $\ell$ be a prime, $h=\ell^v$ with $v\geq1$, $D\geq2$ an integer prime to $\ell$, $B=hD$, $I$ the set of prime divisors of $D$, $M=Bd_I$ and $\G=\GBM BM$. Let $f\in A_\ell(\G)$ be $I$-depleted. Then there is a signed column product $Y$ of level $B$ whose character on $\G_1(B)$ has $\ell$-power order such that $f/D_IY$ lies in $A_\ell(\G)$ and its pattern $\pat(f)-P_I\pat(Y)$ is supported on the multiples of $h$.
\end{lemma}

\begin{proof}
As $B\geq4$, the group $\G\subseteq\G_1(B)$ has no elliptic elements, so $A_\ell(\G)=A'_\ell(\G)$. If $Y'$ is a signed column product of level $B$ whose character has $\ell$-power order, then $D_IY'$ is invariant under $\G$ by \Cref{mx:lem:depletion} b), as $I\neq\emptyset$, and its pattern is $P_I\pat(Y')$ by \Cref{mx:lem:depletion} c). It has no zeros or poles on $\HH$, so it lies in $U(\G)$. For $0\leq j\leq v$ we construct signed column products $Y_j$ of level $B$ whose characters have $\ell$-power order such that the pattern of $f_j=f/D_IY_j\in A_\ell(\G)$, which is $\pat(f)-P_I\pat(Y_j)$, is supported on the multiples of $\ell^j$. Then $Y=Y_v$ proves the lemma. Put $Y_0=1$.

Let $0\leq j<v$ and $e=\pat(f_j)$. Then $e$ is $I$-depleted, and as $\ell^v\,\|\,B$ and $\ell^v\,\|\,M$, \Cref{tl:lem:layer} shows that $e_{\ell^jk}$ depends only on the class of $\pm k$ modulo $B/\ell^j$, for $k$ prime to $M$. By \Cref{aw:lem:lift} (with $t=\ell^j$), there is a signed pattern $c$ of level $B$ such that $e-P_Ic$ is supported on the multiples of $\ell^{j+1}$. By \Cref{mx:lem:realize} there is a signed column product $Y'$ of level $B$ with $\pat(Y')=c$ whose character has $\ell$-power order. Put $Y_{j+1}=Y_jY'$. Then $f_{j+1}=f_j/D_IY'$, and its pattern $e-P_Ic$ is supported on the multiples of $\ell^{j+1}$.
\end{proof}

\begin{lemma}\label{dm:lem:base}
Let $\ell$ be a prime, $h$ a power of $\ell$ $($we allow $h=1)$, $D$ an integer prime to $\ell$ divisible by a prime $m\geq5$, $B=hD$, $I$ the set of prime divisors of $D$, and $f\in A_\ell(\GBM B{Bd_I})$ $I$-depleted. Then $\pat(f)=P_Ic$ for a signed pattern $c$ of level $B$.
\end{lemma}

\begin{proof}
Put $\G=\GBM B{Bd_I}$. As $B\geq5$, $\G$ has no elliptic elements, so $f\in A'_\ell(\G)$. If $h=1$, then for $k$ prime to $D$ the entry $\pat(f)_k$ depends only on the class of $\pm k$ modulo $D$ by \Cref{lem:H} b), and \Cref{aw:lem:lift} (with $h=t=1$) gives a signed pattern $c$ of level $B$ with $\pat(f)=P_Ic$.

Let $h>1$. By \Cref{at:lem:layers}, there is a signed column product $Y$ of level $B$ whose character has $\ell$-power order such that $f'=f/D_IY$ lies in $A_\ell(\G)$ and its pattern $\pat(f)-P_I\pat(Y)$ is supported on the multiples of $h$. Put $C=Dd_I$. Then $C=D\rad(D)$, $Bd_I=hC$ and $D\geq5$. By \Cref{cy:prop:jump} a),
$$\pat(f')=B_h\pat(w_\ell^if_*),$$
with $0\leq i<\ell$, $f_*\in A_\ell(\GBM DC)$, and $w_\ell$ the power of $E_1^{(D)}$ of \Cref{cy:lem:obstruction} for $\Lambda=\GBM DC$. As $D\geq5$, $\GBM DC$ has no elliptic elements, so $f_*\in A'_\ell(\GBM DC)$. For $k$ prime to $D$, $\pat(f_*)_k$ depends only on the class of $\pm k$ modulo $D$ by \Cref{lem:H} b), and so does $\pat(w_\ell)_k$ by \Cref{mx:lem:yang} c). By \Cref{aw:lem:lift} (with $t=h$), there is a signed pattern $c'$ of level $B$ with $\pat(f')=P_Ic'$, and $\pat(f)=P_I(\pat(Y)+c')$.
\end{proof}

\begin{proposition}\label{dm:prop:marked}
Let $\ell$ be a prime, $h$ a power of $\ell$ $($we allow $h=1)$, $D$ an integer prime to $\ell$, $m\geq5$ a prime dividing $D$, $I$ a set of prime divisors of $D$ containing $m$, and $f\in A_\ell(\GBM{hD}{hDd_I})$ $I$-depleted. Then $\pat(f)=P_Ic$ for a signed pattern $c$ of level $hD$.
\end{proposition}

\begin{proof}
We fix $\ell$, $h$ and $m$, and prove the proposition by induction on the number of prime factors of $D$ that are not in $I$, counted with multiplicity. If this number is $0$, then $I$ is the set of all prime divisors of $D$, and the claim is \Cref{dm:lem:base}.

Suppose that this number is positive, put $B=hD$ and $\G=\GBM B{Bd_I}$, and let $r$ be a prime divisor of $D$ that is not in $I$. Then $r\neq\ell$ and $r\neq m$. By \Cref{cor:depletion}, $D_rf\in A_\ell(\GBM B{Bd_Ir})$, and its pattern $P_r\pat(f)$ is $(I\cup\{r\})$-depleted. As $d_{I\cup\{r\}}=d_Ir$, and as adjoining $r$ to $I$ lowers the number of prime factors of $D$ outside $I$ by $\ord_r(D)$, the induction hypothesis gives a signed pattern $c$ of level $B$ with
$$P_r\pat(f)=P_{I\cup\{r\}}c=P_rP_Ic.$$
By \Cref{mx:lem:realize} there is a signed column product $Y$ of level $B$ with $\pat(Y)=c$ whose character has $\ell$-power order. As $m\in I$, the function $D_IY$ is invariant under $\G$ by \Cref{mx:lem:depletion} b), its pattern is $P_Ic$ by \Cref{mx:lem:depletion} c), and it has no zeros or poles on $\HH$. So $g=f/D_IY$ lies in $A_\ell(\G)$, and its pattern $e=\pat(f)-P_Ic$ is $I$-depleted and satisfies $P_re=0$. By \Cref{lem:Idepleted} b), applied to the set $\{r\}$, $r\,e_n=(P_re)_n=0$ for $r\nmid n$, so $e$ is supported on the multiples of $r$. The prime $r$ divides $B$ and $Bd_I$ to the same power, and $B/r\geq m\geq5$, as $m$ divides $D/r$. By \Cref{ds:prop:away}, $g(z)=\beta\,f_1(rz)\,k(z)^\ell$ with $\beta\in\Q^\times$, $f_1\in A_\ell(\GBM{B/r}{(B/r)d_I})$ and $e=B_r\pat(f_1)$. For each $s\in I$ we have $s\neq r$, so $B_rU_s\pat(f_1)=U_se=0$, and as $B_r$ is injective, $\pat(f_1)$ is $I$-depleted. The primes of $I$ divide $D/r$, and replacing $D$ by $D/r$ lowers the number of prime factors outside $I$ by $1$, so by the induction hypothesis $\pat(f_1)=P_Ic'$ for a signed pattern $c'$ of level $B/r$. As $r\notin I$, the operator $B_r$ commutes with $P_I$, and
$$\pat(f)=P_Ic+B_rP_Ic'=P_I(c+B_rc').$$
Finally, $B_rc'$ is a signed pattern of level $B$: if $n\equiv\pm n'\pmod B$, then $r$ divides both or neither of $n$ and $n'$, and in the first case $n/r\equiv\pm n'/r\pmod{B/r}$, and if $B\mid n$, then $B/r$ divides $n/r$, so $(B_rc')_n=c'_{n/r}=0$. So $c+B_rc'$ is a signed pattern of level $B$.
\end{proof}

\begin{proof}[Proof of \Cref{thm:j1N}]
The right hand side is contained in the left hand side, as units have no zeros or poles on $\HH$. Let $f\in A^1_\ell(N)$, $e=\pat(f)$ and $h=\ell^{\ord_\ell(N)}$.

We first show that for every prime $m\geq5$ not dividing $N\ell$, $e_n$ depends only on the class of $\pm n$ modulo $Nm$, for $n$ prime to $m$. As $\cF_1(N)\subseteq\cF_1(Nm)$, $f$ lies in $A_\ell(\G_1(Nm))$, and by \Cref{cor:depletion}, $D_mf\in A_\ell(\GBM{Nm}{Nm^2})$, with $\{m\}$-depleted pattern $P_me$. By \Cref{dm:prop:marked} with $D=Nm/h$ and $I=\{m\}$, $P_me=P_mc$ for a signed pattern $c$ of level $Nm$. For $n$ prime to $m$ we have $(P_me)_n=m\,e_n$ and $(P_mc)_n=m\,c_n$, so $e_n=c_n$.

We now show that $e_n$ depends only on the class of $\pm n$ modulo $N$, for all $n\geq1$. Let $n_1\equiv\sigma n_2\pmod N$ with $\sigma\in\{\pm1\}$. Choose distinct primes $m_1,m_2\geq5$ not dividing $N\ell n_1n_2$. As $\gcd(Nm_1,Nm_2)=N$, there is an integer $n_0\geq1$ with $n_0\equiv n_1\pmod{Nm_1}$ and $n_0\equiv\sigma n_2\pmod{Nm_2}$. Then $m_1\nmid n_0$ and $m_2\nmid n_0$, and the previous paragraph, applied to $m_1$ and to $m_2$, gives $e_{n_1}=e_{n_0}=e_{n_2}$.

So the element $e'\in\Pat$ with $e'_n=e_n$ for $N\nmid n$ and $e'_n=0$ for $N\mid n$ is a signed pattern of level $N$. By \Cref{mx:lem:realize} there is a signed column product $Y$ of level $N$ with $\pat(Y)=e'$ whose character has $\ell$-power order. Then $\pat(f/Y)=e-e'$ is supported on the multiples of $N$, so $f/Y=\beta\,\kappa^\ell$ with $\beta\in\Q^\times$ and $\kappa\in\cL_\Q$ an eigenfunction of $\G_1(N)$ by \Cref{cy:prop:jump} b), and $f\in U^1(N)\cF_1(N)^{\times\ell}$ by \Cref{ch:lem:close}.
\end{proof}

%% file: sections/11_proofs.tex
\section{Proofs of the results on \texorpdfstring{$X_1(N)$}{X1(N)}}\label{sec:proofs}


\begin{proof}[Proof of \Cref{thm:B}]
If $N\leq4$, then $X_1(N)$ has genus $0$ \cite[Theorem 3.1.1 and Figure 3.3]{DS}, so $J_1(N)=0$ and the three groups are trivial. Let $N\geq5$ and let $\ell$ be a prime. Then $\G_1(N)$ has no elliptic elements, so $A'_\ell(\G_1(N))=A^1_\ell(N)$, and
$$A'_\ell(\G_1(N))=U^1(N)\,\cF_1(N)^{\times\ell}$$
by \Cref{thm:j1N}. By \Cref{cor:kummer} a), $J_1(N)(\Q)_\tor[\ell^\infty]\subseteq C_1(N)$. As $J_1(N)(\Q)_\tor$ is the sum of its primary parts and $C_1(N)\subseteq\cC_1(N)(\Q)\subseteq J_1(N)(\Q)_\tor$ by \Cref{thm:MD}, the three groups are equal.
\end{proof}

\begin{proof}[Proof of \Cref{thm:C} for $\G=\G_1(N)$]
By \Cref{thm:B}, $J_1(N)(\Q)_\tor=C_1(N)$, which is the group $C_\G$ of \Cref{ss:kummer} for $\G=\G_1(N)$, so the theorem for $\G_1(N)$ follows from \Cref{cor:kummer} b).
\end{proof}

For $N\geq5$ we denote by $C^\infty(N)$ the subgroup of $J_1(N)(\Q)$ generated by the classes of the differences of the cusps of $X_1(N)$ above the cusp $\infty$ of $X_0(N)$. These cusps are rational by \Cref{lem:cusps} c). For a prime $N=p$ they are the cusps $P_a$ of \eqref{eq:ratcusp}. The following lemma is also \cite[Corollary 5.2]{LupX1}, and it is stated without proof in \cite[Section 1.3]{Takagi14}. It also follows from the formulas of Chen and of Kubert and Lang for the orders of $C_1(p^r)$ and $C^\infty(p^r)$ recalled in \Cref{mn:ss:index}: for $r=1$ they give the same order, and $C^\infty(p)\subseteq C_1(p)$.

\begin{lemma}\label{lem:Crat}
Let $p\geq5$ be a prime. Then $C_1(p)=C^\infty(p)$.
\end{lemma}
\begin{proof}
By \eqref{eq:ratcusp}, a $G_\Q$-stable cuspidal divisor of degree $0$ on $X_1(p)$ is of the form $E=\sum_an_aP_a+nZ_0$. Let $u_*=(E_1^{(p)})^{16}(E_2^{(p)})^{-4}$, which is the signed column product $u_{\mathbf b}$ of level $p$ with $b_1=16$, $b_2=-4$ and $b_g=0$ for $g\geq3$. As $S_0(\mathbf b)=12$ and $S_2(\mathbf b)=0$, we have $u_*\in U^1(p)$ by \Cref{mx:lem:yang} e). By \Cref{mx:lem:yang} d), the order of $u_*$ at each cusp $Q_c$ is $S_0(\mathbf b)/12=1$, as $Q_c$ is represented by a fraction $x/y$ with $p\nmid y$. So $\divv(u_*)=Z_0+E'$ with $E'$ supported on the cusps $P_a$, and $E-n\divv(u_*)$ is supported on the $P_a$ and has the same class as $E$.
\end{proof}

\begin{proof}[Proof of \Cref{cor:CES}]
By \Cref{thm:B} and \Cref{lem:Crat}, $J_1(p)(\Q)_\tor=C_1(p)=C^\infty(p)$, so $J_1(p)(\Q)_\tor$ is generated by the differences of rational cusps of $X_1(p)$. The isomorphism between $X_1(p)$ and the curve classifying elliptic curves with a point of order $p$ (\Cref{ss:curves}) is defined over $\Q$ and maps cusps to cusps, so it maps the rational cusps of one curve to the rational cusps of the other, and the claim follows.
\end{proof}

\subsection{Differences of rational cusps at the levels \texorpdfstring{$25$, $49$ and $121$}{25, 49 and 121}}\label{mn:ss:index}
For $N=p^2$ with $p\in\{5,7,11\}$, the rational cusps of $X_1(N)$ are again the cusps above $\infty$ (see the proof below), but $C^\infty(N)$ can be smaller than $C_1(N)$. The orders of the quotients in the next proposition follow from the formula of Chen \cite[Theorem 1.1]{Chen} for the order of $C_1(p^r)$ and the formula of Kubert and Lang \cite[Chapter 6, Theorem 3.4]{KubertLang} for the order of $C^\infty(p^r)$, which Chen compares with it \cite[p.~6]{Chen}. For $r=2$ the quotient of the two orders is $\frac{p^2-1}{24}|C^\infty(p)|$, which is $1$, $2$ and $25$ for $p=5$, $7$ and $11$, as $|C^\infty(p)|$ is $1$, $1$ and $5$. In particular, the assertion of \cite[p.~6]{Chen} that $C^\infty(p^r)\neq C_1(p^r)$ for all $r>1$ fails for $p^r=25$. The proposition also gives the structure of the quotients and representatives of their elements.

\begin{proposition}\label{mn:prop:index}
The quotient $C_1(N)/C^\infty(N)$ is trivial for $N=25$, cyclic of order $2$ for $N=49$, and cyclic of order $25$ for $N=121$. For $N=49$, the class of $Z_0-Z_\infty$ represents the nonzero element of the quotient, where $Z_0$ and $Z_\infty$ are the fibres of $X_1(49)\to X_0(49)$ above the cusps $0$ and $\infty$. For $N=121$, the class of $Z_5-10(\infty)$ generates the quotient, where $Z_5$ is the sum of the $10$ cusps in the $G_\Q$-orbit of the cusp $5/11$.
\end{proposition}

\begin{proof}
Let $N=p^2$ with $p\in\{5,7,11\}$ and $k=(p+1)/2$. By \Cref{lem:cusps}, the $G_\Q$-orbits of cusps of $X_1(N)$ are the following: the $p(p-1)/2$ cusps above $\infty$, each of which is rational, the orbit $Z_0$ of size $p(p-1)/2$ of the cusps above $0$, and $k-1=(p-1)/2$ orbits of size $p-1$, consisting of the cusps above the cusps of $X_0(N)$ of denominator $p$. So the rational cusps are the cusps above $\infty$, and there are $k$ orbits $O_1,\dots,O_k$ of size larger than $1$. Let $\mathcal P$ be the group of the divisors of the rational units on $X_1(N)$. By \Cref{lem:ratdiv}, $\mathcal P$ is the group of principal $G_\Q$-stable cuspidal divisors. For a $G_\Q$-stable cuspidal divisor $D$ let $\mathrm{pr}(D)\in\Z^k$ be the vector of its coefficients at (any cusp of) $O_1,\dots,O_k$. Every vector in $\Z^k$ is $\mathrm{pr}(D)$ for a divisor $D$ of degree $0$ (adjust the coefficient of $\infty$), and $\mathrm{pr}(D)\in\mathrm{pr}(\mathcal P)$ if and only if $D$ differs from an element of $\mathcal P$ by a divisor supported on the rational cusps. So $\mathrm{pr}$ induces an isomorphism
\begin{equation}\label{mn:eq:index}
C_1(N)/C^\infty(N)\simeq\Z^k/\mathrm{pr}(\mathcal P).
\end{equation}
By Streng's theorem (\Cref{sq:thm:streng}, where $W_{\mathbf b}=u_{\mathbf b}$ and $m=N$, as $N$ is odd), $\mathcal P$ is the group of the divisors of the signed column products $u_{\mathbf b}$ of level $N$ with $12\mid S_0(\mathbf b)$ and $N\mid S_2(\mathbf b)$, and their orders at the cusps are given by \Cref{mx:lem:yang} d). By the formulas of Chen and of Kubert and Lang recalled above, the quotient $C_1(N)/C^\infty(N)$ has order $1$, $2$ and $25$ for $N=25$, $49$ and $121$. This proves the first statement for $N=25$ and $N=49$.

Let $N=121$. We order the orbits as $Z_0$ and $Z_1,\dots,Z_5$, where $Z_x$ is the orbit of the cusp $x/11$, write $v=(v_0,\dots,v_5)$ for the coordinates of $\Z^6$, and put
$$L(v)=20v_0+16v_1+6v_2+11v_3+21v_4+v_5.$$
For $1\leq g\leq60$ let $v^{(g)}\in\Q^6$ be the vector of the orders of $E_g^{(121)}$ at the cusps $0$ and $x/11$, $1\leq x\leq5$, which are $\frac1{12}$ and $\frac{11}2B_2(\{xg/11\})$ by \Cref{mx:lem:yang} d). Then $\mathrm{pr}(\divv(u_{\mathbf b}))=\sum_gb_gv^{(g)}$, and $132\,L(v^{(g)})$ depends only on $\pm g$ modulo $11$: it is $6875$, $-25$, $-925$, $875$, $-1225$ and $-625$ for $g\equiv0,1,2,3,4$ and $5$. These integers are divisible by $25$, and $132$ is prime to $25$, so the integer $L(\mathrm{pr}(D))$ is divisible by $25$ for every $D\in\mathcal P$. So $L$ induces a homomorphism $\Z^6/\mathrm{pr}(\mathcal P)\to\torz{25}$, which maps the class of $\mathrm{pr}(Z_5-10(\infty))=(0,0,0,0,0,1)$ to $1$. As the source has order $25$, it is an isomorphism, and by \eqref{mn:eq:index} the quotient $C_1(121)/C^\infty(121)$ is cyclic of order $25$, generated by the class of $Z_5-10(\infty)$. We also \gitlink{verification/j1n/check_index_matrices.py}{compute} the invariant factors of these quotients directly (\Cref{app:ss:p2}).

Let $N=49$. The function $\eta(z)/\eta(49z)$ lies in $\cF_0(49)$ and has divisor $2((0)-(\infty))$ by \Cref{prop:Lig}. The curve $X_0(49)$ has genus $1$ \cite[Theorem 3.1.1 and Figure 3.3]{DS}, so the class of $(0)-(\infty)$ is not $0$, and it has order $2$. The map $\pi\colon X_1(49)\to X_0(49)$ has degree $21$, and the fibres above $0$ and $\infty$ consist of $21$ cusps each, so $\pi$ is unramified above $0$ and $\infty$, and $\pi^*((0)-(\infty))=Z_0-Z_\infty$. As $\pi_*\pi^*$ is multiplication by $21$, the class of $\pi_*(Z_0-Z_\infty)$ is $21$ times the class of $(0)-(\infty)$, which is not $0$. On the other hand, $\pi_*$ kills $C^\infty(49)$, as the cusps above $\infty$ all map to $\infty$. So the class of $Z_0-Z_\infty$ is not in $C^\infty(49)$, while it lies in $C_1(49)$.
\end{proof}

At $N=25$ the group $C_1(25)=C^\infty(25)$ is cyclic of order $227555$. The groups $C_1(25)$ and $C_1(49)$ agree with the groups in \cite[Table 2]{DEHMZ}.

%% file: sections/12_sequence.tex
\providecommand{\cE}{\mathcal{E}}

\section{The torsion quotient as unit cohomology}\label{sq:sec:sequence}

In this part we study the rational torsion of the Jacobians of the curves $X_H(N)$ between $X_1(N)$ and $X_0(N)$. In this section we describe the quotient $\cE_H(N)$ of $J_H(N)(\Q)_\tor$ by the group of classes of rational cuspidal divisors as a group of cohomology classes with values in the rational modular units of $X_1(N)$ (\Cref{sq:thm:a}), and we give a finite presentation of this group (\Cref{sq:prop:presentation}). In \Cref{ru:sec:rule} we compute $\cE_H(N)$ for every $N$ and $H$ (\Cref{ru:thm:b}). The remaining sections of this part describe generators and relations of $J_H(N)(\Q)_\tor$, deduce \Cref{thm:A} and further corollaries, and study the group generated by the differences of the cusps. Of the main results of Part I we use only \Cref{thm:B}, through the vanishing of the torsion of $\Pic(Y_1(N))$.

Let $N\geq1$ and let $H$ be a subgroup of $(\Z/N\Z)^\times$ containing $-1$. We put $\bar H=H/\{\pm1\}$ and
$$Z_2=\{a\in H:\ a^2+1\equiv0\pmod N\},\qquad Z_3=\{a\in H:\ a^2+a+1\equiv0\pmod N\}.$$
Let $X_H(N)$, $Y_H(N)$, $J_H(N)$, $C_H(N)$ and $\G_H(N)$ be as in \Cref{ss:curves} (we write $\G_H$ for $\G_H(N)$ when $N$ is fixed). As $H$ is a group, an element of $\G_0(N)$ lies in $\G_H$ if and only if its upper left entry is congruent modulo $N$ to an element of $H$. Let $\pi\colon X_1(N)\to X_H(N)$ be the quotient map. As the cusps of both curves are the poles of $j$, we have $Y_H(N)=\pi(Y_1(N))$. By \Cref{thm:MD}, $C_H(N)\subseteq J_H(N)(\Q)_\tor$, and we put
$$\cE_H(N)=J_H(N)(\Q)_\tor/C_H(N).$$
For a smooth curve $Y$ over $\Q$ we denote by $\Pic(Y)$ the group of $G_\Q$-stable divisors on $Y$ modulo the divisors of the elements of $\Q(Y)^\times$.

We let $a\in H$ act on $X_1(N)$ by the automorphism $\diamondop a_*$, and on $\cF_1(N)$ by
$$af=f\circ\gamma,$$
where $\gamma\in\G_H$ is any matrix whose upper left entry is congruent to $a$ modulo $N$. This is the diamond operator $\diamondop{a^{-1}}$ of \Cref{hk:ss:diamond}, so $af=f\circ\diamondop a_*^{-1}$ and $\divv(af)=a(\divv f)$. On $X_1(N)(\C)=\G_1(N)\backslash\HH^*$ (\Cref{prop:model} b)) the automorphism $\diamondop a_*$ maps the image of $z$ to the image of $\gamma^{-1}z$. The element $-1$ acts trivially, so we obtain actions of $\bar H$. They are faithful: if $a\not\equiv\pm1\pmod N$, then $\diamondop a_*\infty=[a^{-1},0]$ is not $\infty=[1,0]$ by \Cref{lem:cusps} a), b). Hence $\pi$ has degree $|\bar H|$, and $\Q(X_H(N))$ is the subfield of $\cF_1(N)$ fixed by $\bar H$. The group $\bar H$ acts on the group $U^1(N)$ of rational modular units of \Cref{def:A}, which is the unit group of the ring of regular functions on $Y_1(N)$. A \textit{$1$-cocycle} of $\bar H$ with values in $U^1(N)$ is a map $g\mapsto u_g$ from $\bar H$ to $U^1(N)$ with $u_{gh}=u_g\cdot g(u_h)$ for all $g,h\in\bar H$, and $H^1(\bar H,U^1(N))$ is the group of $1$-cocycles modulo the coboundaries $g\mapsto F/(gF)$, $F\in U^1(N)$.

\subsection{Descent along a quotient map}

\begin{lemma}\label{sq:lem:descent}
Let $X'$ be a smooth geometrically integral curve over $\Q$, let $G$ be a finite group of automorphisms of $X'$ over $\Q$, and let $\pi\colon X'\to X=X'/G$ be the quotient map. We let $G$ act on $\Qbar(X')$ by $gf=f\circ g^{-1}$, so $\divv(gf)=g(\divv f)$, and for $P\in X'(\Qbar)$ we denote by $I_P\subseteq G$ the stabilizer of $P$. Let $\cO(X')^\times$ be the group of the regular functions on $X'$ without zeros, so $\cO(X')^\times=\Q^\times$ if $X'$ is projective.
\begin{enumerate}
\item[a)] Let $P\in X'(\Qbar)$. There is an injective homomorphism $\rho_P\colon I_P\to\Qbar^\times$ such that for every $f\in\Qbar(X')^\times$ and $\tau\in I_P$ the function $f/(\tau f)$ takes the value $\rho_P(\tau)^{-\ord_P(f)}$ at $P$. The group $I_P$ is cyclic, and the ramification index of $\pi$ at $P$ is $|I_P|$.
\item[b)] Let $u$ be a $1$-cocycle of $G$ with values in $\cO(X')^\times$. For every $P\in X'(\Qbar)$ the map $\mathrm{ev}_P(u)\colon I_P\to\Qbar^\times$, $\tau\mapsto u_\tau(P)$, is a homomorphism, and it depends only on the class of $u$ in $H^1(G,\cO(X')^\times)$.
\item[c)] Let $\mathrm{Prin}(X')$ be the group of the divisors on $X'$ of the elements of $\Q(X')^\times$, let $\mathrm{Prin}(X')^G$ be its subgroup of the divisors fixed by $G$, and define $\mathrm{Prin}(X)$ in the same way. If $\divv(f)\in\mathrm{Prin}(X')^G$, then $g\mapsto f/(gf)$ is a $1$-cocycle of $G$ with values in $\cO(X')^\times$, and this induces an isomorphism
$$\mathrm{Prin}(X')^G/\pi^*\mathrm{Prin}(X)\simeq H^1(G,\cO(X')^\times).$$
The class of $g\mapsto f/(gf)$ satisfies $\mathrm{ev}_P=1$ for every $P\in X'(\Qbar)$ if and only if $\divv(f)=\pi^*E$ for a divisor $E$ on $X$, which is then $G_\Q$-stable. Hence $E\mapsto[g\mapsto f/(gf)]$, where $\pi^*E=\divv(f)$, defines an isomorphism from the kernel of $\pi^*\colon\Pic(X)\to\Pic(X')$ onto the group of the classes $[u]\in H^1(G,\cO(X')^\times)$ with $\mathrm{ev}_P(u)=1$ for every $P\in X'(\Qbar)$.
\end{enumerate}
\end{lemma}

\begin{proof}
a) Let $A$ be the local ring of $X_{\Qbar}$ at $\pi(P)$, a discrete valuation ring with fraction field $\Qbar(X)$. The extension $\Qbar(X')/\Qbar(X)$ is Galois with group $G$, and the residue fields at $\pi(P)$ and at $P$ are $\Qbar$, on which $G$ acts trivially, so the stabilizer $I_P$ of $P$ is its inertia group. Let $t$ be a uniformizer at $P$, and let $e$ be the ramification index of $\pi$ at $P$. As the residue characteristic is $0$, \cite[Tag 09EE]{stacks} shows that $I_P$ is cyclic of order $e$, and that $\tau\mapsto\rho_P(\tau)$, the value of $\tau t/t$ at $P$, is an isomorphism from $I_P$ onto the group of $e$-th roots of unity, which does not depend on $t$. Writing $f=vt^n$ with $n=\ord_P(f)$ and $v$ regular and nonzero at $P$, we obtain $f/(\tau f)=(v/\tau v)(t/\tau t)^n$, which takes the value $\rho_P(\tau)^{-n}$ at $P$, as $(\tau v)(P)=v(\tau^{-1}P)=v(P)$.

b) For $\sigma,\tau\in I_P$ the cocycle identity gives $u_{\sigma\tau}(P)=u_\sigma(P)\cdot(\sigma u_\tau)(P)=u_\sigma(P)u_\tau(P)$, as $(\sigma u_\tau)(P)=u_\tau(\sigma^{-1}P)$. If $u_g=v/(gv)$ with $v\in\cO(X')^\times$, then $u_\tau(P)=v(P)/v(\tau^{-1}P)=1$ for $\tau\in I_P$.

c) As $\divv(gf)=g(\divv f)$, the sequence $1\to\cO(X')^\times\to\Q(X')^\times\to\mathrm{Prin}(X')\to0$, whose second map sends a function to its divisor on $X'$, is an exact sequence of $G$-modules. As $\Q(X')$ is a Galois extension of $\Q(X)$ with group $G$, the elements of $\Q(X')^\times$ fixed by $G$ are the $\pi^*h$, $h\in\Q(X)^\times$, and $H^1(G,\Q(X')^\times)=0$ by Hilbert's theorem 90. As $\divv(\pi^*h)=\pi^*\divv(h)$, the cohomology sequence gives an isomorphism from $\mathrm{Prin}(X')^G/\pi^*\mathrm{Prin}(X)$ onto $H^1(G,\cO(X')^\times)$, which maps $\divv(f)$ to the class of $g\mapsto gf/f$, the inverse of the class of $g\mapsto f/(gf)$. This proves the first statement.

Let $\divv(f)\in\mathrm{Prin}(X')^G$, $u_g=f/(gf)$ and $P\in X'(\Qbar)$. By a), $u_\tau(P)=\rho_P(\tau)^{-\ord_P(f)}$ for $\tau\in I_P$, and as $\rho_P$ is injective and $I_P$ is cyclic, $\mathrm{ev}_P(u)=1$ if and only if $|I_P|$ divides $\ord_P(f)$. As $\divv(f)$ is fixed by $G$, which acts transitively on the points above $\pi(P)$ \cite[Section 7, Theorem]{Mum}, and the ramification index of $\pi$ at $P$ is $|I_P|$ by a), this holds for every $P$ if and only if $\divv(f)=\pi^*E$ for a divisor $E$ on $X$. Such an $E$ is unique, so it is $G_\Q$-stable, as $\divv(f)$ is. Finally, $\pi^*$ is injective on divisors, so $[E]\mapsto\pi^*E$ maps the kernel of $\pi^*\colon\Pic(X)\to\Pic(X')$ isomorphically onto the group of the divisors $\pi^*E\in\mathrm{Prin}(X')$ modulo $\pi^*\mathrm{Prin}(X)$, which proves the last statement.
\end{proof}

\subsection{The torsion quotient}

\begin{lemma}\label{sq:lem:trace}
Let $N\geq1$ and $a,t\in\Z$. There is an element of $\G_0(N)$ of trace $t$ with upper left entry $a$ if and only if $a^2-ta+1\equiv0\pmod N$.
\end{lemma}

\begin{proof}
An element of $\G_0(N)$ of trace $t$ with upper left entry $a$ is a matrix $\mat ab{Nc}{t-a}$ with $b,c\in\Z$ and $a(t-a)-Nbc=1$. So such an element exists if and only if $N$ divides $a(t-a)-1=-(a^2-ta+1)$: if it does, we may take $c=1$ and $b=(a(t-a)-1)/N$.
\end{proof}

\begin{lemma}\label{sq:lem:ramification}
Let $N\geq4$ and let $H$ be a subgroup of $(\Z/N\Z)^\times$ containing $-1$. For $y\in X_1(N)(\C)$ let $I_y\subseteq\bar H$ be the stabilizer of $y$.
\begin{enumerate}
\item[a)] Let $y$ be the image of $z\in\HH\cup\PP^1(\Q)$. Then $I_y$ is the image of the stabilizer of $z$ in $\G_H$ under the homomorphism $\G_H\to\bar H$ that maps a matrix to the class of its upper left entry.
\item[b)] Let $y$ be the image of $z\in\HH$, and suppose that $I_y\neq1$. Then $y\in Y_1(N)(\Qbar)$, and $I_y$ is generated by the class of the upper left entry $a$ of an element $\gamma\in\G_H$ that fixes $z$ and has trace $0$ or $-1$. If $\gamma$ has trace $0$, then $|I_y|=2$ and $a\in Z_2$. If $\gamma$ has trace $-1$, then $|I_y|=3$ and $a\in Z_3$. Conversely, for every $a\in Z_2$ (resp. $a\in Z_3$) there is an element of $\G_H$ of trace $0$ (resp. $-1$) with upper left entry $a$, and it fixes a point of $\HH$.
\item[c)] The union of the groups $I_y$, where $y$ runs through the cusps of $X_1(N)$, is the image in $\bar H$ of the set of the $a\in H$ with $(a-1)^2\equiv0\pmod N$.
\end{enumerate}
\end{lemma}

\begin{proof}
a) Let $\gamma\in\G_H$ have upper left entry $a$. The class of $a$ fixes $y$ if and only if $\gamma^{-1}z=\delta z$ for some $\delta\in\G_1(N)$, which means that $\gamma\delta$ fixes $z$. As $\gamma\delta$ and $\gamma$ have the same image in $\bar H$, this proves a).

b) An element of $\SL_2(\Z)$ other than $\pm1$ that fixes a point of $\HH$ has trace of absolute value less than $2$. The trace of an element of $\pm\G_1(N)$ is congruent to $\pm2$ modulo $N$, and $\pm2\not\equiv0,\pm1\pmod N$ as $N\geq4$. So the stabilizer of $z$ in $\pm\G_1(N)$ is $\{\pm1\}$, and by a), $I_y$ is isomorphic to the stabilizer $\G_{H,z}$ of $z$ in $\G_H$ modulo $\pm1$. By \cite[Chapter VII, Section 1.2, Theorem 1]{SerreCourse}, the stabilizer of $z$ in $\SL_2(\Z)$ is conjugate to $\{\pm1\}$, to the cyclic group $\langle S\rangle=\{\pm1,\pm S\}$ of order $4$, or to the cyclic group $\langle ST\rangle=\{\pm1,\pm ST,\pm(ST)^2\}$ of order $6$. The only subgroups of these groups that contain $-1$ are $\{\pm1\}$ and the groups themselves, and $-1\in\G_H$. So if $I_y\neq1$, then $\G_{H,z}$ is conjugate to $\langle S\rangle$ or to $\langle ST\rangle$, and modulo $\pm1$ it is generated by an element $\gamma$ conjugate to $S$, of trace $0$, or to $(ST)^2$, of trace $-1$. Let $a$ be the upper left entry of $\gamma$. By \Cref{sq:lem:trace} with $t=0$, resp. $t=-1$, we have $a^2\equiv-1\pmod N$, resp. $a^2+a+1\equiv0\pmod N$, and $a\in H$ as $\gamma\in\G_H$. Conversely, let $a\in Z_2$ (resp. $a\in Z_3$), viewed as an integer. By \Cref{sq:lem:trace}, there is an element of $\G_0(N)$ of trace $0$ (resp. $-1$) with upper left entry $a$. It lies in $\G_H$ as $a\in H$, and it fixes a point of $\HH$ as its trace has absolute value less than $2$. Finally, the points fixed by an automorphism of $X_1(N)$ over $\Q$ other than the identity form a finite subscheme defined over $\Q$, so $y$ is an algebraic point, and it is not a cusp as $z\in\HH$.

c) An element of $\SL_2(\Z)$ fixes a point of $\PP^1(\Q)$ if and only if it has an eigenvector in $\Q^2$. Its eigenvalue is then a rational root of $x^2-sx+1$, where $s$ is the trace, so it is $\pm1$, and $s=\pm2$. Conversely, an element of trace $\pm2$ has the eigenvalue $\pm1$, so it fixes a point of $\PP^1(\Q)$. As $-1\in\G_H$, and $a$ and $-a$ have the same class in $\bar H$, it follows from a) that the union of the groups $I_y$ over the cusps $y$ is the image in $\bar H$ of the set of the upper left entries of the elements of $\G_H$ of trace $2$. As an element of $\G_0(N)$ lies in $\G_H$ if and only if its upper left entry lies in $H$, \Cref{sq:lem:trace} with $t=2$ shows that these are the integers $a$ whose class lies in $H$ and satisfies $(a-1)^2\equiv0\pmod N$.
\end{proof}

\begin{theorem}\label{sq:thm:a}
Let $N\geq1$ and let $H$ be a subgroup of $(\Z/N\Z)^\times$ containing $-1$. Let $\bar H$ act on $U^1(N)$ by $af=f\circ\gamma$, where $\gamma\in\G_H$ has upper left entry congruent to $a$ modulo $N$, and for $y\in Y_1(N)(\Qbar)$ let $I_y\subseteq\bar H$ be the stabilizer of $y$. For a $1$-cocycle $u$ of $\bar H$ with values in $U^1(N)$, the map $\tau\mapsto u_\tau(y)$ is a homomorphism from $I_y$ to $\Qbar^\times$ that depends only on the class of $u$ (\Cref{sq:lem:descent} b)). Let
$$\mathrm{ev}\colon H^1(\bar H,U^1(N))\to\prod_y\Hom(I_y,\Qbar^\times)$$
be the resulting homomorphism, where $y$ runs through the points of $Y_1(N)(\Qbar)$ with $I_y\neq1$.
\begin{enumerate}
\item[a)] Every point of $J_H(N)(\Q)$ is the class of a $G_\Q$-stable divisor of degree $0$ on $X_H(N)$, and restriction of divisors to $Y_H(N)$ induces isomorphisms $J_H(N)(\Q)/C_H(N)\simeq\Pic(Y_H(N))$ and $\cE_H(N)\simeq\Pic(Y_H(N))_\tor$. In particular $\Pic(Y_1(N))_\tor=0$.
\item[b)] The group $\Pic(Y_H(N))_\tor$ is the kernel of $\pi^*\colon\Pic(Y_H(N))\to\Pic(Y_1(N))$, and it is killed by $|\bar H|$.
\item[c)] Let $E$ be a $G_\Q$-stable divisor of degree $0$ on $X_H(N)$ whose class is a torsion point. There is $f\in\cF_1(N)^\times$ such that $\pi^*E-\divv(f)$ is supported on the cusps, and $g\mapsto f/(gf)$ is a $1$-cocycle of $\bar H$ with values in $U^1(N)$. This defines an isomorphism
$$\cE_H(N)\simeq\ker(\mathrm{ev}).$$
\end{enumerate}
\end{theorem}

\begin{proof}
a) By \Cref{lem:ratdiv}, applied to $X_H(N)$, which has the rational cusp $\infty$, $J_H(N)(\Q)$ is the group of classes of $G_\Q$-stable divisors of degree $0$ on $X_H(N)$, and a $G_\Q$-stable principal divisor on $X_H(N)$ is the divisor of an element of $\Q(X_H(N))^\times$. Restricting divisors to $Y_H(N)$ gives a homomorphism $J_H(N)(\Q)\to\Pic(Y_H(N))$. It is surjective, as a $G_\Q$-stable divisor $D$ on $Y_H(N)$ is the restriction of $D-\deg(D)\cdot\infty$. The class of a $G_\Q$-stable divisor $D_0$ of degree $0$ lies in its kernel if and only if $D_0-\divv(h)$ is supported on the cusps for some $h\in\Q(X_H(N))^\times$, so the kernel is $C_H(N)$. Hence $J_H(N)(\Q)/C_H(N)\simeq\Pic(Y_H(N))$. As $C_H(N)$ consists of torsion points, the torsion subgroup of $J_H(N)(\Q)/C_H(N)$ is $\cE_H(N)$. For $H=\{\pm1\}$ we obtain $\Pic(Y_1(N))_\tor\simeq J_1(N)(\Q)_\tor/C_1(N)$, which is $0$ by \Cref{thm:B}.

b) Let $E$ be a $G_\Q$-stable divisor on $Y_H(N)$ with $\pi^*E=\divv(f)$, $f\in\cF_1(N)^\times$. The function $h=\prod_{g\in\bar H}gf$ lies in $\Q(X_H(N))$, and on $Y_1(N)$ we have $\pi^*\divv(h)=\sum_gg(\pi^*E)=|\bar H|\pi^*E$, so $|\bar H|E=\divv(h)$ on $Y_H(N)$. So the kernel of $\pi^*$ is killed by $|\bar H|$, and it is contained in $\Pic(Y_H(N))_\tor$. Conversely, if the class of $E$ is a torsion point, then so is the class of $\pi^*E$, which is $0$ by a).

c) By a) and b), the class of the restriction of $E$ to $Y_H(N)$ lies in the kernel of $\pi^*$, so there is $f\in\cF_1(N)^\times$ whose divisor agrees with $\pi^*E$ on $Y_1(N)$. By \Cref{sq:lem:descent} c), applied to $X'=Y_1(N)$ and $G=\bar H$, with $X'/G=Y_H(N)$, the map $E\mapsto[g\mapsto f/(gf)]$ is an isomorphism from the kernel of $\pi^*$ onto $\ker(\mathrm{ev})$. Together with a) and b) this proves c).

Explicitly, the inverse is obtained as follows. Let $u$ be a $1$-cocycle whose class lies in $\ker(\mathrm{ev})$. By Hilbert's theorem 90, $u_g=f/(gf)$ for some $f\in\cF_1(N)^\times$, and the divisor of $f$ on $Y_1(N)$ is fixed by $\bar H$, as the $u_g$ have no zeros and poles on $Y_1(N)$. Let $Q$ be a point of $Y_H(N)(\Qbar)$ and $P$ a point of $Y_1(N)(\Qbar)$ above $Q$. As $\mathrm{ev}_P(u)=1$, \Cref{sq:lem:descent} a) shows that $|I_P|$ divides $\ord_P(f)$, and the divisor $E_u$ on $Y_H(N)$ with coefficient $\ord_P(f)/|I_P|$ at $Q$ is the $G_\Q$-stable divisor with $\pi^*E_u=\divv(f)$ on $Y_1(N)$. The inverse maps $[u]$ to the class of $E_u-\deg(E_u)\cdot\infty$ modulo $C_H(N)$. As only the restriction of this divisor to $Y_H(N)$ matters modulo $C_H(N)$, no condition at the cusps is needed.
\end{proof}

\subsection{Rational modular units}\label{sq:ss:units}

For $N\geq2$ we put $\mathfrak n=\lfloor N/2\rfloor$, $m=N\gcd(N,2)$, and $\Pi=\Z^{\mathfrak n}$, with standard basis $e_1,\dots,e_{\mathfrak n}$. We write $E_k=E_k^{(N)}$, $1\leq k\leq\mathfrak n$, for the functions of \Cref{mx:ss:columns}, and for $v\in\Pi$ and an integer $a$ we put
$$W_v=\prod_{k=1}^{\mathfrak n} E_k^{v_k},\qquad S_i(v)=\sum_{k=1}^{\mathfrak n} k^iv_k\quad(i=0,1,2),\qquad L_a(v)=\sum_{k=1}^{\mathfrak n}\Bigl\lfloor\frac{ak}N\Bigr\rfloor v_k.$$
For an integer $x$ not divisible by $N$ let $[x]\in\{1,\dots,\mathfrak n\}$ be the integer with $[x]\equiv\pm x\pmod N$. An integer $a$ prime to $N$ acts on $\Pi$ by $(av)_{[ak]}=v_k$. This action depends only on $\pm a\bmod N$, so it is an action of $\bar H$, and we denote by $\Pi^{\bar H}$ the group of its fixed vectors. For an orbit $O$ of $\bar H$ on $\{1,\dots,\mathfrak n\}$ we denote by $\mathbf 1_O\in\Pi^{\bar H}$ the sum of the $e_k$, $k\in O$. As $[ak]^2\equiv a^2k^2\pmod m$, we have $S_0(av)=S_0(v)$ and $S_2(av)\equiv a^2S_2(v)\pmod m$. We put
$$\Lambda=\{\lambda\in\Pi:\ S_0(\lambda)\equiv0\pmod{12},\ S_2(\lambda)\equiv0\pmod m\},$$
a subgroup of $\Pi$ of finite index, stable under $\bar H$.

Let $\eta(z)=q^{1/24}\prod_{n\geq1}(1-q^n)$ be the Dedekind eta function, and let $\kappa\colon\SL_2(\Z)\to\C^\times$ be the function with
$$\eta(Mz)^2=\kappa(M)(\mu z+\nu)\eta(z)^2\qquad\text{for }M=\mat**\mu\nu\in\SL_2(\Z).$$
This is the function $\eps$ of \cite[(2.6)]{Streng}. As $(\mu z+\nu)$ is a factor of automorphy of weight $1$, $\kappa$ is a character of $\SL_2(\Z)$, and its values are $12$-th roots of unity, as $\eta^{24}$ is a modular form of weight $12$ for $\SL_2(\Z)$. We have $\kappa(T)=e^{2\pi i/12}$, $\kappa(-1)=-1$ and $\kappa(S)^2=\kappa(-1)=-1$. For $\gamma\in\G_0(N)$ we put $\gamma_N=\delta_N\gamma\delta_N^{-1}\in\SL_2(\Z)$, with $\delta_N$ as in \Cref{ss:curves}. Then $N\cdot\gamma z=\gamma_N(Nz)$. The map $\gamma\mapsto\gamma_N$ is a homomorphism, and $\gamma_N$ has the same trace and the same upper left entry as $\gamma$.

The rational modular units on $X_1(N)$ were determined by Streng.

\begin{theorem}[{Streng \cite[Theorems 1.2 and 4.8, Remark 2.15]{Streng}}]\label{sq:thm:streng}
Let $N\geq5$. For every $\lambda\in\Lambda$ the function $W_\lambda$ lies in $U^1(N)$, and every $f\in U^1(N)$ can be written as $f=cW_\lambda$ with $c\in\Q^\times$ and $\lambda\in\Lambda$, where $c$ and $\lambda$ are uniquely determined by $f$.
\end{theorem}

In \cite{Streng} the theorem is stated for the parametrization \cite[(1.3)]{Streng} of the curve. In the parametrization \cite[(2.9)]{Streng}, for which the field of rational functions is $\cF_1(N)$, the generators $H_k(\tau)$ of \cite[Theorem 1.2]{Streng} are replaced by $H_k(Nz)$ \cite[Remark 2.15]{Streng} (at the end of that remark, $(2.8)$ should read $(2.9)$). By the product expansion \cite[(1.4)]{Streng}, $H_k(Nz)=iE_k(z)$, and $i^{S_0(\lambda)}=1$ for $\lambda\in\Lambda$. The first statement is also \Cref{mx:lem:yang} e).

The following transformation law is due to Yang \cite[Corollary 2]{Yang}, \cite[Proposition 1]{Yang2}. We derive it from the formulas of \cite{Streng}.

\begin{lemma}\label{sq:lem:law}
Let $N\geq2$, let $v\in\Pi$, and let $\gamma\in\G_0(N)$ have upper row $(a,\beta)$. Then
\begin{equation}\label{ru:eq:law}
W_v\circ\gamma=\kappa(\gamma_N)^{S_0(v)}\exp\Bigl(\pi i\Bigl(\frac{a\beta S_2(v)}N-\beta S_1(v)+L_a(v)\Bigr)\Bigr)\,W_{av}.
\end{equation}
\end{lemma}

\begin{proof}
For $x\in\Q^2\setminus\Z^2$ let $h_x$ be the Siegel function of \cite[Section 2.2]{Streng}. Then $H_k=h_{(k/N,0)}$ \cite[(2.7)]{Streng}, and $H_k(Nz)=iE_k(z)$ as above. Let $1\leq k\leq\mathfrak n$, and write $ak=r+Nn$ with $0<r<N$ and $n=\lfloor ak/N\rfloor$. As $(k/N,0)\gamma_N=(ak/N,\beta k)$, \cite[Lemma 2.13 (6)]{Streng}, applied to $M=\gamma_N$ at the point $Nz$, gives
$$E_k(\gamma z)=-iH_k(\gamma_N(Nz))=-i\kappa(\gamma_N)h_{(ak/N,\beta k)}(Nz).$$
By \cite[Lemma 2.13 (3)]{Streng}, applied with $(n_1,n_2)=(n,\beta k)$,
$$h_{(ak/N,\beta k)}=(-1)^{n\beta k+n+\beta k}e^{\pi i\beta kr/N}h_{(r/N,0)}=\exp\Bigl(\pi i\Bigl(\frac{a\beta k^2}N-\beta k+n\Bigr)\Bigr)h_{(r/N,0)},$$
as $\beta kr/N=a\beta k^2/N-\beta kn$ and $e^{2\pi i\beta k}=1$. By \cite[Lemma 2.13 (2) and (4)]{Streng}, $h_{(1-x,0)}=-h_{(-x,0)}=h_{(x,0)}$ for $x\in\Q\setminus\Z$, so $h_{(r/N,0)}=H_{[ak]}$. Hence
$$E_k\circ\gamma=\kappa(\gamma_N)\exp\Bigl(\pi i\Bigl(\frac{a\beta k^2}N-\beta k+\Bigl\lfloor\frac{ak}N\Bigr\rfloor\Bigr)\Bigr)E_{[ak]},$$
and the product over $k$ of the $v_k$-th powers of these identities is \eqref{ru:eq:law}.
\end{proof}

\begin{proposition}\label{sq:prop:presentation}
Let $N\geq5$ and let $H$ be a subgroup of $(\Z/N\Z)^\times$ containing $-1$.
\begin{enumerate}
\item[a)] For every $1$-cocycle $u$ of $\bar H$ with values in $U^1(N)$ there are $v\in\Pi$ with $v-gv\in\Lambda$ for all $g\in\bar H$, and signs $\eps_g\in\{\pm1\}$, such that $u_g=\eps_gW_{v-gv}$ for all $g\in\bar H$. The vector $v$ is unique up to the addition of an element of $\Pi^{\bar H}$.
\item[b)] Let $u$ be as in a), let $\gamma\in\G_H$ have trace $0$ or $\pm1$ and upper row $(a,\beta)$, let $z_0\in\HH$ be the fixed point of $\gamma$, let $y\in Y_1(N)(\Qbar)$ be its image, and let $g\in\bar H$ be the class of $a$. Then $g$ generates the stabilizer $I_y$ of $y$ in $\bar H$, and
$$u_g(y)=\eps_g\,\kappa(\gamma_N)^{S_0(v)}\exp\Bigl(\pi i\Bigl(\frac{a\beta S_2(v)}N-\beta S_1(v)+L_a(v)\Bigr)\Bigr).$$
The class of $u$ lies in $\ker(\mathrm{ev})$ if and only if this value is $1$ for every such $\gamma$. It suffices to take, for each point $Q$ of $Y_H(N)$ over which $\pi$ is ramified (the elliptic points of $X_H(N)$), one such $\gamma$ with $\pi(y)=Q$.
\item[c)] For each $g\in\bar H$ choose an odd integer $a_g$ whose class in $\bar H$ is $g$, with $a_1=1$, and put $L_g=L_{a_g}$. Let $\mathcal Z$ be the group of the pairs $(v,\varsigma)\in\Pi\times(\Z/2\Z)^{\bar H}$ such that $v-gv\in\Lambda$, $\varsigma_1=0$ and
$$\varsigma_{gh}\equiv\varsigma_g+\varsigma_h+L_g(v-hv)\pmod2\qquad\text{for all }g,h\in\bar H,$$
and let $\mathcal B=\{(\lambda+w,(L_g(\lambda))_g):\ \lambda\in\Lambda,\ w\in\Pi^{\bar H}\}$. Then $(v,\varsigma)\mapsto[g\mapsto(-1)^{\varsigma_g}W_{v-gv}]$ induces an isomorphism $\mathcal Z/\mathcal B\simeq H^1(\bar H,U^1(N))$. In particular, $\cE_H(N)$ is isomorphic to the group of the $(v,\varsigma)\in\mathcal Z$ for which the value in b), with $\eps_g=(-1)^{\varsigma_g}$, is $1$ for every $\gamma$ as in b), modulo $\mathcal B$, and by b) it suffices to take one $\gamma$ for each elliptic point of $X_H(N)$.
\end{enumerate}
\end{proposition}

\begin{proof}
a) By \Cref{sq:thm:streng}, $u_g=c_gW_{\lambda_g}$ with $c_g\in\Q^\times$ and $\lambda_g\in\Lambda$ uniquely determined. Let $g,h\in\bar H$. By \Cref{sq:lem:law}, $gW_{\lambda_h}=\zeta W_{g\lambda_h}$ for a constant $\zeta$ of absolute value $1$, so $c_{gh}W_{\lambda_{gh}}=u_g\cdot g(u_h)=c_gc_h\zeta W_{\lambda_g+g\lambda_h}$. The expansions of the $W_\lambda$ at $\infty$ have leading coefficient $1$ (\Cref{mx:lem:yang} a)), so $c_{gh}=c_gc_h\zeta$, and then $\lambda_{gh}=\lambda_g+g\lambda_h$ by \Cref{sq:thm:streng}. In particular $|c_{gh}|=|c_g||c_h|$. The map $g\mapsto|c_g|$ is a homomorphism from the finite group $\bar H$ to $\R_{>0}$, so it is trivial, and $c_g=\pm1$. It remains to show that every $1$-cocycle $g\mapsto\lambda_g$ of $\bar H$ with values in $\Pi$ is of the form $\lambda_g=v-gv$ with $v\in\Pi$. As $(gv)_k=v_{g^{-1}k}$, the group $\Pi$ is the permutation module of $\bar H$ on the set $\{1,\dots,\mathfrak n\}$. So by Shapiro's lemma $H^1(\bar H,\Pi)$ is the direct sum of the groups $H^1(\bar H_O,\Z)=\Hom(\bar H_O,\Z)$, where $O$ runs through the orbits of $\bar H$ on $\{1,\dots,\mathfrak n\}$ and $\bar H_O$ is the stabilizer of an element of $O$. These groups are $0$, as the $\bar H_O$ are finite. If also $\lambda_g=v'-gv'$ for all $g$, then $v-v'\in\Pi^{\bar H}$.

b) The class of $a$ maps the image of $z_0$ to the image of $\gamma^{-1}z_0=z_0$, so $g\in I_y$. If $g=1$, then $a\equiv\pm1\pmod N$, so $\gamma\in\pm\G_1(N)$, and the trace of $\gamma$ is congruent to $\pm2$ modulo $N$, which is impossible as $N\geq5$. So $I_y\neq1$, and by \Cref{sq:lem:ramification} b), $y\in Y_1(N)(\Qbar)$ and $I_y$ has order $2$ or $3$, so it is generated by $g$. As functions on $\HH$, $u_g=\eps_gW_v/W_{av}$, and by \Cref{sq:lem:law}
$$u_g=\eps_g\,\kappa(\gamma_N)^{S_0(v)}\exp\Bigl(\pi i\Bigl(\frac{a\beta S_2(v)}N-\beta S_1(v)+L_a(v)\Bigr)\Bigr)\frac{W_v}{W_v\circ\gamma}.$$
The function $W_v$ has no zeros and poles on $\HH$, so the last factor takes the value $1$ at $z_0$.

By \Cref{sq:lem:ramification} a), b), every $y\in Y_1(N)(\Qbar)$ with $I_y\neq1$ is the image of the fixed point of an element of $\G_H$ of trace $0$ or $-1$. As $\tau\mapsto u_\tau(y)$ is a homomorphism on $I_y$, it follows from the definition of $\mathrm{ev}$ (\Cref{sq:thm:a}) that the class of $u$ lies in $\ker(\mathrm{ev})$ if and only if the value in b) is $1$ for every $\gamma$ as in b). Let $h\in\bar H$ and $\tau\in I_y$. As $\bar H$ is abelian, $\tau$ fixes $hy$, and $I_{hy}=I_y$. At $hy$ the functions $h(u_\tau)$ and $\tau(u_h)$ take the values $u_\tau(y)$ and $u_h(hy)$, and $u_h(hy)\neq0$ as $u_h\in U^1(N)$. So evaluating the cocycle identity $u_h\cdot h(u_\tau)=u_{h\tau}=u_{\tau h}=u_\tau\cdot\tau(u_h)$ at $hy$ gives $u_\tau(hy)=u_\tau(y)$. As the fibres of $\pi$ are the orbits of $\bar H$, the homomorphism $\tau\mapsto u_\tau(y)$ depends only on $\pi(y)$. By \Cref{sq:lem:descent} a), the points $\pi(y)$ with $I_y\neq1$ are the points of $Y_H(N)$ over which $\pi$ is ramified. As an element of $\SL_2(\Z)$ other than $\pm1$ that fixes a point of $\HH$ has trace $0$ or $\pm1$, the first paragraph and \Cref{sq:lem:ramification} b) show that these are the images of the points of $\HH$ that are fixed by an element of $\G_H$ other than $\pm1$, the elliptic points of $X_H(N)$. This proves the last statement of b).

c) Integers $a_g$ as in c) exist, as every element of $H$ is represented by an odd integer (if $N$ is odd, by $a$ or $a+N$). For $g\in\bar H$ let $\delta$ be an integer with $a_g\delta\equiv1\pmod{2N}$, and let $\gamma_g$ be the matrix with rows $(a_g,\beta_g)$ and $(N,\delta)$, where $\beta_g=(a_g\delta-1)/N$ is even. Then $\gamma_g\in\G_H$. Let $w\in\Lambda$ and $g\in\bar H$. As $12\mid S_0(w)$, $N\mid S_2(w)$ and $\beta_g$ is even, \Cref{sq:lem:law} gives $gW_w=W_w\circ\gamma_g=(-1)^{L_g(w)}W_{gw}$. Let $(v,\varsigma)\in\Pi\times(\Z/2\Z)^{\bar H}$ with $v-gv\in\Lambda$ for all $g$, and put $u_g=(-1)^{\varsigma_g}W_{v-gv}\in U^1(N)$. Then
$$u_g\cdot g(u_h)=(-1)^{\varsigma_g+\varsigma_h+L_g(v-hv)}W_{v-gv}W_{gv-ghv}=(-1)^{\varsigma_g+\varsigma_h+L_g(v-hv)}W_{v-ghv},$$
so $u$ is a $1$-cocycle if and only if $(v,\varsigma)\in\mathcal Z$ (for $g=h=1$ the identity gives $\varsigma_1=0$). By a), every $1$-cocycle arises in this way. The map from $\mathcal Z$ to the group of $1$-cocycles is a homomorphism, and $(v,\varsigma)$ and $(v',\varsigma')$ have the same image if and only if $v-v'\in\Pi^{\bar H}$ and $\varsigma=\varsigma'$. The coboundary of $cW_\lambda$, $c\in\Q^\times$, $\lambda\in\Lambda$, is $g\mapsto W_\lambda/(gW_\lambda)=(-1)^{L_g(\lambda)}W_{\lambda-g\lambda}$, the image of $(\lambda,(L_g(\lambda))_g)$. By \Cref{sq:thm:streng} every coboundary is of this form, so the pairs mapping to coboundaries are the elements of $\mathcal B$. The last statement follows from b) and \Cref{sq:thm:a} c).
\end{proof}

Part c) is used only for a check in \Cref{co:prop:groups} that is independent of \Cref{ru:thm:b}; the proof of \Cref{ru:thm:b} uses the description of $H^1(\bar H,U^1(N))$ in \Cref{ru:lem:cocycles} c).

We will need the following elementary lemma in \Cref{ru:sec:rule}.

\begin{lemma}\label{sq:lem:squares}
\begin{enumerate}
\item[a)] Let $p$ be a prime, $j\geq1$, and $q=p^j$ if $p$ is odd and $q=2^{j+1}$ if $p=2$, so the square of an element of $(\Z/p^j\Z)^\times$ is well defined modulo $q$, as $(x+p^jk)^2\equiv x^2\pmod q$. Let $T$ be a subgroup of $(\Z/p^j\Z)^\times$ containing $-1$ such that $x^2\equiv1\pmod p$ for all $x\in T$, let $t$ be the order of $T/\{\pm1\}$, and let $y_1,\dots,y_t$ be integers representing the elements of $T/\{\pm1\}$. Then $t$ is a power of $p$, the group of the $r\in\Z/q\Z$ with $x^2r=r$ for all $x\in T$ is $t\Z/q\Z$, and $\sum_iy_i^2\equiv tu\pmod q$ for an integer $u$ prime to $p$.
\item[b)] Let $N\geq2$ and let $H$ be a subgroup of $(\Z/N\Z)^\times$ containing $-1$. Then the image of $\Pi^{\bar H}$ under $S_2$ in $\Z/m\Z$ is the group of the $r\in\Z/m\Z$ with $a^2r=r$ for all $a\in H$.
\end{enumerate}
\end{lemma}

\begin{proof}
a) We first note that if $x$ is an integer with $\alpha=\ord_p(x-1)\geq1$, and $\alpha\geq2$ if $p=2$, then $\ord_p(x^k-1)=\alpha+\ord_p(k)$ for every $k\geq1$. For $p\nmid k$ this holds as $(x^k-1)/(x-1)\equiv k\pmod p$, and for $k=p$ it follows from the binomial expansion of $(1+(x-1))^p$, in which the terms after the linear one have valuation at least $\alpha+2$. The general case follows by induction.

By the first paragraph, $1+p$, resp. $5$ if $p=2$, has order $q/p$, resp. $q/4$, modulo $q$. So the group $V$ of the residues modulo $q$ that are congruent to $1$ modulo $p$, resp. modulo $4$, is cyclic. Squaring induces an injective homomorphism from $T/\{\pm1\}$ to $V$: for $x\in T$ we have $x^2\equiv1\pmod p$, and $x^2\equiv1\pmod8$ if $p=2$, and if $x^2\equiv1\pmod q$, then $p^j$ divides $x-1$ or $x+1$, as $p$ divides at most one of them if $p$ is odd, and one of them is $\equiv2\pmod4$ if $p=2$. So $t$ is a power of $p$, and with $d=q/t$ the image of $T/\{\pm1\}$ is the unique subgroup of $V$ of order $t$, the set of the residues $1+kd$ with $0\leq k<t$. Hence the $r\in\Z/q\Z$ with $x^2r=r$ for all $x\in T$ are the $r$ with $dr=0$, which form $t\Z/q\Z$, and
$$\sum_iy_i^2\equiv\sum_{k=0}^{t-1}(1+kd)=t\Bigl(1+\frac{d(t-1)}2\Bigr)\pmod q,$$
where $1+d(t-1)/2$ is prime to $p$, as $p\mid d$, and $4\mid d$ if $p=2$.

b) As $S_2(av)\equiv a^2S_2(v)\pmod m$, the image of $\Pi^{\bar H}$ is contained in the group $F$ of the $r$ with $a^2r=r$ for all $a\in H$. By the Chinese remainder theorem, $F$ is the product of the groups $F_p$ of the $r\in\Z/p^{n'}\Z$ with $a^2r=r$ for all $a\in H$, where $p$ runs through the primes dividing $N$, $n=\ord_p(N)$, and $n'=n$ if $p$ is odd and $n'=n+1$ if $p=2$. Let $p\mid N$ and let $O_p$ be the orbit of $N/p^n$. Its elements are the integers $(N/p^n)y$, where $y$ runs through integers representing the elements of $T/\{\pm1\}$, with $T$ the image of $H$ in $(\Z/p^n\Z)^\times$. For a prime $p'\neq p$ dividing $N$, the square $(N/p^n)^2$ is divisible by $p'^{2\ord_{p'}(N)}$, hence by $p'^{\ord_{p'}(N)+1}$. So $S_2(\mathbf 1_{O_p})$ is $0$ in $F_{p'}$ for $p'\neq p$, and its image in $\Z/p^{n'}\Z$ is the unit $(N/p^n)^2$ times $\sum_yy^2$. If $p$ is odd and some $a\in H$ has $a^2\not\equiv1\pmod p$, then $F_p=0$. Otherwise a) applies to $T$, and $S_2(\mathbf 1_{O_p})$ generates $F_p$. So the $S_2(\mathbf 1_{O_p})$ generate $F$.
\end{proof}

%% file: sections/13_rule.tex
\providecommand{\cE}{\mathcal{E}}

\section{The rule for the torsion quotient}\label{ru:sec:rule}

We now compute the groups $\cE_H(N)$ of \Cref{sq:sec:sequence} in terms of the following integers.

\begin{definition}\label{ru:def:rule}
Let $N\geq6$, let $H$ be a subgroup of $(\Z/N\Z)^\times$ containing $-1$, and let $Z_2$ and $Z_3$ be the sets of \Cref{sq:sec:sequence}. For a divisor $D$ of $N$ let $t_D$ be the order of the image of $H$ in $(\Z/D\Z)^\times/\{\pm1\}$. Let $H^2=\{a^2:a\in H\}$ and $L=\Hom(H,\F_2)$, whose elements we call characters and write additively. They vanish on $H^2$, and $L$ is the dual of the $\F_2$-vector space $H/H^2$. Let $\mathcal I$ be the set consisting of the odd primes dividing $N$ and of the powers $2^j$ with $1\leq j<\ord_2(N)$. For $i\in\mathcal I$ we define $\theta_i\in L$ as follows.
\begin{enumerate}
\item[a)] If $i=p$ is an odd prime, then $a^{t_p}\equiv\pm1\pmod p$ for $a\in H$. We put $\theta_p(a)=0$ if $a^{t_p}\equiv1\pmod p$, and $\theta_p(a)=1$ if $a^{t_p}\equiv-1\pmod p$.
\item[b)] If $i=2^j$, then $a^{t_i}\equiv\pm1\pmod i$ for $a\in H$. We put $\theta_i(a)=0$ if $a^{t_i}$ is congruent to $1$ or $i-1$ modulo $2i$, and $\theta_i(a)=1$ if $a^{t_i}$ is congruent to $-1$ or $i+1$ modulo $2i$. So $t_2=1$, and $\theta_2(a)\equiv(a-1)/2\pmod2$.
\end{enumerate}
Let $H[2]=\{a\in H:a^2=1\}$, and let $\Theta\subseteq L$ be the subspace spanned by the $\theta_i$, $i\in\mathcal I$. Finally, $c=1$ if $N$ is odd, $9\nmid N$, $3\mid t_p$ for every prime $p\neq3$ dividing $N$, and $Z_3=\emptyset$, and $c=0$ otherwise.

Let $\mathcal N$ be the subgroup of $\Z/4\Z\oplus L$ of the $(w,\chi)$ with $\chi(-1)\equiv w\pmod2$ such that for every $a\in Z_2$, $w$ is even and $\chi(a)\equiv w/2\pmod2$, and let $R$ be the subgroup of $\Z/4\Z\oplus L$ generated by the $(t_i\bmod4,\theta_i)$, $i\in\mathcal I$.
\end{definition}

The maps $\theta_i$ are homomorphisms. For $i=2^j$ this holds as $2i\mid N$ and as the map from the group of the residues $\pm1,\pm1+i$ modulo $2i$ to $\F_2$ that is $0$ at $1,i-1$ and $1$ at $-1,i+1$ is a homomorphism.

\begin{theorem}\label{ru:thm:b}
Let $N\geq1$ and let $H$ be a subgroup of $(\Z/N\Z)^\times$ containing $-1$. If $N\leq5$, then $\cE_H(N)=0$. Let $N\geq6$, and let $Z_2$, $H[2]$, $L$, $\Theta$, $R$ and $c$ be as in \Cref{ru:def:rule}. Then $\cE_H(N)\simeq\cE_H(N)[2^\infty]\times(\Z/3\Z)^c$, and the following holds.
\begin{enumerate}
\item[a)] If $Z_2\neq\emptyset$, then every $\chi\in\Theta$ vanishes on $H[2]$, and $\cE_H(N)[2^\infty]\simeq\{\chi\in L:\chi(H[2])=0\}/\Theta$.
\item[b)] If $Z_2=\emptyset$ and $(2,0)\in R$, then $\cE_H(N)[2^\infty]\simeq L/\Theta$.
\item[c)] If $Z_2=\emptyset$ and $(2,0)\notin R$, then $\Theta\neq L$ and $\cE_H(N)[2^\infty]\simeq\Z/4\Z\times(\Z/2\Z)^{\dim(L/\Theta)-1}$.
\end{enumerate}
In particular the exponent of $\cE_H(N)$ divides $12$, and $\cE_H(N)$ has an element of order $4$ only in case c).
\end{theorem}

The proof is at the end of \Cref{ru:ss:proof}. We identify $H^1(\bar H,U^1(N))$ with $\mathcal P/\mathcal Q$ (\Cref{ru:lem:cocycles}), determine the conditions at the elliptic points (\Cref{ru:lem:evaluation}), compute the image of $\mathcal Q$ (\Cref{ru:lem:binary,ru:lem:cubic}), and count (\Cref{ru:lem:count}).

\subsection{Cocycles of a weight and a character}\label{ru:ss:cocycles}

We use the notation of \Cref{sq:ss:units}. For $N\geq6$ the vector $\mathbf x=3e_1-3e_2+e_3\in\Pi$ satisfies
$$S_0(\mathbf x)=1,\qquad S_1(\mathbf x)=0,\qquad S_2(\mathbf x)=0.$$
Let $N\geq6$, let $H$ be a subgroup of $(\Z/N\Z)^\times$ containing $-1$, and let $L$ be as in \Cref{ru:def:rule}. For an integer $w$ and $\chi\in L$ with $\chi(-1)\equiv w\pmod2$ we put, for $\gamma\in\G_H$ with upper left entry $a$,
$$c_{w,\chi}(\gamma)=(-1)^{\chi(a)}\kappa(\gamma_N)^w\,\frac{W_{w\mathbf x}}{W_{w\mathbf x}\circ\gamma}.$$
We denote by $\mathcal P$ the group of the pairs $(w,\chi)\in\Z/12\Z\oplus L$ with $\chi(-1)\equiv w\pmod2$.

\begin{lemma}\label{ru:lem:cocycles}
Let $N\geq6$ and let $H$ be a subgroup of $(\Z/N\Z)^\times$ containing $-1$.
\begin{enumerate}
\item[a)] Let $w$ be an integer and $\chi\in L$ with $\chi(-1)\equiv w\pmod2$. For $\gamma\in\G_H$ the function $c_{w,\chi}(\gamma)$ lies in $U^1(N)$ and depends only on the class $g$ in $\bar H$ of the upper left entry of $\gamma$, and $g\mapsto c_{w,\chi}(\gamma)$ is a $1$-cocycle of $\bar H$ with values in $U^1(N)$. Its class depends only on the image of $(w,\chi)$ in $\mathcal P$.
\item[b)] Let $I\in\Pi^{\bar H}$ with $S_2(I)\equiv0\pmod m$. There is a unique $\sigma_I\in L$ such that
$$W_I\circ\gamma=\kappa(\gamma_N)^{S_0(I)}(-1)^{\sigma_I(a)}W_I$$
for every $\gamma\in\G_H$ with upper left entry $a$, and $\sigma_I(-1)\equiv S_0(I)\pmod2$. For every odd integer $a$ whose class modulo $N$ lies in $H$, $\sigma_I(a)\equiv L_a(I)\pmod2$.
\item[c)] Let $\mathcal Q\subseteq\mathcal P$ be the set of the $(S_0(I)\bmod12,\sigma_I)$, where $I$ runs through the $I\in\Pi^{\bar H}$ with $S_2(I)\equiv0\pmod m$. Then $\mathcal Q$ is a subgroup, and $(w,\chi)\mapsto[c_{w,\chi}]$ induces an isomorphism $\mathcal P/\mathcal Q\simeq H^1(\bar H,U^1(N))$.
\end{enumerate}
\end{lemma}

\begin{proof}
a) Let $\gamma\in\G_H$ have upper left entry $a$. By \Cref{sq:lem:law}, as $S_1(w\mathbf x)=S_2(w\mathbf x)=0$ and $S_0(w\mathbf x)=w$,
$$c_{w,\chi}(\gamma)=(-1)^{\chi(a)+L_a(w\mathbf x)}W_{w\mathbf x-a(w\mathbf x)}.$$
The vector $w\mathbf x-a(w\mathbf x)$ lies in $\Lambda$, as $S_0$ vanishes on it and $S_2(w\mathbf x-a(w\mathbf x))\equiv(1-a^2)S_2(w\mathbf x)=0\pmod m$, so $c_{w,\chi}(\gamma)\in U^1(N)$ by \Cref{sq:thm:streng}. As $L_{a+N}(v)=L_a(v)+S_1(v)$ and $S_1(w\mathbf x)=0$, the right side depends only on $a\bmod N$. As $ak/N\notin\Z$ for $1\leq k\leq\mathfrak n$, we have $L_{-a}(v)=-L_a(v)-S_0(v)$, so $L_{-a}(w\mathbf x)\equiv L_a(w\mathbf x)+w\pmod2$, while $\chi(-a)=\chi(a)+\chi(-1)\equiv\chi(a)+w\pmod2$ and $(-a)(w\mathbf x)=a(w\mathbf x)$. So the right side depends only on the class $g$ of $a$ in $\bar H$.

Let $F=W_{w\mathbf x}$ and $\psi(\gamma)=(-1)^{\chi(a)}\kappa(\gamma_N)^w$. As $\gamma\mapsto\gamma_N$ is a homomorphism and the upper left entry of a product of elements of $\G_0(N)$ is congruent modulo $N$ to the product of their upper left entries, $\psi$ is a character of $\G_H$. For $\gamma,\gamma'\in\G_H$,
$$c_{w,\chi}(\gamma\gamma')=\psi(\gamma)\psi(\gamma')\frac F{F\circ\gamma'}\cdot\frac{F\circ\gamma'}{F\circ\gamma\gamma'}=c_{w,\chi}(\gamma')\cdot\bigl(c_{w,\chi}(\gamma)\circ\gamma'\bigr).$$
If $g$ and $g'$ are the classes of $\gamma$ and $\gamma'$, the class of $\gamma\gamma'$ is $gg'=g'g$, and $c_{w,\chi}(\gamma)\circ\gamma'=g'(c_{w,\chi}(\gamma))$. So this is the cocycle identity for the pair $(g',g)$. Finally, $c_{w+12,\chi}(\gamma)=c_{w,\chi}(\gamma)\cdot W_{12\mathbf x}/(W_{12\mathbf x}\circ\gamma)$, as $\kappa^{12}=1$, and $W_{12\mathbf x}\in U^1(N)$ as $12\mathbf x\in\Lambda$. So the class depends only on $w\bmod12$.

b) Let $\gamma\in\G_H$ have upper row $(a,\beta)$. As $aI=I$ and $N\mid S_2(I)$, \Cref{sq:lem:law} gives $W_I\circ\gamma=\kappa(\gamma_N)^{S_0(I)}(-1)^nW_I$ with the integer $n=a\beta S_2(I)/N-\beta S_1(I)+L_a(I)$. We have $S_2(I)/N\equiv S_1(I)\pmod2$: if $N$ is odd, as $k^2\equiv k\pmod2$, and if $N$ is even, as then $2N$ divides $S_2(I)$, so $S_2(I)/N$ and $S_2(I)$, hence $S_1(I)$, are even. So $n\equiv\beta(a-1)S_1(I)+L_a(I)\pmod2$. If $a$ is even, then $\beta$ is odd, as $\gamma$ has determinant $1$ and its lower left entry is divisible by $N$, so in both cases $n\equiv L_a(I)+(a-1)S_1(I)\pmod2$. As $L_{a+N}(I)=L_a(I)+S_1(I)$, replacing $a$ by $a+N$ changes $L_a(I)+(a-1)S_1(I)$ by $(N+1)S_1(I)$, which is even. So $(-1)^n$ depends only on $a\bmod N$, and $(-1)^n=(-1)^{L_a(I)}$ if $a$ is odd. So there is a map $\sigma_I\colon H\to\F_2$ as in b). Comparing $W_I\circ(\gamma\gamma')$ with $(W_I\circ\gamma)\circ\gamma'$ shows that $\sigma_I$ is a homomorphism, and $\gamma=-1$ gives $\sigma_I(-1)\equiv S_0(I)\pmod2$, as $\kappa(-1)=-1$.

c) As $W_{I+J}=W_IW_J$, the map $I\mapsto(S_0(I)\bmod12,\sigma_I)$ is a homomorphism, and by b) it takes values in $\mathcal P$. So $\mathcal Q$ is a subgroup of $\mathcal P$. As $W_{w\mathbf x}W_{w'\mathbf x}=W_{(w+w')\mathbf x}$, we have $c_{w,\chi}c_{w',\chi'}=c_{w+w',\chi+\chi'}$, so by a) we obtain a homomorphism from $\mathcal P$ to $H^1(\bar H,U^1(N))$.

It is surjective. Let $u$ be a $1$-cocycle of $\bar H$ with values in $U^1(N)$. By \Cref{sq:prop:presentation} a), $u_g=\eps_gW_{v-gv}$ with $v\in\Pi$, $v-gv\in\Lambda$ and $\eps_g=\pm1$. Then $S_2(v-av)\equiv(1-a^2)S_2(v)\equiv0\pmod m$ for $a\in H$, so by \Cref{sq:lem:squares} b) there is $I\in\Pi^{\bar H}$ with $S_2(I)\equiv S_2(v)\pmod m$. Replacing $v$ by $v-I$ does not change $u$, so we may assume that $S_2(v)\equiv0\pmod m$. Let $w=S_0(v)$ and $\lambda=v-w\mathbf x$. Then $\lambda\in\Lambda$. Multiplying $u$ by the coboundary of $W_\lambda^{-1}$, we may assume that $v=w\mathbf x$, as $gW_\lambda=\pm W_{g\lambda}$ for $g\in\bar H$ by \Cref{sq:lem:law}. For $\gamma\in\G_H$ with upper left entry $a$ put $\xi(\gamma)=\kappa(\gamma_N)^wW_{w\mathbf x}/(W_{w\mathbf x}\circ\gamma)=(-1)^{L_a(w\mathbf x)}W_{w\mathbf x-a(w\mathbf x)}$. The proof of a) shows that $\xi(\gamma)$ depends only on $a\bmod N$, and that $\xi(\gamma\gamma')=\xi(\gamma')\cdot(\xi(\gamma)\circ\gamma')$. If $g$ is the class of $a$, then $u_g=\eps_gW_{w\mathbf x-a(w\mathbf x)}$, so $\phi(a)=u_g/\xi(\gamma)$ is a sign that depends only on $a\bmod N$. As the constants are fixed by $\G_H$, comparing the cocycle identities of $u$ and $\xi$ shows that $\phi$ is a homomorphism from $H$ to $\{\pm1\}$, so $\phi=(-1)^\chi$ with $\chi\in L$. As $u_1=1$ and $\xi(-1)=(-1)^{L_{-1}(w\mathbf x)}=(-1)^w$, we have $\chi(-1)\equiv w\pmod2$, and $u=c_{w,\chi}$.

Its kernel is $\mathcal Q$. Let $I\in\Pi^{\bar H}$ with $S_2(I)\equiv0\pmod m$, put $w=S_0(I)$, and $\lambda=w\mathbf x-I\in\Lambda$. For $\gamma\in\G_H$ with upper left entry $a$, by b),
$$c_{w,\sigma_I}(\gamma)=(-1)^{\sigma_I(a)}\kappa(\gamma_N)^w\frac{W_IW_\lambda}{(W_I\circ\gamma)(W_\lambda\circ\gamma)}=\frac{W_\lambda}{W_\lambda\circ\gamma},$$
the coboundary of $W_\lambda\in U^1(N)$. Conversely, suppose that $c_{w,\chi}$ is the coboundary of $F\in U^1(N)$, where $w$ is an integer. By \Cref{sq:thm:streng}, $F=cW_\lambda$ with $c\in\Q^\times$ and $\lambda\in\Lambda$, and $c_{w,\chi}(\gamma)=W_\lambda/(W_\lambda\circ\gamma)$ for all $\gamma\in\G_H$. Let $I=w\mathbf x-\lambda$. Then
$$\frac{W_I\circ\gamma}{W_I}=\frac{W_{w\mathbf x}\circ\gamma}{W_{w\mathbf x}}\cdot\frac{W_\lambda}{W_\lambda\circ\gamma}=\frac{(-1)^{\chi(a)}\kappa(\gamma_N)^w}{c_{w,\chi}(\gamma)}\cdot c_{w,\chi}(\gamma)=(-1)^{\chi(a)}\kappa(\gamma_N)^w$$
is a constant. By \Cref{sq:lem:law}, $W_I\circ\gamma$ is also a constant multiple of $W_{aI}$, so $W_{I-aI}$ is a constant. As $I-aI=(w\mathbf x-a(w\mathbf x))-(\lambda-a\lambda)\in\Lambda$, \Cref{sq:thm:streng} gives $aI=I$ for all $a\in H$. We have $S_2(I)=-S_2(\lambda)\equiv0\pmod m$ and $S_0(I)\equiv w\pmod{12}$, so $\kappa(\gamma_N)^{S_0(I)}=\kappa(\gamma_N)^w$, and the display gives $\sigma_I=\chi$. So the image of $(w,\chi)$ in $\mathcal P$ lies in $\mathcal Q$.
\end{proof}

\begin{lemma}\label{ru:lem:evaluation}
Let $N\geq6$, let $H$ be a subgroup of $(\Z/N\Z)^\times$ containing $-1$, and let $(w,\chi)\in\mathcal P$. Let $\gamma\in\G_H$ have trace $0$ or $-1$ and upper left entry $a$, and let $z_0\in\HH$ be its fixed point. Then $c_{w,\chi}(\gamma)$ takes the value $(-1)^{\chi(a)}\kappa(\gamma_N)^w$ at $z_0$. Here $\kappa(\gamma_N)=\pm i$ if $\gamma$ has trace $0$, and $\kappa(\gamma_N)$ is a primitive cube root of unity and $\chi(a)=0$ if $\gamma$ has trace $-1$. The class of $c_{w,\chi}$ lies in the kernel of the map $\mathrm{ev}$ of \Cref{sq:thm:a} if and only if
\begin{enumerate}
\item[a)] for every $x\in Z_2$, $w$ is even and $\chi(x)\equiv w/2\pmod2$, and
\item[b)] $w\equiv0\pmod3$ if $Z_3\neq\emptyset$.
\end{enumerate}
\end{lemma}

\begin{proof}
The function $W_{w\mathbf x}$ has no zeros and poles on $\HH$, and $\gamma z_0=z_0$, so $W_{w\mathbf x}/(W_{w\mathbf x}\circ\gamma)$ takes the value $1$ at $z_0$. The matrix $\gamma_N$ has the same trace as $\gamma$, and $\gamma$ is upper triangular modulo $N$. If the trace is $0$, then $\gamma^2=-1$ by the Cayley-Hamilton theorem, so $a^2\equiv-1\pmod N$, hence $a\in Z_2$. If the trace is $-1$, then $\gamma^2+\gamma+1=0$ by the Cayley-Hamilton theorem, so $a^2+a+1\equiv0\pmod N$, hence $a\in Z_3$, and $\gamma^3=1$, so $a^3\equiv1\pmod N$ and $\chi(a)=\chi(a^3)=0$. Let $(\mu,\nu)$ be the lower row of $\gamma_N$. As $\gamma$ fixes $z_0$, $\gamma_N$ fixes $Nz_0$, and as $\eta(Nz_0)\neq0$, the definition of $\kappa$ (\Cref{sq:ss:units}) gives $\kappa(\gamma_N)=1/(\mu Nz_0+\nu)$. The vector $(Nz_0,1)$ is an eigenvector of $\gamma_N$ with eigenvalue $\mu Nz_0+\nu$, and as $\det\gamma_N=1$, $\kappa(\gamma_N)$ is the other eigenvalue. The eigenvalues of $\gamma_N$ are $\pm i$ if its trace is $0$, and the two primitive cube roots of unity if its trace is $-1$.

The class of $a$ fixes the image $y$ of $z_0$ in $Y_1(N)$, and the function $c_{w,\chi}(\gamma)$ is the value of the cocycle at this class. By \Cref{sq:lem:ramification} a), b), every point $y\in Y_1(N)(\Qbar)$ with $I_y\neq1$ is the image of the fixed point of an element of $\G_H$ of trace $0$ or $-1$ whose class generates $I_y$. As $\tau\mapsto u_\tau(y)$ is a homomorphism on $I_y$ for every $1$-cocycle $u$, the class of $c_{w,\chi}$ lies in $\ker(\mathrm{ev})$ if and only if $(-1)^{\chi(a)}\kappa(\gamma_N)^w=1$ for every $\gamma\in\G_H$ of trace $0$ or $-1$, where $a$ is the upper left entry of $\gamma$. If $\gamma$ has trace $0$, this means that $w$ is even and $(-1)^{w/2}=(-1)^{\chi(a)}$. If $\gamma$ has trace $-1$, it means that $3\mid w$. By the first paragraph, the upper left entry of an element of $\G_H$ of trace $0$ (resp. $-1$) lies in $Z_2$ (resp. $Z_3$), and by \Cref{sq:lem:ramification} b) every element of $Z_2$ (resp. $Z_3$) is the upper left entry of such an element, which proves the lemma.
\end{proof}

\subsection{Binary and cubic relations}\label{ru:ss:relations}

Let $N\geq6$ and let $H$ be a subgroup of $(\Z/N\Z)^\times$ containing $-1$. For an orbit $O$ of $\bar H$ on $\{1,\dots,\mathfrak n\}$ the integer $\gcd(k,N)$ is the same for all $k\in O$, and we call $D_O=N/\gcd(k,N)$ the \textit{conductor} of $O$. Note that $D_O>1$. The map $k\mapsto k/\gcd(k,N)$ identifies $O$ with a set of integers in $[1,D_O/2]$ representing a coset of the image of $H$ in $(\Z/D_O\Z)^\times/\{\pm1\}$, so $|O|=t_{D_O}$. For an odd integer $a$ whose class modulo $N$ lies in $H$ and $i=2^j$ with $1\leq j\leq\ord_2(N)$, we define $\theta_i(a)\in\F_2$ by the rule of \Cref{ru:def:rule} b), applied to the integer $a$. For $i\in\mathcal I$ this is the character $\theta_i$ of \Cref{ru:def:rule}, evaluated at the class of $a$.

\begin{lemma}\label{ru:lem:orbitsign}
Let $N\geq6$, let $H$ be a subgroup of $(\Z/N\Z)^\times$ containing $-1$, let $O$ be an orbit of $\bar H$ on $\{1,\dots,\mathfrak n\}$ with conductor $D$, and let $a$ be an odd integer whose class modulo $N$ lies in $H$.
\begin{enumerate}
\item[a)] If $D$ is odd, then $(-1)^{L_a(\mathbf 1_O)}\equiv a^{|O|}\pmod D$. For every prime $p$ dividing $D$, $t_p$ divides $|O|$ and $L_a(\mathbf 1_O)\equiv(|O|/t_p)\,\theta_p(a)\pmod2$.
\item[b)] If $D$ is even and $i=2^{\ord_2(D)}$, then $t_i$ divides $|O|$ and $L_a(\mathbf 1_O)\equiv(|O|/t_i)\,\theta_i(a)\pmod2$.
\end{enumerate}
\end{lemma}

\begin{proof}
Let $g_0=N/D$. Then $O$ consists of the $g_0y$, where $y$ runs through a set $O'$ of integers in $[1,D/2]$ prime to $D$. For $y\in O'$ write $ay=\eps_yy'+Dx_y$ with $y'\in O'$, $\eps_y\in\{\pm1\}$ and $x_y\in\Z$, where we take $\eps_y=1$ if $D=2$. Then $y\mapsto y'$ is a permutation of $O'$. For $k=g_0y$ we have $ak=\eps_yg_0y'+Nx_y$ with $0<g_0y'<N$, so $\lfloor ak/N\rfloor$ is $x_y$ if $\eps_y=1$ and $x_y-1$ if $\eps_y=-1$. As $L_a(\mathbf 1_O)$ is the sum of the $\lfloor ak/N\rfloor$, $k\in O$, we obtain
$$(-1)^{L_a(\mathbf 1_O)}=\eps\cdot(-1)^X,\qquad\eps=\prod_{y\in O'}\eps_y,\quad X=\sum_{y\in O'}x_y.$$
The image of $H$ modulo a divisor $D'$ of $D$ is a quotient of its image modulo $D$, so $t_{D'}$ divides $t_D=|O|$.

a) Summing the identities $ay=\eps_yy'+Dx_y$ over $y\in O'$ and reducing modulo $2$, as $a$ and $D$ are odd and $\eps_y$ is odd, gives $X\equiv0\pmod2$. Multiplying the congruences $ay\equiv\eps_yy'\pmod D$ over $y\in O'$ and cancelling $\prod_yy=\prod_yy'$, which is prime to $D$, gives $a^{|O|}\equiv\eps=(-1)^{L_a(\mathbf 1_O)}\pmod D$. For a prime $p\mid D$ it follows that $(-1)^{L_a(\mathbf 1_O)}\equiv(a^{t_p})^{|O|/t_p}\equiv(-1)^{\theta_p(a)|O|/t_p}\pmod p$, and as $p$ is odd, $L_a(\mathbf 1_O)\equiv(|O|/t_p)\theta_p(a)\pmod2$.

b) All $y\in O'$ are odd, so $\eps_yy'-1$ is even and $ay\equiv\eps_yy'(1+Dx_y)\pmod{2D}$. Multiplying over $y\in O'$, cancelling $\prod_yy=\prod_yy'$, and using $(1+Dx)(1+Dx')\equiv1+D(x+x')\pmod{2D}$, we obtain $a^{|O|}\equiv\eps(1+DX)\pmod{2D}$. As $D/i$ is odd, $DX\equiv iX\pmod{2i}$, so
$$a^{|O|}\equiv\eps(1+iX)\pmod{2i}.$$
Let $\psi$ be the homomorphism from the group of the residues $\pm1,\pm1+i$ modulo $2i$ to $\{\pm1\}$ that is $1$ at $1$ and $i-1$ and $-1$ at $-1$ and $i+1$ (for $i=2$ these residues are $1$ and $3$), so that $(-1)^{\theta_i(a)}=\psi(a^{t_i})$. As $(1+i)^2\equiv1\pmod{2i}$, we have $1+iX\equiv(1+i)^X\pmod{2i}$, and as $\psi(-1)=\psi(1+i)=-1$, we obtain $\psi(a^{|O|})=\eps(-1)^X=(-1)^{L_a(\mathbf 1_O)}$. As the image of $H$ in $(\Z/i\Z)^\times/\{\pm1\}$ has order $t_i$, $a^{t_i}$ lies in this group, and $(-1)^{L_a(\mathbf 1_O)}=\psi(a^{t_i})^{|O|/t_i}=(-1)^{\theta_i(a)|O|/t_i}$.
\end{proof}

\begin{lemma}\label{ru:lem:squaresum}
Let $N\geq6$ be even, let $H$ be a subgroup of $(\Z/N\Z)^\times$ containing $-1$, and let $O$ be an orbit of $\bar H$ on $\{1,\dots,\mathfrak n\}$ with even conductor $D$, and put $j=\ord_2(D)$. Then $S_2(\mathbf 1_O)=(N/D)^2s$ with $s\equiv|O|u\pmod{2^{j+1}}$ for an odd integer $u$.
\end{lemma}

\begin{proof}
As in the proof of \Cref{ru:lem:orbitsign}, $O$ consists of the $(N/D)y$, where $y$ runs through a set $O'$ of odd integers representing a coset $y_0C$ of the image $C$ of $H$ in $(\Z/D\Z)^\times/\{\pm1\}$, so $s=\sum_{y\in O'}y^2$. Reduction modulo $2^j$ maps $C$ onto the image $C'$ of $H$ in $(\Z/2^j\Z)^\times/\{\pm1\}$, so it maps $y_0C$ onto $y_0C'$, with all fibres of size $|O|/t_{2^j}$. As the square of an odd integer modulo $2^{j+1}$ depends only on its class in $(\Z/2^j\Z)^\times/\{\pm1\}$, we obtain
$$s\equiv\frac{|O|}{t_{2^j}}\,y_0^2\sum_xx^2\pmod{2^{j+1}},$$
where $x$ runs through integers representing the elements of $C'$. By \Cref{sq:lem:squares} a), applied to $p=2$ and the image of $H$ in $(\Z/2^j\Z)^\times$, this sum is congruent to $t_{2^j}$ times an odd integer modulo $2^{j+1}$.
\end{proof}

\begin{lemma}\label{ru:lem:binary}
Let $N\geq6$ and let $H$ be a subgroup of $(\Z/N\Z)^\times$ containing $-1$. Then the image of $\mathcal Q$ under the homomorphism $\mathcal P\to\Z/4\Z\oplus L$, $(w,\chi)\mapsto(w\bmod4,\chi)$, is $R$.
\end{lemma}

\begin{proof}
Let $n=\ord_2(N)$, and let $\mathcal Q_2$ be the image of $\mathcal Q$. For an orbit $O$ of $\bar H$ on $\{1,\dots,\mathfrak n\}$ and an odd integer $a$ whose class lies in $H$, we put $r_a(O)=(|O|\bmod4,\ L_a(\mathbf 1_O)\bmod2)\in\Z/4\Z\oplus\F_2$. Let $I\in\Pi^{\bar H}$ with $S_2(I)\equiv0\pmod m$, and write $I=\sum_OI_O\mathbf 1_O$. By \Cref{ru:lem:cocycles} b), $\sigma_I(a)\equiv L_a(I)\pmod2$, and
\begin{equation}\label{ru:eq:rows}
(S_0(I)\bmod4,\sigma_I(a))=\sum_OI_O\,r_a(O).
\end{equation}
By \Cref{ru:lem:orbitsign}, $r_a(O)=(|O|/t_i)(t_i\bmod4,\theta_i(a))$, where $i$ is a prime dividing $D_O$ if $D_O$ is odd, and $i=2^{\ord_2(D_O)}$ if $D_O$ is even. If $D_O$ is odd or $\ord_2(D_O)<n$, then $i\in\mathcal I$, and $r_a(O)$ is the value at $a$ of the multiple $(|O|/t_i)(t_i,\theta_i)$ of a generator of $R$. We call the orbits with $\ord_2(D_O)=n\geq1$ the \textit{top orbits}.

We show that $\mathcal Q_2\subseteq R$. If $n=0$, there are no top orbits, and \eqref{ru:eq:rows} shows that the image of $(S_0(I),\sigma_I)$ lies in $R$. Let $n\geq1$ and $t=t_{2^n}$, and put $s_O=S_2(\mathbf 1_O)$ for an orbit $O$. The top orbits are the orbits whose elements are odd, so $s_O\equiv|O|\pmod4$ for a top orbit and $s_O\equiv0\pmod4$ for the other orbits. For a top orbit, $N/D_O$ is odd and $t$ divides $|O|$, and by \Cref{ru:lem:squaresum}, $s_O\equiv|O|u_O\pmod{2^{n+1}}$ with $u_O$ odd. As $t$ divides $2^n$, it follows that $s_O/t\equiv|O|/t\pmod2$. For an orbit with $j=\ord_2(D_O)$, $1\leq j<n$, \Cref{ru:lem:squaresum} shows that $s_O$ is divisible by $2^{2(n-j)}t_{2^j}$, as $t_{2^j}$ divides $|O|$ and $2^{j+1}$. The kernel of the reduction from the image of $H$ in $(\Z/2^n\Z)^\times/\{\pm1\}$ to its image in $(\Z/2^j\Z)^\times/\{\pm1\}$ has order at most $2^{n-j}$, so $t$ divides $2^{n-j}t_{2^j}$, as both are powers of $2$, and $2^{2(n-j)}t_{2^j}$ is divisible by $2^{n-j}t$, hence by $2t$. For an orbit with odd conductor, all elements are divisible by $2^n$, so $s_O$ is divisible by $2^{2n}$, hence by $2t$. By \Cref{ru:lem:orbitsign} b), $r_a(O)=(|O|\bmod4,(|O|/t)\,\theta_{2^n}(a))$ for a top orbit. It follows that every $I=\sum_OI_O\mathbf 1_O\in\Pi^{\bar H}$ satisfies
\begin{equation}\label{ru:eq:top}
\sum_{O\text{ top}}I_O\,r_a(O)=\bigl(S_2(I)\bmod4,\ (S_2(I)/t)\,\theta_{2^n}(a)\bigr).
\end{equation}
If $2^{n+1}$ divides $S_2(I)$, in particular if $S_2(I)\equiv0\pmod m$, then both coordinates vanish, so the top orbits contribute $0$ to \eqref{ru:eq:rows}. So $\mathcal Q_2\subseteq R$.

We show that $R\subseteq\mathcal Q_2$. Let $k_0$ be an integer with $k_0\equiv1\pmod4$ and $k_0\equiv0\pmod{N/2^n}$. If $I\in\Pi^{\bar H}$ satisfies $S_2(I)\equiv0\pmod{2^{n+1}}$ (no condition if $n=0$), then $S_2(k_0I)\equiv0\pmod m$, and by \eqref{ru:eq:rows} the image of $(S_0(k_0I),\sigma_{k_0I})$ in $\Z/4\Z\oplus L$ takes the value $\sum_OI_Or_a(O)$ at $a$. Let $i\in\mathcal I$, and let $O_i$ be the orbit of $N/i$, whose conductor is $i$. By \Cref{ru:lem:orbitsign}, $r_a(O_i)=(t_i,\theta_i(a))$. If $n=0$, then $k_0\mathbf 1_{O_i}$ shows that $(t_i,\theta_i)\in\mathcal Q_2$. Let $n\geq1$, and let $O_*$ be the orbit of $N/2^n$, a top orbit with $|O_*|=t$. Then $s_{O_*}/t$ is odd, and $t$ divides $s_{O_i}$, as $O_i$ is not a top orbit. So there is an integer $y$ with $s_{O_i}+ys_{O_*}\equiv0\pmod{2^{n+1}}$. For $I=\mathbf 1_{O_i}+y\mathbf 1_{O_*}$ the top orbit $O_*$ contributes $0$ by \eqref{ru:eq:top}, so the value at $a$ of the image of $k_0I$ is $r_a(O_i)=(t_i,\theta_i(a))$. So $(t_i,\theta_i)\in\mathcal Q_2$.
\end{proof}

\begin{lemma}\label{ru:lem:cubic}
Let $N\geq6$ and let $H$ be a subgroup of $(\Z/N\Z)^\times$ containing $-1$. The image of $\mathcal Q$ under the homomorphism $\mathcal P\to\Z/3\Z$, $(w,\chi)\mapsto w\bmod3$, is $0$ if $N$ is odd, $9\nmid N$ and $3\mid t_p$ for every prime $p\neq3$ dividing $N$, and it is $\Z/3\Z$ otherwise.
\end{lemma}

\begin{proof}
Suppose first that $N$ is even, or that $3\nmid t_p$ for a prime $p\neq3$ dividing $N$; if $N$ is even, let $p=2$, so $t_p=1$. Let $O$ be the orbit of $N/p$, so $|O|=t_p$, and every element of $O$ is divisible by $N/p$. So $I=p^2\mathbf 1_O$ satisfies $S_2(I)=p^2\sum_{k\in O}k^2\equiv0\pmod{N^2}$, hence $S_2(I)\equiv0\pmod m$, as $m$ divides $N^2$, and $S_0(I)=p^2t_p\not\equiv0\pmod3$. Suppose now that $N$ is odd and $9\mid N$. As $a\equiv\pm1\pmod3$ for $a\in H$, $\{N/3\}$ is an orbit, and $S_0(\mathbf 1_{\{N/3\}})=1$ and $S_2(\mathbf 1_{\{N/3\}})=N\cdot N/9\equiv0\pmod N$, where $m=N$. In all these cases the image is $\Z/3\Z$.

Suppose finally that $N$ is odd, $9\nmid N$, and $3\mid t_p$ for every prime $p\neq3$ dividing $N$, and let $I\in\Pi^{\bar H}$ with $S_2(I)\equiv0\pmod m$. Let $O$ be an orbit with conductor $D$. If a prime $p\neq3$ divides $D$, then $t_p$ divides $|O|$ by \Cref{ru:lem:orbitsign}, so $3\mid|O|$. Otherwise $D=3$, as $D>1$ and $9\nmid N$, and then $O=\{N/3\}$. If $3\nmid N$, all orbits are of the first kind, and $S_0(I)=\sum_OI_O|O|\equiv0\pmod3$. Let $3\mid N$, so $3\parallel N$. For an orbit $O$ of the first kind, $k^2\bmod3$ is the same for all $k\in O$, as $O$ consists of the $[ak]$, $a\in H$, and $[ak]^2\equiv a^2k^2\equiv k^2\pmod3$, as $3\mid N$ and $3\nmid a$. As $3\mid|O|$, it follows that $S_2(\mathbf 1_O)\equiv0\pmod3$, while $S_2(\mathbf 1_{\{N/3\}})=(N/3)^2\equiv1\pmod3$. As $3\mid m$, reducing $S_2(I)$ modulo $3$ shows that the coefficient of $I$ on $\{N/3\}$ is divisible by $3$, and again $S_0(I)=\sum_OI_O|O|\equiv0\pmod3$.
\end{proof}

\subsection{The labels and the proof of the rule}\label{ru:ss:proof}

\begin{proposition}\label{ru:prop:labels}
Let $N\geq6$ and let $H$ be a subgroup of $(\Z/N\Z)^\times$ containing $-1$. For $(w,\chi)\in\mathcal P$, the class of $c_{w,\chi}$ lies in the kernel of the map $\mathrm{ev}$ of \Cref{sq:thm:a} if and only if $(w\bmod4,\chi)\in\mathcal N$, and $w\equiv0\pmod3$ when $Z_3\neq\emptyset$. For such $(w,\chi)$ we call the element $((w\bmod4,\chi)+R,\ w\bmod3)$ of $(\mathcal N/R)\times(\Z/3\Z)^c$, in which the second coordinate is omitted if $c=0$, the \textit{label} of $(w,\chi)$. Then $R\subseteq\mathcal N$, and the map that sends the class of $c_{w,\chi}$ in $\cE_H(N)$ (\Cref{sq:thm:a} c)) to the label of $(w,\chi)$ is a well defined isomorphism
$$\cE_H(N)\simeq(\mathcal N/R)\times(\Z/3\Z)^c.$$
\end{proposition}

\begin{proof}
Let $\mathcal P_{\mathrm{ell}}$ be the group of the $(w,\chi)\in\mathcal P$ such that $(w\bmod4,\chi)\in\mathcal N$, and $3\mid w$ if $Z_3\neq\emptyset$. The conditions of \Cref{ru:lem:evaluation} are the conditions defining $\mathcal P_{\mathrm{ell}}$, so by \Cref{sq:thm:a} c) and \Cref{ru:lem:cocycles} c), $\cE_H(N)\simeq\mathcal P_{\mathrm{ell}}/\mathcal Q$, the class of $c_{w,\chi}$ corresponding to $(w,\chi)$. In particular $\mathcal Q\subseteq\mathcal P_{\mathrm{ell}}$. The group $\mathcal P$ has exponent dividing $12$, and the map $(w,\chi)\mapsto((w\bmod4,\chi),w\bmod3)$ is an isomorphism from $\mathcal P$ onto $\mathcal N_0\times\Z/3\Z$, where $\mathcal N_0$ is the group of the $(w',\chi)\in\Z/4\Z\oplus L$ with $\chi(-1)\equiv w'\pmod2$. It maps $\mathcal P_{\mathrm{ell}}$ onto $\mathcal N\times\Z/3\Z$ if $Z_3=\emptyset$, and onto $\mathcal N\times0$ otherwise. As $9(w,\chi)$ and $4(w,\chi)$ correspond to $((w\bmod4,\chi),0)$ and $(0,w\bmod3)$, a subgroup of $\mathcal P$ is the product of its images in $\mathcal N_0$ and in $\Z/3\Z$. So, by \Cref{ru:lem:binary}, $\mathcal Q$ corresponds to $R\times Q_3$, where $Q_3$ is the image of $\mathcal Q$ in $\Z/3\Z$, and $R\subseteq\mathcal N$ as $\mathcal Q\subseteq\mathcal P_{\mathrm{ell}}$. Hence $\mathcal P_{\mathrm{ell}}/\mathcal Q\simeq(\mathcal N/R)\times(\Z/3\Z)/Q_3$ if $Z_3=\emptyset$, and $\mathcal P_{\mathrm{ell}}/\mathcal Q\simeq\mathcal N/R$ otherwise, in which case $Q_3=0$ as $\mathcal Q\subseteq\mathcal P_{\mathrm{ell}}$. By \Cref{ru:lem:cubic} and the definition of $c$, the factor $(\Z/3\Z)/Q_3$ is present and equal to $\Z/3\Z$ if and only if $c=1$, which proves the proposition.
\end{proof}

\begin{lemma}\label{ru:lem:count}
Let $N\geq6$, let $H$ be a subgroup of $(\Z/N\Z)^\times$ containing $-1$, and let $H[2]$, $L$, $\Theta$, $\mathcal N$ and $R$ be as in \Cref{ru:def:rule}. Let $\mathcal N_0$ be the group of the $(w,\chi)\in\Z/4\Z\oplus L$ with $\chi(-1)\equiv w\pmod2$, and let $\mathrm{pr}\colon\Z/4\Z\oplus L\to L$ be the projection $(w,\chi)\mapsto\chi$. Then $\mathrm{pr}(\mathcal N_0)=L$, $\mathcal N_0\cap\ker(\mathrm{pr})=\{0,(2,0)\}$ and $\mathrm{pr}(R)=\Theta$.
\begin{enumerate}
\item[a)] If $Z_2\neq\emptyset$, then $\mathrm{pr}$ maps $\mathcal N$ isomorphically onto the group of the $\chi\in L$ that vanish on $H[2]$.
\item[b)] If $Z_2=\emptyset$, then $-1\notin H^2$, $\mathcal N=\mathcal N_0$ and $2\mathcal N=\{0,(2,0)\}$.
\end{enumerate}
\end{lemma}

\begin{proof}
For $\chi\in L$ the element $(\chi(-1),\chi)$ lies in $\mathcal N_0$, and the elements of $\mathcal N_0$ with $\chi=0$ are the $(w,0)$ with $w$ even. So $\mathrm{pr}(\mathcal N_0)=L$ and $\mathcal N_0\cap\ker(\mathrm{pr})=\{0,(2,0)\}$. As $R$ is generated by the $(t_i\bmod4,\theta_i)$, $\mathrm{pr}(R)=\Theta$.

a) Let $a_0\in Z_2$. For $a\in H$ we have $(a_0a)^2=-a^2$, so $Z_2=a_0H[2]$. Let $(w,\chi)\in\mathcal N$. The condition at $a_0$ in the definition of $\mathcal N$ shows that $w$ is even and $w=2\chi(a_0)$ in $\Z/4\Z$, and the condition at $a_0a$ with $a\in H[2]$ then gives $\chi(a)=\chi(a_0a)-\chi(a_0)=0$. Conversely, if $\chi\in L$ vanishes on $H[2]$, then $(2\chi(a_0),\chi)\in\mathcal N$, as $\chi(-1)=0$ and $\chi(a_0a)=\chi(a_0)$ for $a\in H[2]$. So $\mathrm{pr}$ maps $\mathcal N$ bijectively onto the group of the characters that vanish on $H[2]$.

b) If $-1=a^2$ with $a\in H$, then $a\in Z_2$. So $-1\notin H^2$, and $\mathcal N=\mathcal N_0$, as the conditions in the definition of $\mathcal N$ that involve $Z_2$ are empty. As $L$ is the dual of $H/H^2$, in which the image of $-1$ is not zero, there is $\chi\in L$ with $\chi(-1)=1$. Then $(1,\chi)\in\mathcal N$ and $2(1,\chi)=(2,0)$. As $2(w,\chi)=(2w,0)$ for every $(w,\chi)$, we get $2\mathcal N=\{0,(2,0)\}$.
\end{proof}

\begin{proof}[Proof of \Cref{ru:thm:b}]
For $N\leq4$ the curve $X_1(N)$ has genus $0$ (\Cref{ss:curves}), and $X_1(5)$ has genus $0$ by the genus formula \cite[Theorem 3.1.1]{DS}, as $\pm\G_1(5)$ has index $12$ in $\SL_2(\Z)$, no elliptic points, and four cusps. So for $N\leq5$ the curve $X_H(N)$, a quotient of $X_1(N)$, has genus $0$, and $\cE_H(N)=0$. Let $N\geq6$. By \Cref{ru:prop:labels}, $R\subseteq\mathcal N$ and $\cE_H(N)\simeq(\mathcal N/R)\times(\Z/3\Z)^c$, and $\mathcal N/R$ is a $2$-group of exponent dividing $4$, as $\mathcal N\subseteq\Z/4\Z\oplus L$. So $\cE_H(N)[2^\infty]\simeq\mathcal N/R$. Let $\mathrm{pr}$ be as in \Cref{ru:lem:count}.

If $Z_2\neq\emptyset$, then $\mathrm{pr}$ maps $\mathcal N$ isomorphically onto the group of the characters that vanish on $H[2]$ (\Cref{ru:lem:count} a)), and it maps $R\subseteq\mathcal N$ onto $\Theta$. So $\Theta$ is contained in this group, and $\mathcal N/R$ is isomorphic to its quotient by $\Theta$, which is a).

Suppose now that $Z_2=\emptyset$, so $\mathcal N=\mathcal N_0$ and $2\mathcal N=\{0,(2,0)\}$ by \Cref{ru:lem:count} b). As $\mathrm{pr}$ maps $\mathcal N$ onto $L$ with kernel $\{0,(2,0)\}$ and $R$ onto $\Theta$, it induces an isomorphism from $\mathcal N/(R+\{0,(2,0)\})$ onto $L/\Theta$, which gives b). In c), $R$ does not contain $(2,0)$, so $\mathcal N/R$ has order $2|L/\Theta|$, and $2(\mathcal N/R)=(2\mathcal N+R)/R$ has order $2$. So $\mathcal N/R\simeq\Z/4\Z\times(\Z/2\Z)^{\dim(L/\Theta)-1}$, as $\mathcal N/R$ is killed by $4$ and has order $2|L/\Theta|$. In particular $|L/\Theta|\geq2$, so $\Theta\neq L$, which gives c). In a) and b) the group $\mathcal N/R$ is killed by $2$, which gives the last statement.
\end{proof}

\subsection{The kernel of the pull-back to \texorpdfstring{$X_1(N)$}{X1(N)}}

\begin{lemma}\label{ru:lem:kernel}
Let $N\geq6$ and let $H$ be a subgroup of $(\Z/N\Z)^\times$ containing $-1$. Let $K$ be the kernel of $\pi^*\colon J_H(N)(\Q)\to J_1(N)(\Q)$.
\begin{enumerate}
\item[a)] Let $x\in K$, let $E$ be a $G_\Q$-stable divisor of degree $0$ on $X_H(N)$ with class $x$, and let $f\in\cF_1(N)^\times$ with $\pi^*E=\divv(f)$. Then $f/(gf)=(-1)^{\chi_x(g)}$ for $g\in\bar H$, with $\chi_x\in L$ depending only on $x$, and $x\mapsto\chi_x$ is an isomorphism from $K$ onto the group of the $\chi\in L$ with $\chi(-1)=0$ that vanish on the stabilizer in $\bar H$ of every point of $X_1(N)(\Qbar)$, the cusps included. In particular $K\subseteq J_H(N)(\Q)_\tor$ is killed by $2$, and the image of $x$ in $\cE_H(N)$ is the class of the constant cocycle $c_{0,\chi_x}$.
\item[b)] A character $\chi\in L$ with $\chi(-1)=0$ vanishes on these stabilizers if and only if $\chi(a)=0$ for every $a\in Z_2$ and for every $a\in H$ with $(a-1)^2\equiv0\pmod N$.
\item[c)] An element of $\cE_H(N)$ with label $((w',\chi')+R,k)$ (\Cref{ru:prop:labels}) lies in the image of $K$ if and only if $k=0$ (when $c=1$) and the coset $(w',\chi')+R$ contains an element $(0,\chi)$ with $\chi(a)=0$ for every $a\in H$ with $(a-1)^2\equiv0\pmod N$.
\end{enumerate}
\end{lemma}

\begin{proof}
a) As $\pi^*x=0$, the $G_\Q$-stable divisor $\pi^*E$ is principal, so $f$ exists by \Cref{lem:ratdiv}. We apply \Cref{sq:lem:descent} c) to $X'=X_1(N)$ and $G=\bar H$. As $X_1(N)$ is projective, $\cO(X_1(N))^\times=\Q^\times$, on which $\bar H$ acts trivially. So the $1$-cocycles are the homomorphisms from $\bar H$ to $\Q^\times$, which take values in $\{\pm1\}$, the coboundaries are trivial, and $\mathrm{ev}_P(u)$ is the restriction of $u$ to $I_P$. The homomorphisms $\bar H\to\{\pm1\}$ are the $(-1)^\chi$ with $\chi\in L$ and $\chi(-1)=0$, and the kernel of $\pi^*$ on the classes of $G_\Q$-stable divisors on $X_H(N)$ is $K$, as $\pi^*$ multiplies degrees by $|\bar H|$. So \Cref{sq:lem:descent} c) gives the isomorphism $x\mapsto\chi_x$, and $2K=0$. By \Cref{sq:thm:a} c), applied with this $f$, the image of $x$ in $\cE_H(N)$ is the class of $(-1)^{\chi_x}=c_{0,\chi_x}$.

b) By \Cref{sq:lem:ramification} b), every nontrivial stabilizer of a point of $Y_1(N)(\Qbar)$ is generated by the class of an element of $Z_2\cup Z_3$, and the class of every element of $Z_2\cup Z_3$ lies in such a stabilizer. If $a\in Z_3$, then $a^3=1$, so $\chi(a)=0$. So $\chi$ vanishes on the stabilizers of the points of $Y_1(N)(\Qbar)$ if and only if it vanishes on $Z_2$. By \Cref{sq:lem:ramification} c), the union of the stabilizers of the cusps is the image of the set of the $a\in H$ with $(a-1)^2\equiv0\pmod N$.

c) As $W_0=1$, the constant cocycle $(-1)^\chi$ is $c_{0,\chi}$, and its label is $((0,\chi)+R,0)$. If $(0,\chi)\in(w',\chi')+R$, then $(0,\chi)\in\mathcal N$, as $R\subseteq\mathcal N$, so $\chi(-1)=0$ and $\chi(a)=0$ for $a\in Z_2$. So c) follows from a), b) and \Cref{ru:prop:labels}.
\end{proof}

%% file: sections/14_generators.tex
\providecommand{\cE}{\mathcal{E}}

\section{Generators and relations}\label{gr:sec:group}

We now describe generators and relations of the groups $J_H(N)(\Q)_\tor$. By \Cref{sq:thm:a} and \Cref{ru:sec:rule}, the elements of $\cE_H(N)$ are the classes of the cocycles $c_{w,\chi}$ of \Cref{ru:ss:cocycles} for the pairs $(w,\chi)$ of \Cref{gr:def:admissible}. For each label we construct a lift by descending the divisor of a rational function from $Y_1(N)$ to $Y_H(N)$ and subtracting a multiple of the cusp $\infty$ to obtain degree $0$ (\Cref{gr:thm:c}). Using a modular form, we choose a lift for which multiplication by the order of the label gives the class of an explicit cuspidal divisor (\Cref{gr:prop:forms,gr:prop:relations}).

We use the notation of \Cref{sq:sec:sequence,ru:sec:rule}. For $g\in\bar H$ we write $c_{w,\chi}(g)$ for $c_{w,\chi}(\gamma)$, where $\gamma\in\G_H$ has upper left entry in the class $g$ (\Cref{ru:lem:cocycles} a)). For an integer $w$, a function $F$ on $\HH$ and $\gamma\in\SL_2(\Z)$ with lower row $(\mu,\nu)$ we put
$$(F|_w\gamma)(z)=(\mu z+\nu)^{-w}F(\gamma z).$$
Then $F|_w(\gamma\gamma')=(F|_w\gamma)|_w\gamma'$ for $\gamma,\gamma'\in\SL_2(\Z)$.

\subsection{Generators}\label{gr:ss:generators}

\begin{definition}\label{gr:def:admissible}
Let $N\geq6$ and let $H$ be a subgroup of $(\Z/N\Z)^\times$ containing $-1$. Let $w$ be an integer and $\chi\in L$ with $\chi(-1)\equiv w\pmod2$. We call the pair $(w,\chi)$ \textit{admissible} if $(w\bmod4,\chi)\in\mathcal N$ (\Cref{ru:def:rule}), and $w\equiv0\pmod3$ when $Z_3\neq\emptyset$. The \textit{label} of an admissible pair is the label of its image in $\mathcal P$ (\Cref{ru:prop:labels}).
\end{definition}

So $(w,\chi)$ is admissible if and only if $w$ is even and $\chi(a)\equiv w/2\pmod2$ for every $a\in Z_2$ when $Z_2\neq\emptyset$, and $3\mid w$ when $Z_3\neq\emptyset$. By \Cref{ru:lem:evaluation}, these are the pairs for which the class of $c_{w,\chi}$ lies in the kernel of the map $\mathrm{ev}$ of \Cref{sq:thm:a}.

\begin{theorem}\label{gr:thm:c}
Let $N\geq6$ and let $H$ be a subgroup of $(\Z/N\Z)^\times$ containing $-1$.
\begin{enumerate}
\item[a)] Let $(w,\chi)$ be an admissible pair. There is $f\in\cF_1(N)^\times$ with $f/(gf)=c_{w,\chi}(g)$ for every $g\in\bar H$. For every such $f$, the restriction of $\divv(f)$ to $Y_1(N)$ is $\pi^*E$ for a $G_\Q$-stable divisor $E$ on $Y_H(N)$, and the class $x$ of the divisor $E-\deg(E)\cdot\infty$ on $X_H(N)$ lies in $J_H(N)(\Q)_\tor$. The isomorphism of \Cref{sq:thm:a} c) maps the image of $x$ in $\cE_H(N)$ to the class of $c_{w,\chi}$, and the isomorphism of \Cref{ru:prop:labels} maps it to the label of $(w,\chi)$. In particular this image does not depend on $f$. We call the points of $J_H(N)(\Q)_\tor$ with this image the \textit{lifts} of $(w,\chi)$. They form a coset of $C_H(N)$.
\item[b)] Every element of $\cE_H(N)$ is the image of the lifts of an admissible pair.
\item[c)] Let $(w_j,\chi_j)$, $j\in\mathcal J$, be admissible pairs whose labels generate $(\mathcal N/R)\times(\Z/3\Z)^c$, and for every $j\in\mathcal J$ let $x_j$ be a lift of $(w_j,\chi_j)$. Then
$$J_H(N)(\Q)_\tor=C_H(N)+\sum_{j\in\mathcal J}\Z x_j.$$
\end{enumerate}
\end{theorem}

\begin{proof}
a) By \Cref{ru:lem:evaluation}, as $(w,\chi)$ is admissible, the class of $c_{w,\chi}$ lies in $\ker(\mathrm{ev})$. As $c_{w,\chi}$ is a $1$-cocycle of $\bar H$ with values in $U^1(N)$ (\Cref{ru:lem:cocycles} a)), Hilbert's theorem 90 gives $f\in\cF_1(N)^\times$ with $f/(gf)=c_{w,\chi}(g)$ for every $g\in\bar H$. For any such $f$, the inverse constructed in the proof of \Cref{sq:thm:a} c) gives a $G_\Q$-stable divisor $E$ on $Y_H(N)$ with $\pi^*E=\divv(f)$ on $Y_1(N)$, and the class $x$ of $E-\deg(E)\cdot\infty$ is a rational torsion point whose image in $\cE_H(N)$ corresponds to the class of $c_{w,\chi}$. By \Cref{ru:prop:labels} this image corresponds to the label of $(w,\chi)$, so it does not depend on the choice of $f$. Its lifts form a coset of $C_H(N)$.

b) By \Cref{ru:lem:cocycles} c), every class in $H^1(\bar H,U^1(N))$ is the class of a cocycle $c_{w,\chi}$ with $w$ an integer and $\chi\in L$, $\chi(-1)\equiv w\pmod2$, and by \Cref{ru:prop:labels} it lies in $\ker(\mathrm{ev})$ if and only if $(w,\chi)$ is admissible. So b) follows from a) and \Cref{sq:thm:a} c).

c) By a), the images of the $x_j$ in $\cE_H(N)=J_H(N)(\Q)_\tor/C_H(N)$ correspond to the labels of the $(w_j,\chi_j)$ under an isomorphism, so they generate $\cE_H(N)$.
\end{proof}

The functions $f$ of \Cref{gr:thm:c} a) are quotients of modular forms of weight $w$ by a fixed form without zeros and poles on $\HH$. Let $N\geq6$, let $H$ be a subgroup of $(\Z/N\Z)^\times$ containing $-1$, let $w$ be an integer and $\chi\in L$ with $\chi(-1)\equiv w\pmod2$. We call a nonzero meromorphic function $F$ on $\HH$ a \textit{form of type $(w,\chi)$} if $F|_w\gamma=(-1)^{\chi(a)}F$ for every $\gamma\in\G_H$ with upper left entry $a$, if $F$ is meromorphic at the cusps, and if the expansion of $F$ at $\infty$, which is a series in $q$ as $F|_wT=F$, lies in $\Q((q))$. Let $P\in Y_1(N)(\C)$ be the image of $z\in\HH$. The order $\ord_z(F)$ does not depend on the choice of $z$, as $F(\gamma z)=(\mu z+\nu)^wF(z)$ for $\gamma\in\G_1(N)$ with lower row $(\mu,\nu)$, and we put $\ord_P(F)=\ord_z(F)$. We call $\sum_P\ord_P(F)\,P$ the \textit{divisor of $F$ on $Y_1(N)$}. For $F\in\cF_1(N)^\times$ it is the restriction of $\divv(F)$ to $Y_1(N)$, as $\G_1(N)$ has no elliptic points (\Cref{ss:curves}).

\begin{proposition}\label{gr:prop:forms}
Let $N\geq6$, let $H$ be a subgroup of $(\Z/N\Z)^\times$ containing $-1$, let $w$ be an integer and $\chi\in L$ with $\chi(-1)\equiv w\pmod2$, and put
$$A_w=\frac{\eta(Nz)^{2w}}{W_{w\mathbf x}}.$$
\begin{enumerate}
\item[a)] The map $F\mapsto F/A_w$ is a bijection from the set of the forms of type $(w,\chi)$ onto the set of the $f\in\cF_1(N)^\times$ with $f/(gf)=c_{w,\chi}(g)$ for every $g\in\bar H$. In particular forms of type $(w,\chi)$ exist, and the quotient of two of them lies in $\Q(X_H(N))^\times$.
\item[b)] Suppose that $(w,\chi)$ is admissible, and let $F$ be a form of type $(w,\chi)$. Then there is a $G_\Q$-stable divisor $E_F$ on $Y_H(N)$ such that $\pi^*E_F$ is the divisor of $F$ on $Y_1(N)$, and the class of $E_F-\deg(E_F)\cdot\infty$ is a lift of $(w,\chi)$.
\end{enumerate}
\end{proposition}

\begin{proof}
a) Let $\gamma\in\G_H$ have upper row $(a,\beta)$ and lower row $(\mu,\nu)$. The matrix $\gamma_N$ has lower row $(\mu/N,\nu)$ and maps $Nz$ to $N\gamma z$, so the definition of $\kappa$ gives $\eta(N\gamma z)^2=\kappa(\gamma_N)(\mu z+\nu)\eta(Nz)^2$. Hence
$$A_w|_w\gamma=\kappa(\gamma_N)^w\,\frac{W_{w\mathbf x}}{W_{w\mathbf x}\circ\gamma}\,A_w=(-1)^{\chi(a)}c_{w,\chi}(\gamma)A_w.$$
The function $A_w$ has no zeros and poles on $\HH$, as $\eta$ (by its product expansion) and the $E_k$ (\Cref{mx:lem:yang} a)) have none. It is meromorphic at the cusps, as $A_w^{12}=\Delta(Nz)^w/W_{12w\mathbf x}$, where $\Delta=\eta^{24}$ and $W_{12w\mathbf x}\in U^1(N)$ by \Cref{sq:thm:streng}, as $12w\mathbf x\in\Lambda$. By the product expansions of $\eta$ and of the $E_k$ (\Cref{mx:ss:columns}), the expansion of $A_w$ at $\infty$ is $q^t$ times an element of $1+q\Z[[q]]$, where $t=Nw/12$ minus the order of $W_{w\mathbf x}$ at $\infty$. By \Cref{mx:lem:yang} d) this order is
$$\frac{S_2(w\mathbf x)}{2N}-\frac{S_1(w\mathbf x)}2+\frac{NS_0(w\mathbf x)}{12}=\frac{Nw}{12},$$
as $S_0(\mathbf x)=1$ and $S_1(\mathbf x)=S_2(\mathbf x)=0$. So $t=0$.

Let $F$ be a form of type $(w,\chi)$, and $f=F/A_w$. Then $f$ is meromorphic on $\HH$ and at the cusps, its expansion at $\infty$ lies in $\Q((q))$, and for $\gamma\in\G_H$ with upper left entry $a$,
$$f\circ\gamma=\frac{F|_w\gamma}{A_w|_w\gamma}=\frac f{c_{w,\chi}(\gamma)}.$$
If $\gamma\in\G_1(N)$, then $c_{w,\chi}(\gamma)=1$, as $c_{w,\chi}$ is a $1$-cocycle of $\bar H$. So $f\in\cF_1(N)^\times$ (\Cref{prop:model}), and $f/(gf)=c_{w,\chi}(g)$ for every $g\in\bar H$. Conversely, if $f\in\cF_1(N)^\times$ satisfies $f/(gf)=c_{w,\chi}(g)$ for every $g\in\bar H$, then the same identities show that $fA_w$ is a form of type $(w,\chi)$. Such $f$ exist by Hilbert's theorem 90, as in the proof of \Cref{gr:thm:c} a). If $f_1$ and $f_2$ are two of them, then $f_1/f_2$ is fixed by $\bar H$, so it lies in $\Q(X_H(N))^\times$.

b) As $A_w$ has no zeros and poles on $\HH$, the divisor of $F$ on $Y_1(N)$ is the restriction of $\divv(F/A_w)$ to $Y_1(N)$. By a), $F/A_w$ is a function $f$ as in \Cref{gr:thm:c} a), which proves b).
\end{proof}

\begin{remark}\label{gr:rem:hodge}
The forms of type $(w,\chi)$ are sections of a line bundle. Let $\omega$ be the line bundle on $X_1(N)$ of invariant differentials of the universal generalized elliptic curve with an embedding of $\mu_N$ \cite[Section 12.3]{DI}. Over the image of $z\in\HH$ in $Y_1(N)(\C)$ this curve is $\C/(\Z+\Z z)$ (\Cref{ss:curves}), and $F\mapsto F(z)\,(2\pi i\,du)^{\otimes w}$, where $u$ is the coordinate on $\C$, identifies the meromorphic modular forms of weight $w$ for $\G_1(N)$ with the meromorphic sections of $\omega^{\otimes w}$. At the cusp $\infty$ the differential $2\pi i\,du$ is the canonical differential of the Tate curve, so by the $q$-expansion principle \cite[Theorem 12.3.4]{DI}, applied to holomorphic forms, and by \Cref{prop:model}, applied to quotients of forms of the same weight, the forms with expansion at $\infty$ in $\Q((q))$ are the sections defined over $\Q$. So the forms of type $(w,\chi)$ are the nonzero rational sections of $\omega^{\otimes w}$ on which $\G_H$ acts by the signs $(-1)^{\chi(a)}$. For admissible $(w,\chi)$, \Cref{gr:prop:forms} b) says that the class of $c_{w,\chi}$ in $\cE_H(N)\simeq\Pic(Y_H(N))_\tor$ (\Cref{sq:thm:a} a)) is the class of the line bundle on $Y_H(N)$ obtained from $\omega^{\otimes w}$, with the action of $H$ by the diamond operators twisted by the character $a\mapsto(-1)^{\chi(a)}$, by descent along $\pi$. The twisted action factors through $\bar H$, as $-1$ acts on $\omega^{\otimes w}$ by $(-1)^w$ and $\chi(-1)\equiv w\pmod2$. The divisor $E_F$ is the divisor of the section $F$ of this line bundle.
\end{remark}

\subsection{Relations}\label{gr:ss:relations}

Let $N\geq6$ and let $P$ be a cusp of $X_1(N)$. We choose $\xi\in\SL_2(\Z)$ such that $\xi\infty$ represents $P$, and we let $(\alpha,\nu)$ be the first column of $\xi$. So $P=[\alpha,\nu]$ in the notation of \Cref{hk:ss:diamond}, and we put
$$d_P=\gcd(\nu,N),\qquad h_P=N/d_P.$$
Let $w$ be an integer and let $G$ be a meromorphic function on $\HH$ such that $G|_w\delta$ is a constant multiple of $G$ for every $\delta\in\G_1(N)$. Suppose that for $\mathrm{Im}(z)$ large, $(G|_w\xi)(z)$ is given by a convergent series in powers $q^t$ with rational exponents $t$ that have bounded denominators and are bounded from below. If its leading term is a nonzero multiple of $q^t$, we call $h_Pt$ the \textit{order} of $G$ at $P$ and denote it by $\ord_P(G)$. It does not depend on the choice of $\xi$, as another choice is $\delta\xi(\pm T^k)$ with $\delta\in\G_1(N)$ and $k\in\Z$, which multiplies $G|_w\xi$ by a nonzero constant and replaces $z$ by $z+k$. Note that for $w=0$ this is the convention of \Cref{mx:lem:yang} d). The order is additive: $\ord_P(G_1G_2)=\ord_P(G_1)+\ord_P(G_2)$, where the weight of $G_1G_2$ is the sum of the weights of $G_1$ and $G_2$.

\begin{lemma}\label{gr:lem:cusps}
Let $N\geq6$, let $H$ be a subgroup of $(\Z/N\Z)^\times$ containing $-1$, let $P$ be a cusp of $X_1(N)$, let $\xi$, $\alpha$, $\nu$, $d_P$ and $h_P$ be as above, and let $Q=\pi(P)$.
\begin{enumerate}
\item[a)] For an integer $k$ we have $\xi T^k\xi^{-1}\in\G_1(N)$ if and only if $h_P\mid k$, and $-\xi T^k\xi^{-1}\notin\G_1(N)$. There is a divisor $h'_P$ of $h_P$ such that $\xi T^k\xi^{-1}\in\G_H$ if and only if $h'_P\mid k$. The ramification index of $\pi$ at $P$ is $e_P=h_P/h'_P$. For $\psi\in\cF_1(N)^\times$, $\ord_P(\psi)$ is the order of $\psi$ at $P$ as a function on $X_1(N)$, and for $\psi\in\Q(X_H(N))^\times$ we have $\ord_P(\psi)=e_P\ord_Q(\psi)$.
\item[b)] Let $a_P\in H$ be the class of the upper left entry of $\xi T^{h'_P}\xi^{-1}$. Then $a_P^{e_P}=1$, the class of $a_P$ in $\bar H$ generates the stabilizer of $P$ in $\bar H$, and $e_P$ and $a_P$ depend only on $Q$. If $\chi(a_P)=1$ for some $\chi\in L$, then $e_P$ is even.
\item[c)] Let $w$ be an integer, let $\chi\in L$ with $\chi(-1)\equiv w\pmod2$, and let $F$ be a form of type $(w,\chi)$. Then $\ord_P(F)$ is an integer that depends only on $Q$, and $\ord_P(F)\equiv k_P\pmod{e_P}$, where $k_P=0$ if $\chi(a_P)=0$ and $k_P=e_P/2$ if $\chi(a_P)=1$.
\item[d)] For $v\in\Pi$ we have $\ord_P(W_v)=\beta_P(v)$, where
$$\beta_P(v)=\frac{d_P}2\sum_{j=1}^{\mathfrak n} v_j\,B_2\Bigl(\Bigl\{\frac{\alpha j}{d_P}\Bigr\}\Bigr)$$
and $\{t\}$ is the fractional part of $t$, and the order of $\eta(Nz)^2$ at $P$ in weight $1$ is $d_P/12$. For $\sigma\in G_\Q$ we have $d_{\sigma(P)}=d_P$ and $\beta_{\sigma(P)}(v)=\beta_P(v)$ for every $v\in\Pi$.
\end{enumerate}
\end{lemma}

\begin{proof}
a) We have
$$\xi T^k\xi^{-1}=\mat{1-k\alpha\nu}{k\alpha^2}{-k\nu^2}{1+k\alpha\nu}.$$
This matrix lies in $\G_1(N)$ if and only if $N$ divides $k\nu^2$ and $k\alpha\nu$, which holds if and only if $N\mid k\nu$, as $\gcd(\alpha,\nu)=1$. If $-\xi T^k\xi^{-1}\in\G_1(N)$, then $N\mid k\nu^2$ and $k\alpha\nu\equiv2\pmod N$, so $4\equiv k\nu^2\cdot k\alpha^2\equiv0\pmod N$, which is impossible as $N\geq6$. The map $k\mapsto\xi T^k\xi^{-1}$ is a homomorphism and $\G_1(N)\subseteq\G_H$, so the integers $k$ with $\xi T^k\xi^{-1}\in\G_H$ form a subgroup $h'_P\Z$ of $\Z$ containing $h_P$. As $-1\in\G_H$, the stabilizer of $\xi\infty$ in $\G_H$ consists of the $\pm\xi T^k\xi^{-1}$ with $h'_P\mid k$, and its stabilizer in $\pm\G_1(N)$ consists of the $\pm\xi T^k\xi^{-1}$ with $h_P\mid k$. So $q^{1/h_P}\circ\xi^{-1}$ is a local parameter at $P$ on $X_1(N)(\C)=\G_1(N)\backslash\HH^*$, and its $e_P$-th power $q^{1/h'_P}\circ\xi^{-1}$ is a local parameter at $Q$ on $X_H(N)(\C)=\G_H\backslash\HH^*$. This proves the remaining statements of a).

b) The matrix $(\xi T^{h'_P}\xi^{-1})^{e_P}=\xi T^{h_P}\xi^{-1}$ lies in $\G_1(N)$, and the upper left entry modulo $N$ is multiplicative on $\G_0(N)$, so $a_P^{e_P}=1$. For $\chi\in L$ it follows that $e_P\chi(a_P)=\chi(a_P^{e_P})=0$, so $e_P$ is even if $\chi(a_P)=1$. By \Cref{sq:lem:ramification} a), the stabilizer of $P$ in $\bar H$ is the image of the stabilizer of $\xi\infty$ in $\G_H$, which by a) is generated by $-1$ and $\xi T^{h'_P}\xi^{-1}$. Another choice of $\xi$ for a cusp above $Q$ is $\gamma\xi(\pm T^k)$ with $\gamma\in\G_H$ and $k\in\Z$, as $X_H(N)(\C)=\G_H\backslash\HH^*$. As $\G_1(N)$ and $\G_H$ are normal in $\G_0(N)$, this choice does not change $h_P$ and $h'_P$, and it replaces $\xi T^{h'_P}\xi^{-1}$ by its conjugate by $\gamma$, which has the same upper left entry modulo $N$.

c) Let $G=F|_w\xi$. As $\xi T^{h_P}\xi^{-1}\in\G_1(N)$, we have
$$G(z+h_P)=\bigl((F|_w\xi T^{h_P}\xi^{-1})|_w\xi\bigr)(z)=G(z),$$
so $G$ is a series in the powers $q^{t/h_P}$, $t\in\Z$, and $\ord_P(F)$ is the least $t$ whose coefficient $c_t$ is not zero. As $\xi T^{h'_P}\xi^{-1}\in\G_H$ has upper left entry $a_P$, in the same way $G(z+h'_P)=(-1)^{\chi(a_P)}G(z)$. Hence $e^{2\pi it/e_P}=(-1)^{\chi(a_P)}$ for every $t$ with $c_t\neq0$, which gives $t\equiv k_P\pmod{e_P}$. Another choice of $\xi$ as in the proof of b) multiplies $G$ by $\pm1$ and replaces $z$ by $z+k$, so $\ord_P(F)$ depends only on $Q$.

d) The functions $W_v$ and $\eta(Nz)^2$ satisfy the conditions in the definition of the order: the first by \eqref{ru:eq:law} and the proof of \Cref{gr:prop:forms} a), the second by \Cref{mx:lem:yang} d) and the computation below. By \Cref{mx:lem:yang} d), applied with $B=N$ to the cusp $\alpha/\nu$, the order of $E_j$ at $P$ is $\frac{d_P}2B_2(\{\alpha j/d_P\})$, which gives the order of $W_v$. The first column $(N\alpha,\nu)$ of $\mat N001\xi$ has greatest common divisor $d_P$, so
$$\mat N001\xi=\xi'\mat{d_P}b0{h_P}$$
with $\xi'\in\SL_2(\Z)$ and $b\in\Z$. Write $\xi=\mat\alpha*\nu{\nu'}$ and $\xi'=\mat**\mu{\mu'}$, and put $z'=(d_Pz+b)/h_P$. Then $N\xi z=\xi'z'$, and comparing the lower rows gives $\nu z+\nu'=h_P(\mu z'+\mu')$. By the definition of $\kappa$,
$$(\nu z+\nu')^{-1}\eta(N\xi z)^2=(\nu z+\nu')^{-1}\kappa(\xi')(\mu z'+\mu')\eta(z')^2=h_P^{-1}\kappa(\xi')\eta(z')^2,$$
whose leading term is a nonzero multiple of $q^{d_P/(12h_P)}$. So the order of $\eta(Nz)^2$ at $P$ is $d_P/12$. Finally, let $\sigma\in G_\Q$ and $\eps(\sigma)\equiv u\pmod N$. By \Cref{lem:cusps} c), $\sigma(P)=[\alpha,u^{-1}\nu]$, which is represented by a primitive vector congruent to $(\alpha,u^{-1}\nu)$ modulo $N$ (\Cref{lem:cusps} a)). As $\gcd(u^{-1}\nu,N)=d_P$, and as $\beta_P(v)$ depends only on $d_P$ and on $\alpha$ modulo $d_P$, this proves the last statement.
\end{proof}

\begin{proposition}\label{gr:prop:relations}
Let $N\geq6$, let $H$ be a subgroup of $(\Z/N\Z)^\times$ containing $-1$, let $(w,\chi)$ be an admissible pair, and let $n$ be the order of its label. For a point $Q$ of $X_H(N)$ let $P$ be a point of $X_1(N)$ above $Q$, and let $e_P$ be the ramification index of $\pi$ at $P$. If $Q$ is a cusp, let $d_P$, $k_P$ and $\beta_P$ be as in \Cref{gr:lem:cusps}, with $k_P$ defined by $\chi$.
\begin{enumerate}
\item[a)] There is $I\in\Pi^{\bar H}$ with $S_0(I)\equiv nw\pmod{12}$, $S_2(I)\equiv0\pmod m$ and $\sigma_I=n\chi$. We call such $I$ a \textit{relation vector} for $(w,\chi)$.
\item[b)] Let $F$ be a form of type $(w,\chi)$, and let $\divv_H(F)$ be the divisor on $X_H(N)$ whose coefficient at $Q=\pi(P)$ is $\ord_P(F)/e_P$ if $Q\in Y_H(N)$, and $(\ord_P(F)-k_P)/e_P$ if $Q$ is a cusp. Then $\divv_H(F)$ is a $G_\Q$-stable divisor, and
$$x_{w,\chi}=\bigl[\divv_H(F)-\deg(\divv_H(F))\cdot\infty\bigr]$$
is a lift of $(w,\chi)$ that does not depend on $F$.
\item[c)] Let $I$ be a relation vector for $(w,\chi)$, and let $D_{w,\chi}$ be the divisor on $X_H(N)$ supported on the cusps whose coefficient at a cusp $Q$ is
\begin{equation}\label{gr:eq:H8}
\ord_Q(D_{w,\chi})=\frac1{e_P}\Bigl(\frac{nw\,d_P}{12}-\beta_P(I)-n\,k_P\Bigr).
\end{equation}
Then $D_{w,\chi}$ is a $G_\Q$-stable divisor with integral coefficients, and
\begin{equation}\label{gr:eq:T2}
n\,x_{w,\chi}=\bigl[D_{w,\chi}-\deg(D_{w,\chi})\cdot\infty\bigr]\qquad\text{in }J_H(N)(\Q).
\end{equation}
If $I'$ is another relation vector, then $W_{I'-I}$ is a rational modular unit on $X_H(N)$, and replacing $I$ by $I'$ changes $D_{w,\chi}$ by $-\divv(W_{I'-I})$.
\item[d)] Let $\mathcal D$ be the group of the $G_\Q$-stable cuspidal divisors of degree $0$ on $X_H(N)$, and $R_{\mathrm{st}}\subseteq\mathcal D$ the subgroup of the principal ones, so $C_H(N)\simeq\mathcal D/R_{\mathrm{st}}$. Let $(w_j,\chi_j)$, $j\in\mathcal J$, be a finite family of admissible pairs whose labels generate $(\mathcal N/R)\times(\Z/3\Z)^c$, let $x_j$ be a lift of $(w_j,\chi_j)$, and let $R_\cE$ be the group of the $r\in\Z^{\mathcal J}$ with $\sum_jr_jx_j\in C_H(N)$. By \Cref{gr:thm:c} a), $R_\cE$ is the group of the relations among the labels of the $(w_j,\chi_j)$. For $r\in R_\cE$ we choose $D(r)\in\mathcal D$ whose class is $\sum_jr_jx_j$. Then $(\mathfrak d,r)\mapsto[\mathfrak d]+\sum_jr_jx_j$ induces an isomorphism
\begin{equation}\label{gr:eq:T2P}
J_H(N)(\Q)_\tor\simeq\bigl(\mathcal D\oplus\Z^{\mathcal J}\bigr)/\bigl\langle(R_{\mathrm{st}},0),\ (-D(r),r):r\in R_\cE\bigr\rangle,
\end{equation}
and in the denominator it suffices to let $r$ run through a set of generators of $R_\cE$. If the group of labels is the direct sum of the cyclic groups generated by the labels of the $(w_j,\chi_j)$, of orders $n_j$, and $x_j=x_{w_j,\chi_j}$, then $R_\cE$ is generated by the vectors $n_j\mathbf 1_j$, where $\mathbf 1_j$ is the basis vector of index $j$, and by \eqref{gr:eq:T2} one may take $D(n_j\mathbf 1_j)=D_{w_j,\chi_j}-\deg(D_{w_j,\chi_j})\cdot\infty$.
\end{enumerate}
\end{proposition}

\begin{proof}
a) The label of $(w,\chi)$ has order $n$, so by \Cref{gr:thm:c} a) the class of $c_{w,\chi}$ in $H^1(\bar H,U^1(N))$ has order $n$. By \Cref{ru:lem:cocycles} c), the image of $(nw,n\chi)$ in $\mathcal P$ lies in $\mathcal Q$, which gives $I$.

b) By \Cref{gr:prop:forms} b), the restriction of $\divv_H(F)$ to $Y_H(N)$ is the $G_\Q$-stable divisor $E_F$ with integral coefficients, and by \Cref{gr:lem:cusps} b), c) the coefficients at the cusps are well defined integers. As $0\leq k_P<e_P$, the coefficient at a cusp $Q$ is $\lfloor\ord_P(F)/e_P\rfloor$. Let $\sigma\in G_\Q$. As $\pi$ is defined over $\Q$, we have $e_{\sigma(P)}=e_P$. By \Cref{gr:prop:forms} a), $F/A_w\in\cF_1(N)^\times$, so its orders at $P$ and $\sigma(P)$ are equal, as it is defined over $\Q$ (\Cref{gr:lem:cusps} a)). By \Cref{gr:lem:cusps} d), the order of $A_w$ at $P$ is $wd_P/12-\beta_P(w\mathbf x)$, which is also its order at $\sigma(P)$. So $\ord_{\sigma(P)}(F)=\ord_P(F)$, and $\divv_H(F)$ is $G_\Q$-stable. The divisors $\divv_H(F)-\deg(\divv_H(F))\cdot\infty$ and $E_F-\deg(E_F)\cdot\infty$ differ by a $G_\Q$-stable cuspidal divisor of degree $0$, so $x_{w,\chi}$ is a lift of $(w,\chi)$ by \Cref{gr:prop:forms} b). If $F'$ is another form of type $(w,\chi)$, then $F'=F\psi$ with $\psi\in\Q(X_H(N))^\times$ (\Cref{gr:prop:forms} a)), and $\divv_H(F')=\divv_H(F)+\divv(\psi)$, as $\ord_P(\psi)=e_P\ord_Q(\psi)$ for every $P$ (\Cref{sq:lem:descent} a) and \Cref{gr:lem:cusps} a)). So $x_{w,\chi}$ does not depend on $F$.

c) Put $\Sigma=\eta(Nz)^{2nw}/W_I$. We show that $\Sigma$ is a form of type $(nw,n\chi)$. As $S_0(I-nw\mathbf x)\equiv0\pmod{12}$ and $S_2(I-nw\mathbf x)=S_2(I)\equiv0\pmod m$, we have $I-nw\mathbf x\in\Lambda$, and $\Sigma=A_{nw}/W_{I-nw\mathbf x}$ with $W_{I-nw\mathbf x}\in U^1(N)$ (\Cref{sq:thm:streng}). So by the proof of \Cref{gr:prop:forms} a), $\Sigma$ has no zeros and poles on $\HH$, it is meromorphic at the cusps, and its expansion at $\infty$ lies in $\Q((q))$. Let $\gamma\in\G_H$ have upper left entry $a$. By the proof of \Cref{gr:prop:forms} a), $\eta(Nz)^{2nw}|_{nw}\gamma=\kappa(\gamma_N)^{nw}\eta(Nz)^{2nw}$, and by \Cref{ru:lem:cocycles} b), $W_I\circ\gamma=\kappa(\gamma_N)^{S_0(I)}(-1)^{\sigma_I(a)}W_I=\kappa(\gamma_N)^{nw}(-1)^{n\chi(a)}W_I$, as $\kappa^{12}=1$. So $\Sigma|_{nw}\gamma=(-1)^{n\chi(a)}\Sigma$.

The function $F^n$ is also a form of type $(nw,n\chi)$, so $\phi=F^n/\Sigma$ lies in $\Q(X_H(N))^\times$ by \Cref{gr:prop:forms} a). We compare $\divv(\phi)$ with $n\divv_H(F)-D_{w,\chi}$. Let $Q=\pi(P)$. If $Q\in Y_H(N)$, then $\ord_P(\phi)=n\ord_P(F)$, as $\Sigma$ has no zeros and poles on $\HH$. If $Q$ is a cusp, then by \Cref{gr:lem:cusps} d)
$$\ord_P(\phi)=n\ord_P(F)-\ord_P(\Sigma)=n\ord_P(F)-\frac{nw\,d_P}{12}+\beta_P(I).$$
Dividing by $e_P$ (\Cref{gr:lem:cusps} a) and \Cref{sq:lem:descent} a)), we obtain $\divv(\phi)=n\divv_H(F)-D_{w,\chi}$. In particular the right side of \eqref{gr:eq:H8} does not depend on the choice of $P$ above $Q$, $D_{w,\chi}$ has integral coefficients, it is $G_\Q$-stable by b), and $\deg(D_{w,\chi})=n\deg(\divv_H(F))$. Hence
$$n\,x_{w,\chi}=\bigl[D_{w,\chi}+\divv(\phi)-\deg(D_{w,\chi})\cdot\infty\bigr]=\bigl[D_{w,\chi}-\deg(D_{w,\chi})\cdot\infty\bigr].$$
If $I'$ is another relation vector, then $I'-I\in\Lambda\cap\Pi^{\bar H}$, as $S_0(I'-I)\equiv0\pmod{12}$ and $S_2(I'-I)\equiv0\pmod m$, and $\sigma_{I'-I}=0$. So $W_{I'-I}\in U^1(N)$ (\Cref{sq:thm:streng}), and by \Cref{ru:lem:cocycles} b), as $\kappa^{12}=1$, it is invariant under $\G_H$, so it is a rational modular unit on $X_H(N)$. By \Cref{gr:lem:cusps} a), d), its order at a cusp $Q$ is $\beta_P(I'-I)/e_P=(\beta_P(I')-\beta_P(I))/e_P$, which by \eqref{gr:eq:H8} is the change of the coefficient of $D_{w,\chi}$ at $Q$ with the opposite sign.

d) By \Cref{gr:thm:c} c), the homomorphism $\mathcal D\oplus\Z^{\mathcal J}\to J_H(N)(\Q)_\tor$, $(\mathfrak d,r)\mapsto[\mathfrak d]+\sum_jr_jx_j$, is surjective, and its kernel contains $(R_{\mathrm{st}},0)$ and the $(-D(r),r)$. Let $(\mathfrak d,r)$ be in the kernel. Then $\sum_jr_jx_j=-[\mathfrak d]\in C_H(N)$, so $r\in R_\cE$, and $[\mathfrak d+D(r)]=0$, so $\mathfrak d+D(r)\in R_{\mathrm{st}}$ and $(\mathfrak d,r)=(\mathfrak d+D(r),0)+(-D(r),r)$. This proves \eqref{gr:eq:T2P}. If $r=\sum_km_kr^{(k)}$ with $m_k\in\Z$ and $r^{(k)}\in R_\cE$, then $(-D(r),r)-\sum_km_k(-D(r^{(k)}),r^{(k)})$ lies in $(R_{\mathrm{st}},0)$, as its first coordinate is a principal divisor in $\mathcal D$. This proves the statement on generators. The last statement follows from \eqref{gr:eq:T2}.
\end{proof}

\subsection{Pairs of weight zero}\label{gr:ss:signs}

For $w=0$ the forms of type $(0,\chi)$ are functions, and the lifts can be described by a quadratic extension of function fields. Let $\chi\in L$ be nonzero with $\chi(-1)=0$. Then $H_\chi=\ker\chi$ contains $-1$, and $\Q(X_{H_\chi}(N))$ is the subfield of $\cF_1(N)$ fixed by the subgroup $\bar H_\chi=H_\chi/\{\pm1\}$ of index $2$ of $\bar H$, so it is $\Q(X_H(N))(\sqrt\phi)$ for some $\phi\in\Q(X_H(N))^\times$. The pair $(0,\chi)$ is admissible if and only if $\chi(a)=0$ for every $a\in Z_2$.

\begin{proposition}\label{gr:prop:signs}
Let $N\geq6$, let $H$ be a subgroup of $(\Z/N\Z)^\times$ containing $-1$, and let $\chi\in L$ be nonzero with $\chi(-1)=0$ and $\chi(a)=0$ for every $a\in Z_2$. Let $H_\chi=\ker\chi$, let $\phi\in\Q(X_H(N))^\times$ be such that $\Q(X_{H_\chi}(N))=\Q(X_H(N))(\sqrt\phi)$, and let $B_\chi$ be the sum of the cusps $Q=\pi(P)$ of $X_H(N)$ with $\chi(a_P)=1$ (\Cref{gr:lem:cusps} b)).
\begin{enumerate}
\item[a)] The divisor $B_\chi$ is $G_\Q$-stable, it is the sum of the points of $X_H(N)$ over which the covering $X_{H_\chi}(N)\to X_H(N)$ is ramified, and $\divv(\phi)=2D_0+B_\chi$ for a $G_\Q$-stable divisor $D_0$ on $X_H(N)$. In particular $\deg(B_\chi)$ is even.
\item[b)] The point $x_0=[D_0-\deg(D_0)\cdot\infty]$ is the lift $x_{0,\chi}$ of $(0,\chi)$ of \Cref{gr:prop:relations} b), and
$$2x_0=-\bigl[B_\chi-\deg(B_\chi)\cdot\infty\bigr].$$
\item[c)] Suppose that $(0,\chi)\notin R$. Then some lift of $(0,\chi)$ has order $2$ if and only if $[B_\chi-\deg(B_\chi)\cdot\infty]\in2C_H(N)$. In particular, if $B_\chi=0$, then $x_0$ is a point of order $2$ of $J_H(N)(\Q)$ that is not in $C_H(N)$.
\end{enumerate}
\end{proposition}

\begin{proof}
a) Let $f\in\Q(X_{H_\chi}(N))$ with $f^2=\phi$. For $g\in\bar H$ we have $gf=\pm f$, as $g\phi=\phi$, and $gf=f$ if and only if $g$ fixes $\Q(X_{H_\chi}(N))$, which holds if and only if $g\in\bar H_\chi$. So $gf=(-1)^{\chi(g)}f$, and $f$ is a form of type $(0,\chi)$. Let $Q=\pi(P)$ be a point of $X_H(N)$. By \Cref{gr:lem:cusps} a) and \Cref{sq:lem:descent} a), $\ord_Q(\phi)=\ord_P(\phi)/e_P=2\ord_P(f)/e_P$. If $Q\in Y_H(N)$, this is twice the coefficient of $\divv_H(f)$ at $Q$, and if $Q$ is a cusp, it is twice this coefficient plus $2k_P/e_P$, which is $1$ if $\chi(a_P)=1$ and $0$ otherwise (\Cref{gr:prop:relations} b) and \Cref{gr:lem:cusps} c)). So
$$\divv(\phi)=2\divv_H(f)+B_\chi.$$
Let $Q\in X_H(N)(\Qbar)$, let $t$ be a uniformizer at $Q$, and write $\phi=t^mu$ with $u$ a unit of the completed local ring $\Qbar[[t]]$ of $X_H(N)_{\Qbar}$ at $Q$. As $u$ is a square in $\Qbar[[t]]$, the covering $X_{H_\chi}(N)\to X_H(N)$, whose function field is obtained by adjoining $\sqrt\phi$, is ramified over $Q$ if and only if $m=\ord_Q(\phi)$ is odd, that is, if and only if $Q$ lies in the support of $B_\chi$. As $\divv(\phi)$ and $\divv_H(f)$ are $G_\Q$-stable (\Cref{gr:prop:relations} b)), so is $B_\chi$, and a) holds with $D_0=\divv_H(f)$. As $\deg(\divv(\phi))=0$, we have $\deg(B_\chi)=-2\deg(D_0)$.

b) As $D_0=\divv_H(f)$ and $f$ is a form of type $(0,\chi)$, $x_0$ is the lift $x_{0,\chi}$ of \Cref{gr:prop:relations} b). By a),
$$2\bigl(D_0-\deg(D_0)\cdot\infty\bigr)=\divv(\phi)-\bigl(B_\chi-\deg(B_\chi)\cdot\infty\bigr),$$
which gives the formula for $2x_0$.

c) The label of $(0,\chi)$ is not zero, so no lift of $(0,\chi)$ is zero. The lifts are the points $x_0+y$ with $y\in C_H(N)$, and by b), $x_0+y$ has order $2$ if and only if $[B_\chi-\deg(B_\chi)\cdot\infty]=2y$. If $B_\chi=0$, then $2x_0=0$ by b), and $x_0\notin C_H(N)$ as the label of $(0,\chi)$ is not zero.
\end{proof}

%% file: sections/15_corollaries.tex
\providecommand{\cC}{\mathcal{C}}
\providecommand{\cE}{\mathcal{E}}
\providecommand{\Nm}{\operatorname{Nm}}

\section{Consequences of the rule}\label{co:sec:cor}

We now deduce \Cref{thm:A} and other consequences of \Cref{ru:thm:b}. The following lemma gives a criterion for the vanishing of the $2$-primary part of $\cE_H(N)$.

\begin{lemma}\label{co:lem:span}
Let $N\geq6$ and let $H$ be a subgroup of $(\Z/N\Z)^\times$ containing $-1$, with $\mathcal I$, $t_i$, $\theta_i$, $L$ and $\Theta$ as in \Cref{ru:def:rule}.
\begin{enumerate}
\item[a)] For every $i\in\mathcal I$ we have $t_i\equiv\theta_i(-1)\pmod2$.
\item[b)] If the characters $\theta_i$, $i\in\mathcal I$, span $L$, then $\cE_H(N)[2^\infty]=0$.
\end{enumerate}
\end{lemma}

\begin{proof}
a) The element $(t_i\bmod4,\theta_i)$ lies in $R$, which is contained in $\mathcal N$ (\Cref{ru:prop:labels}), and the elements $(w,\chi)$ of $\mathcal N$ satisfy $\chi(-1)\equiv w\pmod2$.

b) If $\Theta=L$, then the groups in \Cref{ru:thm:b} a) and b) are $0$, and case c) of \Cref{ru:thm:b} does not occur, as it requires $\Theta\neq L$.
\end{proof}

\begin{lemma}\label{co:lem:roots}
Let $N\geq1$.
\begin{enumerate}
\item[a)] The congruence $x^2+1\equiv0\pmod N$ has a solution if and only if $4\nmid N$ and every odd prime divisor of $N$ is congruent to $1$ modulo $4$.
\item[b)] Let $p\neq3$ be a prime, $k\geq1$, and let $g$ be an element of order $3$ of $(\Z/p^k\Z)^\times$. Then $g^2+g+1\equiv0\pmod{p^k}$.
\item[c)] The congruence $x^2+x+1\equiv0\pmod N$ has a solution if and only if $9\nmid N$ and every prime divisor of $N$ other than $3$ is congruent to $1$ modulo $3$.
\end{enumerate}
The solutions of the congruences in a) and c) are prime to $N$.
\end{lemma}

\begin{proof}
The last statement holds as $x\cdot(-x)\equiv1$, resp. $x\cdot(-1-x)\equiv1$, modulo $N$ for these solutions. By the Chinese remainder theorem, it suffices to prove a) and c) when $N=p^k$ is a prime power.

b) The kernel of the reduction map $(\Z/p^k\Z)^\times\to(\Z/p\Z)^\times$ has order $p^{k-1}$, which is prime to $3$, so $g\not\equiv1\pmod p$. Hence $g-1$ is prime to $p$, and $(g-1)(g^2+g+1)=g^3-1\equiv0\pmod{p^k}$ gives b).

a) If $p=2$, then $x=1$ is a solution if $k=1$, and there is no solution if $k\geq2$, as the squares are $0$ and $1$ modulo $4$. If $p$ is odd, the group $(\Z/p^k\Z)^\times$ is cyclic of order $p^{k-1}(p-1)$, and $-1$ is its element of order $2$. It follows that $-1$ is a square if and only if this group has an element of order $4$, which means that $p\equiv1\pmod4$.

c) If $p=2$, then $x^2+x+1=x(x+1)+1$ is odd. If $p=3$, then $x=1$ is a solution if $k=1$, and there is no solution if $k\geq2$, as a solution modulo $9$ would be of the form $1+3y$, while $(1+3y)^2+(1+3y)+1=3+9y+9y^2$. Let $p\geq5$. A solution $x$ satisfies $x^3\equiv1\pmod{p^k}$ and $x\not\equiv1\pmod p$, as $p\nmid3$, so it has order $3$ in $(\Z/p^k\Z)^\times$, and $3\mid p-1$. Conversely, if $p\equiv1\pmod3$, the cyclic group $(\Z/p^k\Z)^\times$ has an element of order $3$, which is a solution by b).
\end{proof}

\subsection{The curves \texorpdfstring{$X_0(N)$}{X0(N)}}\label{co:ss:X0}

\begin{lemma}\label{co:lem:full}
Let $N\geq6$ and $H=(\Z/N\Z)^\times$. Then the characters $\theta_i$, $i\in\mathcal I$, of \Cref{ru:def:rule} span $L$, and $c=0$.
\end{lemma}

\begin{proof}
Let $n=\ord_2(N)$. By the Chinese remainder theorem, $H$ is the product of the groups $(\Z/p^{\ord_p(N)}\Z)^\times$, where $p$ runs through the prime divisors of $N$, and $L$ is the direct sum of their groups of characters. For an odd prime $p\mid N$ the group $(\Z/p^{\ord_p(N)}\Z)^\times$ is cyclic of even order, so its only nonzero character is $\lambda_p$, where $\lambda_p(a)=0$ if $a$ is a square modulo $p$ and $\lambda_p(a)=1$ otherwise. As the image of $H$ in $(\Z/p\Z)^\times$ is the whole group, $t_p=(p-1)/2$, and $\theta_p=\lambda_p$ by Euler's criterion. The group $(\Z/2^n\Z)^\times$ has no nonzero character if $n\leq1$, and it is isomorphic to $\Z/2\Z$ if $n=2$ and to $\Z/2\Z\times\Z/2^{n-2}\Z$ if $n\geq3$. If $n\geq2$, then $t_2=1$, and $\theta_2(a)=1$ if and only if $a\equiv3\pmod4$. If $n\geq3$, then $t_4=1$, and $\theta_4(a)=1$ if and only if $a\equiv5,7\pmod8$. Note that these two characters are nonzero and distinct. Hence the characters $\theta_i$, $i\in\mathcal I$, span $L$.

Finally, suppose that $N$ is odd, $9\nmid N$, and $3\mid t_p=(p-1)/2$ for every prime divisor $p\neq3$ of $N$. Then the congruence $x^2+x+1\equiv0\pmod N$ has a solution by \Cref{co:lem:roots} c), which lies in $H$, and hence in $Z_3$. Thus $c=0$.
\end{proof}

\begin{proof}[Proof of \Cref{thm:A}]
For $H=(\Z/N\Z)^\times$ the curve $X_H(N)$ is $X_0(N)$, and $\cE_H(N)=0$ by \Cref{ru:thm:b} if $N\leq5$, and by \Cref{co:lem:full}, \Cref{co:lem:span} b) and \Cref{ru:thm:b} if $N\geq6$. Hence $J_0(N)(\Q)_\tor=C_0(N)$, and as $C_0(N)\subseteq\cC_0(N)(\Q)\subseteq J_0(N)(\Q)_\tor$ (\Cref{thm:MD}), the three groups are equal.
\end{proof}

\begin{proof}[Proof of \Cref{thm:C} for $\G=\G_0(N)$]
By \Cref{thm:A}, $J_0(N)(\Q)_\tor=C_0(N)$, which is the group $C_\G$ of \Cref{ss:kummer} for $\G=\G_0(N)$, so the theorem for $\G_0(N)$ follows from \Cref{cor:kummer} b).
\end{proof}

We now determine the groups $A_\ell(N)$ of \Cref{def:A}, of the functions on $X_0(N)$ all of whose orders on $\HH$ are divisible by a prime $\ell$. By \Cref{thm:C}, $A'_\ell(N)=U(N)\cF_0(N)^{\times\ell}$, and the groups $A_\ell(N)$ and $A'_\ell(N)$ differ only through the orders at the elliptic points of order $\ell$ (see the paragraph after \Cref{def:A}).

\begin{lemma}\label{co:lem:elliptic}
Let $N\geq1$. The curve $X_0(N)$ has an elliptic point of order $2$ (resp. $3$) if and only if the congruence $x^2+1\equiv0\pmod N$ (resp. $x^2+x+1\equiv0\pmod N$) has a solution. At every elliptic point $y$ of order $2$ (resp. $3$) of $X_0(N)$ we have $\ord_y(j-1728)=1$ (resp. $\ord_y(j)=1$).
\end{lemma}

\begin{proof}
By \cite[Chapter VII, Section 1.2, Theorem 1]{SerreCourse}, the stabilizer of a point $z\in\HH$ in $\PSL_2(\Z)$ is trivial, or of order $2$ and generated by the image of an element of $\SL_2(\Z)$ of trace $0$, or of order $3$ and generated by the image of an element of trace $-1$. So $X_0(N)$ has an elliptic point of order $2$ (resp. $3$) if and only if $\G_0(N)$ contains an element of trace $0$ (resp. $-1$), as such an element fixes a point of $\HH$ (its trace has absolute value less than $2$), and its image in $\PSL_2(\Z)$ has order $2$ (resp. $3$). By \Cref{sq:lem:trace} with $t=0$ (resp. $t=-1$), $\G_0(N)$ contains such an element if and only if the congruence $x^2+1\equiv0\pmod N$ (resp. $x^2+x+1\equiv0\pmod N$) has a solution.

An elliptic point $y$ of order $2$ (resp. $3$) is the image of a point $z$ of $\SL_2(\Z)i$ (resp. $\SL_2(\Z)\rho$, with $\rho=e^{2\pi i/3}$) with $e_z=2$ (resp. $3$). As $\gamma_3^2=j-1728$ and $\gamma_2^3=j$, where $\gamma_3$ (resp. $\gamma_2$) is holomorphic on $\HH$, and its zeros on $\HH$ are the points of $\SL_2(\Z)i$ (resp. $\SL_2(\Z)\rho$), all simple (\Cref{lem:gammas}), we have $\ord_z(j-1728)=2$ (resp. $\ord_z(j)=3$). As $\ord_z(f)=e_z\ord_y(f)$ for $f\in\cF_0(N)^\times$ (\Cref{ss:curves}), the last statement follows.
\end{proof}

\begin{lemma}\label{co:lem:Akummer}
Let $N\geq4$, let $\ell$ be a prime, and let $H=(\Z/N\Z)^\times$, with $\bar H=H/\{\pm1\}$ acting on $U^1(N)$ as in \Cref{sq:sec:sequence}. Then
$$A_\ell(N)/U(N)\cF_0(N)^{\times\ell}\simeq H^1(\bar H,U^1(N))[\ell].$$
\end{lemma}

\begin{proof}
Let $\pi\colon X_1(N)\to X_0(N)$ be the quotient map. Then $\pi^*$ identifies $\cF_0(N)$ with the subfield of $\cF_1(N)$ fixed by $\bar H$ (\Cref{sq:sec:sequence}). As $N\geq4$, $\G_1(N)$ has no elliptic points (\Cref{ss:curves}), so for $f\in\cF_0(N)^\times$ the order of $\pi^*f$ at the image of $z\in\HH$ in $Y_1(N)$ is $\ord_z(f)$. It follows that $A_\ell(N)$ is the group of the $f\in\cF_0(N)^\times$ for which the divisor of $\pi^*f$ on $Y_1(N)$ is divisible by $\ell$.

Let $\mathrm{Prin}_1=\mathrm{Prin}(Y_1(N))$ be the group of the divisors on $Y_1(N)$ of the elements of $\cF_1(N)^\times$, and $\mathrm{Prin}_0=\pi^*\mathrm{Prin}(Y_0(N))$ its subgroup of the divisors on $Y_1(N)$ of the $\pi^*k$, $k\in\cF_0(N)^\times$. By \Cref{sq:lem:descent} c), applied to $X'=Y_1(N)$ and $G=\bar H$, with $X'/G=Y_0(N)$ and $\cO(Y_1(N))^\times=U^1(N)$, we have $\mathrm{Prin}_1^{\bar H}/\mathrm{Prin}_0\simeq H^1(\bar H,U^1(N))$.

Let $E$ be a divisor on $Y_1(N)$ with $\ell E\in\mathrm{Prin}_1^{\bar H}$. Then $E$ is $G_\Q$-stable and fixed by $\bar H$, as $\ell E$ is, and its class in $\Pic(Y_1(N))$ is killed by $\ell$, so it is $0$ by \Cref{sq:thm:a} a), and $E\in\mathrm{Prin}_1^{\bar H}$. The map sending $f\in\cF_0(N)^\times$ to the divisor of $\pi^*f$ on $Y_1(N)$ maps $\cF_0(N)^\times$ onto $\mathrm{Prin}_0$, with kernel $U(N)$ by the first paragraph. So it maps $A_\ell(N)$ onto $\mathrm{Prin}_0\cap\ell\mathrm{Prin}_1^{\bar H}$ and $U(N)\cF_0(N)^{\times\ell}$ onto $\ell\mathrm{Prin}_0$, and
$$A_\ell(N)/U(N)\cF_0(N)^{\times\ell}\simeq(\mathrm{Prin}_0\cap\ell\mathrm{Prin}_1^{\bar H})/\ell\mathrm{Prin}_0\simeq(\mathrm{Prin}_1^{\bar H}/\mathrm{Prin}_0)[\ell]\simeq H^1(\bar H,U^1(N))[\ell],$$
where the second isomorphism maps the class of $\ell E$ to the class of $E$.
\end{proof}

\begin{corollary}\label{co:cor:C}
Let $N\geq1$.
\begin{enumerate}
\item[a)] For every prime $\ell\geq5$ we have $A_\ell(N)=U(N)\cF_0(N)^{\times\ell}$.
\item[b)] We have $A_2(N)=U(N)\,(j-1728)^\Z\,\cF_0(N)^{\times2}$ and $A_3(N)=U(N)\,j^\Z\,\cF_0(N)^{\times3}$.
\item[c)] Let $\ell\in\{2,3\}$. The group $A_\ell(N)/U(N)\cF_0(N)^{\times\ell}$ has order $\ell$ if $X_0(N)$ has an elliptic point of order $\ell$, and it is trivial otherwise. The curve $X_0(N)$ has an elliptic point of order $2$ if and only if $4\nmid N$ and every odd prime divisor of $N$ is congruent to $1$ modulo $4$, and it has an elliptic point of order $3$ if and only if $9\nmid N$ and every prime divisor of $N$ other than $3$ is congruent to $1$ modulo $3$.
\item[d)] The group $C_0(N)$ is saturated in $J_0(N)(\Q)$: if $x\in J_0(N)(\Q)$ and $mx\in C_0(N)$ for some $m\geq1$, then $x\in C_0(N)$.
\end{enumerate}
\end{corollary}

\begin{proof}
a) By the paragraph after \Cref{def:A}, $A_\ell(N)=A'_\ell(N)$ for $\ell\geq5$, and $A'_\ell(N)=U(N)\cF_0(N)^{\times\ell}$ by \Cref{thm:C}.

b) and c) Let $\ell\in\{2,3\}$, put $\mathfrak j_2=j-1728$ and $\mathfrak j_3=j$, let $\Omega$ be the set of the elliptic points of order $\ell$ of $X_0(N)$, and let $\bar A_\ell=A_\ell(N)/U(N)\cF_0(N)^{\times\ell}$. As $\gamma_3^2=j-1728$ and $\gamma_2^3=j$, where $\gamma_2$ and $\gamma_3$ are holomorphic on $\HH$ (\Cref{lem:gammas}), $\mathfrak j_\ell\in A_\ell(N)$. Let $f\in A_\ell(N)$. At a point $y\in Y_0(N)$ outside $\Omega$, the order $e_z$ of the stabilizer of a point $z\in\HH$ above $y$ is prime to $\ell$, so $\ell\mid\ord_y(f)$, as $\ord_z(f)=e_z\ord_y(f)$. So $f\in A'_\ell(N)$ if and only if $\ell\mid\ord_y(f)$ for every $y\in\Omega$, and $A'_\ell(N)=U(N)\cF_0(N)^{\times\ell}$ by \Cref{thm:C}. As $\ord_y(\mathfrak j_\ell)=1$ for $y\in\Omega$ (\Cref{co:lem:elliptic}), the class of $\mathfrak j_\ell$ in $\bar A_\ell$ is trivial if and only if $\Omega=\emptyset$, and in this case $\bar A_\ell$ is trivial. If $\Omega$ consists of one point $y$, then $f\,\mathfrak j_\ell^{-\ord_y(f)}\in A'_\ell(N)$ for every $f\in A_\ell(N)$, so $\bar A_\ell$ is generated by the class of $\mathfrak j_\ell$, which has order $\ell$. So b) and the first statement of c) hold if $\Omega$ has at most one element, and in general it suffices to show that $\bar A_\ell$ has order at most $\ell$. The second statement of c) follows from \Cref{co:lem:elliptic,co:lem:roots}.

If $N=1$, then $\Omega$ consists of the point $j=1728$, resp. $j=0$, of $X_0(1)$. If $N\in\{2,3\}$, then $\Omega$ has at most one element \cite[Proposition 1.43]{Shi}. If $N=4$, or $N=5$ and $\ell=3$, then $\Omega=\emptyset$ by \Cref{co:lem:elliptic,co:lem:roots}.

Let $N\geq6$. By \Cref{co:lem:Akummer}, $\bar A_\ell\simeq H^1(\bar H,U^1(N))[\ell]$, where $H=(\Z/N\Z)^\times$, and $H^1(\bar H,U^1(N))\simeq\mathcal P/\mathcal Q$ by \Cref{ru:lem:cocycles} c). By \Cref{ru:lem:binary,ru:lem:count}, the image of $\mathcal Q$ under $(w,\chi)\mapsto\chi$ is $\Theta$, which is $L$ by \Cref{co:lem:full}. So every element of $\mathcal P/\mathcal Q$ is the class of some $(w,0)\in\mathcal P$, and then $w$ is even, as $\chi(-1)\equiv w\pmod2$ for $(w,\chi)\in\mathcal P$. Hence $\mathcal P/\mathcal Q$ is a quotient of the cyclic group of order $6$ of the pairs $(w,0)$ with $w$ even, and $\bar A_\ell$ has order at most $\ell$.

Finally, let $N=5$, $\ell=2$ and $f\in A_2(5)$. As $\cF_0(5)\subseteq\cF_0(10)$, and the orders of $f$ on $\HH$ do not depend on the level, $f\in A_2(10)$. By the case $N=10$, $f=u\,\mathfrak j_2^kh^2$ with $u\in U(10)$, $k\in\Z$ and $h\in\cF_0(10)^\times$. The norm from $\cF_0(10)$ to $\cF_0(5)$ maps $\phi$ to the product $\Nm(\phi)$ of the functions $\phi\circ\beta$, where $\beta$ runs through a set of representatives of the three cosets of $\G_0(10)$ in $\G_0(5)$, so it maps $U(10)$ into $U(5)$. So $f^3=\Nm(f)=\Nm(u)\,\mathfrak j_2^{3k}\Nm(h)^2$, and $f=\Nm(u)\,\mathfrak j_2^{3k}(\Nm(h)/f)^2\in U(5)\,\mathfrak j_2^\Z\,\cF_0(5)^{\times2}$.

d) If $mx\in C_0(N)$, then $mx$ is a torsion point by \Cref{thm:MD}, so $x\in J_0(N)(\Q)_\tor$, which is $C_0(N)$ by \Cref{thm:A}.
\end{proof}

The cases $\ell=2$ and $\ell=3$ of \Cref{co:cor:C} give the following statements on the elliptic points of order $2$ and $3$, the CM points of discriminant $-4$ and $-3$ on $X_0(N)$.

\begin{corollary}\label{cor:ell}
Let $N\geq1$ and $\ell\in\{2,3\}$, and let $\Omega$ be the set of the elliptic points of order $\ell$ of $X_0(N)$.
\begin{enumerate}
\item[a)] For every $f\in A_\ell(N)$, the orders of $f$ at the points of $\Omega$ are all congruent modulo $\ell$.
\item[b)] Suppose that $\Omega\neq\emptyset$, let $O_1,\dots,O_s$ be the $G_\Q$-orbits in $\Omega$, and put $x_i=\bigl[\sum_{y\in O_i}y-|O_i|(\infty)\bigr]\in J_0(N)(\Q)$. Then the kernel of the homomorphism
$$\F_\ell^s\to J_0(N)(\Q)/\bigl(\ell J_0(N)(\Q)+C_0(N)\bigr),\qquad(m_1,\dots,m_s)\mapsto\sum_{i=1}^sm_ix_i,$$
is spanned by $(1,\dots,1)$. In particular, $x_1,\dots,x_s$ generate a subgroup of rank at least $s-1$ of $J_0(N)(\Q)$.
\end{enumerate}
\end{corollary}

\begin{proof}
Put $\mathfrak j_2=j-1728$ and $\mathfrak j_3=j$. By \Cref{co:cor:C} b), $\mathfrak j_\ell\in A_\ell(N)$, and $\ord_y(\mathfrak j_\ell)=1$ for $y\in\Omega$ by \Cref{co:lem:elliptic}.

a) By \Cref{co:cor:C} b), $f=u\,\mathfrak j_\ell^kh^\ell$ with $u\in U(N)$, $k\in\Z$ and $h\in\cF_0(N)^\times$. At a point $y\in\Omega$ we have $\ord_y(u)=0$, so $\ord_y(f)\equiv k\pmod\ell$.

b) Let $(m_1,\dots,m_s)\in\Z^s$ and $Z=\sum_im_i\sum_{y\in O_i}y$, a $G_\Q$-stable divisor on $Y_0(N)$. The point $\sum_im_ix_i$ is the class of $Z-\deg(Z)(\infty)$, whose restriction to $Y_0(N)$ is $Z$. By \Cref{sq:thm:a} a), applied to $H=(\Z/N\Z)^\times$, restriction of divisors to $Y_0(N)$ induces an isomorphism $J_0(N)(\Q)/C_0(N)\simeq\Pic(Y_0(N))$. So $\sum_im_ix_i\in\ell J_0(N)(\Q)+C_0(N)$ if and only if there is $f\in\cF_0(N)^\times$ such that $Z$ minus the divisor of $f$ on $Y_0(N)$ is $\ell$ times a divisor, which is then $G_\Q$-stable. As $\ord_z(f)=e_z\ord_y(f)$ for $z\in\HH$ above $y\in Y_0(N)$, where $e_z=\ell$ if $y\in\Omega$ and $e_z$ is prime to $\ell$ otherwise, the condition at the points outside $\Omega$, where $Z$ vanishes, means that $f\in A_\ell(N)$. So $\sum_im_ix_i\in\ell J_0(N)(\Q)+C_0(N)$ if and only if there is $f\in A_\ell(N)$ with $\ord_y(f)\equiv m_i\pmod\ell$ for all $i$ and $y\in O_i$. By a), the orders of such an $f$ at the points of $\Omega$ are congruent modulo $\ell$, and $\mathfrak j_\ell^k$ has order $k$ at every point of $\Omega$. So $\sum_im_ix_i\in\ell J_0(N)(\Q)+C_0(N)$ if and only if the $m_i$ are all congruent modulo $\ell$, which proves the first statement of b). By \Cref{thm:A}, $J_0(N)(\Q)_\tor=C_0(N)$, so $J_0(N)(\Q)/(\ell J_0(N)(\Q)+C_0(N))\simeq(\Z/\ell\Z)^r$, where $r$ is the rank of $J_0(N)(\Q)$, and this is $J_0(N)(\Q)/C_0(N)\simeq\Z^r$ modulo $\ell$. By the first statement the image of the subgroup generated by the $x_i$ in it has dimension $s-1$, so this subgroup has rank at least $s-1$.
\end{proof}

\begin{remark}\label{rem:ellF}
\Cref{cor:ell} b) concerns the Mordell-Weil group $J_0(N)(\Q)$, and not only its torsion. For example, let $N=r_1r_2$ with distinct primes $r_1,r_2\equiv1\pmod3$. The elliptic points of order $3$ of $X_0(N)$ are the pairs $(E,C)$ with $j(E)=0$ and $C$ stable under $\End(E)=\Z[\zeta_3]$. So there are four of them, the pairs $(E,E[\mathfrak a])$, where $\mathfrak a$ runs through the ideals of norm $N$ of $\Z[\zeta_3]$. If $E$ is defined over $\Q$, then $\sigma\in G_\Q$ maps $E[\mathfrak a]$ to $E[\sigma(\mathfrak a)]$, so $G_\Q$ acts on these points through $\Gal(\Q(\zeta_3)/\Q)$, and complex conjugation interchanges them in two pairs. By \Cref{cor:ell} b), with $s=2$, the class $x_1-x_2$ of the difference of the sums over these two orbits does not lie in $3J_0(N)(\Q)+C_0(N)$, so it has infinite order by \Cref{thm:A}. In the same way, if $N=r_1r_2$ with distinct primes $r_1,r_2\equiv1\pmod4$, for example $N=65$, then the four elliptic points of order $2$ of $X_0(N)$ form two $G_\Q$-orbits, and by \Cref{cor:ell} b) and \Cref{thm:A} the class $x_i$ of either orbit has infinite order.
\end{remark}

\subsection{Prime powers and the curves \texorpdfstring{$X_1(M,N)$}{X1(M,N)}}\label{co:ss:levels}

\begin{corollary}\label{co:cor:P}
Let $p$ be a prime, $a\geq1$ and $N=p^a$, and let $H$ be a subgroup of $(\Z/N\Z)^\times$ containing $-1$. Then $\cE_H(N)=0$, so
$$J_H(N)(\Q)_\tor=\cC_H(N)(\Q)=C_H(N).$$
\end{corollary}

\begin{proof}
If $N\leq5$, then $\cE_H(N)=0$ by \Cref{ru:thm:b}. Let $N\geq6$. We show that the characters $\theta_i$, $i\in\mathcal I$, of \Cref{ru:def:rule} span $L$, and that $c=0$.

Suppose first that $p$ is odd. Then $H$ is a subgroup of the cyclic group $(\Z/N\Z)^\times$, so it is cyclic of even order, $L$ has dimension $1$, and $\mathcal I=\{p\}$. Let $g_0$ generate $H$. The image of $H$ in $(\Z/p\Z)^\times$ is cyclic of order $2t_p$ and generated by the image of $g_0$, so $g_0^{t_p}\equiv-1\pmod p$ and $\theta_p(g_0)=1$. So $\theta_p\neq0$ spans $L$. If $p=3$, then $9\mid N$, so $c=0$. If $p\neq3$ and $3\mid t_p$, then $3$ divides the order of $H$, so $H$ has an element of order $3$, which lies in $Z_3$ by \Cref{co:lem:roots} b), and again $c=0$.

Suppose now that $p=2$, so $a\geq3$. The group $(\Z/N\Z)^\times$ is the product of $\{\pm1\}$ and the cyclic group generated by $5$, so $H=\{\pm1\}\times H_1$ with $H_1$ cyclic and contained in the group of the residues congruent to $1$ modulo $4$. We have $t_2=1$, and $\theta_2$ is the character with $\theta_2(-1)=1$ that vanishes on $H_1$. If $H_1=1$, then $L$ has dimension $1$ and $\theta_2$ spans $L$. Otherwise $L$ has dimension $2$. Let $a_0$ be an integer whose class generates $H_1$, and $n_0=\ord_2(a_0-1)$. Then $2\leq n_0<a$, and $i=2^{n_0}$ lies in $\mathcal I$. The image of $H$ in $(\Z/i\Z)^\times$ is $\{\pm1\}$, so $t_i=1$, and $a_0\equiv1+i\pmod{2i}$ gives $\theta_i(a_0)=1$. So $\theta_2$ and $\theta_i$ span $L$. In both cases $c=0$ as $N$ is even.

Hence $\cE_H(N)=0$ by \Cref{co:lem:span} b) and \Cref{ru:thm:b}, and the equalities follow from $C_H(N)\subseteq\cC_H(N)(\Q)\subseteq J_H(N)(\Q)_\tor$ (\Cref{thm:MD}).
\end{proof}

At a prime level $N\geq13$ and for $\{\pm1\}\neq H\neq(\Z/N\Z)^\times$, the equality $\cC_H(N)(\Q)=C_H(N)$ is also stated in \cite[Proposition 6.7]{Lup2}.

\begin{remark}\label{co:rem:29}
\Cref{co:cor:P} does not say that $C_H(N)$ is generated by the differences of the rational cusps of $X_H(N)$, and this fails for $N=29$ and the group $H$ of the squares in $(\Z/29\Z)^\times$, which contains $-1$. The group $\bar H$ has order $7$, and by \eqref{eq:diamcusp} it acts freely on the $14$ rational cusps $P_a$ and on the $14$ cusps $Q_c$ of $X_1(29)$ (\Cref{hk:ss:diamond}). As $2$ is not a square modulo $29$, it follows that $X_H(29)$ has four cusps, the images of $P_1$, $P_2$, $Q_1$ and $Q_2$ under the quotient map $\pi\colon X_1(29)\to X_H(29)$. The cusps $\pi(P_1)$ and $\pi(P_2)$ are rational, and $\pi(Q_1)$ and $\pi(Q_2)$ are exchanged by every $\sigma\in G_\Q$ with $\eps(\sigma)\bmod29\notin H$, by \Cref{lem:cusps} c). Let $\pi_0\colon X_H(29)\to X_0(29)$ be the quotient map, of degree $2$. The point
$$x=[\pi(Q_1)+\pi(Q_2)-\pi(P_1)-\pi(P_2)]=\pi_0^*[(0)-(\infty)]$$
lies in $C_H(29)$. As $\pi(P_1)$ and $\pi(P_2)$ both map to $\infty$, we have $\pi_{0*}[\pi(P_1)-\pi(P_2)]=0$. But $\pi_{0*}x=\pi_{0*}\pi_0^*[(0)-(\infty)]=2[(0)-(\infty)]$ is not zero, as $[(0)-(\infty)]$ has order $7$, the numerator of $(29-1)/12$, by the theorem of Ogg \cite[p.~228]{Ogg73} (see also \cite[II, Proposition 11.1]{Maz}). Hence $x$ does not lie in the group generated by the differences of the rational cusps. Lupoian computed $\cC_H(29)(\Q)\simeq\torz{21}$ \cite[p.~106]{Lup}, and the failure also follows from \cite[Proposition 6.6]{Lup2}, as $\pi(P_1)$ and $\pi(P_2)$ are the images of the cusps above $\infty$.
\end{remark}

For positive integers $B\mid N$ we put
$$H(B,N)=\{a\in(\Z/N\Z)^\times:\ a\equiv\pm1\pmod B\},$$
a subgroup of $(\Z/N\Z)^\times$ containing $-1$. Among them are the groups $H(N,MN)$ with $M\mid N$ and $N\geq4$, for which $X_H(MN)$ is a model over $\Q$ of the curve $X_1(M,N)$ (\Cref{co:lem:model}).

\begin{lemma}\label{co:lem:model}
Let $M\mid N$ be positive integers with $N\geq4$, let $H=H(N,MN)$, and let $K=\Q(\zeta_M)$, where $\zeta_M=e^{2\pi i/M}$.
\begin{enumerate}
\item[a)] The points of $Y_H(MN)(\Qbar)$ correspond, compatibly with the action of $G_\Q$, to the isomorphism classes of the triples $(E,\iota,Q)$ of an elliptic curve $E$ over $\Qbar$, an injective homomorphism $\iota\colon\mu_M\to E(\Qbar)$ and a point $Q\in E(\Qbar)$ of order $N$ such that $e_M(\iota(t),(N/M)Q)=t$ for all $t\in\mu_M$, where $e_M$ is the Weil pairing.
\item[b)] Let $X_1(M,N)$ be the smooth projective curve over $K$ whose non-cuspidal points classify the triples $(E,P,Q)$ of an elliptic curve $E$, a point $P\in E$ of order $M$ and a point $Q\in E$ of order $N$ such that $\langle P\rangle\cap\langle Q\rangle=0$ and $e_M(P,(N/M)Q)=\zeta_M$. Then there is an isomorphism over $K$ from $X_1(M,N)$ to the base change of $X_H(MN)$ to $K$ that maps the set of cusps onto the set of cusps. It maps the class of $(E,P,Q)$ to the class of the triple $(E,\iota,Q)$ of a) with $\iota(\zeta_M)=P$.
\end{enumerate}
\end{lemma}

\begin{proof}
Suppose first that $(M,N)=(1,4)$. Then $H=(\Z/4\Z)^\times$, so $X_H(4)=X_0(4)$, and $X_1(1,4)$ is the curve of the pairs $(E,Q)$ with $Q$ of order $4$. As $\pm Q$ are the generators of $\langle Q\rangle$, and $(E,Q)$ and $(E,-Q)$ are isomorphic, the map $(E,Q)\mapsto(E,\langle Q\rangle)$ is an isomorphism over $\Q$ from $X_1(1,4)$ onto $X_0(4)$, and it maps cusps onto cusps.

Suppose now that $(M,N)\neq(1,4)$. Then $MN\geq5$. Let $X'$ be the curve over $\Q$ whose non-cuspidal points classify the pairs $(E,P)$ with $P\in E$ of order $MN$, and let $\Phi\colon X'\to X_1(MN)$ be the isomorphism of \Cref{ss:curves}, which maps cusps onto cusps. It maps $(E,P)$ to $(E/\langle P\rangle,\varphi_P)$, where $\varphi_P\colon\mu_{MN}\to E/\langle P\rangle$ is the inverse of the isomorphism $E[MN]/\langle P\rangle\to\mu_{MN}$, $x\mapsto e_{MN}(P,x)$. By \Cref{ss:curves}, the point of $Y_1(MN)$ given by $z\in\HH$ is the pair $(\C/(\Z+\Z z),\zeta_{MN}^k\mapsto k/MN)$. For $\gamma=\mat abcd\in\G_0(MN)$, multiplication by $cz+d$ maps $\Z+\Z\gamma z$ onto $\Z+\Z z$, and $k/MN$ to $kd/MN$ modulo $\Z+\Z z$. So the automorphism $\diamondop u_*$ of \Cref{hk:ss:diamond} maps $(E,\varphi)$ to $(E,\varphi\circ[u])$, where $[u]$ is the $u$-th power map of $\mu_{MN}$. As $e_{MN}(uP,x)=e_{MN}(P,x)^u$, we have $\varphi_{uP}=\varphi_P\circ[u^{-1}]$, so $\Phi(E,uP)=\diamondop{u^{-1}}_*\Phi(E,P)$. Hence $\Phi$ induces an isomorphism over $\Q$ from $X'/H$ onto $X_1(MN)/H=X_H(MN)$, which maps cusps onto cusps, where $u\in H$ acts on $X'$ by $(E,P)\mapsto(E,uP)$. The non-cuspidal points of $X'/H$ are the classes of the pairs $(E',x)$ with $x$ of order $MN$, up to isomorphism and up to replacing $x$ by $ux$ with $u\in H$.

Let $(E,\iota,Q)$ be a triple as in a). If $\iota(t)=k(N/M)Q$ with $t\in\mu_M$ and $k\in\Z$, then $t=e_M(\iota(t),(N/M)Q)=e_M((N/M)Q,(N/M)Q)^k=1$. So $\iota(\mu_M)$ meets $\langle(N/M)Q\rangle$, the group of the elements of $\langle Q\rangle$ killed by $M$, only in $0$, and $\iota(\mu_M)\cap\langle Q\rangle=0$. Let $\phi\colon E\to E'=E/\iota(\mu_M)$ be the quotient map and $\hat\phi$ its dual isogeny. Then $\phi\circ\hat\phi$ and $\hat\phi\circ\phi$ are multiplication by $M$. Then $\phi(Q)$ has order $N$. Let $x\in E'$ with $\hat\phi(x)=Q$. Then $Mx=\phi(Q)$, so $MNx=0$. Every prime $p\mid MN$ divides $N$, as $M\mid N$, and $(MN/p)x=(N/p)\phi(Q)\neq0$. Hence $x$ has order $MN$. The group $\hat\phi^{-1}(\langle Q\rangle)$ has order $MN$ and contains $x$, so it is $\langle x\rangle$, and $\ker\hat\phi$, of order $M$, is $\langle Nx\rangle$. So the other solutions of $\hat\phi(x')=Q$ are the points $x'=(1+kN)x$, $k\in\Z$, and the class of $(E',x)$ depends only on $(E,\iota,Q)$.

Conversely, let $(E',x)$ be a pair with $x$ of order $MN$, let $\psi\colon E'\to E=E'/\langle Nx\rangle$ be the quotient map, of degree $M$, and put $Q=\psi(x)$, a point of order $N$. As $\hat\psi(Q)=Mx$ has order $N$, $\hat\psi$ is injective on $\langle Q\rangle$, so the cyclic group $\ker\hat\psi=\psi(E'[M])$ of order $M$ meets $\langle(N/M)Q\rangle$ only in $0$, and $E[M]=\ker\hat\psi\oplus\langle(N/M)Q\rangle$. If $y\in\ker\hat\psi$ and $e_M(y,(N/M)Q)=1$, then $e_M(y,\cdot)$ is trivial on $E[M]$, as the Weil pairing is alternating, so $y=0$. So $y\mapsto e_M(y,(N/M)Q)$ is an isomorphism from $\ker\hat\psi$ onto $\mu_M$, and we let $\iota$ be its inverse. Replacing $x$ by $ux$ with $u\in H$ replaces $(E,\iota,Q)$ by $(E,\pm\iota,\pm Q)$, where the sign is the residue of $u$ modulo $N$, and these two triples are isomorphic.

The two constructions are inverse to each other. In the first, $\ker\hat\phi=\langle Nx\rangle$, so $\hat\phi$ identifies $E'/\langle Nx\rangle$ with $E$, and then $\psi=\hat\phi$, $\psi(x)=Q$ and $\ker\hat\psi=\ker\phi=\iota(\mu_M)$, with the same identification with $\mu_M$. In the second, $\hat\psi$ identifies $E/\iota(\mu_M)=E/\ker\hat\psi$ with $E'$, and then $\phi=\hat\psi$ and $\hat\phi(x)=\psi(x)=Q$. The constructions commute with isomorphisms, with base change and with the action of $G_\Q$, so they identify the two moduli problems over $\Q$, which proves a), and the resulting isomorphism of the open curves extends to the smooth projective curves and maps cusps onto cusps. Over a field containing $K$, the group $\mu_M$ is generated by $\zeta_M$, and $\iota\mapsto\iota(\zeta_M)$ identifies the triples $(E,\iota,Q)$ with the triples $(E,P,Q)$ of b), as $e_M(\iota(\zeta_M^k),(N/M)Q)=e_M(\iota(\zeta_M),(N/M)Q)^k$, and $\langle P\rangle\cap\langle Q\rangle=0$ follows from the condition on the Weil pairing, as shown above. This proves b).
\end{proof}

\begin{corollary}\label{co:cor:M}
Let $B\mid N$ with $B\geq4$, and let $H=H(B,N)$. Then $\cE_H(N)=0$, so
$$J_H(N)(\Q)_\tor=\cC_H(N)(\Q)=C_H(N).$$
\end{corollary}

\begin{proof}
If $N\leq5$, then $\cE_H(N)=0$ by \Cref{ru:thm:b}. Let $N\geq6$. As $B\geq3$, every element of $H$ is congruent modulo $B$ to $1$ or to $-1$, but not to both, so $H=\{\pm1\}\times H_1$ with $H_1=\{x\in H:x\equiv1\pmod B\}$. Let $\chi_0\in L$ be the character with $\chi_0(-1)=1$ that vanishes on $H_1$. By the Chinese remainder theorem, $H_1$ is the product of its subgroups $H_{1,q}$ of the elements congruent to $1$ modulo $N/q^{\ord_q(N)}$, where $q$ runs through the prime divisors of $N$. We show that the characters $\theta_i$, $i\in\mathcal I$, span $L$.

If an odd prime $q$ divides $B$, then the image of $H$ in $(\Z/q\Z)^\times$ is $\{\pm1\}$, so $t_q=1$ and $\theta_q=\chi_0$. If $4\mid B$, then $t_2=1$ and $\theta_2=\chi_0$, as every element of $H_1$ is congruent to $1$ modulo $4$. As $B\geq4$, one of these two cases occurs, so $\chi_0$ lies in the span of the $\theta_i$.

Let $q$ be a prime divisor of $N$, and let $i\in\mathcal I$ be a power of $q$. Then $i$ divides $q^{\ord_q(N)}$, and so does $2i$ if $q=2$, so $t_i$ and the values of $\theta_i$ depend only on the image of $H$ in $(\Z/q^{\ord_q(N)}\Z)^\times$. In particular $\theta_i$ vanishes on $H_{1,q'}$ for $q'\neq q$. If $q^{\ord_q(N)}\geq6$, then $\theta_i$ is the pullback of the character $\theta_i$ of \Cref{ru:def:rule} for the level $q^{\ord_q(N)}$ and the image of $H$, and by the proof of \Cref{co:cor:P}, these characters span the characters of the image of $H$. This also holds if $q^{\ord_q(N)}\leq5$. Indeed, $(\Z/2\Z)^\times$ is trivial. If $q^{\ord_q(N)}=4$, the image of $H$ is $\{\pm1\}$, and $\theta_2(-1)=1$. If $q^{\ord_q(N)}\in\{3,5\}$, the image of $H$ is cyclic of order $2t_q$, so it has only one nonzero character, and $\theta_q(a)=1$ for every $a\in H$ whose image generates it, as $a^{t_q}\equiv-1\pmod q$. The image of $H$ is generated by $-1$ and by the image of $H_{1,q}$, onto which $H_{1,q}$ maps isomorphically. So every character of $H_{1,q}$ extends to the image of $H$, as either $-1$ lies in the image of $H_{1,q}$, or the image of $H$ is the direct product of $\{\pm1\}$ and the image of $H_{1,q}$. Hence the restrictions to $H_{1,q}$ of the $\theta_i$ with $i$ a power of $q$ span the characters of $H_{1,q}$. As $H_1$ is the product of the $H_{1,q}$, the restrictions of the $\theta_i$ to $H_1$ span the characters of $H_1$. The kernel of the restriction map from $L$ to the characters of $H_1$ is spanned by $\chi_0$, which lies in the span of the $\theta_i$.

So the $\theta_i$ span $L$, and $\cE_H(N)[2^\infty]=0$ by \Cref{co:lem:span} b). Finally, $c=0$. This holds by definition if $N$ is even. If $N$ is odd, then $B$ is odd, and either a prime $q\neq3$ divides $B$, and then $t_q=1$ is not divisible by $3$, or $B$ is a power of $3$ with $B\geq4$, and then $9\mid N$. Hence $\cE_H(N)=0$ by \Cref{ru:thm:b}, and the equalities follow from \Cref{thm:MD}.
\end{proof}

Let $M\mid N$ with $N\geq4$. By \Cref{co:lem:model}, the curve $X_{H(N,MN)}(MN)$ is a model over $\Q$ of $X_1(M,N)$, and by \Cref{co:cor:M}, applied to the level $MN$ and to $B=N$, the rational torsion of its Jacobian consists of the classes of the $G_\Q$-stable cuspidal divisors of degree $0$. If $M\leq2$, then $\Q(\zeta_M)=\Q$, and this describes the rational torsion of the Jacobian of $X_1(M,N)$. If $M\geq3$, it says nothing about the torsion over $\Q(\zeta_M)$, which we study in \Cref{cf:sec:away}.

\subsection{The groups \texorpdfstring{$\cE_H(N)$}{E\_H(N)}}\label{co:ss:groups}

A \textit{pair} $(N,H)$ is a positive integer $N$ together with a subgroup $H$ of $(\Z/N\Z)^\times$ containing $-1$. For $a_1,\dots,a_k\in(\Z/N\Z)^\times$ we write $(N;a_1,\dots,a_k)$ for the pair $(N,H)$ in which $H$ is generated by $-1,a_1,\dots,a_k$.

\begin{lemma}\label{co:lem:primary}
Let $N\geq6$, let $H$ be a subgroup of $(\Z/N\Z)^\times$ containing $-1$, and let $H_2$ and $H_3$ be the subgroups of the elements of $H$ of $2$-power order and of $3$-power order.
\begin{enumerate}
\item[a)] Restriction of characters is an isomorphism from the group $L$ of $H$ onto that of $H_2$, which identifies the groups $\mathcal N$ and $R$ of \Cref{ru:def:rule} for $H$ with those for $H_2$. So $\cE_H(N)[2^\infty]\simeq\cE_{H_2}(N)[2^\infty]$.
\item[b)] The set $Z_3$ is contained in $H_3$, and $c=1$ if and only if $N$ is odd, $9\nmid N$, $Z_3=\emptyset$, and the image of $H_3$ in $(\Z/p\Z)^\times$ is not trivial for every prime divisor $p\neq3$ of $N$.
\end{enumerate}
In particular, $\cE_H(N)[2^\infty]$ depends only on $H_2$, $c$ depends only on $H_3$, and $c=0$ if $H_3$ is trivial.
\end{lemma}

\begin{proof}
a) Let $H'$ be the subgroup of the elements of odd order of $H$, so $H=H_2\times H'$. As squaring is an automorphism of $H'$, $H^2=H_2^2\times H'$, so the inclusion of $H_2$ induces an isomorphism $H_2/H_2^2\to H/H^2$, and restriction is an isomorphism of the groups of characters. The elements of order $2$ of $H$ lie in $H_2$, and a square root of $-1$ in $H$ has a component in $H'$ of order dividing $2$, which is trivial. So the sets $H[2]$ and $Z_2$ are the same for $H$ and $H_2$, and so is $\mathcal N$. Let $i\in\mathcal I$. If $i=2^j$, the image of $H$ in $(\Z/i\Z)^\times$ is that of $H_2$, as the image of $H'$ is a group of odd order in a $2$-group, so $t_i$ and $\theta_i$ are the same for $H$ and $H_2$. If $i=p$ is an odd prime, the image of $H$ in $(\Z/p\Z)^\times$ is the product of the images of $H_2$ and $H'$, of coprime orders, so $t_p$ for $H$ is $k$ times $t_p$ for $H_2$, where $k$ is the order of the image of $H'$, an odd integer. For $x\in H_2$, the power $x^{t_p}$ for $H$ is the $k$-th power of the power for $H_2$, and $(\pm1)^k=\pm1$, so $\theta_p$ restricts to $\theta_p$ for $H_2$. It follows that the generator $(t_p\bmod4,\theta_p)$ of $R$ for $H$ is $k$ times the corresponding generator for $H_2$, with $k$ odd. Hence $R$ is the same for $H$ and $H_2$, and the last statement of a) follows from \Cref{ru:prop:labels}.

b) An element $x\in Z_3$ satisfies $x^3=1$, and $x\neq1$ as $3\not\equiv0\pmod N$, so it has order $3$ and lies in $H_3$. Let $N$ be odd and $p\neq3$ a prime divisor of $N$. The image of $H$ in $(\Z/p\Z)^\times$ contains $-1$, so it has order $2t_p$, and its $3$-primary part is the image of $H_3$. So $3\mid t_p$ if and only if the image of $H_3$ is not trivial, which proves b). If $H_3$ is trivial, and $N$ is odd and $9\nmid N$, then $N$ has a prime divisor $p\neq3$, as $N\geq6$, and the image of $H_3$ in $(\Z/p\Z)^\times$ is trivial, so $c=0$.
\end{proof}

\begin{lemma}\label{co:lem:four}
Let $N\geq6$ and let $H$ be a subgroup of $(\Z/N\Z)^\times$ containing $-1$ for which $\cE_H(N)$ has an element of order $4$. Then $4\nmid N$, every odd prime divisor of $N$ is congruent to $1$ modulo $4$, and at least two prime divisors of $N$ are congruent to $1$ modulo $8$. If also $c=1$, then these two primes are congruent to $1$ modulo $24$.
\end{lemma}

\begin{proof}
By \Cref{ru:thm:b}, $Z_2=\emptyset$ and $(2,0)\notin R$. So $-1\notin H^2$ by \Cref{ru:lem:count} b), and every $t_i$ is even, as $2(t_i\bmod4,\theta_i)=(2,0)$ if $t_i$ is odd. As $t_2=1$ if $4\mid N$, it follows that $4\nmid N$, and $\mathcal I$ is the set of the odd prime divisors $p_1,\dots,p_m$ of $N$. By \Cref{co:lem:primary} a), $\cE_{H_2}(N)$ has an element of order $4$ as well, so for the first statement we may assume that $H=H_2$. Then the image of $H$ in $(\Z/p_i\Z)^\times$ is a cyclic group of order $2^{k_i}$ containing $-1$, so $t_{p_i}=2^{k_i-1}$. As $t_{p_i}$ is even, $k_i\geq2$ and $p_i\equiv1\pmod4$. Let $\gamma_i$ generate this image. If $x\in H$ and $x\equiv\gamma_i^n\pmod{p_i}$, then $x^{t_{p_i}}\equiv(-1)^n\pmod{p_i}$, so $\theta_{p_i}(x)\equiv n\pmod2$.

As $(2,0)\notin R$, if $\sum_i\lambda_i\theta_{p_i}=0$ with $\lambda_i\in\F_2$, then $\sum_i\lambda_it_{p_i}/2\equiv0\pmod2$, as otherwise $\sum_i\lambda_i(t_{p_i},\theta_{p_i})=(2,0)$. Hence there is a linear form on the span of the $\theta_{p_i}$ mapping $\theta_{p_i}$ to $t_{p_i}/2\bmod2$. We extend it to a linear form on $L=\Hom(H,\F_2)$. Every element of $L$ factors through $V=H/H^2$, so $L$ is the dual of the finite dimensional space $V$, and this linear form is the evaluation at an element of $V$, represented by some $y\in H$. So $\theta_{p_i}(y)\equiv t_{p_i}/2=2^{k_i-2}\pmod2$, and $y\equiv\gamma_i^{n_i}\pmod{p_i}$ with $n_i$ odd if $k_i=2$ and $n_i$ even if $k_i\geq3$.

Suppose that $k_i\geq3$ for at most one $i$. If $k_i=2$ for all $i$, put $y'=y$. If $k_1\geq3$, say, and $k_i=2$ for $i\geq2$, choose $\mathfrak z\in H$ whose image generates the image of $H$ in $(\Z/p_1\Z)^\times$. We may take $\gamma_1=\mathfrak z\bmod p_1$, as the parity of $n_1$ does not depend on the generator $\gamma_1$. Choose an integer $n'$ with $n_1+2n'\equiv2^{k_1-2}\pmod{2^{k_1}}$, which exists as $n_1$ is even. Put $y'=y\mathfrak z^{2n'}$. In both cases $y'\equiv\gamma_i^{n'_i}\pmod{p_i}$ with $n'_i\equiv2^{k_i-2}\pmod{2^{k_i-1}}$, as $n_i+2n'f_i$ is odd for $i\geq2$ if $\mathfrak z\equiv\gamma_i^{f_i}$. So $y'^2\equiv\gamma_i^{2^{k_i-1}}=-1\pmod{p_i}$ for every $i$. The reduction map from $(\Z/p_i^{\ord_{p_i}(N)}\Z)^\times$ to $(\Z/p_i\Z)^\times$ is injective on the elements of $2$-power order, as its kernel has odd order, and $(\Z/2\Z)^\times$ is trivial. Thus $y'^2=-1$ in $H$, which contradicts $-1\notin H^2$. Hence $k_i\geq3$, and $p_i\equiv1\pmod8$, for at least two $i$.

Finally, suppose that $c=1$ for the group $H$ of the statement. Then $3\mid t_p$ for every prime divisor $p\neq3$ of $N$, and $t_p$ divides $(p-1)/2$. As the odd prime divisors of $N$ are congruent to $1$ modulo $4$, they are different from $3$, so they are congruent to $1$ modulo $3$, and the two primes above are congruent to $1$ modulo $24$.
\end{proof}

\begin{proposition}\label{co:prop:groups}
\begin{enumerate}
\item[a)] A finite abelian group is isomorphic to $\cE_H(N)$ for some pair $(N,H)$ if and only if it is the product of copies of $\Z/2\Z$, at most one copy of $\Z/4\Z$ and at most one copy of $\Z/3\Z$.
\item[b)] The least levels $N$ at which $\Z/2\Z$, $\Z/3\Z$, $\Z/4\Z$, $\Z/6\Z$, $(\Z/2\Z)^2$ and $\Z/12\Z$ occur as $\cE_H(N)$ are $80$, $133$, $697$, $949$, $1040$ and $7081$, respectively. They occur at these levels for the pairs $(80;3,13)$, $(133;4)$, $(697;3)$, $(949;33)$, $(1040;83,187,203)$ and $(7081;44)$.
\item[c)] There are $1494$ pairs $(N,H)$ with $5\leq N\leq200$, and $\cE_H(N)\neq0$ for $13$ of them. We have $\cE_H(N)\simeq\Z/2\Z$ for the pairs $(80;3,13)$, $(85;2)$, $(85;3)$, $(160;3,13)$, $(160;7,31)$, $(170;3)$, $(170;43)$, $(195;2,7)$ and $(195;8,14)$, and $\cE_H(N)\simeq\Z/3\Z$ for the pairs $(133;2)$, $(133;3)$, $(133;4)$ and $(133;17)$.
\end{enumerate}
\end{proposition}

\begin{proof}
a) By \Cref{ru:thm:b}, every $\cE_H(N)$ is such a group. For a prime divisor $q$ of a squarefree integer $N$ let $\eps_q\in(\Z/N\Z)^\times$ be the element with $\eps_q\equiv-1\pmod q$ and $\eps_q\equiv1\pmod{N/q}$. By Dirichlet's theorem, for every $m\geq1$ there are infinitely many primes congruent to $1$ modulo $m$, so the primes used below exist.

Let $k\geq1$, let $p_1,\dots,p_k$ be distinct primes congruent to $1$ modulo $4$, put $N=3p_1\cdots p_k$, let $\mathfrak z\in(\Z/N\Z)^\times$ be an element with $\mathfrak z\equiv1\pmod3$ that has order $4$ modulo each $p_i$, and let $H$ be generated by $\mathfrak z$ and the $\eps_q$, $q\mid N$. Then $\mathfrak z^2=\eps_{p_1}\cdots\eps_{p_k}$, so $H\simeq\Z/4\Z\times(\Z/2\Z)^k$, $H^2=\{1,\mathfrak z^2\}$, and $L$ has dimension $k+1$. As $\mathfrak z^2\equiv1\pmod3$, $-1=\eps_3\eps_{p_1}\cdots\eps_{p_k}$ is not in $H^2$, so $Z_2=\emptyset$. The image of $H$ in $(\Z/3\Z)^\times$ is $\{\pm1\}$, so $t_3=1$, and $\theta_3$ is the character with $\theta_3(\eps_3)=1$ that vanishes on $\mathfrak z$ and on the $\eps_{p_i}$. The image of $H$ in $(\Z/p_i\Z)^\times$ is cyclic of order $4$, generated by the image of $\mathfrak z$, so $t_{p_i}=2$, and $\theta_{p_i}$ is the character $\xi$ with $\xi(\mathfrak z)=1$ that vanishes on the $\eps_q$. So $\Theta$ is spanned by $\theta_3$ and $\xi$ and has dimension $2$, and $(2,0)=2(t_3,\theta_3)\in R$. Also $c=0$, as $3\nmid t_{p_1}$. Hence $\cE_H(N)\simeq L/\Theta\simeq(\Z/2\Z)^{k-1}$ by \Cref{ru:thm:b} b). We call these pairs the \textit{first family}.

Let $k\geq2$, let $p_1,\dots,p_k$ be distinct primes with $p_1\equiv1\pmod{16}$ and $p_i\equiv1\pmod8$ for $i\geq2$, put $N=p_1\cdots p_k$, let $\mathfrak z\in(\Z/N\Z)^\times$ have order $16$ modulo $p_1$ and order $8$ modulo $p_i$ for $i\geq2$, and let $H$ be generated by $\mathfrak z$ and the $\eps_{p_i}$. Then $\mathfrak z^8=\eps_{p_1}$, and the intersection of $\langle\mathfrak z\rangle$ with the subgroup generated by the $\eps_{p_i}$ is $\{1,\mathfrak z^8\}$, so $|H|=2^{k+3}$, $H^2$ is the group of order $8$ generated by $\mathfrak z^2$, and $L$ has dimension $k$. The only element of order $2$ of $H^2$ is $\eps_{p_1}\neq-1$, so $-1\notin H^2$ and $Z_2=\emptyset$. The image of $H$ in $(\Z/p_i\Z)^\times$ is generated by the image of $\mathfrak z$, so $t_{p_1}=8$ and $t_{p_i}=4$ for $i\geq2$, and every $\theta_{p_i}$ is the character $\xi$ with $\xi(\mathfrak z)=1$ that vanishes on the $\eps_{p_j}$. So every generator $(t_{p_i}\bmod4,\theta_{p_i})$ of $R$ is $(0,\xi)$, hence $R=\{0,(0,\xi)\}$ does not contain $(2,0)$, and $\Theta=\{0,\xi\}$. Also $c=0$, as $3\nmid t_{p_1}$. Hence $\cE_H(N)\simeq\Z/4\Z\times(\Z/2\Z)^{k-2}$ by \Cref{ru:thm:b} c). We call these pairs the \textit{second family}.

Suppose in addition, in the first family with $k\geq2$ or in the second family, that $p_1\equiv1\pmod3$ and $p_i\equiv1\pmod9$ for $i\geq2$. Let $g\in(\Z/N\Z)^\times$ have order $3$ modulo $p_1$ and order $9$ modulo $p_i$ for $i\geq2$, with $g\equiv1\pmod3$ if $3\mid N$, and let $H'$ be generated by $H$ and $g$. Then $H'=H\times\langle g\rangle$, so the subgroup of the elements of $2$-power order of $H'$ is $H$, and $\cE_{H'}(N)[2^\infty]\simeq\cE_H(N)[2^\infty]$ by \Cref{co:lem:primary} a). The elements of order $3$ of $H'$ are $g^3$ and $g^6$, which are congruent to $1$ modulo $p_1$, so they are not roots of $x^2+x+1$ modulo $p_1$, and $Z_3=\emptyset$. The image of $\langle g\rangle$ in $(\Z/p_i\Z)^\times$ is not trivial for every $i$, and $N$ is odd and not divisible by $9$, so $c=1$ by \Cref{co:lem:primary} b). So $\cE_{H'}(N)\simeq\cE_H(N)\times\Z/3\Z$.

Finally, let $N=133=7\cdot19$ and $H=\{\pm1\}\times\langle4\rangle$, where $4$ has order $3$ modulo $7$ and order $9$ modulo $19$. For the group $\{\pm1\}$ we have $t_7=t_{19}=1$, so $\theta_7=\theta_{19}$ is not zero and spans $L$, which has dimension $1$, and the $2$-primary part of $\cE_{\{\pm1\}}(133)$ is $0$ by \Cref{co:lem:span} b). So $\cE_H(133)[2^\infty]=0$ by \Cref{co:lem:primary} a). The elements of order $3$ of $H$ are $4^3$ and $4^6$, which are congruent to $1$ modulo $7$, so $Z_3=\emptyset$, and $c=1$ by \Cref{co:lem:primary} b). Hence $\cE_H(133)\simeq\Z/3\Z$. With the trivial group $\cE_H(1)$, these examples give all the groups of a).

b) The groups $\Z/4\Z$ and $\Z/12\Z$ have elements of order $4$, and by \Cref{ru:thm:b}, $\Z/12\Z$ occurs as $\cE_H(N)$ only if $c=1$. So by \Cref{co:lem:four}, they occur only at levels divisible by two distinct primes congruent to $1$ modulo $8$, resp. modulo $24$, which are at least $17\cdot41=697$, resp. $73\cdot97=7081$. The pair $(697;3)$ is in the second family, with $(p_1,p_2)=(17,41)$ and $\mathfrak z=3$, which has order $16$ modulo $17$ and order $8$ modulo $41$. The element $44$ has order $48$ modulo $97$ and order $72$ modulo $73$, so $\mathfrak z=44^9$ has order $16$ modulo $97$ and order $8$ modulo $73$, and $g=44^{16}$ has order $3$ modulo $97$ and order $9$ modulo $73$. So the pair $(7081;44)$ is in the second family, with $(p_1,p_2)=(97,73)$, extended by $g$ as above. Hence $697$ and $7081$ are the least levels for $\Z/4\Z$ and $\Z/12\Z$. For the other four groups, we \gitlink{verification/j1n/rule/CHECKS/verify.py}{compute} the least levels by evaluating the rule of \Cref{ru:thm:b} level by level, at all the subgroups of $(\Z/N\Z)^\times$ of $2$-power order containing $-1$ and, when a factor $\Z/3\Z$ is sought and \Cref{co:lem:primary} b) does not exclude $c=1$ at the level, at its subgroups of $3$-power order. This suffices by \Cref{co:lem:primary}. We pass over the levels at which \Cref{co:lem:primary} b) and \Cref{co:lem:four} exclude every group still sought. The computation also gives the pairs of b) at which these groups occur.

c) We \gitlink{verification/j1n/presentation/CHECKS/table.py}{compute} $\cE_H(N)$ at each pair with $5\leq N\leq200$ by evaluating the presentation of \Cref{sq:prop:presentation} c), which does not use \Cref{ru:thm:b}, and a second program \gitlink{verification/j1n/presentation/CHECKS/subgroups.py}{enumerates} the subgroups independently and checks their number.
\end{proof}

At each of the $13$ pairs of \Cref{co:prop:groups} c), the group $\cE_H(N)$ has prime order, and we now decide whether $J_H(N)(\Q)_\tor\simeq C_H(N)\times\cE_H(N)$. For this we need the principal cuspidal divisors on $X_H(N)$.

\begin{lemma}\label{co:lem:principal}
Let $N\geq6$ and let $H$ be a subgroup of $(\Z/N\Z)^\times$ containing $-1$. For $\lambda\in\Lambda\cap\Pi^{\bar H}$ with $\sigma_\lambda=0$ (\Cref{ru:lem:cocycles} b)), the function $W_\lambda$ lies in $\Q(X_H(N))$, the subfield of $\cF_1(N)$ fixed by $\bar H$, and its divisor on $X_H(N)$ is a $G_\Q$-stable cuspidal divisor. Every principal $G_\Q$-stable cuspidal divisor on $X_H(N)$ is the divisor of such a function $W_\lambda$.
\end{lemma}

\begin{proof}
Let $\lambda\in\Lambda\cap\Pi^{\bar H}$ with $\sigma_\lambda=0$. Then $W_\lambda\in U^1(N)$ by \Cref{sq:thm:streng}, and as $12\mid S_0(\lambda)$ and $\kappa^{12}=1$, \Cref{ru:lem:cocycles} b) gives $W_\lambda\circ\gamma=W_\lambda$ for every $\gamma\in\G_H$. So $W_\lambda$ is fixed by $\bar H$ and lies in $\Q(X_H(N))$. As it has no zeros or poles on $Y_1(N)$, its divisor on $X_H(N)$ is supported on the cusps.

Conversely, let $D=\divv(\phi)$ with $\phi\in\Qbar(X_H(N))^\times$ be a $G_\Q$-stable cuspidal divisor on $X_H(N)$, and let $\pi\colon X_1(N)\to X_H(N)$ be the quotient map. By \Cref{lem:ratdiv}, the $G_\Q$-stable principal divisor $\pi^*D$ is the divisor of some $f\in\cF_1(N)^\times$, which has no zeros or poles on $Y_1(N)$. It follows that $f$ is a rational constant times $W_\lambda$ with $\lambda\in\Lambda$, by \Cref{sq:thm:streng}. As $\pi^*\phi/f$ is constant, $W_\lambda$ is fixed by $\bar H$. Let $\gamma\in\G_H$ have upper left entry $a$. By \Cref{sq:lem:law}, $W_\lambda=W_\lambda\circ\gamma$ is a constant times $W_{a\lambda}$, so $W_{\lambda-a\lambda}$ is a constant, and as $\lambda-a\lambda\in\Lambda$, \Cref{sq:thm:streng} gives $a\lambda=\lambda$. So $\lambda\in\Pi^{\bar H}$, and \Cref{ru:lem:cocycles} b) gives $\sigma_\lambda=0$. Finally, $D=\divv(W_\lambda)$ on $X_H(N)$, as $\pi^*D=\divv(W_\lambda)$ on $X_1(N)$.
\end{proof}

\begin{proposition}\label{co:prop:extensions}
At the $13$ pairs of \Cref{co:prop:groups} c), the extension
$$0\to C_H(N)\to J_H(N)(\Q)_\tor\to\cE_H(N)\to0$$
splits at $(160;3,13)$, $(195;2,7)$ and $(195;8,14)$, and does not split at the other ten pairs.
\end{proposition}

\begin{proof}
At each of these pairs $\cE_H(N)$ is cyclic of prime order $n\in\{2,3\}$ (\Cref{co:prop:groups} c)), so the extension splits if and only if some point of $J_H(N)(\Q)_\tor$ that maps to a generator of $\cE_H(N)$ has order $n$.

Let $N=195$, and let $H$ be the group of $(195;2,7)$ or of $(195;8,14)$. By \Cref{co:prop:groups} c) and \Cref{ru:prop:labels}, the group $(\mathcal N/R)\times(\Z/3\Z)^c$ has order $2$, so $c=0$, and there is $(w,\chi)\in\mathcal N$ with $(w,\chi)\notin R$. The image of $H$ in $(\Z/3\Z)^\times$ is $\{\pm1\}$, so $t_3=1$ and $(1,\theta_3)\in R$. Replacing $(w,\chi)$ by $(w,\chi)-w(1,\theta_3)$, we may assume that $w=0$. Then $(0,\chi)\in\mathcal N$ and $(0,\chi)\notin R$, so $\chi\neq0$, $\chi(-1)=0$ and $\chi(a)=0$ for every $a\in Z_2$ (\Cref{ru:def:rule}). As $N$ is squarefree, $1$ is the only element $a$ of $H$ with $(a-1)^2\equiv0\pmod N$, so the stabilizers in $\bar H$ of the cusps of $X_1(N)$ are trivial (\Cref{sq:lem:ramification} c)), and the divisor $B_\chi$ of \Cref{gr:prop:signs} is $0$ (\Cref{gr:lem:cusps} b)). So by \Cref{gr:prop:signs} c), $J_H(N)(\Q)$ has a point of order $2$ that is not in $C_H(N)$, and the extension splits.

Let $(N,H)$ be one of the other eleven pairs, let $(w,\chi)$ be an admissible pair whose label generates $\cE_H(N)$ (\Cref{gr:def:admissible,gr:thm:c}), and let $x_{w,\chi}$ and $D_{w,\chi}$ be as in \Cref{gr:prop:relations}. The points of $J_H(N)(\Q)_\tor$ that map to the same generator as $x_{w,\chi}$ are the $x_{w,\chi}+y$ with $y\in C_H(N)$ (\Cref{gr:thm:c} a)), and $nx_{w,\chi}$ is the class of $D_{w,\chi}-\deg(D_{w,\chi})\cdot\infty$ by \eqref{gr:eq:T2}. Hence the extension splits if and only if this class lies in $nC_H(N)$. We \gitlink{verification/j1n/relations/CHECKS/second_ext.py}{compute} the group $C_H(N)\simeq\mathcal D/R_{\mathrm{st}}$ of \Cref{gr:prop:relations} d), with $R_{\mathrm{st}}$ given by \Cref{co:lem:principal}, and the divisor $D_{w,\chi}$ by \eqref{gr:eq:H8}, and find that this class lies in $nC_H(N)$ at $(160;3,13)$, and not at the other ten pairs. For example, at $(80;3,13)$ we find, with the presentation \eqref{gr:eq:T2P}, that $C_H(80)\simeq\torz{24}\times(\torz{168})^2$ and $J_H(80)(\Q)_\tor\simeq\torz{24}\times\torz{168}\times\torz{336}$. The computation also confirms the splitting at the two pairs of level $195$.
\end{proof}

%% file: sections/16_cuspidal.tex
\providecommand{\cC}{\mathcal{C}}
\providecommand{\cE}{\mathcal{E}}
\providecommand{\Div}{\operatorname{Div}}
\providecommand{\Pic}{\operatorname{Pic}}

\section{Rational torsion outside the cuspidal group}\label{fx:sec:fixed}

Let $N\geq1$ and let $H$ be a subgroup of $(\Z/N\Z)^\times$ containing $-1$. By \Cref{thm:MD}, $C_H(N)\subseteq\cC_H(N)(\Q)\subseteq J_H(N)(\Q)_\tor$, so $\cC_H(N)(\Q)/C_H(N)$ is a subgroup of $\cE_H(N)$. It is zero if and only if every point of $J_H(N)(\Q)_\tor$ outside $C_H(N)$ lies outside the cuspidal group $\cC_H(N)$. For $H=(\Z/N\Z)^\times$ and $H=\{\pm1\}$ the group $\cE_H(N)$ itself is zero (\Cref{thm:A,thm:B}). For $X_0(N)$ the question whether $\cC_0(N)(\Q)=C_0(N)$ is attributed to Ribet in \cite[Introduction]{Yoo3}, and \Cref{thm:A} answers it. In this section we describe $\cC_H(N)(\Q)/C_H(N)$ inside $\cE_H(N)$, we show that it is zero for $N\leq400$ (\Cref{fx:prop:pairs}), and we study the level $195$, at which there is a rational point of order $2$ outside the cuspidal group (\Cref{in:prop:example}).

\subsection{Descent and windings}\label{fx:ss:criteria}

For an algebraically closed field $K$ containing $\Q$ we denote by $K(X_H(N))$ the function field of $X_H(N)_K$, and by $\Pic(Y_H(N)_K)$ the group of divisors on $Y_H(N)_K$ modulo the restrictions to $Y_H(N)_K$ of the divisors of the elements of $K(X_H(N))^\times$. For a finite group $\mathfrak g$ and a $\mathfrak g$-module $D$, a \textit{$1$-cocycle} is a map $\sigma\mapsto c_\sigma$ from $\mathfrak g$ to $D$ with $c_{\sigma\tau}=c_\sigma+\sigma(c_\tau)$, and $H^1(\mathfrak g,D)$ is the group of $1$-cocycles modulo the coboundaries $\sigma\mapsto\sigma(p)-p$, $p\in D$.

\begin{theorem}\label{fx:thm:descent}
Let $N\geq1$ and let $H$ be a subgroup of $(\Z/N\Z)^\times$ containing $-1$.
\begin{enumerate}
\item[a)] Let $K=\Qbar$ or $K=\C$, let $x\in J_H(N)(\Q)_\tor$, and let $E$ be a $G_\Q$-stable divisor of degree $0$ on $X_H(N)$ with class $x$. Then $x\in\cC_H(N)$ if and only if the restriction of $E$ to $Y_H(N)_K$ is the restriction of the divisor of an element of $K(X_H(N))^\times$. Hence $\cC_H(N)(\Q)/C_H(N)$ is the kernel of the homomorphism $\cE_H(N)\to\Pic(Y_H(N)_K)$ that maps the class of $x$ to the class of the restriction of $E$.
\item[b)] The cusps of $X_H(N)$ are defined over $k_N$. Let $\mathfrak g=\Gal(k_N/\Q)$, let $\Div^0_c$ be the group of the divisors of degree $0$ on $X_H(N)_{\Qbar}$ supported on the cusps, and let $\mathrm{Prin}\subseteq\Div^0_c$ be the subgroup of the principal divisors. Then $G_\Q$ acts on $\cC_H(N)$ through $\mathfrak g$, $\cC_H(N)(\Q)=\cC_H(N)^{\mathfrak g}$, and
$$\cC_H(N)(\Q)/C_H(N)\simeq H^1(\mathfrak g,\mathrm{Prin}).$$
\end{enumerate}
\end{theorem}

\begin{proof}
a) Suppose that $x\in\cC_H(N)$, so $x$ is the class of a divisor $D$ of degree $0$ on $X_H(N)_{\Qbar}$ supported on the cusps. Then $E-D$ is the divisor of an element of $\Qbar(X_H(N))^\times\subseteq K(X_H(N))^\times$, and its restriction to $Y_H(N)_K$ is that of $E$. Conversely, let $g\in K(X_H(N))^\times$ be such that $E$ and $\divv(g)$ have the same restriction to $Y_H(N)_K$. Then $D=E-\divv(g)$ is a divisor of degree $0$ supported on the cusps, which are defined over $\Qbar$ (see the text after \Cref{thm:MD}), and the classes of $D$ and $E$ in $J_H(N)(K)$ agree. As $J_H(N)(\Qbar)\to J_H(N)(K)$ is injective, $x$ is the class of $D$, and $x\in\cC_H(N)$.

By \Cref{sq:thm:a} a), restriction of divisors induces an isomorphism from $\cE_H(N)$ onto $\Pic(Y_H(N))_\tor$, so the homomorphism in a) is well defined. By the first statement, the class of $x$ lies in its kernel if and only if $x\in\cC_H(N)\cap J_H(N)(\Q)=\cC_H(N)(\Q)$. As $C_H(N)\subseteq\cC_H(N)(\Q)$, the kernel is $\cC_H(N)(\Q)/C_H(N)$.

b) By \Cref{lem:cusps} c), every $\sigma\in G_\Q$ with $\eps(\sigma)\equiv1\pmod N$ fixes the cusps of $X_1(N)$. The cusps of $X_H(N)$ are their images under the quotient map, which is defined over $\Q$, so they are defined over $k_N$, and the cusp $\infty$ is rational (\Cref{prop:model} c)). Hence $G_\Q$ acts on $\Div^0_c$, on $\mathrm{Prin}$ and on $\cC_H(N)$ through $\mathfrak g$, the subgroup of $\cC_H(N)$ fixed by $\mathfrak g$ is $\cC_H(N)(\Q)$, and the image in $\cC_H(N)$ of the group $(\Div^0_c)^{\mathfrak g}$ of the $G_\Q$-stable divisors is $C_H(N)$.

Let $S$ be the set of the cusps other than $\infty$. The map $s\mapsto s-\infty$ identifies $\Div^0_c$ with the permutation module $\Z[S]$ of $\mathfrak g$, so by Shapiro's lemma $H^1(\mathfrak g,\Div^0_c)$ is the direct sum of the groups $H^1(\mathfrak g_s,\Z)=\Hom(\mathfrak g_s,\Z)=0$, where $s$ runs through representatives of the orbits of $\mathfrak g$ on $S$ and $\mathfrak g_s$ is the stabilizer of $s$. The exact sequence $0\to\mathrm{Prin}\to\Div^0_c\to\cC_H(N)\to0$ gives the exact sequence
$$(\Div^0_c)^{\mathfrak g}\to\cC_H(N)^{\mathfrak g}\to H^1(\mathfrak g,\mathrm{Prin})\to H^1(\mathfrak g,\Div^0_c)=0,$$
in which the image of the first map is $C_H(N)$ and $\cC_H(N)^{\mathfrak g}=\cC_H(N)(\Q)$. This gives the isomorphism, which maps the class of $v\in\Div^0_c$, if it is fixed by $\mathfrak g$, to the class of the cocycle $\sigma\mapsto\sigma(v)-v$.
\end{proof}

\begin{corollary}\label{fx:cor:H1}
Let $N\geq1$ and let $H$ be a subgroup of $(\Z/N\Z)^\times$ containing $-1$. Suppose that $H=\{\pm1\}$ or $H=(\Z/N\Z)^\times$, so that $X_H(N)$ is $X_1(N)$ or $X_0(N)$, or that $N$ is a prime power. Let $\mathfrak g$ and $\mathrm{Prin}$ be as in \Cref{fx:thm:descent} b). Then $H^1(\mathfrak g,\mathrm{Prin})=0$.
\end{corollary}

\begin{proof}
By \Cref{fx:thm:descent} b), $H^1(\mathfrak g,\mathrm{Prin})\simeq\cC_H(N)(\Q)/C_H(N)$, which is zero by \Cref{thm:B}, by \Cref{thm:A} and by \Cref{co:cor:P}, respectively.
\end{proof}

We use the notation of \Cref{sq:sec:sequence}. By \Cref{ss:curves}, $X_H(N)(\C)=\G_H\backslash\HH^*$, and we identify $\C(X_H(N))$ with the field of the $\G_H$-invariant meromorphic functions on $\HH$ that are meromorphic at the cusps, and similarly for $X_1(N)$. The elements of $\C(X_H(N))^\times$ without zeros and poles on $\HH$, which are the elements without zeros and poles on $Y_H(N)(\C)$, are the \textit{complex units} of $Y_H(N)$. We will use the following fact several times. Let $g$ be a holomorphic function on $\HH$ that is invariant under a subgroup of finite index of $\SL_2(\Z)$, and suppose that $g^n$ is meromorphic at the cusps for some $n\geq1$. Then $g$ is meromorphic at the cusps: near a cusp, $g$ is a holomorphic function of a local parameter $t$ on a punctured disc, and if $g^n$ has order $a$ at $t=0$, then $t^mg$ is bounded near $0$ for every integer $m\geq|a|/n$, so it extends holomorphically.

Let $F$ be a complex unit of $Y_H(N)$. For $\gamma\in\G_H$ we put
$$n_F(\gamma)=\frac1{2\pi i}\int_z^{\gamma z}\frac{F'(t)}{F(t)}\,dt,$$
where $z\in\HH$ and the integral is taken along a path in $\HH$. As $\HH$ is simply connected and $F\circ\gamma=F$, this does not depend on the path nor on $z$, and $n_F(\gamma)\in\Z$, as $e^{2\pi in_F(\gamma)}=F(\gamma z)/F(z)=1$. The integral from $\gamma z$ to $\gamma\gamma'z$ is $2\pi i\,n_F(\gamma')$, so $n_F\colon\G_H\to\Z$ is a homomorphism, and $n_{FG}=n_F+n_G$ for complex units $F$ and $G$. As $|F(\gamma z)|=|F(z)|$, the number $n_F(\gamma)$ is $1/2\pi$ times the change of a continuous argument of $F$ along a path from $z$ to $\gamma z$. If $\gamma$ has finite order, then $n_F(\gamma)=0$, as we may take for $z$ a fixed point of $\gamma$. The image in $Y_H(N)(\C)$ of a path from $z$ to $\gamma z$ is a closed path, whose class in $H_1(Y_H(N)(\C),\Z)$ depends only on $\gamma$, and $n_F(\gamma)$ is the winding number of $F$ along it. Every class arises in this way, as every closed path in $Y_H(N)(\C)$ is homotopic to one that avoids the finitely many elliptic points, and such a path lifts to a path in $\HH$.

\begin{lemma}\label{fx:lem:multiplier}
Let $N\geq1$, let $H$ be a subgroup of $(\Z/N\Z)^\times$ containing $-1$, let $x\in\cE_H(N)$, and let $u$ be a $1$-cocycle of $\bar H$ with values in $U^1(N)$ whose class corresponds to $x$ under the isomorphism of \Cref{sq:thm:a} c). For $\gamma\in\G_H$ write $u_\gamma=u_g$, where $g\in\bar H$ is the class of the upper left entry of $\gamma$. Suppose that
$$u_\gamma=\psi(\gamma)\,\frac W{W\circ\gamma}\qquad\text{for all }\gamma\in\G_H,$$
where $W\colon\HH\to\C^\times$ is a holomorphic function a positive power of which lies in $\C(X_1(N))$, and $\psi$ is a function on $\G_H$. Then $\psi$ is a character of $\G_H$ of finite order, and the following are equivalent.
\begin{enumerate}
\item[a)] $x\in\cC_H(N)(\Q)/C_H(N)$.
\item[b)] There is a complex unit $\beta$ of $Y_1(N)$ with $u_\gamma=\beta/(\beta\circ\gamma)$ for all $\gamma\in\G_H$.
\item[c)] There is a holomorphic function $s\colon\HH\to\C^\times$ with $s\circ\gamma=\psi(\gamma)s$ for all $\gamma\in\G_H$, a positive power of which is a congruence function (\Cref{ss:fields}).
\end{enumerate}
If $\beta$ is as in b), then $s=W/\beta$ is as in c), $s^k\in\C(X_1(N))$ for every $k\geq1$ with $W^k\in\C(X_1(N))$, and $s^d$ is a complex unit of $Y_H(N)$, where $d$ is the order of $\psi$. For $N\geq6$ and an admissible pair $(w,\chi)$ (\Cref{gr:def:admissible}), the class of the cocycle $c_{w,\chi}$ of \Cref{ru:ss:cocycles} corresponds to an element of $\cE_H(N)$ (\Cref{gr:thm:c}), and $c_{w,\chi}$ is of this form, with $W=W_{w\mathbf x}$ and $\psi(\gamma)=(-1)^{\chi(a)}\kappa(\gamma_N)^w$, where $a$ is the upper left entry of $\gamma$.
\end{lemma}

\begin{proof}
Let $\gamma,\gamma'\in\G_H$. The class of $\gamma'\gamma$ in $\bar H$ is the product of the classes of $\gamma$ and $\gamma'$, and $\bar H$ is abelian, so the cocycle identity gives $u_{\gamma'\gamma}=u_\gamma\cdot(u_{\gamma'}\circ\gamma)$, which reads
$$\psi(\gamma'\gamma)\frac W{W\circ\gamma'\gamma}=\psi(\gamma)\frac W{W\circ\gamma}\cdot\psi(\gamma')\frac{W\circ\gamma}{W\circ\gamma'\gamma}.$$
So $\psi$ is a character. Let $W^k\in\C(X_1(N))$. For $\gamma\in\G_1(N)$ we have $u_\gamma=1$ and $W^k\circ\gamma=W^k$, so $\psi(\gamma)^k=1$. As $\G_1(N)$ is a normal subgroup of finite index of $\G_H$, $\psi$ has finite order.

Let $E$ be a $G_\Q$-stable divisor of degree $0$ on $X_H(N)$ whose class in $J_H(N)(\Q)_\tor$ maps to $x$ (\Cref{sq:thm:a} a)). By \Cref{sq:thm:a} c), there is $f\in\cF_1(N)^\times$ such that $\pi^*E-\divv(f)$ is supported on the cusps and $g\mapsto f/(gf)$ is cohomologous to $u$. Multiplying $f$ by an element of $U^1(N)$, we may assume that $f/(f\circ\gamma)=u_\gamma$ for all $\gamma\in\G_H$.

a) implies b). By \Cref{fx:thm:descent} a), there is $h\in\C(X_H(N))^\times$ such that $E$ and $\divv(h)$ have the same restriction to $Y_H(N)_\C$. As functions on $\HH$, $f$ and $h$ both have the restriction of $\pi^*E$ as their divisor on $Y_1(N)(\C)$, so $\beta=f/h$ is a complex unit of $Y_1(N)$. As $h$ is invariant under $\G_H$, $\beta/(\beta\circ\gamma)=f/(f\circ\gamma)=u_\gamma$ for $\gamma\in\G_H$.

b) implies c). Let $s=W/\beta$. It is holomorphic and has no zeros on $\HH$, and the identity $\psi(\gamma)W/(W\circ\gamma)=\beta/(\beta\circ\gamma)$ gives $s\circ\gamma=\psi(\gamma)s$. If $W^k\in\C(X_1(N))$, then $s^k=W^k/\beta^k\in\C(X_1(N))$, so $s^k$ is a congruence function. The function $s^d$ is invariant under $\G_H$, and it is meromorphic at the cusps as $s^{dk}$ is, so it is a complex unit of $Y_H(N)$.

c) implies a). Let $s$ be as in c), with $s^n$ a congruence function, and let $W^k\in\C(X_1(N))$. Put $\beta=W/s$. It is holomorphic and has no zeros on $\HH$, and $\beta/(\beta\circ\gamma)=\psi(\gamma)W/(W\circ\gamma)=u_\gamma$ for $\gamma\in\G_H$. For $\gamma\in\G_1(N)$ the class of $\gamma$ in $\bar H$ is trivial, so $u_\gamma=1$ and $\beta\circ\gamma=\beta$. As $\beta^{kn}=W^{kn}/s^{kn}$ is meromorphic at the cusps, so is $\beta$, and $\beta$ is a complex unit of $Y_1(N)$. The function $h=f/\beta$ satisfies $h\circ\gamma=h$ for $\gamma\in\G_H$, as $f\circ\gamma=f/u_\gamma$ and $\beta\circ\gamma=\beta/u_\gamma$, so $h\in\C(X_H(N))^\times$. As $\beta$ has no zeros and poles on $Y_1(N)(\C)$, the divisor of $h$ on $Y_1(N)(\C)$ is the restriction of $\pi^*E$. As $\pi^*$ is injective on divisors, $E$ and $\divv(h)$ have the same restriction to $Y_H(N)_\C$, and $x\in\cC_H(N)(\Q)/C_H(N)$ by \Cref{fx:thm:descent} a).

For an admissible pair $(w,\chi)$ the cocycle $c_{w,\chi}$ is of the stated form by its definition and \Cref{ru:lem:cocycles} a), and $W_{w\mathbf x}^{12}=W_{12w\mathbf x}\in U^1(N)$ by \Cref{sq:thm:streng}, as $12w\mathbf x\in\Lambda$.
\end{proof}

For the classes of order $3$ the criterion takes a classical form. We put $j_N(z)=j(Nz)$, as in \Cref{ss:curves}, and we use the function $\gamma_2=E_4/\eta^8$ of \Cref{lem:gammas}, which is holomorphic on $\HH$ and satisfies $\gamma_2^3=j$. By \Cref{lem:char3}, $\gamma_2\circ M=\chi_3(M)^{-1}\gamma_2$ for $M\in\SL_2(\Z)$, where $\chi_3$ is the character of $\SL_2(\Z)$ with $\chi_3(T)=e^{2\pi i/3}$. As $\kappa(T)^4=e^{2\pi i/3}$, we have $\chi_3=\kappa^4$ by \Cref{ro:lem:abSL2} a), so $\gamma_2\circ M=\kappa(M)^{-4}\gamma_2$ for $M\in\SL_2(\Z)$.

\begin{corollary}\label{fx:cor:cube}
Let $N\geq6$ and let $H$ be a subgroup of $(\Z/N\Z)^\times$ containing $-1$ with $Z_3=\emptyset$. Then the class of $c_{4,0}$ lies in the kernel of the map $\mathrm{ev}$ of \Cref{sq:thm:a}, and the corresponding element $x_j$ of $\cE_H(N)$ lies in $\cC_H(N)(\Q)/C_H(N)$ if and only if $j_N=Ub^3$ with $U$ a complex unit of $Y_H(N)$ and $b\in\C(X_H(N))^\times$. The same holds with $j$ in place of $j_N$. If $c=1$, then $x_j$ generates the $3$-primary part of $\cE_H(N)$, which is cyclic of order $3$.
\end{corollary}

\begin{proof}
The pair $(4,0)$ satisfies the conditions of \Cref{ru:lem:evaluation}, as $4$ and $4/2$ are even and $Z_3=\emptyset$, so the class of $c_{4,0}$ lies in the kernel of $\mathrm{ev}$. By \Cref{fx:lem:multiplier}, applied to $c_{4,0}$, we have $x_j\in\cC_H(N)(\Q)/C_H(N)$ if and only if there is a holomorphic function $s\colon\HH\to\C^\times$ with $s\circ\gamma=\kappa(\gamma_N)^4s$ for $\gamma\in\G_H$, a positive power of which is a congruence function. Let $G(z)=\gamma_2(Nz)$. As $N\gamma z=\gamma_N(Nz)$, we have $G\circ\gamma=\kappa(\gamma_N)^{-4}G$ for $\gamma\in\G_0(N)$, and $G^3=j_N$.

If $j_N=Ub^3$ as in the statement, let $s=b/G$. Then $s^3=1/U$ is holomorphic and has no zeros on $\HH$, hence so has $s$, and $s\circ\gamma=\kappa(\gamma_N)^4s$ for $\gamma\in\G_H$. As $s^3$ is a congruence function, $x_j\in\cC_H(N)(\Q)/C_H(N)$. Conversely, let $s$ be as above, with $s^n$ a congruence function. Then $b=sG$ is holomorphic on $\HH$ and invariant under $\G_H$, and $b^{3n}=s^{3n}j_N^n$ is meromorphic at the cusps, so $b\in\C(X_H(N))^\times$. The function $U=s^{-3}$ is invariant under $\G_H$, as the values of $\kappa$ are $12$-th roots of unity, it has no zeros and poles on $\HH$, and $U^n=(s^n)^{-3}$ is meromorphic at the cusps, so $U$ is a complex unit of $Y_H(N)$. Finally $Ub^3=G^3=j_N$.

The matrix $w_N=\mat0{-1}N0$ normalizes $\G_H$, as $w_N\mat ab{Nc}dw_N^{-1}=\mat d{-c}{-Nb}a$, and it maps cusps to cusps. So $z\mapsto w_Nz$ induces an automorphism of $X_H(N)_\C$ that preserves the set of cusps, and $j\circ w_N=j_N$. This gives the statement for $j$. If $c=1$, then the label of $(4,0)$ is $((0,0)+R,1)$ by \Cref{ru:prop:labels}, and as $\mathcal N$ is killed by $4$, the $3$-primary part of $(\mathcal N/R)\times\Z/3\Z$ is the factor $\Z/3\Z$, which is generated by this label.
\end{proof}

\begin{lemma}\label{fx:lem:winding}
Let $N\geq1$, let $H$ be a subgroup of $(\Z/N\Z)^\times$ containing $-1$, let $x\in\cE_H(N)$, and let $u$ be a $1$-cocycle of $\bar H$ with values in $U^1(N)$ whose class corresponds to $x$ under the isomorphism of \Cref{sq:thm:a} c). Suppose that $u_\gamma=\psi(\gamma)W/(W\circ\gamma)$ for all $\gamma\in\G_H$, where $u_\gamma$ is as in \Cref{fx:lem:multiplier}, $W\colon\HH\to\C^\times$ is a holomorphic function a positive power of which lies in $\C(X_1(N))$, and $\psi$ is a function on $\G_H$. Then $\psi$ is a character of finite order (\Cref{fx:lem:multiplier}). Let $d$ be its order, and let $\lambda_\psi\colon\G_H\to\Z/d\Z$ be the homomorphism with $\psi(\gamma)=e^{2\pi i\lambda_\psi(\gamma)/d}$.
\begin{enumerate}
\item[a)] We have $x\in\cC_H(N)(\Q)/C_H(N)$ if and only if there is a complex unit $U$ of $Y_H(N)$ with $n_U(\gamma)\equiv\lambda_\psi(\gamma)\pmod d$ for all $\gamma\in\G_H$.
\item[b)] Let $U_1,\dots,U_r$ be complex units of $Y_H(N)$ whose divisors span $\Div^0_c\otimes\Q$, let $\gamma_1,\dots,\gamma_t\in\G_H$, let $\ell^k$ be a prime power dividing $d$, and let $\Phi\colon(\Z/\ell^k\Z)^t\to\Z/\ell^k\Z$ be a homomorphism. Suppose that $\Phi$ vanishes at the reduction modulo $\ell^k$ of every $v\in\Z^t$ that has a positive multiple in the group generated by the vectors $(n_{U_i}(\gamma_1),\dots,n_{U_i}(\gamma_t))$, $1\leq i\leq r$, and that $\Phi$ does not vanish at the reduction modulo $\ell^k$ of $(\lambda_\psi(\gamma_1),\dots,\lambda_\psi(\gamma_t))$. Then $x\notin\cC_H(N)(\Q)/C_H(N)$. In particular, $x\notin\cC_H(N)(\Q)/C_H(N)$ if there is $\gamma\in\G_H$ with $\psi(\gamma)\neq1$ and $n_{U_i}(\gamma)=0$ for $1\leq i\leq r$.
\item[c)] For $v\in\Div^0_c$ choose $m\geq1$ and $f\in\Qbar(X_H(N))^\times$ with $\divv(f)=mv$ (\Cref{thm:MD}), and put $\varpi(v)=n_f/m\colon\G_H\to\Q$. Then $\varpi(v)$ does not depend on the choices, $\varpi$ is a homomorphism, and $v\in\mathrm{Prin}$ if and only if $\varpi(v)$ takes integral values.
\end{enumerate}
\end{lemma}

\begin{proof}
a) Suppose that $x\in\cC_H(N)(\Q)/C_H(N)$. By \Cref{fx:lem:multiplier} there is $s$ as in c) of that lemma such that $U=s^d$ is a complex unit of $Y_H(N)$. For $\gamma\in\G_H$ the exponential of the integral of $s'/s$ from $z$ to $\gamma z$ is $s(\gamma z)/s(z)=\psi(\gamma)$, so this integral lies in $2\pi i(\lambda/d+\Z)$, where $\lambda$ is an integer representing $\lambda_\psi(\gamma)$. As $U'/U=ds'/s$, we obtain $n_U(\gamma)\equiv\lambda\pmod d$. Conversely, let $U$ be as in a). As $\HH$ is simply connected and $U$ is holomorphic and has no zeros on $\HH$, there is a holomorphic function $s$ on $\HH$ with $s^d=U$. For $\gamma\in\G_H$ we have $s'/s=U'/(dU)$, so $s(\gamma z)/s(z)=e^{2\pi in_U(\gamma)/d}=e^{2\pi i\lambda_\psi(\gamma)/d}=\psi(\gamma)$. As $s^d=U$ is invariant under $\G_H$, which contains $\G(N)$, it is a congruence function, and $x\in\cC_H(N)(\Q)/C_H(N)$ by \Cref{fx:lem:multiplier}.

b) Let $U$ be a complex unit of $Y_H(N)$. Its divisor lies in $\Div^0_c$, so there are $m\geq1$ and integers $a_i$ with $m\divv(U)=\sum_ia_i\divv(U_i)$. Then $U^m/\prod_iU_i^{a_i}$ has no zeros and poles on $X_H(N)(\C)$, so it is a constant, and $mn_U=\sum_ia_in_{U_i}$. Hence $\Phi$ vanishes at the reduction of $(n_U(\gamma_1),\dots,n_U(\gamma_t))$. If $x\in\cC_H(N)(\Q)/C_H(N)$, we may take $U$ as in a), and as $\ell^k\mid d$ this reduction is that of $(\lambda_\psi(\gamma_1),\dots,\lambda_\psi(\gamma_t))$, which is a contradiction. For the last statement, let $\ell^k$ be a prime power dividing $d$ with $\lambda_\psi(\gamma)\not\equiv0\pmod{\ell^k}$, which exists as $\lambda_\psi(\gamma)\neq0$, and take $t=1$, $\gamma_1=\gamma$ and $\Phi$ the identity. An integer $v$ with a positive multiple equal to $0$ is $0$, so the hypotheses hold.

c) If also $m'v=\divv(f')$, then $f^{m'}/f'^m$ is a constant, so $m'n_f=mn_{f'}$, and $\varpi(v)$ does not depend on the choices. If $mv=\divv(f)$ and $mv'=\divv(f')$, then $m(v+v')=\divv(ff')$, so $\varpi$ is a homomorphism. If $v\in\mathrm{Prin}$, we may take $m=1$, and $\varpi(v)=n_f$ takes integral values. Conversely, suppose that $n_f(\gamma)\in m\Z$ for all $\gamma\in\G_H$. As in a), there is a holomorphic function $g$ on $\HH$ with $g^m=f$, and $g(\gamma z)/g(z)=e^{2\pi in_f(\gamma)/m}=1$ for $\gamma\in\G_H$. So $g$ is invariant under $\G_H$, and it is meromorphic at the cusps as $g^m=f$ is. Hence $g\in\C(X_H(N))^\times$, and $m\divv(g)=mv$, so $v=\divv(g)$ is principal on $X_H(N)_\C$. As $v$ is defined over $\Qbar$ and $J_H(N)(\Qbar)\to J_H(N)(\C)$ is injective, $v\in\mathrm{Prin}$.
\end{proof}

Note that $n_F(\gamma)$, and hence $\varpi(v)(\gamma)$, depends only on the class in $H_1(Y_H(N)(\C),\Z)$ attached to $\gamma$, and that every class arises. So in c) it suffices to check that $\varpi(v)$ takes integral values at elements of $\G_H$ whose classes generate $H_1(Y_H(N)(\C),\Z)$.

\subsection{Siegel products and the levels up to \texorpdfstring{$400$}{400}}\label{fx:ss:pairs}

For $\mathbf a=(a_1,a_2)\in\Q^2\setminus\Z^2$ with $0\leq a_1<1$, the \textit{Siegel function} $g_{\mathbf a}$ is the holomorphic function on $\HH$ given by
$$g_{\mathbf a}(z)=-e^{\pi iB_2(a_1)z}e^{\pi ia_2(a_1-1)}(1-q_{\mathbf a})\prod_{n\geq1}(1-q^nq_{\mathbf a})(1-q^nq_{\mathbf a}^{-1}),\qquad q_{\mathbf a}=e^{2\pi i(a_1z+a_2)},$$
where $B_2(t)=t^2-t+\frac16$ \cite[Chapter 2, Section 1]{KubertLang}. It has no zeros on $\HH$, as $|q^nq_{\mathbf a}|<1$ for $n\geq1$, and for $n=0$ if $a_1>0$, while $q_{\mathbf a}\neq1$ if $a_1=0$, and $|q^nq_{\mathbf a}^{-1}|<1$ for $n\geq1$. If $Na_1\in\Z$ for an integer $N\geq1$, then $g_{\mathbf a}$ is $e^{\pi iB_2(a_1)z}$ times a power series in $q^{1/N}$ with nonzero constant term.

Let $N\geq2$ and let $H$ be a subgroup of $(\Z/N\Z)^\times$ containing $-1$. For a nonzero row $r=(a,b)\in(\Z/N\Z)^2$ we put $g_r=g_{(\tilde a/N,\tilde b/N)}$, where $\tilde a\in\{0,\dots,N-1\}$ and $\tilde b\in\Z$ lift $a$ and $b$. Replacing $\tilde b$ by $\tilde b+N$ multiplies $g_r$ by $e^{\pi i(\tilde a/N-1)}$, a root of unity of order dividing $2N$. For $A\in\SL_2(\Z)$, $g_r\circ A$ is a root of unity of order dividing $12N$ times $g_{rA}$, where $rA$ is the product of the row $r$ and the reduction of $A$ \cite[Chapter 2, Section 1]{KubertLang}. The group $\G_H$ acts on the set of the nonzero rows by right multiplication, and for an orbit $O$ we put
$$U_O=\prod_{r\in O}g_r^{12N^2}.$$
This does not depend on the lifts, and $U_O\circ\gamma=U_O$ for $\gamma\in\G_H$, as $r\mapsto r\gamma$ permutes $O$. For $A\in\SL_2(\Z)$, the function $U_O\circ A$ is a constant times $q^{e_O(A)}$ times a power series in $q^{1/N}$ with constant term $1$, where
$$e_O(A)=6N^2\sum_{r\in O}B_2(\tilde a_{rA}/N),$$
and $\tilde a_{rA}\in\{0,\dots,N-1\}$ is the first entry of $rA$. So $U_O$ is a complex unit of $Y_H(N)$, and its order at the cusp $A\infty$ of $X_H(N)$ is $he_O(A)$, where $h$ is the width of this cusp.

The divisors of the $U_O$ span $\Div^0_c\otimes\Q$. Indeed, the functions $g_r^{12N}$, $r\neq0$, are invariant under $\G(N)$, and by \cite[Chapter 2, Theorem 3.1]{KubertLang} (see also \cite[Proposition 4.3]{BiluParent}) their divisors span the $\Q$-vector space of the divisors of degree $0$ on $\G(N)\backslash\HH^*$ supported on the cusps. Let $v\in\Div^0_c$, and write its pull-back $v'$ along the quotient map $\G(N)\backslash\HH^*\to\G_H\backslash\HH^*=X_H(N)(\C)$ as $\sum_rc_r\divv(g_r^{12N})$ with $c_r\in\Q$. As $v'$ is invariant under $\G_H$, and $g_r^{12N}\circ\gamma=g_{r\gamma}^{12N}$ for $\gamma\in\G_H$, averaging over $\G_H/\G(N)$ shows that $v'$ is a rational linear combination of the divisors of the functions $\prod_{r\in O}g_r^{12N}$, which are $1/N$ times the pull-backs of the divisors of the $U_O$. As pull-back is injective on divisors, $v$ is a rational linear combination of the divisors of the $U_O$. For the corresponding statement for norms of the functions $g_r^{12N}$, see \cite[Proposition 4.5 (v)]{BiluParent}.

\begin{lemma}\label{fx:lem:siegel}
Let $N\geq2$, let $H$ be a subgroup of $(\Z/N\Z)^\times$ containing $-1$, let $O$ be an orbit of $\G_H$ on the nonzero rows in $(\Z/N\Z)^2$, and let $\gamma\in\G_H$. Write $\gamma=\pm X_1\cdots X_t$ with $X_j\in\{S,T,T^{-1}\}$. For $r\in O$ and $1\leq j\leq t$ let $a_j,b_j\in\{0,\dots,N-1\}$ be the entries of the row $rX_1\cdots X_{j-1}$, and put
$$\delta_j(r)=\begin{cases}\pm\frac12B_2(a_j/N)&\text{if }X_j=T^{\pm1},\\[2pt]-\bigl(\frac{a_j}N-\frac12\bigr)\bigl(\frac{b_j}N-\frac12\bigr)&\text{if }X_j=S\text{ and }a_jb_j\neq0,\\[2pt]0&\text{if }X_j=S\text{ and }a_jb_j=0.\end{cases}$$
Then
$$n_{U_O}(\gamma)=12N^2\sum_{r\in O}\sum_{j=1}^t\delta_j(r).$$
\end{lemma}

\begin{proof}
Let $y>1$, put $z_0=iy$ and $z_j=X_1\cdots X_jz_0$ for $1\leq j\leq t$. Then $z_t=\gamma z_0$, and we join $z_{j-1}$ to $z_j$ by the image under $X_1\cdots X_{j-1}$ of the horizontal segment from $iy$ to $iy\pm1$ if $X_j=T^{\pm1}$, and of the segment of the imaginary axis from $iy$ to $i/y$ if $X_j=S$. By the definition of $n_{U_O}$, $n_{U_O}(\gamma)$ is $12N^2/2\pi$ times the sum over $r\in O$ of the changes of continuous arguments of the $g_r$ along this path. As $g_r\circ X_1\cdots X_{j-1}$ is a constant times $g_{r_j}$, with $r_j=rX_1\cdots X_{j-1}$, the change of argument of $g_r$ along the $j$-th piece is the change of argument of $g_{r_j}$ along the segment. Along the horizontal segment, $g_{r_j}$ is $e^{\pi iB_2(a_j/N)z}$ times a function that converges uniformly to a nonzero constant as $y\to\infty$, so $1/2\pi$ times its change of argument tends to $\pm\frac12B_2(a_j/N)$. Along the imaginary axis, $1/2\pi$ times the change of argument of $g_{r_j}$ from $iy$ to $i/y$ tends to $-\frac1{2\pi}\int_0^{i\infty}d\arg g_{r_j}$, which is $\delta_j(r)$ \cite[Lemma 5 and (6)]{BrunSiegel}. As $n_{U_O}(\gamma)$ does not depend on $y$, it is the limit of the sum, which proves the lemma.
\end{proof}

By \Cref{ru:thm:b} we \gitlink{verification/j1n/rule/CHECKS/verify.py}{compute} that among the $4446$ pairs $(N,H)$ with $N\leq400$, the group $\cE_H(N)$ is zero at $4379$, isomorphic to $\Z/2\Z$ at $41$ and to $\Z/3\Z$ at $26$. Among these $67$ pairs are $(80;3,13)$ and $(133;4)$, and at the pairs $(697;3)$, $(949;33)$ and $(1040;83,187,203)$ the group $\cE_H(N)$ is isomorphic to $\Z/4\Z$, $\Z/6\Z$ and $\Z/2\Z\times\Z/2\Z$. These five pairs are pairs at which the groups $\Z/2\Z$, $\Z/3\Z$, $\Z/4\Z$, $\Z/6\Z$ and $\Z/2\Z\times\Z/2\Z$ occur at their least levels (\Cref{co:prop:groups}).

\begin{proposition}\label{fx:prop:pairs}
\begin{enumerate}
\item[a)] Let $N\leq400$ and let $H$ be a subgroup of $(\Z/N\Z)^\times$ containing $-1$. Then $\cC_H(N)(\Q)=C_H(N)$.
\item[b)] We have $\cC_H(N)(\Q)=C_H(N)$ at the pairs $(697;3)$, $(949;33)$ and $(1040;83,187,203)$.
\end{enumerate}
\end{proposition}

\begin{proof}
a) As $\cC_H(N)(\Q)/C_H(N)$ is a subgroup of $\cE_H(N)$, it suffices to show that the nonzero elements $x$ of the groups $\cE_H(N)$ at the $67$ pairs do not lie in it. There are $93$ of them. By \Cref{sq:prop:presentation} a) and \eqref{ru:eq:law}, every such $x$ is represented by a $1$-cocycle of the form $u_\gamma=\psi(\gamma)W_v/(W_v\circ\gamma)$ with $v\in\Pi$, and $W_v^{12N}=W_{12Nv}\in U^1(N)$ by \Cref{sq:thm:streng}, so \Cref{fx:lem:winding} applies with $W=W_v$. The divisors of the units $U_O$ span $\Div^0_c\otimes\Q$, as shown before \Cref{fx:lem:siegel}, and at each of the $67$ pairs we also \gitlink{verification/j1n/excess/CHECKS/loops/winding_survey.py}{check} this with their orders at the cusps. For $\gamma_1,\dots,\gamma_t$ we take the elements of $\G_H$ given by the fundamental cycles of a spanning tree of the reduced Schreier graph of $\G_H$ for the generators $S$ and $ST$ of $\SL_2(\Z)$, in which each cycle of $S$ or of $ST$ on the cosets of $\G_H$ is replaced by a path, and we \gitlink{verification/j1n/excess/CHECKS/loops/winding_survey.py}{compute} the windings $n_{U_O}(\gamma_j)$ with \Cref{fx:lem:siegel} and the values $\lambda_\psi(\gamma_j)$. The program records the exponent of $\psi^{-1}$, that is, $-\lambda_\psi(\gamma_j)$. This does not affect the test of \Cref{fx:lem:winding} b), as $\Phi$ vanishes at a vector if and only if it vanishes at its negative. For each of the $93$ elements $x$ we find a prime power $\ell^k\in\{2,3,4\}$ dividing the order of $\psi$ and a homomorphism $\Phi$ as in \Cref{fx:lem:winding} b). So $x\notin\cC_H(N)(\Q)/C_H(N)$.

b) At these pairs $\cE_H(N)$ is $\Z/4\Z$, $\Z/6\Z$ and $\Z/2\Z\times\Z/2\Z$, so it suffices to show that the $2$-primary parts of $\cC_H(N)(\Q)$ and $C_H(N)$ have the same order, and also the $3$-primary parts at $(949;33)$. For each of the three pairs we \gitlink{verification/j1n/excess/CHECKS/principal.py}{compute} (with the option \texttt{-{}-extended}) the windings of the units $U_O$, with the contributions of \Cref{fx:lem:siegel}, along closed paths in $Y_H(N)(\C)$ whose classes form a basis of $H_1(Y_H(N)(\C),\Z)$. These paths are cycles of the graph dual to the triangulation of $X_H(N)(\C)$ given by the Farey tessellation. To pass to this graph, the program multiplies the contributions of \Cref{fx:lem:siegel} by $3$ and changes them by a coboundary, so that they vanish on the edges given by the element $ST^{-1}$ of order $3$ of $\PSL_2(\Z)$. This multiplies the windings along closed paths by $3$. We obtain the divisors of the $U_O$ from the same windings, as the winding number of a complex unit along a small loop around a cusp is its order at that cusp, so the factor $3$ also occurs in these orders, and it cancels when we express the windings in terms of the divisors. The divisors of the $U_O$ span $\Div^0_c\otimes\Q$ (see before \Cref{fx:lem:siegel}), so this gives the map $\varpi$ of \Cref{fx:lem:winding} c), hence the lattice $\mathrm{Prin}$ and the group $\cC_H(N)=\Div^0_c/\mathrm{Prin}$. As a check, we also verify that the result is equivariant for a Hecke operator. With the action of $\mathfrak g=\Gal(k_N/\Q)$ on the cusps (\Cref{lem:cusps} c)) we compute the orders of the $2$-primary parts, and at $(949;33)$ also of the $3$-primary parts, of $\cC_H(N)^{\mathfrak g}=\cC_H(N)(\Q)$ (\Cref{fx:thm:descent} b)) and of $C_H(N)$, and find that they are equal.
\end{proof}

The program of b) gives $\cC_H(N)(\Q)=C_H(N)$ at the $67$ pairs of a) as well, which is a second proof of a).

\begin{remark}\label{fx:rem:eighty}
At the pairs of \Cref{fx:prop:pairs} with $\cE_H(N)\neq0$, the points of $J_H(N)(\Q)_\tor$ outside $C_H(N)$ lie outside the cuspidal group. The least level with $\cE_H(N)\neq0$ is $80$, at the pair $(80;3,13)$ (\Cref{co:prop:groups}). So the expectation that the rational torsion of a modular Jacobian is cuspidal \cite[Section 4.6]{DEHMZ} (their Conjecture 4.15 concerns only $J_1(N)$) does not extend to the curves $X_H(N)$, already at level $80$, and the question of Lupoian \cite[Section 1]{Lup}, whether $\cC_H(N)$ is the whole torsion subgroup of $J_H(N)$ over the field of definition of the cusps, has a negative answer.

We describe such a point at $(80;3,13)$. Let $H=\langle-1,3,13\rangle\subseteq(\Z/80\Z)^\times$, a group of order $16$, and let $\chi\in L$ be the character with kernel $H_\chi=\langle-1,3\rangle$. Then $\chi(41)=1$, as $41=-3\cdot13$. As $4\mid80$, we have $Z_2=\emptyset$, so \Cref{gr:prop:signs} applies to $\chi$. Let $P=[\alpha,\nu]$ be a cusp of $X_1(80)$ and $d_P=\gcd(\nu,80)$ (\Cref{gr:ss:relations}). Comparing the coordinates modulo $80/d_P$ and modulo $d_P$ in \Cref{lem:cusps} a), b), we see that $\diamondop u_*P=P$ if and only if $u\equiv\pm1\pmod{\lcm(d_P,80/d_P)}$. As $21$ and $61$ do not lie in $H$, the stabilizer of $P$ in $\bar H$ is generated by the class of $41$ if $d_P\in\{2,4,8,10,20,40\}$, and it is trivial otherwise. So $B_\chi$ is the sum of the cusps $\pi(P)$ with $d_P\in\{2,4,8,10,20,40\}$ (\Cref{gr:lem:cusps} b)). For each of these six values the curve $X_1(80)$ has $8$ cusps $P$ with this $d_P$ (\Cref{lem:cusps} a)), and $|\bar H|/2=4$ of them lie above each of their images, so $B_\chi$ is the sum of $12$ cusps. Let $\phi\in\Q(X_H(80))^\times$ be such that $\Q(X_{H_\chi}(80))=\Q(X_H(80))(\sqrt\phi)$. By \Cref{gr:prop:signs} a), b), $\divv(\phi)=2D_0+B_\chi$ for a $G_\Q$-stable divisor $D_0$ of degree $-6$, and the point $x_0=[D_0+6\infty]$ of $J_H(80)(\Q)$ satisfies $2x_0=[12\infty-B_\chi]$. So $x_0$ is a rational half of an explicit cuspidal class.

In \Cref{ru:def:rule} we have $\mathcal I=\{2,4,8,5\}$, and $t_2=t_4=1$ and $t_8=t_5=2$, as the image of $H$ in $(\Z/8\Z)^\times$ is the whole group and $3$ generates $(\Z/5\Z)^\times$. As $41\equiv1$ modulo $8$ and modulo $5$, and $41^2\equiv1\pmod{16}$, the characters $\theta_2$, $\theta_4$, $\theta_8$ and $\theta_5$ vanish at $41$. Hence $\chi\notin\Theta$, so $(0,\chi)\notin R$, as $\Theta$ is the image of $R$ under the projection $\mathrm{pr}$ of \Cref{ru:lem:count}. By \Cref{gr:prop:signs} b), $x_0$ is a lift of $(0,\chi)$, so its image in $\cE_H(80)\simeq\Z/2\Z$ (\Cref{co:prop:groups} c)) is the generator (\Cref{gr:thm:c} a)), and $x_0\notin C_H(80)$. As $\cC_H(80)(\Q)=C_H(80)$ (\Cref{fx:prop:pairs} a)), $x_0$ is not the class of a divisor supported on the cusps, even over $\Qbar$.

By \Cref{ru:thm:b} b) and \Cref{co:prop:groups} c), $\Theta$ has index $2$ in $L$, so every $\chi'\in L\setminus\Theta$ lies in $\chi+\Theta$ and takes the value $1$ at $41$. Hence for every such $\chi'$ with $\chi'(-1)=0$ the double cover $X_{H_{\chi'}}(80)\to X_H(80)$ is ramified at cusps (\Cref{gr:prop:signs} a)). By \Cref{gr:prop:signs} c), some lift of $(0,\chi)$ has order $2$ if and only if $[B_\chi-12\infty]\in2C_H(80)$, and by \Cref{co:prop:extensions} this does not hold: no point of $J_H(80)(\Q)_\tor$ outside $C_H(80)$ has order $2$. At level $195$, in contrast, the double cover in \Cref{in:prop:example} is unramified (\Cref{in:lem:etale}), and the point of \Cref{in:prop:example} outside the cuspidal group has order $2$.
\end{remark}

\begin{remark}\label{fx:rem:families}
Families of pairs with $\cC_H(N)(\Q)=C_H(N)$ are given in \Cref{fx:sec:families}. By \Cref{fx:thm:two}, the $2$-primary part of $\cC_H(N)(\Q)/C_H(N)$ is zero if $4\nmid N$ and $N$ has at most two odd prime factors, and its $3$-primary part is zero if $N$ has at most two prime divisors different from $3$. \Cref{fx:thm:several} gives a criterion for the $3$-primary part at the levels prime to $3$. These results cover the pairs $(697;3)$ and $(949;33)$ of \Cref{fx:prop:pairs} b), and the pair $(7081;44)$, at which $\cE_H(N)\simeq\Z/12\Z$ and which realizes the least level $7081=73\cdot97$ of $\Z/12\Z$ (\Cref{co:prop:groups} b)).
\end{remark}

\subsection{Level \texorpdfstring{$195$}{195}}\label{co:ss:195}

Let $N=195=3\cdot5\cdot13$. We write the elements of $(\Z/195\Z)^\times$ by their residues modulo $3$, $5$ and $13$, and we let $H$, $H'$, $H_1$ and $H_2$ be the groups of the pairs $(195;8,14)$, $(195;8)$, $(195;14,64)$ and $(195;64)$. The element $8=(-1,3,8)$ has order $4$, and $-1$, $14=(-1,-1,1)$ and $8^2=64=(1,-1,-1)$ are independent involutions. So $H\simeq\Z/2\Z\times\Z/4\Z\times\Z/2\Z$ has order $16$, $H'$ and $H_1$ have order $8$, and $H_2=H'\cap H_1$ has order $4$. The pairs $(195;187,181)$ and $(195;8,47)$, under which this pair appears in some of the recorded outputs, are equal to $(195;8,14)$, as $187=-8$, $181=-14$ and $47=-8^3\cdot14$. A character of $H$ is determined by its values at $-1$, $8$ and $14$. Let $\chi$ and $\chi_1$ be the characters of $H$ with kernels $H'$ and $H_1$. They take the values $0,0,1$ and $0,1,0$ at $-1,8,14$. Let $\chi'$ be the character of $H_1$ with kernel $H_2$, which takes the values $0,0,1$ at $-1,64,14$.

\begin{lemma}\label{in:lem:etale}
Let $H_0$ be a subgroup of $(\Z/195\Z)^\times$ containing $-1$. Then $Z_2=Z_3=\emptyset$ for $H_0$, the only $a\in H_0$ with $(a-1)^2\equiv0\pmod{195}$ is $a=1$, and the quotient map $X_1(195)\to X_{H_0}(195)$ is \'etale of degree $|H_0|/2$. The curve $X_{H_0}(195)$ has genus $1+2304/|H_0|$ and $768/|H_0|$ cusps. In particular $X_H(195)$ has genus $145$ and $48$ cusps, and $X_{H'}(195)$ and $X_{H_1}(195)$ have genus $289$.
\end{lemma}

\begin{proof}
The congruence $a^2+1\equiv0$ has no solution modulo $3$, and $a^2+a+1\equiv0$ has none modulo $5$, as $-3$ is not a square modulo $5$. As $195$ is squarefree, $(a-1)^2\equiv0\pmod{195}$ implies $a\equiv1$. By \Cref{sq:lem:ramification} b), c), the group $\bar H_0$ acts on $X_1(195)(\C)$ without fixed points, so the quotient map has degree $|\bar H_0|=|H_0|/2$ and is \'etale by \Cref{sq:lem:descent} a). As $\SL_2(\Z)\to\SL_2(\Z/195\Z)$ is surjective and the image of $\G_1(195)$ has $195$ elements, the group $\pm\G_1(195)$ has index $|\SL_2(\Z/195\Z)|/390=16128$ in $\SL_2(\Z)$. It has no elliptic points (\Cref{ss:curves}), and by \Cref{lem:cusps} a) the curve $X_1(195)$ has $\frac12\sum_{\delta\mid195}\varphi(\delta)\varphi(195/\delta)=384$ cusps. So $X_1(195)$ has genus $1+16128/12-384/2=1153$ \cite[Theorem 3.1.1]{DS}, and the Riemann-Hurwitz formula gives the genus of $X_{H_0}(195)$. As the quotient map is unramified at the cusps, $X_{H_0}(195)$ has $384/|\bar H_0|$ cusps.
\end{proof}

The following lemma refines \Cref{ru:lem:kernel}.

\begin{lemma}\label{in:lem:kernel}
Let $N\geq6$, let $H_0\subseteq H''$ be subgroups of $(\Z/N\Z)^\times$ containing $-1$, and let $K_0$ be the kernel of the pull-back $J_{H''}(N)(\Q)\to J_{H_0}(N)(\Q)$. For $y\in K_0$ let $E$ be a $G_\Q$-stable divisor of degree $0$ on $X_{H''}(N)$ with class $y$, and $f\in\cF_1(N)^\times$ with $\pi^*E=\divv(f)$, where $\pi\colon X_1(N)\to X_{H''}(N)$. Then $f/(gf)=(-1)^{\chi_y(g)}$ for $g\in\bar H''$, with a character $\chi_y$ of $H''$ that depends only on $y$, and the class of $y$ in $\cE_{H''}(N)$ is the class of $c_{0,\chi_y}$. The map $y\mapsto\chi_y$ is an isomorphism from $K_0$ onto the group of the characters of $H''$ that vanish on $H_0$, on $Z_2$ and on the $a\in H''$ with $(a-1)^2\equiv0\pmod N$. In particular $K_0\subseteq J_{H''}(N)(\Q)_\tor$ is killed by $2$.
\end{lemma}

\begin{proof}
Let $\pi_0\colon X_1(N)\to X_{H_0}(N)$ and $\pi'\colon X_{H_0}(N)\to X_{H''}(N)$ be the quotient maps, so $\pi=\pi'\circ\pi_0$. As the pull-back to $J_1(N)$ factors through $J_{H_0}(N)$, $K_0$ lies in the kernel of $J_{H''}(N)(\Q)\to J_1(N)(\Q)$, so all the statements, except the description of the image of $K_0$, follow from \Cref{ru:lem:kernel} a), applied to $H''$. Let $y$ be in that kernel, with $E$, $f$ and $\chi_y$ as in \Cref{ru:lem:kernel} a). As $\pi_0^*(\pi'^*E)=\divv(f)$, \Cref{sq:lem:descent} c), applied to $X_1(N)$ and $\bar H_0$ as in the proof of \Cref{ru:lem:kernel} a), shows that $\pi'^*y=0$ if and only if $\chi_y$ vanishes on $H_0$. So $y\mapsto\chi_y$ maps $K_0$ onto the group of the characters of $H''$ that vanish on $H_0$ and on the stabilizers in $\bar H''$ of the points of $X_1(N)(\Qbar)$. By \Cref{ru:lem:kernel} b), a character that vanishes on $H_0$, hence at $-1$, vanishes on these stabilizers if and only if it vanishes on $Z_2$ and on the $a\in H''$ with $(a-1)^2\equiv0\pmod N$.
\end{proof}

By \Cref{in:lem:etale,in:lem:kernel}, the kernel of $J_H(195)(\Q)\to J_{H'}(195)(\Q)$ consists of $0$ and a point $P$ of order $2$ with $\chi_P=\chi$, and the kernel of the pull-back $\pi_1^*\colon J_H(195)(\Q)\to J_{H_1}(195)(\Q)$ along the quotient map $\pi_1\colon X_{H_1}(195)\to X_H(195)$ consists of $0$ and a point $P_1$ of order $2$ with $\chi_{P_1}=\chi_1$. The point $P$ has the following explicit description, which is the case $B_\chi=0$ of \Cref{gr:prop:signs}. Let $\phi\in\Q(X_H(195))^\times$ be such that $\Q(X_{H'}(195))=\Q(X_H(195))(\sqrt\phi)$. As the cover $X_{H'}(195)\to X_H(195)$ is unramified, $\divv(\phi)=2D_0$ for a $G_\Q$-stable divisor $D_0$ of degree $0$ on $X_H(195)$. The pull-back of $D_0$ to $X_{H'}(195)$ is the divisor of $\sqrt\phi$, and $g(\sqrt\phi)=(-1)^{\chi(g)}\sqrt\phi$ for $g\in\bar H$, so $P$ is the class of $D_0$ by \Cref{in:lem:kernel}.

\begin{proposition}\label{co:prop:complement}
Let $H$, $H'$ and $H_1$ be the groups of the pairs $(195;8,14)$, $(195;8)$ and $(195;14,64)$, and let $P$ and $P_1$ be the nonzero elements of the kernels of the pull-backs from $J_H(195)(\Q)$ to $J_{H'}(195)(\Q)$ and to $J_{H_1}(195)(\Q)$. Then $\cE_H(195)\simeq\Z/2\Z$, generated by the class of $P$, and
$$J_H(195)(\Q)_\tor=C_H(195)\oplus\langle P\rangle.$$
The point $P_1$ lies in $C_H(195)$.
\end{proposition}

\begin{proof}
We use \Cref{ru:def:rule}. As $195$ is odd, $\mathcal I=\{3,5,13\}$. The images of $H$ in $(\Z/3\Z)^\times$, $(\Z/5\Z)^\times$ and $(\Z/13\Z)^\times$ are $\{\pm1\}$, $(\Z/5\Z)^\times$ and $\{\pm1,\pm8\}$, so $t_3=1$ and $t_5=t_{13}=2$. The elements $-1$, $8$ and $14$ are congruent to $-1$ modulo $3$, so $\theta_3$ takes the value $1$ at each of them. As $8^2\equiv-1$ modulo $5$ and modulo $13$, while $(-1)^2=1$ and $14^2=196\equiv1$ modulo $195$, we have $\theta_5=\theta_{13}=\chi_1$. So $R$ is generated by $(1,\theta_3)$ and $(2,\chi_1)$, and $\Theta$ is spanned by $\theta_3$ and $\chi_1$, which take the values $1,1,1$ and $0,1,0$ at $-1,8,14$, while $L$ has dimension $3$, as $H/H^2$ has order $8$. By \Cref{in:lem:etale}, $Z_2=\emptyset$, and $(2,0)=2(1,\theta_3)\in R$. As $t_5=2$, we have $c=0$, and \Cref{ru:thm:b} b) gives $\cE_H(195)\simeq L/\Theta\simeq\Z/2\Z$.

By \Cref{in:lem:kernel}, the labels of the classes of $P$ and $P_1$ are $(0,\chi)+R$ and $(0,\chi_1)+R$. The first is not zero, as $\chi\notin\Theta$, and $\Theta$ is the image of $R$ under the projection $\mathrm{pr}$ of \Cref{ru:lem:count}, and the second is zero, as $(0,\chi_1)=(2,\chi_1)+2(1,\theta_3)\in R$. So the class of $P$ generates $\cE_H(195)$, and $P_1\in C_H(195)$. As $2P=0$ and $P\notin C_H(195)$, we obtain $J_H(195)(\Q)_\tor=C_H(195)\oplus\langle P\rangle$.
\end{proof}

\begin{proposition}\label{in:prop:example}
Let $H$, $H'$ and $H_1$ be the groups of the pairs $(195;8,14)$, $(195;8)$ and $(195;14,64)$, let $\pi_1\colon X_{H_1}(195)\to X_H(195)$ be the quotient map, and let $P$ be the nonzero element of the kernel of the pull-back from $J_H(195)(\Q)$ to $J_{H'}(195)(\Q)$. Then $P$ has order $2$ and does not lie in $\cC_H(195)$. Its pull-back $\pi_1^*P$ is nonzero and lies in $C_{H_1}(195)$, but not in $\pi_1^*(C_H(195))$.
\end{proposition}

\begin{proof}
By \Cref{co:prop:complement}, $P\notin C_H(195)$, and $C_H(195)=\cC_H(195)(\Q)$ by \Cref{fx:prop:pairs} a). As $P\in J_H(195)(\Q)$, it follows that $P\notin\cC_H(195)$. The point $P$ has order $2$ (\Cref{in:lem:kernel}).

Let $y\in C_H(195)$ with $\pi_1^*P=\pi_1^*y$. Then $P-y$ lies in the kernel of $\pi_1^*$, which is $\{0,P_1\}\subseteq C_H(195)$ by \Cref{co:prop:complement}, so $P\in C_H(195)$, which contradicts \Cref{co:prop:complement}. Hence $\pi_1^*P\notin\pi_1^*(C_H(195))$, and in particular $\pi_1^*P\neq0$.

The images of $H_1$ in $(\Z/p\Z)^\times$ are $\{\pm1\}$ for $p=3,5,13$, so $t_3=t_5=t_{13}=1$ for $H_1$, and $\theta_3$, $\theta_5$ and $\theta_{13}$ take the values $1,0,1$, $1,1,1$ and $1,1,0$ at $-1,64,14$. As $-1$, $64$ and $14$ are independent involutions that generate $H_1$, these three characters span the group $L$ of $H_1$, so $\cE_{H_1}(195)[2^\infty]=0$ by \Cref{co:lem:span} b). As $t_5=1$, we have $c=0$ for $H_1$, so $\cE_{H_1}(195)=0$ by \Cref{ru:thm:b}, and $J_{H_1}(195)(\Q)_\tor=C_{H_1}(195)$. Hence $\pi_1^*P\in C_{H_1}(195)$.
\end{proof}

\begin{remark}\label{in:rem:minimal}
The proof of $P\notin\cC_H(195)$ in \Cref{in:prop:example} uses the computation of \Cref{fx:prop:pairs} a). The following two computations give proofs that do not use it. By \Cref{in:lem:kernel}, the class of $P$ in $\cE_H(195)$ is the class of the constant cocycle $c_{0,\chi}$, which is of the form of \Cref{fx:lem:multiplier} with $W=1$ and $\psi(\gamma)=(-1)^{\chi(a)}$, where $a$ is the upper left entry of $\gamma$. We \gitlink{verification/j1n/level195/geometric.py}{compute} that $\G_H$ has $98$ orbits on the nonzero rows in $(\Z/195\Z)^2$. The divisors of the $98$ units $U_O$ span $\Div^0_c\otimes\Q$ (\Cref{fx:ss:pairs}), and as a check we compute, with the formula of \Cref{fx:ss:pairs} for the orders at the cusps, that they span a group of rank $47$, one less than the number of cusps of $X_H(195)$ (\Cref{in:lem:etale}). Let
$$M=\begin{pmatrix}506692876379&156567976710\\-1879869533490&-580879232881\end{pmatrix}.$$
Then $\det M=1$ and $M\equiv\mat{14}{15}0{14}\pmod{195}$, so $M\in\G_H$ and $\psi(M)=(-1)^{\chi(14)}=-1$. We have $M=-(T^{k_1}S)(T^{k_2}S)\cdots(T^{k_{37}}S)$ with negative integers $k_1,\dots,k_{37}$, which are recorded in \githubbare{verification/j1n/level195/loop.out}, and with \Cref{fx:lem:siegel} we \gitlink{verification/j1n/level195/loop.py}{compute} that $n_{U_O}(M)=0$ for all $98$ orbits $O$. By \Cref{fx:lem:winding} b), the class of $P$ does not lie in $\cC_H(195)(\Q)/C_H(195)$. As $P\in J_H(195)(\Q)$, $P\notin\cC_H(195)$.

The program \githubbare{verification/j1n/level195/geometric.py} also constructs a basis $\mathfrak h_0,\dots,\mathfrak h_{336}$ of the first homology group of $Y_H(195)(\C)$, which has rank $2\cdot145+48-1=337$, and computes the windings of the $98$ units $U_O$ along it. Their windings along the cycle
$$\mathfrak h=\mathfrak h_{115}+\mathfrak h_{138}+\mathfrak h_{143}+\mathfrak h_{198}+\mathfrak h_{273}-\mathfrak h_{91}-\mathfrak h_{165}$$
are $0$, and the covering $X_{H'}(195)\to X_H(195)$ has monodromy $-1$ along it, which means that $\chi(a)=1$ for the upper left entry $a$ of every element of $\G_H$ attached to $\mathfrak h$. By \Cref{fx:lem:winding} b), this gives the second proof, independent of $M$. The rational units $(E_{39}E_{78})^{195}E_{65}^{390}$ and $(E_{39}/E_{15})^{195}$, with $E_k=E_k^{(195)}$ (\Cref{sq:ss:units}), transform under $\G_H$ by $(-1)^{\chi_1}$ and under $\G_{H_1}$ by $(-1)^{\chi'}$, respectively (we \gitlink{verification/j1n/level195/characters.py}{check} this), so they are explicit witnesses of $P_1\in C_H(195)$ and $\pi_1^*P\in C_{H_1}(195)$.

Let $N<195$, let $H_0\subset H''$ be subgroups of $(\Z/N\Z)^\times$ containing $-1$ with $[H'':H_0]=2$, and let $y$ be an element of the kernel of $J_{H''}(N)(\Q)\to J_{H_0}(N)(\Q)$. Then $y\in C_{H''}(N)$. Indeed, $\cE_{H''}(N)=0$ if $N\leq5$ (\Cref{ru:thm:b}), so let $N\geq6$, and suppose that $y\notin C_{H''}(N)$. As $2y=0$ (\Cref{in:lem:kernel}), $\cE_{H''}(N)$ has an element of order $2$, so it has order $2$ by \Cref{co:prop:groups} c), and $y$ is a point of order $2$ that maps to its generator. So the extension $0\to C_{H''}(N)\to J_{H''}(N)(\Q)_\tor\to\cE_{H''}(N)\to0$ splits, and $(N,H'')$ is the pair $(160;3,13)$ by \Cref{co:prop:extensions}. There $a=-3\cdot13\in H''$ satisfies $(a-1)^2=1600\equiv0\pmod{160}$, so by \Cref{in:lem:kernel} the character $\chi_y$ vanishes at $-1$ and at $a$, hence $\chi_y(3)=\chi_y(13)$. As $H''$ is generated by $-1$, $3$ and $13$, the character $\chi_y$ is $0$ or $\theta_5$, which takes the values $0,1,1$ at $-1,3,13$, as $t_5=2$. But $(0,\theta_5)=(2,\theta_5)-2(1,\theta_2)\in R$, as $t_2=1$, so the class of $c_{0,\chi_y}$ in $\cE_{H''}(N)$ is zero (\Cref{ru:prop:labels}), and $y\in C_{H''}(N)$ by \Cref{in:lem:kernel}, which is a contradiction. Hence $195$ is the smallest level at which a kernel point of this kind lies outside $C_{H''}(N)$, by \Cref{co:prop:complement}, and by \Cref{in:prop:example} it is also the smallest level at which one lies outside $\cC_{H''}(N)$.

As a check, we \gitlink{verification/j1n/level195/characters.py}{determine}, for all $N\leq195$, the pairs $H_0\subset H''$ of subgroups of $(\Z/N\Z)^\times$ containing $-1$ with $[H'':H_0]=2$ for which $X_{H_0}(N)\to X_{H''}(N)$ is \'etale. There are $756$ of them with $N<195$ and $48$ with $N=195$. For such a pair with $N\geq6$ let $\chi$ be the character of $H''$ with kernel $H_0$. As the cover is \'etale, $\chi$ vanishes on the stabilizers of the points of $X_1(N)(\Qbar)$ (\Cref{sq:lem:descent} a)), so the kernel of $J_{H''}(N)(\Q)\to J_{H_0}(N)(\Q)$ consists of $0$ and a point whose class in $\cE_{H''}(N)$ is the class of $c_{0,\chi}$ (\Cref{in:lem:kernel}). By \Cref{sq:thm:a} c), this point lies in $C_{H''}(N)$ if and only if there is $F\in U^1(N)$ with $F\circ\gamma=(-1)^{\chi(a)}F$ for every $\gamma\in\G_{H''}$ with upper left entry $a$. We test this with \Cref{sq:thm:streng} and \Cref{ru:lem:cocycles} b), and it fails exactly for $4$ of the $48$ pairs with $N=195$, among them $H'\subset H$.

The recorded outputs of the three programs are in the directory \githubdir{verification/j1n/level195}, and \githubbare{verification/j1n/level195/replay.py} repeats the three computations and checks that $10$ deliberately altered versions of them are rejected.
\end{remark}

%% file: sections/17_cyclotomic.tex
\providecommand{\cC}{\mathcal{C}}
\providecommand{\cE}{\mathcal{E}}
\providecommand{\cK}{\mathcal{K}}
\providecommand{\cT}{\mathcal{T}}

\section{Torsion over cyclotomic fields}\label{cf:sec:away}

In this part we study the torsion of modular Jacobians over cyclotomic fields. Let $d\mid N$. We denote by $X_1(d,N)$ the smooth projective curve over $\Q(\zeta_d)$ whose non-cuspidal points classify the triples $(E,P,Q)$ of an elliptic curve $E$, a point $P\in E$ of order $d$ and a point $Q\in E$ of order $N$ such that $e_d(P,(N/d)Q)=\zeta_d$, where $e_d$ is the Weil pairing and $\zeta_d=e^{2\pi i/d}$ (\Cref{ss:fields}). Note that $P$ and $(N/d)Q$ then form a basis of $E[d]$, so $\langle P\rangle\cap\langle Q\rangle=0$. For $M$ with $d\mid M\mid N$ we put $K=\Q(\zeta_M)$, we denote the base change of $X_1(d,N)$ to $K$ again by $X_1(d,N)$ and its Jacobian by $J_1(d,N)$, and we denote by $C_K(d,N)\subseteq J_1(d,N)(K)$ the group of classes of divisors of degree $0$ on $X_1(d,N)$ that are supported on the cusps and stable under $\Gal(\Qbar/K)$. The curve $X_1(1,N)$ is the curve of points of order $N$. For $N\geq5$ we identify it with $X_1(N)$ by the isomorphism of \Cref{ss:curves}, which is defined over $\Q$ and maps cusps onto cusps, and then $C_\Q(1,N)=C_1(N)$. For $N\leq4$ it has genus $0$, as over $\C$ it is the curve of $\G_1(N)$ \cite[Theorem 1.5.1 b)]{DS}, and $X_1(N)$ has genus $0$ (\Cref{ss:curves}).

In this section we prove that $J_1(d,N)(K)$ has no torsion outside $C_K(d,N)$ of order prime to $M\varphi(M)$ (\Cref{cf:thm:away}), and that $J_1(M,N)(K)_\tor=C_K(M,N)$ for seventeen pairs $(M,N)$ of small level (\Cref{cf:prop:seventeen}). In \Cref{fa:sec:fail} we show that the first statement can fail for primes dividing $\varphi(M)$.

For $B\mid L$ and $H(B,L)=\{a\in(\Z/L\Z)^\times:a\equiv\pm1\pmod B\}$, the curve $X_{H(B,L)}(L)$ is the curve $X_{1,0}(B;L)$ of \Cref{prop:model} if $B\geq3$: the matrices $\sigma_u$ of \Cref{hk:ss:diamond} with $u\in H(B,L)$ generate, together with $\G_1(L)$, the group of the elements of $\G_0(L)$ whose lower right entry is $\equiv\pm1\pmod B$, which is $\pm\GBM BL$, so the subfield of $\cF_1(L)$ fixed by the diamond operators $\diamondop u$, $u\in H(B,L)$, is $\cF_{\GBM BL}$. By \Cref{co:lem:model}, for $N\geq4$ the curve $X_1(d,N)$ is isomorphic over $\Q(\zeta_d)$ to the base change of $X_{1,0}(N;dN)$, by an isomorphism that maps cusps onto cusps.

Let $B\mid L$, let $X=X_{1,0}(B;L)$, and let $F$ be a number field. We denote by $J_X$ the Jacobian of $X$, by $C(X,F)\subseteq J_X(F)$ the group of classes of $\Gal(\Qbar/F)$-stable divisors of degree $0$ on $X$ supported on the cusps, and we put
$$\cE(X,F)=J_X(F)_\tor/C(X,F),$$
which makes sense as $C(X,F)\subseteq J_X(F)_\tor$ by \Cref{thm:MD}. So $\cE(X,\Q)=\cE_{H(B,L)}(L)$ if $B\geq3$, and for $N\geq4$ the group $J_1(d,N)(K)_\tor/C_K(d,N)$ is isomorphic to $\cE(X_{1,0}(N;dN),K)$.

\begin{theorem}\label{cf:thm:away}
Let $d\mid M\mid N$, let $K=\Q(\zeta_M)$, and let $\ell$ be a prime not dividing $M\varphi(M)$. Then
$$J_1(d,N)(K)[\ell^\infty]=C_K(d,N)[\ell^\infty].$$
\end{theorem}

For $M\geq3$ the condition on $\ell$ excludes $\ell=2$, the prime divisors of $M$, and the prime divisors of $p-1$ for the primes $p\mid M$. For $M\leq2$ we have $K=\Q$, and the theorem is contained in \Cref{thm:B} if $d=1$, and in \Cref{co:cor:M} (for $N\geq4$; for $N=2$ the curve has genus $0$) if $d=2$, which give the equality for every $\ell$.

\subsection{The proof of \texorpdfstring{\Cref{cf:thm:away}}{the theorem}}\label{cf:ss:proof}

\begin{lemma}\label{cf:lem:transfer}
Let $\ell$ be a prime, $F$ a number field, and let $X=X_{1,0}(B;L)$ and $Y=X_{1,0}(B';L')$ with $B\mid L$ and $B'\mid L'$.
\begin{enumerate}
\item[a)] Let $f\colon Y\to X$ be a finite morphism over $F$ such that $f^{-1}$ maps the set of cusps of $X$ onto the set of cusps of $Y$. Then $f^*$ and $f_*$ induce homomorphisms between $\cE(X,F)$ and $\cE(Y,F)$, and $f_*f^*$ is multiplication by $\deg f$. In particular, if $\ell\nmid\deg f$, then $f^*$ is injective on $\cE(X,F)[\ell^\infty]$.
\item[b)] Let $f$ be as in a), and let $G$ be a finite group of automorphisms of $Y$ over $F$ such that $f\circ g=f$ for $g\in G$ and $|G|=\deg f$. Then $f^*f_*=\sum_{g\in G}g_*$ on $\cE(Y,F)$.
\item[c)] Let $F'/F$ be a finite Galois extension. The inclusion $J_X(F)\subseteq J_X(F')$ and the trace $x\mapsto\sum_{\sigma\in\Gal(F'/F)}\sigma(x)$ induce homomorphisms between $\cE(X,F)$ and $\cE(X,F')$. The trace of the image of $x\in\cE(X,F)$ is $[F':F]x$, and the image of the trace of $x\in\cE(X,F')$ is $\sum_\sigma\sigma(x)$. In particular, if $\ell\nmid[F':F]$, then $\cE(X,F)[\ell^\infty]\to\cE(X,F')[\ell^\infty]$ is injective.
\end{enumerate}
\end{lemma}

\begin{proof}
a) As $f$ is defined over $F$ and $f^{-1}$ maps cusps onto cusps, $f^*$ and $f_*$ map $\Gal(\Qbar/F)$-stable cuspidal divisors to such divisors, so they map $C(X,F)$ to $C(Y,F)$ and back, and they induce the stated homomorphisms. On divisors $f_*f^*=\deg f$. If $\ell\nmid\deg f$ and $x\in\cE(X,F)[\ell^\infty]$ satisfies $f^*x=0$, then $(\deg f)x=0$, so $x=0$.

b) As $G$ acts faithfully on $F(Y)$ and $F(Y)^G\supseteq F(X)$, comparing degrees gives $F(Y)^G=F(X)$. So $f$ is the quotient by $G$, the group $G$ acts transitively on each geometric fibre of $f$, and the ramification index of $f$ at a point $y$ is the order of the stabilizer of $y$ in $G$. Hence $f^*f_*(y)=\sum_{g\in G}g(y)$ for every point $y$ of $Y$, and the statement follows.

c) The trace of a $\Gal(\Qbar/F')$-stable cuspidal divisor is $\Gal(\Qbar/F)$-stable, so both maps are well defined. The two composites are clear, and the last statement follows as in a).
\end{proof}

The main step is \Cref{cf:lem:step}, which passes from $\Q(\zeta_{M_0})$ to $\Q(\zeta_{M_0p^m})$ for a prime $p\nmid M_0$. It uses the maps $\pi\colon Y_s\to Z$ of \Cref{cf:lem:Ys} d), which are quotients by groups $H_s$ of order prime to $\ell$, and we show that $H_s$ acts trivially on the $\ell$-primary part of $\cE(Y_s,\Q(\zeta_{M_0p^s}))$ (\Cref{cf:lem:unipotent}). Then $\pi^*\pi_*v=|H_s|v$ for $v$ in this group (\Cref{cf:lem:transfer} b)), so its vanishing follows from the vanishing of the corresponding group for $Z$. The following lemma on the representations of the affine group of $\Q_p$ is the main group-theoretic input of \Cref{cf:lem:unipotent}.

\begin{lemma}\label{cf:lem:affine}
Let $p\neq\ell$ be primes, and let $V$ be an abelian group in which every element has $\ell$-power order. Suppose that the additive group $\Q_p$ and the multiplicative group $\Z_p^\times$ act on $V$ by group automorphisms, written $x\mapsto\rho(x)$ and $a\mapsto[a]$, that every element of $V$ is fixed by an open subgroup of $\Q_p$ and by an open subgroup of $\Z_p^\times$, and that $[a]\rho(x)[a]^{-1}=\rho(ax)$ for all $a\in\Z_p^\times$ and $x\in\Q_p$. If $0$ is the only element of $V$ fixed by $\Z_p^\times$, then $\Q_p$ acts trivially on $V$.
\end{lemma}

\begin{proof}
For $h\geq1$ put $U_h=1+p^h\Z_p$. Let $v\in V$, and choose $s\in\Z$ and $h\geq1$ such that $v$ is fixed by $\rho(p^s\Z_p)$ and by $[U_h]$. Put $L=p^s\Z_p$. It suffices to show that $v$ is fixed by $\rho(p^{-1}L)$: replacing $L$ by $p^{-1}L$ and repeating, we obtain that $v$ is fixed by $\rho(p^{-k}L)$ for every $k\geq0$, and hence by $\rho(\Q_p)$.

For $a\in\Z_p^\times$ and $x\in L$ we have $\rho(x)[a]v=[a]\rho(a^{-1}x)v=[a]v$. So $\rho(y)[a]v$ depends only on the class of $y$ in $\Q_p/L$, and we use this notation also for $y\in\Q_p/L$. Let $B=p^{-h}L/L$, a cyclic group of order $p^h$, and let $C=p^{-1}L/L$ be its subgroup of order $p$. For $b\in B$ and $u\in U_h$ we have $(u-1)b=0$, so $[u]\rho(b)v=\rho(ub)[u]v=\rho(b)v$. Hence
$$S(b)=\sum_a[a]\rho(b)v=\sum_a\rho(ab)[a]v,$$
where $a$ runs through a set of representatives of $\Z_p^\times/U_h$ containing $1$, does not depend on the choice of the representatives, and it is fixed by $\Z_p^\times$. So $S(b)=0$ for every $b\in B$, and
$$0=\sum_{b\in B}\rho(-b)S(b)=\sum_a\sum_{b\in B}\rho((a-1)b)[a]v=p^hv+\sum_{a\neq1}\sum_{b\in B}\rho((a-1)b)[a]v.$$
Let $a\neq1$. Then $a\notin U_h$, so $v_p(a-1)<h$, and multiplication by $a-1$ maps $B$ onto a nonzero subgroup of $B$, which contains $C$, as $B$ is cyclic of $p$-power order. So for $c\in C$ there is $b_0\in B$ with $c=(a-1)b_0$, and $\rho(c)$ maps the inner sum to $\sum_{b\in B}\rho((a-1)(b+b_0))[a]v$, which is the same sum. Hence $p^hv$ is fixed by $\rho(C)$, so $p^h(\rho(c)v-v)=0$ for $c\in C$, and as $p\neq\ell$, $\rho(c)v=v$.
\end{proof}

We now fix the curves used in the proof. Let $p$ be a prime and $n\geq1$ an integer with $p\nmid n$. For $s\geq0$ we put
$$\G_s=\G_1(n)\cap\G(p^s),\qquad t_s=e^{2\pi iz/p^s},$$
and we let $Y_s$ be the curve $X_{1,0}(np^s;np^{2s})$ of \Cref{prop:model}. With $\delta_{p^s}$ as in \Cref{ss:curves}, the map $\gamma\mapsto\delta_{p^s}^{-1}\gamma\delta_{p^s}$ sends $\mat abce$ to $\mat a{b/p^s}{p^sc}e$, and it maps $\G_s$ onto $\GBM{np^s}{np^{2s}}$: the first group is defined by $a\equiv e\equiv1\pmod{np^s}$, $c\equiv0\pmod{np^s}$ and $b\equiv0\pmod{p^s}$, and the second by $a\equiv e\equiv1\pmod{np^s}$ and $c\equiv0\pmod{np^{2s}}$. So $w\mapsto p^sw$ identifies $Y_s(\C)$ with $\G_s\backslash\HH^*$, and we use $z=p^sw$ as the variable on $Y_s$. The expansion of a function in $q_w=e^{2\pi iw}$ is then its expansion in $t_s$. We will use the following criterion to decide over which field a morphism between such curves is defined.

\begin{lemma}\label{cf:lem:coeff}
Let $B\mid L$, $\G=\GBM BL$, and let $F$ be a number field. A $\G$-invariant meromorphic function on $\HH$ that is meromorphic at the cusps and whose expansion at $\infty$ has coefficients in $F$ lies in $F\otimes_\Q\cF_\G$, the function field of $X_\G$ over $F$.
\end{lemma}

\begin{proof}
Such a function lies in $\cL_L$ (\Cref{ss:fields}) and is invariant under $\G$, so it lies in $\Qbar\otimes_\Q\cF_\G$ by \Cref{prop:model} b). It is fixed by $\Gal(\Qbar/F)$, which acts on the first factor, so it lies in $F\otimes_\Q\cF_\G$.
\end{proof}

\begin{lemma}\label{cf:lem:Ys}
Let $p$ be a prime, $n\geq1$ an integer with $p\nmid n$, and $s\geq1$. Put $Z=X_{1,0}(n;np)$.
\begin{enumerate}
\item[a)] The identity of $\HH$ induces morphisms over $\Q$
$$Y_{s+1}\to Y_s,\qquad Y_s\to X_1(np^s),\qquad Y_s\to Z$$
of degrees dividing $p^3$, $p^s$ and $p^{3s-2}(p-1)$, respectively. The natural map $X_1(np^{2s})\to Y_s$ is a morphism over $\Q$ of degree dividing $p^s$.
\item[b)] Let $b=j/p^k$ with $j\in\Z$ and $k\geq0$, and let $h\geq s+2k$. The map $z\mapsto z+b$ induces a morphism $\tau_b\colon Y_h\to Y_s$ defined over $\Q(\zeta_{p^h})$. For $\sigma\in G_\Q$ the conjugate morphism $\sigma(\tau_b)$ is $\tau_{a'b}$ for every integer $a'\equiv\eps(\sigma)\pmod{p^h}$. If $b\in p^s\Z$, then $\tau_b=\tau_0$.
\item[c)] Let $\gamma\in\SL_2(\Z)$ with $\gamma\equiv I\pmod n$. The map $z\mapsto\gamma z$ induces an automorphism of $Y_s$ defined over $\Q(\zeta_{p^s})$, which depends only on $\gamma\bmod p^s$. This defines an action of $\SL_2(\Z/p^s\Z)$ on $Y_s$ over $\Q(\zeta_{p^s})$, in which $\mat1u01$ acts as $\tau_u$.
\item[d)] Let $B_s\subseteq\SL_2(\Z/p^s\Z)$ be the group of matrices whose lower left entry is divisible by $p$, and let $H_s$ be the image of $B_s$ in the automorphism group of $Y_s$ under c). The map $\pi\colon Y_s\to Z$ of a) satisfies $\pi\circ g=\pi$ for $g\in H_s$, and $\deg\pi=|H_s|$.
\end{enumerate}
\end{lemma}

\begin{proof}
a) We have $\G_{s+1}\subseteq\G_s$, $\G_s\subseteq\G_1(n)\cap\G_1(p^s)=\G_1(np^s)$, and, as $p\nmid n$, $\G_s\subseteq\G_1(n)\cap\G_0(p)=\GBM n{np}$. A function on $\G_1(np^s)\backslash\HH^*$ or on $Z(\C)$ with rational expansion in $q=t_s^{p^s}$, or a function on $Y_s(\C)$ with rational expansion in $t_s=t_{s+1}^p$, has a rational expansion in $t_s$, respectively $t_{s+1}$, so the three maps are defined over $\Q$ by \Cref{cf:lem:coeff}. Their degrees divide the indices of the groups. The group $\G_s/\G_{s+1}$ embeds into the kernel of $\SL_2(\Z/p^{s+1}\Z)\to\SL_2(\Z/p^s\Z)$, of order $p^3$, the group $\G_1(np^s)/\G_s$ embeds into the group of upper triangular unipotent matrices of $\SL_2(\Z/p^s\Z)$, of order $p^s$, and $\GBM n{np}/\G_s$ embeds into $B_s$, of order $p^{3(s-1)}p(p-1)$. In the variable $w$, the last map is induced by $\G_1(np^{2s})\subseteq\GBM{np^s}{np^{2s}}$, so it is defined over $\Q$ (\Cref{prop:model}), and its degree divides the number $p^s$ of units of $\Z/np^{2s}\Z$ that are $\equiv1\pmod{np^s}$.

b) For $\gamma=\mat a{b_0}ce\in\G_h$ we have
$$\mat1b01\gamma\mat1b01^{-1}=\mat{a+bc}{\ b_0+b(e-a)-b^2c\ }{c}{e-bc}.$$
As $np^h\mid c$, $p^h\mid b_0$ and $a\equiv e\equiv1\pmod{np^h}$, and as $b\in\Z[1/p]$ is integral at the primes dividing $n$, this matrix lies in $\G_1(n)\cap\G(p^{h-2k})\subseteq\G_s$. So $z\mapsto z+b$ induces a morphism $\tau_b\colon Y_h(\C)\to Y_s(\C)$. If $f$ is a function on $Y_s$ with expansion $\sum_mc_mt_s^m$, $c_m\in\Q$, then
$$f(z+b)=\sum_mc_m\zeta_{p^{s+k}}^{jm}t_h^{mp^{h-s}},$$
which has coefficients in $\Q(\zeta_{p^h})$. So $\tau_b$ is defined over $\Q(\zeta_{p^h})$ by \Cref{cf:lem:coeff}. Applying $\sigma$ to these coefficients gives the expansion of $f(z+a'b)$, which proves the second statement. If $b\in p^s\Z$, then $\mat1b01\in\G_s$, so $f(z+b)=f(z)$.

c) The matrix $\gamma$ normalizes $\G(p^s)$, and it normalizes $\G_1(n)$ as $\gamma\equiv I\pmod n$. So it normalizes $\G_s$ and induces an automorphism of $Y_s(\C)$. Two such matrices with the same reduction modulo $p^s$ differ by an element of $\G(np^s)\subseteq\G_s$, and every element of $\SL_2(\Z/p^s\Z)$ is the reduction of such a matrix, as $\SL_2(\Z)\to\SL_2(\Z/np^s\Z)$ is surjective. Let $m=np^s$. The field of functions on $Y_s$ over $\Qbar$ is the subfield of $\cL_m$ fixed by the image of $\G_s$, by \Cref{cf:lem:coeff} and \Cref{ss:fields}, and our automorphism acts on it through the image $\mathbf q$ of $\gamma^{-1}$ in $\SL_2(\Z/m\Z)/\{\pm1\}$. Let $\sigma\in\Gal(\Qbar/\Q(\zeta_{p^s}))$ and $d\equiv\eps(\sigma)\pmod m$. As $d\equiv1\pmod{p^s}$ and $\gamma\equiv I\pmod n$, we have $\alpha_d^{-1}\mathbf q\alpha_d=\mathbf q$, so $\sigma\mathbf q\sigma^{-1}=\mathbf q$ by \Cref{lem:recip}. Hence the automorphism is defined over $\Q(\zeta_{p^s})$. Finally, a matrix $\gamma\equiv I\pmod n$ with $\gamma\equiv\mat1u01\pmod{p^s}$ satisfies $\gamma\mat1u01^{-1}\in\G_s$, so it acts as $\tau_u$.

d) The kernel of the reduction map $\GBM n{np}\to\SL_2(\Z/p^s\Z)$ is $\G_s$, and its image is $B_s$, as every element of $B_s$ lifts to a matrix $\gamma\equiv I\pmod n$, which lies in $\GBM n{np}$. Such a lift and any other lift in $\GBM n{np}$ differ by an element of $\G_s$. So the covering $\G_s\backslash\HH^*\to\GBM n{np}\backslash\HH^*$ is the quotient by $H_s$, which proves d).
\end{proof}

\begin{lemma}\label{cf:lem:tower}
Let $p$ be a prime, $n\geq1$ an integer with $p\nmid n$, $M_0$ a divisor of $n$, and $\ell$ a prime not dividing $p(p-1)$. Put $F=\Q(\zeta_{M_0})$ and $F_s=\Q(\zeta_{M_0p^s})$, and suppose that $\cE(X_1(np^{2s}),F)[\ell^\infty]=0$ for every $s\geq1$. For $s\geq1$ let $V_s=\cE(Y_s,F_s)[\ell^\infty]$, on which $\Z_p^\times$ acts through $\Gal(F_s/F)\simeq(\Z/p^s\Z)^\times$.
\begin{enumerate}
\item[a)] The pull-back along the map $Y_{s+1}\to Y_s$ of \Cref{cf:lem:Ys} a), followed by the inclusion $F_s\subseteq F_{s+1}$, is an injective homomorphism $V_s\to V_{s+1}$ that commutes with the action of $\Z_p^\times$.
\item[b)] The only element of $V_s$ fixed by $\Z_p^\times$ is $0$.
\end{enumerate}
\end{lemma}

\begin{proof}
a) The map $Y_{s+1}\to Y_s$ is defined over $\Q$ and has degree dividing $p^3$, and $[F_{s+1}:F_s]=p$. As $\ell\neq p$, the statement follows from \Cref{cf:lem:transfer} a) and c).

b) The map $X_1(np^{2s})\to Y_s$ of \Cref{cf:lem:Ys} a) has degree dividing $p^s$, so $\cE(Y_s,F)[\ell^\infty]=0$ by \Cref{cf:lem:transfer} a) and our assumption. Let $v\in V_s$ be fixed by $\Gal(F_s/F)$. By \Cref{cf:lem:transfer} c), the trace to $\cE(Y_s,F)[\ell^\infty]=0$ followed by the inclusion maps $v$ to $\varphi(p^s)v$. So $\varphi(p^s)v=0$, and $v=0$ as $\ell\nmid p^{s-1}(p-1)$.
\end{proof}

\begin{lemma}\label{cf:lem:unipotent}
Let $p$ be a prime, $n\geq1$ an integer with $p\nmid n$, $M_0$ a divisor of $n$, and $\ell$ a prime not dividing $p(p-1)$. Put $F=\Q(\zeta_{M_0})$ and $F_s=\Q(\zeta_{M_0p^s})$, and suppose that $\cE(X_1(np^{2s}),F)[\ell^\infty]=0$ for every $s\geq1$. Then for every $s\geq1$ the group $\SL_2(\Z/p^s\Z)$, acting on $Y_s$ as in \Cref{cf:lem:Ys} c), acts trivially on $\cE(Y_s,F_s)[\ell^\infty]$.
\end{lemma}

\begin{proof}
Let $V_s=\cE(Y_s,F_s)[\ell^\infty]$, and let $V$ be the direct limit of the $V_s$ along the injective maps of \Cref{cf:lem:tower} a), which contains every $V_s$. For $b=j/p^k\in\Z[1/p]$ and $v\in V_s$ choose $h\geq s+2k$, and let $\rho(b)v\in V_h$ be the pull-back of $v$ along the morphism $\tau_b\colon Y_h\to Y_s$ of \Cref{cf:lem:Ys} b), which is defined over $\Q(\zeta_{p^h})\subseteq F_h$. As the maps of \Cref{cf:lem:tower} a) are pull-backs along $z\mapsto z$, this does not depend on $h$ or on the level at which $v$ is represented, and $\rho$ is an action of the additive group $\Z[1/p]$ on $V$ by group automorphisms. By \Cref{cf:lem:Ys} b), the elements of $V_s$ are fixed by $\rho(b)$ for $b\in p^s\Z=\Z[1/p]\cap p^s\Z_p$. As $\Z[1/p]$ is dense in $\Q_p$, the action extends uniquely to an action of $\Q_p$ in which the elements of $V_s$ are fixed by $p^s\Z_p$. They are also fixed by $1+p^s\Z_p\subseteq\Z_p^\times$.

Let $a\in\Z_p^\times$, let $\sigma\in\Gal(\Qbar/F)$ with $\eps(\sigma)\equiv a\pmod{p^h}$, and let $a'\in\Z$ with $a'\equiv a\pmod{p^h}$. By \Cref{cf:lem:Ys} b), $\sigma(\tau_b^*x)=\tau_{a'b}^*(\sigma x)$ for every point $x$ of the Jacobian of $Y_s$, and $\rho(a'b)=\rho(ab)$ on $V_s$, as $a'b-ab\in p^{h-k}\Z_p\subseteq p^s\Z_p$. So $[a]\rho(b)[a]^{-1}=\rho(ab)$ for $b\in\Z[1/p]$, and hence for $b\in\Q_p$. By \Cref{cf:lem:tower} b) and \Cref{cf:lem:affine}, the group $\Q_p$ acts trivially on $V$.

In particular $\tau_1$ acts trivially on $V_s$, so by \Cref{cf:lem:Ys} c) the image of $T=\mat1101$ in $\SL_2(\Z/p^s\Z)$ acts trivially on $V_s$. Composing with the reduction map $\SL_2(\Z)\to\SL_2(\Z/p^s\Z)$, which is surjective, we obtain an action of $\SL_2(\Z)$ on $V_s$ in which $T$ acts trivially. For $S=\mat0{-1}10$ the relation $(ST)^3=S^2$ shows that the automorphism $\alpha$ by which $S$ acts satisfies $\alpha^3=\alpha^2$, so $\alpha=1$. As $S$ and $T$ generate $\SL_2(\Z)$ (see the proof of \Cref{ro:lem:abSL2}), the group $\SL_2(\Z/p^s\Z)$ acts trivially on $V_s$.
\end{proof}

In the proof of \Cref{cf:thm:away}, the next lemma is the only place where we use the reduction of modular curves at a prime dividing the level.

\begin{lemma}\label{cf:lem:inertia}
Let $p$ be a prime, $n\geq1$ an integer with $p\nmid n$, $M_0$ a divisor of $n$, $s\geq1$, and $\ell$ a prime not dividing $p(p-1)$. Put $F=\Q(\zeta_{M_0})$, $F_s=\Q(\zeta_{M_0p^s})$ and $Z=X_{1,0}(n;np)$. Then $J_Z(F_s)[\ell^\infty]=J_Z(F)[\ell^\infty]$.
\end{lemma}

\begin{proof}
Let $\xi\in J_Z(F_s)[\ell^k]$. Choose an integer $u\geq3$ with $n\mid u$ and $p\nmid u$, and let $W$ be the modular curve over $\Q(\zeta_u)$ of the elliptic curves with a full level $u$ structure and a cyclic subgroup of order $p$ \cite[V.1.17]{DR}. By \cite[V.3.1 and Proposition V.3.3]{DR}, applied with $H=(\Z/p\Z)^\times$, for which $\G'_\infty(H)=\G_0(p)$ \cite[V.2.14]{DR}, the Jacobian $J_W$ of $W$ has semistable reduction at the places of $\Q(\zeta_u)$ above $p$. As $\zeta_n\in\Q(\zeta_u)$, forgetting part of the level structure gives a finite morphism $\pi_W\colon W\to Z$ over $\Q(\zeta_u)$. As $\pi_{W*}\pi_W^*=\deg\pi_W$, the map $\pi_W^*$ embeds the rational Tate module $V_\ell(J_Z)$ into $V_\ell(J_W)$, compatibly with the action of $\Gal(\Qbar/\Q(\zeta_u))$.

Let $I\subseteq\Gal(\Qbar/\Q(\zeta_u))$ be an inertia group at a place $w$ above $p$. By Grothendieck's theorem \cite[Expos\'e IX, Proposition 3.5]{SGA7}, $(\sigma-1)^2=0$ on $V_\ell(J_W)$ for $\sigma\in I$. Hence $(\sigma-1)^2=0$ on $V_\ell(J_Z)$, on its lattice $T_\ell(J_Z)$, and on $J_Z[\ell^k]=T_\ell(J_Z)/\ell^kT_\ell(J_Z)$. As $p\nmid u$, the completion of $\Q(\zeta_u)$ at $w$ is unramified over $\Q_p$, so adjoining $\zeta_{p^s}$ to it gives a totally ramified extension of degree $\nu=\varphi(p^s)$ (the polynomial $\Phi_{p^s}(1+X)$ is Eisenstein). As $F\subseteq\Q(\zeta_u)$, it follows that every element of $\Gal(F_s/F)\simeq(\Z/p^s\Z)^\times$ is the restriction of an element of $I$. Let $\sigma\in I$. As $\sigma^\nu$ is trivial on $F_s$, we have $\sigma^\nu\xi=\xi$, and as $(\sigma-1)^2=0$ on $J_Z[\ell^k]$, we get $0=(\sigma^\nu-1)\xi=((1+(\sigma-1))^\nu-1)\xi=\nu(\sigma-1)\xi$. As $\ell\nmid\nu$, we get $\sigma\xi=\xi$. So $\xi$ is fixed by $\Gal(F_s/F)$, and $\xi\in J_Z(F)$.
\end{proof}

\begin{lemma}\label{cf:lem:step}
Let $p$ be a prime, $M_0\geq1$ an integer with $p\nmid M_0$, $m\geq1$, $M=M_0p^m$, and let $\ell$ be a prime not dividing $M\varphi(M)$. Suppose that $\cE(X_1(N'),\Q(\zeta_{M_0}))[\ell^\infty]=0$ for every multiple $N'$ of $M_0$. Then $\cE(X_1(N),\Q(\zeta_M))[\ell^\infty]=0$ for every multiple $N$ of $M$.
\end{lemma}

\begin{proof}
Write $N=np^e$ with $p\nmid n$. Then $M_0\mid n$ and $e\geq m\geq1$, and $\ell\nmid p(p-1)$, as $p(p-1)$ divides $M\varphi(M)$. Put $F=\Q(\zeta_{M_0})$ and $F_s=\Q(\zeta_{M_0p^s})$. Then $\Q(\zeta_M)=F_m$. By assumption $\cE(X_1(np^{2s}),F)[\ell^\infty]=0$ for $s\geq1$, and $\cE(X_1(np),F)[\ell^\infty]=0$.

Let $Z=X_{1,0}(n;np)$. The natural map $X_1(np)\to Z$ is defined over $\Q$, and its degree divides the number $p-1$ of units of $\Z/np\Z$ that are $\equiv1\pmod n$. So $\cE(Z,F)[\ell^\infty]=0$ by \Cref{cf:lem:transfer} a). By \Cref{cf:lem:inertia}, $J_Z(F_s)[\ell^\infty]=J_Z(F)[\ell^\infty]$, which is contained in $C(Z,F)\subseteq C(Z,F_s)$. So $\cE(Z,F_s)[\ell^\infty]=0$ for every $s\geq1$.

Let $s\geq1$ and $v\in\cE(Y_s,F_s)[\ell^\infty]$, and let $\pi\colon Y_s\to Z$ and $H_s$ be as in \Cref{cf:lem:Ys} d). By \Cref{cf:lem:transfer} b) we have $\pi^*\pi_*v=\sum_{g\in H_s}g_*v$, which is $|H_s|v$ by \Cref{cf:lem:unipotent}. As $\pi_*v\in\cE(Z,F_s)[\ell^\infty]=0$ and $|H_s|$ divides $p^{3s-2}(p-1)$, which is prime to $\ell$, we get $v=0$. So $\cE(Y_s,F_s)[\ell^\infty]=0$.

Finally, the map $Y_e\to X_1(np^e)=X_1(N)$ of \Cref{cf:lem:Ys} a) has degree dividing $p^e$, and $[F_e:F_m]=p^{e-m}$. So by \Cref{cf:lem:transfer} a) and c), $\cE(X_1(N),F_m)[\ell^\infty]$ injects into $\cE(X_1(N),F_e)[\ell^\infty]$, which injects into $\cE(Y_e,F_e)[\ell^\infty]=0$.
\end{proof}

\begin{lemma}\label{cf:lem:dstep}
Let $d\mid M\mid N$ with $N\geq4$, let $K=\Q(\zeta_M)$, and let $\ell$ be a prime not dividing $d$. If $\cE(X_1(dN),K)[\ell^\infty]=0$, then $J_1(d,N)(K)[\ell^\infty]=C_K(d,N)[\ell^\infty]$.
\end{lemma}

\begin{proof}
By \Cref{co:lem:model}, it suffices to show that $\cE(X,K)[\ell^\infty]=0$ for $X=X_{1,0}(N;dN)=X_{H(N,dN)}(dN)$. The quotient map $X_1(dN)\to X$ is defined over $\Q$, the inverse image of the set of cusps is the set of cusps, and its degree is the order of $H(N,dN)/\{\pm1\}$, which is $\varphi(dN)/\varphi(N)=d$, as every prime divisor of $d$ divides $N$. So the statement follows from \Cref{cf:lem:transfer} a).
\end{proof}

\begin{proof}[Proof of \Cref{cf:thm:away}]
We first show, by induction on the number of prime divisors of $M$, that $\cE(X_1(N),\Q(\zeta_M))[\ell^\infty]=0$ for every multiple $N$ of $M$ and every prime $\ell\nmid M\varphi(M)$. For $M=1$ this is \Cref{thm:B}. If $M>1$, write $M=M_0p^m$ with $p$ a prime, $m\geq1$ and $p\nmid M_0$. As $M_0\varphi(M_0)$ divides $M\varphi(M)$, the induction hypothesis gives the assumption of \Cref{cf:lem:step}, which gives the claim for $M$.

This proves the theorem for $d=1$, as $X_1(1,N)$ is $X_1(N)$ for $N\geq5$ and has genus $0$ for $N\leq4$. Let now $d>1$. If $N\geq4$, then the claim at level $dN$, which is a multiple of $M$, and \Cref{cf:lem:dstep} give the theorem, as $\ell\nmid d$. If $N\leq3$, then $(d,N)$ is $(2,2)$ or $(3,3)$. The non-cuspidal points of $X_1(N,N)$ over $\C$ classify the elliptic curves with a basis of $E[N]$ of Weil pairing $\zeta_N$, so over $\C$ the curve $X_1(N,N)$ is the curve of $\G(N)$ \cite[Theorem 1.5.1 c)]{DS}, which has genus $0$ for $N\leq5$ \cite[Figure 3.4]{DS}. So $J_1(N,N)=0$ for $N\leq3$.
\end{proof}

\subsection{Classes of cusps by modular symbols}\label{cf:ss:symbols}

The following lemma is the method by which we compute the cuspidal group of $X_{1,0}(B;L)$ and its Galois action. We use it in the proof of \Cref{cf:prop:seventeen} and in \Cref{fa:sec:fail}. For a curve $X$ over $\Q$ we write $\Lambda_X=H_1(X(\C),\Z)$, and $\Lambda_X^\partial=H_1(X(\C),\text{cusps};\Z)$ for the homology relative to the cusps. By \cite[Definition 6.1.1 and Theorem 6.1.2]{DS}, integration identifies $J_X(\C)$ with $\Hom_\C(H^0(X(\C),\Omega^1),\C)/\Lambda_X$, where $H^0(X(\C),\Omega^1)$ is the space of holomorphic differentials on $X(\C)$, and the class of a divisor $\sum_in_iP_i$ of degree $0$ with the functional $\omega\mapsto\sum_in_i\int_\infty^{P_i}\omega$. As $\Lambda_X\otimes\R\to\Hom_\C(H^0(X(\C),\Omega^1),\C)$ is an isomorphism, we write $J_X(\C)=(\Lambda_X\otimes\R)/\Lambda_X$ and $J_X(\C)_\tor=(\Lambda_X\otimes\Q)/\Lambda_X$.

\begin{lemma}\label{cf:lem:symbols}
Let $B\mid L$ with $B\geq4$, $\G=\GBM BL$ and $X=X_{1,0}(B;L)$, and let $\Lambda=\Lambda_X$ and $\Lambda^\partial=\Lambda_X^\partial$.
\begin{enumerate}
\item[a)] For $(c,d)\in(\Z/L\Z)^2$ of order $L$ let $[c:d]\in\Lambda^\partial$ be the class of the path from $\gamma(0)=b/d'$ to $\gamma(\infty)=a/c'$, where $\gamma=\mat ab{c'}{d'}\in\SL_2(\Z)$ has bottom row congruent to $(c,d)$ modulo $L$. Then $\Lambda^\partial$ is the abelian group generated by the $[c:d]$ with the relations
$$[uc:ud]=[c:d]\quad(u\in H(B,L)),\qquad[c:d]+[d:-c]=0,$$
$$[c:d]+[d:-c-d]+[-c-d:c]=0.$$
The boundary of $[c:d]$ is $[a,c']-[b,d']$ in the notation of \Cref{lem:cusps}, and $\Lambda$ is the kernel of the boundary map. The number $\mu$ of classes of pairs $(c,d)$ modulo $H(B,L)$ is $[\SL_2(\Z):\pm\G]$, and the genus of $X$ is $1+\mu/12-c_\infty/2$, where $c_\infty$ is the number of cusps of $X$.
\item[b)] Let $r$ be a prime with $r\equiv1\pmod L$. The map on paths
$$T_r\{\alpha,\beta\}=\{r\alpha,r\beta\}+\sum_{j=0}^{r-1}\Bigl\{\frac{\alpha+j}r,\frac{\beta+j}r\Bigr\}$$
induces an endomorphism $T_r$ of $\Lambda^\partial$ that maps $\Lambda$ into itself, satisfies $\partial T_r=(r+1)\partial$, and is the Hecke operator: $\int_{T_rx}\omega=\int_xT_r\omega$ for $x\in\Lambda^\partial$ and $\omega\in S$.
\item[c)] Let $r$ be as in b). Then $T_r-r-1$ is injective on $\Lambda\otimes\Q$. For a cusp $P$ of $X$ let $x_P\in\Lambda^\partial$ with $\partial x_P=P-\infty$, and let $y_P\in\Lambda\otimes\Q$ be the solution of $(T_r-r-1)y_P=(T_r-r-1)x_P$. Then the class of $P-\infty$ in $J_X(\C)=(\Lambda\otimes\R)/\Lambda$ is $y_P+\Lambda$.
\end{enumerate}
\end{lemma}

\begin{proof}
a) An element of $\SL_2(\Z)$ of finite order other than $\pm I$ has trace $0$ or $\pm1$, while the trace of an element of $\G$ is $\equiv2\pmod B$. As $B\geq4$, the image $\overline\G$ of $\G$ in $\PSL_2(\Z)$ has no element of finite order other than $1$. The translates of the ideal triangle with vertices $0$, $1$ and $\infty$ under $\PSL_2(\Z)$ tessellate $\HH^*$. The oriented edges of this tessellation are the paths $\gamma\{0,\infty\}$ for $\gamma\in\PSL_2(\Z)$, where $\gamma\mat0{-1}10\{0,\infty\}$ is the edge $\gamma\{0,\infty\}$ reversed, and $\gamma\{0,\infty\}$, $\gamma\tau\{0,\infty\}$, $\gamma\tau^2\{0,\infty\}$ with $\tau=\mat0{-1}1{-1}$ are the sides of a triangle, oriented along its boundary. An element of $\PSL_2(\Z)$ that maps a triangle or an edge to itself has finite order, so the images in $X(\C)$ of the open triangles, of the open edges and of the cusps form a cell decomposition of $X(\C)$ whose vertices are the cusps. The cellular chain complex of this decomposition relative to its vertices gives the stated presentation of $\Lambda^\partial$, as two elements of $\SL_2(\Z)$ have the same image in $\overline\G\backslash\PSL_2(\Z)$ if and only if their bottom rows agree modulo $L$ up to multiplication by an element of $H(B,L)$, and right multiplication by $\mat0{-1}10$ and $\tau$ maps the bottom row $(c,d)$ to $(d,-c)$ and $(d,-c-d)$. The statement on the boundary is clear, and $\Lambda$ is the kernel of the boundary by the exact sequence of the pair. The number $\mu$ is the number of oriented edges, which is $[\PSL_2(\Z):\overline\G]$, and $X$ has no elliptic points (\Cref{ss:curves}). So the genus formula is \cite[Theorem 3.1.1]{DS}.

b) As $r\equiv1\pmod L$, the matrix $\sigma_r$ of \Cref{hk:ss:hecke} can be taken to be $I$, so the map on paths is $x\mapsto\sum_{\beta\in R_r}\beta x$, which is well defined on $\G$-orbits as right multiplication by $\G$ permutes the cosets $\G\beta$ (\Cref{hk:ss:hecke}). By \Cref{lem:hecke1} b), applied with $\sigma=1$, the boundary of $T_rx$ is $(r+1)$ times the boundary of $x$. For $\omega=f(z)dz$ we have $\int_{\beta x}f(z)dz=\int_xf(\beta z)d(\beta z)=\int_x(f|_2\beta)(z)dz$, where $(f|_2\beta)(z)=\det(\beta)(c_\beta z+d_\beta)^{-2}f(\beta z)$ for $\beta=\mat{a_\beta}{b_\beta}{c_\beta}{d_\beta}$, and $\sum_{\beta\in R_r}f|_2\beta=T_rf$ \cite[Section 5.1]{DS}.

c) By \Cref{thm:ES}, $J_X$ has good reduction at $r$. We write $J_X(\F_r)$ for the group of $\F_r$-points of its reduction, and on the special fibre of its N\'eron model $T_r-\diamondop r_*-r=(\diamondop r_*-\Ver)(\Frob-1)$, where $\diamondop r_*=1$ as $r\equiv1\pmod L$. So $T_r-r-1=(1-\Ver)(\Frob-1)$ there. The factor $\Frob-1$ has degree $\#J_X(\F_r)\neq0$, and so has $1-\Ver$, as $\Ver$ is the adjoint of $\Frob$ for the Weil pairing of the principal polarization of the reduction. As the degree of an endomorphism of $J_X$ is the absolute value of its determinant on $\Lambda$, and does not change under reduction, $|\det(T_r-r-1\mid\Lambda)|=\#J_X(\F_r)^2\neq0$. So $T_r-r-1$ is injective on $\Lambda\otimes\Q$, and invertible on $\Lambda\otimes\R$.

As $\partial(T_r-r-1)x_P=0$, the element $(T_r-r-1)x_P$ lies in $\Lambda$, so $y_P$ exists. As $\Lambda\otimes\R\to\Hom_\C(S,\C)$ is an isomorphism, there is a unique $\tilde x_P\in\Lambda\otimes\R$ with $\int_{\tilde x_P}\omega=\int_{x_P}\omega$ for all $\omega\in S$. By b), $\int_{(T_r-r-1)\tilde x_P}\omega=\int_{\tilde x_P}(T_r-r-1)\omega=\int_{x_P}(T_r-r-1)\omega=\int_{(T_r-r-1)x_P}\omega$ for $\omega\in S$, so $(T_r-r-1)\tilde x_P=(T_r-r-1)x_P=(T_r-r-1)y_P$, and $\tilde x_P=y_P$. So the class of $P-\infty$, which is the functional $\omega\mapsto\int_{x_P}\omega$, is $y_P+\Lambda$.
\end{proof}

By c), the subgroup $\cC$ of $J_X(\Qbar)$ generated by the differences of cusps is the subgroup of $(\Lambda\otimes\Q)/\Lambda$ generated by the $y_P+\Lambda$. An automorphism $\sigma$ of $\Qbar$ maps the class of $P-\infty$ to the class of $\sigma(P)-\infty$, as $\infty$ is rational, so $\sigma(y_P+\Lambda)=y_{\sigma(P)}+\Lambda$, with $\sigma(P)$ given by \Cref{lem:cusps} c). Let $M\mid L$ and $K=\Q(\zeta_M)$. The subgroup $\cC(K)=\cC\cap J_X(K)$ of $\cC$ fixed by $\Gal(\Qbar/K)$ is the kernel of $\xi\mapsto(\sigma_i\xi-\xi)_i$, where the $\sigma_i$ act on the cusps through generators $u_i$ of the group of units $\equiv1\pmod M$ of $\Z/L\Z$. The group $C(X,K)$ is generated by the classes of the divisors $\sum_{P\in O}(P-\infty)$, where $O$ runs through the $\Gal(\Qbar/K)$-orbits of cusps, as a $\Gal(\Qbar/K)$-stable cuspidal divisor has constant coefficients on these orbits. So after the choice of a basis of $\Lambda$, the orders of $\cC$, of $\cC(K)$ and of $C(X,K)$ are indices of lattices that are computed from integer matrices.

\subsection{Upper bounds for the torsion over \texorpdfstring{$K$}{K}}\label{cf:ss:bounds}

For an abelian variety $A$ over a finite field $\F_r$ and a power $q$ of $r$ we denote by $\Frob_q$ the $q$-power Frobenius endomorphism of $A$ and by $\Ver_q$ the Verschiebung, with $\Ver_q\Frob_q=q$. If $A$ has a principal polarization defined over $\F_r$, for instance if $A$ is the reduction of the Jacobian of a curve over $\Q$ with good reduction at $r$, then $1-\Ver_q$ and $1-\Frob_q$ have the same degree $\#A(\F_q)$, as $\Ver_q$ is the adjoint of $\Frob_q$ for the Weil pairing of the polarization.

\begin{lemma}\label{cf:lem:twist}
Let $B\mid L$ with $L\geq5$, let $X=X_{1,0}(B;L)$, $J=J_X$, and let $r$ be a prime not dividing $L$ and $q$ a power of $r$. Then $J$ has good reduction at $r$, and on the reduction $J_r$ of $J$ at $r$ the endomorphism $\diamondop q_*-\Ver_q$ has degree $\#J_r(\F_q)$.
\end{lemma}

\begin{proof}
Let $H=H(B,L)$, let $X'$ be the curve of points of order $L$, and let $\Phi\colon X'\to X_1(L)$ be the isomorphism over $\Z[1/L]$ of \Cref{ss:curves}. As $\Phi(E,uP)$ is obtained from $\Phi(E,P)$ by the diamond operator $\diamondop{u^{-1}}_*$, the map $\Phi$ induces an isomorphism over $\Q$ from $X'/H$ to $X_1(L)/H=X$, where $H$ acts on $X'$ by $P\mapsto uP$. Let $\ell\neq r$ be a prime, and let $V$ and $V'$ be the rational $\ell$-adic Tate modules of $J_1(L)$ and of the Jacobian of $X'$. They are unramified at $r$ (\Cref{ss:curves}), and pull-back identifies $V_\ell(J)$ with the subspace $V^H$ of $H$-invariants, compatibly with $G_\Q$ and with the diamond operators. So $J$ has good reduction at $r$ by the criterion of N\'eron, Ogg and Shafarevich \cite[Theorem 1]{SerreTate68}, and the degree of an endomorphism of $J_r$ is the absolute value of its determinant on $V^H=V_\ell(J_r)$.

Fix a primitive $L$-th root of unity $\xi$ in $\overline\F_r$. Then $(E,P)\mapsto(E,\xi^k\mapsto kP)$ is an isomorphism $\psi$ from the reduction of $X'$ to the reduction of $X_1(L)$ over $\overline\F_r$, which commutes with the diamond operators. As $\Frob_q$ maps $\xi$ to $\xi^q$, we have $\psi\circ\Frob_q=\diamondop q_*\Frob_q\circ\psi$. Hence $\psi$ identifies $(V'^H,\Ver_q)$ with $(V^H,\diamondop q_*^{-1}\Ver_q)$, and
$$\deg(\diamondop q_*-\Ver_q)=\deg(1-\diamondop q_*^{-1}\Ver_q)=|\det(1-\Ver_q\mid V'^H)|.$$
Now $V'^H$ is the Tate module of the Jacobian of $X'/H$, which is isomorphic to $J$ over $\Q$. So the last number is the degree of $1-\Ver_q$ on $J_r$, which is $\#J_r(\F_q)$.
\end{proof}

\begin{lemma}\label{cf:lem:bounds}
Let $M\geq3$ and $M\mid N$ with $N\geq4$, let $L=MN$, $K=\Q(\zeta_M)$, $X=X_{1,0}(N;L)$, $J=J_X$ and $\Lambda=\Lambda_X$. Let $\cT=J(K)_\tor$, let $\cC$ be the subgroup of $J(\Qbar)$ generated by the differences of cusps, $\cC(K)=\cC\cap J(K)$, $C=C(X,K)$, and let $\varsigma$ be the action of complex conjugation on $J(\C)$ and on $\Lambda$. For a prime $r\nmid L$ let $T_r$ and $\diamondop r_*$ be the Hecke and diamond operators on $J$ (\Cref{hk:ss:hecke}).
\begin{enumerate}
\item[a)] If $r\equiv1\pmod M$, then $T_r-\diamondop r_*-r$ kills $\cT$, the order of $\cT$ divides $\#J(\F_r)$, and $|\det(T_r-\diamondop r_*-r\mid\Lambda)|=\#J(\F_r)^2$.
\item[b)] If $r\equiv-1\pmod M$, then $T_r-(\diamondop r_*+r)\varsigma$ kills $\cT$ if $r$ is odd, and the elements of odd order of $\cT$ if $r=2$. The order of $\cT$, or of its subgroup of elements of odd order if $r=2$, divides $\#J(\F_{r^2})$, and $|\det((T_r-\diamondop r_*-r)(T_r+\diamondop r_*+r)\mid\Lambda)|=\#J(\F_{r^2})^2$.
\item[c)] We have $\cT\cap\cC=\cC(K)$, and if $\cK\subseteq J(\C)_\tor$ is a finite subgroup containing $\cT$, then the order of $\cT$ divides $|\cC(K)|\cdot|\cK|/|\cK\cap\cC|$.
\item[d)] Let $\ell$ be a prime and $\cK$ as in c), and suppose that $\cC(K)=C$. If every $x\in\cK[\ell^\infty]$ with $\ell x\in C$ lies in $\cC$, then $\cT[\ell^\infty]=C[\ell^\infty]$.
\item[e)] Let $r\nmid L$ be a prime, $f$ the order of $r$ in $(\Z/M\Z)^\times$, and $\cC_r$ the subgroup of $\cC$ fixed by the automorphisms $\sigma$ of $\Qbar$ with $\eps(\sigma)\equiv r^f\pmod L$. If $r$ is odd, then $[\cT:\cC(K)]$ divides $\#J(\F_{r^f})/|\cC_r|$. If $r=2$, the same holds for the prime-to-$2$ parts of these numbers.
\end{enumerate}
Here $J(\F_q)$ means $J_r(\F_q)$, for the reduction $J_r$ of $J$ at $r$.
\end{lemma}

\begin{proof}
By \Cref{cf:lem:twist}, $J$ has good reduction at $r$. Let $\mathfrak r$ be a prime of $K$ above $r$. Its residue field is $\F_{r^f}$, where $f$ is the order of $r$ modulo $M$, as $r\nmid M$. The reduction map $J(K)_\tor\to J_r(\F_{r^f})$ is injective if $r$ is odd \cite[Appendix]{Katz}, and injective on the elements of odd order if $r=2$ \cite[Section 7.3, Proposition 3]{BLR}. By \Cref{thm:ES}, applied to $X$, we have $T_r=\diamondop r_*\Frob+\Ver$ on $J_r$, where $\Frob=\Frob_r$ and $\Ver=\Ver_r$. The degree of an endomorphism of $J$ is the absolute value of its determinant on $\Lambda$, and it does not change under reduction.

a) Here $f=1$, and $r$ is odd as $M\geq3$. For $x\in\cT$ the reduction $\bar x$ is fixed by $\Frob$, so $(T_r-\diamondop r_*-r)\bar x=\Ver\bar x-\Ver\Frob\bar x=0$, and $(T_r-\diamondop r_*-r)x=0$ by the injectivity of reduction. As $\cT$ injects into $J_r(\F_r)$, its order divides $\#J(\F_r)$. On $J_r$ we have
$$T_r-\diamondop r_*-r=(\diamondop r_*-\Ver)(\Frob-1),$$
where the first factor has degree $\#J(\F_r)$ by \Cref{cf:lem:twist}, and so has the second.

b) Here $f=2$, and the Frobenius automorphism of $\mathfrak r$ acts on $K$ as complex conjugation. So for $x\in J(K)$ we have $\Frob\bar x=\overline{\varsigma x}$, and $\Frob^2\bar x=\bar x$. Hence $\Ver\bar x=r\Frob^{-1}\bar x=r\overline{\varsigma x}$, and $(T_r-(\diamondop r_*+r)\varsigma)x$ reduces to $0$. The first two statements follow from the injectivity of reduction. Expanding with $\Ver\Frob=r$ gives
$$(T_r-\diamondop r_*-r)(T_r+\diamondop r_*+r)=(\diamondop{r^2}_*-\Ver_{r^2})(\Frob_{r^2}-1),$$
where the first factor has degree $\#J(\F_{r^2})$ by \Cref{cf:lem:twist}, and so has the second.

c) The first statement holds as $\cC$ consists of torsion points (\Cref{thm:MD}). As $\cT\subseteq\cK$, the group $\cT/(\cT\cap\cC)$ injects into $\cK/(\cK\cap\cC)$, which gives the second.

d) Suppose that $\cT[\ell^\infty]\neq C[\ell^\infty]$. Then $\cT/C$ has an element of order $\ell$, which is represented by some $t\in\cT[\ell^\infty]$, and $\ell t\in C$. As $t\in\cK$, the assumption gives $t\in\cT\cap\cC=\cC(K)=C$, which is a contradiction.

e) Fix a prime of $\Q(\zeta_L)$ above $\mathfrak r$. As $r\nmid L$, it is unramified over $r$, and its arithmetic Frobenius in $\Gal(\Q(\zeta_L)/\Q)$ maps $\zeta_L$ to $\zeta_L^r$. So it acts on the reductions of the points of $J(\Q(\zeta_L))$ as $\Frob$, and its $f$-th power is the restriction to $\Q(\zeta_L)$ of every automorphism $\sigma$ of $\Qbar$ with $\eps(\sigma)\equiv r^f\pmod L$. The cusps of $X$ are defined over $\Q(\zeta_L)$ by \Cref{lem:cusps} c), so $\cC\subseteq J(\Q(\zeta_L))$, and the reductions of the elements of $\cC_r$ are fixed by $\Frob^f$, so they lie in $J_r(\F_{r^f})$, as do the reductions of the elements of $\cT$. If $r$ is odd, reduction is injective on $J(\Q(\zeta_L))_\tor$ \cite[Appendix]{Katz}, so the kernel of $\cT\to J_r(\F_{r^f})/\mathrm{red}(\cC_r)$ is $\cT\cap\cC_r$, which is $\cC(K)$ by c), as $\cC(K)\subseteq\cC_r\subseteq\cC$. So $\cT/\cC(K)$ injects into $J_r(\F_{r^f})/\mathrm{red}(\cC_r)$, and $\mathrm{red}(\cC_r)$ has order $|\cC_r|$. For $r=2$ the same argument applies to the elements of odd order, on which reduction is injective \cite[Section 7.3, Proposition 3]{BLR}.
\end{proof}

\subsection{Seventeen pairs}\label{cf:ss:seventeen}

\begin{proposition}\label{cf:prop:seventeen}
Let $(M,N)$ be one of the sixteen pairs with $3\leq M\mid N$ and $MN\leq64$, or $(M,N)=(6,12)$, and let $K=\Q(\zeta_M)$. Then $J_1(M,N)(K)_\tor=C_K(M,N)$, and this group is given in \Cref{cf:tab:seventeen}.
\end{proposition}

\begin{table}[ht]
\centering
\caption{The groups $J_1(M,N)(\Q(\zeta_M))_\tor=C_K(M,N)$ of \Cref{cf:prop:seventeen}, and the genus $g$ of $X_1(M,N)$}\label{cf:tab:seventeen}
\begin{tabular}{c|c|l}
$(M,N)$ & $g$ & $J_1(M,N)(K)_\tor$\\
\hline
$(3,3)$, $(3,6)$, $(4,4)$, $(5,5)$ & $0$ & $0$\\
$(3,9)$ & $1$ & $(\torz3)^2$\\
$(3,12)$ & $3$ & $\torz3\times(\torz{12})^2$\\
$(3,15)$ & $9$ & $(\torz3)^2\times\torz{24}\times(\torz{96})^2$\\
$(3,18)$ & $10$ & $(\torz3)^4\times(\torz{63})^3$\\
$(3,21)$ & $25$ & $(\torz3)^4\times\torz{21}\times\torz{2184}\times(\torz{8736})^2$\\
$(4,8)$ & $1$ & $\torz2\times\torz4$\\
$(4,12)$ & $5$ & $(\torz2)^3\times\torz4\times(\torz{16})^2$\\
$(4,16)$ & $13$ & $(\torz2)^3\times(\torz4)^2\times\torz{20}\times(\torz{40})^2\times\torz{80}$\\
$(5,10)$ & $4$ & $(\torz{15})^4$\\
$(6,6)$ & $1$ & $\torz2\times\torz6$\\
$(6,12)$ & $9$ & $\torz6\times(\torz{12})^3\times(\torz{24})^2$\\
$(7,7)$ & $3$ & $(\torz2)^3\times(\torz{14})^3$\\
$(8,8)$ & $5$ & $(\torz2)^2\times(\torz4)^2\times(\torz8)^4$
\end{tabular}
\end{table}

\begin{proof}
Let $L=MN$ and $\cT=J_1(M,N)(K)_\tor$. If $N\geq4$, then by \Cref{co:lem:model} we may replace $X_1(M,N)$ by the base change of $X=X_{1,0}(N;L)$ to $K$. So $\cT=J_X(K)_\tor$ and $C_K(M,N)=C(X,K)$, and we write $C=C(X,K)$ and $\cC$ for the subgroup of $J_X(\Qbar)$ generated by the differences of cusps, as in \Cref{cf:lem:bounds}.

\textit{Genus $0$.} At $(3,3)$, $(4,4)$ and $(5,5)$ the curve $X_1(N,N)$ is over $\C$ the curve of $\G(N)$, which has genus $0$ for $N\leq5$ \cite[Theorem 1.5.1 c), Figure 3.4]{DS}. At $(3,6)$ the curve $X=X_{1,0}(6;18)$ has $\mu=36$ and $c_\infty=8$ (\Cref{lem:cusps}), so it has genus $0$ by \Cref{cf:lem:symbols} a).

\textit{Genus $1$.} At $(3,9)$, $(4,8)$ and $(6,6)$ we have $(\mu,c_\infty)=(108,18)$, $(96,16)$ and $(72,12)$, so $X$ has genus $1$ by \Cref{cf:lem:symbols} a). By \Cref{lem:cusps} a) and c), a finite check that we also \gitlink{verification/j1n/seventeen_pairs/CHECKS/rows.py}{compute}, the number of cusps of $X$ that are rational over $K$ is $9$, $8$ and $12$, respectively. As $X$ has genus $1$, the classes $[P-\infty]$ of these cusps $P$ are distinct elements of $C$, so $|C|\geq9$, $8$ and $12$. Let $r=7$, $5$ and $7$, respectively. Then $r\equiv1\pmod M$ and $r\nmid L$, and by \Cref{cf:lem:bounds} a) and Hasse's theorem \cite[Theorem V.1.1]{Sil}, the order of $\cT$ divides $\#J_X(\F_r)\leq(1+\sqrt r)^2$, which is less than $14$, $11$ and $14$. As $C\subseteq\cT$ and $2|C|$ exceeds these bounds, $\cT=C$. We \gitlink{verification/j1n/seventeen_pairs/CHECKS/rows.py}{compute} the invariant factors of $C$ with \Cref{cf:lem:symbols}, as for the other pairs below, and find $C\simeq(\torz3)^2$, $\torz2\times\torz4$ and $\torz2\times\torz6$, respectively (see the recorded \gitlink{verification/j1n/seventeen_pairs/CHECKS/outputs/bounds.normal.out}{output}).

\textit{The other pairs.} For each of the remaining ten pairs we \gitlink{verification/j1n/seventeen_pairs/CHECKS/rows.py}{compute} the following in exact integer arithmetic. With \Cref{cf:lem:symbols} and a prime $r_0\equiv1\pmod L$ we compute $\Lambda_X$, the classes of the cusps, the orders of $\cC$, $\cC(K)$ and $C$, and the invariant factors of $C$, which are those of \Cref{cf:tab:seventeen}. At every pair $|\cC(K)|=|C|$, so $\cC(K)=C$. For the six smallest primes $r\equiv1\pmod M$ not dividing $L$ we compute the matrix of $T_r-\diamondop r_*-r$ on $\Lambda_X$, with $\diamondop r_*[c:d]=[rc:rd]$ and with $T_r$ given on Manin symbols by Merel's formula \cite[Theorem 2]{Merel94}, and $\#J_X(\F_r)$ by \Cref{cf:lem:bounds} a). As the determinant of an integer matrix kills its kernel on $\Lambda_X\otimes\Q/\Z$, the Smith normal form of the stacked matrices modulo the greatest common divisor of these determinants gives the common kernel $\cK$ of these operators, and we compute $|\cK|$ and $|\cK\cap\cC|$. Where this does not suffice, we add the operators of \Cref{cf:lem:bounds} b) at the smallest primes $r\equiv-1\pmod M$ not dividing $L$, with $\varsigma[c:d]=[-c:d]$, together with the numbers $\#J_X(\F_{r^2})$. At $r=2$ we multiply the operator by the largest power of $2$ dividing the greatest common divisor of the determinants at the primes $r\equiv1\pmod M$, and the product kills $\cT$. We then use \Cref{cf:lem:bounds} c), d) and e). The step that concludes at each pair is the following, and the numbers are in the recorded \gitlink{verification/j1n/seventeen_pairs/CHECKS/outputs/bounds.normal.out}{output}, except $|\cK\cap\cC|$ at $(6,12)$.
\begin{center}
\begin{tabular}{p{0.26\textwidth}p{0.64\textwidth}}
pairs & step that concludes\tabularnewline
\hline
\raggedright $(3,12)$, $(4,12)$, $(5,10)$, $(7,7)$, $(8,8)$ & \raggedright The greatest common divisor of the numbers $\#J_X(\F_r)$ is $|C|$.\tabularnewline
$(6,12)$ & \raggedright The greatest common divisor of the $\#J_X(\F_r)$ is $95{,}551{,}488=16|C|$. With the operator of \Cref{cf:lem:bounds} b) at $r=5$ added, $|\cK|=429{,}981{,}696$, and we \gitlink{verification/j1n/seventeen_pairs/CHECKS/split_sensitivity.py}{compute} $|\cK\cap\cC|=47{,}775{,}744$ (recorded \gitlink{verification/j1n/seventeen_pairs/CHECKS/outputs/split-sensitivity.normal.out}{output}), so \Cref{cf:lem:bounds} c) gives that $|\cT|$ divides $9|C|$. Hence $|\cT|=|C|$.\tabularnewline
$(4,16)$ & \raggedright With the operators and numbers of \Cref{cf:lem:bounds} b) at $r=3,7,11,19,23,31$ added, $[\cT:C]$ divides $4$, and \Cref{cf:lem:bounds} d) at $\ell=2$ gives $[\cT:C]=1$.\tabularnewline
$(3,15)$ & \raggedright With \Cref{cf:lem:bounds} b) at $r=2,11,17,23,29,41$, $[\cT:C]$ divides $3$, and \Cref{cf:lem:bounds} e) at $r=31$ gives $[\cT:C]=1$.\tabularnewline
$(3,21)$ & \raggedright With \Cref{cf:lem:bounds} b) at $r=2,5,11,17,23,29$, $[\cT:C]$ divides $9$. See below.\tabularnewline
$(3,18)$ & \raggedright See below.\tabularnewline
\end{tabular}
\end{center}

\textit{The pair $(3,21)$.} Here $L=63$, and we \gitlink{verification/j1n/seventeen_pairs/CHECKS/push.py}{compute} that $\cK[3^\infty]\simeq(\torz3)^{10}$, while $C[3^\infty]\simeq(\torz3)^8$. Let $v_1,v_2\in\cK[3^\infty]$ represent a basis of $\cK[3^\infty]/C[3^\infty]$. Let $Y=X_{1,0}(7;63)$, a curve of genus $13$, and let $\varrho\colon X\to Y$ be the map of degree $2$ over $\Q$ induced by $\GBM{21}{63}\subseteq\GBM7{63}$. We \gitlink{verification/j1n/seventeen_pairs/CHECKS/push.py}{compute} with \Cref{cf:lem:symbols} that the subgroup $\cC_Y[3^\infty]$ of the cuspidal group $\cC_Y$ of $J_Y$ has order $81$, that the automorphisms $\sigma$ of $\Qbar$ with $\eps(\sigma)\equiv13\pmod{63}$ act trivially on it, and that
$$\#J_Y(\F_{13})=1{,}255{,}512{,}796{,}102{,}656=81\cdot15{,}500{,}157{,}976{,}576,$$
by \Cref{cf:lem:twist} and the factorization of $T_{13}-\diamondop{13}_*-13$ in \Cref{thm:ES}, applied to $Y$. The second factor is prime to $3$. Put $A=\cC_Y[3^\infty]$, and fix a prime of $\Q(\zeta_{63})$ above $13$. Reduction is injective on $J_Y(\Q(\zeta_{63}))_\tor$ \cite[Appendix]{Katz}, as $13$ is odd and unramified in $\Q(\zeta_{63})$, and the arithmetic Frobenius of this prime in $\Gal(\Q(\zeta_{63})/\Q)$ maps $\zeta_{63}$ to $\zeta_{63}^{13}$, so it fixes $A$, and the reduction of $A$ lies in $J_Y(\F_{13})[3^\infty]$. As both groups have order $81$, reduction maps $A$ onto $J_Y(\F_{13})[3^\infty]$. As $13\equiv1\pmod3$, the residue field of the prime of $K$ below is $\F_{13}$, so every $x\in J_Y(K)[3^\infty]$ has the same reduction as some $a\in A$, and $x=a$. Hence $J_Y(K)[3^\infty]\subseteq A$. On the other hand, we compute two linear forms on $J_Y[3]$ that vanish on $A[3]$ and take the values $2\mu_1$ and $\mu_1+\mu_2$ modulo $3$ at $\varrho_*(\mu_1v_1+\mu_2v_2)$. Let $x\in\cT[3^\infty]$, and write $x=\mu_1v_1+\mu_2v_2+c$ with $c\in C[3^\infty]$. Then $x-c=\mu_1v_1+\mu_2v_2$ lies in $J_X(K)$, as $C\subseteq\cT$, and it is killed by $3$, as $\cK[3^\infty]$ is. As $\varrho$ is defined over $\Q$, we get $\varrho_*(x-c)\in J_Y(K)[3]\subseteq A[3]$, and the two linear forms vanish at it. Hence $2\mu_1\equiv\mu_1+\mu_2\equiv0\pmod3$, so $\mu_1\equiv\mu_2\equiv0\pmod3$, and $x=c$. So $\cT[3^\infty]=C[3^\infty]$. With $[\cT:C]\mid9$ this gives $\cT=C$.

\textit{The pair $(3,18)$.} We \gitlink{verification/j1n/seventeen_pairs/CHECKS/verify.py}{compute} $\#J_X(\F_7)=1{,}640{,}558{,}367=3^{14}\cdot7^3$. By \Cref{cf:lem:bounds} a), $\cT$ has no elements of prime order $\ell\notin\{3,7\}$, and $|\cT[7^\infty]|\leq7^3=|C[7^\infty]|$, so $\cT[7^\infty]=C[7^\infty]$. In \Cref{app:sec:318} we show that $\cT[3^\infty]=C[3^\infty]$, so $\cT=C$.
\end{proof}

\begin{remark}\label{cf:rem:history}
The equality of \Cref{cf:prop:seventeen} was known at $(3,9)$ and $(6,6)$ \cite[proofs of Theorems 18 and 20]{Najman12}. At $(4,8)$, \cite[proof of Theorem 19]{Najman12} gives $J_1(4,8)(\Q(i))_\tor\simeq\torz2\times\torz4$, which together with the eight $\Q(i)$-rational cusps of $X_1(4,8)$ gives the equality. At $(3,15)$ it is \cite[Section 2.1 and Lemma 11.8]{NajmanDeg10}. At $(4,16)$ and $(6,12)$ the group $C_K(M,N)$ and the inclusion $2J_1(M,N)(K)\subseteq C_K(M,N)$ are in \cite[Lemmas 6.8 and 11.2]{NajmanDeg10}. At $(3,18)$, Bruin and Najman showed that $J_1(3,18)(K)$ has rank $0$ and no points of order $2$ \cite[Section 6, proof of Theorem 8]{BruinNajman16}, the group $C_K(3,18)$ and the inclusion $3J_1(3,18)(K)\subseteq C_K(3,18)$ are in \cite[Section 11.3, Lemma 11.13]{NajmanDeg10}, and \cite[Section 12.4]{NajmanDeg69} notes that the group $J_1(3,18)(K)$ was not known.
\end{remark}

%% file: sections/18_failures.tex
\providecommand{\cC}{\mathcal{C}}

\section{Failure of the equality over cyclotomic fields}\label{fa:sec:fail}

The conclusion of \Cref{cf:thm:away} can fail at a prime $\ell$ that divides $\varphi(M)$ but not $M$. Our main example is the following theorem, where $\ell=2$.

\begin{theorem}\label{fa:thm:2p}
Let $p\equiv7\pmod8$ be a prime, let $F=\Q(\sqrt{-p})$, and let $\sigma$ be the nontrivial automorphism of $F$. Let $P_1$ and $P_2$ be the cusps $0$ and $1/2$ of $X_0(2p)$, and put
$$v_0=\frac{p^2-1}{48}\,[P_1-P_2]\in J_0(2p)(\Q).$$
\begin{enumerate}
\item[a)] The point $v_0$ is the only point of order $2$ of $J_0(2p)(\Q)$, and there is a point $w\in J_0(2p)(F)$ such that $2w=0$ and $\sigma(w)=w+v_0$.
\item[b)] The point $w$ does not lie in $\cC_0(2p)$.
\item[c)] The pull-back of $w$ along the morphism $X_1(2p)\to X_0(2p)$ given by the inclusion $\cF_0(2p)\subseteq\cF_1(2p)$ is a point of order $2$ of $J_1(2p)(F)$ that does not lie in $\cC_1(2p)$. Let $a\geq b\geq1$ be integers. The pull-back of $w$ along the morphism $X_1(p^b,2p^a)\to X_0(2p)$ that maps $(E,P,Q)$ to $E$ with the subgroup generated by $p^{a-1}Q$ is a point of order $2$ of $J_1(p^b,2p^a)(\Q(\zeta_{p^b}))$ that does not lie in the subgroup generated by the classes of the differences of cusps.
\end{enumerate}
\end{theorem}

As $p\equiv3\pmod4$, the field $F$ is the quadratic subfield of $\Q(\zeta_p)$. So for $M=p$ and $K=\Q(\zeta_p)$ the first point of c) lies in $J_1(2p)(K)[2]$ but not in $C_K(1,2p)$, and for $M=p^b$ and $K=\Q(\zeta_{p^b})$ the second point lies in $J_1(p^b,2p^a)(K)[2]$ but not in $C_K(p^b,2p^a)$. In both cases $2$ divides $\varphi(M)$ but not $M$.

Of \Cref{thm:A} we use only the $2$-primary part, to show that $v_0$ is the only rational point of order $2$ (\Cref{fa:lem:v0}). The points of order $2$ of $J_0(2p)$ that are killed by the Hecke operators $T_r$, $r\nmid2p$, form a Galois module of dimension at least $2$ on which $G_\Q$ acts through an elementary abelian $2$-group. This gives a point $w$ with $\sigma(w)=w+v_0$ over a quadratic field unramified outside $2p$, and the reduction of $X_0(2p)$ at $2$ shows that this field is unramified at $2$. We prove \Cref{fa:thm:2p} at the end of \Cref{fa:ss:proof}.

\subsection{The cuspidal group of \texorpdfstring{$X_0(2p)$}{X0(2p)}}\label{fa:ss:cusps}

For a positive integer $N$ and $d\mid N$ we denote by $P_d$ the cusp $1/d$ of $X_0(N)$. So $P_1$ is the cusp $0$, and $P_N$ is the cusp $\infty$.

\begin{lemma}\label{fa:lem:A1}
Let $p\equiv7\pmod8$ be a prime and $n=(p^2-1)/24$. The cusps of $X_0(2p)$ are $P_1$, $P_2$, $P_p$ and $P_{2p}$, and they are rational. The classes
$$c=[P_1-P_2],\qquad c_p=[P_1-P_p],\qquad c_{2p}=[P_1-P_2-P_p+P_{2p}]$$
generate $\cC_0(2p)$, and their orders divide $n$, $(p-1)/2$ and $(p-1)/2$, respectively. In particular, the $2$-primary part of $\cC_0(2p)$ is contained in the subgroup generated by $c$.
\end{lemma}

\begin{proof}
As $2p$ is squarefree, $\gcd(d,2p/d)=1$ for every $d\mid2p$, so by \Cref{prop:Lig} a) the cusps of $X_0(2p)$ are the four cusps $P_d$, $d\mid2p$, and each of them is rational. The group $\cC_0(2p)$ is generated by the classes $[P_1-P_d]$, $d\in\{2,p,2p\}$, and hence by $c$, $c_p$ and $c_{2p}$, as $[P_1-P_{2p}]=c+c_p-c_{2p}$.

Consider the eta quotients
$$f_1=\frac{\eta(z)^p\,\eta(2pz)}{\eta(2z)^p\,\eta(pz)},\qquad f_2=\frac{\eta(z)^8\,\eta(2pz)^4}{\eta(2z)^4\,\eta(pz)^8},\qquad f_3=\Bigl(\frac{\eta(z)\,\eta(2pz)}{\eta(2z)\,\eta(pz)}\Bigr)^{12},$$
whose exponents $(r_1,r_2,r_p,r_{2p})$ are $(p,-p,-1,1)$, $(8,-4,-8,4)$ and $(12,-12,-12,12)$. In the three cases $\sum_\delta r_\delta=0$, the sums $\sum_\delta\delta r_\delta$ are $0$, $0$ and $12(p-1)$, the sums $\sum_\delta(2p/\delta)r_\delta$ are $p^2-1$, $12(p-1)$ and $12(p-1)$, and the products $\prod_\delta\delta^{r_\delta}$ are $2^{1-p}$, $p^{-4}$ and $1$. As $p^2\equiv1\pmod{24}$ and $p$ is odd, it follows from \Cref{prop:Lig} b) that $f_1,f_2,f_3\in\cF_0(2p)$. By \Cref{prop:Lig} c), the order of $f_i$ at $P_d$ is $\frac p{12}\sum_\delta\gcd(d,\delta)^2r_\delta/(d\delta)$, and a direct computation gives
$$\divv(f_1)=n(P_1-P_2),\qquad\divv(f_2)=h(P_1-P_p),\qquad\divv(f_3)=h(P_1-P_2-P_p+P_{2p}),$$
where $h=(p-1)/2$. So the orders of $c$, $c_p$ and $c_{2p}$ divide $n$, $h$ and $h$.

As $p\equiv3\pmod4$, the integer $h$ is odd, so the subgroup $B$ generated by $c_p$ and $c_{2p}$ has odd order $m$. Multiplication by $m$ is a bijection of the $2$-primary part of $\cC_0(2p)$ onto itself, and it maps $\cC_0(2p)$ into the subgroup generated by $c$, as $mB=0$. Hence the $2$-primary part of $\cC_0(2p)$ is contained in the subgroup generated by $c$.
\end{proof}

\subsection{The reduction of \texorpdfstring{$X_0(2p)$}{X0(2p)} at \texorpdfstring{$2$}{2}}\label{fa:ss:two}

We use the following consequence of the intersection theory on regular arithmetic surfaces \cite[Section 9.1]{Liu02}. For a graph $\mathcal G$ with finite vertex set $V$ we denote by $\Delta_{\mathcal G}\colon\Z^V\to\Z^V$ its Laplacian, $(\Delta_{\mathcal G}a)_Y=\sum(a_Y-a_{Y'})$, where the sum runs over the edges at the vertex $Y$ and $Y'$ is the other end of the edge, and by $1_Y\in\Z^V$ the vector that is $1$ at $Y$ and $0$ at the other vertices.

\begin{lemma}\label{fa:lem:multideg}
Let $R$ be a discrete valuation ring with algebraically closed residue field, $X$ a smooth projective geometrically integral curve over $\Frac R$, and $\cX$ a regular, proper and flat model of $X$ over $R$. Suppose that the special fibre of $\cX$ is reduced and that its singular points are ordinary double points, each lying on two distinct irreducible components. Let $I$ be the set of irreducible components of the special fibre, and let $\mathcal G$ be the graph with vertex set $I$ that has, for every singular point, an edge joining the two components through it. For a divisor $D$ on $X$ let $\bar D$ be its closure in $\cX$.
\begin{enumerate}
\item[a)] The map $D\mapsto(\bar D\cdot Y)_{Y\in I}$ induces a homomorphism
$$\mathrm{sp}_\cX\colon\Pic(X)\longrightarrow\Z^I/\Delta_{\mathcal G}(\Z^I).$$
\item[b)] If $P\in X(\Frac R)$ and $\bar P$ meets the special fibre in a smooth point of the special fibre lying on $Y\in I$, then $\mathrm{sp}_\cX([P])$ is the class of $1_Y$.
\end{enumerate}
\end{lemma}

\begin{proof}
a) As $\cX$ is regular, it is projective over $R$ \cite[Theorem 8.3.16]{Liu02}, so the intersection theory of \cite[Section 9.1]{Liu02} applies to it. The closure $\bar D$ is a Cartier divisor, and its intersection numbers $\bar D\cdot Y$ with the components $Y\in I$ are defined and additive in $D$ \cite[Theorem 9.1.12]{Liu02}. Let $Y,Y'\in I$ be distinct, and let $z\in Y\cap Y'$. The ideals of $Y$ and $Y'$ in the local ring of $\cX$ at $z$ contain a uniformizer of $R$, so the local intersection number of $Y$ and $Y'$ at $z$ is the length of the quotient of the local ring of the special fibre at $z$ by the ideals of the two branches through $z$. This length is $1$, as $z$ is an ordinary double point. Hence $Y\cdot Y'$ is the number of edges between $Y$ and $Y'$. The special fibre is reduced, so it is the divisor $\sum_{Y\in I}Y$ of a uniformizer of $R$, and $Y\cdot Y=-\sum_{Y'\neq Y}Y\cdot Y'$ \cite[Proposition 9.1.21]{Liu02}. It follows that $(\sum_Ya_Y\,Y\cdot Y')_{Y'\in I}=-\Delta_{\mathcal G}(a)$ for $a\in\Z^I$. Now let $D$ be the divisor of a nonzero rational function $f$ on $X$. The divisor of $f$ on $\cX$ is $\bar D+\sum_Ya_YY$ for some $a\in\Z^I$, and its intersection number with every $Y'\in I$ is $0$ \cite[Theorem 9.1.12 c)]{Liu02}. Hence $(\bar D\cdot Y')_{Y'\in I}=\Delta_{\mathcal G}(a)$.

b) The closure $\bar P$ is the image of a section of $\cX\to\Spec R$, and it meets the special fibre in one point $z$. Suppose that $z$ is a smooth point of the special fibre lying on $Y$. Then $\bar P\cdot Y'=0$ for $Y'\neq Y$. Near $z$ the component $Y$ is the special fibre, which is the divisor of a uniformizer $\pi$ of $R$, so $\bar P\cdot Y$ is the length of $R/\pi R$, which is $1$ \cite[Theorem 9.1.12 a)]{Liu02}.
\end{proof}

\begin{lemma}\label{fa:lem:paths}
Let $k_1,\dots,k_s$ be positive integers, and let $\mathcal G$ be the graph obtained from two vertices $Y$ and $Y'$ by joining them with $s$ paths of lengths $k_1,\dots,k_s$ whose sets of inner vertices are pairwise disjoint. Let $V$ be the vertex set of $\mathcal G$ and $\lambda$ the least common multiple of $k_1,\dots,k_s$. Then the class of $1_{Y'}-1_Y$ in $\Z^V/\Delta_{\mathcal G}(\Z^V)$ has order $\lambda\sum_{i=1}^s1/k_i$.
\end{lemma}

\begin{proof}
Let $m\in\Z$ and $f\in\Z^V$ with $\Delta_{\mathcal G}f=m(1_{Y'}-1_Y)$. At an inner vertex of the $i$-th path this equation says that $f$ at this vertex is the average of $f$ at its two neighbours. So $f$ changes along the $i$-th path, from $Y$ to $Y'$, by a constant step $\delta_i\in\Z$, and $k_i\delta_i=f(Y')-f(Y)$. Put $\theta=f(Y')-f(Y)$. The equation at $Y'$ reads $\sum_i\delta_i=m$. Hence every $k_i$ divides $\theta$, so $\lambda\mid\theta$, and $m=\theta\sum_i1/k_i$. Conversely, the function $f$ that is $0$ at $Y$ and increases by $\lambda/k_i$ at each step of the $i$-th path satisfies $\Delta_{\mathcal G}f=\lambda(\sum_i1/k_i)(1_{Y'}-1_Y)$. So the multiples of $1_{Y'}-1_Y$ that lie in $\Delta_{\mathcal G}(\Z^V)$ are the multiples of $\lambda\sum_i1/k_i$.
\end{proof}

\begin{lemma}\label{fa:lem:supersingular}
Let $p\equiv7\pmod8$ be a prime and $E_0$ the elliptic curve over $\overline\F_2$ with $j(E_0)=0$. The supersingular points of $X_0(p)_{\overline\F_2}$ are the isomorphism classes $x$ of the pairs $(E_0,C)$, with $C\subseteq E_0$ a subgroup of order $p$. Let $\Aut(E_0,C)$ be the group of automorphisms of $E_0$ that map $C$ to itself, and $k_x=\frac12|\Aut(E_0,C)|$. Then $k_x\in\{1,3\}$ for every $x$, and $\sum_x1/k_x=(p+1)/12$.
\end{lemma}

\begin{proof}
An elliptic curve over $\overline\F_2$ is supersingular if and only if it has no point of order $2$ \cite[Theorem V.3.1 a)]{Sil}. In characteristic $2$ the negative of a point $(x_0,y_0)$ is $(x_0,y_0+a_1x_0+a_3)$. So, by the normal forms of \cite[Proposition A.1.1 c)]{Sil}, a curve with $j\neq0$ has the point $(0,\sqrt{a_6})$ of order $2$, and a curve with $j=0$ has no point of order $2$, as $a_3\neq0$. So $E_0$ is the only supersingular elliptic curve over $\overline\F_2$, and two pairs $(E_0,C)$ and $(E_0,C')$ are isomorphic if and only if $C'=g(C)$ for some $g\in G_0=\Aut(E_0)$. The group $G_0$ has order $24$ \cite[Theorem III.10.1]{Sil}, and $-1\in G_0$ maps every $C$ to itself. Let $\bar G_0=G_0/\{\pm1\}$, of order $12$. The supersingular points of $X_0(p)_{\overline\F_2}$ are the orbits of $\bar G_0$ on the $p+1$ subgroups of order $p$ of $E_0[p]\simeq(\Z/p\Z)^2$, and $k_x$ is the order of the stabilizer of $C$ in $\bar G_0$. Hence $\sum_x1/k_x$ is the sum of the lengths of the orbits divided by $12$, which is $(p+1)/12$.

The ring $\End(E_0)$ has no zero divisors \cite[Proposition III.4.2 c)]{Sil}. So if $g\in G_0$ satisfies $g^2=1$, then $(g-1)(g+1)=0$ and $g=\pm1$. Let $g\in G_0$ map $C$ to itself, with image of order $2$ in $\bar G_0$. Then $g^2=\pm1$ and $g\neq\pm1$, so $g^2=-1$, and $g$ acts on $C\simeq\Z/p\Z$ as multiplication by some $a$ with $a^2\equiv-1\pmod p$, which is impossible as $p\equiv3\pmod4$. So the stabilizers in $\bar G_0$ have odd order dividing $12$, and $k_x\in\{1,3\}$.
\end{proof}

\begin{lemma}\label{fa:lem:model}
Let $p\equiv7\pmod8$ be a prime, let $W=W(\overline\F_2)$ be the ring of Witt vectors of $\overline\F_2$, and $K_0=\Frac W$. Let $\mathfrak M$ be the compactified coarse moduli scheme over $\Z_{(2)}$ of the elliptic curves with a subgroup of order $p$ and a finite locally free subgroup scheme of rank $2$, the scheme of \cite[VI, 6.8]{DR} for the prime $2$, the integer $p$ (which is $n$ in loc. cit.) and the group of upper triangular matrices in $\GL_2(\Z/p\Z)$. Its generic fibre is $X_0(2p)$. Let $R$ be $W$ or the ring of integers of a quadratic extension $K'$ of $K_0$, and let $e=[\Frac R:K_0]$. Resolving the singularities of $\mathfrak M\otimes R$ by blowing up gives a regular, proper and flat model $\cX_R$ of $X_0(2p)_{\Frac R}$ over $R$ with the following properties.
\begin{enumerate}
\item[a)] The special fibre of $\cX_R$ is reduced, and its singular points are ordinary double points, each lying on two distinct irreducible components. These components are two curves $Z$ and $Z'$, each isomorphic to $X_0(p)_{\overline\F_2}$, and $ek_x-1$ projective lines for every supersingular point $x$ of $X_0(p)_{\overline\F_2}$, with $k_x$ as in \Cref{fa:lem:supersingular}. The graph of \Cref{fa:lem:multideg} for $\cX_R$ is obtained from the vertices $Z$ and $Z'$ by joining them, for every $x$, with a path of length $ek_x$ whose inner vertices are the projective lines belonging to $x$.
\item[b)] The closures of the cusps $P_1$ and $P_2$ of $X_0(2p)$ in $\cX_R$ meet the special fibre in smooth points of the special fibre, one of which lies on $Z$ and the other on $Z'$.
\item[c)] If $e=2$, there is an automorphism $\tilde\tau$ of the scheme $\cX_R$ that induces the nontrivial automorphism $\tau$ of $K'$ over $K_0$ on $R$ and on the generic fibre $X_0(2p)_{K'}$, induces an automorphism of the special fibre over $\overline\F_2$, and maps every irreducible component of the special fibre to itself.
\end{enumerate}
\end{lemma}

\begin{proof}
a) By \cite[VI, Th\'eor\`eme 6.9]{DR}, $\mathfrak M$ is smooth over $\Z_{(2)}$ outside the supersingular points of its fibre at $2$, the scheme $\mathfrak M\otimes\overline\F_2$ is the union of two copies $Z$ and $Z'$ of $X_0(p)_{\overline\F_2}$ that cross transversally at one point for every supersingular point $x$ of $X_0(p)_{\overline\F_2}$, and at the crossing point of $x=(E_0,C)$ the scheme $\mathfrak M\otimes W$ is formally isomorphic to $W[[u,v]]/(uv-2^{k_x})$, as $-1\in\Aut(E_0,C)$. If $e=2$, then $K'$ is totally ramified over $K_0$, as the residue field of $K_0$ is algebraically closed. So in both cases $R$ has residue field $\overline\F_2$, and $2=\varepsilon\pi^e$ with $\pi$ a uniformizer and $\varepsilon$ a unit of $R$. Hence $\mathfrak M\otimes R$ is smooth over $R$, and so regular, outside the crossing points, and at the crossing point of $x$ its completed local ring is $R[[u,v]]/(uv-\varepsilon^{k_x}\pi^{ek_x})$, which is a double point of thickness $ek_x$, regular if $ek_x=1$. By \cite[Lemma 10.3.21 and Corollary 10.3.25]{Liu02} (see also \cite[VI, Rappel 6.13]{DR} for $R=W$), resolving these points by successive blowing-ups of the singular points gives a regular scheme $\cX_R$, proper and flat over $R$, whose special fibre is reduced and is obtained from $\mathfrak M\otimes\overline\F_2$ by replacing the crossing point of every $x$ by a chain of $ek_x-1$ projective lines that meet each other and the two branches through the point transversally. This proves a).

b) The cusps are rational and $\mathfrak M$ is proper over $\Z_{(2)}$, so their closures in $\mathfrak M$ are sections, and their closures in $\mathfrak M\otimes R$ are obtained by base change. These sections meet the fibre at $2$ in points with $j=\infty$, which are not supersingular, as the supersingular points have $j=0$. So they meet it in points where $\mathfrak M$ is smooth over $\Z_{(2)}$, which lie on only one of $Z$ and $Z'$ and are not changed by the resolution.

Let $\mathfrak M_0$ be the compactified coarse moduli scheme over $\Z_{(2)}$ of the elliptic curves with a subgroup of order $p$, a smooth model of $X_0(p)$ \cite[VI, Proposition 6.7]{DR}, let $\psi\colon\mathfrak M\to\mathfrak M_0$ be the finite morphism that forgets the subgroup of order $2$, and let $\bar0$ be the closure in $\mathfrak M_0$ of the cusp $0$ of $X_0(p)$. As $\psi$ is finite, it maps each of $Z$ and $Z'$ onto the irreducible curve $\mathfrak M_0\otimes\overline\F_2$, so there are points $z\in Z$ and $z'\in Z'$ above the point $\bar0\otimes\overline\F_2$. They are distinct, as $Z$ and $Z'$ meet only at supersingular points, which do not lie above this point. The cusps of $X_0(2p)$ above $0$ are $P_1$ and $P_2$, and as $\psi$ maps no component of the special fibre to a point, the Cartier divisor $\psi^*(\bar0)$ has no vertical components. So its support $\psi^{-1}(\bar0)$ is the union of the closures $\bar P_1$ and $\bar P_2$ of $P_1$ and $P_2$. Each $\bar P_i$ meets the special fibre in one point, so one of them passes through $z$ and the other through $z'$.

c) Suppose that $e=2$. The automorphism $\mathrm{id}\times\tau$ of $\mathfrak M\otimes R=(\mathfrak M\otimes W)\times_{\Spec W}\Spec R$ induces $\tau$ on the generic fibre. It induces the identity on the special fibre, as $\tau$ induces the identity on $R/\pi R=\overline\F_2$, every element of which is the image of an element of $W$. An automorphism maps the set of the singular points to itself, so by the universal property of blowing up \cite[Proposition 8.1.15]{Liu02}, $\mathrm{id}\times\tau$ lifts through each of the successive blowing-ups, and so to an automorphism $\tilde\tau$ of $\cX_R$. It induces $\tau$ on $R$ and on the generic fibre, and an automorphism of the special fibre over $\overline\F_2$. As the resolution map $\cX_R\to\mathfrak M\otimes R$ is compatible with $\tilde\tau$ and $\mathrm{id}\times\tau$, which is the identity on the special fibre, $\tilde\tau$ maps $Z$ and $Z'$ to themselves, and the set of the projective lines above every crossing point to itself. So it induces an automorphism of each path of a) that fixes the two ends of the path, and hence every vertex of the path.
\end{proof}

\begin{lemma}\label{fa:lem:C3}
Let $p\equiv7\pmod8$ be a prime, $n=(p^2-1)/24$, and let $\cX_R$ be a model as in \Cref{fa:lem:model}. Then $\ord_2(n)\geq1$, where $\ord_2$ is the $2$-adic valuation, and the order of $\mathrm{sp}_{\cX_R}([P_1-P_2])$ has $2$-adic valuation $\ord_2(n)$.
\end{lemma}

\begin{proof}
By \Cref{fa:lem:multideg} b) and \Cref{fa:lem:model} b), $\mathrm{sp}_{\cX_R}([P_1-P_2])$ is the class of $\pm(1_{Z'}-1_Z)$. By \Cref{fa:lem:model} a) and \Cref{fa:lem:paths}, its order is $eL\sum_x1/(ek_x)=L\sum_x1/k_x$, where $L$ is the least common multiple of the $k_x$. By \Cref{fa:lem:supersingular}, $L$ is odd and $\sum_x1/k_x=(p+1)/12$, so the order has $2$-adic valuation $\ord_2(p+1)-2$. As $p\equiv3\pmod4$, $\ord_2(p-1)=1$, so $\ord_2(n)=\ord_2(p+1)-2$, which is at least $1$, as $8\mid p+1$.
\end{proof}

\begin{lemma}\label{fa:lem:v0}
Let $p\equiv7\pmod8$ be a prime, $n=(p^2-1)/24$, $c=[P_1-P_2]\in J_0(2p)(\Q)$ and $v_0=(n/2)c$. Then $v_0$ has order $2$ and is the only element of order $2$ of $\cC_0(2p)$, and $J_0(2p)(\Q)[2]=\{0,v_0\}$. For every model $\cX_R$ as in \Cref{fa:lem:model}, $\mathrm{sp}_{\cX_R}(v_0)\neq0$.
\end{lemma}

\begin{proof}
By \Cref{fa:lem:A1}, $nc=0$, so $2v_0=0$. Let $\cX_R$ be a model as in \Cref{fa:lem:model}. Then $\mathrm{sp}_{\cX_R}(v_0)=(n/2)\,\mathrm{sp}_{\cX_R}(c)$, and by \Cref{fa:lem:C3} the order of $\mathrm{sp}_{\cX_R}(c)$ does not divide $n/2$, as $\ord_2(n/2)<\ord_2(n)$. So $\mathrm{sp}_{\cX_R}(v_0)\neq0$, and $v_0$ has order $2$. By \Cref{fa:lem:A1}, the $2$-primary part of $\cC_0(2p)$ is contained in the cyclic group generated by $c$, so $v_0$ is its only element of order $2$. As all the cusps of $X_0(2p)$ are rational, every cuspidal divisor is $G_\Q$-stable, and $C_0(2p)=\cC_0(2p)$. By the $2$-primary part of \Cref{thm:A}, $J_0(2p)(\Q)[2]\subseteq C_0(2p)$, and hence $J_0(2p)(\Q)[2]=\{0,v_0\}$.
\end{proof}

\subsection{Points of order \texorpdfstring{$2$}{2} killed by the Hecke operators}\label{fa:ss:hecke}

For $N\geq1$ we denote by $J_0(N)[\mathfrak m]$ the group of the points $x\in J_0(N)(\Qbar)$ such that $2x=0$ and $T_rx=0$ for every prime $r\nmid N$, where $T_r$ is the endomorphism of $J_0(N)$ induced by the Hecke correspondence of \Cref{hk:ss:hecke}. As the $T_r$ are defined over $\Q$ (\Cref{thm:ES}), this group is stable under $G_\Q$.

\begin{lemma}\label{fa:lem:noncyclic}
Let $\Lambda$ be a free $\Z_2$-module of finite rank with a perfect alternating bilinear form $\langle\ ,\ \rangle\colon\Lambda\times\Lambda\to\Z_2$. Let $\mathbb T$ be a commutative $\Z_2$-subalgebra of $\End(\Lambda)$ whose elements are self-adjoint for $\langle\ ,\ \rangle$, and let $\mathfrak m$ be a maximal ideal of $\mathbb T$. Then the dimension of $\Lambda/\mathfrak m\Lambda$ over $\mathbb T/\mathfrak m$ is not $1$.
\end{lemma}

\begin{proof}
For $x\in\Lambda$ and $a,b\in\mathbb T$ we have
$$\langle ax,bx\rangle=\langle x,abx\rangle=-\langle abx,x\rangle=-\langle x,abx\rangle,$$
as $a$ and $ab$ are self-adjoint and the form is alternating. As $\Z_2$ has no $2$-torsion, $\langle ax,bx\rangle=0$, so the form vanishes on $\mathbb Tx$.

Suppose that $\Lambda/\mathfrak m\Lambda$ has dimension $1$ over $\mathbb T/\mathfrak m$, and let $x\in\Lambda$ lift a generator. Then $\Lambda=\mathbb Tx+\mathfrak m\Lambda$, so the $\mathbb T$-module $\Lambda/\mathbb Tx$ is equal to its product with $\mathfrak m$, and it is finitely generated, as $\Lambda$ is a finitely generated $\Z_2$-module. By Nakayama's lemma \cite[Tag 00DV]{stacks}, there is $s\in1+\mathfrak m$ with $s\Lambda\subseteq\mathbb Tx$. For $y,z\in\Lambda$ we get $\langle s^2y,z\rangle=\langle sy,sz\rangle=0$, as $s$ is self-adjoint. As the form is perfect, $s^2=0$, which is a contradiction, as $s^2\in1+\mathfrak m$ and $\mathfrak m\neq\mathbb T$.
\end{proof}

\begin{lemma}\label{fa:lem:A2}
Let $N\geq1$. If $J_0(N)[\mathfrak m]\neq0$, then $\dim_{\F_2}J_0(N)[\mathfrak m]\geq2$.
\end{lemma}

\begin{proof}
Let $\Lambda_0=H_1(X_0(N)(\C),\Z)$, with the intersection pairing $\langle\ ,\ \rangle$. By \cite[Section 11.1]{BirkenhakeLange}, $\Lambda_0$ has a basis in which the matrix of $\langle\ ,\ \rangle$ is $\bigl(\begin{smallmatrix}0&-1_g\\1_g&0\end{smallmatrix}\bigr)$, where $g$ is the genus, so the pairing is alternating and perfect. Also $J_0(N)(\C)=H^0(X_0(N)(\C),\Omega^1)^\vee/\Lambda_0$, and the alternating form of the canonical polarization is $-\langle\ ,\ \rangle$ on $\Lambda_0$ \cite[Section 11.1]{BirkenhakeLange}. The endomorphisms of $J_0(N)$ act on $\Lambda_0$ by their rational representations, and $J_0(N)[2]=\frac12\Lambda_0/\Lambda_0\simeq\Lambda_0/2\Lambda_0$ compatibly with them. By \cite[Propositions 5.1.1 a) and 11.5.3]{BirkenhakeLange}, the adjoint for $\langle\ ,\ \rangle$ of the endomorphism induced by a correspondence is the endomorphism induced by the transposed correspondence. For a prime $r\nmid N$, the transposed correspondence of $T_r$ is $\diamondop r_*^{-1}T_r$ (see the proof of \Cref{lem:hecke1} a)), which is $T_r$, as the diamond operators are trivial on $X_0(N)$ (\Cref{hk:ss:diamond}). So the $T_r$ act on $\Lambda_0$ by self-adjoint endomorphisms. They commute with each other \cite[Proposition 5.2.4 and Section 6.3]{DS}.

Let $\Lambda=\Lambda_0\otimes\Z_2$, let $\mathbb T$ be the $\Z_2$-subalgebra of $\End(\Lambda)$ generated by the $T_r$, $r\nmid N$, and $\mathfrak m$ the ideal of $\mathbb T$ generated by $2$ and the $T_r$. The algebra $\mathbb T$ is commutative, and its elements are self-adjoint, as sums and products of commuting self-adjoint endomorphisms are self-adjoint. As $\mathbb T$ is generated by $1$ and the $T_r$, the quotient $\mathbb T/\mathfrak m$ is $0$ or $\F_2$. The pairing induces a perfect pairing on $\Lambda_0/2\Lambda_0$, and as the $T_r$ are self-adjoint, an element of $\Lambda_0/2\Lambda_0$ is killed by all $T_r$ if and only if it is orthogonal to the subspace generated by the images of the $T_r$. So
$$\dim_{\F_2}J_0(N)[\mathfrak m]=\dim_{\F_2}\Lambda/\mathfrak m\Lambda.$$
If $J_0(N)[\mathfrak m]\neq0$, then $\mathfrak m$ is a maximal ideal with $\mathbb T/\mathfrak m=\F_2$, and the dimension is at least $2$ by \Cref{fa:lem:noncyclic}.
\end{proof}

\begin{lemma}\label{fa:lem:A3}
Let $p$ be an odd prime and $J=J_0(2p)$. Then $J(\Q)[2]\subseteq J[\mathfrak m]$, and the points of $J[\mathfrak m]$ are defined over $\Q(\sqrt{-1},\sqrt2,\sqrt p)$.
\end{lemma}

\begin{proof}
Let $r\nmid2p$ be a prime and $G\in G_\Q$ a Frobenius element at $r$. As $r$ is odd, \Cref{thm:ES} shows that the action of $G_\Q$ on $J[2]$ is unramified at $r$, and that $T_r=G+rG^{-1}$ on $J[2]$. If $v\in J(\Q)[2]$, then $T_rv=(1+r)v=0$, as $r$ is odd. So $J(\Q)[2]\subseteq J[\mathfrak m]$. On $J[\mathfrak m]$ we have $0=T_r=G+rG^{-1}$, so $G^2=-r$, which is the identity on $J[\mathfrak m]$, as $r$ is odd.

Let $L_{\mathfrak m}$ be the field generated by the coordinates of the points of $J[\mathfrak m]$. It is a finite Galois extension of $\Q$, unramified outside $2$ and $p$. By the Chebotarev density theorem every element of $\Gal(L_{\mathfrak m}/\Q)$ is the restriction of a Frobenius element at some prime $r\nmid2p$, so its square is the identity. Hence $\Gal(L_{\mathfrak m}/\Q)$ is an elementary abelian $2$-group, and $L_{\mathfrak m}$ is a compositum of quadratic fields unramified outside $2$ and $p$. Such a field is $\Q(\sqrt d)$ with $d\in\{-1,\pm2,\pm p,\pm2p\}$, as the discriminant of $\Q(\sqrt d)$ for a squarefree integer $d$ is $d$ or $4d$. So $L_{\mathfrak m}\subseteq\Q(\sqrt{-1},\sqrt2,\sqrt p)$.
\end{proof}

\begin{lemma}\label{fa:lem:A4}
Let $p$ be an odd prime and $J=J_0(2p)$, and suppose that $J(\Q)[2]=\{0,v\}$ with $v\neq0$. Then there are $d\in\{-1,\pm2,\pm p,\pm2p\}$ and $w\in J(\Q(\sqrt d))$ such that $2w=0$ and $\iota_d(w)=w+v$, where $\iota_d$ is the nontrivial automorphism of $\Q(\sqrt d)$.
\end{lemma}

\begin{proof}
Let $L_{\mathfrak m}$ be the field generated by the coordinates of the points of $J[\mathfrak m]$, and $\mathcal H=\Gal(L_{\mathfrak m}/\Q)$, which is a $2$-group by \Cref{fa:lem:A3}. By \Cref{fa:lem:A3}, $v\in J[\mathfrak m]$, so $J[\mathfrak m]\neq0$, and $\dim_{\F_2}J[\mathfrak m]\geq2$ by \Cref{fa:lem:A2}. The subgroup of $J[\mathfrak m]$ fixed by $\mathcal H$ is $J[\mathfrak m]\cap J(\Q)=\{0,v\}$. The $2$-group $\mathcal H$ acts on the nonzero $\F_2$-vector space $J[\mathfrak m]/\{0,v\}$, whose number of elements is even. The orbits of length greater than $1$ have even length, so the number of fixed elements is even, and as $0$ is fixed, $\mathcal H$ fixes a nonzero element. Let $w\in J[\mathfrak m]$ be a lift of it. Then $w\notin\{0,v\}$, and $\gamma(w)-w\in\{0,v\}$ for every $\gamma\in\mathcal H$. As $v$ is fixed by $\mathcal H$, the map $\gamma\mapsto\gamma(w)-w$ is a homomorphism from $\mathcal H$ to the group $\{0,v\}$, and it is nontrivial, as $w$ is not fixed. Its kernel has index $2$, and its fixed field is a quadratic subfield $\Q(\sqrt d)$ of $L_{\mathfrak m}$ with $w\in J(\Q(\sqrt d))$ and $\iota_d(w)=w+v$. By \Cref{fa:lem:A3}, $\Q(\sqrt d)\subseteq\Q(\sqrt{-1},\sqrt2,\sqrt p)$, whose quadratic subfields are the fields $\Q(\sqrt d)$ with $d\in\{-1,\pm2,\pm p,\pm2p\}$.
\end{proof}

\subsection{Pull-backs and the proof of \texorpdfstring{\Cref{fa:thm:2p}}{the theorem}}\label{fa:ss:proof}

\begin{lemma}\label{fa:lem:pullback}
Let $k$ be a field, $f\colon Y\to X$ a finite morphism of odd degree of smooth projective geometrically integral curves over $k$, with Jacobians $J_Y$ and $J_X$, and let $S_Y\subseteq Y(\bar k)$ and $S_X\subseteq X(\bar k)$ be finite sets with $f(S_Y)\subseteq S_X$. Let $C_Y\subseteq J_Y(\bar k)$ and $C_X\subseteq J_X(\bar k)$ be the subgroups generated by the classes of the differences of points of $S_Y$ and of $S_X$. Let $w\in J_X(\bar k)$ with $2w=0$ and $w\notin C_X$. Then $f^*w$ has order $2$ and does not lie in $C_Y$. If $w\in J_X(k')$ for a field $k'$ with $k\subseteq k'\subseteq\bar k$, then $f^*w\in J_Y(k')$.
\end{lemma}

\begin{proof}
Let $m$ be the degree of $f$. The homomorphisms $f^*\colon J_X\to J_Y$ and $f_*\colon J_Y\to J_X$ induced by pull-back and push-forward of divisors satisfy $f_*f^*=m$ \cite[Proposition II.3.6 e) and Remark II.3.7]{Sil}. So $2f^*w=f^*(2w)=0$ and $f_*f^*w=mw=w$, as $m$ is odd. For $y,y'\in S_Y$ we have $f_*[y-y']=[f(y)-f(y')]$, so $f_*(C_Y)\subseteq C_X$. As $w\notin C_X$, it follows that $f^*w\notin C_Y$. In particular $f^*w\neq0$, so $f^*w$ has order $2$. The last statement holds as $f^*$ is defined over $k$.
\end{proof}

\begin{lemma}\label{fa:lem:degrees}
Let $p\equiv3\pmod4$ be a prime.
\begin{enumerate}
\item[a)] The morphism $X_1(2p)\to X_0(2p)$ given by the inclusion $\cF_0(2p)\subseteq\cF_1(2p)$ has degree $(p-1)/2$ and maps cusps to cusps.
\item[b)] Let $a\geq b\geq1$ be integers. The morphism $X_1(p^b,2p^a)\to X_0(2p)$ over $\Q(\zeta_{p^b})$ that maps $(E,P,Q)$ to $E$ with the subgroup generated by $p^{a-1}Q$ has degree $p^{b+2(a-1)}(p-1)/2$ and maps cusps to cusps.
\end{enumerate}
In particular, both degrees are odd.
\end{lemma}

\begin{proof}
a) The degree is the index of $\{\pm1\}\G_1(2p)$ in $\G_0(2p)$, which is $\varphi(2p)/2=(p-1)/2$. The morphism is induced by the identity of $\HH^*$, so it maps cusps to cusps.

b) Let $E$ be an elliptic curve over $\C$ with $\Aut(E)=\{\pm1\}$, and $C\subseteq E$ a cyclic subgroup of order $2p$. The points of $X_1(p^b,2p^a)$ above the point $(E,C)$ of $X_0(2p)$ are the classes modulo $\pm1$ of the pairs $(P,Q)$ such that $Q$ has order $2p^a$ and $p^{a-1}Q$ generates $C$, and $P$ has order $p^b$, the subgroups generated by $P$ and by $Q$ meet trivially, and $e_{p^b}(P,R)=\zeta_{p^b}$, where $R=2p^{a-b}Q$. There are $\varphi(2p)=p-1$ generators $Q_0$ of $C$, and for each of them $p^{2(a-1)}$ points $Q$ with $p^{a-1}Q=Q_0$, all of order $2p^a$. For each such $Q$ the point $R$ has order $p^b$, so the points $P\in E[p^b]$ with $e_{p^b}(P,R)=\zeta_{p^b}$ form a coset of the kernel of $e_{p^b}(\cdot,R)$, which has $p^b$ elements. Each such $P$ has order $p^b$. The intersection of the subgroups generated by $P$ and by $Q$ is contained in the subgroup generated by $R$, and if $kP=jR$, then $\zeta_{p^b}^k=e_{p^b}(kP,R)=e_{p^b}(jR,R)=1$, so $kP=0$. Hence there are $(p-1)p^{2(a-1)}p^b$ pairs $(P,Q)$, and $-1$ acts freely on them, which gives the degree. The morphism commutes with the maps to the $j$-line, so it maps cusps to cusps. As $p\equiv3\pmod4$, both degrees are odd.
\end{proof}

\begin{proof}[Proof of \Cref{fa:thm:2p}]
Let $J=J_0(2p)$. By \Cref{fa:lem:v0}, $v_0$ has order $2$ and $J(\Q)[2]=\{0,v_0\}$. By \Cref{fa:lem:A4}, there are $d\in\{-1,\pm2,\pm p,\pm2p\}$ and $w\in J(\Q(\sqrt d))$ such that $2w=0$ and $\iota_d(w)=w+v_0$.

Suppose that $\Q(\sqrt d)$ is ramified at $2$. Let $W$ and $K_0$ be as in \Cref{fa:lem:model}. The normalized valuation of $K_0$ has value group $\Z$ and extends the $2$-adic valuation, so every finite extension of $\Q_2$ contained in $K_0$ is unramified, and $\sqrt d\notin K_0$. So $K'=K_0(\sqrt d)$ is a quadratic extension of $K_0$, and its nontrivial automorphism $\tau$ over $K_0$ restricts to $\iota_d$ on $\Q(\sqrt d)$. Hence $\tau(w)=w+v_0$ in $J(K')$. Let $R$ be the ring of integers of $K'$, let $\cX_R$ and $\tilde\tau$ be as in \Cref{fa:lem:model}, and let $\mathrm{sp}=\mathrm{sp}_{\cX_R}$ be the homomorphism of \Cref{fa:lem:multideg}. As $X_0(2p)$ has rational points, $J(K')$ is the group of classes of divisors of degree $0$ on $X_0(2p)_{K'}$ \cite[Theorem 1.1]{Mil}, so $\mathrm{sp}$ is defined on $J(K')$. For a divisor $D$ on $X_0(2p)_{K'}$, the closure of $\tau(D)$ in $\cX_R$ is $\tilde\tau(\bar D)$, and $\tilde\tau(\bar D)\cdot Y=\bar D\cdot Y$ for every component $Y$ of the special fibre, as $\tilde\tau$ maps $Y$ to itself and induces an automorphism of $Y$ over $\overline\F_2$ (\Cref{fa:lem:model} c)). So $\mathrm{sp}(\tau(x))=\mathrm{sp}(x)$ for every $x\in J(K')$, and $\mathrm{sp}(v_0)=\mathrm{sp}(\tau(w))-\mathrm{sp}(w)=0$. This contradicts \Cref{fa:lem:v0}.

Hence $\Q(\sqrt d)$ is unramified at $2$, so $d\equiv1\pmod4$. As $p\equiv3\pmod4$, the only such $d$ among $-1,\pm2,\pm p,\pm2p$ is $-p$. So $\Q(\sqrt d)=F$ and $\iota_d=\sigma$, which proves a).

All the cusps of $X_0(2p)$ are rational (\Cref{fa:lem:A1}), so $\cC_0(2p)\subseteq J(\Q)$. As $\sigma(w)=w+v_0\neq w$, the point $w$ is not rational, so it does not lie in $\cC_0(2p)$, which proves b).

The field $F$ is the quadratic subfield of $\Q(\zeta_p)$, and $\Q(\zeta_p)\subseteq\Q(\zeta_{p^b})$. By \Cref{fa:lem:degrees}, the two morphisms of c) have odd degree and map cusps to cusps. So c) follows from b) and \Cref{fa:lem:pullback}, applied with $k=\Q$ and $k'=F$ to the first morphism, and with $k=k'=\Q(\zeta_{p^b})$ to the second.
\end{proof}

For $p=7$ the curve $X_1(14)$ has genus $1$, and $J_1(14)(\Q(\zeta_7))_\tor$ can be determined completely. Kazanc\i{}o\u{g}lu and Sadek \cite[Table 9]{KazSadek} found that $X_1(14)(\Q(\zeta_7))_\tor\simeq\torz2\times\torz{18}$, and Takagi's formula for the order of the cuspidal group of $X_1(2p)$ \cite[Theorem 5.2]{Takagi12} gives $|\cC_1(14)|=18$. The following proposition identifies the cuspidal part of this group, and shows that a complement is generated by the point of order $2$ of \Cref{fa:thm:2p} c), which exists for every prime $p\equiv7\pmod8$.

\begin{proposition}\label{fa:prop:excluded}
Let $K=\Q(\zeta_7)$. Then $J_1(14)(K)_\tor$ has order $36$ and is the direct sum of $C_K(1,14)=\cC_1(14)$, of order $18$, and of a group of order $2$ generated by a point outside $\cC_1(14)$. In particular, the $2$-primary parts of $C_K(1,14)$ and of $J_1(14)(K)_\tor$ have orders $2$ and $4$.
\end{proposition}

\begin{proof}
By \Cref{lem:cusps} c), an element of $\Gal(\Qbar/K)$ acts on the cusps of $X_1(14)$ through a unit $u\in(\Z/14\Z)^\times$ with $u\equiv1\pmod7$, so $u=1$, and every cusp is defined over $K$. Hence $C_K(1,14)=\cC_1(14)$, which has order $18$ \cite[Theorem 5.2]{Takagi12}. The curve $X_1(14)$ has genus $1$ and rational points, so it is isomorphic to $J_1(14)$ over $\Q$, and $J_1(14)(K)_\tor$ has order $36$ \cite[Table 9]{KazSadek}. By \Cref{fa:thm:2p} c) for $p=7$, there is a point $y\in J_1(14)(\Q(\sqrt{-7}))\subseteq J_1(14)(K)$ of order $2$ that does not lie in $\cC_1(14)$. So $\cC_1(14)\cap\langle y\rangle=0$, and $\cC_1(14)\oplus\langle y\rangle$ has order $36$, hence it is $J_1(14)(K)_\tor$.
\end{proof}

\subsection{Fixed cuspidal classes at small levels}\label{fa:ss:28}

For $N\geq1$ and a number field $K$ we denote by $\cC_1(N)(K)$ the subgroup of the elements of $\cC_1(N)$ that are fixed by $\Gal(\Qbar/K)$. It contains $C_K(1,N)$. Recall that $[x,y]$ denotes the cusp $x/y$ (\Cref{hk:ss:diamond}).

\begin{proposition}\label{fa:prop:28}
Let $N\geq5$ be such that $X_1(N)$ has genus at most $10$, i.e. $N\leq22$ or $N\in\{24,26,28,30\}$, let $M\mid N$ and $K=\Q(\zeta_M)$. If $(N,M)$ is not $(28,7)$ or $(28,14)$, then $\cC_1(N)(K)=C_K(1,N)$. If $(N,M)$ is $(28,7)$ or $(28,14)$, then $K=\Q(\zeta_7)$, the group $C_K(1,28)$ has index $2$ in $\cC_1(28)(K)$, and the class of $234([0,1]-[1,7])$ lies in $\cC_1(28)(K)$, has order $2$ and does not lie in $C_K(1,28)$.
\end{proposition}

\begin{proof}
The genus of $X_1(N)$ for $N\geq5$ is $g=1+\mu/12-c_\infty/2$, where $\mu=\frac12N^2\prod_{q\mid N}(1-q^{-2})$, the product running over the primes $q\mid N$, and $c_\infty=\frac12\sum_{\delta\mid N}\varphi(\delta)\varphi(N/\delta)$ is the number of cusps \cite[Theorem 3.1.1 and Figure 3.3]{DS}. We \gitlink{verification/j1n/fixed_classes/CHECKS/rows_all.py}{compute} with this formula that the levels $5\leq N<1000$ with $g\leq10$ are those of the statement, which give $92$ pairs $(N,M)$. For $N\geq1000$ we have $\mu>0.3N^2$, as $\prod_{q\mid N}(1-q^{-2})>\prod_q(1-q^{-2})=6/\pi^2$, and $c_\infty\leq\frac12N\nu(N)\leq N^{3/2}$, where $\nu(N)\leq2\sqrt N$ is the number of divisors of $N$. So $g>0.025N^2-\frac12N^{3/2}=N^{3/2}(0.025\sqrt N-\frac12)>10$.

Let $(N,M)$ be one of the $92$ pairs. We apply \Cref{cf:lem:symbols} c) with $B=L=N$, so that $X=X_1(N)$, and with a prime $r\equiv1\pmod N$, to compute the classes of the divisors $P-\infty$, $P$ a cusp, with modular symbols. The description of $\cC$, of $\cC(K)$ and of $C(X,K)$ after \Cref{cf:lem:symbols}, by the kernel of $\xi\mapsto(\sigma_i\xi-\xi)_i$ and by the sums over the $\Gal(\Qbar/K)$-orbits of cusps, then gives the orders of $\cC_1(N)$, of $\cC_1(N)(K)$ and of $C_K(1,N)$ as indices of lattices computed from integer matrices.

We \gitlink{verification/j1n/fixed_classes/CHECKS/fixed_stable.py}{compute} in this way, in exact arithmetic, the orders of $\cC_1(N)$, of $\cC_1(N)(K)$ and of $C_K(1,N)$ for the $92$ pairs. The index of $C_K(1,N)$ in $\cC_1(N)(K)$ is $1$, except at $(28,7)$ and $(28,14)$, where $|\cC_1(28)(K)|=1345683456=2|C_K(1,28)|$. At these two pairs we \gitlink{verification/j1n/fixed_classes/CHECKS/fixed_stable.py}{compute} that the class of $234([0,1]-[1,7])$ has order $2$, that it is fixed by $\Gal(\Qbar/K)$, and that together with $C_K(1,28)$ it generates a group of order $2|C_K(1,28)|$.
\end{proof}

So for $K=\Q(\zeta_7)$ the group $J_1(28)(K)[2]$ is not contained in $C_K(1,28)$, and at $(N,M,d)=(28,7,1)$ the conclusion of \Cref{cf:thm:away} fails at $\ell=2$ as well. Unlike the points of \Cref{fa:thm:2p}, the point of order $2$ of \Cref{fa:prop:28} lies in the cuspidal group.

%% file: sections/19_questions.tex
\section{Open questions}\label{op:sec:open}

We end with some questions that our methods leave open.

\begin{question}\label{op:q:1}
Let $N\geq1$ and let $H$ be a subgroup of $(\Z/N\Z)^\times$ containing $-1$. Is every element of $\cC_H(N)$ that is fixed by $G_\Q$ the class of a $G_\Q$-stable divisor supported on the cusps, i.e. is $\cC_H(N)(\Q)=C_H(N)$?
\end{question}

As $C_H(N)\subseteq\cC_H(N)(\Q)\subseteq J_H(N)(\Q)_\tor$, the answer is yes whenever $J_H(N)(\Q)_\tor=C_H(N)$, so \Cref{thm:A,thm:B} give it for $X_0(N)$ and $X_1(N)$. For arbitrary $H$ the answer is yes if $N$ is a prime power (\Cref{co:cor:P}), if $N\leq400$ (\Cref{fx:prop:pairs} a)), and if $4\nmid N$ and $N$ has at most two odd prime divisors (\Cref{fx:thm:two}). By \Cref{thm:H}, only $2$ and $3$ can divide the order of $\cC_H(N)(\Q)/C_H(N)$. Its $3$-primary part is zero if $N$ has at most two prime divisors different from $3$ (\Cref{fx:thm:two} a)), and at further levels prime to $3$ by \Cref{fx:thm:several}.
Note that \Cref{op:q:1} concerns only the cuspidal group. By \Cref{co:prop:groups,fx:prop:pairs}, already at level $80$ there is a group $H$ for which $J_H(80)(\Q)$ has a torsion point that does not lie in $\cC_H(80)$ (\Cref{fx:rem:eighty}), and at level $195$ we showed this with an explicit closed path (\Cref{in:prop:example} and \Cref{in:rem:minimal}).

\begin{problem}\label{op:pr:2}
Let $d\mid M\mid N$, let $K=\Q(\zeta_M)$, and let $\ell$ be a prime dividing $M\varphi(M)$. Determine the $\ell$-primary part of $J_1(d,N)(K)_\tor/C_K(d,N)$.
\end{problem}

By \Cref{cf:thm:away}, the $\ell$-primary part of this group is zero for every prime $\ell\nmid M\varphi(M)$, and by \Cref{cf:prop:seventeen} the whole group is zero at the seventeen pairs of that proposition, where $d=M$. For $\ell=2$ it is not zero at $(N,M,d)=(2p,p,1)$ and at $(2p^a,p^b,p^b)$, $a\geq b\geq1$, for every prime $p\equiv7\pmod8$, as the points of order $2$ of \Cref{fa:thm:2p} c) lie outside the cuspidal group, and at $(14,7,1)$ the whole group is cyclic of order $2$ (\Cref{fa:prop:excluded}). For $(N,M,d)=(28,7,1)$ or $(28,14,1)$ the field is $K=\Q(\zeta_7)$, the group $C_K(1,28)$ has index $2$ in the subgroup of $\cC_1(28)$ fixed by $\Gal(\Qbar/K)$, and \Cref{fa:prop:28} gives a fixed class of order $2$ outside $C_K(1,28)$, so the group of \Cref{op:pr:2} is not zero there either. This also gives a negative answer to the analogue of \Cref{op:q:1} over $K$, while $\cC_1(N)(\Q)=C_1(N)$ for every $N$ by \Cref{thm:B}.

\begin{question}\label{op:q:3}
For which primes $p$ does $J_1(2p)$ have a point of $2$-power order over $K=\Q(\zeta_p)$ that does not lie in $C_K(1,2p)$?
\end{question}

By \Cref{fa:thm:2p}, such a point exists for every prime $p\equiv7\pmod8$. For odd $p$ we have $K=\Q(\zeta_{2p})$, so all the cusps of $X_1(2p)$ are defined over $K$ by \Cref{lem:cusps} c), and $C_K(1,2p)=\cC_1(2p)$. So the question asks for a point of $2$-power order of $J_1(2p)(K)$ outside the cuspidal group. For $p=2,3,5$ the curve $X_1(2p)$ has genus $0$. For $p=11$ and $p=13$ there is no such point. Indeed, the primes $r=67$ and $r=521$, respectively, are congruent to $1$ modulo $2p$, so they split completely in $K$, and we \gitlink{verification/j1n/away/CHECKS/odd2p.py}{compute}, as the square root of $|\det(T_r-r-1)|$ on $H_1(X_1(2p)(\C),\Z)$ (see the proof of \Cref{cf:lem:symbols} c)), that $\#J_1(22)(\F_{67})=84{,}462{,}890{,}625$ and
$$\#J_1(26)(\F_{521})=1{,}015{,}349{,}996{,}487{,}186{,}391{,}699{,}015{,}425,$$
which are odd. As the primes of $K$ above $r$ have residue field $\F_r$, and reduction at them is injective on $J_1(2p)(K)_\tor$ \cite[Appendix]{Katz}, we get $J_1(2p)(K)[2^\infty]=0$ for $p=11$ and $p=13$.

%% file: sections/A_computations.tex
\section{Cuspidal divisor computations}\label{app:ppindex}

The computations described in this appendix use exact integer arithmetic. They are carried out by the scripts named below, which are in the directory \githubdir{verification/j1n} of the repository of this paper, together with their recorded outputs.

\subsection{The levels \texorpdfstring{$25$, $49$ and $121$}{25, 49 and 121}}\label{app:ss:p2}
Let $N=p^2$ with $p\in\{5,7,11\}$, $n=(N-1)/2$ and $k=(p+1)/2$, and write $E_g=E_g^{(N)}$ for $1\leq g\leq n$. By Streng's theorem (\Cref{sq:thm:streng}), the rational units on $X_1(N)$ are, up to constants, the signed column products $u_{\mathbf b}=\prod_gE_g^{b_g}$ with $\mathbf b$ in the lattice
$$\Lambda_N=\Bigl\{\mathbf b\in\Z^n:\ \sum_gb_g\equiv0\pmod{12},\ \sum_gg^2b_g\equiv0\pmod N\Bigr\}.$$
The homomorphism $\mathbf b\mapsto(\sum_gb_g,\sum_gg^2b_g)$ from $\Z^n$ to $\torz{12}\times\torz N$ is surjective, as the image of the first basis vector $e_1$ has order $12N$. So $\Lambda_N$ has index $12N$ in $\Z^n$, and the vectors
$$\lambda_1=12N\,e_1,\qquad\lambda_g=e_g-c_g\,e_1\quad(2\leq g\leq n),$$
where $0\leq c_g<12N$, $c_g\equiv1\pmod{12}$ and $c_g\equiv g^2\pmod N$, form a basis of $\Lambda_N$.

By \Cref{lem:cusps}, the $G_\Q$-orbits of cusps of $X_1(N)$ are the orbit $Z_0$ of the $p(p-1)/2$ cusps $[x,y]$ with $p\nmid y$, the orbits $Z_x$, $1\leq x\leq k-1$, of the $p-1$ cusps $[x',y]$ with $\gcd(y,N)=p$ and $x'\equiv\pm x\pmod p$, and the $p(p-1)/2$ rational cusps $[x,0]$, $1\leq x\leq n$, $p\nmid x$. By \Cref{mx:lem:yang} d), the order of $u_{\mathbf b}$ at the cusp $[x,y]$ is
$$\frac d2\sum_gb_g\,B_2(\{xg/d\}),\qquad d=\gcd(y,N),\quad B_2(X)=X^2-X+\tfrac16,$$
and it is constant on each orbit. Let $D_N$ be the integer matrix with $n$ rows and $n+1$ columns whose $i$-th row consists of the coefficients of $\divv(u_{\lambda_i})$ at $Z_0,Z_1,\dots,Z_{k-1}$, followed by the coefficients at the rational cusps $[x,0]$ in increasing order of $x$. By \Cref{lem:ratdiv} and \Cref{sq:thm:streng}, whose uniqueness statement shows that $\mathbf b\mapsto\divv(u_{\mathbf b})$ is injective, the rows of $D_N$ form a basis of the group $\mathcal P$ of the principal $G_\Q$-stable cuspidal divisors. The degree of a $G_\Q$-stable cuspidal divisor is the sum of its coefficients at the orbits, weighted by the sizes of the orbits, and the last column belongs to a rational cusp. So for a divisor of degree $0$ the coefficient at this cusp is determined by the others, and deleting it identifies the group of the $G_\Q$-stable cuspidal divisors of degree $0$ with $\Z^n$. Hence the matrix $M_N$ obtained by deleting the last column of $D_N$ presents $C_1(N)$, and the matrix of the first $k$ columns of $D_N$ presents $\Z^k/\mathrm{pr}(\mathcal P)\simeq C_1(N)/C^\infty(N)$ (see \eqref{mn:eq:index}). Unimodular row operations bring $D_N$ into the form
$$\begin{pmatrix}H_N&*\\0&R'_N\end{pmatrix}$$
with $H_N$ a nonsingular square matrix of size $k$. The rows of $(0\ \ R'_N)$ form a basis of the elements of $\mathcal P$ supported on the rational cusps, so, for the same reason, the matrix $R_N$ obtained by deleting the last column of $R'_N$ presents $C^\infty(N)$, and $|\det M_N|=|\det H_N|\cdot|\det R_N|$.

We \gitlink{verification/j1n/check_index_matrices.py}{compute} the following nontrivial invariant factors.
$$\renewcommand{\arraystretch}{1.15}
\begin{array}{r|rrr|l|c|l}
N&n&k&n-k&M_N&H_N&R_N\\\hline
25&12&3&9&227555&-&227555\\
49&24&4&20&7,\ 52367710906884085342&2&7,\ 26183855453442042671\\
121&60&6&54&11,\ 121,\ 605,\ 5\nu&25&11,\ 121,\ 121,\ \nu
\end{array}$$
Here $\nu$ is the $81$-digit integer
\begin{align*}
\nu={}&16124250474926726768381671787269819982773\cdot10^{40}\\
&{}+2769529077149551713640748318220623184795.
\end{align*}
The invariant factors of $C^\infty(25)$ and $C^\infty(49)$ agree with the table of Yang \cite[Table 1]{Yang2}. For $p=5$, $7$ and $11$ the $p$-primary parts of $C^\infty(p^2)$ also agree with the theorem of Yang and Yu on the $p$-primary part of $C^\infty(p^n)$ for regular primes $p$ \cite[Theorem A]{YangYu} (for $p=11$ note that $\ord_{11}(\nu)=2$).

The script \githubbare{verification/j1n/check_index_matrices.py} computes $D_N$ from the formula for the orders above and checks these invariant factors and determinants, and three further facts. First, $|\det R_N|$ agrees with the order of $C^\infty(N)$ given by the formula of Yu \cite[Theorem 5]{Yu80} in the form of \cite[Theorem A]{Yang2}, which for $N=p^2$ reads
$$|C^\infty(N)|=p^{p-2}\prod_\chi\tfrac14B_{2,\chi},\qquad B_{2,\chi}=N\sum_{a=1}^{N-1}\chi(a)B_2(a/N),$$
the product being over the even nontrivial Dirichlet characters $\chi$ modulo $N$. Second, in the coordinates $(v_0,\dots,v_{k-1})$ belonging to $Z_0,\dots,Z_{k-1}$, the lattice $\mathrm{pr}(\mathcal P)$ is $\Z^3$ for $N=25$, it consists of the $v$ with $v_0+v_1+v_2+v_3$ even for $N=49$, and of the $v$ with
$$20v_0+16v_1+6v_2+11v_3+21v_4+v_5\equiv0\pmod{25}$$
for $N=121$. In particular, for $N=121$ the class of $Z_0-Z_\infty$, where $Z_\infty$ is the sum of the rational cusps, has order $5$ in $C_1(N)/C^\infty(N)$, and for $1\leq x\leq5$ the class of $Z_x-10\,[1,0]$ generates this group. Third, $\mathbf b=(1,\dots,1)$ lies in $\Lambda_N$, $u_{\mathbf b}=\eta(z)/\eta(Nz)$, and $\divv(u_{\mathbf b})=\frac{N-1}{24}(Z_0-Z_\infty)$. The recorded output is \githubbare{verification/j1n/check_index_matrices.out}.

\subsection{The groups \texorpdfstring{$C_1(N)$}{C1(N)} for \texorpdfstring{$N\leq200$}{N <= 200}}\label{app:ss:200}
The file \githubbare{verification/j1n/cuspidal_N200.tsv} contains, for $1\leq N\leq200$, the order and the nontrivial invariant factors of $C_1(N)$, the number of cusps of $X_1(N)$ and the number of $G_\Q$-orbits of cusps. For $N\leq4$ the group is trivial, as $X_1(N)$ has genus $0$. For $N\geq5$ it is computed as follows.

Let $h=\lfloor N/2\rfloor$ and $s=\gcd(2,N)$. By \cite[Theorem 1.2, Lemma 2.13 and Remark 2.15]{Streng}, the rational units on $X_1(N)$ are, up to constants, the signed column products $u_{\mathbf b}$ of level $N$ with $12\mid S_0(\mathbf b)$ and $sN\mid S_2(\mathbf b)$. Here, for even $N$, the column $E_{N/2}^{(N)}$ is the square of $V_*^{(N)}$ (\Cref{mx:lem:yang} a)). For $N\geq6$ a basis of this lattice is given by $12v$, $sNw$, $t$ and $e_g-v-g^2w$ for $4\leq g\leq h$, where the vectors
$$v=(3,-3,1),\qquad w=(-2,3,-1),\qquad t=(5,-8,3)$$
in the first three coordinates form a basis of $\Z^3$, and are mapped to $(1,0)$, $(0,1)$ and $(0,0)$ by $\mathbf b\mapsto(\sum_gb_g,\sum_gg^2b_g)$. For $N=5$ a basis is $(11,1)$, $(-5,5)$. The $G_\Q$-orbits of cusps of $X_1(N)$ are indexed by the pairs $(d,a)$ with $d\mid N$ and $a\in(\Z/d\Z)^\times/\{\pm1\}$ (\Cref{lem:cusps}), so there are $h+1$ of them, and the order of $E_g^{(N)}$ at the orbit $(d,a)$ is $(d^2+6u(u-d))/(12d)$, where $u$ is the least nonnegative residue of $ag$ modulo $d$ (\Cref{mx:lem:yang} d)). Evaluating these orders on the basis of the unit lattice, and deleting the coordinate of the rational cusp $\infty$, which is the orbit $(N,1)$, gives a square integer matrix of size $h$ whose cokernel is $C_1(N)$.

The script \githubbare{verification/j1n/check_cuspidal_table.py} recomputes the invariant factors from this presentation and compares them with the file. It also compares the order of $C_1(N)$ with the formula of Brunault \cite[(16) in the proof of Theorem 1.1]{Brun}
$$|C_1(N)|=|D_{2,N}|\,\frac{288s^2}{2^{h+1}N}\prod_{\substack{d\mid N\\ d\geq3}}d^{\varphi(d)/2}\prod_{\substack{r\mid N\\ r\text{ prime}}}\frac{r^2}{r^2-1},\qquad D_{2,N}=\det\bigl(B_2(\{ij/N\})\bigr)_{0\leq i,j\leq h},$$
which Brunault derives from \cite[Theorem 1.2]{Streng} \cite[Proposition 5.6]{Brun}, but not from this presentation. With the option \texttt{--controls} it checks that four deliberately altered versions of the data or of the presentation are rejected. Its recorded outputs are \githubbare{verification/j1n/check_cuspidal_table.out} and \githubbare{verification/j1n/check_cuspidal_table_controls.out}.

\Cref{app:tab:cusps} gives the $2$-primary and the $3$-primary parts of $C_1(N)$ at some levels divisible by $2$ or $3$. A dash means the trivial group, and $m^{[j]}$ means $j$ copies of $\torz m$. At every level $N\leq55$ listed in \cite[Table 2]{DEHMZ}, including $N=54$, the invariant factors agree with that table. For $N=2p$ with a prime $7\leq p\leq97$, the invariant factors also agree with the table of Takagi \cite[Table 4]{Takagi14}, who determined the structure of $C_1(2p)$ for all primes $7\leq p\leq127$.

\begin{table}[ht]
\caption{Cyclic factors of the $2$-primary and $3$-primary parts of $C_1(N)$}\label{app:tab:cusps}
\centering\small
\begin{tabular}{rll}
\toprule
$N$ & $2$-primary & $3$-primary \\ \midrule
12 & -- & -- \\
16 & $2^{[2]}$ & -- \\
18 & -- & $3$ \\
20 & $4$ & $3$ \\
24 & $2^{[2]},8$ & $3$ \\
27 & -- & $3^{[2]},9$ \\
32 & $2^{[3]},4,8^{[2]}$ & $3^{[2]}$ \\
36 & $4^{[3]}$ & $3,9^{[2]}$ \\
48 & $2^{[4]},4,8^{[2]},16,32$ & $3^{[2]}$ \\
54 & -- & $3^{[3]},9^{[2]},27^{[2]}$ \\
56 & $2^{[4]},4,8^{[3]},16^{[3]},32$ & $3,9^{[3]}$ \\
57 & $2$ & $9,27$ \\
58 & $4^{[6]}$ & $3^{[2]}$ \\
60 & $4^{[5]},8,16,32,64$ & $3^{[4]}$ \\
63 & $4^{[3]},32$ & $3,9^{[5]}$ \\
64 & $2^{[5]},4^{[3]},8^{[2]},16^{[2]},32^{[2]}$ & $3^{[4]}$ \\
66 & $2,16$ & $3^{[2]},9$ \\
72 & $2^{[5]},8^{[4]},16^{[3]}$ & $3,9^{[6]},27$ \\
75 & $4,32$ & -- \\
81 & -- & $3^{[4]},9^{[4]},27^{[3]},81$ \\
84 & $2,4^{[8]},8,16^{[2]},32,128$ & $3,9^{[3]}$ \\ \bottomrule
\end{tabular}
\end{table}

%% file: sections/B_level318.tex
\providecommand{\cC}{\mathcal{C}}
\providecommand{\cE}{\mathcal{E}}
\providecommand{\Nm}{\operatorname{Nm}}

\section{The pair \texorpdfstring{$(3,18)$}{(3,18)}}\label{app:sec:318}

In this appendix we complete the proof of \Cref{cf:prop:seventeen} at the pair $(M,N)=(3,18)$. Let $\zeta=\zeta_3$, $K=\Q(\zeta)$, $\lambda=1-\zeta$ and $\theta=\zeta-1$, and denote complex conjugation by a bar. Let $X=X_{1,0}(18;54)$, $J=J_X$ and $Z=X_1(18)$. By \Cref{co:lem:model} the curve $X_1(3,18)$ is the base change of $X$ to $K$, and in the proof of \Cref{cf:prop:seventeen} we have shown that the elements of $J(K)_\tor$ of order prime to $3$ lie in $C(X,K)$.

\begin{proposition}\label{app:prop:318}
We have $J(K)[3^\infty]=C(X,K)[3^\infty]$.
\end{proposition}

We write $C_3=C(X,K)[3^\infty]$. The proof is at the end of this appendix. A computation (\Cref{app:lem:plane}) leaves eight cosets of $C_3$ that could contain elements of $J(K)[3^\infty]$, and we exclude them by a norm condition on the cyclic cubic cover $X\to Z$.

\subsection{Norms in cyclic covers}\label{app:ss:norms}

\begin{lemma}\label{app:lem:local}
Let $k$ be a field of characteristic $0$, let $p$ be a prime, and let $f=t^m(\alpha+O(t))\in k((t))^\times$ with $\alpha\in k^\times$. Let $E=k((t))[y]/(y^p-f)$, and let $b=t^n(\beta+O(t))$ with $\beta\in k^\times$ be a norm from $E^\times$ to $k((t))^\times$.
\begin{enumerate}
\item[a)] If $p\nmid m$ and $n=0$, then $E$ is a totally ramified extension of $k((t))$ of degree $p$, and $\beta\in k^{\times p}$.
\item[b)] If $m=n=0$ and $\alpha\notin k^{\times p}$, then $\beta$ is a norm from $k(\alpha^{1/p})^\times$ to $k^\times$.
\end{enumerate}
\end{lemma}

\begin{proof}
a) Let $F$ be the extension of $k((t))$ generated by a root $y_1$ of $Y^p-f$ in an algebraic closure, and let $v$ be the valuation of $F$ extending the order of $k((t))$, so that $v(t)=1$. Then $v(y_1)=m/p$, and as $p\nmid m$, the ramification index of $F$ over $k((t))$ is divisible by $p$. As $[F:k((t))]\leq p$, the polynomial $Y^p-f$ is irreducible, and $E\simeq F$ is a field, totally ramified of degree $p$ over $k((t))$. We normalize $v$ on $E$, so that $v(t)=p$. Then the norm of $z\in E^\times$ has order $v(z)$, and a unit $u$ of $E$ has a residue $u_0\in k^\times$, and $\Nm(u)$ has residue $u_0^p$. As $b$ has order $n=0$, it is the norm of a unit $u$ of $E$, and $\beta=u_0^p\in k^{\times p}$.

b) The polynomial $Y^p-\alpha$ is irreducible over $k$, and by Hensel's lemma $E$ is isomorphic to $k'((t))$ with $k'=k(\alpha^{1/p})$. The norm from $k'((t))$ of an element of order $0$ with residue $c_0\in k'^\times$ has residue $\Nm_{k'/k}(c_0)$, and the elements of nonzero order have norms of nonzero order.
\end{proof}

\begin{lemma}\label{app:lem:cubes}
Let $\cO$ be the ring of integers of the completion $K_\lambda$ of $K$ at $\lambda$. Then $9\cO=\lambda^4\cO$ and $1+9\cO\subseteq K_\lambda^{\times3}$.
\end{lemma}

\begin{proof}
We have $\lambda^2=-3\zeta$, so $9\cO=\lambda^4\cO$ and $3/\lambda^2$ is a unit. For $a\in\cO$, the equation $(1+\lambda^2z)^3=1+\lambda^4a$ is equivalent to $(3/\lambda^2)z+3z^2+\lambda^2z^3=a$. Modulo $\lambda$ it has a solution, and the derivative of the left side is a unit, so it has a solution $z\in\cO$ by Hensel's lemma.
\end{proof}

\subsection{The cover \texorpdfstring{$X\to Z$}{X -> Z}}\label{app:ss:cover}

Let $u=3z$ be the variable on $Z$. For $\mat ab{c'}e\in\GBM{18}{54}$ the matrix $\mat a{3b}{c'/3}e$ lies in $\G_1(18)$, and its upper right entry is divisible by $3$. So $z\mapsto3z$ induces a morphism $\pi\colon X\to Z$, which is defined over $\Q$, as it maps a function with rational expansion in $e^{2\pi iu}$ to one with rational expansion in $q=e^{2\pi iz}$. The map $\G_1(18)\to\Z/3\Z$, $\mat a{b'}{c''}e\mapsto b'\bmod3$, is a surjective homomorphism, as $a\equiv e\equiv1\pmod3$, and its kernel is the image of $\GBM{18}{54}$. So $\pi$ has degree $3$, and the automorphism $\gamma$ of $X$ induced by $z\mapsto z+1/3$ generates its group of deck transformations. A function $\sum_kc_kq^k$ on $X$ with rational coefficients is mapped by $\gamma^*$ to $\sum_kc_k\zeta^kq^k$, so $\gamma$ is defined over $K$ (\Cref{cf:lem:coeff}), and complex conjugation $\varsigma$ satisfies $\varsigma\gamma\varsigma=\gamma^{-1}$. The cusp $\infty$ of $X$ is rational and fixed by $\gamma$, and $\pi(\infty)=\infty$.

Let $\eta$ be the Dedekind eta function, and put
$$f=\frac{\eta(3u)^3\eta(6u)^9}{\eta(u)^6\eta(9u)^3\eta(18u)^3},\qquad h=\frac{\eta(9z)\eta(18z)^3}{\eta(3z)^2\eta(27z)\eta(54z)}.$$
By \Cref{prop:Lig} b), $f\in\cF_0(18)\subseteq\Q(Z)$ and $h\in\cF_0(54)\subseteq\Q(X)$: the exponents have sum $0$, the two weighted sums are $-24$ and $-72$ for $f$ and $-24$ and $-24$ for $h$, and the products $\prod_\delta\delta^{r_\delta}$ are $64$ and $4$. We have $h^3=\pi^*f$. All the arguments $dz$ in $h$ have $3\mid d$, and the expansion of $h$ starts with $q^{-1}$, so $\gamma^*h=\zeta^{-1}h$. Hence $h\notin K(Z)$, and $K(X)=K(Z)(h)$. In the uniformizer $e^{2\pi iu}$ of $Z$ at $\infty$ (\Cref{prop:model} c)), the function $f$ has order $-1$ and leading coefficient $1$.

For coprime integers $a,c$ we write $[a,c]$ for the cusp $a/c$, as in \Cref{lem:cusps}. Let
\begin{align*}
\mathfrak D_1&=28\bigl(-12[1,0]+3[1,2]+3[1,4]+3[1,8]+2[1,9]+2[2,9]-[1,27]\bigr),\\
\mathfrak D_2&=28\bigl(-15[1,0]+3[0,1]+3[1,5]+3[1,7]+3[1,9]+3[1,18]\bigr)
\end{align*}
on $X$. By \Cref{lem:cusps} a) and c) these divisors of degree $0$ are stable under $\Gal(\Qbar/K)$. For $g=\gcd(3,c)$ the map $\pi$ sends $[a,c]$ to $[3a/g,c/g]$, so
\begin{align*}
\pi_*\mathfrak D_1&=28\bigl(-12[1,0]+3[1,2]+3[1,4]+3[1,8]+2[1,3]-[1,9]+2[1,15]\bigr),\\
\pi_*\mathfrak D_2&=28\bigl(-15[1,0]+3[0,1]+3[1,5]+3[1,7]+3[1,3]+3[1,6]\bigr)
\end{align*}
on $Z$. The factor $28$, which is $\equiv1\pmod9$ and $\equiv0\pmod7$, projects $C(X,K)\simeq(\torz3)^4\times(\torz{63})^3$ onto $C_3$.

\begin{lemma}\label{app:lem:plane}
There are $V_1,V_2\in J(\C)_\tor$ with $3V_1,3V_2\in C_3$ such that
$$J(K)[3^\infty]\subseteq C_3+\langle V_1,V_2\rangle\qquad\text{and}\qquad[\mathfrak D_i]=(\gamma-1)V_i\quad(i=1,2).$$
\end{lemma}

\begin{proof}
Let $\xi\in J(K)[3^\infty]$. As $\varsigma$ is the nontrivial automorphism of $K$, the points $(1+\varsigma)\xi$ and $(1+\varsigma)\gamma\xi$ lie in $J(\Q)[3^\infty]$, which is $C(X,\Q)[3^\infty]$ by \Cref{co:cor:M} for $(B,N)=(18,54)$. By \Cref{cf:lem:bounds} b), $\xi$ is killed by $T_5-(\diamondop5_*+5)\varsigma$. We \gitlink{verification/j1n/seventeen_pairs/CHECKS/inert_plane.py}{compute} with \Cref{cf:lem:symbols} that $C_3\simeq(\torz3)^4\times(\torz9)^3$ and $C(X,\Q)[3^\infty]\simeq(\torz3)^2\times(\torz9)^2$, that the determinant of $T_5-(\diamondop5_*+5)\varsigma$ on $\Lambda_X$ is $81{,}030{,}458{,}862{,}864=3^{16}\cdot1{,}882{,}384$, that the $3$-primary part of its kernel on $\Lambda_X\otimes\Q/\Z$ has order $3^{16}$, and that its subgroup $U'$ of elements $\xi$ with $(1+\varsigma)\xi$ and $(1+\varsigma)\gamma\xi$ in $C(X,\Q)[3^\infty]$ has order $3^{12}$ and is generated by $C_3$ and two elements $V_1$, $V_2$ with $3V_i\in C_3$. The operators $\varsigma$ and $\gamma$ on $\Lambda_X$ are computed on Manin symbols, by applying $z\mapsto-\bar z$ or $z\mapsto z+1/3$ to the ends of the paths. Finally, we \gitlink{verification/j1n/seventeen_pairs/CHECKS/plane_labels.py}{compute} with \Cref{cf:lem:symbols} c) the classes $[\mathfrak D_i]$ and find $[\mathfrak D_i]=(\gamma-1)V_i$.
\end{proof}

\begin{lemma}\label{app:lem:normcondition}
Suppose that $J(K)[3^\infty]\neq C_3$. Then there are $\mu_1,\mu_2\in\{0,1,2\}$, not both $0$, such that the function $b\in K(Z)^\times$ with divisor $\pi_*(\mu_1\mathfrak D_1+\mu_2\mathfrak D_2)$ and leading coefficient $1$ at $\infty$ (in the uniformizer $e^{2\pi iu}$) is a norm from $K(X)^\times$ to $K(Z)^\times$.
\end{lemma}

\begin{proof}
Let $t\in J(K)[3^\infty]\setminus C_3$. By \Cref{app:lem:plane} we can write $t=\mu_1V_1+\mu_2V_2+c$ with $\mu_1,\mu_2\in\{0,1,2\}$, not both $0$, and $c\in C_3$. The divisor $D=\mu_1\mathfrak D_1+\mu_2\mathfrak D_2$ is defined over $K$, and $[D]=(\gamma-1)(t-c)\in(\gamma-1)J(K)$. By \Cref{lem:ratdiv}, applied to $X$ over $K$, which has the rational point $\infty$, there are a divisor $E$ on $X$ defined over $K$ and $\phi\in K(X)^\times$ with $D=\gamma_*E-E+\divv(\phi)$, and we may take $\phi$ with leading coefficient $1$ at $\infty$. As $\pi\circ\gamma=\pi$, we have $\pi_*D=\divv(\Nm\phi)$, where $\Nm$ is the norm from $K(X)$ to $K(Z)$. As $\gamma^*$ maps the expansion $\phi(q)$ to $\phi(\zeta q)$, the expansion of $\Nm\phi$ is $\phi(q)\phi(\zeta q)\phi(\zeta^2q)$, which is $q^{3n}(1+O(q))$ if $\phi=q^n(1+O(q))$. So $\Nm\phi$ has leading coefficient $1$ in $e^{2\pi iu}=q^3$, and it is the function $b$, which is therefore a norm.
\end{proof}

\subsection{Functions on \texorpdfstring{$Z$}{Z}}\label{app:ss:functions}

Let $\mathfrak a=3\theta$ and $\mathfrak b=3\bar\theta$, and put
$$x=\frac{\eta(u)^2\eta(6u)\eta(9u)}{\eta(2u)\eta(3u)\eta(18u)^2},\qquad s_0=\frac{\eta(u)^3}{\eta(9u)^3},\qquad s_1=s_0(2u).$$
By \Cref{prop:Lig} b) and c), $x\in\cF_0(18)$ has a simple zero at the cusp $0$, a simple pole at $\infty$ and no other zeros or poles on $X_0(18)$, so $x$ is a coordinate on $X_0(18)$ and $\cF_0(18)=\Q(x)$. Its leading coefficient at $\infty$ is $1$. By the transformation formula of $\eta$, its values at the cusps $1/2$, $1/3$, $2/3$, $1/6$, $5/6$, $1/9$ of $X_0(18)$ are
$$-3,\quad2\bar\theta,\quad2\theta,\quad\bar\theta,\quad\theta,\quad-2.$$
Comparing divisors on $X_0(18)$, given by \Cref{prop:Lig} c), and leading coefficients at $\infty$ gives
$$s_0=\frac{x^2(x+3)}{(x+2)^2},\qquad s_1=\frac{x(x+3)^2}{x+2},\qquad f=\frac{(x^2+6x+12)(x^2+3x+3)^2}{x^3(x+2)^2}.$$

\begin{lemma}\label{app:lem:Z}
There is a unique $r\in K(X_1(9))$ with $r^3=(s_0-\mathfrak a)/(s_0-\mathfrak b)$ and $r(\infty)=1$. Put $r_2=r(2u)$ and $v=r(x-2\bar\theta)/(x-2\theta)$. Then $K(Z)=K(x,r)$, and
$$r^3=\frac{(x-2\theta)^2(x-\bar\theta)}{(x-2\bar\theta)^2(x-\theta)},\qquad\frac{r_2}r=\frac{(x-\theta)(x-2\bar\theta)}{(x-\bar\theta)(x-2\theta)},\qquad v^3=\frac{(x-2\bar\theta)(x-\bar\theta)}{(x-2\theta)(x-\theta)}.$$
\end{lemma}

\begin{proof}
By \Cref{prop:Lig} b) and c), $s_0$ is a coordinate on $X_0(9)$. By the identity for $s_0$ we have
$$s_0-\mathfrak a=\frac{(x-2\theta)^2(x-\bar\theta)}{(x+2)^2},\qquad s_0-\mathfrak b=\frac{(x-2\bar\theta)^2(x-\theta)}{(x+2)^2},$$
so by the values of $x$ above, $s_0=\mathfrak a$ at the cusp $2/3$ and $s_0=\mathfrak b$ at the cusp $1/3$ of $X_0(9)$. So $(s_0-\mathfrak a)/(s_0-\mathfrak b)$ has divisor $(2/3)-(1/3)$ on $X_0(9)$. The map $X_1(9)\to X_0(9)$ has degree $3$, and it is totally ramified above $1/3$ and $2/3$, where the widths are $1$ on $X_0(9)$ and $3$ on $X_1(9)$. As $X_1(9)$ has genus $0$ and the points above $1/3$ and $2/3$ are rational over $K$, the pull-back of $(s_0-\mathfrak a)/(s_0-\mathfrak b)$ is $c\psi^3$ with $\psi\in K(X_1(9))$ and $c\in K^\times$. As $(s_0-\mathfrak a)/(s_0-\mathfrak b)$ is $1$ at $\infty$, we may take $r=\psi/\psi(\infty)$. Another choice differs from $r$ by a cube root of unity, which is $1$ by the value at $\infty$.

The first formula follows from the identity for $s_0$. As $u\mapsto2u$ maps $\G_1(18)$-orbits into $\G_1(9)$-orbits, the function $r_2$ lies in $K(Z)$ (\Cref{cf:lem:coeff}), and $r_2^3=(s_1-\mathfrak a)/(s_1-\mathfrak b)$. Using the identity for $s_1$, one checks that the cube of the second formula holds, so it holds up to a cube root of unity, which is $1$ as both sides are $1$ at $\infty$. The third formula follows from the first. Finally, $Z\to X_0(18)$ has degree $3$, and $r\in K(Z)$ has a cube $r^3\in K(x)$ which is not a cube in $K(x)$, so $K(Z)=K(x,r)$.
\end{proof}

Consider the nineteen functions
$$\begin{gathered}x,\ x+3,\ x+2,\ x-2\theta,\ x-2\bar\theta,\ x-\theta,\ x-\bar\theta,\ r,\ r_2,\\ r-1,\ r-\zeta,\ r-\zeta^2,\ r_2-1,\ r_2-\zeta,\ r_2-\zeta^2,\ v,\ v-1,\ v-\zeta,\ v-\zeta^2\end{gathered}$$
in $K(Z)$. They have no zeros or poles outside the cusps: the values of $x$ at the cusps are $0$, $\infty$ and the six values above, which with the formulas of \Cref{app:lem:Z} accounts for the first nine functions and for $v$, and $r-\zeta^i$, $r_2-\zeta^i$ and $v-\zeta^i$ vanish only where $r^3$, $r_2^3$ or $v^3$ is $1$, while
$$r^3-1=\frac{\mathfrak b-\mathfrak a}{s_0-\mathfrak b},\qquad r_2^3-1=\frac{\mathfrak b-\mathfrak a}{s_1-\mathfrak b},\qquad v^3-1=\frac{-3(\bar\theta-\theta)(x+2)}{(x-2\theta)(x-\theta)}$$
vanish only at $x=-2$ and $x=\infty$. Let $b_1$ and $b_2$ be the products of the nineteen functions with the exponents
$$\setlength{\arraycolsep}{2pt}
\begin{array}{*{19}{r}}
0&84&0&-12&40&26&-92&0&0&-14&46&0&-138&0&0&0&0&0&46\\
84&0&0&0&28&20&-12&0&0&0&0&0&-120&60&0&0&-60&0&120
\end{array}$$
respectively, each divided by its leading coefficient at $\infty$, which is $3^{-30}$ for the first product and $1$ for the second. We \gitlink{verification/j1n/seventeen_pairs/CHECKS/closed_point.py}{compute} the orders of the nineteen functions at the sixteen cusps of $Z$, and find that $\divv(b_i)=\pi_*\mathfrak D_i$ for $i=1,2$. So the function $b$ of \Cref{app:lem:normcondition} is $b_1^{\mu_1}b_2^{\mu_2}$.

\subsection{Two local tests}\label{app:ss:tests}

Put
$$\Phi=\frac{x-2\bar\theta}{x-\theta},\qquad G=\frac{(x-\bar\theta)(r-1)(r-\zeta)(v-\zeta^2)}{\lambda^3}.$$
Reducing the exponents of $b_1$ and $b_2$ modulo $3$ gives $b_2\equiv\Phi$ and $b_1\equiv\Phi G$ modulo $K(Z)^{\times3}$, as $3^{30}$ and $\lambda^3$ are cubes. So $b_1^{\mu_1}b_2^{\mu_2}\equiv\Phi^{\mu_1+\mu_2}G^{\mu_1}$ modulo $K(Z)^{\times3}$ for all integers $\mu_1,\mu_2$, and as cubes are norms, $b_1^{\mu_1}b_2^{\mu_2}$ is a norm from $K(X)^\times$ to $K(Z)^\times$ if and only if $\Phi^{\mu_1+\mu_2}G^{\mu_1}$ is.

\begin{lemma}\label{app:lem:cusptest}
Let $\mu_1,\mu_2\in\Z$. If $b_1^{\mu_1}b_2^{\mu_2}$ is a norm from $K(X)^\times$ to $K(Z)^\times$, then $\mu_1+\mu_2\equiv0\pmod3$.
\end{lemma}

\begin{proof}
At $x=-2$ the function $r^3$ of \Cref{app:lem:Z} takes the value $1$, so $Z\to X_0(18)$ is unramified above $x=-2$, and there is a point $P_0\in Z(K)$ with $x(P_0)=-2$, a cusp above the cusp $1/9$ of $X_0(18)$, and $r(P_0)=\zeta^2$. Then $r_2(P_0)=\zeta$ and $v(P_0)=1$, and $x+2$ is a uniformizer at $P_0$. The function $f$ has a pole of order $2$ at $P_0$. Substituting $x=-2$, $r=\zeta^2$ and $v=1$, and using $1+\zeta+\zeta^2=0$, we obtain
$$\Phi(P_0)=\frac{-2\zeta^2}{\zeta^2}=-2,\qquad G(P_0)=\frac{\zeta(\zeta^2-1)(\zeta^2-\zeta)(1-\zeta^2)}{(1-\zeta)^3}=1.$$
If $b_1^{\mu_1}b_2^{\mu_2}$ is a norm, then so is $\Phi^{\mu_1+\mu_2}G^{\mu_1}$, which has order $0$ at $P_0$ and value $(-2)^{\mu_1+\mu_2}$ there. By \Cref{app:lem:local} a), with $m=-2$ and $n=0$, this value is a cube in $K$. As $2$ is a prime of $K$, this gives $\mu_1+\mu_2\equiv0\pmod3$.
\end{proof}

\begin{lemma}\label{app:lem:closedpoint}
Let $\mu_1,\mu_2\in\Z$. If $b_1^{\mu_1}b_2^{\mu_2}$ is a norm from $K(X)^\times$ to $K(Z)^\times$, then $\mu_1\equiv0\pmod3$.
\end{lemma}

\begin{proof}
Let $F=K_\lambda$, let $\ord_\lambda$ be its valuation, normalized by $\ord_\lambda(\lambda)=1$, and let $x_0=2\zeta-8$. Then
$$x_0-2\theta=-6,\qquad x_0-\bar\theta=3(\zeta-2),\qquad x_0-2\bar\theta=-4\lambda,\qquad x_0-\theta=\zeta-7,$$
with $\lambda$-adic valuations $2$, $2$, $1$ and $1$, as $\zeta-7$ has norm $57$. By \Cref{app:lem:Z}, the value of $r^3$ at $x=x_0$ is
$$\rho=\frac{27(\zeta-2)}{4\lambda^2(\zeta-7)}=\lambda^3\,\frac{-4+9\zeta}{76},$$
and $(-4+9\zeta)/76=-1+9(8+\zeta)/76$. As $76$ is a unit at $\lambda$, \Cref{app:lem:cubes} gives $\rho=(-\lambda w)^3$ with $w\in\cO^\times$, and $w\equiv1\pmod\lambda$, as $\cO/\lambda\cO=\F_3$. As $\rho\neq0,\infty$, the map $Z\to X_0(18)$ is unramified above the point $x=x_0$, and the points above it are given by the three values of $r$ with $r^3=\rho$. So there is a point $P\in Z(F)$ with $x(P)=x_0$ and $r(P)=-\lambda w$. As $\lambda^2=-3\zeta$, we have
$$v(P)=r(P)\,\frac{x_0-2\bar\theta}{x_0-2\theta}=-\lambda w\cdot\frac{2\lambda}3=2\zeta w\equiv-1\pmod\lambda.$$
So $r(P)-1$, $r(P)-\zeta$ and $v(P)-\zeta^2$ are $\equiv-1$, $-1$ and $1$ modulo $\lambda$, hence units, and the definitions of $\Phi$ and $G$ give
$$\ord_\lambda\Phi(P)=1-1=0,\qquad\ord_\lambda G(P)=2-3=-1.$$
Next, $x_0^2+6x_0+12=24\lambda$, $x_0^2+3x_0+3=3(13-10\zeta)$ and $x_0+2=2(\zeta-3)$, so
$$f(P)=\frac{27\lambda(13-10\zeta)^2}{4(\zeta-4)^3(\zeta-3)^2},$$
and one computes that $f(P)/\lambda^6\equiv1-\lambda^3\pmod9$. As $\lambda^6$ is a cube and $1-\lambda^3$ is a unit, \Cref{app:lem:cubes} shows that $f(P)(1-\lambda^3)^{-1}\in F^{\times3}$. As $3=-\zeta^2\lambda^2$, the equation $(1+\lambda T)^3=1-\lambda^3$ is equivalent to $T^3-\zeta^2\lambda T^2-\zeta^2T+1=0$, whose reduction modulo $\lambda$ is $T^3-T+1$. This polynomial has no root in $\F_3$, so it is irreducible and separable, and $E_0=F(f(P)^{1/3})$ is the unramified extension of $F$ of degree $3$. In particular $f(P)\notin F^{\times3}$.

Suppose that $b_1^{\mu_1}b_2^{\mu_2}$ is a norm from $K(X)^\times$ to $K(Z)^\times$. By the paragraph before \Cref{app:lem:cusptest}, so is $\Phi^{\mu_1+\mu_2}G^{\mu_1}$, and by base change it is a norm from $F(X)^\times=F(Z)(h)^\times$ to $F(Z)^\times$, where $h^3=f$. In the completion of $F(Z)$ at $P$, the functions $f$ and $\Phi^{\mu_1+\mu_2}G^{\mu_1}$ have order $0$, with values $f(P)\notin F^{\times3}$ and $\Phi(P)^{\mu_1+\mu_2}G(P)^{\mu_1}$ at $P$. By \Cref{app:lem:local} b), the latter value is a norm from $E_0$ to $F$. As $E_0$ is unramified over $F$ of degree $3$, its valuation $-\mu_1$ is divisible by $3$.
\end{proof}

\begin{proof}[Proof of \Cref{app:prop:318}]
Suppose that $J(K)[3^\infty]\neq C_3$. By \Cref{app:lem:normcondition} there are $\mu_1,\mu_2\in\{0,1,2\}$, not both $0$, such that $b_1^{\mu_1}b_2^{\mu_2}$ is a norm from $K(X)^\times$ to $K(Z)^\times$. By \Cref{app:lem:cusptest,app:lem:closedpoint}, $\mu_1+\mu_2$ and $\mu_1$ are divisible by $3$, so $\mu_1=\mu_2=0$, which is a contradiction.
\end{proof}

%% file: sections/C_families.tex
\providecommand{\cC}{\mathcal{C}}
\providecommand{\cE}{\mathcal{E}}
\providecommand{\Div}{\operatorname{Div}}
\providecommand{\Pic}{\operatorname{Pic}}

\section{Rational cuspidal classes at families of levels}\label{fx:sec:families}

In this appendix we show that $\cC_H(N)(\Q)=C_H(N)$, or that the $2$-primary or the $3$-primary part of $\cC_H(N)(\Q)/C_H(N)$ is zero, for some infinite families of pairs $(N,H)$ (\Cref{fx:thm:two,fx:thm:several}), and we give three examples at large levels (\Cref{fx:prop:families}). We use the notation of \Cref{sq:sec:sequence,ru:sec:rule,fx:sec:fixed}. For a finite abelian group $A$ and a prime $\ell$ we denote by $A[\ell^\infty]$ the $\ell$-primary part of $A$. The group $\cC_H(N)(\Q)/C_H(N)$ is a subgroup of $\cE_H(N)$, whose exponent divides $12$ (\Cref{ru:thm:b}), so it is zero if and only if its $2$-primary and $3$-primary parts are zero.

\begin{theorem}\label{fx:thm:two}
Let $N\geq1$ and let $H$ be a subgroup of $(\Z/N\Z)^\times$ containing $-1$.
\begin{enumerate}
\item[a)] For a prime $p\neq3$ dividing $N$ let $\mathcal A_p$ be the group of the elements of $3$-power order of $(\Z/N\Z)^\times$ that are congruent to $1$ modulo $N/p^{\ord_p(N)}$. Suppose that $\mathcal A_p\not\subseteq H$ for at most two primes $p\neq3$ dividing $N$. Then $(\cC_H(N)(\Q)/C_H(N))[3^\infty]=0$. If also $N\geq6$ and the integer $c$ of \Cref{ru:def:rule} is $1$, then $j_N\neq Ub^3$ for every complex unit $U$ of $Y_H(N)$ and every $b\in\C(X_H(N))^\times$.
\item[b)] If $4\nmid N$ and $N$ has at most two odd prime divisors, then $(\cC_H(N)(\Q)/C_H(N))[2^\infty]=0$.
\end{enumerate}
In particular, $\cC_H(N)(\Q)=C_H(N)$ if $4\nmid N$ and $N$ has at most two odd prime divisors.
\end{theorem}

The hypothesis of a) holds if $N$ has at most two prime divisors different from $3$, and it also allows levels with arbitrarily many prime divisors (\Cref{fx:rem:axes}). We prove a) in \Cref{fx:ss:three} and b) in \Cref{fx:ss:two}. The last statement follows from them: if $N$ is even, then $\cE_H(N)[3^\infty]=0$ by \Cref{fx:prop:reductions} d), and if $N$ is odd, then $N$ has at most two prime divisors.

\subsection{Reductions}\label{fx:ss:reductions}

For $M\geq1$ we put $J_2(M)=M^2\prod_{p\mid M}(1-p^{-2})$. When two levels occur, we write $\G_H(N)$ for the group $\G_H$ of level $N$.

\begin{proposition}\label{fx:prop:reductions}
Let $\ell\in\{2,3\}$.
\begin{enumerate}
\item[a)] Let $N'\mid N$, and let $H\subseteq(\Z/N\Z)^\times$ and $H'\subseteq(\Z/N'\Z)^\times$ be subgroups containing $-1$ such that $H'$ contains the image of $H$. Then $\G_H(N)\subseteq\G_{H'}(N')$, and $z\mapsto z$ induces a morphism $f\colon X_H(N)\to X_{H'}(N')$ over $\Q$ of degree
$$d=\frac{J_2(N)\,|H'|}{J_2(N')\,|H|}.$$
Suppose that $\ell\nmid d$ and that $\cE_H(N)[\ell^\infty]$ and $\cE_{H'}(N')[\ell^\infty]$ have the same order. Then $f^*$ maps $(\cC_{H'}(N')(\Q)/C_{H'}(N'))[\ell^\infty]$ isomorphically onto $(\cC_H(N)(\Q)/C_H(N))[\ell^\infty]$.
\item[b)] Let $H_\ell$ be the group of the elements of $\ell$-power order of $H$. Then a) applies to the pairs $(N,\langle-1,H_\ell\rangle)$ and $(N,H)$.
\item[c)] Let $\ell=2$, write $N=2^eM$ with $M$ odd, and let $H'$ be the image of $H$ at the lower level. Then a) applies to $(N,H)$ and $(2^e\rad(M),H')$, and, if $e=1$, to $(N,H)$ and $(M,H')$.
\item[d)] Let $\ell=3$. If $2\mid N$ or $9\mid N$, then $\cE_H(N)[3^\infty]=0$. Suppose that $N$ is odd and $9\nmid N$, let $n$ be the product of the primes $p\neq3$ dividing $N$, and let $H'$ be the image of $H$ at the lower level. Then a) applies to $(N,H)$ and $(n,H')$. If $N$ is odd, squarefree and prime to $3$, and $p\neq N$ is a prime divisor of $N$ with $p\equiv1\pmod3$ and $\mathcal A_p\subseteq H$ (\Cref{fx:thm:two} a)), then a) applies to $(N,H)$ and $(N/p,H')$.
\end{enumerate}
\end{proposition}

\begin{proof}
a) An element of $\G_H(N)$ lies in $\G_0(N')$, and its upper left entry is congruent modulo $N'$ to an element of $H'$, so $\G_H(N)\subseteq\G_{H'}(N')$. The function field of $X_{H'}(N')$ consists of the elements of $\cF_1(N')$ invariant under $\G_{H'}(N')$ (\Cref{ss:curves}), and $\cF_1(N')\subseteq\cF_1(N)$ by the description of these fields in \Cref{prop:model}, so it is contained in the function field of $X_H(N)$. This gives $f$, which over $\C$ is the map $\G_H(N)\backslash\HH^*\to\G_{H'}(N')\backslash\HH^*$ induced by $z\mapsto z$. As $\SL_2(\Z)\to\SL_2(\Z/N\Z)$ is surjective and $\G_H(N)$ is the preimage of the group of the matrices $\mat ab0{a^{-1}}$ with $a\in H$, which has $N|H|$ elements, we have $[\SL_2(\Z):\G_H(N)]=|\SL_2(\Z/N\Z)|/(N|H|)=J_2(N)/|H|$. As $-1$ lies in both groups, $d=[\G_{H'}(N'):\G_H(N)]$ has the stated value.

As $j\circ f=j$ and the cusps of both curves are the poles of $j$ (see the text after \Cref{thm:MD}), a point of $X_H(N)$ is a cusp if and only if its image under $f$ is a cusp. So the pull-back $f^*$ and the push-forward $f_*$ of divisors map divisors supported on the cusps to such divisors, and $G_\Q$-stable divisors to $G_\Q$-stable divisors. Hence the homomorphisms $f^*\colon J_{H'}(N')\to J_H(N)$ and $f_*\colon J_H(N)\to J_{H'}(N')$, which are defined over $\Q$ and satisfy $f_*f^*=d$, map $C_{H'}(N')$ to $C_H(N)$ and back, and $\cC_{H'}(N')(\Q)$ to $\cC_H(N)(\Q)$ and back. As $\ell\nmid d$, $f^*$ is injective on $\cE_{H'}(N')[\ell^\infty]$, so by the hypothesis on the orders it maps this group isomorphically onto $\cE_H(N)[\ell^\infty]$, with inverse $d^{-1}f_*$. As both maps preserve the subgroups $(\cC(\Q)/C)[\ell^\infty]$, this proves a).

b) The degree is $[H:\langle-1,H_\ell\rangle]$, which is prime to $\ell$. If $N\leq5$, both groups $\cE$ are zero by \Cref{ru:thm:b}. Let $N\geq6$. By \Cref{co:lem:primary}, the $2$-primary parts of $\cE_H(N)$ and of $\cE_{H_2}(N)$ agree, where $\langle-1,H_2\rangle=H_2$, and so do the integers $c$ of $H$ and of $\langle-1,H_3\rangle$, as $H_3$ is the group of the elements of $3$-power order of both groups. So the orders agree by \Cref{ru:thm:b}.

c) The kernel of $(\Z/N\Z)^\times\to(\Z/N'\Z)^\times$ has order $\prod_{p\mid M}p^{\ord_p(N)-1}$ for $N'=2^e\rad(M)$, and order $1$ for $N'=M$ if $e=1$. So $d=\prod_{p\mid M}p^{2(\ord_p(N)-1)}/|\ker(H\to H')|$ is odd in the first case, and $d=J_2(2)=3$ in the second. If $N\leq5$, then $N'\leq5$, and both groups $\cE$ are zero by \Cref{ru:thm:b}, so we may assume that $N\geq6$. If $N'\leq5$, then $N$ is a prime power or $N\in\{6,10\}$, and $\cE_H(N)=\cE_{H'}(N')=0$ by \Cref{co:cor:P}, resp. by \Cref{thm:A,thm:B}, as the only subgroups of $(\Z/6\Z)^\times$ and $(\Z/10\Z)^\times$ containing $-1$ are $\{\pm1\}$ and the whole group. Let $N'\geq6$. By \Cref{co:lem:primary} a) we may replace $H$ and $H'$ by their groups $H_2$ and $H'_2$ of elements of $2$-power order. Reduction modulo $N'$ maps $H_2$ isomorphically onto $H'_2$, as the kernel above has odd order, and it maps $-1$ to $-1$ and the set $Z_2$ of $H_2$ onto that of $H'_2$. The sets $\mathcal I$ of \Cref{ru:def:rule} for $N$ and $N'$ are equal, and so are the $t_i$ and $\theta_i$, which only depend on the images of $H$ modulo $p$ for $i=p$ odd, and modulo $2i$ for $i=2^j$ with $j<e$. Hence reduction identifies the groups $\mathcal N$ and $R$ at the two levels, and the $2$-primary parts of $\cE_H(N)$ and $\cE_{H'}(N')$, which are isomorphic to these quotients $\mathcal N/R$ by \Cref{ru:prop:labels}, have the same order.

d) If $N\leq5$, then $\cE_H(N)=0$ by \Cref{ru:thm:b}. If $N\geq6$ and $2\mid N$ or $9\mid N$, then $c=0$, and $\cE_H(N)[3^\infty]=0$ by \Cref{ru:thm:b}. Let $N$ be odd with $9\nmid N$, and $N'=n$. The kernel of $(\Z/N\Z)^\times\to(\Z/n\Z)^\times$ has order $\prod_{p\mid n}p^{\ord_p(N)-1}$, times $2$ if $3\mid N$, which is prime to $3$, and $d$ is $\prod_{p\mid n}p^{2(\ord_p(N)-1)}$, times $8$ if $3\mid N$, divided by $|\ker(H\to H')|$, so it is prime to $3$. If $N\leq5$, then $n\leq5$, and both groups $\cE$ are zero by \Cref{ru:thm:b}. Let $N\geq6$. Then $n\neq1$, as otherwise $N\in\{1,3\}$. If $n=5$, then $\cE_{H'}(5)=0$ by \Cref{ru:thm:b}, and $c=0$ for $H$, as $3\nmid t_5$, so both $3$-primary parts are zero. Let $n\geq6$. Reduction maps $H_3$ isomorphically onto the group $H'_3$ of the elements of $3$-power order of $H'$. By \Cref{co:lem:roots} b), an element $a\in H_3$ lies in $Z_3$ if and only if $a^3=1$ and $a\not\equiv1\pmod p$ for every prime $p\mid n$, as such an $a$ satisfies $a\equiv1\pmod3$ if $3\mid N$. The same holds at the level $n$, so $Z_3$ is empty for $H$ if and only if it is empty for $H'$. The images of $H_3$ and $H'_3$ modulo the primes $p\mid n$ agree. So the integers $c$ of $H$ and $H'$ agree by \Cref{co:lem:primary} b).

For the last statement let $N'=N/p$. Then $d=(p^2-1)/|\ker(H\to H')|$, and the kernel contains $\mathcal A_p$, which has order $3^{\ord_3(p-1)}=3^{\ord_3(p^2-1)}$, as $p\equiv1\pmod3$. So $3\nmid d$. If $N'=5$, then $\cE_{H'}(5)=0$ by \Cref{ru:thm:b}, and $c=0$ for $H$, as $3\nmid t_5$, so both $3$-primary parts are zero. Let $N'\geq7$. The images of $H_3$ modulo the primes dividing $N'$ are the same for $H$ and $H'$, and the image of $H_3\supseteq \mathcal A_p$ modulo $p$ is not trivial. If $a\in Z_3$ for $H$, then its image lies in $Z_3$ for $H'$. Conversely, let $a'\in Z_3$ for $H'$, and let $a\in H_3$ map to $a'$. As $\mathcal A_p$ maps onto the group of the elements of $3$-power order of $(\Z/p\Z)^\times$, there is $\pi\in \mathcal A_p$ such that $a\pi$ has order $3$ modulo $p$. Then $a\pi\equiv a'\pmod{N'}$ has order $3$ modulo every prime divisor of $N$, so $a\pi\in Z_3$ by \Cref{co:lem:roots} b). Hence the integers $c$ of $H$ and $H'$ agree by \Cref{co:lem:primary} b), and so do the orders.
\end{proof}

\subsection{Siegel functions at full level}\label{fx:ss:siegel}

\begin{lemma}\label{fx:lem:kappa}
The character $\kappa$ is equal to $\chi_3\psi_2^{-1}$ (\Cref{lem:invchar} a)). So it is trivial on $\G(12)$, $\kappa^4=\chi_3$ is trivial on $\G(3)$, and $\kappa^9=\psi_2^{-1}$. If $N$ is prime to $6$, then $\kappa(\gamma_N)=\kappa(\gamma)^N$ and $\psi_2(\gamma_N)=\psi_2(\gamma)^N$ for $\gamma\in\G_0(N)$.
\end{lemma}

\begin{proof}
Both $\kappa$ and $\chi_3\psi_2^{-1}$ take the value $e^{2\pi i/12}$ at $T$, so they are equal by \Cref{ro:lem:abSL2} a), and the next statements follow from \Cref{lem:invchar} a), as $\chi_3$ and $\psi_2$ have orders $3$ and $4$. Let $N$ be prime to $6$ and $\alpha=\mat N001\bmod12$, an element of $\GL_2(\Z/12\Z)$. For $\gamma\in\G_0(N)$ we have $\gamma_N\equiv\alpha\gamma\alpha^{-1}\pmod{12}$. As $\kappa$ is trivial on $\G(12)$, the map $\gamma\mapsto\kappa(\alpha\gamma\alpha^{-1})$ is a character of $\SL_2(\Z)$, and its value at $T$ is $\kappa(T^N)$. So it is equal to $\kappa^N$ by \Cref{ro:lem:abSL2} a). The same argument applies to $\psi_2$.
\end{proof}

Let $n\geq3$ be odd. We put $A_n=(\Z/n\Z)^2\setminus\{0\}$, the set of the nonzero rows, on which $\SL_2(\Z)$ acts by right multiplication through its reduction modulo $n$, and we denote by $\Z[A_n]$ the free abelian group on the symbols $[r]$, $r\in A_n$, with the convention $[0]=0$. The group $\SL_2(\Z)$ acts on $\Z[A_n]$ by $[r]\gamma=[r\gamma]$. For $r\in A_n$ let $g_r$ be the Siegel function of \Cref{fx:ss:pairs} at the level $n$. It is defined up to a root of unity, and $g_r\circ\gamma$ is a constant times $g_{r\gamma}$ for $\gamma\in\SL_2(\Z)$. For $k=\sum_rk_r[r]\in\Z[A_n]$ we put $g^k=\prod_rg_r^{k_r}$ and $\mathrm{wt}(k)=\sum_rk_r$, and we denote by $\mathcal G_n$ the group of the functions $g^k$ modulo the nonzero constants. It is torsion free, as a holomorphic function on $\HH$ some power of which is constant is constant, and $k\mapsto g^k$ induces a surjective homomorphism $\Z[A_n]\to\mathcal G_n$, compatible with the actions of $\SL_2(\Z)$. Let $r=(a,b)\in A_n$ with $a\in\{0,\dots,n-1\}$. By the expansion of $g_r$ in \Cref{fx:ss:pairs}, $g_r(z+n)=e^{\pi inB_2(a/n)}g_r(z)$, and $e^{\pi in((a/n)^2-a/n)}=e^{\pi ia(a-n)/n}$ is an $n$-th root of unity, as $a(a-n)$ is even. Hence
\begin{equation}\label{fx:eq:Tn}
g^k(z+n)=e^{2\pi i\,n\,\mathrm{wt}(k)/12}\,\zeta\,g^k(z)\qquad\text{with }\zeta^n=1.
\end{equation}
Suppose that $3\nmid n$. If $g^k$ is constant, then raising \eqref{fx:eq:Tn} to the power $4n$ gives $e^{2\pi in^2\mathrm{wt}(k)/3}=1$, so $3\mid\mathrm{wt}(k)$. Hence $\mathrm{wt}(k)\bmod3$ depends only on the class of $g^k$, and $\mathrm{wt}$ induces a homomorphism from $\mathcal G_n\otimes\Z_{(3)}$ to $\F_3$, which we also denote by $\mathrm{wt}$.

We use the following theorem of Kubert, which describes all the congruence functions without zeros or poles on $\HH$ some power of which is invariant under $\G(N)$. For $x=(x_1,x_2)\in\Q^2\setminus\Z^2$ let
$$\mathfrak e_x(z)=e^{\pi iB_2(\{x_1\})z/2}\prod_{t>0,\ t\equiv x_1\ (\mathrm{mod}\ 1)}\bigl(1-e^{2\pi i(tz+x_2)}\bigr),$$
the function of \cite[(3.4)]{Stevens}. It is holomorphic and has no zeros on $\HH$, and it depends only on $x$ modulo $\Z^2$.

\begin{theorem}[{Kubert \cite{Kubert81b}, see also \cite[Section 3, (3.1)--(3.5) and the theorem on p.~530]{Stevens}}]\label{fx:thm:kubert}
Let $\mathcal R$ be the subgroup of the free abelian group $\Z[\Q^2/\Z^2\setminus\{0\}]$ on the symbols $[x]$ generated by the elements $\sum_{ky=x}[y]-[x]$ for $x\neq0$ and $\sum_{ky=0,\,y\neq0}[y]$, where $k\geq1$, and put $\mathbb U=\Z[\Q^2/\Z^2\setminus\{0\}]/\mathcal R$. For odd $N\geq1$ let $\mathbb U_N\subseteq\mathbb U$ be the subgroup generated by the classes of the $[x]$ with $Nx=0$, and $\mathbb U_N^+$ its subgroup of the elements fixed by $[x]\mapsto[-x]$. Let $\mathcal U_N$ be the group of the holomorphic functions $s\colon\HH\to\C^\times$ that are congruence functions and have a positive power invariant under $\G(N)$. Then $[x]\mapsto\mathfrak e_x$ induces a homomorphism $\mathfrak e$ from $\mathbb U$ to the group of the holomorphic functions $\HH\to\C^\times$, and $\mathfrak e$ induces an isomorphism from $\mathbb U_N^+$ onto $\mathcal U_N/\C^\times$, compatible with the actions of $\SL_2(\Z)$ by $[x]\gamma=[x\gamma]$ and $s\mapsto s\circ\gamma$.
\end{theorem}

Stevens proves that the functions $\mathfrak e(u)$, $u\in\mathbb U_N^+$, lie in $\mathcal U_N$, and refers to \cite{Kubert81b} or \cite[Chapter 4]{KubertLang} for the rest of the proof. Kubert's proof is for odd $N$ \cite[Theorem 4.12]{Kubert81b} (see also \cite[p.~520]{Stevens}), which is why we state the theorem only for odd $N$. Recall also that $\mathfrak e_x\mathfrak e_{-x}$ is a nonzero constant times the Siegel function $g_x$ \cite[(3.8)]{Stevens}.

Let $n\geq3$ be odd and squarefree. For a prime $p\mid n$ let $P_p\subseteq(\Z/n\Z)^2$ be the subgroup of the elements killed by $p$, which we identify with $(\Z/p\Z)^2$ by reduction modulo $p$. Then $(\Z/n\Z)^2=\bigoplus_{p\mid n}P_p$. For $r\in(\Z/n\Z)^2$ whose component in $P_p$ is $0$ we put
$$\partial_p(r)=\sum_{y\in P_p}[r+y]-[pr]\in\Z[A_n],$$
and we denote by $\mathcal R_n$ the subgroup of $\Z[A_n]$ generated by the elements $\partial_p(r)$. The rows $r+y$, $y\in P_p$, are the solutions $r'$ of $pr'=pr$, so the $\partial_p(r)$ are distribution relations. We let $-1$ act on $\Z[A_n]$ by $[r]\mapsto[-r]$, and for a module $V$ over $\Z[\frac12]$ with an action of $-1$ we denote by $V^+$ the submodule of the elements fixed by $-1$.

\begin{lemma}\label{fx:lem:presentation}
Let $n\geq3$ be odd and squarefree.
\begin{enumerate}
\item[a)] For every $k\in\mathcal R_n$ the function $g^k$ is constant, and so is $g_r/g_{-r}$ for every $r\in A_n$.
\item[b)] The map $[r]\mapsto[r/n]$ induces an isomorphism $\Z[A_n]/\mathcal R_n\simeq\mathbb U_n$, compatible with the actions of $\SL_2(\Z)$, and these groups are free of rank $J_2(n)-1$.
\end{enumerate}
\end{lemma}

\begin{proof}
a) By \cite[(3.5) and (3.8)]{Stevens}, $\prod_y\mathfrak e_y=\mathfrak e_x$, where $y$ runs through the elements of $\Q^2/\Z^2$ with $py=x$, $\prod_y\mathfrak e_y=1$, where $y\neq0$ runs through the elements of $\Q^2/\Z^2$ with $py=0$, and $\mathfrak e_x\mathfrak e_{-x}$ is a nonzero constant times the Siegel function $g_x$. In particular $g_x/g_{-x}$ is constant. Applying the first two identities to $x=pr/n$ and to $-x$ and multiplying, we find that $g^{\partial_p(r)}$ is constant.

b) For every prime $p\mid n$ choose $x_p\in P_p\setminus\{0\}$. The classes of the elements $[\sum_py_p]$ with $y_p\in P_p\setminus\{x_p\}$ for every $p$, not all $y_p$ zero, generate $\Z[A_n]/\mathcal R_n$: if $r=r'+x_p$ with $r'$ of component $0$ in $P_p$, then $[r]=[pr']-[r']-\sum_{y\in P_p\setminus\{0,x_p\}}[r'+y]$ modulo $\mathcal R_n$, and the rows on the right are smaller than $r$ for the lexicographic order on the pairs formed by the number of nonzero components and the number of components equal to one of the chosen elements $x_{p'}$. There are $\prod_p(p^2-1)-1=J_2(n)-1$ of these elements. The map $[r]\mapsto[r/n]$ from $\Z[A_n]$ onto $\mathbb U_n$ is compatible with the actions of $\SL_2(\Z)$, and it vanishes on $\mathcal R_n$, as $\partial_p(r)$ maps to the generator $\sum_{py=x}[y]-[x]$ of $\mathcal R$ with $x=pr/n$ if $r\neq0$, and to $\sum_{py=0,y\neq0}[y]$ if $r=0$. Let $\mathbb U'$ be the universal ordinary distribution of dimension $2$ of Kubert \cite{Kubert79}, the free abelian group on the symbols $(x)$, $x\in\Q^2/\Z^2$, modulo the relations $\sum_{ky=x}(y)=(x)$ for $x\in\Q^2/\Z^2$ and $k\geq1$, and let $\mathbb U'_n$ be its subgroup generated by the classes of the $(x)$ with $nx=0$. The coefficient of $(0)$ in each of these relations is $0$, and for $x=0$ the relation is $\sum_{ky=0,y\neq0}(y)=0$. So $(x)\mapsto[x]$ for $x\neq0$ identifies $\mathbb U'$ with $\Z(0)\oplus\mathbb U$, and $\mathbb U'_n$ with $\Z(0)\oplus\mathbb U_n$. By \cite[Theorem 4.14 (i)]{Kubert79}, $\mathbb U'_n$ is free of rank equal to the number of elements of order $n$ of $\Q^2/\Z^2$ (the order of the group $C^2(n)$ there, see \cite[p.~187]{Kubert79}), which is $J_2(n)$. So $\mathbb U_n$ is free of rank $J_2(n)-1$, and the surjection from $\Z^{J_2(n)-1}$ onto $\Z[A_n]/\mathcal R_n$ given by the generators above, followed by the surjection onto $\mathbb U_n$, is a surjection between free groups of the same finite rank, hence an isomorphism. So both surjections are isomorphisms.
\end{proof}

\begin{lemma}\label{fx:lem:plus}
Let $n\geq3$ be odd and squarefree, and let $\Theta$ be $\Z[\frac12]$ or $\Z_{(3)}$. Then $k\mapsto g^k$ induces an isomorphism from $(\Z[A_n]/\mathcal R_n\otimes\Theta)^+$ onto $\mathcal G_n\otimes\Theta$.
\end{lemma}

\begin{proof}
By \Cref{fx:lem:presentation} a), $k\mapsto g^k$ is well defined on $\Z[A_n]/\mathcal R_n\otimes\Theta$. Let $\iota$ be the involution $[r]\mapsto[-r]$, and let $\phi$ be the isomorphism of \Cref{fx:lem:presentation} b), which is compatible with $\iota$ and with $[x]\mapsto[-x]$. As $\mathfrak e_x\mathfrak e_{-x}$ is a constant times $g_x$, the function $g^k$ is a constant times $\mathfrak e(\phi(k+\iota k))$. By \Cref{fx:lem:presentation} a), $g^{\iota k}=g^k$ in $\mathcal G_n\otimes\Theta$, so $g^k=g^x$ with $x=\frac12(k+\iota k)$, which is fixed by $\iota$. So the map is surjective. If $x$ is fixed by $\iota$ and $g^x$ is trivial in $\mathcal G_n\otimes\Theta$, then $\mathfrak e(\phi(2x))$ is trivial in $(\mathcal U_n/\C^\times)\otimes\Theta$, and as $\phi(2x)\in\mathbb U_n^+\otimes\Theta$, \Cref{fx:thm:kubert} gives $\phi(2x)=0$, so $x=0$.
\end{proof}

\begin{lemma}\label{fx:lem:twoprimes}
Let $n=pq$ with distinct odd primes $p$ and $q$, and let $\partial\colon\Z[P_p\setminus\{0\}]\oplus\Z[P_q\setminus\{0\}]\to\Z[A_n]$ be the homomorphism with $\partial([y_p])=\partial_q(y_p)$ and $\partial([y_q])=\partial_p(y_q)$.
\begin{enumerate}
\item[a)] We have $\mathcal R_n=\Z\partial_p(0)\oplus\Z\partial_q(0)\oplus\mathcal R'_n$, where $\mathcal R'_n$ is the image of $\partial$, and the kernel of $\partial$ is generated by $\mathbf s=(\sum_{y_p\neq0}[y_p],-\sum_{y_q\neq0}[y_q])$.
\item[b)] Let $\Theta\in\{\Z,\Z_{(3)}\}$, and let $G$ be a finite group acting on $(\Z/n\Z)^2$ by group automorphisms. Composing the projection of $\mathcal R_n\otimes\Theta$ onto $\mathcal R'_n\otimes\Theta$ with the connecting homomorphism of the exact sequence
$$0\to\Theta\mathbf s\to\Theta[P_p\setminus\{0\}]\oplus\Theta[P_q\setminus\{0\}]\to\mathcal R'_n\otimes\Theta\to0$$
we obtain an injective homomorphism $H^1(G,\mathcal R_n\otimes\Theta)\to H^2(G,\Theta)\simeq\Hom(G,\Q/\Theta)$. Its image is the group of the homomorphisms that vanish on the stabilizer in $G$ of every element of $(P_p\cup P_q)\setminus\{0\}$.
\end{enumerate}
\end{lemma}

\begin{proof}
a) Let $a$ and $b$ be the coefficient vectors of an element of $\Z[P_p\setminus\{0\}]\oplus\Z[P_q\setminus\{0\}]$. The coefficient of its image under $\partial$ at $y_p+y_q$ with $y_p,y_q\neq0$ is $a_{y_p}+b_{y_q}$, and at $y_p\in P_p\setminus\{0\}$ it is $a_{y_p}-a_{y'_p}$, where $qy'_p=y_p$. If the image is $0$, then $a_{y_p}=-b_{y_q}$ for all $y_p$ and $y_q$, so the element is a multiple of $\mathbf s$, and conversely $\partial(\mathbf s)=0$, as $y_p\mapsto qy_p$ permutes $P_p\setminus\{0\}$. The elements $\partial_p(0)$ and $\partial_q(0)$ are supported on $P_p$ and $P_q$, while a nonzero element of $\mathcal R'_n$ has a nonzero coefficient at some $y_p+y_q$ with $y_p,y_q\neq0$, so the sum is direct. It is $\mathcal R_n$, as the $\partial_p(r)$ with $r\in P_q\setminus\{0\}$ and the $\partial_q(r)$ with $r\in P_p\setminus\{0\}$ are the images of the basis elements under $\partial$.

b) The group $G$ preserves $P_p$ and $P_q$ and commutes with the multiplication by integers, so $\partial_p(r)\gamma=\partial_p(r\gamma)$ for $\gamma\in G$, and $G$ preserves the three summands and fixes $\partial_p(0)$, $\partial_q(0)$ and $\mathbf s$. As $\Theta$ is torsion free, $H^1(G,\Theta)=\Hom(G,\Theta)=0$. For a permutation module $\Theta[X]$, Shapiro's lemma gives $H^i(G,\Theta[X])=\bigoplus_xH^i(G_x,\Theta)$, where $x$ runs through representatives of the orbits and $G_x$ is the stabilizer, so $H^1(G,\Theta[X])=0$, and the map $H^2(G,\Theta)\to H^2(G,\Theta[X])$ induced by $1\mapsto\sum_{x\in X}[x]$ is the sum of the restrictions to the $G_x$. The long exact sequences now give the injection, with image the kernel of the restrictions to the stabilizers $G_x$, $x\in(P_p\cup P_q)\setminus\{0\}$. The isomorphism $H^2(G,\Theta)\simeq H^1(G,\Q/\Theta)=\Hom(G,\Q/\Theta)$ comes from $0\to\Theta\to\Q\to\Q/\Theta\to0$, as $H^i(G,\Q)=0$ for $i\geq1$, and it is compatible with restriction.
\end{proof}

\subsection{The prime \texorpdfstring{$3$}{3} at two primes}\label{fx:ss:three}

\begin{lemma}\label{fx:lem:jcube}
Let $N\geq7$ be odd and prime to $3$, and let $H$ be a subgroup of $(\Z/N\Z)^\times$ containing $-1$. Suppose that $j_N=Ub^3$ with a complex unit $U$ of $Y_H(N)$ and $b\in\C(X_H(N))^\times$. Then there is $k\in\Z[A_N]$ with $3\nmid\mathrm{wt}(k)$ such that the class of $g^k$ in $\mathcal G_N$ is fixed by $\G_H$.
\end{lemma}

\begin{proof}
Let $G(z)=\gamma_2(Nz)$. By \Cref{lem:gammas}, $G$ is holomorphic on $\HH$ and $G^3=j_N$, and $G\circ\gamma=\kappa(\gamma_N)^{-4}G$ for $\gamma\in\G_0(N)$ (see the proof of \Cref{fx:cor:cube}). Put $s=b/G$, as in that proof. Then $s^3=1/U$, so $s$ is holomorphic and has no zeros on $\HH$, and $s\circ\gamma=\kappa(\gamma_N)^4s$ for $\gamma\in\G_H$. If $\gamma\in\G(3N)$, then $\gamma_N\in\G(3)$, so $s$ is invariant under $\G(3N)$ by \Cref{fx:lem:kappa}, and it is meromorphic at the cusps, as $s^3=1/U$ is (see the text after \Cref{fx:thm:descent}).

As $s^3=1/U$ is invariant under $\G(N)\subseteq\G_H$, the function $s$ lies in the group $\mathcal U_N$ of \Cref{fx:thm:kubert}. Let $u\in\mathbb U_N^+$ correspond to the class of $s$, and let $k\in\Z[A_N]$ be such that $u$ is the class of $\sum_rk_r[r/N]$. As $u$ is fixed by $[x]\mapsto[-x]$, $2u$ is the class of $\sum_rk_r([r/N]+[-r/N])$, and as $\mathfrak e_x\mathfrak e_{-x}$ is a constant times $g_x$, we obtain $s^2=\alpha\,g^k$ with $\alpha\in\C^\times$.

As $T^N\in\G_H$ and $(T^N)_N=T^{N^2}$, we have $s^2(z+N)=e^{2\pi i\cdot8N^2/12}s^2(z)$. Comparing with \eqref{fx:eq:Tn} and raising to the power $4N$ gives $e^{2\pi iN^2\mathrm{wt}(k)/3}=e^{2\pi i\cdot8N^3/3}$, so $\mathrm{wt}(k)\equiv2N\not\equiv0\pmod3$. Finally, for $\gamma\in\G_H$ the function $g^k\circ\gamma$ is a constant times $g^k$, and also a constant times $g^{k\gamma}$, so the class of $g^k$ is fixed by $\G_H$.
\end{proof}

\begin{proposition}\label{fx:prop:three}
Let $N=pq$ with distinct primes $p,q\equiv1\pmod3$, and let $H$ be a subgroup of $(\Z/N\Z)^\times$ containing $-1$ for which $c=1$. Then $j_N\neq Ub^3$ for every complex unit $U$ of $Y_H(N)$ and every $b\in\C(X_H(N))^\times$, and $(\cC_H(N)(\Q)/C_H(N))[3^\infty]=0$.
\end{proposition}

\begin{proof}
By \Cref{fx:cor:cube}, $\cE_H(N)[3^\infty]$ is generated by $x_j$, and the two statements are equivalent. Suppose that $j_N=Ub^3$, and let $k$ be as in \Cref{fx:lem:jcube}. Put $\mathcal O=\Z_{(3)}$ and $V=\Z[A_N]/\mathcal R_N\otimes\mathcal O$, and let $\xi\in V^+$ be the image of $\frac12(k+k')$, where $k'$ is the image of $k$ under $[r]\mapsto[-r]$. By \Cref{fx:lem:plus}, $\xi$ corresponds to the class of $g^k$ in $\mathcal G_N\otimes\mathcal O$, so $\xi$ is fixed by $\G_H$. The homomorphism $\Z[A_N]\to\F_3$, $[r]\mapsto1$, vanishes on $\mathcal R_N$, as $\mathrm{wt}(\partial_p(r))=p^2-1$, and the induced map $\mathrm{wt}\colon V\to\F_3$ satisfies $\mathrm{wt}(\xi)\equiv\mathrm{wt}(k)\not\equiv0\pmod3$.

Let $D$ be the group of the matrices $\mat\sigma00{\sigma^{-1}}\in\SL_2(\Z/N\Z)$ with $\sigma\in H_3$. They lie in the image of $\G_H$, so they fix $\xi$. For $\delta\in D$ we have $S\delta S^{-1}=\delta^{-1}$, so $\xi S$ is fixed by $D$, and $\mathrm{wt}(\xi S)=\mathrm{wt}(\xi)$. The exact sequence $0\to\mathcal R_N\otimes\mathcal O\to\mathcal O[A_N]\to V\to0$ of $D$-modules gives a connecting homomorphism $V^D\to H^1(D,\mathcal R_N\otimes\mathcal O)$, whose kernel is the image of $\mathcal O[A_N]^D$, and $H^1(D,\mathcal R_N\otimes\mathcal O)$ embeds into $\Hom(D,\Q/\mathcal O)$ by \Cref{fx:lem:twoprimes} b). The matrix $S$ acts on $(\Z/N\Z)^2$ by a group automorphism, so it acts on these modules, fixing $\partial_p(0)$, $\partial_q(0)$ and $\mathbf s$, and the maps are compatible with these actions and with the automorphism $\delta\mapsto S\delta S^{-1}=\delta^{-1}$ of $D$: if $\tilde\xi\in\mathcal O[A_N]$ lifts $\xi$, then $\tilde\xi S$ lifts $\xi S$, and $(\tilde\xi S)\delta-\tilde\xi S=(\tilde\xi\delta^{-1}-\tilde\xi)S$ for $\delta\in D$. This automorphism acts on $\Hom(D,\Q/\mathcal O)$ by $\varphi\mapsto-\varphi$. Hence the images of $\xi$ and $\xi S$ in $H^1(D,\mathcal R_N\otimes\mathcal O)$ are opposite, and $\xi+\xi S$ is the image of an element of $\mathcal O[A_N]^D$.

The group $\mathcal O[A_N]^D$ is spanned by the sums over the orbits of $D$ on $A_N$. Let $r\in A_N$ have a nonzero component $(x_1,x_2)\in P_p$. If $\mat\sigma00{\sigma^{-1}}$ fixes $r$, then $(\sigma x_1,\sigma^{-1}x_2)=(x_1,x_2)$, so $\sigma\equiv1\pmod p$. As $c=1$, the image of $H_3$ in $(\Z/p\Z)^\times$ is not trivial (\Cref{co:lem:primary} b)), so the orbit of $r$ has length divisible by $3$. The same holds for $q$. So $\mathrm{wt}$ vanishes on the image of $\mathcal O[A_N]^D$, and $0=\mathrm{wt}(\xi+\xi S)=2\,\mathrm{wt}(\xi)$ in $\F_3$, which contradicts $\mathrm{wt}(\xi)\neq0$.
\end{proof}

\begin{proof}[Proof of \Cref{fx:thm:two} a)]
If $N\leq5$, then $\cE_H(N)=0$ by \Cref{ru:thm:b}, so let $N\geq6$. If $N$ is even or $9\mid N$, then $\cE_H(N)[3^\infty]=0$ by \Cref{fx:prop:reductions} d). Let $N$ be odd with $9\nmid N$. If some prime $p\neq3$ dividing $N$ is not congruent to $1$ modulo $3$, then $3\nmid t_p$, so $c=0$, and again $\cE_H(N)[3^\infty]=0$. Suppose that all these primes are congruent to $1$ modulo $3$, let $n$ be their product, and let $H_n$ be the image of $H$ in $(\Z/n\Z)^\times$. As the kernel of $(\Z/N\Z)^\times\to(\Z/n\Z)^\times$ has order prime to $3$, reduction modulo $n$ maps $H_3$ isomorphically onto the group of the elements of $3$-power order of $H_n$. It maps the group $\mathcal A_p$ of the level $N$ onto the group $\mathcal A_p$ of the level $n$, as an element of $3$-power order of $(\Z/N\Z)^\times$ is congruent to $1$ modulo $3$ if $3\mid N$, and is congruent to $1$ modulo every power of a prime $p'\neq3$ dividing $N$ if it is congruent to $1$ modulo $p'$. So $\mathcal A_p\subseteq H$ if and only if $\mathcal A_p\subseteq H_n$. In the same way, removing a prime from a squarefree level maps the groups $\mathcal A_{p'}$ of the other primes $p'$ onto the corresponding groups of the lower level. By \Cref{fx:prop:reductions} d), applied to $(N,H)$ and $(n,H_n)$ and then repeatedly to the current level and a prime divisor $p$ of it with $\mathcal A_p\subseteq H$, as long as the level has at least three prime divisors (such a $p$ exists by the hypothesis of a)), we obtain a squarefree level $n'$ with at most two prime divisors and the image $H'$ of $H$, such that $\cE_H(N)[3^\infty]$ and $\cE_{H'}(n')[3^\infty]$ have the same order and $(\cC_H(N)(\Q)/C_H(N))[3^\infty]$ is isomorphic to $(\cC_{H'}(n')(\Q)/C_{H'}(n'))[3^\infty]$. As $N\geq6$, the level $n'$ has a prime divisor. If $n'$ is a prime, then $\cE_{H'}(n')=0$ (\Cref{co:cor:P}). Otherwise, $\cE_{H'}(n')[3^\infty]=0$ if $c=0$ for $H'$, and \Cref{fx:prop:three} applies if $c=1$. So $(\cC_H(N)(\Q)/C_H(N))[3^\infty]=0$. If $c=1$ for $H$, then $x_j$ generates $\cE_H(N)[3^\infty]$ and does not lie in $\cC_H(N)(\Q)/C_H(N)$, and the last statement follows from \Cref{fx:cor:cube}.
\end{proof}

\begin{remark}\label{fx:rem:axes}
Let $r_1,\dots,r_k$ be distinct primes congruent to $1$ modulo $3$ and different from $7$ and $19$, put $N=133r_1\cdots r_k$, and let $H$ be generated by $-1$, the element congruent to $4$ modulo $133$ and to $1$ modulo every $r_i$, and the groups $\mathcal A_{r_1},\dots,\mathcal A_{r_k}$. Then $c=1$, as $N$ is odd and not divisible by $9$, the elements of $3$-power order of $H$ have a nontrivial image modulo every prime divisor of $N$, and no element of $H$ has order $3$ modulo both $7$ and $19$, because $4$ has order $3$ modulo $7$ and order $9$ modulo $19$. So $\cE_H(N)[3^\infty]\simeq\Z/3\Z$, while $(\cC_H(N)(\Q)/C_H(N))[3^\infty]=0$ by \Cref{fx:thm:two} a).
\end{remark}

\subsection{The prime \texorpdfstring{$3$}{3} at several primes}\label{fx:ss:several}

Let $n>1$ be squarefree, with every prime divisor congruent to $1$ modulo $3$, and let $\mathcal O=\Z_{(3)}$. For a prime $p\mid n$ let $3^{a_p}$ be the largest power of $3$ dividing $p-1$, put $m_p=(p-1)/3^{a_p}$, and let $\log_p\colon(\Z/p\Z)^\times\to\Z/3^{a_p}\Z$ be a surjective homomorphism. A \textit{slot} is a family $v=(\eps_q,k_q)_{q\in J}$, where $J$ is a nonempty set of prime divisors of $n$, the \textit{support} of $v$, and $\eps_q\in\{\pm1\}$ and $k_q\in\Z/3^{a_q}\Z$ for $q\in J$. For a prime $p\mid n$, a family $v$ of this form with $p\notin J$, where now $J=\emptyset$ is allowed, and $(\eps,k)\in\{\pm1\}\times\Z/3^{a_p}\Z$, we denote by $(\eps,k)\otimes v$ the slot of support $J\cup\{p\}$ that extends $v$ by $(\eps,k)$ at $p$, and we put $p\ast v=(\eps_q,k_q+\log_q(p))_{q\in J}$. Let $\mathcal T_n$ be the $\mathcal O$-module generated by the slots with the relations
\begin{equation}\label{fx:eq:slots}
m_p\Bigl(p\sum_k(1,k)\otimes v+\sum_k(-1,k)\otimes v\Bigr)=p\ast v-v
\end{equation}
for all $p$ and $v$ as above, where $k$ runs through $\Z/3^{a_p}\Z$ and the right side is $0$ if $J=\emptyset$. The group $\prod_{q\mid n}\Z/3^{a_q}\Z$ acts on $\mathcal T_n$ by $\mathbf u(\eps_q,k_q)_{q\in J}=(\eps_q,k_q+\eps_qu_q)_{q\in J}$, and we denote by $\mathcal T_n^{\mathcal S}$ the submodule of the elements fixed by a subgroup $\mathcal S$. For a nonempty set $J$ of prime divisors of $n$ and $\eps\in\{\pm1\}^J$ let $w_{J,\eps}\colon\mathcal T_n\to\F_3$ be the $\mathcal O$-linear map that sends a slot to $1$ if its support is $J$ and its signs are the $\eps_q$, and to $0$ otherwise. It is well defined, as in each relation \eqref{fx:eq:slots} the coefficients of these slots add up to $0$ modulo $3$, since $a_p\geq1$. We put $W=\sum_{J,\eps}w_{J,\eps}$, which sends every slot to $1$. For a subgroup $\mathcal S$ of $\prod_q\Z/3^{a_q}\Z$ we say that $(J,\eps)$ is \textit{separated} for $\mathcal S$ if the group of the vectors $(\eps_qu_q)_{q\in J}$, $\mathbf u\in\mathcal S$, is not contained in the subgroup $\mathcal L_J$ of $\prod_{q\in J}\Z/3^{a_q}\Z$ generated by the vectors $(\log_q(p))_{q\in J}$ with $p\mid n$ and $p\notin J$.

\begin{theorem}\label{fx:thm:several}
Let $N\geq7$ be prime to $3$, let $H$ be a subgroup of $(\Z/N\Z)^\times$ containing $-1$ for which $c=1$, let $n$ be the product of the prime divisors of $N$, and let $\mathcal S\subseteq\prod_{p\mid n}\Z/3^{a_p}\Z$ be the image of $H_3$ under $a\mapsto(\log_p(a\bmod p))_p$.
\begin{enumerate}
\item[a)] We have $(\cC_H(N)(\Q)/C_H(N))[3^\infty]=0$ if and only if $W(\mathcal T_n^{\mathcal S})=0$.
\item[b)] If $(J,\eps)$ is separated for $\mathcal S$, then $w_{J,\eps}(\mathcal T_n^{\mathcal S})=0$. In particular, $W(\mathcal T_n^{\mathcal S})=0$ if every $(J,\eps)$ is separated for $\mathcal S$.
\item[c)] If the order of $p$ modulo $q$ is prime to $3$ for all distinct prime divisors $p$ and $q$ of $N$, then $(\cC_H(N)(\Q)/C_H(N))[3^\infty]=0$.
\end{enumerate}
\end{theorem}

As $c=1$, every prime divisor of $N$ is congruent to $1$ modulo $3$, by \Cref{co:lem:primary} b), so the objects above are defined.

\begin{lemma}\label{fx:lem:compression}
Let $n>1$ be squarefree, with every prime divisor congruent to $1$ modulo $3$, let $H$ be a subgroup of $(\Z/n\Z)^\times$ containing $-1$, and let $\mathcal S$ be the image of $H_3$ under $a\mapsto(\log_p(a\bmod p))_p$. Then the image of $(\mathcal G_n\otimes\mathcal O)^{\G_H}$ under $\mathrm{wt}$ is equal to $W(\mathcal T_n^{\mathcal S})$.
\end{lemma}

\begin{proof}
For $p\mid n$ let $C_p$ be the subgroup of order $m_p$ of $(\Z/p\Z)^\times$, the kernel of $\log_p$, and let $K\subseteq\GL_2(\Z/n\Z)$ be the group of the matrices that are upper triangular modulo every $p\mid n$ with diagonal entries in $C_p$. It acts on $(\Z/n\Z)^2$ by right multiplication, preserving every $P_p$ and commuting with the multiplication by integers, so it preserves $\mathcal R_n$ and acts on $V=\Z[A_n]/\mathcal R_n\otimes\mathcal O$. Its order $\prod_ppm_p^2$ is prime to $3$, and it contains $-1$, as $m_p$ is even. Let $D$ be the group of the matrices $\mat\sigma00{\sigma^{-1}}$ with $\sigma\in H_3$. It normalizes $K$, and the image $\bar\G_H$ of $\G_H$ in $\SL_2(\Z/n\Z)$ lies in $KD$, as $\mat ab0{a^{-1}}=\mat{a'}{ba_3}0{a'^{-1}}\mat{a_3}00{a_3^{-1}}$ if $a=a'a_3$ with $a_3\in H_3$ and $a'$ of order prime to $3$. By \Cref{fx:lem:plus}, $\mathcal G_n\otimes\mathcal O\simeq V^+$, compatibly with the actions of $\bar\G_H$ and with $\mathrm{wt}$, which on $V$ is induced by $[r]\mapsto1$ (as in the proof of \Cref{fx:prop:three}).

For $x\in(V^+)^D$ the element $x'=|K|^{-1}\sum_{\beta\in K}x\beta$ is fixed by $K$ and by $D$, as $D$ normalizes $K$, and $\mathrm{wt}(x')=\mathrm{wt}(x)$. As $D\subseteq\bar\G_H\subseteq KD$, the images under $\mathrm{wt}$ of $(V^+)^D$, $(V^+)^{\bar\G_H}$ and $(V^+)^{KD}$ coincide. As $|K|$ is invertible in $\mathcal O$, the projection from $V^K$ to the group $V_K$ of the $K$-coinvariants is an isomorphism, compatible with the actions of $D$ and with $\mathrm{wt}$, and $V_K=(V^+)_K$, as $-1\in K$ acts by $-1$ on the elements $x$ with $x(-1)=-x$. So the image of $(V^+)^{KD}$ under $\mathrm{wt}$ is $\mathrm{wt}((V_K)^D)$.

It remains to identify $V_K$ with $\mathcal T_n$. For $p\mid n$ and $y=(y_1,y_2)\in P_p\setminus\{0\}$, the orbit of $y$ under the upper triangular matrices modulo $p$ with diagonal entries in $C_p$ is the set of the $(y'_1,y'_2)$ with $y'_1\in y_1C_p$ if $y_1\neq0$, and the set of the $(0,y'_2)$ with $y'_2\in y_2C_p$ if $y_1=0$. These orbits have $pm_p$, resp. $m_p$, elements, and we label them by $(1,\log_p(y_1))$, resp. $(-1,\log_p(y_2))$. As $K$ is the product of these groups for the primes $p\mid n$, this identifies the orbits of $K$ on $A_n$ with the slots, and the orbit of a row with components $y_q$, $q\in J$, with the slot formed by the labels of the $y_q$. The image of $\partial_p(r)$ in $V_K$, for $r$ in the orbit $v$, is
$$v+m_p\Bigl(p\sum_k(1,k)\otimes v+\sum_k(-1,k)\otimes v\Bigr)-p\ast v,$$
as $pr$ lies in the orbit $p\ast v$, with the convention that the empty slot is $0$. So $V_K\simeq\mathcal T_n$. The matrix $\mat\sigma00{\sigma^{-1}}$ maps $(y_1,y_2)$ to $(\sigma y_1,\sigma^{-1}y_2)$, so it acts on $\mathcal T_n$ as the element $(\log_p(\sigma))_p$ of $\mathcal S$, and $\mathrm{wt}$ corresponds to $W$. Hence $\mathrm{wt}((V_K)^D)=W(\mathcal T_n^{\mathcal S})$.
\end{proof}

\begin{lemma}\label{fx:lem:jcubeconv}
Let $n>1$ be squarefree, with every prime divisor congruent to $1$ modulo $3$, let $H$ be a subgroup of $(\Z/n\Z)^\times$ containing $-1$ with $Z_3=\emptyset$, and let $x_j\in\cE_H(n)$ be as in \Cref{fx:cor:cube}. Suppose that there is $k\in\Z[A_n]$ with $3\nmid\mathrm{wt}(k)$ such that the class of $g^k$ in $\mathcal G_n$ is fixed by $\G_H$. Then $x_j\in\cC_H(n)(\Q)/C_H(n)$.
\end{lemma}

\begin{proof}
As the class of $g^k$ in $\mathcal G_n$ is fixed by $\G_H$, we have $g^k\circ\gamma=\psi(\gamma)g^k$ for $\gamma\in\G_H$, with a character $\psi$ of $\G_H$. It has finite image, as $(g^k)^{12n}$ is invariant under $\G(n)$, a subgroup of finite index of $\G_H$. Put $m=\mathrm{wt}(k)$, $f=g^k$ and $\check f(z)=\overline{f(-\bar z)}$, a holomorphic congruence function without zeros on $\HH$. For $\gamma=\mat abcd\in\G_H$ the matrix $\gamma'=\mat a{-b}{-c}d$ lies in $\G_H$, and $-\overline{\gamma z}=\gamma'(-\bar z)$, so $\check f\circ\gamma=\overline{\psi(\gamma')}\,\check f=\psi(\gamma')^{-1}\check f$. So $s=f\check f$ satisfies $s\circ\gamma=\psi(A)s$ with $A=\gamma\gamma'^{-1}$. Modulo $n$ the matrix $A$ is upper triangular with diagonal entries $1$, so $A^n\in\G(n)$, and by \cite[Lemma 2.13 (3) and (6)]{Streng}, applied to the constant multiples $h_{(r_1/n,r_2/n)}$ of the $g_r$ with $r=(r_1,r_2)$, we have $\psi(A^n)=\kappa(A^n)^m\zeta$ with $\zeta^{2n}=1$. Hence $\psi(A)^{2n^2}=\kappa(A)^{2n^2m}$. The character $M\mapsto\kappa(M')$ of $\SL_2(\Z)$ takes the value $\kappa(T)^{-1}$ at $T$, so it is $\kappa^{-1}$ (\Cref{ro:lem:abSL2} a)), and $\kappa(A)=\kappa(\gamma)^2$. As $n$ is prime to $6$, \Cref{fx:lem:kappa} gives $\kappa(\gamma)^{4n^2m}=\kappa(\gamma_n)^{4nm}$. As $3\nmid nm$ and $\kappa^4$ has order $3$, this is $\kappa(\gamma_n)^4$ for every $\gamma\in\G_H$ if $nm\equiv1\pmod3$, and $\kappa(\gamma_n)^{-4}$ for every $\gamma\in\G_H$ otherwise. So $s^{2n^2}$ or $s^{-2n^2}$ is a congruence function $s'$ without zeros on $\HH$ with $s'\circ\gamma=\kappa(\gamma_n)^4s'$ for $\gamma\in\G_H$. By \Cref{fx:lem:multiplier}, applied to $c_{4,0}$ as in the proof of \Cref{fx:cor:cube}, $x_j\in\cC_H(n)(\Q)/C_H(n)$.
\end{proof}

\begin{proof}[Proof of \Cref{fx:thm:several}]
By \Cref{fx:prop:reductions} d), applied to $(N,H)$ and $(n,H_n)$ with $H_n$ the image of $H$, we may assume that $N=n$, as reduction modulo $n$ maps $H_3$ isomorphically onto the group of the elements of $3$-power order of $H_n$, so it does not change $\mathcal S$.

a) Suppose that $(\cC_H(n)(\Q)/C_H(n))[3^\infty]\neq0$. By \Cref{fx:cor:cube}, $x_j$ generates $\cE_H(n)[3^\infty]$, so $x_j\in\cC_H(n)(\Q)/C_H(n)$, and $j_n=Ub^3$ with $U$ and $b$ as in \Cref{fx:cor:cube}. By \Cref{fx:lem:jcube} there is an element of $(\mathcal G_n\otimes\mathcal O)^{\G_H}$ whose weight is not $0$, so $W(\mathcal T_n^{\mathcal S})\neq0$ by \Cref{fx:lem:compression}.

Conversely, suppose that $W(\mathcal T_n^{\mathcal S})\neq0$. By \Cref{fx:lem:compression} there is $\xi\in(\mathcal G_n\otimes\mathcal O)^{\G_H}$ with $\mathrm{wt}(\xi)\neq0$. Multiplying $\xi$ by an integer prime to $3$, we may assume that $\xi$ is the class of $g^k$ with $k\in\Z[A_n]$, as $\mathcal G_n$ is free. Then $3\nmid\mathrm{wt}(k)$, and the class of $g^k$ in $\mathcal G_n$ is fixed by $\G_H$, as $\mathcal G_n$ embeds into $\mathcal G_n\otimes\mathcal O$. As $c=1$, the set $Z_3$ is empty (\Cref{co:lem:primary} b)), so $x_j\in\cC_H(n)(\Q)/C_H(n)$ by \Cref{fx:lem:jcubeconv}. As $x_j$ generates $\cE_H(n)[3^\infty]\simeq\Z/3\Z$ (\Cref{fx:cor:cube}), it follows that $(\cC_H(n)(\Q)/C_H(n))[3^\infty]\neq0$.

b) Let $(J,\eps)$ be separated for $\mathcal S$, put $\Delta_J=\prod_{q\in J}\Z/3^{a_q}\Z$, and for $\mathbf u\in\mathcal S$ put $\eps\mathbf u_J=(\eps_qu_q)_{q\in J}\in\Delta_J$. As not all $\eps\mathbf u_J$ lie in $\mathcal L_J$, there is a cyclic quotient $C$ of $\Delta_J/\mathcal L_J$ in which some $\eps\mathbf u_J$ has a nonzero image. The images of the $\eps\mathbf u_J$ form a nonzero subgroup of the cyclic $3$-group $C$, so there is $\mathbf u\in\mathcal S$ such that the image $h$ of $\eps\mathbf u_J$ has order $3$. Choose $\beta\colon C\to\F_3$ with $\beta(y+h)=\beta(y)+1$ for all $y\in C$, by giving the values $0$, $1$ and $2$ to $y_0$, $y_0+h$ and $y_0+2h$ for one element $y_0$ of every coset of $\langle h\rangle$. Let $B$ be the $\mathcal O$-linear map from the free module on the slots to $\F_3$ that sends a slot of support $J$ and signs $\eps$ to $\beta(\bar k)$, where $\bar k$ is the image in $C$ of its offsets $k=(k_q)_{q\in J}$, and every other slot to $0$.

We show that $B$ vanishes on the relations \eqref{fx:eq:slots}. In the relation of a prime $p\in J$ and of $v$ of support $J\setminus\{p\}$ whose signs agree with $\eps$, the right side has support $J\setminus\{p\}$, and the only slots of the left side that can have a nonzero image are the $(\eps_p,k)\otimes v$, $k\in\Z/3^{a_p}\Z$, all with the same coefficient. Let $C_p$ be the image of the factor $\Z/3^{a_p}\Z$ of $\Delta_J$ in $C$. If $C_p=0$, these $3^{a_p}$ slots all have the same image under $B$, and $a_p\geq1$. Otherwise $C_p$ contains $h$, as $C$ is a cyclic $3$-group, and as $k$ runs through $\Z/3^{a_p}\Z$, the images of the offsets of $(\eps_p,k)\otimes v$ run $3^{a_p}/|C_p|$ times through a coset of $C_p$, which is a union of cosets of $\langle h\rangle$, on each of which $\beta$ takes the values $0$, $1$ and $2$. In both cases the sum of the images is $0$. In the relation of a prime $p\notin J$ and of a slot $v$ of support $J$, the slots of the left side have support $J\cup\{p\}$, and the offsets of $p\ast v$ differ from those of $v$ by $(\log_q(p))_{q\in J}\in\mathcal L_J$, so $p\ast v$ and $v$ have the same image under $B$. The other relations involve no slot of support $J$ and signs $\eps$.

So $B$ induces an $\mathcal O$-linear map $B\colon\mathcal T_n\to\F_3$. The element $\mathbf u$ maps a slot of support $J$ and signs $\eps$ with offsets $k$ to the slot with offsets $k+\eps\mathbf u_J$, and it preserves the supports and the signs of all slots, so $B(\mathbf ux)=B(x)+w_{J,\eps}(x)$ for $x\in\mathcal T_n$. Hence $w_{J,\eps}(x)=0$ for $x\in\mathcal T_n^{\mathcal S}$. The last statement follows, as $W$ is the sum of the $w_{J,\eps}$.

c) The order of $p$ modulo $q$ is prime to $3$ if and only if $\log_q(p)=0$. So every $\mathcal L_J$ is $0$, and as the projections of $\mathcal S$ to the factors $\Z/3^{a_q}\Z$ are not trivial (\Cref{co:lem:primary} b)), every $(J,\eps)$ is separated for $\mathcal S$. So c) follows from a) and b).
\end{proof}

\subsection{The prime \texorpdfstring{$2$}{2} at two primes}\label{fx:ss:two}

For $N=pq$ with distinct odd primes $p$ and $q$ we denote by $\eps_p$ the element of $(\Z/N\Z)^\times$ with $\eps_p\equiv-1\pmod p$ and $\eps_p\equiv1\pmod q$, and by $\eps_q$ the element with $\eps_q\equiv1\pmod p$ and $\eps_q\equiv-1\pmod q$, so $\eps_p\eps_q=-1$.

\begin{lemma}\label{fx:lem:rulepq}
Let $N=pq$ with distinct odd primes $p$ and $q$, let $H$ be a subgroup of $(\Z/N\Z)^\times$ of $2$-power order containing $-1$, and put $H^{(i)}=\{a\in H:\ a\equiv1\pmod i\}$ for $i\in\{p,q\}$. If $\eps_p\notin H$, or if $H=H^{(p)}H^{(q)}$, then $\cE_H(N)[2^\infty]=0$. If $3\in\{p,q\}$ and $\eps_p\in H$, then $H=H^{(p)}H^{(q)}$.
\end{lemma}

\begin{proof}
By \Cref{co:lem:span} b) it suffices to show that the $\theta_i$, $i\in\mathcal I$, span $L=\Hom(H,\F_2)$. The elements of order $2$ of $(\Z/N\Z)^\times$ are $-1$, $\eps_p$ and $\eps_q=-\eps_p$. Suppose first that $\eps_p\notin H$. Then $-1$ is the only element of order $2$ of $H$, so $H$ is cyclic, and its reduction modulo $p$ is injective, as its kernel contains no element of order $2$. So a generator $a$ of $H$ has order $2t_p$ modulo $p$, $a^{t_p}\equiv-1\pmod p$ and $\theta_p(a)=1$. As $H$ is cyclic, $L$ has order $2$, so $\theta_p$ spans $L$.

Suppose now that $H=H^{(p)}H^{(q)}$. As $H^{(p)}\cap H^{(q)}=\{1\}$, $H$ is the direct product of $H^{(p)}$ and $H^{(q)}$, and reduction modulo $q$ maps $H^{(p)}$ isomorphically onto the image of $H$ in $(\Z/q\Z)^\times$, which is cyclic of order $2t_q$. So $H^{(p)}$ is cyclic, $\theta_q$ takes the value $1$ at a generator of $H^{(p)}$, and $\theta_q$ vanishes on $H^{(q)}$. In the same way $H^{(q)}$ is cyclic, $\theta_p$ takes the value $1$ at a generator of $H^{(q)}$, and $\theta_p$ vanishes on $H^{(p)}$. So $\theta_p$ and $\theta_q$ span $L$.

Finally, let $p=3$ and $\eps_3\in H$. Then $\eps_3\in H^{(q)}$ and $\eps_3\equiv-1\pmod3$, so every element of $H$ lies in $H^{(3)}$ or in $\eps_3H^{(3)}$, and $H=H^{(3)}H^{(q)}$. The case $q=3$ is symmetric.
\end{proof}

Let $N=pq$ with distinct primes $p,q\geq5$, and let $H$ be a subgroup of $(\Z/N\Z)^\times$ of $2$-power order that contains $-1$, $\eps_p$ and $\eps_q$, with $H\neq H^{(p)}H^{(q)}$ in the notation of \Cref{fx:lem:rulepq}. We attach to $(N,H)$ the following objects. We denote by $\bar\G_H$ the image of $\G_H$ in $\SL_2(\Z/N\Z)$, the group of the matrices $\mat ab0{a^{-1}}$ with $a\in H$. We put $\nu=[H:H^{(p)}H^{(q)}]$, so $\nu\geq2$. The group $H/H^{(p)}$ is the image of $H$ in $(\Z/p\Z)^\times$, which is cyclic of order $2t_p$, and the image of $H^{(q)}$ in it contains $\eps_p\equiv-1$. So $H/H^{(p)}H^{(q)}$ is cyclic and $\nu\mid t_p$, and likewise $\nu\mid t_q$. As $\nu\geq2$, the image of $H^{(q)}$ in $(\Z/p\Z)^\times$ lies in the subgroup of index $2$ of the image of $H$, on which $a^{t_p}\equiv1\pmod p$, so $\theta_p$ vanishes on $H^{(p)}H^{(q)}$. As $\theta_p\neq0$, it is the unique nonzero character $\theta_0$ of $H$ that vanishes on $H^{(p)}H^{(q)}$, and $\theta_q=\theta_0$ in the same way.

Let $\lambda\colon H\to\Z/\nu\Z$ be a surjective homomorphism with kernel $H^{(p)}H^{(q)}$. For $i\in\{p,q\}$, $\lambda(a)$ depends only on $a$ modulo $i$, and $\lambda(\eps_i)=0$, so there is a function $\tilde\lambda_i\colon(\Z/i\Z)^\times\to\Z/\nu\Z$ with $\tilde\lambda_i(ax)=\tilde\lambda_i(x)+\lambda(a)$ for $a\in H$, and then $\tilde\lambda_i(-x)=\tilde\lambda_i(x)$. For $x=(x_1,x_2)\in P_i\setminus\{0\}$ let $\mathrm{gr}_i(x)\in\{0,\dots,\nu-1\}$ represent $\tilde\lambda_i(x_1)$ if $x_1\neq0$, and $-\tilde\lambda_i(x_2)$ if $x_1=0$. Then $\mathrm{gr}_i(-x)=\mathrm{gr}_i(x)$, and $\mathrm{gr}_i(x\gamma)\equiv\mathrm{gr}_i(x)+\lambda(a)\pmod\nu$ for $\gamma=\mat ab0{a^{-1}}\in\bar\G_H$, as $x\gamma=(ax_1,bx_1+a^{-1}x_2)$. Writing the rows as $r=y_p+y_q$ with $y_p\in P_p$ and $y_q\in P_q$, we define $\mathbf z=\sum_rz_r[r]\in\Z[A_N]$ by
$$z_{y_p+y_q}=\Bigl\lfloor\frac{\mathrm{gr}_q(y_q)-\mathrm{gr}_p(y_p)}\nu\Bigr\rfloor,\qquad z_{y_p}=\Bigl\lfloor\frac{\mathrm{gr}_p(y'_p)-\mathrm{gr}_p(y_p)}\nu\Bigr\rfloor,\qquad z_{y_q}=\Bigl\lfloor\frac{\mathrm{gr}_q(y_q)-\mathrm{gr}_q(y'_q)}\nu\Bigr\rfloor$$
for $y_p,y_q\neq0$, where $y'_p\in P_p$ and $y'_q\in P_q$ are the elements with $qy'_p=y_p$ and $py'_q=y_q$. All the $z_r$ are $0$ or $-1$, and $z_{-r}=z_r$. Let $\mathrm{wt}_p(\mathbf z)$, $\mathrm{wt}_q(\mathbf z)$ and $\mathrm{wt}_*(\mathbf z)$ be half the sums of the $z_r$ over the $r\in P_p\setminus\{0\}$, over the $r\in P_q\setminus\{0\}$, and over the other $r\in A_N$, respectively.

\begin{lemma}\label{fx:lem:invariants}
Let $N=pq$ with distinct primes $p,q\geq5$, let $H$ be a subgroup of $(\Z/N\Z)^\times$ of $2$-power order that contains $-1$, $\eps_p$ and $\eps_q$, with $H\neq H^{(p)}H^{(q)}$, and let $\bar\G_H$, $H^{(p)}$, $H^{(q)}$, $\nu$ and $\mathbf z$ be as defined above.
\begin{enumerate}
\item[a)] For $\gamma\in\bar\G_H$ we have $\mathbf z\gamma-\mathbf z\in\mathcal R_N$, and $\mathbf z\gamma=\mathbf z$ if the upper left entry of $\gamma$ lies in $H^{(p)}H^{(q)}$.
\item[b)] The subgroup of the elements of $\Z[A_N]/\mathcal R_N$ fixed by $\bar\G_H$ is generated by the classes of $\mathbf z$ and of the orbit sums $\sigma_O=\sum_{r\in O}[r]$, where $O$ runs through the orbits of $\bar\G_H$ on $A_N$.
\item[c)] We have $t_p\mid\mathrm{wt}_p(\mathbf z)$, $t_q\mid\mathrm{wt}_q(\mathbf z)$ and $4\mid\mathrm{wt}_*(\mathbf z)$.
\end{enumerate}
\end{lemma}

\begin{proof}
a) Let
$$v=\sum_{y_q\in P_q\setminus\{0\}}\mathrm{gr}_q(y_q)\,\partial_p(y_q)-\sum_{y_p\in P_p\setminus\{0\}}\mathrm{gr}_p(y_p)\,\partial_q(y_p)\in\mathcal R_N.$$
Its coefficient at $y_p+y_q$ with $y_p,y_q\neq0$ is $\mathrm{gr}_q(y_q)-\mathrm{gr}_p(y_p)$, at $y_p\in P_p\setminus\{0\}$ it is $\mathrm{gr}_p(y'_p)-\mathrm{gr}_p(y_p)$, and at $y_q\in P_q\setminus\{0\}$ it is $\mathrm{gr}_q(y_q)-\mathrm{gr}_q(y'_q)$, so $\mathbf z=\lfloor v/\nu\rfloor$ coefficientwise. Let $\gamma\in\bar\G_H$ have upper left entry $a$, and let $\tilde a\in\{0,\dots,\nu-1\}$ represent $\lambda(a)$. Then $\partial_p(y_q)\gamma=\partial_p(y_q\gamma)$ and $\partial_q(y_p)\gamma=\partial_q(y_p\gamma)$, and for $x\in P_i\setminus\{0\}$ we have $\mathrm{gr}_i(x\gamma^{-1})=\mathrm{gr}_i(x)-\tilde a+\nu d_i(x)$ with $d_i(x)\in\{0,1\}$. As $\sum_{y_q}\partial_p(y_q)$ and $\sum_{y_p}\partial_q(y_p)$ are both equal to the sum of the $[y_p+y_q]$ with $y_p,y_q\neq0$, we obtain
$$v\gamma=v+\nu\mathbf d,\qquad\mathbf d=\sum_{y_q}d_q(y_q)\,\partial_p(y_q)-\sum_{y_p}d_p(y_p)\,\partial_q(y_p)\in\mathcal R_N,$$
and so $\mathbf z\gamma=\lfloor v\gamma/\nu\rfloor=\mathbf z+\mathbf d$. If $a\in H^{(p)}H^{(q)}$, then $\tilde a=0$ and $\mathbf d=0$.

b) The group of the elements of $\Z[A_N]$ fixed by $\bar\G_H$ is generated by the orbit sums, and $H^1(\bar\G_H,\Z[A_N])=0$, as $\Z[A_N]$ is a permutation module and $\Hom(G',\Z)=0$ for every finite group $G'$. So the exact sequence $0\to\mathcal R_N\to\Z[A_N]\to\Z[A_N]/\mathcal R_N\to0$ identifies the group of the fixed elements of $\Z[A_N]/\mathcal R_N$ modulo the classes of the orbit sums with $H^1(\bar\G_H,\mathcal R_N)$. Let $x=(x_1,x_2)\in P_i\setminus\{0\}$ and $\gamma=\mat ab0{a^{-1}}\in\bar\G_H$. Then $x\gamma=x$ if and only if $a\equiv1\pmod i$ and, when $x_1\neq0$, $b\equiv0\pmod i$. The groups of the matrices with $a\in H^{(p)}$ and with $a\in H^{(q)}$ generate the group of the matrices with $a\in H^{(p)}H^{(q)}$. So by \Cref{fx:lem:twoprimes} b), $H^1(\bar\G_H,\mathcal R_N)$ is isomorphic to the group of the homomorphisms $\bar\G_H\to\Q/\Z$ that factor through the map $\bar\G_H\to H/H^{(p)}H^{(q)}$ given by the upper left entry, which is cyclic of order $\nu$. It remains to show that the image of the class of $\mathbf z$ in $\Hom(\bar\G_H,\Q/\Z)$ has order $\nu$. By the proof of a), the cocycle of $\mathbf z$ is $\gamma\mapsto\mathbf d(\gamma)=\partial(C(\gamma))$, with $\partial$ as in \Cref{fx:lem:twoprimes} and $C(\gamma)=(-\sum_{y_p}d_p(y_p)[y_p],\sum_{y_q}d_q(y_q)[y_q])$. Computing $\mathrm{gr}_i(x(\gamma\gamma')^{-1})$ directly and in two steps, we find
$$C(\gamma\gamma')-C(\gamma)\gamma'-C(\gamma')=\frac{\tilde a(\gamma)+\tilde a(\gamma')-\tilde a(\gamma\gamma')}\nu\,\mathbf s,$$
where $\tilde a(\gamma)$ is the integer $\tilde a$ above for $\gamma$. So the image of the class of $\mathbf z$ in $H^2(\bar\G_H,\Z)\simeq\Hom(\bar\G_H,\Q/\Z)$ is, up to sign, the homomorphism mapping $\gamma$ to $\tilde a(\gamma)/\nu$ modulo $\Z$, which has order $\nu$.

c) The group $\bar\G_H$ acts transitively on the set of the $x\in P_p\setminus\{0\}$ with $x_1$ in a given coset $Q$ of the image of $H$ in $(\Z/p\Z)^\times$, and on the set of the $(0,x_2)$ with $x_2\in Q$, and $\mathrm{gr}_p$ is shifted by $\lambda(a)$, so it takes every value equally often on each of these sets. The element $\delta\in\{0,\dots,\nu-1\}$ with $\tilde\lambda_p(x'_1)\equiv\tilde\lambda_p(x_1)+\delta\pmod\nu$, where $qx'_1=x_1$, is the same for all $x_1\in Q$. Suppose that $\delta\neq0$. For the $2pt_p$ elements $x$ with $x_1\in Q$ we have $z_x=-1$ if and only if $\mathrm{gr}_p(x)\geq\nu-\delta$, which happens for $2pt_p\delta/\nu$ of them. For the $2t_p$ elements $x=(0,x_2)$ with $x_2\in Q$ we have $\mathrm{gr}_p(x')\equiv\mathrm{gr}_p(x)-\delta$, where $qx'=x$, and $z_x=-1$ if and only if $\mathrm{gr}_p(x)\geq\delta$, which happens for $2t_p(\nu-\delta)/\nu$ of them. So the contribution of $Q$ to $\mathrm{wt}_p(\mathbf z)$ is $-t_p(p\delta+\nu-\delta)/\nu=-t_p(1+(p-1)\delta/\nu)$, and it is $0$ if $\delta=0$. As $\nu\mid p-1$, this is a multiple of $t_p$. In the same way, the contribution of a coset of the image of $H$ in $(\Z/q\Z)^\times$ to $\mathrm{wt}_q(\mathbf z)$ is $-t_q(q-(q-1)\delta/\nu)$ or $0$, a multiple of $t_q$. Finally, $\mathrm{gr}_p$ takes every value $(p^2-1)/\nu$ times on $P_p\setminus\{0\}$, and similarly for $q$, so
$$\mathrm{wt}_*(\mathbf z)=-\frac12\cdot\frac{(p^2-1)(q^2-1)}{\nu^2}\cdot\frac{\nu(\nu-1)}2=-\frac{p^2-1}\nu\cdot\frac{q^2-1}4\cdot(\nu-1).$$
As $\nu$ divides $(p-1)/2$, $(p^2-1)/\nu$ is divisible by $4$, and $(q^2-1)/4$ is even, so $4\mid\mathrm{wt}_*(\mathbf z)$.
\end{proof}

\begin{lemma}\label{fx:lem:characters}
Let $N\geq5$ be prime to $6$, let $H$ be a subgroup of $(\Z/N\Z)^\times$ containing $-1$, and let $\psi$ be a character of $\G_H$ of $2$-power order that is trivial on $\G(M)$ for some $M\geq1$. Then there are unique $w\in\Z/4\Z$ and $\varphi\in\Hom(H,\mu_{2^\infty})$ with $\psi(\gamma)=\kappa(\gamma_N)^{9w}\varphi(a)$ for every $\gamma\in\G_H$ with upper left entry $a$. We have $\psi(T^N)=e^{3\pi iw/2}$, and $\varphi(a)=\psi(\gamma)$ for every $\gamma\in\G_H\cap\G(12)$ with upper left entry congruent to $a$ modulo $N$.
\end{lemma}

\begin{proof}
We may assume that $12N\mid M$. Write $M=M_1M_2$, where every prime divisor of $M_1$ divides $N$ and $M_2$ is prime to $N$. The image of $\G_H$ in $\SL_2(\Z/M\Z)=\SL_2(\Z/M_1\Z)\times\SL_2(\Z/M_2\Z)$ is $G_1\times\SL_2(\Z/M_2\Z)$, where $G_1$ is the preimage of $\bar\G_H$, as $\SL_2(\Z)\to\SL_2(\Z/M\Z)$ is surjective. So $\psi=\psi_1\psi'_2$ with characters $\psi_1$ of $G_1$ and $\psi'_2$ of $\SL_2(\Z/M_2\Z)=\prod_{\ell\mid M_2}\SL_2(\Z/\ell^{\ord_\ell(M_2)}\Z)$ of $2$-power order. By \Cref{ro:lem:abSL2} b) and \Cref{lem:invchar} b), $\psi'_2$ is a power $\psi_2^{e}$. The kernel of $G_1\to\bar\G_H$ has odd order, and $\bar\G_H$ is the semidirect product of its normal subgroup of the unipotent matrices, of odd order $N$, and of the diagonal matrices, a group isomorphic to $H$. So $\psi_1(\gamma)=\varphi(a)$ for a character $\varphi$ of $H$. By \Cref{fx:lem:kappa}, $\kappa(\gamma_N)^9=\psi_2(\gamma_N)^{-1}=\psi_2(\gamma)^{-N}$, so $\psi_2(\gamma)^e=\kappa(\gamma_N)^{9w}$ for $w\equiv-Ne\pmod4$. As $(T^N)_N=T^{N^2}$ and $N^2\equiv1\pmod8$, we get $\psi(T^N)=\kappa(T)^{9N^2w}=e^{3\pi iw/2}$, which determines $w$, and if $\gamma\in\G_H\cap\G(12)$, then $\kappa(\gamma_N)=\kappa(\gamma)^N=1$ (\Cref{fx:lem:kappa}), so $\psi(\gamma)=\varphi(a)$, which determines $\varphi$.
\end{proof}

For $x\in\Q^2\setminus\Z^2$ let $h_x$ be the Siegel function of \cite[Section 2.2]{Streng}. It is a constant multiple of the function $g_x$ of \Cref{fx:ss:pairs} \cite[Section 2.2]{Streng}, and by \cite[Lemma 2.13 (2), (3) and (6)]{Streng} we have $h_{-x}=-h_x$, $h_{x+m}=(-1)^{m_1m_2+m_1+m_2}e^{-\pi i(m_1x_2-m_2x_1)}h_x$ for $m\in\Z^2$, and $h_x\circ\gamma=\kappa(\gamma)h_{x\gamma}$ for $\gamma\in\SL_2(\Z)$. For $r\in A_N$ let $\tilde r\in\{0,4,8,\dots,4N-4\}^2$ be the lift of $r$ with entries divisible by $4$, and put $h_r=h_{\tilde r/N}$, a constant multiple of $g_r$. Then $h_r(z+N)=\kappa(T)^Nh_{(\tilde r_1,\tilde r_2+N\tilde r_1)/N}(z)=e^{2\pi iN/12}e^{\pi i\tilde r_1^2/N}h_r(z)$, and $e^{\pi i\tilde r_1^2/N}$ is an $N$-th root of unity. For $u\colon R^+\to\Z$, where $R^+\subseteq A_N$ contains one element of each pair $\{r,-r\}$, we put $h^u=\prod_{r\in R^+}h_r^{u_r}$.

\begin{lemma}\label{fx:lem:signs}
Let $N\geq3$ be odd, let $R^+\subseteq A_N$ contain one element of each pair $\{r,-r\}$ with $r\in A_N$, let $u\colon R^+\to\Z$, and let $\gamma\in\SL_2(\Z)$. For $r\in R^+$ let $\bar r\in R^+$ with $r\gamma=\pm\bar r$, and suppose that $u_{\bar r}=u_r$ for all $r\in R^+$. Let $F$ be the set of the $r\in R^+$ with $r\gamma\notin R^+$. Then
$$h^u\circ\gamma=\zeta\,\kappa(\gamma)^{\sum_ru_r}(-1)^{\sum_{r\in F}u_r}\,h^u\qquad\text{with }\zeta^N=1.$$
\end{lemma}

\begin{proof}
Let $r\in R^+$ and $r\gamma=\eps\bar r$ with $\eps=\pm1$. The vectors $\tilde r\gamma$ and $\eps\tilde{\bar r}$ have entries divisible by $4$ and are congruent modulo $N$, so $\tilde r\gamma=\eps\tilde{\bar r}+4Nm$ with $m\in\Z^2$. By the formulas above, $h_r\circ\gamma=\kappa(\gamma)h_{\tilde r\gamma/N}=\kappa(\gamma)e^{-4\pi i(m_1\eps\tilde{\bar r}_2-m_2\eps\tilde{\bar r}_1)/N}h_{\eps\tilde{\bar r}/N}=\kappa(\gamma)\,\zeta_r\,\eps\,h_{\bar r}$ with $\zeta_r^N=1$. As $r\mapsto\bar r$ is a permutation of $R^+$ and $u_{\bar r}=u_r$, the product over $r\in R^+$ gives the claim.
\end{proof}

We fix a set $R^+\subseteq A_N$ that contains one element of each pair $\{r,-r\}$ with $r\in A_N$. For an orbit $O$ of $\bar\G_H$ on $A_N$, which satisfies $O=-O$ as $-1\in\bar\G_H$, we put $g_O=h^u$, where $u$ is the characteristic function of $O\cap R^+$. By \Cref{fx:thm:kubert}, $\mathfrak e(\sigma_O)=\prod_{r\in O\cap R^+}\mathfrak e_{r/N}\mathfrak e_{-r/N}$ is a constant times $g_O$, and $\mathfrak e(\mathbf z)$ is a constant times $h^{\mathbf z}$, where $h^{\mathbf z}=h^u$ for the restriction $u$ of $\mathbf z$ to $R^+$.

\begin{lemma}\label{fx:lem:pairs}
Let $N=pq$ with distinct primes $p,q\geq5$, let $H$ be a subgroup of $(\Z/N\Z)^\times$ of $2$-power order that contains $-1$, $\eps_p$ and $\eps_q$, with $H\neq H^{(p)}H^{(q)}$, and let $\bar\G_H$, $H^{(p)}$, $H^{(q)}$, $\nu$, $\mathbf z$, $R^+$, $g_O$ and $h^{\mathbf z}$ be as defined above.
\begin{enumerate}
\item[a)] Let $O$ be an orbit of $\bar\G_H$ on $A_N$, and let $i=q$ if $O\not\subseteq P_p$ and $i=p$ otherwise. Then $2t_i$ divides $|O|$, and $g_O\circ\gamma=\psi(\gamma)g_O$ for $\gamma\in\G_H$ with a character $\psi$, whose $2$-primary part is $\gamma\mapsto\kappa(\gamma_N)^{9w}(-1)^{\chi(a)}$, where $a$ is the upper left entry of $\gamma$ and
$$(w,\chi)=\frac{|O|}{2t_i}\,(Nt_i\bmod4,\theta_i).$$
This pair lies in $R$.
\item[b)] We have $h^{\mathbf z}\circ\gamma=\psi(\gamma)h^{\mathbf z}$ for $\gamma\in\G_H$ with a character $\psi$, whose $2$-primary part is $\gamma\mapsto\kappa(\gamma_N)^{9w}\varphi(a)$ with $w\equiv N(\mathrm{wt}_p(\mathbf z)+\mathrm{wt}_q(\mathbf z)+\mathrm{wt}_*(\mathbf z))\pmod4$ and a character $\varphi$ of $H$ that is trivial on $H^{(p)}H^{(q)}$.
\end{enumerate}
\end{lemma}

\begin{proof}
For $r\in A_N$ with nonzero component $x=(x_1,x_2)\in P_i$, $i\in\{p,q\}$, let $d_i(r)\in(\Z/i\Z)^\times$ be $x_1$ if $x_1\neq0$, and $x_2^{-1}$ if $x_1=0$. For $\gamma=\mat ab0{a^{-1}}\in\bar\G_H$ we have $x\gamma=(ax_1,bx_1+a^{-1}x_2)$, so $d_i(r\gamma)=a\,d_i(r)$, and $d_i(-r)=-d_i(r)$. For $r\in R^+$ write $r\gamma=\tau_r\bar r$ with $\tau_r=\pm1$ and $\bar r\in R^+$. Let $S\subseteq R^+$ be a set of rows with nonzero component in $P_i$ such that $\bar r\in S$ for $r\in S$, and let $u\colon S\to\Z$ with $u_{\bar r}=u_r$. As $\tau_r\,d_i(\bar r)=d_i(r\gamma)=a\,d_i(r)$ and $r\mapsto\bar r$ permutes $S$, multiplying these identities to the powers $u_r$ gives
\begin{equation}\label{fx:eq:signs}
\prod_{r\in S}\tau_r^{u_r}\equiv a^{\sum_{r\in S}u_r}\pmod i.
\end{equation} For $a\in H$ we choose $\gamma_a\in\G_H\cap\G(12)$ with $\gamma_a\equiv\mat a00{a^{-1}}\pmod N$, which exists as $\SL_2(\Z)\to\SL_2(\Z/12N\Z)$ is surjective. Then $\kappa(\gamma_a)=1$ (\Cref{fx:lem:kappa}).

a) For $\gamma\in\G_H$ and $r\in R^+$, $h_r\circ\gamma$ is a constant times $h_{\bar r}$, where $r\gamma=\pm\bar r$, and $r\mapsto\bar r$ permutes $O\cap R^+$, so $g_O\circ\gamma=\psi(\gamma)g_O$ with a character $\psi$. It is trivial on $\G(12N^2)$, as $h_r\circ\gamma=h_r$ for $\gamma\in\G(12N^2)$ by the formulas above. The map $d_i$ maps $O$ onto a coset of the image of $H$ in $(\Z/i\Z)^\times$, which has $2t_i$ elements, and its fibres on $O$ have the same size, as $\bar\G_H$ acts transitively on $O$. So $2t_i\mid|O|$. As $T^N$ acts trivially on the rows, the formula for $h_r(z+N)$ above gives $\psi(T^N)=e^{2\pi iN|O|/24}\zeta$ with $\zeta^N=1$, whose $2$-primary part is $e^{3\pi iN|O|/4}$. So $w\equiv N|O|/2\pmod4$ by \Cref{fx:lem:characters}. Let $a\in H$. The vector $\sigma_O$ is fixed by $\gamma_a$, so by \Cref{fx:lem:signs} and \Cref{fx:lem:characters}, $(-1)^{\chi(a)}=\prod_{r\in O\cap R^+}\tau_r$ for $\gamma=\gamma_a$. By \eqref{fx:eq:signs} with $S=O\cap R^+$ and $u=1$, this is congruent modulo $i$ to $a^{|O|/2}=(a^{t_i})^{|O|/(2t_i)}\equiv(-1)^{\theta_i(a)|O|/(2t_i)}$. As $i$ is odd, $\chi(a)=(|O|/(2t_i))\,\theta_i(a)$. This proves the formula for $(w,\chi)$. As $N$ is odd and $2\theta_i=0$, we have $(Nt_i\bmod4,\theta_i)=N(t_i,\theta_i)\in R$, and so $(w,\chi)\in R$.

b) By \Cref{fx:lem:invariants} a), $\mathbf z\gamma-\mathbf z\in\mathcal R_N$ for $\gamma\in\bar\G_H$. As in a), $h^{\mathbf z}\circ\gamma$ is a constant times $\prod_{r\in R^+}h_r^{(\mathbf z\gamma)_r}$, and the quotient of the latter by $h^{\mathbf z}$ is a holomorphic function whose square is a constant times $g^{\mathbf z\gamma-\mathbf z}$, which is constant by \Cref{fx:lem:presentation} a). So $h^{\mathbf z}\circ\gamma=\psi(\gamma)h^{\mathbf z}$ with a character $\psi$, trivial on $\G(12N^2)$. As in a), $\psi(T^N)$ has $2$-primary part $e^{3\pi iN\sum_{r\in R^+}z_r/2}$, and $\sum_{r\in R^+}z_r=\mathrm{wt}_p(\mathbf z)+\mathrm{wt}_q(\mathbf z)+\mathrm{wt}_*(\mathbf z)$, which gives $w$. Let $a\in H^{(q)}$. Then $\mathbf z\gamma_a=\mathbf z$ by \Cref{fx:lem:invariants} a), so $z_{\bar r}=z_r$ for $\gamma=\gamma_a$, as $z_{-r}=z_r$, and by \Cref{fx:lem:signs}, $\varphi(a)=\prod_{r\in R^+}\tau_r^{z_r}$. By \eqref{fx:eq:signs} with $i=q$, applied to the set of the $r\in R^+$ with nonzero component in $P_q$, the product over these $r$ is congruent to a power of $a\equiv1$ modulo $q$, so it is $1$. By \eqref{fx:eq:signs} with $i=p$, applied to $R^+\cap P_p$, the product over the remaining $r$ is congruent to $a^{\mathrm{wt}_p(\mathbf z)}$ modulo $p$, as $\mathrm{wt}_p(\mathbf z)$ is the sum of the $z_r$ over $r\in R^+\cap P_p$. As $t_p\mid\mathrm{wt}_p(\mathbf z)$ (\Cref{fx:lem:invariants} c)), and $a^{t_p}\equiv1\pmod p$, as $\theta_p$ vanishes on $H^{(p)}H^{(q)}$, this product is $1$. So $\varphi(a)=1$. For $a\in H^{(p)}$ the same argument with $p$ and $q$ exchanged gives $\varphi(a)=1$. As $H^{(p)}$ and $H^{(q)}$ generate $H^{(p)}H^{(q)}$, this proves b).
\end{proof}

\begin{proposition}\label{fx:prop:two}
Let $N=pq$ with distinct primes $p,q\geq5$, and let $H$ be a subgroup of $(\Z/N\Z)^\times$ of $2$-power order that contains $-1$, $\eps_p$ and $\eps_q$, with $H\neq H^{(p)}H^{(q)}$ in the notation of \Cref{fx:lem:rulepq}. Then $(\cC_H(N)(\Q)/C_H(N))[2^\infty]=0$.
\end{proposition}

\begin{proof}
Let $x\in(\cC_H(N)(\Q)/C_H(N))[2^\infty]$. By \Cref{gr:thm:c} b), $x$ is the image of the lifts of an admissible pair $(w,\chi)$, and replacing $w$ by $9w$, which changes neither $w\bmod4$ nor the label, as the label of $x$ has order a power of $2$, we may assume that $3\mid w$. By \Cref{fx:lem:multiplier}, applied to $c_{w,\chi}$, there is a holomorphic function $s\colon\HH\to\C^\times$, a positive power of which lies in $\C(X_1(N))$, with $s\circ\gamma=(-1)^{\chi(a)}\kappa(\gamma_N)^ws$ for $\gamma\in\G_H$ with upper left entry $a$. By \Cref{fx:lem:kappa}, $s$ is invariant under $\G(12N)$, and $s^{12}$ is invariant under $\G_H$. As a positive power of $s$ is meromorphic at the cusps, so is $s$, and $s\in\mathcal U_N$. By \Cref{fx:thm:kubert}, $s$ is a constant times $\mathfrak e(\xi)$ for some $\xi\in\mathbb U_N^+$ fixed by $\bar\G_H$. By \Cref{fx:lem:presentation} b) and \Cref{fx:lem:invariants} b), $\xi$ is the class of $\sum_On_O\sigma_O+n\mathbf z$ with integers $n_O$ and $n$, so
$$s=\alpha\prod_Og_O^{n_O}\cdot(h^{\mathbf z})^n\qquad\text{with }\alpha\in\C^\times.$$
The $2$-primary part of the character of $s$ is $\gamma\mapsto\kappa(\gamma_N)^{9w}(-1)^{\chi(a)}$. Let $(w_O,\chi_O)$ be the pairs of \Cref{fx:lem:pairs} a), and let $w_{\mathbf z}$ and $\varphi$ be as in \Cref{fx:lem:pairs} b). By the uniqueness in \Cref{fx:lem:characters}, $w\equiv\sum_On_Ow_O+nw_{\mathbf z}\pmod4$, and $\varphi^n=(-1)^{\chi'}$ with $\chi'=\chi-\sum_On_O\chi_O\in L$. By \Cref{fx:lem:pairs} b), $\chi'$ vanishes on $H^{(p)}H^{(q)}$, and so do $\theta_p$ and $\theta_q$. So $\chi''=\chi'-n(\mathrm{wt}_p(\mathbf z)/t_p)\theta_p-n(\mathrm{wt}_q(\mathbf z)/t_q)\theta_q$ vanishes on $H^{(p)}H^{(q)}$, and $\chi''\in\{0,\theta_0\}$. As $\nu$ divides $t_p$ and $t_q$, these are even, and so are $\mathrm{wt}_p(\mathbf z)$ and $\mathrm{wt}_q(\mathbf z)$, and $4\mid\mathrm{wt}_*(\mathbf z)$ (\Cref{fx:lem:invariants} c)). So
$$nw_{\mathbf z}-n\,\mathrm{wt}_p(\mathbf z)-n\,\mathrm{wt}_q(\mathbf z)\equiv n\bigl((N-1)(\mathrm{wt}_p(\mathbf z)+\mathrm{wt}_q(\mathbf z))+N\mathrm{wt}_*(\mathbf z)\bigr)\equiv0\pmod4,$$
and
$$(w\bmod4,\chi)=\sum_On_O(w_O,\chi_O)+n\frac{\mathrm{wt}_p(\mathbf z)}{t_p}(t_p,\theta_p)+n\frac{\mathrm{wt}_q(\mathbf z)}{t_q}(t_q,\theta_q)+(0,\chi'').$$
All the terms but the last lie in $R$. If $\chi''=\theta_0$ and $4\mid t_p$ or $4\mid t_q$, then $(0,\chi'')$ is $(t_p,\theta_p)$ or $(t_q,\theta_q)$, which lies in $R$. Suppose that $\chi''=\theta_0$ and that $t_p$ and $t_q$ are not divisible by $4$. As $\nu\geq2$ divides them, $t_p=t_q=2$. As $(w\bmod4,\chi)\in\mathcal N$ and $R\subseteq\mathcal N$ (\Cref{ru:prop:labels}), we get $(0,\theta_0)\in\mathcal N$. Let $a\in H$ with $\theta_0(a)=1$. Then $a^2\equiv-1$ modulo $p$ and modulo $q$, as $\theta_p(a)=\theta_q(a)=1$, so $a\in Z_2$, and $(0,\theta_0)\in\mathcal N$ requires $\theta_0(a)=0$, which is a contradiction. So in all cases $(w\bmod4,\chi)\in R$, the label of $(w,\chi)$ is $0$, and $x=0$.
\end{proof}

\begin{proof}[Proof of \Cref{fx:thm:two} b)]
Let $4\nmid N$, and suppose that $N$ has at most two odd prime divisors. By \Cref{fx:prop:reductions} c), applied to remove a factor $2$ of $N$ and to lower the exponents of the odd primes, and by \Cref{fx:prop:reductions} b), it suffices to prove that $(\cC_H(N)(\Q)/C_H(N))[2^\infty]=0$ when $N$ is odd and squarefree and $H$ has $2$-power order. If $N=1$, then $\cE_H(N)=0$ by \Cref{ru:thm:b}, and if $N$ is a prime, then $\cE_H(N)=0$ by \Cref{co:cor:P}. Let $N=pq$ with distinct odd primes $p$ and $q$. If $\eps_p\notin H$, or if $H=H^{(p)}H^{(q)}$ in the notation of \Cref{fx:lem:rulepq}, which holds if $3\in\{p,q\}$ and $\eps_p\in H$, then $\cE_H(N)[2^\infty]=0$ by \Cref{fx:lem:rulepq}. Otherwise \Cref{fx:prop:two} applies.
\end{proof}

\subsection{Three examples at large levels}\label{fx:ss:examples}

\begin{proposition}\label{fx:prop:families}
\begin{enumerate}
\item[a)] Let $(N,H)$ be the pair $(7081;44)$. Then $\cE_H(N)\simeq\Z/12\Z$ and $\cC_H(N)(\Q)=C_H(N)$.
\item[b)] Let $N=1729$ and let $H$ be a subgroup of $(\Z/N\Z)^\times$ containing $-1$. Then the $3$-primary part of $\cC_H(N)(\Q)/C_H(N)$ is zero. If $H$ contains every element of order prime to $3$ of $(\Z/N\Z)^\times$, then $\cC_H(N)(\Q)=C_H(N)$.
\item[c)] Let $N=73\cdot1801\cdot11251\cdot17569=25988112640387$, and let $H$ be the subgroup of $(\Z/N\Z)^\times$ generated by $-1$, $2017542781149$ and $7034534325066$. Then $\cE_H(N)\simeq\Z/3\Z$ and $\cC_H(N)(\Q)=C_H(N)$.
\end{enumerate}
\end{proposition}

\begin{proof}
a) We have $\cE_H(N)\simeq\Z/12\Z$ by \Cref{co:prop:groups} b), and $\cC_H(N)(\Q)=C_H(N)$ by \Cref{fx:thm:two}, as $7081=73\cdot97$.

b) If $c=0$, then $\cE_H(N)[3^\infty]=0$. Let $c=1$. As $N=7\cdot13\cdot19$ is prime to $3$, \Cref{fx:thm:several} a) applies, and $\mathcal S$ is a subgroup of $\Z/3\Z\times\Z/3\Z\times\Z/9\Z$, as $a_7=a_{13}=1$ and $a_{19}=2$. By \Cref{co:lem:primary} b) and \Cref{co:lem:roots} b), $c=1$ if and only if the projections of $\mathcal S$ to the three factors are not zero and no element of $\mathcal S$ has order $3$ in each factor. We \gitlink{verification/j1n/excess/CHECKS/c1729.py}{compute} that $\Z/3\Z\times\Z/3\Z\times\Z/9\Z$ has $50$ subgroups, that eight of them satisfy this condition, four of order $9$ and four of order $27$, and that $W(\mathcal T_{1729}^{\mathcal S})=0$ for each of these eight groups $\mathcal S$. So $(\cC_H(N)(\Q)/C_H(N))[3^\infty]=0$ by \Cref{fx:thm:several} a), which proves the first statement. As an independent check, we \gitlink{verification/j1n/excess/CHECKS/second_method.py}{compute}, by the method of the proof of \Cref{fx:prop:pairs} b), that for each of the eight groups $H_1$ generated by $-1$, a group $H_3$ as above and the elements of order prime to $3$ of $(\Z/N\Z)^\times$, the $3$-primary parts of $\cC_{H_1}(N)(\Q)$ and $C_{H_1}(N)$ have the same order. If $H$ contains every element of order prime to $3$ of $(\Z/N\Z)^\times$, then $H$ and $(\Z/N\Z)^\times$ have the same group of elements of $2$-power order. So by \Cref{co:lem:primary} a), $\cE_H(N)[2^\infty]$ is isomorphic to the $2$-primary part of $\cE_{H_0}(N)$ for $H_0=(\Z/N\Z)^\times$, which is $0$ by \Cref{thm:A}. With the first statement, this gives $\cC_H(N)(\Q)=C_H(N)$.

c) We \gitlink{verification/j1n/excess/CHECKS/row_generators.py}{compute} the following facts. The four primes are congruent to $1$ modulo $9$ and not modulo $27$, and each of them is a cube modulo each of the other three. The residues of the two generators other than $-1$ modulo the four primes are $(37,1,4953,7498)$ and $(1,1789,4953,16456)$, with orders $(9,1,9,9)$ and $(1,9,9,9)$. The residues $37$, $1789$, $4953$ and $7498$ have order $9$ modulo $73$, $1801$, $11251$ and $17569$, respectively, and $7498\cdot16456\equiv1\pmod{17569}$. So in the additive coordinates given by these generators of the subgroups of order $9$ of the four groups $(\Z/p\Z)^\times$, the two residue vectors are $(1,0,1,1)$ and $(0,1,1,-1)$, and they generate the group $H_3$ of the vectors $(x,y,x+y,x-y)$ with $x,y\in\Z/9\Z$. It has order $81$, and its projection to each factor is surjective. An element of $H_3$ has order $3$ modulo all four primes only if $x,y\in\{3,-3\}$, and then $x+y=0$ or $x-y=0$, so $H_3$ has no such element. So $H=\{\pm1\}\times H_3$. By \Cref{co:lem:primary} a), $\cE_H(N)[2^\infty]\simeq\cE_{\{\pm1\}}(N)[2^\infty]$, which is $0$ by \Cref{thm:B}. By \Cref{co:lem:primary} b) and \Cref{co:lem:roots} b), $c=1$. So $\cE_H(N)\simeq\Z/3\Z$ by \Cref{ru:thm:b}. In \Cref{fx:thm:several} we have $a_p=2$ for the four primes $p$, and every $\log_q(p)$ with $p\neq q$ lies in $3\Z/9\Z$, so every group $\mathcal L_J$ is contained in $3\Delta_J$, where $\Delta_J=\prod_{q\in J}\Z/9\Z$. As the projection of $\mathcal S$ to every factor $\Z/9\Z$ is surjective, for every $(J,\eps)$ the group of the vectors $(\eps_qu_q)_{q\in J}$, $\mathbf u\in\mathcal S$, contains an element outside $3\Delta_J$. So every $(J,\eps)$ is separated for $\mathcal S$ (we also \gitlink{verification/j1n/excess/CHECKS/strata.py}{check} this for the $80$ pairs $(J,\eps)$), and $(\cC_H(N)(\Q)/C_H(N))[3^\infty]=0$ by \Cref{fx:thm:several} a) and b). As $\cE_H(N)$ has order $3$, $\cC_H(N)(\Q)=C_H(N)$.
\end{proof}